\documentclass[11pt]{article}
\usepackage[a4paper,inner=27mm,outer=26mm,top=23mm,bottom=25mm]{geometry}
\usepackage[T1]{fontenc}
\usepackage{lmodern,amsmath,amssymb,amsthm,mathtools,mathrsfs,booktabs,array,enumitem,microtype}
\usepackage[dvipsnames]{xcolor}

\definecolor{ReviewInk}{RGB}{133,30,66}
\newcommand{\reviewink}{\color{ReviewInk}\hypersetup{linkcolor=ReviewInk,citecolor=ReviewInk,urlcolor=ReviewInk}}

\usepackage[colorlinks=true,linkcolor=MidnightBlue,citecolor=MidnightBlue,urlcolor=MidnightBlue,bookmarksnumbered=true]{hyperref}
\usepackage{zref-clever}
\zcsetup{cap=true,nameinlink=true}
\newtheorem{theorem}{Theorem}[section]
\newtheorem{proposition}[theorem]{Proposition}
\newtheorem{lemma}[theorem]{Lemma}
\newtheorem{corollary}[theorem]{Corollary}
\newtheorem{conjecture}[theorem]{Conjecture}
\theoremstyle{definition}
\newtheorem{definition}[theorem]{Definition}
\newtheorem{remark}[theorem]{Remark}

\AddToHook{env/proposition/begin}{\zcsetup{countertype={theorem=proposition}}}
\AddToHook{env/lemma/begin}{\zcsetup{countertype={theorem=lemma}}}
\AddToHook{env/corollary/begin}{\zcsetup{countertype={theorem=corollary}}}
\AddToHook{env/conjecture/begin}{\zcsetup{countertype={theorem=conjecture}}}
\AddToHook{env/definition/begin}{\zcsetup{countertype={theorem=definition}}}
\AddToHook{env/remark/begin}{\zcsetup{countertype={theorem=remark}}}
\AddToHook{env/hypothesis/begin}{\zcsetup{countertype={theorem=hypothesis}}}
\zcRefTypeSetup{conjecture}{Name-sg=Conjecture,name-sg=conjecture,
  Name-pl=Conjectures,name-pl=conjectures}
\zcRefTypeSetup{hypothesis}{Name-sg=Hypothesis,name-sg=hypothesis,
  Name-pl=Hypotheses,name-pl=hypotheses}
\zcRefTypeSetup{item}{Name-sg=part,name-sg=part,Name-pl=parts,name-pl=parts,
  refbounds={(,,,)}}

\newcommand{\Z}{\mathbb{Z}}      
\newcommand{\R}{\mathbb{R}}      
\newcommand{\C}{\mathbb{C}}      
\newcommand{\A}{\mathbb{A}}      

\DeclareMathOperator{\Sp}{Sp}
\DeclareMathOperator{\Mp}{Mp}
\DeclareMathOperator{\SO}{SO}
\DeclareMathOperator{\Or}{O}     
\DeclareMathOperator{\GL}{GL}

\DeclareMathOperator{\Sym}{Sym}       
\DeclareMathOperator{\SymMat}{Sym}    
\DeclareMathOperator{\Gal}{Gal}        
\DeclareMathOperator{\std}{std}        
\DeclareMathOperator{\Ad}{Ad}         
\DeclareMathOperator{\diag}{diag}
\DeclareMathOperator{\vol}{vol}
\DeclareMathOperator{\tr}{tr}         
\DeclareMathOperator{\Tr}{Tr}         
\DeclareMathOperator{\sn}{sn}         
\DeclareMathOperator{\Hom}{Hom}
\DeclareMathOperator{\Ind}{Ind}
\DeclareMathOperator{\Int}{Int}       

\DeclareMathOperator{\Lie}{Lie}
\DeclareMathOperator{\Mat}{Mat}
\DeclareMathOperator{\hgt}{ht}        

\newcommand{\cO}{\mathcal O}          
\newcommand{\fp}{\mathfrak p}         
\newcommand{\ind}{\mathbf 1}          
\newcommand{\st}{\mathrm{st}}         
\newcommand{\Tempind}{\operatorname{Temp}_{\mathrm{ind}}} 
\newcommand{\ab}{\mathrm{ab}}         
\newcommand{\stint}{\int^{\st}}
\newcommand{\whit}{\mathcal W}

\newcommand{\rgl}{regular}            

\newcommand{\rglty}{regularity}       
\newcommand{\sgen}{strongly generic}  

\newcommand{\dgood}{good}             

\newcommand{\pgood}{good}             

\numberwithin{equation}{section}
\allowdisplaybreaks[1]
\usepackage{longtable}
\newcommand{\Ga}{\mathbf{G}_a}         
\DeclareMathOperator{\GSp}{GSp}        
\DeclareMathOperator{\disc}{disc}      
\DeclareMathOperator{\Irr}{Irr}        
\DeclareMathOperator{\gr}{gr}          
\DeclareMathOperator{\End}{End}
\newcommand{\flag}{\mathcal L}         
\newcommand{\wdat}{\mathfrak w}        
\newcommand{\refl}[1]{r_{#1}}          
\newcommand{\cusp}{\mathrm{cusp}}
\newcommand{\Acusp}{\mathcal A_{\cusp}}   
\newcommand{\Lcusp}{L^2_{\cusp}}          
\DeclareMathOperator{\Cusp}{Cusp}      
\newcommand{\pet}[2]{(#1,#2)_G}       
\newcommand{\wfn}[2]{W^{#1}_{#2}}      
\newcommand{\Iloc}[1][v]{I_{#1}}       
\newcommand{\full}{complete}           
\newcommand{\Full}{Complete}
\newcommand{\adj}{\mathrm{ad}}          
\newcommand{\rs}{\mathtt{s}}           
\newcommand{\nd}{nondegenerate}        
\newcommand{\adapted}{adapted}         
\newcommand{\alg}[1]{\mathbf{#1}}
\newcommand{\psiR}[1][]{\psi_{R\if\relax\detokenize{#1}\relax\else,#1\fi}}
\newcommand{\sm}[4]{\left(\begin{smallmatrix}#1&#2\\#3&#4\end{smallmatrix}\right)} 
\newcommand{\Esym}{E}
\newcommand{\sgp}{\alg{\Esym}}
\newcommand{\Bsym}{B}
\newcommand{\Bgp}{\alg{\Bsym}}
\newcommand{\Zsh}{Z_v^{\mathrm{Sh}}}  
\newcommand{\cc}[1]{\overline{#1}}    
\newcommand{\adl}[1]{#1_{\A}}
\newcommand{\bSp}{\mathop{\mathbf{Sp}}\nolimits}
\newcommand{\bOr}{\mathop{\mathbf{O}}\nolimits}
\newcommand{\bSO}{\mathop{\mathbf{SO}}\nolimits}
\newcommand{\bGL}{\mathop{\mathbf{GL}}\nolimits}
\newcommand{\bGSp}{\mathop{\mathbf{GSp}}\nolimits}
\newcommand{\bGO}{\mathop{\mathbf{GO}}\nolimits}
\newcommand{\bmu}{\boldsymbol{\mu}}
\newcommand{\qf}{q}                    
\newcommand{\bil}[2]{(#1,#2)_V}       
\newcommand{\sform}[2]{\langle #1,#2\rangle_W} 
\newcommand{\Wb}{\mathbb W}            
\newcommand{\Wbp}{\Wb^+}               
\newcommand{\Wbm}{\Wb^-}               
\newcommand{\sfW}[2]{\langle #1,#2\rangle_{\Wb}} 
\newcommand{\Heis}{\mathrm H}          
\newcommand{\Jac}{\mathrm J}           
\newcommand{\Sch}{\mathcal S}          
\newcommand{\Wop}{\mathbf r}           
\newcommand{\raox}{\mathsf x}          
\newcommand{\wS}{\mathsf w}            
\DeclareMathOperator{\pr}{pr}          
\newcommand{\Nd}{{2\rk}}                    
\newcommand{\Wsh}{W^\sharp}            
\newcommand{\sfsh}[2]{\langle #1,#2\rangle_{\Wsh}} 
\newcommand{\Amb}{\mathbb V}           
\newcommand{\Ambp}{\Amb^+}             
\newcommand{\Ambm}{\Amb^-}             
\newcommand{\Gsh}{G^\sharp}            
\newcommand{\cG}{\mathcal G}           
\newcommand{\Wmod}[2]{\mathscr W(#1,#2)} 
\newcommand{\Mint}{\mathcal M}         
\newcommand{\Tset}{\mathcal T}         
\newcommand{\regd}{\mathrm{reg}}       
\newcommand{\otype}{of orthogonal type}

\newcommand{\stsec}{standard}          
\newcommand{\SStsec}{Standard}
\newcommand{\Xfl}{\mathcal X}          
\newcommand{\Dmap}{\mathcal D}         
\newcommand{\ldes}{\wl_{\mathcal D}}  
\newcommand{\wo}{{\mathsf w_\circ}}    
\newcommand{\Aint}{\mathscr A}         
\newcommand{\Kc}{\mathcal K}           
\newcommand{\Kch}{\Psi}                
\newcommand{\Xch}{\Xi}                 
\DeclareMathOperator{\sd}{sd}          
\newcommand{\gS}{\mathsf S}            
\newcommand{\fnil}{\mathsf f}          
\newcommand{\ynil}{\mathsf y}          
\DeclareMathOperator{\ad}{ad}          
\newcommand{\Dil}{\mathsf D}           
\newcommand{\Tsp}{\mathsf T}           
\DeclareMathOperator{\ord}{ord}        
\newcommand{\ZshL}{Z^{\mathrm{Sh}}}    
\newcommand{\Bt}{B_\tau}               
\newcommand{\ordw}{order}              
\newcommand{\rk}{{\mathsf{n}}}         
\newcommand{\rkp}{{\mathsf{n}'}}       
\newcommand{\rkh}{{\hat{\mathsf{n}}}}  
\newcommand{\dualG}{\widehat G}        
\newcommand{\lf}{{\Bbbk}}              
\newcommand{\hdim}{{\mathsf{m}}}       
\newcommand{\antid}[1]{w_{#1}}         
\newcommand{\wlm}{w_{\mathrm{LM}}}     
\newcommand{\dlm}{d_{\mathrm{LM}}}     
\newcommand{\wl}{\ell}                 
\newcommand{\nsum}{k}                  
\newcommand{\cusprep}{cuspidal automorphic representation}
\newcommand{\cuspreps}{cuspidal automorphic representations}

\newcommand{\invt}[1]{#1^{*}}          
\newcommand{\lev}{\ell}                
\newcommand{\lgrs}{\ell}               
\DeclarePairedDelimiter{\abs}{\lvert}{\rvert} 
\newcommand{\meas}[1]{\lvert#1\rvert}  
\newcommand{\hilb}[2]{(#1,#2)}         
\newcommand{\sqF}{\sqrt{F^\times}}       
\newcommand{\restr}[2]{#1\big|_{#2}}   
\newcommand{\psiNw}[1]{\psi_N^{#1}}    
\newcommand{\psiRw}[1]{\psi_R^{#1}}    
\newcommand{\ddatum}{orthogonal isobaric sum}    
\newcommand{\ddata}{orthogonal isobaric sums}
\newcommand{\Ddata}{Orthogonal isobaric sums}
\newcommand{\Gset}{\Phi}               
\newcommand{\liftOS}{lift from $\Or$ to $\Sp$}
\newcommand{\liftSO}{lift from $\Sp$ to $\Or$}
\hypersetup{
 pdftitle={Whittaker coefficients of cuspidal representations of symplectic and even orthogonal groups},
 pdfauthor={Erez Lapid, Zhengyu Mao, Kazuki Morimoto},
 pdfsubject={Whittaker periods for symplectic and even orthogonal groups},
 pdfkeywords={Whittaker periods, Lapid-Mao conjecture, automorphic descent, theta correspondence, symplectic groups, orthogonal groups, Howe vectors, Plancherel measure}
}
\title{Whittaker coefficients of cuspidal representations\\[3pt]
of symplectic and even orthogonal groups}
\author{Erez Lapid \and Zhengyu Mao \and Kazuki Morimoto}

\date{}

\begin{document}
\maketitle

\begin{abstract}
We establish Whittaker period formulas for \sgen{} \cuspreps{} of
symplectic groups and quasi-split even orthogonal groups over number
fields, assuming temperedness at every archimedean place. In the
orthogonal case, our main result is formulated for the full orthogonal
group and allows arbitrary automorphic extensions of the generic
character to its reflection stabilizer. We deduce the corresponding
formula for the special orthogonal group as a corollary. Together with
the symplectic result, this proves the Lapid--Mao conjectures for
symplectic and quasi-split even special orthogonal groups under the
stated temperedness assumption. The formulas relate Whittaker
coefficients to the Petersson pairing, the adjoint $L$-value, and
canonical local Whittaker forms, with the predicted finite factors.
The proof combines symplectic automorphic descent with theta
correspondence to reduce the global statement to the determination of
local constants. At nonarchimedean places, including those of residue
characteristic two, these constants are computed using explicit Howe
test vectors and root exchange. At archimedean places, an argument using
Plancherel density extends the formal-degree method from discrete series
to tempered representations.
\end{abstract}

\begingroup
\par
\endgroup
\clearpage

\setcounter{tocdepth}{1}
\tableofcontents
\clearpage

\section{Introduction}\label{sec:introduction}

The Whittaker coefficient is a basic invariant of a generic \cusprep{}.
Local uniqueness determines its factorization
up to a scalar, but does not determine its normalization relative to the
Petersson pairing. The conjectures of Lapid and Mao~\cite{MR3267120} express this
normalization in terms of an adjoint $L$-value, canonical local Whittaker
forms, and a finite factor attached to the standard transfer. In this paper
we prove the Whittaker formula for symplectic groups and quasi-split even
orthogonal groups, assuming temperedness at the archimedean places. We
formulate the orthogonal result for the full orthogonal group, and deduce
from it the formula for the special orthogonal group.

\subsection{Main results}\label{sub:in-results}

Let $F$ be a number field, let $\A$ be its ring of adeles, and fix a
nontrivial character $\psi$ of $F\backslash\A$. We consider
\[
 \alg G=\bSp(W),\quad \dim W=2\rk,\quad \rk\ge1,
 \qquad\text{or}\qquad
 \alg G=\bOr(V),\quad \dim V=2\rk,\quad \rk\ge2,
\]
where $W$ is a symplectic space over $F$ and $V$ is a nondegenerate
quadratic space over $F$ of
Witt index at least $\rk-1$. Thus $\bSO(V)$ is quasi-split. For an
algebraic group $\alg X$ over $F$ we write
$[\alg X]=\alg X(F)\backslash\alg X(\A)$. Fix a maximal unipotent subgroup
$\alg N$ of
the identity component of $\alg G$ and a generic character
$\psi_N$ of $\alg N(\A)$ that is trivial on $\alg N(F)$.

For $\alg G=\bSp(W)$, put $\alg R=\alg N$ and $\psiR=\psi_N$. For
$\alg G=\bOr(V)$,
choose a reflection $\rs\in\Or(V)$ that normalizes $\alg N$ and preserves
$\psi_N$, put $\alg R=\alg N\rtimes\{1,\rs\}$, and let $\psiR$ be the
character $ue\mapsto\psi_N(u)$ of $\alg R(\A)$, where $u\in\alg N(\A)$
and $e$ is an adelic point of the finite group $\{1,\rs\}$. The determinant
identifies $\alg R/\alg N$ with $\bmu_2$. The group $\alg R$ and the
character $\psiR$ do not depend on the choice of
the reflection $\rs$ (\zcref{sub:nt-whittaker}).

For a cusp form $f$ on $[\alg G]$, define
\begin{equation}\label{eq:in-period}
 \whit^{\psiR}(f)=\int_{[\alg R]}f(r)\,\psiR(r)^{-1}\,dr,
\end{equation}
where $[\alg R]$ has volume one. We work in the $\psiR$-generic cuspidal
spectrum: the orthogonal complement of the cusp forms $f$ whose
Whittaker functions $g\mapsto\whit^{\psiR}(f(\,\cdot\,g))$ vanish
identically. An irreducible
automorphic subrepresentation of this space is called \emph{strongly
$\psiR$-generic}. This specifies the automorphic realization when
multiplicity in the cuspidal spectrum is an issue.

Let $\pi$ be such a representation. By the generic transfer of
Cogdell--Kim--Piatetski-Shapiro--Shahidi~\cite{MR2075885} (see
\zcref{prop:wc-transfer}), its standard transfer is an isobaric sum
\[
 \Pi=\Pi_1\boxplus\cdots\boxplus\Pi_\nsum
\]
of pairwise inequivalent unitary \cuspreps{}
$\Pi_i$ of general linear groups, each \otype{}:
its symmetric-square $L$-function has a pole at $1$
(\zcref{prop:wc-transfer}). The degree
of $\Pi$ is $2\rk+1$ in the symplectic case and $2\rk$ in the
orthogonal case. Write $\nsum=\nsum(\pi)$, and let $\chi_V$ be the quadratic
Hecke character attached to the discriminant of $V$.

The Petersson pairing $\pet\cdot\cdot$ uses the invariant
probability measure on $[\alg G]$. Fix restricted tensor product
realizations of $\pi$ and of its contragredient $\cc\pi$,
which is realized by the complex conjugate cusp forms,
with base vectors $e_v,e_v^\vee$ at almost all places,
and invariant local pairings satisfying
\[
 \pet{f}{f^\vee}=\prod_v\langle f_v,f_v^\vee\rangle_v,
 \qquad
 \langle e_v,e_v^\vee\rangle_v=1
 \quad\text{for almost all }v.
\]
The base vectors are spherical at the unramified places. Let
$\Iloc$ denote the local Whittaker form constructed from these
pairings and the measures of \zcref{sub:wc-local}. At a nonarchimedean
place it is
\begin{equation}\label{eq:in-local}
 \Iloc(x,y)=
 \stint_{\alg R(F_v)}
       \langle\pi_v(r)x,y\rangle_v\,\psiR[v](r)^{-1}\,dr.
\end{equation}
The stable integral is the common value of the integrals over
sufficiently large compact open subgroups. At an archimedean place
we use the Whittaker form defined by Jacquet integrals in
\cite[\S2.5]{MR3267120}, as in \zcref{sub:wc-local}; in the orthogonal
case we
then average over $\alg R(F_v)/\alg N(F_v)$. In particular, in the
orthogonal case, if $I_v^\circ$ is the form on the
restriction of $\pi_v$ to $\SO(V_v)$, then
\[
 \Iloc(x,y)=
 \tfrac12\bigl(I_v^\circ(x,y)
       +I_v^\circ(\pi_v(\rs)x,y)\bigr).
\]
This identity also holds at the finite places. The measures on
$\alg N(F_v)$
come from a fixed rational differential form of top degree and the
self-dual
measures for $\psi_v$; the quotient $\alg R(F_v)/\alg N(F_v)$ has mass one.

For a sufficiently large finite set $S$ of places, put
\begin{equation}\label{eq:in-delta}
 \Delta_G^S(1)=
 \begin{cases}
  \displaystyle\prod_{j=1}^{\rk}\zeta_F^S(2j)
       &\text{if }\alg G=\bSp(W),\\[6pt]
  \displaystyle L^S(\rk,\chi_V)\prod_{j=1}^{\rk-1}\zeta_F^S(2j)
       &\text{if }\alg G=\bOr(V).
 \end{cases}
\end{equation}
The superscript $S$ means that the Euler factors at the places of $S$ are
omitted.
The partial adjoint $L$-function is
$L^S(s,\pi,\Ad)=L^S(s,\Pi,\wedge^2)$; it is holomorphic and nonzero
at $s=1$.

\begin{theorem}[The global Whittaker formula]\label{thm:in-main}
Let $\pi$ be a strongly $\psiR$-generic \cusprep{} of $\alg G(\A)$, with
standard transfer $\Pi$ and $\nsum=\nsum(\pi)$, and assume that $\pi_v$ is tempered for every archimedean place $v$.
Let $S$ contain the archimedean places, the places above $2$, and
all places where the local data are not unramified with the
normalizations just specified, as in \zcref{sub:wc-statement}. For pure
tensors
$f=\bigotimes_v f_v\in V_\pi$ and
$f^\vee=\bigotimes_v f_v^\vee\in V_{\cc\pi}$, with
$f_v=e_v$ and $f_v^\vee=e_v^\vee$ outside $S$,
\begin{equation}\label{eq:in-main}
 \whit^{\psiR}(f)\,\whit^{\psiR^{-1}}(f^\vee)
 =
 a_G(\Pi)\,\frac{\Delta_G^S(1)}{L^S(1,\pi,\Ad)}
       \prod_{v\in S}\Iloc(f_v,f_v^\vee),
\end{equation}
where $a_G(\Pi)=2^{1-\nsum}$ if $\alg G=\bSp(W)$, and
$a_G(\Pi)=2^{2-\nsum}$ if $\alg G=\bOr(V)$.
\end{theorem}

This is \zcref{thm:gw-main}.
There is no temperedness assumption at the finite places, including
those above $2$. At an unramified place outside $S$ the local
form has the value $\Delta_{G,v}(1)/L(1,\pi_v,\Ad)$ on
$(e_v,e_v^\vee)$, so that the formula does not change when $S$ is
enlarged.

In the orthogonal case, every character of $\alg R(\A)$ that extends
$\psi_N$ and is trivial on $\alg R(F)$ is of the form
$\psiR\cdot(\rho\circ\det)$ for a character $\rho$ of $[\bmu_2]$. The
formula for the coefficient with respect to such a character follows from
\zcref{thm:in-main} by replacing $\pi$ by
$\pi\otimes(\rho\circ\det)$. This twist preserves the standard
transfer, the adjoint $L$-function, and the Petersson pairing
(\zcref{rem:wc-twist}).

\zcref{cor:gw-SO} gives the corresponding formula for the connected
group $\bSO(V)$. For a strongly $\psi_N$-generic \cusprep{} $\sigma$ of
$\SO(V_\A)$, tempered at
the archimedean places, the same formula, with the ordinary
Whittaker coefficient with respect to $\psi_N$ and the local forms on
$\SO(V_v)$, holds with the finite factor
\[
 2^{2-\nsum}\quad\text{if }\sigma^\rs=\sigma,\qquad
 2^{1-\nsum}\quad\text{otherwise.}
\]
Here $\nsum$ is the number of summands of the standard transfer of
$\sigma$, and $\sigma^\rs$ is the space of the functions
$\phi\circ\Int(\rs)$, $\phi\in\sigma$. These are the factors prescribed
in \cite[Conjecture~1.2]{MR3267120}. Thus the symplectic and special
orthogonal results prove the corresponding conjectures of Lapid
and Mao under the assumption of archimedean temperedness, while
the orthogonal case of \zcref{thm:in-main} gives their formulation for
the full orthogonal group. The deduction of the special orthogonal formula
uses, in one case, multiplicity one in the discrete spectrum of the full
orthogonal group, a consequence of Arthur's multiplicity formula as
established by Chen and Zou~\cite{MR4956977}; this is the only use of
Arthur's multiplicity formula in the paper.

\subsection{Method of proof}\label{sub:in-method}

Our starting point is the descent method of
Ginzburg--Rallis--Soudry~\cite{MR2848523}, as used by Lapid and
Mao in the metaplectic case~\cite{MR3619910,MR3649366}. The descent supplies
an automorphic realization in which the Whittaker coefficient and
the Petersson pairing can both be unfolded. Their comparison reduces
the global formula to the determination of constants in local
identities. Three additional ideas are needed for the groups
considered here.

\paragraph{Theta correspondence and the global reduction.}
The symplectic descents relevant to our calculation are the
representations whose standard transfer contains a character
summand. If
$\Pi=\tau\boxplus\chi$, where $\chi$ is such a summand, then
$\tau$ has degree $2\rk$, has central character $\chi$, and does
not contain $\chi$ as a summand. We call such $\tau$ \emph{\rgl{}}
(\zcref{def:si-typeII}). Its Fourier--Jacobi descent, formed from
residues of Siegel
Eisenstein series on a metaplectic group of twice the rank, is
the required representation of $\Sp(W_\A)$; we call it a \rgl{}
symplectic descent.

The first new ingredient is a comparison of the Whittaker formulas
under the theta correspondence that reduces all the representations in
\zcref{thm:in-main} to these \rgl{} symplectic descents. In the
orthogonal case, a suitable spinor-norm twist makes the equal-rank
theta lift to $\Sp_{2\rk}$ a \rgl{} symplectic descent. After proving this
orthogonal case, the remaining symplectic representations are
handled by their theta lifts from $\Sp_{2\rk}$ to
$\Or_{2\rk+2}$. The local comparison of Whittaker forms and the
global Rallis inner product formula keep track of the constants
in these passages. In particular, the powers of $2$ in
\eqref{eq:in-main} are part of the comparison.
The archimedean temperedness assumption is preserved throughout
these reductions.

For a \rgl{} symplectic descent, unfolding leaves local constants $c_v$,
and the global formula is equivalent to
$\prod_v c_v=1$ (\zcref{thm:dp-reduction}). With compatible measures
(\zcref{def:dp-forms}) and the lift of the Weyl element fixed in
\zcref{sub:si-coordinates}, the local identity (\zcref{thm:dp-local}) is
\begin{equation}\label{eq:in-constant}
 c_v=
 \hilb{-1}{-1}_v^{\lfloor \rk/2\rfloor}\,
 \chi_v\bigl((-1)^\rk/2\bigr)\,
 \omega_{\pi_v}(-1_W).
\end{equation}
Here $\hilb{\cdot}{\cdot}_v$ is the quadratic Hilbert symbol,
$\chi=\omega_\tau$, and $\omega_{\pi_v}$ is the central character
of the local descent. Hilbert reciprocity and the product formulas
for the automorphic characters make the product of the right-hand
side equal to one.

\paragraph{Howe test vectors at nonarchimedean places.}
The second new ingredient is an explicit choice of test data for
the local identity. The nonarchimedean metaplectic proof
in~\cite{MR3649366} uses model transitions. Here we start with a Howe
vector in the Whittaker model of the inducing representation of
$\GL_{2\rk}(F_v)$: a vector with prescribed transformation under a
sufficiently deep congruence subgroup. It determines an explicit
section of the induced representation, for which we compute both
the local Shimura integral and the value at the identity of the
descended Whittaker function. Root exchange, carried out by Fourier
inversion, reduces the latter calculation to an integral in the
lower triangular part of the opposite Siegel radical. The
one-dimensionality of the corresponding sufficiently deep character
space then identifies the local Whittaker form and determines
$c_v$.

This calculation also covers residue characteristic two. In that
case, the congruence character and the lifts to the metaplectic
group require a separate treatment; the remaining scalar is
computed by a central-translation identity in the Weil
representation and an explicit Gauss sum. A transport argument
under similitudes removes the initial assumption that the additive
character has \ordw{} zero. The resulting local identity holds for
all the nonarchimedean descent data needed in the global argument.

\paragraph{Plancherel density at archimedean places.}
For real metaplectic groups, the local identity in the
square-integrable case can be recovered from the formal-degree
formula; see Ichino--Lapid--Mao~\cite[Appendix~B]{MR3649356}.
The third new ingredient is to extend this argument to tempered
representations by using Plancherel density. The relevant spectral
measure is described by Harish-Chandra's Plancherel
formula~\cite{MR0439994}, together with the formal degrees of the
discrete inducing representations in terms of adjoint gamma
factors~\cite{MR2350057}.

We first establish the functional equation of the local Shimura
integral with our normalization of the intertwining operator.
We then integrate it against a Whittaker wave packet and compute
the residue of the resulting spectral kernel at the descent
parameter. This isolates the same local constant $c_v$.
The calculation includes repeated summands of the parameter and
reducibility points in tempered induction; uniform estimates
justify the limiting operation. It gives the identity over both
$\R$ and $\C$. Thus the archimedean argument
uses the spectral density on the tempered dual, with the
formal degree as its discrete-series specialization.

A different approach to Whittaker-period formulas is provided by
the relative trace formula. For tempered \cuspreps{}
of odd unitary groups, the corresponding formula follows from the
Bessel-period theorem of Beuzart-Plessis and
Chaudouard~\cite[Theorem~1.3.6.1 and Remark~1.3.6.2(3)]{MR4904352},
proved by comparing the Jacquet--Rallis relative trace formulas.
One expects a relative trace formula approach to also establish the
analogous identities for orthogonal and symplectic groups.

\subsection{Structure of the paper}\label{sub:in-structure}

The paper is divided into four parts. \zcref{part:prelim}
(\zcref{sec:notation,sec:global,sec:gw}) fixes the global and local
conventions, including
Whittaker data for the full even orthogonal group, Haar measures, and
local Whittaker forms. It recalls
the standard transfer, formulates the Whittaker conjecture, states
the main theorem, and deduces the corresponding formula for
special orthogonal groups.

\zcref{part:descent} (\zcref{sec:mp,sec:si,sec:ds,sec:uf,sec:dp})
develops the symplectic descent used
in the proof. After reviewing metaplectic groups and the Weil
representation, we construct the relevant Siegel Eisenstein
series and their Fourier--Jacobi descents. We unfold the
Whittaker coefficient and the Petersson pairing, identify the
cuspidal descent and its standard transfer, and define the
local descent pairings and constants.

\zcref{part:reduction} (\zcref{sec:rd,sec:th,sec:tl,sec:pf}) reduces the
global theorem to the
local identity. \zcref{sec:rd} defines the local constant over a local
field, states the local identity, and deduces the Whittaker formula for
the \rgl{} symplectic descents. \zcref{sec:th} studies the global
theta lifts, establishes their strong genericity, and identifies the
equal-rank \liftOS{} as a \rgl{} symplectic descent. \zcref{sec:tl} proves
the
local comparisons of Whittaker forms needed in the argument,
treating the \liftOS{} and the \liftSO{} at the finite places and both
lifts
at the archimedean places. \zcref{sec:pf} compares the global period
ratios and assembles the proof of the main theorem.

\zcref{part:local} (\zcref{sec:ch,sec:od,sec:dy,sec:ar}) proves the local
identity. \zcref{sec:ch} proves that the local constant does not depend on
the additive character
over a nonarchimedean field, reducing the calculation at the finite places
to a character of \ordw{} zero. \zcref{sec:od,sec:dy} treat odd residue
characteristic and residue
characteristic two, respectively. In each case, the explicit
Howe vector and induced section lead to the computation of the
Shimura integral and the descent value, followed by the comparison
with the local Whittaker form. \zcref{sec:ar} treats tempered data
over $\R$ and $\C$ by the functional equation,
the Plancherel-residue calculation, and Whittaker wave packets.

\subsection*{AI disclosure} We used AI tools, including Claude (Anthropic) and Codex (OpenAI), to
help develop and check arguments, locate references, and draft and revise the manuscript. The authors take full responsibility for its contents.

The work was supported in part by a grant of access to OpenAI models through the ChatGPT for Academic Researchers Program.

\part{Preliminaries and the main result}\label{part:prelim}

\section{Notation and preliminaries}\label{sec:notation}

This section fixes the conventions that are in force throughout the
paper. We begin with fields, additive characters and Haar measures
(\zcref{sub:nt-fields,sub:nt-groups}) and with representations and cusp
forms (\zcref{sub:nt-reps}). We then introduce the two families of groups
studied in this paper (\zcref{sub:nt-classical}) and the Whittaker data on
them (\zcref{sub:nt-whittaker}). Coordinates are introduced in \zcref{sub:nt-coordinates}.

\subsection{Fields, characters and absolute values}\label{sub:nt-fields}

We work in two settings. In the \emph{local setting} $\lf$ is a local
field of characteristic zero and $\psi$ is a nontrivial character of
$\lf$. In the \emph{global setting} $F$ is a number field with ring of adeles $\A$ and $\psi$ is a non-trivial
character of $\A$ trivial on $F$.

\paragraph{Local fields.}
We write $\abs{a}_\lf$ for the normalized absolute value of $a\in\lf$. Thus $\abs{\cdot}_\R$ is the usual absolute value and $\abs{z}_\C=z\bar z$. We write $\hilb{\cdot}{\cdot}_\lf$ for
the quadratic Hilbert symbol of $\lf$.

For $a\in \lf^\times$ we write
$\psi_a$ for the character $x\mapsto\psi(ax)$. The
\emph{self-dual} Haar measure $d_\psi x$ on $\lf$ is the unique Haar
measure for which the Fourier transform
\[
 \widehat\phi(y)=\int_\lf\phi(x)\psi(xy)\,d_\psi x
\]
satisfies $\skew{3}\widehat{\widehat\phi}(x)=\phi(-x)$ for every Schwartz
function $\phi$ on $\lf$. For $a\in \lf^\times$ we have
\begin{equation}\label{eq:nt-selfdual-scaling}
 d_{\psi_a}x=\abs{a}_\lf^{1/2}\,d_\psi x .
\end{equation}

Suppose that $\lf$ is nonarchimedean, with ring of integers $\cO_\lf$,
maximal ideal $\fp_\lf$ and residue field of cardinality $q_\lf$. Following
Weil, the \emph{order} $\ord(\psi)$ of $\psi$ is the largest integer $d$ such that $\psi$ is
trivial on $\fp_\lf^{-d}$. Thus $\psi$ has \ordw{} zero if and only if
$\psi$ is trivial on $\cO_\lf$ and not on $\fp_\lf^{-1}$; in this case
$\cO_\lf$ has volume one for $d_\psi x$. We put
\[
 \zeta_\lf(s)=(1-q_\lf^{-s})^{-1},\qquad
 L(s,\chi)=(1-\chi(\varpi)q_\lf^{-s})^{-1}
\]
for a character $\chi$ of $\lf^\times$ that is trivial on $\cO_\lf^\times$, where $\varpi$ is a generator of $\fp_\lf$.

\paragraph{Number fields.}
For a place $v$ of $F$ we write $F_v$ for the completion of $F$ at $v$,
$\abs{\cdot}_v$ for $\abs{\cdot}_{F_v}$ and $\hilb{\cdot}{\cdot}_v$ for the Hilbert
symbol of $F_v$. If $v$ is finite, we write $\cO_v$, $\fp_v$ and $q_v$
for $\cO_{F_v}$, $\fp_{F_v}$ and $q_{F_v}$. The product formula reads
$\prod_v\abs{a}_v=1$ for $a\in F^\times$. We write $\sqF$ for the set of
elements $c$ of an algebraic closure of $F$ with $c^2\in F^\times$, and
for $c\in\sqF$ we put $\abs{c}_v=\abs{c^2}_v^{1/2}$, so that
$\prod_v\abs{c}_v=1$. For a finite set $S$ of places that
contains the archimedean ones we put
\[
 \zeta_F^S(s)=\prod_{v\notin S}\zeta_{F_v}(s),\qquad
 L^S(s,\chi)=\prod_{v\notin S}L(s,\chi_v)
\]
for a character $\chi$ of $F^\times\backslash\A^\times$ that is unramified
outside $S$; the products converge for $\operatorname{Re}s>1$ and
continue meromorphically to $\C$.

The character $\psi$ is a product $\psi=\prod_v\psi_v$ of
nontrivial characters $\psi_v$ of $F_v$, and $\psi_v$ has \ordw{} zero for
almost all $v$. For
$a\in F^\times$ we write $\psi_a$ for the character $x\mapsto\psi(ax)$ of
$\A$. The product over all $v$ of the measures $d_{\psi_v}x$ is a Haar
measure on $\A$. This measure does not depend on the choice of $\psi$, and the volume of $F\backslash\A$ is one.

For $a\in F^\times$ we write $\chi_a$ for the character of
$F^\times\backslash\A^\times$ that corresponds by class field theory to
the extension $F(\sqrt a)/F$. The character $\chi_a$ is trivial if $a$ is
a square, and quadratic otherwise. Its components are
$\chi_{a,v}(x)=\hilb{a}{x}_v$.

\subsection{Algebraic groups and Haar measures}\label{sub:nt-groups}

\paragraph{Notation for algebraic groups.}
All algebraic groups are linear, and all algebraic groups over $F$ are
denoted by boldface symbols. This includes the groups with a standard
name, such as $\bGL_\rkp$, $\bSp(W)$, $\bOr(V)$, $\bSO(V)$, $\bmu_2$ and the
additive group $\Ga$. Groups of points are
denoted by plain symbols. For an algebraic group $\alg X$ over $F$ we write
\[
     X=\alg X(F),\qquad X_v=\alg X(F_v),\qquad
     \adl X=\alg X(\A),\qquad
     [\alg X]=X\backslash \adl X.
\]
For the identity component $\alg X^\circ$ we write $X^\circ$,
$X^\circ_v$ and $\adl{X^\circ}$ accordingly. For a vector space $Y$ over
$F$ we put $Y_v=Y\otimes_FF_v$ and $Y_\A=Y\otimes_F\A$, and for a group
attached to $Y$ the points are those of the group attached to $Y_v$ or
$Y_\A$:
\[
 \Sp(W)=\bSp(W)(F),\qquad \Or(V_v)=\bOr(V)(F_v),\qquad
 \SO(V_\A)=\bSO(V)(\A).
\]
Similarly, $\GL_{\rkp,v}=\bGL_\rkp(F_v)$, $\mu_{2,\A}=\bmu_2(\A)$ and
$[\bmu_2]=\mu_2\backslash\mu_{2,\A}$.

In the local setting we will write $X=\alg X(\lf)$.

\paragraph{Measures defined by differential forms.}
In the local setting, let $\alg X$ be a connected algebraic group of
dimension $d$ over $\lf$, and let $\omega$ be a nonzero left-invariant
differential form of degree $d$ on $\alg X$, defined over $\lf$. As in
Weil \cite[\S2.2.1]{MR670072}, with the self-dual measure $d_\psi x$ on
$\lf$ in place of Weil's normalization of the Haar measure of $\lf$, the
form $\omega$ defines a left Haar measure on $X$, which we denote by
$\meas{\omega}_{\psi}$. By \eqref{eq:nt-selfdual-scaling},
\begin{equation}\label{eq:nt-form-scaling}
 \meas{c\,\omega}_{\psi}=\abs{c}_\lf\,\meas{\omega}_{\psi},\qquad
 \meas{\omega}_{\psi_a}=\abs{a}_\lf^{d/2}\,\meas{\omega}_{\psi}
 \qquad(a,c\in \lf^\times).
\end{equation}
If $\alg X$ is unipotent and defined over $F$, and $\omega$ is defined
over $F$, the product over all $v$ of the measures $\meas{\omega}_{\psi_v}$
is a Haar measure on $\adl X$, the \emph{Tamagawa measure}. It depends neither on $\omega$ nor on $\psi$, and gives $[\alg X]$ the volume one.

\paragraph{Conventions for Haar measures.}
The following conventions apply unless a section fixes its measures
otherwise. When an invariant differential form $\omega$ is named for a
local group $X_v$, the group carries the measure $\meas{\omega}_{\psi_v}$.
A compact group, local or adelic, such as $\mu_{2,v}$, $\mu_{2,\A}$ or a
maximal compact subgroup of $G_v$, for which no form is named carries the
Haar measure of total mass one. A compact open subgroup $K_v$ of a group
$X_v$ that already carries a Haar measure occurs in two ways. When an
integral over $X_v$ is restricted to $K_v$, or when we speak of the volume
of $K_v$, the measure is the restriction of the measure of $X_v$. When we
average over $K_v$, for instance in a projector onto $K_v$-fixed vectors,
the measure is the probability measure on $K_v$. If $\alg X$ is unipotent,
$\adl X$ carries the Tamagawa measure. A quotient $[\alg X]$ of finite
invariant volume carries the invariant measure of total mass one; if
$\alg X$ is unipotent, this is the quotient of the Tamagawa measure by the
counting measure on $X$.

Quotient measures are defined as usual. If $\mathcal Y$ is a closed
subgroup of a locally compact group $\mathcal X$, both are unimodular
and Haar measures $dx$ and $dy$ have been chosen, then
$\mathcal Y\backslash\mathcal X$ carries the \emph{quotient measure}
$d\dot x$, defined by
\[
 \int_{\mathcal X}\phi(x)\,dx
  =\int_{\mathcal Y\backslash\mathcal X}\int_{\mathcal Y}\phi(yx)\,dy\,d\dot x
       \qquad(\phi\in C_c(\mathcal X)).
\]

\subsection{Representations and cusp forms}\label{sub:nt-reps}

\paragraph{Local representations.}
In the local setting, let $\alg H$ be a reductive group over $\lf$. We do not assume
that $\alg H$ is connected. If $\lf$ is nonarchimedean, a representation of
$\alg H(\lf)$ is a smooth representation on a complex vector space. If $\lf$ is archimedean, a representation of $\alg H(\lf)$ is a smooth Fr\'echet representation of moderate growth
whose space of vectors that are finite under a maximal compact subgroup
is an admissible module of finite length. We write $\Irr \alg H(\lf)$ for the
set of equivalence classes of irreducible representations of $\alg H(\lf)$.

Let $\pi$ be a representation of $\alg H(\lf)$ on a space $V_\pi$. Its
contragredient is denoted by $\pi^\vee$, and
$\langle\cdot,\cdot\rangle$ denotes the canonical pairing on
$V_\pi\times V_{\pi^\vee}$. If $\pi$ is irreducible, every
$\alg H(\lf)$-invariant bilinear form on $V_\pi\times V_{\pi^\vee}$ is a multiple of the canonical pairing. If the center of $\alg H(\lf)$ acts on
$V_\pi$ by a character, for instance if $\pi$ is irreducible, this
character is the \emph{central character} of $\pi$, denoted by
$\omega_\pi$. The same notation is used in the global setting.

Let $\alg P$ be a parabolic subgroup of $\alg H$ with unipotent radical $\alg U$, and
Levi quotient $\alg M=\alg P/\alg U$. The modulus character of $\alg P(\lf)$ is
\[
              \delta_P(p)=\abs{\det\restr{\Ad(p)}{\Lie \alg U}}_\lf .
\]
For a representation $\sigma$ of $\alg M(\lf)$ on $V_\sigma$, regarded as a
representation of $\alg P(\lf)$, we write $\Ind_P^H\sigma$ for the normalized
induced representation. Its space consists of the smooth functions
$\phi\colon \alg H(\lf)\to V_\sigma$ such that
\[
 \phi(px)=\delta_P(p)^{1/2}\sigma(p)\phi(x)\qquad(p\in \alg P(\lf),\ x\in \alg H(\lf)),
\]
and $\alg H(\lf)$ acts on this space by right translation.

Let $\alg G$ be a reductive group over $F$. We do not assume that
$\alg G$ is connected, but we assume that the center of the identity
component $\alg G^\circ$ contains no nontrivial torus that is split over
$F$. Then $[\alg G]$ has finite invariant volume.
Cuspidal functions on $[\alg G]$ are defined by vanishing of the constant terms with respect to
the unipotent radical of every maximal parabolic subgroup of $\alg G^\circ$ defined over $F$.
The cuspidal functions form a closed invariant subspace $\Lcusp([\alg G])$ of
$L^2([\alg G])$, which is a Hilbert direct sum of irreducible
representations with finite multiplicities. We write $\Acusp(\alg G)$ for
the space of smooth vectors of $\Lcusp([\alg G])$ and call its elements
\emph{cusp forms}. They are smooth functions on $[\alg G]$.

A \emph{\cusprep{}} of $\adl G$ is an irreducible closed
$\adl G$-invariant subspace $\pi$ of $\Lcusp([\alg G])$. We write
$V_\pi=\pi\cap\Acusp(\alg G)$ for its space of cusp forms.
Any \cusprep{} $\pi$ can be written as a restricted tensor product
$\otimes_v\pi_v$ over all places (completed at the archimedean places)
with respect to nonzero vectors $e_v\in V_{\pi_v}$, given for almost all
$v$ and fixed by $\alg G(\cO_v)$ for an integral model of $\alg G$. We
fix such a factorization, including the
vectors $e_v$, which we call the \emph{base vectors}. A \emph{pure
tensor} in $V_\pi$ is an element $f=\bigotimes_vf_v$ of $V_\pi$ with
$f_v\in V_{\pi_v}$ for every $v$ and $f_v=e_v$ for almost all $v$.

In principle, two different \cuspreps{} may be equivalent.

\paragraph{The Petersson pairing and the contragredient.}
The \emph{bilinear Petersson pairing} is the bilinear form
\begin{equation}\label{eq:wc-petersson}
 \pet{f}{f'}=\int_{[\alg G]}f(g)f'(g)\,dg
\end{equation}
on $L^2([\alg G])\times L^2([\alg G])$. This pairing is symmetric and invariant
under right translation by $\adl G$. The inner product of
$L^2([\alg G])$ is $(f,f')\mapsto\pet{f}{\bar f'}$.

For a \cusprep{} $\pi$, the space of complex conjugates
\[
                 \cc\pi=\{\bar f:f\in\pi\}
\]
is again a \cusprep{}. The restriction of $\pet\cdot\cdot$ to
$V_\pi\times V_{\cc\pi}$ is a nondegenerate $\adl G$-invariant pairing, so
that $\cc\pi$ realizes the contragredient of $\pi$ in the space of cusp
forms, with local components $\pi_v^\vee$; we always use this realization
and write $\cc\pi$ rather than $\pi^\vee$.

\subsection{Symplectic and even orthogonal groups}\label{sub:nt-classical}

Fix an integer $\rk\ge1$.

\paragraph{The symplectic group.}
Let $W$ be a vector space of dimension $2\rk$ over $F$ with a
nondegenerate alternating form $\sform\cdot\cdot$. 
Its isometry group is the symplectic group $\bSp(W)$. The group $\bSp(W)$ is connected.

\paragraph{The even orthogonal group.}
Let $V$ be a vector space of dimension $2\rk$ over $F$ with a
nondegenerate quadratic form $\qf$, and let
\[
           \bil{x}{y}=\qf(x+y)-\qf(x)-\qf(y)
\]
be the associated symmetric bilinear form.
 
The isometry group of $(V,\qf)$ is the orthogonal group $\bOr(V)$. Its identity component is
the special orthogonal group $\bSO(V)$, the kernel of
$\det\colon\bOr(V)\to\bmu_2$.

The \emph{discriminant} of $V$ is the class
\[
     \disc V=(-1)^\rk\det\bigl(\bil{x_i}{x_j}\bigr)_{i,j}
           \in F^\times/F^{\times2},
\]
where $x_1,\dots,x_{2\rk}$ is any basis of $V$. We write
$\chi_V=\chi_{\disc V}$.

\begin{quote}
\emph{Standing assumption.} In the orthogonal case $\rk\ge2$, and the Witt
index of $V$ is at least $\rk-1$.
\end{quote}
Equivalently, $\dim V\ge4$ and $\bSO(V)$ is quasi-split. Under this
assumption $\bSO(V)$ is semisimple, the Witt index of $V$ is $\rk$ if $\disc V=1$, and $\rk-1$ otherwise. The case $\rk=1$ is elementary and
is not considered in this paper; see \zcref{rem:wc-binary}.

A subspace of $V$ is \emph{nondegenerate} if the restriction of $\bil\cdot\cdot$ to that subspace is nondegenerate. For a nondegenerate hyperplane
$H\subset V$, the \emph{orthogonal reflection} in $H$ is the element
$\refl H$ of $\Or(V)$ that fixes $H$ pointwise and acts by $-1$ on the line $H^\perp$. The reflection $\refl H$ is an involution of determinant $-1$, and
$h\refl Hh^{-1}=\refl{hH}$ for every similitude $h$ of $V$ (see
\zcref{sub:nt-coordinates}). The same notation is used for
nondegenerate hyperplanes of other quadratic spaces, such as the
lines in the plane $V_0$ below.

\paragraph{Common notation.}
From now on $\alg G$ denotes either $\bSp(W)$ or $\bOr(V)$. We refer to
these as the \emph{symplectic case} and the \emph{orthogonal case}. In
both cases the center of $\alg G$ is $\alg Z=\{\pm1\}$. In the
orthogonal case $\alg G$ is not connected, and $\det$ identifies
$\alg G/\alg G^\circ$ with $\bmu_2$.

\paragraph{Isotropic flags and parabolic subgroups.}
The parabolic subgroups of $\alg G$ defined over $F$ are the stabilizers $\alg P_\flag$ of isotropic flags
\[
        \flag\colon\quad 0=L_0\subsetneq L_1\subsetneq\dots\subsetneq L_r
\]
(in either $W$ or $V$) with $r\ge0$.
(See \cite[Chapitre~1, III.2(c)]{MR1041060} for the orthogonal case.)
The unipotent radical $\alg N_\flag$ of $\alg P_\flag$
consists of the elements that act trivially on $L_i/L_{i-1}$ for
$1\le i\le r$ and on $L_r^\perp/L_r$.
The subgroup $\alg P_\flag$ is \emph{proper} if $r\ge1$.

The proper parabolic subgroups of $\alg G^\circ$ defined over $F$ are the groups
$\alg P_\flag\cap\alg G^\circ$ with $r\ge1$, and the unipotent radical of
$\alg P_\flag\cap\alg G^\circ$ is $\alg N_\flag$.

\paragraph{Cuspidality.}
For a nonzero isotropic subspace $L$ we write $\alg P_L$ and $\alg N_L$
for the stabilizer of $L$ and its unipotent radical, that is, $\alg
P_\flag$ and $\alg N_\flag$ for the flag $0\subsetneq L$.
A function $f$ on $[\alg G]$ is cuspidal if and only if
\[
 \int_{[\alg N_L]}f(ug)\,du=0\qquad\text{for almost all }g\in\adl G
\]
for every nonzero isotropic subspace $L$.
By Witt's theorem $G$ acts transitively on the isotropic subspaces of a
given dimension. Hence it is enough to check the condition for one
isotropic subspace of each dimension from $1$ to the Witt index of $W$,
respectively $V$.\footnote{In the orthogonal case with $\disc V=1$ the dimension
$\rk-1$ may be omitted: an isotropic subspace $L$ of dimension $\rk-1$
lies in a maximal isotropic subspace $L'$, and $\alg N_{L'}\subseteq\alg N_L$,
so that the condition for $L$ follows from that for $L'$.}

\paragraph{\Full{} isotropic flags.}
Put
\[
   \rkp=\begin{cases} \rk&\text{in the symplectic case,}\\
                   \rk-1&\text{in the orthogonal case.}\end{cases}
\]
An isotropic flag is \emph{\full} if $r=\rkp$ and $\dim L_i=i$ for all
$i$. In the symplectic case, and in the orthogonal case with
$\disc V\ne1$, the integer $\rkp$ is the Witt index of $W$, respectively
$V$, and the \full{} isotropic flags are the isotropic flags of maximal
length. In the orthogonal case with $\disc V=1$, that is, when $\bSO(V)$
is split, the Witt index of $V$ is $\rk$, and a \full{} isotropic flag
stops one step short of a maximal isotropic subspace. The quotient
$L_\rkp^\perp/L_\rkp$ is then a hyperbolic plane, and $L_\rkp$ is
contained in exactly two maximal isotropic subspaces, the preimages in
$L_\rkp^\perp$ of the two isotropic lines of this plane; the \full{}
isotropic flag contains neither of them. Any two \full{} isotropic flags are conjugate under
$G$, by Witt's theorem.

Let $\flag$ be a \full{} isotropic flag. Let $\gr_i$, $i=1,\dots,\rkp$, be the lines
$\gr_i=L_i/L_{i-1}$, and put
\[
                       \gr_{\rkp+1}=L_{\rk-1}^\perp/L_\rkp .
\]
In the symplectic case $\gr_{\rk+1}=L_{\rk-1}^\perp/L_\rk$ is a line, which the
form identifies with the dual of $\gr_\rk$. In the orthogonal case we also write
\[
                       V_0=\gr_{\rkp+1}=L_\rkp^\perp/L_\rkp .
\]
This is a quadratic plane for the form $\qf_0$ induced by $\qf$, and
$\disc V_0=\disc V$. It is anisotropic if $\disc V\ne1$ and hyperbolic if
$\disc V=1$.

Write $\Bgp=\alg P_\flag$ and $\alg N=\alg N_\flag$.
The identity component $\Bgp^\circ=\Bgp\cap\alg G^\circ$ is a Borel subgroup
of the quasi-split group $\alg G^\circ$, with unipotent radical $\alg N$.
In particular $\alg N$ is a maximal unipotent subgroup of $\alg G^\circ$.
In the symplectic case $\Bgp=\Bgp^\circ$. In the orthogonal case
$\Bgp^\circ$ has index two in $\Bgp$.\footnote{If $\disc V=1$, the subspace $L_\rkp$ is contained in exactly two
maximal isotropic subspaces $L_\rk$ and $L'_\rk$. The stabilizer of each of
the flags $(L_1,\dots,L_\rkp,L_\rk)$ and $(L_1,\dots,L_\rkp,L'_\rk)$ is
$\Bgp^\circ$, and $\alg N$ is their unipotent radical; the elements of
$\Bgp\smallsetminus\Bgp^\circ$ interchange $L_\rk$ and $L'_\rk$.} In both cases $\Bgp$ is the normalizer of $\alg N$ in $\alg G$
and $L_1$ consists of the vectors fixed by $\alg N$, i.e., $L_1=W^{\alg N}$, respectively $L_1=V^{\alg N}$.

The group $\Bgp$ acts on each $\gr_i$, and in the orthogonal case on
$V_0$. These actions give isomorphisms
\begin{equation}\label{eq:nt-levi}
 \Bgp/\alg N\cong
 \begin{cases}
  \prod_{i=1}^{\rkp}\bGL(\gr_i)&\text{in the symplectic case,}\\[3pt]
  \prod_{i=1}^{\rkp}\bGL(\gr_i)\times\bOr(V_0)&\text{in the orthogonal case.}
 \end{cases}
\end{equation}
Note that we have not chosen a complement of $\alg N$ in $\Bgp$.

\subsection{Whittaker data}\label{sub:nt-whittaker}

Let $\flag$ be a \full{} isotropic flag, with $\Bgp$, $\alg N$, $\gr_i$ and $V_0$
as above.

\paragraph{The abelianization of $\alg N$.}
For $u\in \alg N$ the endomorphism $u-1$ maps $L_{i+1}$ to $L_i$ for
$i<\rkp$, and $L_{\rk-1}^\perp$ to $L_\rkp$. Passing to the graded pieces
gives homomorphisms of algebraic groups
\[
 a_i\colon \alg N\to\Hom(\gr_{i+1},\gr_i),\qquad
 a_i(u)(x+L_i)=(u-1)x+L_{i-1}\qquad(1\le i\le\rkp).
\]
The targets of $a_1,\dots,a_\rkp$ are vector groups, and together the
$a_i$ identify $\alg N^{\ab}=\alg N/[\alg N,\alg N]$ with their
product. Each target is a line, except for $\Hom(\gr_{\rkp+1},\gr_\rkp)=\Hom(V_0,\gr_\rkp)$
in the orthogonal case, which has dimension two.

Consequently, a homomorphism of algebraic groups $\wl\colon \alg N\to\Ga$
defined over $F$ can be written uniquely as
\begin{equation}\label{eq:nt-ell}
            \wl=\sum_{i=1}^\rkp\wl_i\circ a_i ,
\end{equation}
where $\wl_i$ is a linear form on the target of $a_i$. In the
orthogonal case the target of $a_\rkp$ is $\Hom(V_0,\gr_\rkp)$,
whose dual space is $\Hom(\gr_\rkp,V_0)$: there is a unique linear map
$\eta_\wl\colon\gr_\rkp\to V_0$ such that
\begin{equation}\label{eq:nt-ell-last}
     \wl_\rkp(\xi)=\xi\circ\eta_\wl
     \qquad(\xi\in\Hom(V_0,\gr_\rkp)),
\end{equation}
where $\xi\circ\eta_\wl\in\End(\gr_\rkp)$ is regarded as a scalar.

\begin{definition}[Whittaker datum]\label{def:nt-datum}
A homomorphism $\wl\colon \alg N\to\Ga$ over $F$ is \emph{\nd} if
$\wl_i\ne0$ for all $i$ in \eqref{eq:nt-ell} and if, in the orthogonal
case, the image of $\eta_\wl$ is a nondegenerate line of
$V_0$, that is, the quadratic form $\qf_0\circ\eta_\wl$ on $\gr_\rkp$ is
not zero. A \emph{Whittaker datum} for $\alg G$ is a pair
$\wdat=(\alg N,\wl)$, where $\alg N=\alg N_\flag$ for a \full{}
isotropic flag $\flag$ and $\wl\colon \alg N\to\Ga$ is \nd.
\end{definition}

In the orthogonal case we write $H_\wl=\eta_\wl(\gr_\rkp)$
for this line. For computations one may choose a nonzero linear form
$\lambda$ on $\gr_\rkp$; then $\eta_\wl(x)=\lambda(x)v_0$ for a unique
$v_0\in V_0$, which spans $H_\wl$, and \eqref{eq:nt-ell-last} reads
$\wl_\rkp(\xi)=\lambda(\xi(v_0))$. If $\disc V=1$, the condition says that
$H_\wl$ is neither of the two isotropic lines of $V_0$, so that both
coordinates of $\wl_\rkp$ with respect to these lines are nonzero. If
$\disc V\ne1$, the plane $V_0$ is anisotropic, and the condition says
only that $\eta_\wl\ne0$.

\zcref{def:nt-datum} is the usual notion of a generic, or nondegenerate,
character of a maximal unipotent subgroup of the quasi-split group
$\alg G^\circ$: a homomorphism $\wl\colon\alg N\to\Ga$ over $F$ is \nd{}
if and only if, over an algebraic closure $\bar F$ of $F$, the homomorphism $\wl$ is nontrivial on the root subgroup of every simple root, for a maximal torus
of $\Bgp^\circ$ and the positive system defined by $\Bgp^\circ$.

Let $\wdat=(\alg N,\wl)$ be a Whittaker datum. We put
\[
        \psi_N=\psi\circ\wl\colon \adl N\to\C^\times ,\qquad
        \psi_{N,v}=\psi_v\circ\wl\colon N_v\to\C^\times .
\]
The character $\psi_N$ is trivial on $N$. Conversely, since
$\alg N^{\ab}$ is a vector group, every character of $\adl N$ that is
trivial on $N$ is of the form $\psi\circ\wl$ for a unique homomorphism
$\wl\colon \alg N\to\Ga$ over $F$. We shall therefore always describe
characters of $[\alg N]$ by the algebraic datum $\wl$. Note that the
pairs $(\psi,\wl)$ and $(\psi_a,a^{-1}\wl)$ define the same character
of $\adl N$ for $a\in F^\times$.

\paragraph{The stabilizer of a Whittaker datum.}
In the orthogonal case we shall extend $\psi_N$ to a character of a
group that meets both components of $\alg G$. The next lemma provides
this group. The group $\Bgp$ acts on the set of homomorphisms
$\alg N\to\Ga$ by $\wl\mapsto\wl\circ\Int(p)$, where
$\Int(p)u=pup^{-1}$, and this action factors through $\Bgp/\alg N$.

The following elementary lemma explicates the stabilizer of a Whittaker datum. We omit the proof.
\begin{lemma}\label{lem:nt-reflection}
Suppose that $\alg G=\bOr(V)$. Let $\wdat=(\alg N,\wl)$ be a
Whittaker datum, and let $H_\wl\subset V_0$ be the nondegenerate line attached to $\wl$. Let
$\Bgp_\wl$ be the stabilizer of $\wl$ in $\Bgp$, and let $\alg R$ be
the subgroup of the elements of $\Bgp_\wl$ that act trivially on the
line $L_1=V^{\alg N}$.
\begin{enumerate}[label=\textup{(\alph*)},ref=\alph*]
\item\label{item:nt-refl-image} Under \eqref{eq:nt-levi}, the image of
 $\Bgp_\wl$ in $\Bgp/\alg N$ is the group of elements
 $(t,\dots,t,g_0)$ with $t\in\{\pm1\}$ and
 $g_0\in\{t,\,t\,\refl{H_\wl}\}$, where $\refl{H_\wl}\in\Or(V_0)$ is the
 orthogonal reflection in $H_\wl$. In particular
 $\Bgp_\wl/\alg N$ has order four, and
 $\Bgp_\wl\cap \alg G^\circ=\alg Z\times \alg N$.
\item\label{item:nt-refl-split} We have
 $\Bgp_\wl=\alg Z\times\alg R$. The group $\alg R$ contains $\alg N$,
 and $\det$ induces an isomorphism of $\alg R/\alg N$ onto $\bmu_2$.
\item\label{item:nt-refl-exists} The group $\Bsym_\wl$ contains a
 reflection of $V$. The reflections of $V$ that lie in $\Bsym_\wl$ are
 exactly the involutions in $R\smallsetminus N$.
\item\label{item:nt-refl-unique} Any two reflections in $\Bsym_\wl$ are
 conjugate by an element of $N$.
\end{enumerate}
\end{lemma}

The same holds over $F_v$: the involutions in $R_v\smallsetminus N_v$ are reflections, and any two of them are
conjugate by an element of $N_v$.

For a reflection $\rs\in R$ we write
\[
                      \sgp=\{1,\rs\},
\]
regarded as a finite algebraic group over $F$. Then
$\alg R=\alg N\rtimes\sgp$, $\det\colon\sgp\to\bmu_2$ is an isomorphism,
$\Esym=\Esym_v=\{1,\rs\}$ for all $v$, and $\adl\Esym\cong\mu_{2,\A}$.

\paragraph{The Whittaker character.}
Let $\wdat=(\alg N,\wl)$ be a Whittaker datum. In the symplectic case we
put $\alg R=\alg N$ and $\psiR=\psi_N$. In the orthogonal case $\alg R$ is
the group of \zcref{lem:nt-reflection}, and for a reflection $\rs\in R$ we
put
\[
        \psiR(ue)=\psi_N(u)\qquad
        (u\in \adl N,\ e\in\adl\Esym).
\]
This is a character of $\adl R$, because $\rs$ fixes $\wl$, and $\psiR$ is
trivial on $R$. Equivalently, $\psiR$ is the unique character of $\adl R$
that extends $\psi_N$ and is trivial on the reflections in $R_v$, for
every place $v$. In particular $\psiR$ does not depend on the choice of
$\rs$. In both cases we call $\psiR$ the \emph{Whittaker character} of the
datum $\wdat$, and we denote its local components by
$\psiR[v]\colon R_v\to\C^\times$. Thus the group $\alg R$ and the
character $\psiR$ are determined by the Whittaker datum in the orthogonal
case as well.

\paragraph{Uniqueness of local Whittaker functionals.}
The definitions of this subsection and \zcref{lem:nt-reflection} apply
verbatim over $\lf$ in the local setting. Thus a Whittaker datum for
$\alg G$ over $\lf$ gives subgroups $N\subset R$ of $G$ and a character
$\psiR$ of $R$. For a Whittaker datum over $F$ and a place $v$, the groups
and the character attached to the localized datum are $N_v$, $R_v$ and
$\psiR[v]$.

\begin{lemma}[Uniqueness of local Whittaker functionals]\label{lem:wc-local-unique}
In the local setting, let $\pi$ be an irreducible representation of $G$.
Then
\[
 \dim\Hom_{R}(\pi,\psiR)\le1 .
\]
In the archimedean case the functionals are required to be continuous.
\end{lemma}

\begin{proof}
In the symplectic case $R=N$, and this is the uniqueness of Whittaker
functionals for the connected quasi-split group $G$. In the orthogonal
case the restriction of $\pi$ to $G^\circ$ is either irreducible, or the
direct sum of two inequivalent irreducible representations $\sigma$ and
$\sigma\circ\Int(\rs)$, where $\rs\in R$ is a reflection. In the first case
$\dim\Hom_{N}(\pi,\psi_N)\le1$ by the uniqueness of Whittaker
functionals for $G^\circ$. In the second case $\Hom_{N}(\pi,\psi_N)$ is
the direct sum of the corresponding spaces for the two constituents,
each of dimension at most one, and $\lambda\mapsto\lambda\circ\pi(\rs)$
interchanges them, because $\rs$ normalizes $N$ and fixes $\psi_N$. An
element $\lambda$ of $\Hom_{R}(\pi,\psiR)$ satisfies
$\lambda\circ\pi(\rs)=\lambda$, so that $\lambda$ is determined by its
component on one constituent. In both cases the dimension is at most
one.
\end{proof}

In the orthogonal case the space $\Hom_N(\pi,\psi_N)$ may have dimension
two: if the restriction of $\pi$ to $G^\circ$ is $\sigma\oplus\sigma\circ\Int(\rs)$
and $\sigma$ is $\psi_N$-generic, then so is $\sigma\circ\Int(\rs)$, since
$\rs$ normalizes $N$ and fixes $\psi_N$. This is why we work with the group
$R$ and the character $\psiR$ rather than with $N$ and $\psi_N$.
\zcref{lem:wc-local-unique} is a special case of the uniqueness of Bessel
models, but in this case it follows directly from the uniqueness of
Whittaker functionals for $G^\circ$.

In most of the paper a single Whittaker datum is in force, and the datum
is not displayed. When several data occur, or when the datum is not clear
from the context, we write
\[
 \alg N_\wdat,\qquad \alg R_\wdat,\qquad
 \psiNw{\wdat}=\psi\circ\wl,\qquad \psiRw{\wdat}
\]
for the groups and the characters attached to $\wdat$.

\subsection{Coordinates}\label{sub:nt-coordinates}

Explicit calculations require bases. We fix the conventions here and
record how Whittaker data are described in coordinates. For an integer
$j\ge1$ let $\antid{j}$ be the $j\times j$ matrix with ones on the
antidiagonal and zeros elsewhere. For an invertible $j\times j$ matrix $A$
we put
\begin{equation}\label{eq:nt-invt}
 \invt{A}=\antid{j}\,{}^tA^{-1}\antid{j} .
\end{equation}
The map $A\mapsto\invt{A}$ is an involutive automorphism of $\bGL_j$ that
preserves the group of upper triangular matrices.

\paragraph{The symplectic case.}
Let $\flag$ be a \full{} isotropic flag in $W$. An ordered basis
$e_1,\dots,e_\rk,e_{-\rk},\dots,e_{-1}$ of $W$ is
\emph{\adapted} to $\flag$ if $L_i$ is spanned by $e_1,\dots,e_i$ and
\[
 \sform{e_i}{e_{-j}}=\delta_{ij},\qquad
 \sform{e_i}{e_j}=\sform{e_{-i}}{e_{-j}}=0
 \qquad(1\le i,j\le \rk).
\]
Such bases exist. An \adapted{} basis identifies $\bSp(W)$ with the
matrix group
\[
 \bSp_{2\rk}=\bigl\{g\in\bGL_{2\rk}:
   {}^tg\sm{0}{\antid{\rk}}{-\antid{\rk}}{0}g=\sm{0}{\antid{\rk}}{-\antid{\rk}}{0}\bigr\},
\]
and $\alg N$ with the group of upper unitriangular matrices in $\bSp_{2\rk}$.
For $u\in \alg N$ the entries $u_{i,i+1}$, $1\le i\le \rk$, are
\[
 u_{i,i+1}=\sform{ue_{i+1}}{e_{-i}}\quad(i<\rk),\qquad
 u_{\rk,\rk+1}=\sform{ue_{-\rk}}{e_{-\rk}} .
\]
In terms of \zcref{sub:nt-whittaker}, $u_{i,i+1}$ is a coordinate on the
target of $a_i$; for $i=\rk$ the line $\gr_{\rk+1}$ is spanned by the image
of $e_{-\rk}$. Hence the \nd{} homomorphisms $\alg N\to\Ga$ are exactly
\begin{equation}\label{eq:nt-ell-sp}
 \wl_c(u)=\sum_{i=1}^{\rk}c_i\,u_{i,i+1},\qquad
 c=(c_1,\dots,c_\rk)\in(F^\times)^\rk .
\end{equation}

\paragraph{The orthogonal case.}
Let $\flag$ be a \full{} isotropic flag in $V$; recall that $\rkp=\rk-1$. An
\emph{\adapted{} decomposition} of $V$ is a decomposition
\[
                 V=L_\rkp\oplus V_0'\oplus L' ,
\]
where $L'$ is an isotropic subspace on which $\bil\cdot\cdot$ gives a perfect
pairing with $L_\rkp$, and $V_0'$ is the orthogonal complement of
$L_\rkp\oplus L'$. The projection $L_\rkp^\perp\to V_0$ identifies $V_0'$
with $V_0$ as a quadratic space, and we use this identification to regard vectors of
$V_0$ as vectors of $V$. An \emph{\adapted{} basis} consists of a basis
$e_1,\dots,e_\rkp$ of $L_\rkp$ such that $L_i$ is spanned by $e_1,\dots,e_i$,
the basis $e_{-1},\dots,e_{-\rkp}$ of $L'$ with
$\bil{e_i}{e_{-j}}=\delta_{ij}$, and a basis of $V_0'$. In such a basis
the \nd{} homomorphisms $\alg N\to\Ga$ are exactly
\begin{equation}\label{eq:nt-ell-o}
 \wl_{c,v_0}(u)=\sum_{i=1}^{\rkp-1}c_i\,\bil{ue_{i+1}}{e_{-i}}
        +\bil{uv_0}{e_{-\rkp}},
\end{equation}
with $c_i\in F^\times$ and $v_0\in V_0'$ such that $\qf(v_0)\ne0$. Here
$\lambda$ is the linear form $y\mapsto\bil y{e_{-\rkp}}$ on $\gr_\rkp$, and
$H_\wl=Fv_0$. The orthogonal reflection in the hyperplane $L_\rkp\oplus L'\oplus Fv_0$ lies
in $R$: it fixes $L_\rkp\oplus L'$ pointwise and acts on $V_0$ by the
reflection in $H_\wl=Fv_0$.

\paragraph{Similitudes.}
Let $\bGSp(W)$ be the group of $h\in\bGL(W)$ such that
$\sform{hx}{hy}=\nu(h)\sform xy$ for a scalar $\nu(h)$, and let
$\bGO(V)$ be the group of $h\in\bGL(V)$ such that
$\qf(hx)=\nu(h)\qf(x)$. We write $\widetilde{\alg G}$ for $\bGSp(W)$ in
the symplectic case and for $\bGO(V)$ in the orthogonal case, and
$\widetilde G=\widetilde{\alg G}(F)$. The group $\alg G$ is normal in
$\widetilde{\alg G}$. The group $\widetilde G$ acts on the set of
Whittaker data by
\begin{equation}\label{eq:nt-conj-datum}
     (\alg N,\wl)^h=\bigl(h^{-1}\alg Nh,\ \wl\circ\Int(h)\bigr).
\end{equation}

\begin{lemma}[Similitudes act transitively on Whittaker data]
\label{lem:nt-transitive}
The group $\widetilde G$ acts transitively on the set of Whittaker
data for $\alg G$.
\end{lemma}

\begin{proof}
Any two \full{} isotropic flags are conjugate under $G$, so it suffices to
consider two data with the same group $\alg N=\alg N_\flag$.

Let $\alg G^\circ_\adj$ be the adjoint group of $\alg G^\circ$.
The elements of $\alg G^\circ_\adj(F)$ that normalize $\alg N$ act transitively on
the \nd{} homomorphisms $\alg N\to\Ga$ defined over $F$.

On the other hand, the center $\widetilde{\alg Z}$ of $\widetilde{\alg G}^\circ$ is
the group of scalars (in the orthogonal case because $\dim V\ge4$),
isomorphic to $\mathbf G_m$, and conjugation identifies
$\widetilde{\alg G}^\circ/\widetilde{\alg Z}$ with $\alg G^\circ_\adj$. Hence by
Hilbert's Theorem~90 the map
$\widetilde{\alg G}^\circ(F)\to\alg G^\circ_\adj(F)$ is surjective.
The lemma follows.
\end{proof}

Note that $G$ does not act transitively on Whittaker data. For
instance, in the symplectic case the class of $c_\rk$ in
$F^\times/F^{\times2}$ is an invariant of the $G$-orbit of $(\alg N,\wl_c)$.

\section{The Whittaker conjecture}\label{sec:global}

In this section we state the formula that is the subject of the paper.
We keep the notation of \zcref{sec:notation}. In particular $\alg G$ is
$\bSp(W)$ or $\bOr(V)$. We fix a Whittaker datum $(\alg N,\wl)$. Let
$\alg R$ be the corresponding group and $\psiR$ the corresponding
Whittaker character, as defined in \zcref{sub:nt-whittaker}.

We define the global Whittaker coefficient in \zcref{sub:wc-coeff} and the class of
\cuspreps{} to which the formula applies in
\zcref{sub:wc-generic}. The local ingredients of the formula are
introduced in \zcref{sub:wc-local,sub:wc-transfer}, and the formula is
stated in \zcref{sub:wc-statement}. In \zcref{sub:wc-transport} we show
that its validity does not depend on the Whittaker datum.

\subsection{The Whittaker coefficient}\label{sub:wc-coeff}

The quotient $[\alg R]$ is compact. We give it the $\adl R$-invariant measure of total mass one.

By a slight abuse of language we call the linear form  
\begin{equation}\label{eq:wc-coeff}
 \whit^{\psiR}(f)=\int_{[\alg R]}f(r)\,\psiR(r)^{-1}\,dr
\end{equation}
on the space of continuous functions $f$ on $[\alg G]$ the \emph{$\psiR$-Whittaker coefficient} and 
\[
        \wfn{\psiR}{f}(g)=\whit^{\psiR}\bigl(f(\,\cdot\,g)\bigr)\qquad(g\in \adl G)
\]
the \emph{$\psiR$-Whittaker function} of $f$.
Thus $\whit^{\psiR}(f)$ is a number and $\wfn{\psiR}{f}$ is a function, with
$\wfn{\psiR}{f}(1)=\whit^{\psiR}(f)$ and
\begin{equation}\label{eq:wc-equivariance}
 \wfn{\psiR}{f}(rg)=\psiR(r)\,\wfn{\psiR}{f}(g)\qquad(r\in \adl R,\ g\in \adl G).
\end{equation}

Explicitly, in the symplectic case $\alg R=\alg N$, so that
\begin{equation}\label{eq:wc-sp-coeff}
 \whit^{\psiR}(f)=\int_{[\alg N]}f(u)\,\psi_N(u)^{-1}\,du.
\end{equation}
In the orthogonal case, choosing a reflection $\rs\in R$ and letting
$\sgp=\{1,\rs\}$ as in \zcref{sub:nt-whittaker}, we have
\begin{equation}\label{eq:wc-o-coeff}
 \whit^{\psiR}(f)=\int_{[\sgp]}\int_{[\alg N]}
     f(ue)\,\psi_N(u)^{-1}\,du\,de.
\end{equation}
The measures on $[\alg N]$ and $[\sgp]$ are probability measures.

\begin{remark}[The center]\label{rem:wc-choice-s}
Suppose that $\alg G=\bOr(V)$. By
 \zcref{lem:nt-reflection}\zcref[noname]{item:nt-refl-split}, the full
 stabilizer of $\wl$ in $\Bgp$ is $\Bgp_\wl=\alg Z\times\alg R$.
 The characters of $\Bsym_{\wl,\A}=\Bgp_\wl(\A)$ that are trivial on
 $\Bsym_\wl$ and extend $\psiR$ are therefore the products
 $\omega\otimes\psiR$, where $\omega$ is a character of $[\alg Z]$. With
 probability measures on $[\alg Z]$ and $[\Bgp_\wl]$ we have
 \[
  \int_{[\Bgp_\wl]}f(p)\,(\omega\otimes\psiR)(p)^{-1}\,dp
    =\whit^{\psiR}(f_\omega),\qquad
  f_\omega(g)=\int_{[\alg Z]}f(zg)\,\omega(z)^{-1}\,dz .
 \]
 If $f$ belongs to a \cusprep{} $\pi$, then $\adl Z$
 acts on $f$ by the central character $\omega_\pi$ of $\pi$, so that
 $f_\omega=f$ if $\omega=\omega_\pi$ and $f_\omega=0$ otherwise. Thus
 integrating over $[\Bgp_\wl]$ instead of $[\alg R]$ gives the same
 coefficients. The additional character of $[\alg Z]$ carries no
 information beyond the central character of $\pi$.
\end{remark}

\subsection{Strongly generic \cuspreps{}}\label{sub:wc-generic}

Let $\pi$ be a \cusprep{} of $\adl G$. Recall from
\zcref{sub:nt-reps} the Petersson pairing $\pet\cdot\cdot$ and the realization
$\cc\pi$ of the contragredient of $\pi$. We fix factorizations of
$V_\pi$ and $V_{\cc\pi}$ as in \zcref{sub:nt-reps}, with base vectors
$e_v$ and $e_v^\vee$. Choose, for every $v$, a $G_v$-invariant pairing
$\langle\cdot,\cdot\rangle_v$ on $V_{\pi_v}\times V_{\pi_v^\vee}$ such that
$\langle e_v,e_v^\vee\rangle_v=1$ for almost all $v$ and
\begin{equation}\label{eq:wc-pet-factor}
 \pet{f}{f^\vee}=\prod_v\langle f_v,f_v^\vee\rangle_v
\end{equation}
for all pure tensors $f=\bigotimes_vf_v\in V_\pi$ and
$f^\vee=\bigotimes_vf_v^\vee\in V_{\cc\pi}$; almost all factors are equal
to one. Such pairings exist: the restriction of $\pet\cdot\cdot$ to
$V_\pi\times V_{\cc\pi}$ is a multiple of the product of any local
invariant pairings normalized by $\langle e_v,e_v^\vee\rangle_v=1$ for
almost all $v$, and the multiple can be absorbed at one place.

\begin{definition}[Strongly generic \cuspreps{}]
\label{def:wc-strongly-generic}
Let
\[
 \Acusp(\alg G)_{\psiR,0}=\bigl\{f\in\Acusp(\alg G):\ \wfn{\psiR}{f}=0\bigr\}
\]
be the space of cusp forms whose $\psiR$-Whittaker function vanishes
identically. It is a $\adl G$-invariant subspace of $\Acusp(\alg G)$.
A \cusprep{} $\pi$ of $\adl G$ is \emph{strongly $\psiR$-generic} if $\pi$ is orthogonal, for the
inner product of $L^2([\alg G])$, to $\Acusp(\alg G)_{\psiR,0}$. We
write
\[
                         \Cusp^{\psiR}(\alg G)
\]
for the set of strongly $\psiR$-generic \cuspreps{} of $\adl G$.
\end{definition}

If $\pi\in\Cusp^{\psiR}(\alg G)$, then
the linear form $\whit^{\psiR}$ does not vanish identically on $V_\pi$.
Moreover, by \eqref{eq:wc-coeff},
\begin{equation}\label{eq:wc-generic-dual}
 \whit^{\psiR^{-1}}(\bar f)=\overline{\whit^{\psiR}(f)}
\end{equation}
for continuous functions $f$ on $[\alg G]$. Hence, $\cc\pi\in\Cusp^{\psiR^{-1}}(\alg G)$.

Let $\Lcusp([\alg G])_{\psiR}$ be the orthogonal complement in
$\Lcusp([\alg G])$ of $\Acusp(\alg G)_{\psiR,0}$. This is the
\emph{$\psiR$-generic cuspidal spectrum} in the sense of Piatetski-Shapiro
\cite[\S2]{MR546599}. A \cusprep{} is strongly
$\psiR$-generic if and only if it is contained in
$\Lcusp([\alg G])_{\psiR}$. The space $\Acusp(\alg G)_{\psiR,0}$ is closed
in $\Acusp(\alg G)$.

By local multiplicity one (\zcref{lem:wc-local-unique}), as in
\cite[p.~212]{MR546599}, the space $\Lcusp([\alg G])_{\psiR}$ is multiplicity
free, and its irreducible constituents are the elements of
$\Cusp^{\psiR}(\alg G)$:
\begin{equation}\label{eq:wc-mult-one}
 \Lcusp([\alg G])_{\psiR}=\widehat{\bigoplus}_{\pi\in\Cusp^{\psiR}(\alg G)}
   \overline{V_\pi}\qquad(\text{Hilbert direct sum}),
\end{equation}
two different elements of $\Cusp^{\psiR}(\alg G)$ being inequivalent.

\subsection{The local Whittaker forms}\label{sub:wc-local}

The local ingredient of the formula stated in this section is a bilinear
form on $V_{\pi_v}\times V_{\pi_v^\vee}$ for each local component $\pi_v$ of a
\cusprep{} $\pi$. The definition of this form is purely local, and we give
it in the local setting. Thus
$\lf$ is a local field, $\psi$ is a nontrivial character of $\lf$, and
$(\alg N,\wl)$ is a Whittaker datum for $\alg G$ over $\lf$, with the
groups $N\subset R$ and the Whittaker character $\psiR$ of $R$
(\zcref{sub:nt-whittaker}). We put $\psi_N=\psi\circ\wl$; it is the
restriction of $\psiR$ to $N$. We fix a
nonzero invariant differential form $\omega_N$ of top degree on
$\alg N$, defined over $\lf$, and write $du=\meas{\omega_N}_{\psi}$ for the
corresponding measure on $N$ (\zcref{sub:nt-groups}).

We give $R$ the Haar measure $dr$ whose restriction to the open subgroup
$N$ is $[R:N]^{-1}du$, so that the quotient measure on $R/N$ is the
probability measure. In the symplectic case $R=N$ and $dr=du$. In the
orthogonal case $R=N\rtimes\{1,\rs\}$ for every reflection $\rs\in R$
(\zcref{sub:nt-whittaker}), and
\begin{equation}\label{eq:wc-R-measure}
 \int_Rf(r)\,dr=\tfrac12\Bigl(\int_Nf(u)\,du+\int_Nf(u\rs)\,du\Bigr)
\end{equation}
for integrable $f$.

In the orthogonal case let $\sigma\in\Irr G$, with a $G$-invariant pairing
$\langle\cdot,\cdot\rangle$ on $V_\sigma\times V_{\sigma^\vee}$. The
restriction $\sigma^\circ$ of $\sigma$ to $G^\circ$ is either irreducible or
the direct sum of two inequivalent irreducible representations. Writing
$\sigma^\circ=\bigoplus_j\sigma_j$, the restriction of $\sigma^\vee$ is
$\bigoplus_j\sigma_j^\vee$, and $\langle\cdot,\cdot\rangle$ vanishes on
$V_{\sigma_i}\times V_{\sigma_j^\vee}$ for $i\ne j$. For $x=\sum_jx_j\in
V_\sigma$ and $y=\sum_jy_j\in V_{\sigma^\vee}$ put
\begin{equation}\label{eq:wc-local-conn}
 I_{\sigma^\circ}(x,y)=
 \begin{cases}
  \displaystyle\stint_N\langle\sigma(u)x,y\rangle\,\psi_N(u)^{-1}\,du
   &\text{if $\lf$ is nonarchimedean,}\\[8pt]
  \displaystyle\sum_j(x_j,y_j)_{\sigma_j}^{\psi_N}
   &\text{if $\lf$ is archimedean.}
 \end{cases}
\end{equation}
Here, and in \eqref{eq:wc-stable} below, $\stint$ is the stable integral,
that is, the common value of the integrals of the same function over all
sufficiently large compact open subgroups. In \eqref{eq:wc-local-conn} it
exists by \cite[Proposition~2.3]{MR3267120}, applied to the $\sigma_j$,
since the pairing vanishes between different summands. The form
$(\cdot,\cdot)_{\sigma_j}^{\psi_N}$ is the form defined in
\cite[\S2.5]{MR3267120} by means of Jacquet integrals, formed with the
restriction of the pairing, if $\sigma_j$ is $\psi_N$-generic, and is zero
otherwise.

\begin{definition}[Local Whittaker form]\label{def:wc-local-form}
Let $\sigma\in\Irr G$, with a $G$-invariant pairing
$\langle\cdot,\cdot\rangle$ on $V_\sigma\times V_{\sigma^\vee}$. The
\emph{local Whittaker form} of $\sigma$ is the bilinear form $I_\sigma$ on
$V_\sigma\times V_{\sigma^\vee}$ defined as follows.
\begin{enumerate}[label=\textup{(\roman*)},ref=\roman*]
\item\label{item:wc-lf-na} If $\lf$ is nonarchimedean, then
 \begin{equation}\label{eq:wc-stable}
  I_\sigma(x,y)=\stint_R\langle\sigma(r)x,y\rangle\,\psiR(r)^{-1}\,dr .
 \end{equation}
\item\label{item:wc-lf-conn} If $\lf$ is archimedean and $\alg G=\bSp(W)$,
 then $I_\sigma(x,y)=(x,y)_\sigma^{\psi_N}$, the form of
 \cite[\S2.5]{MR3267120} formed with $\langle\cdot,\cdot\rangle$, if
 $\sigma$ is $\psi_N$-generic, and $I_\sigma=0$ otherwise.
\item\label{item:wc-lf-o} If $\lf$ is archimedean and $\alg G=\bOr(V)$, then
 \[
  I_\sigma(x,y)=\int_{N\backslash R}I_{\sigma^\circ}\bigl(\sigma(r)x,y\bigr)\,
  \psiR(r)^{-1}\,dr ,
 \]
 with $I_{\sigma^\circ}$ as in \eqref{eq:wc-local-conn}, where
 $N\backslash R$ carries the probability measure.
\end{enumerate}
\end{definition}

In the symplectic case $R=N$, and the stable integral \eqref{eq:wc-stable}
exists by \cite[Proposition~2.3]{MR3267120}. In the orthogonal case its
existence is part of \eqref{eq:wc-local-o} below.

The following identity relates $I_\sigma$ and $I_{\sigma^\circ}$. Let
$\alg G=\bOr(V)$ and $\sigma\in\Irr G$. Over every local field,
$I_{\sigma^\circ}(\sigma(u)x,y)=\psi_N(u)I_{\sigma^\circ}(x,y)$ for $u\in N$: in
the nonarchimedean case by the invariance of $du$, and in the archimedean
case because the forms of \cite[\S2.5]{MR3267120} factor through the
$\psi_N$-coinvariants. Since $\psiR(ur)=\psi_N(u)\psiR(r)$ for $u\in N$, the
function $r\mapsto I_{\sigma^\circ}(\sigma(r)x,y)\psiR(r)^{-1}$ lives on
$N\backslash R=\{N,N\rs\}$, where $\rs\in R$ is any reflection, and since
$\psiR(\rs)=1$,
\begin{equation}\label{eq:wc-local-o}
 I_\sigma(x,y)=\int_{N\backslash R}I_{\sigma^\circ}\bigl(\sigma(r)x,y\bigr)\,
 \psiR(r)^{-1}\,dr
 =\tfrac12\Bigl(I_{\sigma^\circ}(x,y)+I_{\sigma^\circ}\bigl(\sigma(\rs)x,y\bigr)\Bigr).
\end{equation}
In the archimedean case the first equality is \zcref{item:wc-lf-o}. In the
nonarchimedean case it says that the stable integral \eqref{eq:wc-stable}
over $R$ exists and has this value. Indeed, a compact open subgroup of $R$
that contains $\rs$ is of the form $N'\rtimes\{1,\rs\}$, every compact open
subgroup of $N$ is contained in one normalized by $\rs$
\cite[\S2.1]{MR3267120}, and by \eqref{eq:wc-R-measure} the integral over
$N'\rtimes\{1,\rs\}$ is the average of the integrals over $N'$ of
$\langle\sigma(u)x,y\rangle\psi_N(u)^{-1}$ and of
$\langle\sigma(u)\sigma(\rs)x,y\rangle\psi_N(u)^{-1}$.

The form $I_\sigma$ depends on the Whittaker character $\psiR$, on the
pairing and on the measure $du$, and is proportional to the last two. No
choice of a reflection enters its definition. For $r\in R$,
$x\in V_\sigma$ and $y\in V_{\sigma^\vee}$ we have
\begin{equation}\label{eq:wc-local-equiv}
 I_\sigma(\sigma(r)x,y)=\psiR(r)\,I_\sigma(x,y),\qquad
 I_\sigma(x,\sigma^\vee(r)y)=\psiR(r)^{-1}\,I_\sigma(x,y).
\end{equation}
In particular, $I_\sigma=0$ unless $\sigma$ admits a nonzero
$\psi_N$-Whittaker functional.

\paragraph{Unramified data.}
Suppose that $\lf$ is nonarchimedean and that $\alg G$ is unramified. We put
\[
 \Delta_G(1)=
 \begin{cases}
 \displaystyle\prod_{j=1}^\rk\zeta_\lf(2j)&\text{in the symplectic case,}\\[6pt]
 \displaystyle L(\rk,\chi_V)\prod_{j=1}^{\rk-1}\zeta_\lf(2j)
                                            &\text{in the orthogonal case.}
 \end{cases}
\]
If moreover $\sigma\in\Irr G$ is unramified, we write $L(s,\sigma,\Ad)$ for the
unramified adjoint $L$-factor of an irreducible constituent of the
restriction of $\sigma$ to $G^\circ$. This factor does not depend on the
constituent.

\begin{lemma}[The unramified local Whittaker form]\label{lem:wc-unramified}
Suppose that $\lf$ is nonarchimedean, that $\alg G$, $\sigma\in\Irr G$ and
$\psi_N$ are unramified with respect to a hyperspecial maximal compact
subgroup $K$ of $G$, and that $N\cap K$ has volume one for $du$. In the
orthogonal case suppose also that $K$ contains a reflection $\rs\in R$. Let
$e\in V_\sigma$ and $e^\vee\in V_{\sigma^\vee}$ be $K$-fixed vectors with
$\langle e,e^\vee\rangle=1$. Then
\[
 I_\sigma(e,e^\vee)=\frac{\Delta_G(1)}{L(1,\sigma,\Ad)} .
\]
\end{lemma}

\begin{proof}
In the symplectic case this is
\cite[Proposition~2.14]{MR3267120}. In the orthogonal case
$\sigma(\rs)e=e$, since $\rs\in K$, so that \eqref{eq:wc-local-o} gives
$I_\sigma(e,e^\vee)=I_{\sigma^\circ}(e,e^\vee)=\sum_jI_j$ with
$I_j=\stint_N\langle\sigma_j(u)e_j,e_j^\vee\rangle\,\psi_N(u)^{-1}\,du$,
where $e=\sum_je_j$ and $e^\vee=\sum_je_j^\vee$. Each $e_j$ and each
$e_j^\vee$ is fixed by the hyperspecial subgroup $K\cap G^\circ$, so that
\cite[Proposition~2.14]{MR3267120} gives
\[
 I_j=\langle e_j,e_j^\vee\rangle\,
       \frac{\Delta_G(1)}{L(1,\sigma_j,\Ad)} .
\]
If there are two constituents, they are conjugate under $\rs$, and their
adjoint factors coincide. Summing over $j$ and using
$\sum_j\langle e_j,e_j^\vee\rangle=\langle e,e^\vee\rangle=1$
gives the assertion.
\end{proof}

\paragraph{The local Whittaker forms of a \cusprep{}.}
We return to the Whittaker datum $(\alg N,\wl)$ over $F$ fixed in this
section. For every place $v$ of $F$ it gives a Whittaker datum over
$F_v$, with the groups $N_v\subset R_v$, the character
$\psi_{N,v}=\psi_v\circ\wl$ of $N_v$ and the Whittaker character $\psiR[v]$
of $R_v$, and we apply the above with $\lf=F_v$ and $\psi=\psi_v$. We fix a
nonzero invariant differential form $\omega_N$ of top degree on
$\alg N$, defined over $F$, and give $N_v$ the measure
$du_v=\meas{\omega_N}_{\psi_v}$. The product of these measures is the
Tamagawa measure of $\adl N$ (\zcref{sub:nt-groups}). For a finite place
$v$ at which $\alg G$ is unramified we write
$\Delta_{G,v}(1)$ for the number $\Delta_G(1)$ formed with $\lf=F_v$.

Let $\pi\in\Cusp^{\psiR}(\alg G)$, with the pairings
$\langle\cdot,\cdot\rangle_v$ of \eqref{eq:wc-pet-factor}. For every place
$v$ we write $\Iloc=I_{\pi_v}$ for the local Whittaker form of $\pi_v$
formed with the pairing $\langle\cdot,\cdot\rangle_v$ and the measure
$du_v$. We call $\Iloc$ the \emph{local Whittaker form of $\pi$ at $v$}.
If $\langle\cdot,\cdot\rangle_v$ is replaced by
$a\langle\cdot,\cdot\rangle_v$ with $a\in\C^\times$, or $\omega_N$ by
$c\,\omega_N$ with $c\in F^\times$, then $\Iloc$ is multiplied by $a$,
respectively by $\abs{c}_v$. The Whittaker formula below does not depend on
these choices (\zcref{rem:wc-S}).

\subsection{The standard transfer and the adjoint
\texorpdfstring{$L$}{L}-function}\label{sub:wc-transfer}

Let $\dualG$ be the dual group of $\alg G^\circ$, that is, $\SO_{\rkh}(\C)$ where
$\rkh=2\rk+1$ in the symplectic case and $\rkh=2\rk$ in the orthogonal case, and let
${}^L\!G^\circ=\dualG\rtimes\Gal(\bar F/F)$ be the $L$-group of $\alg G^\circ$.
The Galois action is trivial in the symplectic case, and in the orthogonal
case if $\disc V$ is trivial. Otherwise it factors through
$\Gal(E_V/F)$, where $E_V=F(\sqrt{\disc V})$, and the nontrivial element of
$\Gal(E_V/F)$ acts by conjugation by an element $\epsilon_V$ of
$\Or_{2\rk}(\C)$ of determinant $-1$. The standard representation $\std\colon{}^L\!G^\circ\to\GL_{\rkh}(\C)$ is
the inclusion on $\dualG$, and it maps $\Gal(\bar F/F)$ to $1$, except in the
orthogonal case with $\disc V$ nontrivial, where it maps the elements that act
nontrivially on $E_V$ to $\epsilon_V$. In particular $\det\circ\std$ is trivial
in the symplectic case and is the character $\chi_V$ of $\Gal(\bar F/F)$ in
the orthogonal case.

\paragraph{$L$-functions at $s=1$.}
Let $\sigma$, $\sigma_1$ and $\sigma_2$ be unitary \cuspreps{} of general
linear groups, and let $S$ be a finite set of places that contains the
archimedean places and the places at which they are ramified. The partial
$L$-functions $L^S(s,\sigma_1\times\sigma_2)$, $L^S(s,\sigma,\Sym^2)$ and
$L^S(s,\sigma,\wedge^2)$ are meromorphic \cite[Remark~(3.8)]{MR623137},
\cite[\S1]{Shahidi97}, and we use the following facts.
\begin{enumerate}[label=\textup{(L\arabic*)},ref=L\arabic*]
\item\label{item:wc-L-RS} $L^S(s,\sigma_1\times\sigma_2)$ is holomorphic and
 nonzero at $s=1$, unless $\sigma_2\cong\sigma_1^\vee$, in which case it has
 a simple pole there \cite[Propositions~(3.3) and~(3.6) and
 Theorem~(3.7)]{MR623137}.
\item\label{item:wc-L-sym} $L^S(s,\sigma,\Sym^2)$ and $L^S(s,\sigma,\wedge^2)$
 do not vanish at $s=1$ \cite[Theorem~1.1]{Shahidi97}. Since their product is
 $L^S(s,\sigma\times\sigma)$, both are holomorphic at $s=1$ unless $\sigma$ is
 self-dual, and then exactly one of them has a simple pole there.
\item\label{item:wc-L-S} These properties do not depend on $S$: the
 unramified local factors are holomorphic and nonzero at $s=1$, because the
 eigenvalues of the Satake parameters have absolute value less than
 $q_v^{1/2}$ \cite[(3.2)]{MR623137}.
\end{enumerate}

\begin{definition}[\Ddata{}]\label{def:si-orthogonal-type}
\leavevmode
\begin{enumerate}[label=\textup{(\alph*)},ref=\alph*]
\item\label{item:wc-ot-type} Let $k\ge1$, and let $\sigma$ be a unitary
 \cusprep{} of $\GL_{k,\A}$; for $k=1$ this is a unitary character of
 $F^\times\backslash\A^\times$. We say that $\sigma$ is \emph{\otype} if
 $L^S(s,\sigma,\Sym^2)$ has a pole at $s=1$, for $S$ as above; by
 \zcref[noname]{item:wc-L-S} this does not depend on $S$.
\item\label{item:wc-ot-sum} An \emph{\ddatum{}} of degree $m$ is an
 isobaric sum
 \[
  \tau=\tau_1\boxplus\dots\boxplus\tau_r,\qquad r\ge1,
 \]
 of pairwise inequivalent unitary \cuspreps{} $\tau_i$ of $\GL_{n_i,\A}$
 that are \otype, with $n_1+\dots+n_r=m$.
\item\label{item:wc-ot-G} An \ddatum{} $\tau$ is \emph{of $\alg G$-type} if
 its degree is $\rkh$ and its central character $\omega_\tau$ is trivial in
 the symplectic case and equal to $\chi_V$ in the orthogonal case, that is,
 corresponds to $\det\circ\std$. We write $\Gset(\alg G)$ for the set of
 \ddata{} of $\alg G$-type, and call its elements the \emph{automorphic
 representations of $\GL_{\rkh,\A}$ of $\alg G$-type}.
\end{enumerate}
\end{definition}

An \ddatum{} $\tau$ of degree $m$ is an irreducible automorphic
representation of $\GL_{m,\A}$, and its summands $\tau_i$ are determined by
$\tau$ up to permutation \cite[Theorem~(4.4)]{MR623137}. A representation
\otype{} is self-dual \cite[Remark~(3) after Theorem~2.1]{MR2848523}; hence
$\tau$ is self-dual, and its central character
$\omega_\tau=\prod_i\omega_{\tau_i}$ satisfies $\omega_\tau^2=1$.

\begin{theorem}[Standard transfer, after {\cite[Theorems~1.1 and~6.1]{CPS11}}]
\label{prop:wc-transfer}
Let $\pi\in\Cusp^{\psiR}(\alg G)$. There is a unique $\Pi\in\Gset(\alg G)$
such that for almost all $v$ the Satake parameter of $\Pi_v$ is the image
of that of $\pi_v$ under $\std$.
\end{theorem}

In the symplectic case the existence of $\Pi$ is \cite[Theorem~1.1]{CPS11},
and its form is \cite[Theorem~6.1]{CPS11} and the table that follows it. In
the orthogonal case the coefficient \eqref{eq:wc-o-coeff} does not vanish on
$V_\pi$, so that the restriction of $\pi$ to $\adl{G^\circ}$ contains a
globally $\psi_N$-generic \cusprep{} \cite[Proposition~2.3]{2301.12693}, to
which \cite[Theorems~1.1 and~6.1]{CPS11} apply. Uniqueness is the strong multiplicity one theorem for isobaric
representations \cite[Theorem~(4.4)]{MR623137}.

We call $\Pi$ the \emph{standard transfer} of $\pi$. We write
$\Pi=\Pi_1\boxplus\dots\boxplus\Pi_\nsum$, and $\nsum=\nsum(\pi)$ for the
number of its summands. Characters are allowed among the $\Pi_i$.

Let $S$ be a finite set of places of $F$ that contains the infinite places
and such that, for $v\notin S$, the group $\alg G$ and the representations
$\pi_v$ and $\Pi_v$ are unramified and the Satake parameter of $\Pi_v$ is
the image under $\std$ of that of $\pi_v$ (\zcref{prop:wc-transfer}). The
partial adjoint $L$-function $L^S(s,\pi,\Ad)$ is the product over
$v\notin S$ of the local factors $L(s,\pi_v,\Ad)$ of \zcref{sub:wc-local},
and $\Delta_G^S(1)=\prod_{v\notin S}\Delta_{G,v}(1)$, that is,
\begin{equation}\label{eq:wc-delta}
 \Delta_G^S(1)=
 \begin{cases}
 \displaystyle\prod_{j=1}^\rk\zeta_F^S(2j)&\text{in the symplectic case,}\\[6pt]
 \displaystyle L^S(\rk,\chi_V)\prod_{j=1}^{\rk-1}\zeta_F^S(2j)
                                            &\text{in the orthogonal case.}
 \end{cases}
\end{equation}
The adjoint representation of ${}^L\!G^\circ$ on the Lie algebra of
$\dualG$ is $\wedge^2\circ\std$, since the identification of the Lie
algebra of $\SO_{\rkh}(\C)$ with $\wedge^2\C^{\rkh}$ is equivariant under
$\Or_{\rkh}(\C)$. Hence
\begin{equation}\label{eq:wc-exterior-square}
 L^S(s,\pi,\Ad)=L^S(s,\Pi,\wedge^2)
 =\prod_{i=1}^{\nsum}L^S(s,\Pi_i,\wedge^2)
      \prod_{1\le i<j\le \nsum}L^S(s,\Pi_i\times\Pi_j),
\end{equation}
where the partial $L$-functions on the right are the products over
$v\notin S$ of the unramified local factors.

Let $\pi\in\Cusp^{\psiR}(\alg G)$ and let $S$ be as above. Then
\begin{equation}\label{eq:wc-adjoint}
 L^S(s,\pi,\Ad)\ \text{is holomorphic and nonzero at}\ s=1 .
\end{equation}
Indeed, the $\Pi_i$ are self-dual and pairwise inequivalent, so that the
factors $L^S(s,\Pi_i\times\Pi_j)$, $i\ne j$, are holomorphic and nonzero at
$s=1$ by \zcref[noname]{item:wc-L-RS}, and so are the factors
$L^S(s,\Pi_i,\wedge^2)$ by \zcref[noname]{item:wc-L-sym}, since
$L^S(s,\Pi_i,\Sym^2)$ has a pole at $s=1$.

\begin{definition}[\texorpdfstring{The set $\Tset(\alg G)$}{The set T(G)}]\label{def:si-typeII}
Suppose that $\alg G=\bSp(W)$. We write $\Tset(\alg G)$ for the set of
\ddata{} $\tau=\tau_1\boxplus\dots\boxplus\tau_r$ of degree $\Nd$, and
$\chi=\omega_\tau$ for the central character of $\tau$. We call $\tau$
\emph{\rgl} if $\tau_i\not\cong\chi$ for every $i$, and we write
$\Tset^{\regd}(\alg G)$ for the set of \rgl{} elements of $\Tset(\alg G)$.
Further subsets of $\Tset(\alg G)$ will be denoted by additional
decorations.
\end{definition}

The descent of \zcref{sec:ds} starts from an element of $\Tset(\alg G)$,
which is realized on the values at the origin of Eisenstein series in
\zcref{sub:si-data}. Since $\Nd+1=\rkh$ and $\chi^2=1$, the isobaric sum
$\tau\boxplus\chi$ has degree $\rkh$ and trivial central character; hence
$\tau$ is \rgl{} if and only if $\tau\boxplus\chi\in\Gset(\alg G)$. The map
$\tau\mapsto(\tau\boxplus\chi,\chi)$ is therefore a bijection of
$\Tset^{\regd}(\alg G)$ onto the set of pairs $(\Pi,\chi)$ with
$\Pi\in\Gset(\alg G)$ and $\chi$ a character that occurs among the summands
of $\Pi$: the inverse map removes $\chi$ from $\Pi$, and the remaining
isobaric sum has central character $\omega_\Pi\chi^{-1}=\chi$. The condition
$\tau_i\not\cong\chi$ only concerns the $\tau_i$ with $n_i=1$.

\subsection{The Whittaker formula}\label{sub:wc-statement}

Let $\pi\in\Cusp^{\psiR}(\alg G)$, so that $\cc\pi\in\Cusp^{\psiR^{-1}}(\alg G)$ by
\zcref{sub:wc-generic}. We say that a finite set $S$ of places of $F$
is \emph{sufficiently large} for $\pi$ if $S$ has the following properties.
\begin{itemize}
\item The set $S$ contains the infinite places and the places above $2$.
\item The hypotheses of
 \zcref{lem:wc-unramified}
 hold for every $v\notin S$, for the pairing
 $\langle\cdot,\cdot\rangle_v$, the form $\omega_N$ and the base vectors
 $e=e_v$ and $e^\vee=e_v^\vee$ of \zcref{sub:wc-generic}.
\item For every $v\notin S$ the representation $\Pi_v$ is unramified,
 and corresponds to $\pi_v$ as in
 \zcref{prop:wc-transfer}.
\end{itemize}
Such a set $S$ has the properties required in \zcref{sub:wc-transfer}, so
that $L^S(1,\pi,\Ad)$ is finite and nonzero by \eqref{eq:wc-adjoint}.

\begin{conjecture}[Whittaker coefficients]\label{conj:wc-global}
Let $\pi\in\Cusp^{\psiR}(\alg G)$, with standard transfer $\Pi$ and
$\nsum=\nsum(\pi)$. Let $S$ be sufficiently large for $\pi$, and let
$f=\bigotimes_vf_v\in V_\pi$ and
$f^\vee=\bigotimes_vf_v^\vee\in V_{\cc\pi}$ be pure tensors with
$f_v=e_v$ and $f_v^\vee=e_v^\vee$ for all $v\notin S$. Then
\begin{equation}\label{eq:wc-global}
 \whit^{\psiR}(f)\,\whit^{\psiR^{-1}}(f^\vee)
   =a_G(\Pi)\,\frac{\Delta_G^S(1)}{L^S(1,\pi,\Ad)}
       \prod_{v\in S}\Iloc(f_v,f_v^\vee),
\end{equation}
where
\[
 a_G(\Pi)=
 \begin{cases}
    2^{1-\nsum}&\text{in the symplectic case,}\\
    2^{2-\nsum}&\text{in the orthogonal case.}
 \end{cases}
\]
\end{conjecture}

Both sides of \eqref{eq:wc-global} are bilinear in $(f,f^\vee)$, so the
identity extends to finite sums of pure tensors of the indicated kind.

\begin{remark}[Independence of the choices]\label{rem:wc-S}
By \zcref{lem:wc-unramified},
the right-hand side of \eqref{eq:wc-global} does not change if a place
$w\notin S$ is added to $S$: the new factor $\Iloc[w](e_w,e_w^\vee)$ is
the quotient of the Euler factors at $w$ that are removed from
$\Delta_G^S(1)$ and $L^S(1,\pi,\Ad)$. The right-hand side does not change
either if the
factorizations, the pairings $\langle\cdot,\cdot\rangle_v$ and the
invariant differential form $\omega_N$ are replaced by other choices as in
\zcref{sub:wc-generic} for which $S$ is again sufficiently large. Indeed,
two factorizations of $V_\pi$ differ by a scalar and by isomorphisms of
the local components that map base vectors to base vectors for almost all
$v$, and similarly for $V_{\cc\pi}$. Enlarging $S$, transporting the
second choices along these isomorphisms, with which $\Iloc$ is
compatible, and absorbing the scalars into the pairing at one place of
$S$, we may assume that the factorizations are the same. The new choices
are then $a_v\langle\cdot,\cdot\rangle_v$ and $c\,\omega_N$ with
$a_v\in\C^\times$ and $c\in F^\times$, and they multiply $\Iloc$ by
$a_v\abs{c}_v$. For $v\notin S$ both pairings are one on
$(e_v,e_v^\vee)$, so that $a_v=1$, and \zcref{lem:wc-unramified}, applied
to both choices, gives $\Iloc(e_v,e_v^\vee)=\Delta_{G,v}(1)/L(1,\pi_v,\Ad)$
in both cases. This value is not zero: $L(s,\pi_v,\Ad)=L(s,\Pi_v,\wedge^2)$
(\zcref{sub:wc-transfer}) is holomorphic at $s=1$, as in
\zcref[noname]{item:wc-L-S}. Hence $\abs{c}_v=1$ for $v\notin S$, and
$\prod_{v\in S}\abs{c}_v=1$ by the product formula. Finally
\eqref{eq:wc-pet-factor}, applied to pure tensors $f$ and $f^\vee$ with
$\pet{f}{f^\vee}\ne0$, gives $\prod_{v\in S}a_v=1$.
\end{remark}

\begin{remark}[Relation to the conjecture of Lapid and Mao]
\label{rem:wc-LM}
In the symplectic case \zcref{conj:wc-global} is
\cite[Conjecture~1.2]{MR3267120}: the constant $c_\pi$ of that
conjecture is $2^{\nsum-1}$, and $c_\pi$ enters the formula
\cite[(1.2)]{MR3267120} through its inverse. The orthogonal case of
\cite[Conjecture~1.2]{MR3267120} concerns the connected group
$\bSO(V)$; there the constant attached to a \cusprep{} $\sigma$ of
$\adl{G^\circ}$ depends on whether $\sigma$ is invariant under conjugation by
a reflection. The formulation for $\bOr(V)$, in which the coefficient is
averaged over the reflection, is the one that is compatible with the theta
correspondence used in this paper. In \zcref{cor:gw-SO} we deduce the
formulation for $\bSO(V)$ from \zcref{thm:gw-main}.
\end{remark}

\begin{remark}[Characters of the component group]\label{rem:wc-twist}
Suppose that $\alg G=\bOr(V)$. The characters of $\adl R$ that extend
$\psi_N$ and are trivial on $R$ are the characters
$\psiR\cdot(\rho\circ\det)$, where $\rho$ runs over the characters of
$[\bmu_2]$. For such $\rho$ the function $\rho\circ\det$ is a character of
$\adl G$ that is trivial on $G$ and on $\adl{G^\circ}$, and
\[
 \int_{[\alg R]}f(r)\,\psiR(r)^{-1}\rho(\det r)^{-1}\,dr
   =\whit^{\psiR}\bigl(f\cdot(\rho\circ\det)\bigr)
\]
for every continuous function $f$ on $[\alg G]$, because $\rho^2=1$.
Multiplication by $\rho\circ\det$ maps a \cusprep{} $\pi$
onto the \cusprep{} $\pi\otimes(\rho\circ\det)$. This twist
changes neither the standard transfer and the adjoint $L$-function, which
are determined by the restrictions of the components $\pi_v$ to
$G^\circ_v$, nor the Petersson pairing of $f$ and $f^\vee$. Thus
\zcref{conj:wc-global} for $\pi\otimes(\rho\circ\det)$ is the
corresponding formula for the coefficients of $\pi$ with respect to
$\psiR\cdot(\rho\circ\det)$, and nothing is lost by considering only the
character $\psiR$.
\end{remark}

\begin{remark}[The orthogonal case for $\rk=1$]\label{rem:wc-binary}
Let $V$ be an anisotropic quadratic plane, a case excluded by the standing
assumption of \zcref{sub:nt-classical}. Then $\alg T=\bSO(V)$ is an
anisotropic torus, $[\bOr(V)]$ is compact, there are no proper parabolic
subgroups and $\alg N=1$. The role of a Whittaker datum is
played by a reflection $\rs\in\Or(V)$, with $\alg R=\{1,\rs\}$ and $\psiR=1$,
and the local Whittaker form is
$\Iloc(x,y)=\frac12\bigl(\langle x,y\rangle_v+\langle\pi_v(\rs)x,y\rangle_v\bigr)$,
the integral of $\langle\pi_v(r)x,y\rangle_v$ over $R_v=\{1,\rs\}$ for the
probability measure. Every irreducible
subrepresentation $\pi$ of $L^2([\bOr(V)])$ consists of functions whose
restrictions to the translates of $[\alg T]$ are combinations of a
character $\lambda$ of $[\alg T]$ and of its inverse. Let $\nsum=1$ if $\lambda^2\ne1$ and $\nsum=2$ otherwise; this is the
number of summands of the automorphic induction to $\bGL_2$ of the Hecke
character of $F(\sqrt{\disc V})$ attached to $\lambda$. Then
\[
 \whit^{\psiR}(f)\,\whit^{\psiR^{-1}}(f^\vee)
    =2^{2-\nsum}\prod_{v\in S}\Iloc(f_v,f_v^\vee)
\]
for pure tensors $f\in V_\pi$ and $f^\vee\in V_{\cc\pi}$ as in
\zcref{conj:wc-global}. This is the analog of
\eqref{eq:wc-global}, the quotient $\Delta_G^S(1)/L^S(1,\pi,\Ad)$ being
$L^S(1,\chi_V)/L^S(1,\chi_V)=1$. The identity follows from the
orthogonality of the characters of the compact group $[\alg T]$, by
expanding $f$ and $f^\vee$ along $[\alg T]$. For a hyperbolic plane $V$
the quotient $[\bOr(V)]$ has infinite volume, and there is no analogous
statement.
\end{remark}

\subsection{Change of the Whittaker datum}\label{sub:wc-transport}

Recall the group $\widetilde{\alg G}$ of similitudes and its action
\eqref{eq:nt-conj-datum} on Whittaker data. Let $h\in\widetilde{G}$
and write $\alpha=\Int(h)$, an automorphism of $\alg G$ over $F$. We
decorate with a superscript $h$ the objects attached to the conjugate
datum. Thus $\alg R^h=h^{-1}\alg Rh$ and $\psi_{R^h}=\psiR\circ\alpha$; in the notation of
\zcref{sub:nt-whittaker}, $\alg R^h=\alg R_{\wdat^h}$ and
$\psi_{R^h}=\psiRw{\wdat^h}$, where $\wdat^h$ is the datum
\eqref{eq:nt-conj-datum}. For a function $f$ on $[\alg G]$
we put $f^h=f\circ\alpha$, which is again a function on $[\alg G]$, and for a
\cusprep{} $\pi$ we put $\pi^h=\{f^h:f\in\pi\}$.

The following properties are straightforward.

\begin{lemma}[Transport of the Whittaker formula]\label{lem:cov-transport}
Let $h\in\widetilde{G}$.
\begin{enumerate}[label=\textup{(\alph*)},ref=\alph*]
\item\label{item:cov-period} For continuous functions $f,f'$ on $[\alg G]$ we
 have $\whit^{\psi_{R^h}}(f^h)=\whit^{\psiR}(f)$ and
 $\pet{f^h}{f'^h}=\pet{f}{f'}$.
\item\label{item:cov-generic} The map $\pi\mapsto\pi^h$ is a bijection
 from $\Cusp^{\psiR}(\alg G)$ onto $\Cusp^{\psi_{R^h}}(\alg G)$, and
 $\cc{\pi^h}=(\cc\pi)^h$.
\item\label{item:cov-transfer} For $\pi\in\Cusp^{\psiR}(\alg G)$ the
 representations $\pi$ and $\pi^h$ have the same standard transfer.
\item\label{item:cov-local} Let $\pi\in\Cusp^{\psiR}(\alg G)$. The local
 components of $\pi^h$ are $\pi_v\circ\alpha$, on the spaces
 $V_{\pi_v}$. If the local Whittaker forms of $\pi^h$ are formed with
 the pairings $\langle\cdot,\cdot\rangle_v$ and with the differential
 form $\alpha^*\omega_N$ on $h^{-1}\alg Nh$, they coincide with those of
 $\pi$.
\end{enumerate}
Consequently \zcref{conj:wc-global} holds for $\pi$ and $\psiR$ if and only if the conjecture holds for $\pi^h$ and $\psi_{R^h}$.
\end{lemma}

By \zcref{lem:nt-transitive,lem:cov-transport}, it suffices to prove
\zcref{conj:wc-global} for a single Whittaker datum $(\alg N,\wl)$ and for
all $\pi$. We shall use this
freedom to work with the Whittaker datum of the descent
(\zcref{sub:ds-datum}) and with the Whittaker data of \zcref{sub:th-coord}.

\begin{remark}[Change of the additive character]\label{rem:wc-change-psi}
Let $a\in F^\times$. The pairs $(\psi,\wl)$ and
$(\psi_a,a^{-1}\wl)$ define the same character $\psi_N$, hence the
same Whittaker coefficient. The local measures $\meas{\omega_N}_{\psi_v}$
and $\meas{\omega_N}_{\psi_{a,v}}$ differ by the factor
$\abs{a}_v^{\dim \alg N/2}$, by \eqref{eq:nt-form-scaling}. The product of these
factors over a set $S$ of places that contains all $v$ with $\abs{a}_v\ne1$
is one. Thus \zcref{conj:wc-global} does not depend on the choice of
$\psi$ either.
\end{remark}

\section{The main result}\label{sec:gw}

We keep the notation of \zcref{sec:notation,sec:global}. The following
theorem is the main result of the paper.

\begin{theorem}[The global Whittaker formula]\label{thm:gw-main}
Let $\alg G$ be $\bSp(W)$ or $\bOr(V)$, as in \zcref{sub:nt-classical}, and
let $\pi\in\Cusp^{\psiR}(\alg G)$. Suppose that $\pi_v$ is tempered for
every archimedean place $v$. Then \zcref{conj:wc-global} holds for $\pi$.
\end{theorem}

The components of $\pi$ at the finite places are not restricted. One can
show that the hypothesis at the archimedean places is automatically
satisfied when the summands of the standard transfer of $\pi$ have degree at most two.

\subsection{Special orthogonal groups}\label{sub:gw-SO}

Before saying more about the proof of \zcref{thm:gw-main} we explain how it implies,
for representations that are tempered at the archimedean places,
the orthogonal case of \cite[Conjecture~1.2]{MR3267120} which is formulated for
the connected group $\bSO(V)$.

Let $\alg G=\bOr(V)$ and let $\rs\in R$ be a reflection. The definitions of
\zcref{sub:wc-coeff,sub:wc-generic} apply to the connected group
$\alg G^\circ$, with $\alg N$ and $\psi_N$ in place of $\alg R$ and $\psiR$:
the coefficient is $\whit^{\psi_N}(f)=\int_{[\alg N]}f(u)\psi_N(u)^{-1}\,du$,
$\Cusp^{\psi_N}(\alg G^\circ)$ is the set of strongly $\psi_N$-generic
\cuspreps{} of $\adl{G^\circ}$, and the $\psi_N$-generic cuspidal spectrum
of $\alg G^\circ$ is multiplicity free. We write $(\cdot,\cdot)_{G^\circ}$
for the Petersson pairing on $[\alg G^\circ]$. Let
$\sigma\in\Cusp^{\psi_N}(\alg G^\circ)$, with factorizations, base vectors
$e_v$ and $e_v^\vee$ and pairings $\langle\cdot,\cdot\rangle_v$ as in
\zcref{sub:wc-generic}. For every place $v$ let $I_{\sigma_v}$ be the form
\eqref{eq:wc-local-conn} with $\sigma_v$ in place of $\sigma^\circ$, formed
with $\langle\cdot,\cdot\rangle_v$ and $du_v$. Since $\whit^{\psi_N}$ does
not vanish on $V_\sigma$, \cite[Theorems~1.1 and~6.1]{CPS11} and
\cite[Theorem~(4.4)]{MR623137} give the standard transfer
$\Pi\in\Gset(\alg G)$ of $\sigma$, characterized as in
\zcref{prop:wc-transfer}, and we define $\nsum$, $L^S(s,\sigma,\Ad)$ and
$\Delta_G^S(1)$ as in \zcref{sub:wc-transfer}. We say that a finite set $S$
of places is \emph{sufficiently large} for $\sigma$ if it contains the
archimedean places and if, for every $v\notin S$, the data $\alg G^\circ$,
$\sigma_v$ and $\psi_{N,v}$ are unramified with respect to a hyperspecial
maximal compact subgroup $K_v^\circ$ of $G^\circ_v$ such that $N_v\cap
K_v^\circ$ has volume one for $du_v$, the vectors $e_v$ and $e_v^\vee$ are
fixed by $K_v^\circ$, $\langle e_v,e_v^\vee\rangle_v=1$, and $\Pi_v$ is
unramified and corresponds to $\sigma_v$ as in \zcref{prop:wc-transfer}.
Finally, we put
\[
 \sigma^\rs=\{\phi\circ\Int(\rs):\phi\in\sigma\},\qquad
 (\phi\circ\Int(\rs))(h)=\phi(\rs h\rs).
\]

\begin{corollary}[Special orthogonal groups]\label{cor:gw-SO}
Let $\sigma\in\Cusp^{\psi_N}(\alg G^\circ)$ be such that $\sigma_v$ is
tempered for every archimedean place $v$, and let $S$ be sufficiently large
for $\sigma$. Then for all pure tensors $\phi=\bigotimes_v\phi_v\in
V_\sigma$ and $\phi^\vee=\bigotimes_v\phi_v^\vee\in V_{\cc\sigma}$ with
$\phi_v=e_v$ and $\phi_v^\vee=e_v^\vee$ for all $v\notin S$,
\begin{equation}\label{eq:gw-SO}
 \whit^{\psi_N}(\phi)\,\whit^{\psi_N^{-1}}(\phi^\vee)
 =c_\sigma^{-1}\,\frac{\Delta_G^S(1)}{L^S(1,\sigma,\Ad)}
   \prod_{v\in S}I_{\sigma_v}(\phi_v,\phi_v^\vee),\qquad
 c_\sigma=\begin{cases}2^{\nsum-2}&\text{if }\sigma^\rs=\sigma,\\
                       2^{\nsum-1}&\text{otherwise.}\end{cases}
\end{equation}
\end{corollary}

The Petersson pairing \cite[(3.1)]{MR3267120} is
$\vol([\alg G^\circ])$ times $(\cdot,\cdot)_{G^\circ}$, and
$\prod_{v\in S}du_v$ is the measure on $\alg N(F_S)$ used in
\cite[\S3]{MR3267120}. Hence \eqref{eq:gw-SO} is \cite[(3.3)]{MR3267120}
with $c^{\psi_N}_\sigma=c_\sigma$, which is the value predicted by
\cite[Conjecture~1.2]{MR3267120}; the outer involution $\theta$ there is
$\Int(\rs)$. By Step~1 of the proof below, $\sigma^\rs$ lies in
$\Cusp^{\psi_N}(\alg G^\circ)$, so that $\sigma^\rs=\sigma$ if and only if
$\sigma^\rs$ is equivalent to $\sigma$, and $\sigma^\rs$ does not depend on
the choice of $\rs$, since any two reflections in $R$ are conjugate by an
element of $N$
(\zcref{lem:nt-reflection}\zcref[noname]{item:nt-refl-unique}).

The proof rests on the following local lemma, in which we use the local
setting of \zcref{sub:wc-local}.

\begin{lemma}[Induction from $\bSO(V)$ to $\bOr(V)$]\label{lem:gw-ind}
Let $\alg G=\bOr(V)$ over $\lf$ and let $\rs\in R$ be a reflection. Let
$\sigma\in\Irr G^\circ$ be $\psi_N$-generic, with a $G^\circ$-invariant
pairing $\langle\cdot,\cdot\rangle$ on $V_\sigma\times V_{\sigma^\vee}$,
and suppose that $\sigma$ is tempered if $\lf$ is archimedean. Let
$\tilde I$ be the representation of $G$ by right translation on the space
of functions $\Phi\colon G\to V_\sigma$ such that
$\Phi(hg)=\sigma(h)\Phi(g)$ for $h\in G^\circ$, define $\tilde I^\vee$ in
the same way with $\sigma^\vee$, and put
\[
 \langle\Phi,\Phi'\rangle=\frac12\sum_{a\in\{1,\rs\}}\langle\Phi(a),\Phi'(a)\rangle,
 \qquad
 \Phi^\natural=\tfrac12\bigl(\Phi(1)+\Phi(\rs)\bigr)
\]
for $\Phi\in\tilde I$ and $\Phi'\in\tilde I^\vee$, and similarly
$\Phi'^\natural$. Let $I_\sigma$ be the form \eqref{eq:wc-local-conn} with
$\sigma$ in place of $\sigma^\circ$.
\begin{enumerate}[label=\textup{(\alph*)},ref=\alph*]
\item\label{item:gw-ind-gen} The representation $\tilde I$ is the direct
 sum of one or two inequivalent irreducible representations, exactly one
 of which, $\pi^+$, is $\psiR$-generic. The pairing identifies the
 contragredient of $\pi^+$ with a direct summand $\pi^{+\vee}$ of
 $\tilde I^\vee$, and it vanishes on the product of $\pi^+$ with the other
 summand of $\tilde I^\vee$, if there is one. If $\lambda$ spans
 $\Hom_N(\sigma,\psi_N)$, then
 $\Lambda(\Phi)=\lambda(\Phi(1))+\lambda(\Phi(\rs))=2\lambda(\Phi^\natural)$
 spans $\Hom_R(\tilde I,\psiR)$.
\item\label{item:gw-ind-form} For $\Phi\in\pi^+$ and $\Phi'\in\pi^{+\vee}$,
 \[
  I_{\pi^+}(\Phi,\Phi')=I_\sigma(\Phi^\natural,\Phi'^\natural),
 \]
 where $I_{\pi^+}$ is formed with the restriction of the pairing.
\end{enumerate}
In the archimedean case the functionals are required to be continuous.
\end{lemma}

\begin{proof}
\zcref[noname]{item:gw-ind-gen} The map $\Phi\mapsto(\Phi(1),\Phi(\rs))$
identifies the restriction of $\tilde I$ to $G^\circ$ with
$\sigma\oplus\sigma^\rs$, where $\sigma^\rs=\sigma\circ\Int(\rs)$, and
$\tilde I(\rs)$ interchanges the two components. By Frobenius reciprocity
$\End_G(\tilde I)\cong\Hom_{G^\circ}(\sigma,\sigma\oplus\sigma^\rs)$ has
dimension one or two. Since $G^\circ$ has finite index in $G$, the
representation $\tilde I$ is semisimple, and therefore $\tilde I$ is
irreducible or the sum of two inequivalent irreducible representations. The
pairing is $G$-invariant and nondegenerate, so that it identifies
$\tilde I^\vee$ with the contragredient of $\tilde I$. Since the summands of
$\tilde I$ are inequivalent, the pairing vanishes on the product of a summand of $\tilde I$ with every summand of
$\tilde I^\vee$ that is not the contragredient of the first. This proves
the second assertion. For $u\in N$ we have
$\Phi(\rs u)=\sigma(\rs u\rs)\Phi(\rs)$ and $\psi_N(\rs u\rs)=\psi_N(u)$.
Hence an element of $\Hom_N(\tilde I,\psi_N)$ is of the form
$\Phi\mapsto\lambda_1(\Phi(1))+\lambda_2(\Phi(\rs))$ with
$\lambda_1,\lambda_2\in\Hom_N(\sigma,\psi_N)$, and it is invariant under
$\tilde I(\rs)$, that is, lies in $\Hom_R(\tilde I,\psiR)$, if and only if
$\lambda_1=\lambda_2$. Thus $\Hom_R(\tilde I,\psiR)$ is the line spanned by
$\Lambda$, and exactly one summand of $\tilde I$ is $\psiR$-generic.

\zcref[noname]{item:gw-ind-form} Let $c(g)=\langle\tilde
I(g)\Phi,\Phi'\rangle=\frac12\sum_a\langle\Phi(ag),\Phi'(a)\rangle$, where
$a$ runs over $\{1,\rs\}$. For $h\in G^\circ$ and $a,b\in\{1,\rs\}$ we have
$\Phi(ahb)=\sigma(aha)\Phi(ab)$, so that
\[
 c(hb)=\frac12\sum_a\bigl\langle\sigma(aha)\Phi(ab),\Phi'(a)\bigr\rangle .
\]
Let $J(f)=\stint_Nf(u)\psi_N(u)^{-1}\,du$ if $\lf$ is nonarchimedean, and
$J=\mathcal P_{G^\circ}$ (\zcref{lem:th-reg}) if $\lf$ is archimedean.
Then $J\bigl(\langle\sigma(\cdot)x,y\rangle\bigr)=I_\sigma(x,y)$, by
definition, respectively by
\zcref{lem:th-reg}\zcref[noname]{item:th-reg-coeff}. Moreover
$J(f\circ\Int(\rs))=J(f)$. In the nonarchimedean case this holds because
the substitution $u\mapsto\rs u\rs$ preserves $du$ and $\psi_N$ and
permutes the compact open subgroups of $N$. In the archimedean case the
same substitution gives it for $f\in\mathcal C(G^\circ)$, and
$f\mapsto f\circ\Int(\rs)$ is continuous on $\mathcal C^w(G^\circ)$:
computing $\Xi_{G^\circ}$ with a maximal compact subgroup normalized by
$\rs$, which exists because $\rs$ lies in a maximal compact subgroup of $G$,
we have $\Xi_{G^\circ}\circ\Int(\rs)=\Xi_{G^\circ}$, as $\rs$ also
normalizes $B^\circ$, and $\sigma_{G^\circ}\circ\Int(\rs)$ is again a
log-norm. The assertion then follows from the uniqueness of the extension in
\zcref{lem:th-reg}\zcref[noname]{item:th-reg-ext}. Consequently
\[
 J\bigl(\restr{c(\cdot\,b)}{G^\circ}\bigr)
 =\frac12\sum_aI_\sigma\bigl(\Phi(ab),\Phi'(a)\bigr)
 \qquad(b\in\{1,\rs\}).
\]
On the other hand,
$I_{\pi^+}(\Phi,\Phi')=\frac12\sum_bJ\bigl(\restr{c(\cdot\,b)}{G^\circ}\bigr)$:
in the nonarchimedean case by \eqref{eq:wc-local-o} and
\eqref{eq:wc-local-conn}, and in the archimedean case by the
last assertion of \zcref{lem:th-reg}, since $\pi^+$ is tempered, its
restriction to $G^\circ$ being a sum of tempered representations. Hence
$I_{\pi^+}(\Phi,\Phi')=\frac14\sum_{a,b}I_\sigma(\Phi(ab),\Phi'(a))
=I_\sigma(\Phi^\natural,\Phi'^\natural)$, because $ab$ runs over
$\{1,\rs\}$ when $b$ does.
\end{proof}

\begin{proof}[Proof of \zcref{cor:gw-SO}]
Recall from \zcref{sub:nt-whittaker} that $\Esym=\{1,\rs\}$, so that
$\adl G=\adl{G^\circ}\rtimes\adl\Esym$, $\adl R=\adl N\rtimes\adl\Esym$
and $\psiR(ue)=\psi_N(u)$ for $u\in\adl N$ and $e\in\adl\Esym$. The compact
group $\adl\Esym$ carries the probability measure.

\emph{Step 1: conjugation by $\rs$.} The automorphism $\Int(\rs)$ preserves
$\alg G^\circ$, $\alg N$ and $\psi_N$, maps $\alg N_L$ to $\alg N_{\rs L}$
for every isotropic subspace $L$, and preserves the probability measures on
$[\alg G^\circ]$ and $[\alg N]$. Hence $\phi\mapsto\phi\circ\Int(\rs)$ is a
unitary involution of $\Lcusp([\alg G^\circ])$, the Whittaker function of
$\phi\circ\Int(\rs)$ is $g\mapsto\wfn{\psi_N}{\phi}(\rs g\rs)$, and
\begin{equation}\label{eq:gw-SO-s}
 \whit^{\psi_N}(\phi\circ\Int(\rs))=\whit^{\psi_N}(\phi).
\end{equation}
Therefore the involution preserves $\Acusp(\alg G^\circ)_{\psi_N,0}$, and
$\sigma^\rs\in\Cusp^{\psi_N}(\alg G^\circ)$. Since the $\psi_N$-generic
cuspidal spectrum is multiplicity free, either $\sigma^\rs=\sigma$ or
$\sigma^\rs$ is orthogonal to $\sigma$.

\emph{Step 2: local data.} By the uniqueness of local Whittaker
functionals there are $\lambda_v\in\Hom_{N_v}(\sigma_v,\psi_{N,v})$ and
$\lambda_v^\vee\in\Hom_{N_v}(\sigma_v^\vee,\psi_{N,v}^{-1})$, continuous
at the archimedean places, such that
$\whit^{\psi_N}(\phi)=\prod_v\lambda_v(\phi_v)$ and
$\whit^{\psi_N^{-1}}(\phi^\vee)=\prod_v\lambda_v^\vee(\phi_v^\vee)$ for all
pure tensors, and $\lambda_v(e_v)=\lambda_v^\vee(e_v^\vee)=1$ for almost all
$v$. By \cite[Proposition~2.14]{MR3267120},
$I_{\sigma_w}(e_w,e_w^\vee)=\Delta_{G,w}(1)/L(1,\sigma_w,\Ad)$ for
$w\notin S$, so that the right-hand side of \eqref{eq:gw-SO} does not change
when $S$ is enlarged. We may therefore assume that $S$ contains the places
above $2$, and that for $v\notin S$ we have
$\lambda_v(e_v)=\lambda_v^\vee(e_v^\vee)=1$ and $K_v^\circ=K_v\cap G^\circ_v$
for a hyperspecial maximal compact subgroup $K_v$ of $G_v$ that contains
$\rs$.

For every $v$ let $\tilde I_v$, $\tilde I_v^\vee$, $\pi_v^+$,
$\pi_v^{+\vee}$ and $\Lambda_v$ be as in \zcref{lem:gw-ind}, formed with
$\sigma_v$, $\langle\cdot,\cdot\rangle_v$ and $\lambda_v$; the lemma
applies, since $\sigma_v$ is $\psi_N$-generic and is tempered if $v$ is
archimedean. For $v\notin S$ let $\Phi_v^0\in\tilde I_v$ and
$\Phi_v^{0\vee}\in\tilde I_v^\vee$ be the $K_v$-fixed vectors with
$\Phi_v^0(1)=e_v$ and $\Phi_v^{0\vee}(1)=e_v^\vee$; then
$\Phi_v^0(\rs)=e_v$ and $\Phi_v^{0\vee}(\rs)=e_v^\vee$. The $K_v$-fixed
vectors of $\tilde I_v$ form the line spanned by $\Phi_v^0$, which
therefore lies in one summand of $\tilde I_v$; since
$\Lambda_v(\Phi_v^0)=2$, this summand is $\pi_v^+$. Since
$\langle\Phi_v^0,\Phi_v^{0\vee}\rangle=1$, similarly
$\Phi_v^{0\vee}\in\pi_v^{+\vee}$.

\emph{Step 3: automorphic induction.} For a pure tensor
$\Phi=\bigotimes_v\Phi_v$ in the restricted tensor product
$\bigotimes'_v\tilde I_v$ with respect to the vectors $\Phi_v^0$, and for
$g\in\adl G$, put $\Phi(g)=\bigotimes_v\Phi_v(g_v)\in V_\sigma$ and
\[
 F_\Phi(g)=\Phi(g)(1)+\Phi(\rs g)(1),
\]
and extend $\Phi\mapsto F_\Phi$ linearly. Since $\Phi(hg)=\sigma(h)\Phi(g)$
for $h\in\adl{G^\circ}$, the function $g\mapsto\Phi(g)(1)$ is left
$G^\circ$-invariant, and $F_\Phi$ is left $G$-invariant because
$G=G^\circ\sqcup\rs G^\circ$. The function $F_\Phi$ is a cusp form: for a
nonzero isotropic
subspace $L$,
\[
 \int_{[\alg N_L]}F_\Phi(ug)\,du=\int_{[\alg N_L]}\Phi(g)(u)\,du
 +\int_{[\alg N_L]}\Phi(\rs g)(\rs u\rs)\,du=0,
\]
because $\Phi(g)$ and $\Phi(\rs g)$ are cusp forms on $[\alg G^\circ]$. The
map $\Phi\mapsto F_\Phi$ is $\adl G$-equivariant. We define $F_{\Phi'}$ in
the same way for $\Phi'\in\bigotimes'_v\tilde I_v^\vee$, with $\cc\sigma$
and the vectors $\Phi_v^{0\vee}$. Finally we put
$\Phi^\natural=\bigotimes_v\Phi_v^\natural$, so that
$\Phi^\natural=\int_{\adl\Esym}\Phi(e)\,de$, and similarly
$\Phi'^\natural$.

\emph{Step 4: unfolding.} The map $(h,e)\mapsto he$ induces a bijection of
$[\alg G^\circ]\times\adl\Esym$ onto $G^\circ\backslash\adl G$, under which
right translation by $h'\in\adl{G^\circ}$ becomes right translation by
$eh'e$ on the fiber over $e$, and right translation by $e'\in\adl\Esym$
becomes right translation on $\adl\Esym$. Hence twice the product of the
probability measures is the invariant measure on $G^\circ\backslash\adl G$
that lies over the probability measure on $[\alg G]$, and since
$G^\circ\backslash G=\Esym$,
\[
 \int_{[\alg G]}\sum_{\gamma\in\Esym}H(\gamma g)\,dg
 =2\int_{\adl\Esym}\int_{[\alg G^\circ]}H(he)\,dh\,de
\]
for integrable functions $H$ on $G^\circ\backslash\adl G$. Similarly,
$\int_{[\alg R]}\sum_{\gamma\in\Esym}H(\gamma r)\,dr
=2\int_{\adl\Esym}\int_{[\alg N]}H(ue)\,du\,de$ for integrable functions $H$
on $N\backslash\adl R$. We apply the second identity to
$H(r)=\Phi(r)(1)\psiR(r)^{-1}$, using $\psiR(\rs r)=\psiR(r)$ and
$\Phi(ue)(1)=\Phi(e)(u)$, and the first to $H(g)=\Phi(g)(1)F_{\Phi'}(g)$,
using $F_{\Phi'}(he)=\Phi'(e)(h)+\Phi'(\rs e)(\rs h\rs)$. This gives
\begin{equation}\label{eq:gw-SO-whit}
 \whit^{\psiR}(F_\Phi)=2\int_{\adl\Esym}\whit^{\psi_N}(\Phi(e))\,de
 =2\,\whit^{\psi_N}(\Phi^\natural),
\end{equation}
similarly $\whit^{\psiR^{-1}}(F_{\Phi'})=2\,\whit^{\psi_N^{-1}}(\Phi'^\natural)$,
and
\begin{equation}\label{eq:gw-SO-pet}
 \pet{F_\Phi}{F_{\Phi'}}=2\int_{\adl\Esym}\Bigl(\bigl(\Phi(e),\Phi'(e)\bigr)_{G^\circ}
 +\bigl(\Phi(e),\Phi'(\rs e)\circ\Int(\rs)\bigr)_{G^\circ}\Bigr)\,de .
\end{equation}
By \eqref{eq:wc-pet-factor} for $\alg G^\circ$, the integral of the first
term is $\prod_v\langle\Phi_v,\Phi'_v\rangle$, with the pairings of
\zcref{lem:gw-ind}.

\emph{Step 5: the Petersson pairing.} Suppose first that
$\sigma^\rs\ne\sigma$. Then $\Phi'(\rs e)\circ\Int(\rs)$ lies in
$V_{\cc{\sigma^\rs}}$, so that the second term in \eqref{eq:gw-SO-pet}
vanishes by Step~1, and $\pet{F_\Phi}{F_{\Phi'}}=2\prod_v\langle\Phi_v,\Phi'_v\rangle$.

Suppose now that $\sigma^\rs=\sigma$. Let $T$ and $T'$ be the involutions
$\phi\mapsto\phi\circ\Int(\rs)$ of $V_\sigma$ and of $V_{\cc\sigma}$. Then
$T\sigma(h)=\sigma(\rs h\rs)T$, similarly for $T'$, and
$(T\phi,T'\phi')_{G^\circ}=(\phi,\phi')_{G^\circ}$ by Step~1. Moreover
$\sigma_v^\rs\cong\sigma_v$ for every $v$, so that, by \zcref{lem:gw-ind}
and its proof, $\Psi\mapsto\Psi(1)$ is a $\adl{G^\circ}$-equivariant
isomorphism of $\bigotimes'_v\pi_v^+$ onto $V_\sigma$, and similarly for
$\bigotimes'_v\pi_v^{+\vee}$ and $V_{\cc\sigma}$. Through these isomorphisms
the action of $\rs$ becomes involutions $\tau$ of $V_\sigma$ and $\tau'$ of
$V_{\cc\sigma}$, given by $\tau(\Psi(1))=\Psi(\rs)$ and
$\tau'(\Psi'(1))=\Psi'(\rs)$, which satisfy the same intertwining relations
as $T$ and $T'$. By Schur's lemma $\tau=\pm T$ and $\tau'=\pm T'$. Choose
$\Psi_v\in\pi_v^+$ fixed by $\rs$ with $\Lambda_v(\Psi_v)\ne0$, and
$\Psi_v=\Phi_v^0$ for $v\notin S$; this is possible because $\Lambda_v$ is
invariant under $\rs$ (\zcref{lem:gw-ind}\zcref[noname]{item:gw-ind-gen})
and $\rs\in K_v$. Then $\phi=\Psi(1)=\Psi^\natural$ is fixed by $\tau$, and
$\whit^{\psi_N}(\phi)=\prod_v\frac12\Lambda_v(\Psi_v)\ne0$, whereas
$\whit^{\psi_N}(T\phi)=\whit^{\psi_N}(\phi)$ by \eqref{eq:gw-SO-s}. Hence
$\tau=T$. By Schur's lemma the invariant pairing
$\prod_v\langle\Psi_v,\Psi'_v\rangle$ is a nonzero multiple of
$(\Psi(1),\Psi'(1))_{G^\circ}$. It is invariant under $\rs$, and since
$(T\phi,\pm T'\phi')_{G^\circ}=\pm(\phi,\phi')_{G^\circ}$, we get
$\tau'=T'$. Applied to the translates $\Phi'(\cdot\,e)$, this gives
$\Phi'(\rs e)=T'(\Phi'(e))$, that is,
$\Phi'(\rs e)\circ\Int(\rs)=\Phi'(e)$, for $e\in\adl\Esym$, and
\eqref{eq:gw-SO-pet} gives $\pet{F_\Phi}{F_{\Phi'}}=4\prod_v\langle\Phi_v,\Phi'_v\rangle$.

Put $m=2$ if $\sigma^\rs\ne\sigma$ and $m=4$ if $\sigma^\rs=\sigma$. Then
in both cases
\begin{equation}\label{eq:gw-SO-m}
 \pet{F_\Phi}{F_{\Phi'}}=m\prod_v\langle\Phi_v,\Phi'_v\rangle
 \qquad\Bigl(\Phi\in{\textstyle\bigotimes'_v}\pi_v^+,\
 \Phi'\in{\textstyle\bigotimes'_v}\pi_v^{+\vee}\Bigr).
\end{equation}

\emph{Step 6: the representation of $\adl G$.} Let $M$ and $M'$ be the images of
$\bigotimes'_v\pi_v^+$ and $\bigotimes'_v\pi_v^{+\vee}$ under
$\Phi\mapsto F_\Phi$ and $\Phi'\mapsto F_{\Phi'}$. By
\eqref{eq:gw-SO-whit}, $\whit^{\psiR}(F_\Phi)=2\prod_v\lambda_v(\Phi_v^\natural)$,
and $\lambda_v(\Phi_v^\natural)=\frac12\Lambda_v(\Phi_v)$ does not vanish
identically on $\pi_v^+$. Hence $\whit^{\psiR}$ does not vanish on $M$. In
particular $M\ne0$, and since $\bigotimes'_v\pi_v^+$ is irreducible, $M$ is
an irreducible invariant space of cusp forms, equivalent to
$\bigotimes'_v\pi_v^+$. Let $\pi$ be its closure, a \cusprep{} of $\adl G$.
Complex conjugation maps $M'$ into $M$: the complex conjugate of
$F_{\Phi'}$ is $F_{\bar\Phi'}$, where $\bar\Phi'$ takes values in $V_\sigma$
and its local components lie in the complex conjugates of the
$\pi_v^{+\vee}$, which are $\psiR$-generic summands of $\tilde I_v$, hence
equal to $\pi_v^+$ (\zcref{lem:gw-ind}\zcref[noname]{item:gw-ind-gen}).
Thus $M'\subset V_{\cc\pi}$.

We show that $\pi\in\Cusp^{\psiR}(\alg G)$. Suppose first that
$\sigma^\rs\ne\sigma$. For almost all $v$ the representation $\pi_v^+$ is
unramified and its restriction to $G_v^\circ$ contains $\sigma_v$, so that
$\pi$ has the generic elliptic parameter $\Pi$. By multiplicity one in the
discrete spectrum of $\alg G$ \cite[Theorem~2.6]{MR4956977}, $\pi$ is the
whole isotypic component of its class in $\Lcusp([\alg G])$. This is the
only use of \cite{MR4956977}. Since the orthogonal projection onto
$\Lcusp([\alg G])_{\psiR}$ commutes with $\adl G$, $\pi$ is either contained
in $\Lcusp([\alg G])_{\psiR}$ or in the closure of
$\Acusp(\alg G)_{\psiR,0}$, and the second is excluded since $\whit^{\psiR}$
does not vanish on $M$ (\zcref{sub:wc-generic}).

Suppose now that $\sigma^\rs=\sigma$. By \zcref{sub:wc-generic} and the
finiteness of multiplicities, it suffices to show that $M$ is orthogonal to
$\iota(\Psi)$ for every $\adl G$-equivariant map $\iota$ from
$\bigotimes'_v\pi_v^+$ to $\Acusp(\alg G)_{\psiR,0}$ and every $\Psi$. Put
$\ell(\Psi)=\whit^{\psi_N}(\restr{\iota(\Psi)}{[\alg G^\circ]})$. By Step~5,
the restriction of $\bigotimes'_v\pi_v^+$ to $\adl{G^\circ}$ is equivalent
to $\sigma$, so that, by the uniqueness of Whittaker functionals, $\ell$ is
a multiple of the functional $\Psi\mapsto\whit^{\psiR}(F_\Psi)$, which is
invariant under $\adl\Esym$. Hence $\ell$ is invariant under $\adl\Esym$,
and, unfolding as in Step~4,
\[
 0=\whit^{\psiR}(\iota(\Psi))=\int_{\adl\Esym}\ell(\Psi(\cdot\,e))\,de
 =\ell(\Psi).
\]
Applied to the translates of $\Psi$, this shows that the restrictions of
the functions $\iota(\Psi)(\cdot\,e)$ to $[\alg G^\circ]$ lie in
$\Acusp(\alg G^\circ)_{\psi_N,0}$, and they are therefore orthogonal to
$V_\sigma$, since $\sigma$ is strongly generic. As in Step~4, the inner
product of $F_\Phi$ and $\iota(\Psi)$ in $L^2([\alg G])$ is twice the
integral over $\adl\Esym$ of the inner products of $\Phi(e)$ and these
restrictions in $L^2([\alg G^\circ])$, and therefore vanishes. Thus
$\pi\in\Cusp^{\psiR}(\alg G)$ in this case as well.
Therefore $\Phi\mapsto F_\Phi$ and
$\Phi'\mapsto F_{\Phi'}$ are factorizations of $\pi$ and $\cc\pi$ as in
\zcref{sub:nt-reps}, with local components $\pi_v^+$ and $\pi_v^{+\vee}$
and base vectors $\Phi_v^0$ and $\Phi_v^{0\vee}$.

\emph{Step 7: conclusion.} We use the restrictions of the pairings of
\zcref{lem:gw-ind} to $\pi_v^+\times\pi_v^{+\vee}$, except at one place
$v_0\in S$, where we multiply the pairing by $m$. By \eqref{eq:gw-SO-m} they
satisfy \eqref{eq:wc-pet-factor}, and
$\langle\Phi_v^0,\Phi_v^{0\vee}\rangle=\langle e_v,e_v^\vee\rangle_v=1$
for $v\notin S$. For $v\notin S$ the representation $\pi_v^+$ has the
$K_v$-fixed vector $\Phi_v^0$, and its restriction to $G_v^\circ$ contains
$\sigma_v$. Hence $\Pi$ is the standard transfer of $\pi$
(\zcref{prop:wc-transfer}), $L^S(s,\pi,\Ad)=L^S(s,\sigma,\Ad)$, and $S$ is
sufficiently large for $\pi$. The archimedean components of $\pi$ are
tempered. By \zcref{thm:gw-main}, \eqref{eq:gw-SO-whit} and
\zcref{lem:gw-ind}\zcref[noname]{item:gw-ind-form}, for pure tensors
$\Phi\in\bigotimes'_v\pi_v^+$ and $\Phi'\in\bigotimes'_v\pi_v^{+\vee}$ with
$\Phi_v=\Phi_v^0$ and $\Phi'_v=\Phi_v^{0\vee}$ for $v\notin S$,
\[
 4\,\whit^{\psi_N}(\Phi^\natural)\,\whit^{\psi_N^{-1}}(\Phi'^\natural)
 =2^{2-\nsum}\,m\,\frac{\Delta_G^S(1)}{L^S(1,\sigma,\Ad)}
   \prod_{v\in S}I_{\sigma_v}\bigl(\Phi_v^\natural,(\Phi'_v)^\natural\bigr),
\]
the factor $m$ coming from the pairing at $v_0$. Since
$2^{-\nsum}m=c_\sigma^{-1}$, this is \eqref{eq:gw-SO} for
$\phi=\Phi^\natural$ and $\phi^\vee=\Phi'^\natural$.

For $v\in S$, and the other components fixed, both sides of
\eqref{eq:gw-SO} are elements of $\Hom_{N_v}(\sigma_v,\psi_{N,v})$ as
functions of $\phi_v$ (for the right-hand side by the equivariance of
$I_{\sigma_v}$ noted before \eqref{eq:wc-local-o}, and by
\zcref{lem:th-reg}\zcref[noname]{item:th-reg-coeff} for the continuity at
the archimedean places), and similarly elements of
$\Hom_{N_v}(\sigma_v^\vee,\psi_{N,v}^{-1})$ as functions of $\phi_v^\vee$.
Hence both sides are multiples of
$\prod_{v\in S}\lambda_v(\phi_v)\lambda_v^\vee(\phi_v^\vee)$, and it
suffices to find $\Phi$ and $\Phi'$ as above with
$\whit^{\psi_N}(\Phi^\natural)\,\whit^{\psi_N^{-1}}(\Phi'^\natural)\ne0$. Such
$\Phi$ exist by \zcref{lem:gw-ind}\zcref[noname]{item:gw-ind-gen}, and such
$\Phi'$ exist since otherwise $\whit^{\psiR^{-1}}$ would vanish on $M'$, by
\eqref{eq:gw-SO-whit}, and $M'$, being invariant, would be contained in
$\Acusp(\alg G)_{\psiR^{-1},0}$, which is orthogonal to $V_{\cc\pi}$
(\zcref{sub:wc-generic}).
\end{proof}

\subsection{Structure of the proof}\label{sub:gw-structure}

The proof of \zcref{thm:gw-main} occupies the rest of the paper. By
\zcref{lem:nt-transitive,lem:cov-transport} it suffices to prove
\zcref{conj:wc-global} for one Whittaker datum. The argument has three stages, which
correspond to \zcref{part:descent,part:reduction,part:local}.

\paragraph{\zcref{part:descent}: the descent.} Let $\alg G=\bSp(W)$, and
let $\pi\in\Cusp^{\psiR}(\alg G)$ be such that a character $\chi$ occurs
among the summands of its standard transfer. The isobaric sum $\tau$ of the
remaining summands is a \rgl{} \ddatum{} (\zcref{def:si-typeII}), and
$\pi$ is the descent $\pi_\tau$ of $\tau$: the space of the Fourier--Jacobi
coefficients of the residues of the Eisenstein series on a metaplectic
group of twice the rank that are attached to $\tau$
(\zcref{sec:mp,sec:si,sec:ds} and \zcref{thm:uf-ident}). The Whittaker
coefficient and the Petersson pairing of the descent are unfolded in
\zcref{sec:uf}. In \zcref{sec:dp} these unfoldings are used to reduce
\zcref{conj:wc-global} for $\pi_\tau$ to the identity
$\prod_vc_v=1$ for certain local constants $c_v$
(\zcref{thm:dp-reduction}). The constant $c_v$ depends only on local data: it is defined for every \dgood{} representation of a general linear
group over a local field (\zcref{sub:nt-good}).

\paragraph{\zcref{part:reduction}: reduction to a local statement.} The
value of the local constant is the subject of the local identity,
\zcref{thm:dp-local}. In \zcref{sec:rd} we define the local constant in
the local setting, state the local identity, and deduce
\zcref{conj:wc-global} for the symplectic descents. The theta
correspondence (\zcref{sec:th}) reduces the
orthogonal case, and the symplectic case in which no character occurs in
the standard transfer, to the symplectic descents of
\zcref{part:descent}; the local input of this reduction, the comparison of
the local Whittaker forms under the local theta correspondence, is proved in
\zcref{sec:tl}. In \zcref{sec:pf} we deduce \zcref{thm:gw-main} from the
local identity and from the results of \zcref{sec:th,sec:tl}.

\paragraph{\zcref{part:local}: the local identity.} This part is purely
local. In \zcref{sec:ch} we show, by transport along similitudes, that
over a nonarchimedean field the local constant does not depend on the
additive character. The local identity is proved for a nonarchimedean
local field of odd residue characteristic and a character of \ordw{} zero
in \zcref{sec:od}, for a dyadic field and a character of \ordw{} zero in
\zcref{sec:dy}, and for $\R$ and $\C$, for tempered representations and
every character, in \zcref{sec:ar}.

\part{The descent}\label{part:descent}

\section{Metaplectic groups and the Weil representation}\label{sec:mp}

This section recalls what is used later about the metaplectic covers of
symplectic groups and their Weil representations. The metaplectic covers
and the Weil representations enter twice:
through the Siegel induction from the metaplectic cover of an ambient
symplectic group, and through the theta series in the Fourier--Jacobi
descent. Throughout, $\Wb$ denotes an arbitrary nondegenerate symplectic
space; later $\Wb$ will be the space $W$ of \zcref{sub:nt-classical}, or
an ambient symplectic space containing $W$.

Here and in the rest of the paper we freely use the definitions, the
notation and the results of the book of Gan, Kudla and Takeda
\cite{GKT26}, without further reference, wherever
this is compatible with \zcref{sec:notation}; in particular, groups act on
the left. That book treats nonarchimedean local fields. At the
archimedean places we use the same definitions, and the statements of
\zcref{sub:mp-cover,sub:mp-weil,sub:mp-split}, except
\zcref{prop:mp-hyperspecial}, hold in the same form, by Weil
\cite{MR0165033} and Ranga Rao \cite[Theorems~3.5, 4.1 and~5.3,
Proposition~3.7 and Corollaries~5.5 and~5.6]{MR1197062}, whose results are
stated for every local field of characteristic different from $2$; over $\C$
the metaplectic cover splits \cite[Corollary~5.7]{MR1197062}. For
\zcref{prop:mp-unipotent} over $\R$, the cover splits over $N_Q$ because
$N_Q$ is simply connected, and the splitting is unique because a character
of $N_Q$ that is invariant under the center of a Levi subgroup of $Q$ is
trivial. The adelic metaplectic group and the theta series in
\zcref{sub:mp-global} are taken from Weil \cite{MR0165033}. Nothing in this
section is new. \zcref{sub:mp-spaces,sub:mp-heis,sub:mp-cover,sub:mp-weil,sub:mp-split}
are in the local setting (\zcref{sub:nt-fields}), and formulas in a basis
are collected in \zcref{sub:mp-coordinates}.

\subsection{Symplectic spaces and the Weil index}\label{sub:mp-spaces}

\paragraph{Polarizations.}
Let $\Wb$ be a vector space of dimension $2\hdim\ge2$ over $\lf$ with a
nondegenerate alternating form $\sfW\cdot\cdot$, and let $\Sp(\Wb)$ be its
isometry group. A \emph{polarization} of $\Wb$ is a decomposition
$\Wb=\Wbp\oplus\Wbm$ into two Lagrangian subspaces. A \emph{symplectic
basis} is a basis $e_1,\dots,e_\hdim,e_{-1},\dots,e_{-\hdim}$ with
$\sfW{e_i}{e_{-j}}=\delta_{ij}$ and
$\sfW{e_i}{e_j}=\sfW{e_{-i}}{e_{-j}}=0$; it determines the polarization with
$\Wbp$ spanned by the $e_i$ and $\Wbm$ spanned by the $e_{-i}$, and every
polarization arises in this way. In the symplectic case an \adapted{}
basis of $W$ (\zcref{sub:nt-coordinates}) is a symplectic basis, and the
corresponding polarization has $W^+=L_\rk$.

\paragraph{The Siegel parabolic subgroup.}
Fix a polarization $\Wb=\Wbp\oplus\Wbm$, and let $P(\Wbp)$ be the
stabilizer of $\Wbp$. For $a\in\GL(\Wbp)$ let $a^*\in\GL(\Wbm)$ be its
adjoint, $\sfW{ax}{y}=\sfW{x}{a^*y}$, put $a^\vee=(a^*)^{-1}$, and let
$m(a)$ act by $a$ on $\Wbp$ and by $a^\vee$ on $\Wbm$. For
$b\in\Hom_\lf(\Wbm,\Wbp)$ \emph{symmetric}, that is
$\sfW{by}{y'}=\sfW{by'}{y}$, let $n(b)(x+y)=x+by+y$. Then
$P(\Wbp)=M(\Wbp)N(\Wbp)$ with $M(\Wbp)=\{m(a)\}\cong\GL(\Wbp)$ and the
abelian group $N(\Wbp)=\{n(b)\}$.

\paragraph{Weyl elements and the Rao function.}
Fix a symplectic basis that determines the polarization. For
$S\subseteq\{1,\dots,\hdim\}$ let $\wS_S\in\Sp(\Wb)$ map $e_i$ to $-e_{-i}$
and $e_{-i}$ to $e_i$ for $i\in S$, and fix $e_{\pm i}$ for $i\notin S$.
Every $g\in\Sp(\Wb)$ lies in some $P(\Wbp)\wS_SP(\Wbp)$, with $|S|$
determined by $g$; writing $g=p_1\wS_Sp_2$, the \emph{Rao function}
$\raox(g)=\det(\restr{p_1p_2}{\Wbp})\in\lf^\times/\lf^{\times2}$ is well
defined, and $\raox(m(a)n(b))=\det a$.

\paragraph{The Weil index.}
For $a\in\lf^\times$ let $\gamma(\psi_a)$ be the Weil index of
$x\mapsto\psi(ax^2)$, and $\gamma(a,\psi)=\gamma(\psi_a)/\gamma(\psi)$ the
normalized Weil index, which depends only on $a\lf^{\times2}$. For
$a,b\in\lf^\times$,
\begin{equation}\label{eq:mp-weil-index}
 \begin{gathered}
 \gamma(ab,\psi)=\gamma(a,\psi)\gamma(b,\psi)\hilb{a}{b}_\lf,\qquad
 \gamma(a,\psi_b)=\gamma(a,\psi)\hilb{a}{b}_\lf,\\
 \gamma(-1,\psi)=\gamma(\psi)^{-2},\qquad
 \gamma(a,\psi)^2=\hilb{a}{-1}_\lf,\qquad
 \gamma(\psi_a)^4=\hilb{-1}{-1}_\lf .
 \end{gathered}
\end{equation}
The constants used below are $\gamma(\psi_{1/2})$ and
$\gamma(a,\psi_{1/2})$, formed with $x\mapsto\psi(x/2)$.

\subsection{The Heisenberg group and the Schr\"odinger model}
\label{sub:mp-heis}

The \emph{Heisenberg group} is $\Heis(\Wb)=\Wb\times\lf$ with
$(w,t)(w',t')=(w+w',t+t'+\tfrac12\sfW{w}{w'})$; the group $\Sp(\Wb)$ acts
on it by $g\cdot(w,t)=(gw,t)$. For a polarization $\Wb=\Wbp\oplus\Wbm$, the
\emph{Schr\"odinger model} $\sigma_\psi$ is the representation of
$\Heis(\Wb)$ on the Schwartz space $\Sch(\Wbm)$ given by
\begin{equation}\label{eq:mp-schroedinger}
 \bigl(\sigma_\psi(x+y,t)\varphi\bigr)(y_0)
 =\psi\bigl(\sfW{y_0}{x}+\tfrac12\sfW{y}{x}+t\bigr)\,\varphi(y_0+y)
 \qquad(x\in\Wbp,\ y,y_0\in\Wbm,\ t\in\lf);
\end{equation}
it is the irreducible representation with central character $\psi$, and it
is unitary for $L^2(\Wbm,dy)$. When a symplectic basis is fixed we take
$dy=\meas{dy_1\wedge\dots\wedge dy_\hdim}_\psi$, where $y=\sum_iy_ie_{-i}$
(\zcref{sub:nt-groups}).

\subsection{The metaplectic group}\label{sub:mp-cover}

\paragraph{Weil operators and cocycles.}
Fix a polarization and a symplectic basis that determines it. For
$g\in\Sp(\Wb)$ let $\Wop(g)$ be the standard Weil operator on
$\Sch(\Wbm)$, so that
\begin{equation}\label{eq:mp-intertwine}
 \Wop(g)\,\sigma_\psi(h)\,\Wop(g)^{-1}=\sigma_\psi(g\cdot h)
 \qquad(h\in\Heis(\Wb)),
\end{equation}
and $\Wop(p_1gp_2)=\Wop(p_1)\Wop(g)\Wop(p_2)$ for $p_1,p_2\in P(\Wbp)$. We
use only the following values.
\begin{enumerate}[label=\textup{(\alph*)},ref=\alph*]
\item\label{item:mp-r-siegel} For $p=m(a)n(b)$,
 $(\Wop(p)\varphi)(y)=\psi(\tfrac12\sfW{a^*y}{-ba^*y})\abs{\det
 a}_\lf^{1/2}\varphi(a^*y)$.
\item\label{item:mp-r-weyl} $\Wop(\wS_S)$ is the partial Fourier
 transform $\mathcal F_S$ of \eqref{eq:mp-fourier-coord}.
\end{enumerate}
The Leray cocycle $c^\psi_{\Wbp}$, defined by
$\Wop(g_1)\Wop(g_2)=c^\psi_{\Wbp}(g_1,g_2)\Wop(g_1g_2)$, takes values in
$\mu_8$. With Rao's normalizing factor
\begin{equation}\label{eq:mp-beta}
 \beta_\psi(g)=\gamma\bigl(\raox(g),\psi_{1/2}\bigr)^{-1}\,
   \gamma(\psi_{1/2})^{|S|}
 \qquad(g\in P(\Wbp)\wS_SP(\Wbp)),
\end{equation}
the Rao cocycle $c_{\Wbp}(g_1,g_2)=c^\psi_{\Wbp}(g_1,g_2)\beta_\psi(g_1)
\beta_\psi(g_2)\beta_\psi(g_1g_2)^{-1}$ takes values in $\mu_2$, does not
depend on $\psi$, and
\begin{equation}\label{eq:mp-rao-siegel}
 c_{\Wbp}\bigl(m(a_1)n(b_1),m(a_2)n(b_2)\bigr)=\hilb{\det a_1}{\det a_2}_\lf .
\end{equation}

\begin{definition}[Metaplectic covers]\label{def:mp-cover}
For a subgroup $Z\supseteq\mu_2$ of $\C^1$, the \emph{metaplectic
$Z$-cover} $1\to Z\to\Mp(\Wb)^Z\xrightarrow{\pr}\Sp(\Wb)\to1$ is realized
on $\Sp(\Wb)\times Z$ with the product $(g,z)(g',z')=(gg',c_{\Wbp}(g,g')zz')$;
we write $[g,z]$ for its elements (\emph{Rao coordinates}). If
$\mu_8\subseteq Z$ it is also realized with the Leray cocycle, with
elements $[g,z]_\psi$ (\emph{Leray coordinates}), and
\begin{equation}\label{eq:mp-rao-leray}
 [g,z]=[g,z\beta_\psi(g)]_\psi .
\end{equation}
We write $\Mp(\Wb)=\Mp(\Wb)^{\mu_2}$ and $\Mp(\Wb)^{(8)}=\Mp(\Wb)^{\mu_8}$,
and regard $\Mp(\Wb)\subset\Mp(\Wb)^{(8)}$.
\end{definition}

Both realizations depend on the polarization through $\Wbp$ and are used
only to state formulas. If $\lf$ is nonarchimedean or real, the group
$\Mp(\Wb)$ is perfect. Elements of
$\Mp(\Wb)^Z$ are written $\tilde g$, with $g=\pr(\tilde g)$; for a subgroup
$Q$ of $\Sp(\Wb)$ we write $\widetilde Q$ and $\widetilde Q^{(8)}$ for its
preimages in $\Mp(\Wb)$ and $\Mp(\Wb)^{(8)}$. A representation or a
function on a subgroup containing $Z$ is \emph{genuine} if $[1,z]$ acts by
$z$, respectively if $f([1,z]\tilde g)=zf(\tilde g)$.

\paragraph{The action of $\Sp(\Wb)$ by conjugation.}
Since $Z$ is central, for $g\in\Sp(\Wb)$ and $\tilde x\in\Mp(\Wb)^Z$ the
element ${}^g\tilde x=\tilde g\tilde x\tilde g^{-1}$ does not depend on the
choice of $\tilde g$ over $g$. This defines an action of $\Sp(\Wb)$ on
$\Mp(\Wb)^Z$ over its action on itself by conjugation.

\subsection{The Weil representation}\label{sub:mp-weil}

\begin{definition}[The Weil representation]\label{def:mp-weil}
The \emph{Weil representation} of $\Mp(\Wb)^Z$ on $\Sch(\Wbm)$ is
$\omega_\psi([g,z])=z\,\beta_\psi(g)\,\Wop(g)$, equivalently
$\omega_\psi([g,z]_\psi)=z\,\Wop(g)$.
\end{definition}

It is genuine and unitary, its restriction to $\Mp(\Wb)$ does not depend on
$Z$, and by \eqref{eq:mp-intertwine}
\begin{equation}\label{eq:mp-heis-weil}
 \omega_\psi(\tilde g)\,\sigma_\psi(h)\,\omega_\psi(\tilde g)^{-1}
 =\sigma_\psi(g\cdot h)\qquad(\tilde g\in\Mp(\Wb)^Z,\ h\in\Heis(\Wb)).
\end{equation}
For $a\in\lf^\times$ the representations $\omega_\psi$ and
$\omega_{\psi_{a^2}}$ are isomorphic.

\begin{proposition}[Explicit formulas]\label{prop:mp-formulas}
In Rao coordinates, for $\varphi\in\Sch(\Wbm)$ and $y\in\Wbm$,
\begin{gather*}
 \bigl(\omega_\psi([m(a),1])\varphi\bigr)(y)
   =\gamma(\det a,\psi_{1/2})^{-1}\,\abs{\det a}_\lf^{1/2}\,\varphi(a^*y),\\
 \bigl(\omega_\psi([n(b),1])\varphi\bigr)(y)
   =\psi\bigl(\tfrac12\sfW{y}{-by}\bigr)\,\varphi(y),\qquad
 \omega_\psi([\wS_S,1])=\gamma(\psi_{1/2})^{|S|}\,\mathcal F_S,\qquad
 \omega_\psi([1,z])=z .
\end{gather*}
\end{proposition}

\paragraph{Complex conjugation.}
Let $\iota$ be the automorphism $[g,z]\mapsto[g,\bar z]$ of $\Mp(\Wb)^Z$; it is
the identity on $\Mp(\Wb)$.

\begin{definition}[The conjugate representations]\label{def:mp-conjugate}
$\bar\sigma_\psi(h)\varphi=\overline{\sigma_\psi(h)\bar\varphi}$ and
$\bar\omega_\psi(\tilde g)\varphi=\overline{\omega_\psi(\tilde g)\bar\varphi}$.
\end{definition}

\begin{lemma}[Conjugation]\label{lem:mp-conjugate}
$\bar\sigma_\psi=\sigma_{\psi^{-1}}$ and
$\bar\omega_\psi=\omega_{\psi^{-1}}\circ\iota$; in particular
$\bar\omega_\psi=\omega_{\psi^{-1}}$ on $\Mp(\Wb)$, and
$\bar\omega_\psi(\tilde g)\bar\sigma_\psi(h)\bar\omega_\psi(\tilde g)^{-1}
=\bar\sigma_\psi(g\cdot h)$.
\end{lemma}

\paragraph{Block compatibility.}
Let $\Wb=\Wb_1\oplus\Wb_2$ be an orthogonal decomposition into nondegenerate
subspaces with polarizations $\Wb_j=\Wb_j^+\oplus\Wb_j^-$, and give $\Wb$
the polarization $\Wbp=\Wb_1^+\oplus\Wb_2^+$, $\Wbm=\Wb_1^-\oplus\Wb_2^-$.

\begin{proposition}[Block compatible map]\label{prop:mp-block}
There is a unique homomorphism
\[
 \operatorname{diag}^Z\colon\Mp(\Wb_1)^Z\times\Mp(\Wb_2)^Z\to\Mp(\Wb)^Z
\]
over the block diagonal embedding that maps $([1,z_1],[1,z_2])$ to
$[1,z_1z_2]$.
In Rao coordinates
\[
 \operatorname{diag}^Z([g_1,z_1],[g_2,z_2])=\bigl[\operatorname{diag}(g_1,g_2),
 z_1z_2\hilb{\raox_1(g_1)}{\raox_2(g_2)}_\lf\bigr],
\]
and
$\omega_\psi\circ\operatorname{diag}^Z=\omega_{\psi,\Wb_1}\otimes\omega_{\psi,\Wb_2}$
on $\Sch(\Wbm)=\Sch(\Wb_1^-)\otimes\Sch(\Wb_2^-)$.
\end{proposition}

\paragraph{The Jacobi group.}
The \emph{Jacobi group} is $\Jac(\Wb)^Z=\Heis(\Wb)\rtimes\Mp(\Wb)^Z$, with
$\Mp(\Wb)^Z$ acting on $\Heis(\Wb)$ through $\pr$. By \eqref{eq:mp-heis-weil},
$\omega^\Jac_\psi(h,\tilde g)=\sigma_\psi(h)\omega_\psi(\tilde g)$ is an
irreducible representation of $\Jac(\Wb)^Z$ on $\Sch(\Wbm)$, and so is
$\bar\omega^\Jac_\psi(h,\tilde g)=\bar\sigma_\psi(h)\bar\omega_\psi(\tilde g)$,
on which the center of $\Heis(\Wb)$ acts by $\psi^{-1}$ and $[1,z]$ by $z^{-1}$.

\subsection{Splittings}\label{sub:mp-split}

\begin{proposition}[The $\psi$-splitting of the Siegel parabolic
subgroup]\label{prop:mp-siegel}
\leavevmode
\begin{enumerate}[label=\textup{(\alph*)},ref=\alph*]
\item\label{item:mp-siegel-def} The map $s_\psi(p)=[p,1]_\psi$ is a
 homomorphism $P(\Wbp)\to\Mp(\Wb)^{(8)}$ over the inclusion, and
 $s_\psi(m(a)n(b))=[m(a)n(b),\gamma(\det a,\psi_{1/2})]$. For
 $p=m(a)n(b)$,
 $(\omega_\psi(s_\psi(p))\varphi)(y)=\psi(\tfrac12\sfW{a^*y}{-ba^*y})
 \abs{\det a}_\lf^{1/2}\varphi(a^*y)$.
\item\label{item:mp-siegel-psi} For $c\in\lf^\times$, $s_{\psi_c}=s_\psi$ if
 and only if $c\in\lf^{\times2}$.
\end{enumerate}
\end{proposition}

\begin{definition}[The genuine character of the Siegel parabolic]
\label{def:mp-kappa}
Every element of $\widetilde{P(\Wbp)}^{(8)}$ can be written uniquely as
$[1,z]\,s_\psi(p)$ with $z\in\mu_8$ and $p\in P(\Wbp)$. Put
$\kappa_\psi([1,z]\,s_\psi(p))=z$.
\end{definition}

\begin{lemma}[Properties of $\kappa_\psi$]\label{lem:mp-kappa}
\leavevmode
\begin{enumerate}[label=\textup{(\alph*)},ref=\alph*]
\item\label{item:mp-kappa-char} $\kappa_\psi$ is a genuine character of
 $\widetilde{P(\Wbp)}^{(8)}$, trivial on $N(\Wbp)$, and
 $\kappa_\psi([m(a)n(b),z])=z\,\gamma(\det a,\psi_{1/2})^{-1}$. On
 $\widetilde{P(\Wbp)}$ it takes values in $\mu_4$.
\item\label{item:mp-kappa-action} For $\tilde m$ over $m(a)$,
 $(\omega_\psi(\tilde m)\varphi)(y)=\kappa_\psi(\tilde m)\abs{\det
 a}_\lf^{1/2}\varphi(a^*y)$.
\item\label{item:mp-kappa-psi} For $c\in\lf^\times$ and $\tilde p$ over
 $m(a)n(b)$, $\kappa_{\psi_c}(\tilde p)=\kappa_\psi(\tilde p)\hilb{\det
 a}{c}_\lf$.
\end{enumerate}
\end{lemma}

These follow from \zcref{prop:mp-siegel} and \eqref{eq:mp-weil-index}.

\begin{proposition}[Unipotent radicals]\label{prop:mp-unipotent}
Let $Q$ be a parabolic subgroup of $\Sp(\Wb)$ with unipotent radical $N_Q$.
There is a unique homomorphism $N_Q\to\Mp(\Wb)^Z$ over the inclusion whose
image is normalized by $\widetilde Q$; its image lies in $\Mp(\Wb)$, and if
$N_Q\subseteq P(\Wbp)$ it is $n\mapsto[n,1]$, which coincides with $s_\psi$
on $N(\Wbp)$.
\end{proposition}

This is the \emph{canonical splitting}; we regard $N_Q$ as a subgroup of
$\Mp(\Wb)$ through it. By uniqueness, ${}^gn=gng^{-1}$ for $n\in N_Q$ and
$g\in\Sp(\Wb)$, both sides being canonical lifts. Then
$\widetilde Q=\widetilde M_Q\ltimes N_Q$ for a Levi subgroup $M_Q$ of $Q$,
and parabolic induction from $\widetilde Q$ is defined as for reductive
groups.

\begin{proposition}[Hyperspecial subgroups]\label{prop:mp-hyperspecial}
Let $\lf$ be nonarchimedean of odd residue characteristic, let $\psi$ be
trivial on $\cO$ but not on $\fp^{-1}$, let $L$, $L^+$ and $L^-$ be the
$\cO$-spans of the $e_{\pm i}$, of the $e_i$ and of the $e_{-i}$, let
$K=\Sp(L)$, and let $\ind_{L^-}$ be the indicator function of $L^-$.
\begin{enumerate}[label=\textup{(\alph*)},ref=\alph*]
\item\label{item:mp-hs-exist} There is a unique homomorphism
 $s_K\colon K\to\Mp(\Wb)$ over the inclusion such that
 $\omega_\psi(s_K(k))\ind_{L^-}=\ind_{L^-}$ for all $k\in K$.
\item\label{item:mp-hs-siegel} On $K\cap P(\Wbp)$, $s_K=s_\psi$.
\item\label{item:mp-hs-unip} On $K\cap N_Q$, for $Q$ as in
 \zcref{prop:mp-unipotent}, $s_K$ is the canonical splitting.
\end{enumerate}
If moreover $\hdim\ge2$ or the residue field has more than three
elements, $s_K$ is the only splitting of $K$ into $\Mp(\Wb)$.
\end{proposition}

\subsection{Formulas in a symplectic basis}\label{sub:mp-coordinates}

Let $e_1,\dots,e_\hdim,e_{-1},\dots,e_{-\hdim}$ be a symplectic basis that
determines the polarization. In this subsection matrices are taken with
respect to the ordered basis $(e_1,\dots,e_\hdim,e_{-1},\dots,e_{-\hdim})$,
which we call \emph{paired coordinates}, and $x=\sum_ix_ie_i\in\Wbp$ and
$y=\sum_iy_ie_{-i}\in\Wbm$ are identified with columns in $\lf^\hdim$. The
Gram matrix is $\sm{0}{1_\hdim}{-1_\hdim}{0}$. The order of
\zcref{sub:nt-coordinates} is $(e_1,\dots,e_\hdim,e_{-\hdim},\dots,e_{-1})$;
a matrix $g$ in that order corresponds to
$\sm{1_\hdim}{0}{0}{\antid{\hdim}}\,g\,\sm{1_\hdim}{0}{0}{\antid{\hdim}}$ in
paired coordinates. In paired coordinates
\[
 m(A)=\sm{A}{0}{0}{{}^tA^{-1}},\qquad
 n(B)=\sm{1_\hdim}{B}{0}{1_\hdim}\qquad(A\in\GL_\hdim(\lf),\ B={}^tB),
\]
the adjoint $a^*$ has the matrix ${}^tA$, and
$\wS_{\{1,\dots,\hdim\}}=\sm{0}{1_\hdim}{-1_\hdim}{0}$. The measure on $\Wbm$
is $dy=\prod_id_\psi y_i$. The Schr\"odinger model reads
\begin{equation}\label{eq:mp-schroedinger-coord}
 \bigl(\sigma_\psi(x+y,t)\varphi\bigr)(y_0)
 =\psi\bigl(t-{}^tx\,y_0-\tfrac12\,{}^tx\,y\bigr)\,\varphi(y_0+y),
\end{equation}
the partial Fourier transform is
\begin{equation}\label{eq:mp-fourier-coord}
 \bigl(\mathcal F_S\varphi\bigr)(y)
 =\int_{\lf^S}\psi\Bigl(\sum_{i\in S}z_iy_i\Bigr)\,
   \varphi\bigl(z_S+y_{S^c}\bigr)\prod_{i\in S}d_\psi z_i ,
\end{equation}
with $z_S=\sum_{i\in S}z_ie_{-i}$ and $y_{S^c}=\sum_{i\notin S}y_ie_{-i}$, so
that $\mathcal F_{\{1,\dots,\hdim\}}$ is the Fourier transform of
\zcref{sub:nt-fields} in each coordinate, and
\begin{align}
 \bigl(\omega_\psi([m(A),1])\varphi\bigr)(y)
  &=\gamma(\det A,\psi_{1/2})^{-1}\,\abs{\det A}_\lf^{1/2}\,\varphi({}^tAy),
   \label{eq:mp-levi-coord}\\
 \bigl(\omega_\psi([n(B),1])\varphi\bigr)(y)
  &=\psi\bigl(\tfrac12\,{}^ty\,B\,y\bigr)\,\varphi(y),
   \label{eq:mp-unip-coord}\\
 \bigl(\omega_\psi(s_\psi(m(A)n(B)))\varphi\bigr)(y)
  &=\psi\bigl(\tfrac12\,{}^ty\,AB\,{}^tA\,y\bigr)\,\abs{\det A}_\lf^{1/2}\,
   \varphi({}^tAy). \label{eq:mp-siegel-coord}
\end{align}
In \zcref{prop:mp-hyperspecial}, $\ind_{L^-}$ is the indicator function of
$\cO^\hdim$, and $K$ is $\Sp_{2\hdim}(\cO)$ in paired coordinates.

\subsection{The adelic metaplectic group and theta series}
\label{sub:mp-global}

In this subsection $\Wb$ is a nondegenerate symplectic space over $F$,
with a symplectic basis over $F$ and the polarization it determines, and
we apply the preceding subsections to $\Wb_v$ and $\psi_v$. Let $S_0$ be
the finite set of places that are archimedean or dyadic, or at which
$\psi_v$ is not trivial on $\cO_v$ or is trivial on $\fp_v^{-1}$. For
$v\notin S_0$ let $L_v$, $L_v^\pm$, $K_v=\Sp(L_v)$ and $s_v=s_{K_v}$ be as in
\zcref{prop:mp-hyperspecial}.

\begin{definition}[The adelic metaplectic group]
\label{def:mp-adelic}
$\Mp(\Wb_\A)=\bigl(\prod_v'\Mp(\Wb_v)\bigr)/C$, the restricted product
being taken with respect to the $s_v(K_v)$, and $C$ being the group of
$(\epsilon_v)_v$ with $\epsilon_v\in\mu_2$, almost all $\epsilon_v=1$ and
$\prod_v\epsilon_v=1$.
\end{definition}

This is a central extension of $\Sp(\Wb_\A)$ by $\mu_2$, independent of
the basis. The global Weil representation $\omega_\psi=\otimes_v\omega_{\psi_v}$
on $\Sch(\Wbm_\A)=\otimes'_v\Sch(\Wbm_v)$ (restricted with respect to the
$\ind_{L_v^-}$, with the Tamagawa measure on $\Wbm_\A$), the Schr\"odinger
model $\sigma_\psi$ of $\Heis(\Wb_\A)$, and the representation
$\omega^\Jac_\psi=\sigma_\psi\omega_\psi$ of
$\Jac(\Wb_\A)=\Heis(\Wb_\A)\rtimes\Mp(\Wb_\A)$ are defined place by place.
Let $\theta(\varphi)=\sum_{\xi\in\Wbm}\varphi(\xi)$, a continuous linear form
on $\Sch(\Wbm_\A)$.

\begin{theorem}[Weil {\cite[n\textsuperscript{o}~41, Th\'eor\`eme~6, and
n\textsuperscript{o}~45]{MR0165033}}]\label{thm:mp-weil}
\leavevmode
\begin{enumerate}[label=\textup{(\alph*)},ref=\alph*]
\item\label{item:mp-weil-split} There is a unique homomorphism
 $\iota_F\colon\Sp(\Wb)\to\Mp(\Wb_\A)$ over the inclusion.
\item\label{item:mp-weil-theta} $\theta(\omega_\psi(\iota_F(\gamma))\varphi)
 =\theta(\varphi)$ for $\gamma\in\Sp(\Wb)$ and $\varphi\in\Sch(\Wbm_\A)$.
\end{enumerate}
\end{theorem}

Uniqueness holds because $\Sp(\Wb)$ is perfect. We regard $\Sp(\Wb)$ as a
subgroup of $\Mp(\Wb_\A)$ through $\iota_F$.

\begin{lemma}[The rational splitting on parabolic subgroups]
\label{lem:mp-rational}
\leavevmode
\begin{enumerate}[label=\textup{(\alph*)},ref=\alph*]
\item\label{item:mp-rat-siegel} For $\gamma=m(a)n(b)\in P(\Wbp)$,
 $\iota_F(\gamma)$ is the image of $([\gamma,1])_v$, in Rao coordinates at
 each place, and
 $(\omega_\psi(\iota_F(\gamma))\varphi)(y)=\psi(\tfrac12\sfW{a^*y}{-ba^*y})
 \varphi(a^*y)$.
\item\label{item:mp-rat-unip} For the unipotent radical $N_Q$ of a
 parabolic subgroup over $F$, $\iota_F(n)$ is the image of $(n)_v$, with the
 canonical splittings of \zcref{prop:mp-unipotent}.
\end{enumerate}
\end{lemma}

The first assertion uses $\prod_v\gamma(c,\psi_{v,1/2})=1$ for $c\in
F^\times$ \cite[n\textsuperscript{o}~30, Proposition~5]{MR0165033}.

\begin{lemma}[The global genuine character]\label{lem:si-kappa-global}
\leavevmode
\begin{enumerate}[label=\textup{(\alph*)},ref=\alph*]
\item\label{item:si-kap-def} $\kappa_\psi(\tilde p)=\prod_v\kappa_{\psi_v}(\tilde
 p_v)$ is a well-defined genuine character of the preimage
 $\widetilde{P(\Wbp)}_\A$ of $P(\Wbp_\A)$ in $\Mp(\Wb_\A)$, trivial on
 $N(\Wbp)_\A$; almost all factors are $1$.
\item\label{item:si-kap-rational} $\kappa_\psi$ is trivial on $P(\Wbp)$.
\item\label{item:si-kap-psi} For $c\in F^\times$ and $\tilde p$ over
 $m(a)n(b)$, $\kappa_{\psi_c}(\tilde p)=\chi_c(\det a)\kappa_\psi(\tilde p)$.
\end{enumerate}
\end{lemma}

These follow from \zcref{lem:mp-kappa}, \zcref{prop:mp-hyperspecial} and
\zcref{lem:mp-rational}, with the product formulas for the Weil index and
the Hilbert symbol.

\paragraph{Theta series.}
For $\varphi\in\Sch(\Wbm_\A)$ and $(h,\tilde g)\in\Jac(\Wb_\A)$ put
\[
 \Theta_\varphi(h,\tilde g)
 =\theta\bigl(\omega^\Jac_\psi(h,\tilde g)\varphi\bigr)
 =\sum_{\xi\in\Wbm}\bigl(\sigma_\psi(h)\,\omega_\psi(\tilde g)\varphi\bigr)(\xi).
\]

\begin{proposition}[Theta series]\label{prop:mp-theta}
$\Theta_\varphi$ is continuous, genuine in $\tilde g$, left invariant under
$\Heis(\Wb)\rtimes\iota_F(\Sp(\Wb))$, and
$\Theta_{\omega^\Jac_\psi(x)\varphi}(y)=\Theta_\varphi(yx)$ for
$x,y\in\Jac(\Wb_\A)$.
\end{proposition}

By \zcref{lem:mp-conjugate}, $\overline{\Theta_{\bar\varphi}}$ is the theta
series of $\omega^\Jac_{\psi^{-1}}$.

\section{Siegel induction and Eisenstein series}\label{sec:si}

This section constructs the Eisenstein series whose residue is used in
the symplectic descent. Throughout \zcref{sec:si,sec:ds,sec:uf,sec:dp},
apart from the shared measure conventions in \zcref{sub:uf-measures},
we take $\alg G=\bSp(W)$, where $\dim W=2\rk$. In \zcref{sub:si-ambient} we embed $\alg G$
in the symplectic group of an ambient space of dimension $4\rk$.
In \zcref{sub:si-siegel} we fix its Siegel parabolic subgroup and the
genuine character used for induction on the metaplectic cover.
\zcref{sub:si-coordinates} gives the bases and the matrices, including
the Weyl representatives and the Haar measures used below. The inducing
data are the elements of $\Tset(\alg G)$ (\zcref{def:si-typeII}). They are realized by
Eisenstein series in \zcref{sub:si-data}; the induced representations are
defined in \zcref{sub:si-induced}, the intertwining operator in
\zcref{sub:si-intertwining}, and the Eisenstein series and its residue in
\zcref{sub:si-eisenstein}. We use the notation and the rules for measures
of \zcref{sec:notation}, and the metaplectic groups of \zcref{sec:mp}.

The constructions of this part follow \cite{MR2848523}, and the
unfolding in \zcref{sec:uf} follows \cite{MR3619910}. Our conventions
differ from theirs: groups act on the left, we use the Heisenberg group of
\zcref{sub:mp-heis} and the genuine character $\kappa_\psi$ of
\zcref{def:mp-kappa}, and the descent is formed with a different character
(\zcref{lem:si-grs,rem:ds-grs}). The arguments of loc.\ cit.\ apply
verbatim in our conventions, and we use their results without repeating
the proofs.

\subsection{The ambient space}\label{sub:si-ambient}

Recall the \full{} isotropic flag $\flag=(L_1,\dots,L_\rk)$ fixed in
\zcref{sub:nt-whittaker}. Let $X$ be a vector space of dimension $\rk$ over
$F$, with dual $X^\vee$ and a complete flag
\[
 0=X_0\subsetneq X_1\subsetneq\dots\subsetneq X_\rk=X ,\qquad \dim X_i=i .
\]
The \emph{ambient space} is $\Amb=\Wsh=X\oplus W\oplus X^\vee$, with the
nondegenerate alternating form
\begin{equation}\label{eq:si-wsh-form}
 \sfsh{x+w+\xi}{x'+w'+\xi'}
 =\xi'(x)-\xi(x')+\sform{w}{w'}
 \qquad(x,x'\in X,\ w,w'\in W,\ \xi,\xi'\in X^\vee),
\end{equation}
and $\iota\colon\bSp(W)\to\bSp(\Wsh)$ extends $g$ by the identity on
$X\oplus X^\vee$. The \emph{ambient group} is $\alg G^\sharp=\bSp(\Wsh)$,
with groups of points $\Gsh$, $\Gsh_v$ and $\Gsh_\A$. Induction takes
place on $\cG_v=\Mp(\Wsh_v)$ and $\cG_\A=\Mp(\Wsh_\A)$
(\zcref{def:mp-cover,def:mp-adelic}), with projections $\pr$; for a
subgroup $Q$ of $\Gsh_v$ or $\Gsh_\A$ we write $\widetilde Q=\pr^{-1}(Q)$,
and we regard $\Gsh$ as a subgroup of $\cG_\A$ through $\iota_F$
(\zcref{thm:mp-weil}). A genuine function $f$ on $\cG_v$ extends uniquely
to a genuine function on $\Mp(\Wsh_v)^{(8)}$, by $f([1,z]\tilde
g)=zf(\tilde g)$.

\subsection{The Siegel parabolic subgroup}\label{sub:si-siegel}

Fix a polarization $\Amb=\Ambp\oplus\Ambm$, specified in
\zcref{sub:si-coordinates}, and let $\alg P=\alg M\alg U$ be the Siegel
parabolic subgroup $P(\Ambp)=M(\Ambp)N(\Ambp)$ of \zcref{sub:mp-spaces},
with $\Wb=\Wsh$; thus $a\mapsto m(a)$ is an isomorphism
$\bGL(\Ambp)\to\alg M$, $\alg U=N(\Ambp)$, and $\bar{\alg U}$ denotes the
unipotent radical of the stabilizer of $\Ambm$. The modulus character is
\begin{equation}\label{eq:si-modulus}
 \delta_P\bigl(m(a)\bigr)=\abs{\det a}^{\Nd+1}.
\end{equation}
We write $\Ambp_1\subset\dots\subset\Ambp_\Nd=\Ambp$ for a complete flag
of $\Ambp$, fixed in \zcref{sub:si-coordinates}, and $\alg N_M$ for the
maximal unipotent subgroup of $\alg M$ of the $m(a)$ with $a$ unipotent and
stabilizing this flag. The groups $U_v$, $N_{M,v}$ and $\bar U_v$ are
regarded as subgroups of $\cG_v$ by the canonical splitting
(\zcref{prop:mp-unipotent}), which is $u\mapsto[u,1]$ on $U_v$ and
$N_{M,v}$, and the same subgroups of $\Gsh_\A$ as subgroups of $\cG_\A$
(\zcref[noname]{item:mp-rat-unip} of \zcref{lem:mp-rational}).

The genuine character $\kappa_{\psi_v}$ of $\widetilde P^{(8)}_v$ is that of
\zcref{def:mp-kappa}, and $\kappa_\psi$ is the genuine character of
$\widetilde P_\A$ of \zcref{lem:si-kappa-global}, trivial on $P$ and on
$U_\A$. In Rao coordinates $\kappa_{\psi_v}([m(a)u,z])=z\,\gamma(\det
a,\psi_{v,1/2})^{-1}$ for $u\in U_v$.

\paragraph{The Iwasawa decomposition.}
Fix a maximal compact subgroup $K^\sharp=\prod_vK^\sharp_v$ of
$\Gsh_\A$ such that $\Gsh_v=P_vK^\sharp_v$ for all $v$, and
$K^\sharp_v$ is the stabilizer of the lattice spanned by the basis of
\zcref{sub:si-coordinates} for almost all $v$ \cite[I.1.4]{MR1361168}. Put
$\widetilde K^\sharp=\pr^{-1}(K^\sharp)$ and
$\widetilde K^\sharp_v=\pr^{-1}(K^\sharp_v)$, and let
$\nu_v(x)=\abs{\det a}_v$ if $\pr(x)\in U_v\,m(a)\,K^\sharp_v$, and $\nu$ on
$\cG_\A$ similarly.

\subsection{Coordinates}\label{sub:si-coordinates}

We fix a basis of the ambient space extending the \adapted{} basis of
\zcref{sub:nt-coordinates}. Let $x_1,\dots,x_\rk$ be a basis of $X$ with
$X_i=\langle x_1,\dots,x_i\rangle$, with dual basis $x_i^\vee$, let
$e_1,\dots,e_\rk,e_{-\rk},\dots,e_{-1}$ be a basis of $W$ \adapted{} to
$\flag$, and put
\[
 e^\sharp_i=x_i,\quad e^\sharp_{\rk+i}=e_i,\quad
 e^\sharp_{-(\rk+i)}=e_{-i},\quad e^\sharp_{-i}=x_i^\vee
 \qquad(1\le i\le \rk).
\]
The ordered basis $(e^\sharp_1,\dots,e^\sharp_\Nd,e^\sharp_{-\Nd},\dots,e^\sharp_{-1})$
is \adapted{} to the \full{} isotropic flag $X_1\subset\dots\subset
X_\rk\subset X\oplus L_1\subset\dots\subset X\oplus L_\rk$ of $\Wsh$, it
identifies $\bSp(\Wsh)$ with $\bSp_{4\rk}$, and $\iota(g)=\diag(1_\rk,g,1_\rk)$.
We take
\[
 \Ambp=X\oplus L_\rk=\langle e^\sharp_1,\dots,e^\sharp_\Nd\rangle,\qquad
 \Ambm=W^-\oplus X^\vee=\langle e^\sharp_{-1},\dots,e^\sharp_{-\Nd}\rangle,
\]
where $W^-=\langle e_{-1},\dots,e_{-\rk}\rangle$, and
$\Ambp_i=\langle e^\sharp_1,\dots,e^\sharp_i\rangle$. The $e^\sharp_{\pm i}$ form a
symplectic basis that determines this polarization, so that the formulas of
\zcref{sub:mp-coordinates} apply with $\Wb=\Wsh$, and
\[
 m(A)=\sm{A}{0}{0}{\invt{A}},\qquad
 u(B)=\sm{1_\Nd}{B\antid{\Nd}}{0}{1_\Nd}\qquad
 (A\in\GL_\Nd,\ B\in\SymMat_\Nd),
\]
which in paired coordinates are $\diag(A,{}^tA^{-1})$ and
$\sm{1_\Nd}{B}{0}{1_\Nd}$.

\paragraph{The inducing character.}
The group $\alg N_M$ consists of the $m(A)$ with $A$ upper unitriangular.
Put
\[
 \psi_{N_M}\bigl(m(A)\bigr)=\psi\Bigl(\sum_{i=1}^{\Nd-1}A_{i,i+1}\Bigr)
 \qquad(m(A)\in N_{M,\A}),
\]
a character of $N_{M,\A}$ trivial on $N_M$, with \nd{} local components
$\psi_{N_M,v}$.

\paragraph{The Weyl representatives.}
Put $T=\diag(1,-1,1,\dots,-1)\in\GL_\Nd$,
\[
 w_U=\sm{0}{1_\Nd}{-1_\Nd}{0},\qquad \wS=m(T)\,w_U=\sm{0}{T}{T}{0},
\]
\[
 \widetilde\wS_v=s_{\psi_v}\bigl(m(T)\bigr)\,
   \bigl[w_U,\hilb{-1}{-1}_v^{\,\rk}\bigr]\ \in\Mp(\Wsh_v)^{(8)},
\]
the last factor in Rao coordinates, and $A^\natural=T\,\invt{A}\,T$ for
$A\in\GL_\Nd$. Then:
\begin{enumerate}[label=\textup{(\alph*)},ref=\alph*]
\item\label{item:si-w-group} $\wS\in\Gsh$, $\wS\Ambp=\Ambm$,
 $\wS U\wS^{-1}=\bar U$, and $\wS\,m(A)\,\wS^{-1}=m(A^\natural)$;
\item\label{item:si-w-char} $m(A)\mapsto m(A^\natural)$ is an automorphism
 of $N_M$ that preserves $\psi_{N_M}$;
\item\label{item:si-w-kappa} $\kappa_{\psi_v}({}^{\wS}x)=\kappa_{\psi_v}(x)$
 for $x\in\widetilde M^{(8)}_v$, in the notation of \zcref{sub:mp-cover}.
\end{enumerate}
The representative $\widetilde\wS_v$ is used only to normalize the
intertwining operator (\zcref{sub:si-intertwining}); it is the hyperspecial
lift for almost all $v$ (\zcref{lem:uf-weyl-global}).

\paragraph{Haar measures on $U$.}
The group $U_v$ carries the measure $du_v=\prod_{i\le j}d_{\psi_v}B_{ij}$
in the coordinates $u(B)$, that is, $\meas{\omega_U}_{\psi_v}$ for
$\omega_U=\bigwedge_{i\le j}dB_{ij}$, and $U_\A$ the Tamagawa measure
$\prod_vdu_v$; $N_{M,\A}$ and $\bar U_\A$ carry their Tamagawa measures,
and $[\alg N_M]$ and $[\alg U]$ have volume one
(\zcref{sub:nt-groups}).

\subsection{\texorpdfstring{The automorphic realization of $\tau$}{The automorphic realization of tau}}\label{sub:si-data}

Fix $\tau\in\Tset(\alg G)$ (\zcref{def:si-typeII}) and an enumeration
$\tau_1,\dots,\tau_r$ of its summands, where $\tau_i$ is a \cusprep{} of
$\GL_{n_i,\A}$; $\chi$ always denotes the central character of $\tau$. The
$\tau_i$ are unitary and pairwise inequivalent, and there are no $i\ne j$
and $x\in\C$ with $\tau_j\cong\tau_i\abs{\det}^x$: otherwise
$\tau_j\cong\tau_i\abs{\det}^{-x}$ by self-duality, so that
$\tau_i\cong\tau_i\abs{\det}^{2x}$, and comparing central characters gives
$x=0$.

Identify $\GL(\Ambp)$ with $\bGL_\Nd$ by the basis of
\zcref{sub:si-coordinates}. Let $\alg Q\subset\bGL_\Nd$ be the standard
parabolic subgroup of type $(n_1,\dots,n_r)$ (block upper
triangular), with Levi subgroup $\alg M_Q\cong\prod_i\bGL_{n_i}$ (block
diagonal) and unipotent radical $\alg U_Q$, and let $K_\Nd=\prod_vK_{\Nd,v}$
be the standard maximal compact subgroup of $\GL_{\Nd,\A}$. For
$\lambda\in\C^r$ let $\mathcal I_{\GL}(\tau,\lambda)$ be the space of
smooth right $K_\Nd$-finite functions $f$ on $\GL_{\Nd,\A}$ such that
$f(ug)=f(g)$ for $u\in U_{Q,\A}$ and, for every $g$, the function
\[
 (a_1,\dots,a_r)\longmapsto\delta_Q(a)^{-1/2}\prod_i\abs{\det a_i}_\A^{-\lambda_i}
 f(ag),\qquad a=\diag(a_1,\dots,a_r)\in M_{Q,\A},
\]
lies in $V_{\tau_1}\otimes\dots\otimes V_{\tau_r}$, the algebraic tensor
product of the spaces of cusp forms, regarded as functions on
$M_{Q,\A}$. A family $f_\lambda$ is a \emph{\stsec{} section} if
$f_\lambda(g)=f_0(g)\prod_i\abs{\det a_i(g)}_\A^{\lambda_i}$ for an element
$f_0$ of $\mathcal I_{\GL}(\tau,0)$, where $g=u\,a(g)\,k$ with
$u\in U_{Q,\A}$, $a(g)=\diag(a_1(g),\dots,a_r(g))\in M_{Q,\A}$ and
$k\in K_\Nd$. The Eisenstein series
\[
 E_{\GL}(g,f_\lambda)=\sum_{\gamma\in Q\backslash\GL_\Nd(F)}f_\lambda(\gamma g)
\]
converges absolutely in a cone of $\lambda$ and continues meromorphically
to $\C^r$ \cite[II.1.5 and IV.1.8]{MR1361168}. By the properties of the
$\tau_i$ just noted, $E_{\GL}(g,f_\lambda)$ is holomorphic at every $\lambda$
with $\operatorname{Re}\lambda_1\ge\dots\ge\operatorname{Re}\lambda_r$, in
particular at $\lambda=0$ \cite[Lemma~2.1]{MR2848523}.

Let $\mathcal A(\tau)$ be the space of the values $E_{\GL}(\cdot,f_0)$ at
$\lambda=0$ of the Eisenstein series $E_{\GL}(\cdot,f_\lambda)$,
$f_0\in\mathcal I_{\GL}(\tau,0)$. The space $\mathcal A(\tau)$ consists of
automorphic forms on $\GL_{\Nd,\A}$, is invariant under right translation
by $\GL_{\Nd,\A}$ in the sense of
$(\mathfrak g,K_\Nd)\times\GL_\Nd(\A_f)$-modules, and does not depend on the
enumeration of the summands of $\tau$, by the functional equations of the
Eisenstein series \cite[IV.1.10]{MR1361168} and the holomorphy at
$\lambda=0$ of the intertwining operators that occur in them. It is the
realization of the representation $\tau$ that we use.

We say that a representation of $\GL_{\Nd,v}$ is \emph{generic} if it has a
nonzero continuous linear form $\Lambda$ with
$\Lambda(\pi(n)\xi)=\psi_{N_M,v}(n)\Lambda(\xi)$ for $n\in N_{M,v}$,
where $N_M$ is identified with the upper unitriangular group. Since
the diagonal torus acts transitively on the \nd{} characters of
$N_{M,v}$, this does not depend on the \nd{} character. For each place $v$
the normalized induced representation
$\tau_v=\Ind_{Q_v}^{\GL_{\Nd,v}}(\tau_{1,v}\otimes\dots\otimes\tau_{r,v})$
(\zcref{sub:nt-reps}) is unitarily induced from an irreducible, unitary and
generic representation \cite[Theorem~5.9]{MR0348047}. Hence $\tau_v$ is
irreducible, by \cite[\S0.2, Corollary]{MR748505} for $v$ finite and by
\cite[\S2, (U0)]{MR2537046} for $v$ archimedean, and generic.

The Whittaker coefficient of $\mathcal A(\tau)$ does not vanish
identically. Indeed, for a decomposable \stsec{} section
$f_\lambda=\bigotimes_vf_{v,\lambda}$ that is spherical outside a finite set
$S$ of places, and for $\lambda$ in a translate of the positive chamber,
\begin{equation}\label{eq:si-gl-whittaker}
 \int_{[\alg N_M]}E_{\GL}(n,f_\lambda)\,\psi_{N_M}(n)^{-1}\,dn
 =\prod_{v\in S}J_v(f_{v,\lambda})\,\prod_{1\le i<j\le r}L^S(1+\lambda_i-\lambda_j,
 \tau_i\times\tau_j^\vee)^{-1},
\end{equation}
where the $J_v$ are the local Jacquet integrals, which are entire in
$\lambda$ and nonzero at $\lambda=0$ for suitable data
(\cite[Proposition~7.1.3]{MR2683009} and the Casselman--Shalika formula; see
\cite[\S\S3.4, 3.6 and~7.1]{MR2683009} for the details). Both sides of
\eqref{eq:si-gl-whittaker} are holomorphic at $\lambda=0$, and the
$L$-values $L^S(1,\tau_i\times\tau_j^\vee)$ are finite and nonzero by
\zcref[noname]{item:wc-L-RS}, since $\tau_i\not\cong\tau_j$ for $i\ne j$.
Consequently the map $f_0\mapsto E_{\GL}(\cdot,f_0)$ is nonzero. Since its
source $\mathcal I_{\GL}(\tau,0)$, the restricted tensor product of the
$\tau_v$ (on $K_{\Nd,v}$-finite vectors at the archimedean places), is
irreducible, this map is injective, and $\mathcal A(\tau)\cong\mathcal
I_{\GL}(\tau,0)\cong\bigotimes'_v\tau_v$ is irreducible.

\subsection{Induced representations}\label{sub:si-induced}

\paragraph{Local Whittaker models.}
In this paragraph $v$ is a place, $\lf=F_v$, and $\sigma$ is an
irreducible unitary generic representation of $\GL_{\Nd,v}$ on a space
$V_\sigma$, for instance $\sigma=\tau_v$. The continuous linear forms
$\Lambda$ on $V_\sigma$ with $\Lambda(\sigma(n)\xi)=\psi_{N_M,v}(n)
\Lambda(\xi)$ for $n\in N_{M,v}$ form a space of dimension at most one
\cite[Theorem~3.1]{MR0348047}, hence of dimension one. Fix a nonzero
$\Lambda$. The \emph{Whittaker model} of $\sigma$ is the space
\[
 \Wmod{\sigma}{\psi_{N_M,v}}=\bigl\{W_\xi:\ \xi\in V_\sigma\bigr\},\qquad
 W_\xi(a)=\Lambda(\sigma(a)\xi)\quad(a\in\GL_{\Nd,v}),
\]
with $\GL_{\Nd,v}$ acting by right translation. The Whittaker model does not depend on the choice of $\Lambda$, and $\xi\mapsto W_\xi$ is an isomorphism
$V_\sigma\to\Wmod{\sigma}{\psi_{N_M,v}}$, injective because $\sigma$ is
irreducible. At the archimedean places $\Wmod{\sigma}{\psi_{N_M,v}}$ is
given the topology for which this map is a homeomorphism.

\paragraph{Local induced representations.}
For $s\in\C$ let
$\Ind_{\widetilde P_v}^{\cG_v}\bigl(\sigma\abs{\det}^s\kappa_{\psi_v}\bigr)$
be the normalized induced representation of \zcref{sub:nt-reps}, where
the inducing representation of $\widetilde P_v$ is
$\tilde pu\mapsto\abs{\det a}_v^s\,\kappa_{\psi_v}(\tilde p)\,\sigma(a)$ for
$\tilde p$ over $m(a)$ and $u\in U_v$; induction from $\widetilde P_v$ is defined as in \zcref{sub:mp-split}.
Its elements are smooth functions $f\colon\cG_v\to V_\sigma$, genuine, with
\[
 f(u\,\tilde m\,x)=\delta_P(m(a))^{1/2}\abs{\det a}_v^s\,
 \kappa_{\psi_v}(\tilde m)\,\sigma(a)f(x)
\]
for $u\in U_v$, $\tilde m\in\widetilde M_v$ over $m(a)$ and
$x\in\cG_v$.

\begin{definition}[Local Siegel induction in the Whittaker model]
\label{def:si-local-induced}
Let $I_v(\sigma,s)$ be the space of smooth functions $W\colon\cG_v\to\C$,
genuine, such that $W(ux)=W(x)$ for $u\in U_v$
and such that for every $x\in\cG_v$ the function
\[
 W^{[x]}(a)=\delta_P(m(a))^{-1/2}\abs{\det a}_v^{-s}\,
   \kappa_{\psi_v}(\tilde m)^{-1}\,W(\tilde m\,x)
 \qquad(a\in\GL_{\Nd,v})
\]
belongs to $\Wmod{\sigma}{\psi_{N_M,v}}$, where $\tilde m\in\widetilde
M_v$ is any element over $m(a)$. The group $\cG_v$ acts on $I_v(\sigma,s)$
by right translation.
\end{definition}

The function $W^{[x]}$ does not depend on the choice of $\tilde m$,
because $W$ and $\kappa_{\psi_v}$ are genuine. We call $W^{[x]}$ the
\emph{inducing Whittaker function} of $W$ at $x$; thus
$W(x)=W^{[x]}(1)$.

The map $f\mapsto\Lambda\circ f$ is a $\cG_v$-isomorphism from
$\Ind_{\widetilde P_v}^{\cG_v}(\sigma\abs{\det}^s\kappa_{\psi_v})$ onto
$I_v(\sigma,s)$, and $W^{[x]}=W_{f(x)}$ if $W=\Lambda\circ f$. For $W_0\in I_v(\sigma,0)$ the function
$W_0\nu_v^s$ lies in $I_v(\sigma,s)$, and $W_0\mapsto W_0\nu_v^s$ is a
bijection $I_v(\sigma,0)\to I_v(\sigma,s)$. A family $(W_s)_{s\in\C}$
with $W_s\in I_v(\sigma,s)$ is a \emph{\stsec{} section} if
$W_s=W_0\nu_v^s$ for some $W_0\in I_v(\sigma,0)$, and a \emph{holomorphic section} if the family is a finite sum
$\sum_jc_j(s)W^{(j)}_s$ of \stsec{} sections with entire coefficients
$c_j$.

\paragraph{The global induced representation.}
Recall that $\kappa_\psi$ is the genuine character of $\widetilde P_\A$
of \zcref{lem:si-kappa-global}.

\begin{definition}[Global Siegel induction]\label{def:si-global-induced}
For $s\in\C$ let $I(\tau,s)$ be the space of smooth functions
$F\colon\cG_\A\to\C$, genuine and right
$\widetilde K^\sharp$-finite, such that $F(ux)=F(x)$ for $u\in U_\A$ and
such that for every $x\in\cG_\A$ the function
\[
 \varphi_{F,x}(a)=\delta_P(m(a))^{-1/2}\abs{\det a}_\A^{-s}\,
   \kappa_\psi(\tilde m)^{-1}\,F(\tilde m\,x)\qquad(a\in\GL_{\Nd,\A})
\]
belongs to $\mathcal A(\tau)$, where $\tilde m\in\widetilde M_\A$ is any
element over $m(a)$. \SStsec{} and holomorphic sections are defined as in
the local case, with $\nu$ in place of $\nu_v$.
\end{definition}

The map $F\mapsto(x\mapsto\varphi_{F,x})$ identifies $I(\tau,s)$ with
the right $\widetilde K^\sharp$-finite part of the normalized induced
representation of \zcref{sub:nt-reps} from the representation
$\tilde pu\mapsto\abs{\det a}^s\kappa_\psi(\tilde p)\tau(a)$ of $\widetilde
P_\A$ on $\mathcal A(\tau)$; we have $F(x)=\varphi_{F,x}(1)$. By
\zcref[noname]{item:si-kap-rational} of \zcref{lem:si-kappa-global} and
the left $\GL_\Nd(F)$-invariance of the elements of $\mathcal A(\tau)$,
every $F\in I(\tau,s)$ is left invariant under $P$.

\begin{definition}[The inducing Whittaker coefficient]
\label{def:si-whittaker-coefficient}
For $F\in I(\tau,s)$ and $x\in\cG_\A$ put
\[
 \mathcal W_{N_M}(F)(x)=\int_{[\alg N_M]}F(nx)\,\psi_{N_M}(n)^{-1}\,dn .
\]
\end{definition}

The integrand is a continuous function on the compact space
$[\alg N_M]$, since $F$ is left invariant under $N_M$; the measure is the
probability measure of \zcref{sub:nt-groups}.

\begin{lemma}[The inducing Whittaker coefficient]
\label{lem:si-whittaker-coefficient}
Let $F\in I(\tau,s)$ and $x\in\cG_\A$. For $\tilde m$ over $m(a)$,
\[
 \mathcal W_{N_M}(F)(\tilde m\,x)=\delta_P(m(a))^{1/2}\abs{\det a}_\A^s\,
   \kappa_\psi(\tilde m)\,
   \int_{[\alg N_M]}\varphi_{F,x}(na)\,\psi_{N_M}(n)^{-1}\,dn ,
\]
and the last integral is the Whittaker function of the automorphic form
$\varphi_{F,x}\in\mathcal A(\tau)$ with respect to $\psi_{N_M}$,
evaluated at $a$. Moreover $\mathcal W_{N_M}(F)(ux)=\mathcal W_{N_M}(F)(x)$
for $u\in U_\A$.
\end{lemma}

\subsection{The intertwining operator}\label{sub:si-intertwining}

In this subsection $v$ is a place and $\sigma$ is an irreducible unitary
generic representation of $\GL_{\Nd,v}$, as in \zcref{sub:si-induced}. Let
${}^\wS\sigma$ be the representation $a\mapsto\sigma(a^\natural)$ of
$\GL_{\Nd,v}$ on $V_\sigma$, so that $m(a^\natural)=\wS m(a)\wS^{-1}$. For
$W\in I_v(\sigma,s)$, extended to $\Mp(\Wsh_v)^{(8)}$ as in
\zcref{sub:si-ambient}, put
\begin{equation}\label{eq:si-raw}
 \bigl(\Mint_v(s)W\bigr)(x)=\int_{U_v}W(\widetilde\wS_v\,u\,x)\,du_v
 \qquad(x\in\cG_v).
\end{equation}
Through $f\mapsto\Lambda\circ f$ this is the standard intertwining operator
$f\mapsto\int_{\bar U_v}f(\bar u\,\cdot)\,d\bar u$, composed with left
translation by $\widetilde\wS_v$, and we use the following standard facts
\cite[Th\'eor\`eme~2.4.1]{MR3053009}, \cite[Lemma~10.1.2 and
Theorem~10.1.6]{MR1170566} (the group $\cG_v$ is a finite cover of a real
reductive group, hence a real reductive group in the sense of
\cite{MR1170566}).
\begin{enumerate}[label=\textup{(\alph*)},ref=\alph*]
\item\label{item:si-int-target} ${}^\wS\sigma$ is irreducible, unitary and
 generic, with $\Wmod{{}^\wS\sigma}{\psi_{N_M,v}}=\{a\mapsto W(a^\natural):
 W\in\Wmod{\sigma}{\psi_{N_M,v}}\}$, by \zcref[noname]{item:si-w-char} in
 \zcref{sub:si-coordinates}.
\item\label{item:si-int-conv} There is $s_0$ such that for
 $\operatorname{Re}s>s_0$ the integral \eqref{eq:si-raw} converges
 absolutely, uniformly for $x$ in compact sets, and defines a
 $\cG_v$-equivariant map $\Mint_v(s)\colon I_v(\sigma,s)\to
 I_v({}^\wS\sigma,-s)$.
\item\label{item:si-int-cont} For a \stsec{} section $W_s$ and $x\in\cG_v$,
 $s\mapsto(\Mint_v(s)W_s)(x)$ continues meromorphically to $\C$,
 rationally in $q_v^{-s}$ if $v$ is finite, and outside its poles
 $\Mint_v(s)$ is a $\cG_v$-equivariant map as in
 \zcref[noname]{item:si-int-conv}.
\end{enumerate}

\subsection{Eisenstein series and the residue}\label{sub:si-eisenstein}

We keep the \ddatum{} $\tau=\tau_1\boxplus\dots\boxplus\tau_r$ and its
central character $\chi$.

\paragraph{Cuspidal inducing data.}
Let $\alg P_Q=m(\alg Q)\alg U\subset\alg P$ be the stabilizer of the
partial flag $\Ambp_{n_1}\subset\Ambp_{n_1+n_2}\subset\dots\subset\Ambp$.
For $\lambda\in\C^r$ let $\mathcal I(\tau,\lambda)$ be the space of smooth,
right $\widetilde K^\sharp$-finite genuine functions $f$ on $\cG_\A$, left
invariant under $m(U_{Q,\A})U_\A$, such that for every $x$ the function
\[
 (a_1,\dots,a_r)\longmapsto\delta_{P_Q}(m(a))^{-1/2}
  \prod_i\abs{\det a_i}_\A^{-\lambda_i}\,\kappa_\psi(\tilde m)^{-1}f(\tilde mx),
 \qquad a=\diag(a_1,\dots,a_r),
\]
lies in $V_{\tau_1}\otimes\dots\otimes V_{\tau_r}$. \SStsec{} sections are
$f_\lambda=f_0\nu_Q^\lambda$, with $\nu_Q^\lambda(u\,\tilde m\,k)=
\prod_i\abs{\det a_i}_\A^{\lambda_i}$. The Eisenstein series
$E_{P_Q}(x,f_\lambda)=\sum_{\gamma\in P_Q\backslash\Gsh}f_\lambda(\gamma x)$
converges absolutely in a cone and continues meromorphically to $\C^r$
\cite[II.1.5 and IV.1.8]{MR1361168}. Let
$E^M(f)(x)=\sum_{\gamma\in Q\backslash\GL_\Nd(F)}f(m(\gamma)x)$; as a
function of the Levi variable this is the Eisenstein series $E_{\GL}$ of
\zcref{sub:si-data}, so that $E^M(f_\lambda)$ is holomorphic at every
$\lambda$ with $\operatorname{Re}\lambda_1\ge\dots\ge\operatorname{Re}\lambda_r$
(\zcref{sub:si-data}).

\paragraph{Siegel sections from cuspidal data.}
By transitivity of induction and the isomorphism of
$\mathcal I_{\GL}(\tau,0)$ onto $\mathcal A(\tau)$ (\zcref{sub:si-data}), the
following hold.
\begin{enumerate}[label=\textup{(\alph*)},ref=\alph*]
\item\label{item:si-st-iso} $f_0\mapsto E^M(f_0)$ is an isomorphism of
 $\mathcal I(\tau,0)$ onto $I(\tau,0)$, and $E^M(f_0\nu_Q^{s\mathbf
 1})=E^M(f_0)\nu^s$, where $\mathbf 1=(1,\dots,1)$; thus every \stsec{}
 section of $I(\tau,s)$ is $E^M(f_{s\mathbf 1})$ for a \stsec{} section
 $f_\lambda$.
\item\label{item:si-st-conv} The Eisenstein series
 $E(x,F_s)=\sum_{\gamma\in P\backslash\Gsh}F_s(\gamma x)$ of a \stsec{}
 section of $I(\tau,s)$ converges absolutely for $\operatorname{Re}s$
 large, locally uniformly \cite[II.1.5]{MR1361168}.
\item\label{item:si-st-eq} If $F_s=E^M(f_{s\mathbf 1})$, then
 $E(x,F_s)=E_{P_Q}(x,f_{s\mathbf 1})$, by summation in stages; in
 particular $E(x,F_s)$ is meromorphic in $s$, as the restriction of
 $E_{P_Q}(x,f_\lambda)$ to the diagonal.
\end{enumerate}

\paragraph{Comparison with \cite{MR2848523}.}
The following lemma is the dictionary between our conventions and those of
\cite{MR2848523}.

\begin{lemma}[Comparison with {\cite{MR2848523}}]\label{lem:si-grs}
There is a unique isomorphism $j$ of central extensions of $\Gsh_\A$ by
$\mu_2$ from the double cover of \cite[\S2.2]{MR2848523} onto $\cG_\A$, and
$\kappa_\psi\circ j=\mu_{\psi_{1/2}}=(\chi_2\circ\det)\cdot\mu_\psi$ on the
preimage of $M_\A$, where $\mu_{\psi'}$ is the character of
\cite[(2.10), (2.11)]{MR2848523} for $r=1$. Through $j$,
$\mathcal I(\tau,\lambda)$ is the space of right $\widetilde
K^\sharp$-finite vectors of the representation
$\rho_{\bar\tau,\bar s,\psi_{1/2}}=\rho_{\bar\tau',\bar s,\psi}$ of
\cite[(2.10), (2.13)]{MR2848523}, with $\bar\tau=(\tau_1,\dots,\tau_r)$,
$\bar\tau'=(\tau_1\otimes\chi_2,\dots,\tau_r\otimes\chi_2)$ and
$s_i=\lambda_i+1/2$.
\end{lemma}

This is a direct comparison of the Weil representations: the Heisenberg
group of \cite[\S1.2]{MR2848523} is identified with ours by
$(x,t)\mapsto(x,t/2)$, which turns their Schr\"odinger model for $\psi$
into ours for $\psi_2$; the two covers act faithfully, modulo $\pm1$, by
the same operators, which gives $j$, and comparing the action of the
Siegel Levi subgroup (\zcref[noname]{item:mp-kappa-action} of
\zcref{lem:mp-kappa}) gives the characters. The twisted tuple
$\bar\tau'$ satisfies the hypotheses of \cite[Theorem~2.1]{MR2848523}, since
the $\tau_i\otimes\chi_2$ are pairwise inequivalent and
$L^S(s,\tau_i\otimes\chi_2,\Sym^2)=L^S(s,\tau_i,\Sym^2)$.

\begin{proposition}[The residue of the Eisenstein series, after
{\cite[Theorem~2.1]{MR2848523}}]\label{prop:si-residue}
Let $F_\bullet=(F_s)$ be a holomorphic section of $I(\tau,s)$.
\begin{enumerate}[label=\textup{(\alph*)},ref=\alph*]
\item\label{item:si-res-hol} The function $s\mapsto
 (s-\tfrac12)^rE(x,F_s)$ is holomorphic at $s=1/2$. We put
 \[
  E_{-r}(x,F_\bullet)=\lim_{s\to1/2}\bigl(s-\tfrac12\bigr)^rE(x,F_s).
 \]
\item\label{item:si-res-dep} $E_{-r}(\cdot,F_\bullet)$ depends only on
 $F_{1/2}$, linearly.
\item\label{item:si-res-nonzero} $E_{-r}(\cdot,F_\bullet)$ is not
 identically zero as $F_\bullet$ varies. In particular the order of the
 pole of $E(x,F_s)$ at $s=1/2$ is at most $r$, and equal to $r$ for
 suitable $F_\bullet$.
\item\label{item:si-res-l2} The functions $E_{-r}(\cdot,F_\bullet)$ are
 square integrable on $\Gsh\backslash\cG_\A$, and the representation
 $\mathcal E_\tau$ of $\cG_\A$ that they generate is irreducible.
\end{enumerate}
\end{proposition}

This is \cite[Theorem~2.1]{MR2848523} for $\bar\tau'$, through
\zcref{lem:si-grs} and \zcref[noname]{item:si-st-eq} above; on the diagonal
$s_i-1=s-\frac12$.

\begin{remark}[Smooth sections]\label{rem:si-smooth}
By \cite[Theorem~2.2]{MR2402686}, the Eisenstein series and the residues
extend by continuity to smooth, not necessarily $\widetilde
K^\sharp$-finite, sections, and \zcref{prop:si-residue} holds for them.
\end{remark}

In the variables of \cite{MR2848523} the pole is at $s_i=1$, that is at
$s=\frac12$, and the symmetric square $L$-function enters the unramified
computation of the global intertwining operator through
$L^S(2s,\tau,\Sym^2)$, the product over $v\notin S$ of the unramified local
factors of the $\tau_v$, so that
\begin{equation}\label{eq:si-sym2-isobaric}
 L^S(s,\tau,\Sym^2)=\prod_{i=1}^rL^S(s,\tau_i,\Sym^2)
   \prod_{1\le i<j\le r}L^S(s,\tau_i\times\tau_j).
\end{equation}

\begin{lemma}[The leading coefficient]\label{lem:si-leading}
Let $S$ be a finite set of places containing the archimedean places and
the places at which some $\tau_i$ is ramified. Then each
$L^S(u,\tau_i,\Sym^2)$ has a simple pole at $u=1$, and
\[
 \lim_{s\to1/2}\bigl(s-\tfrac12\bigr)^rL^S(2s,\tau,\Sym^2)
 =2^{-r}\prod_{i=1}^r\operatorname{Res}_{u=1}L^S(u,\tau_i,\Sym^2)
   \prod_{1\le i<j\le r}L^S(1,\tau_i\times\tau_j),
\]
which is finite and nonzero.
\end{lemma}

This follows from \zcref[noname]{item:wc-L-RS} and
\zcref[noname]{item:wc-L-sym}, since the $\tau_i$ are self-dual and
pairwise inequivalent; the factor $2^{-r}$ comes from $u=2s$.

\section{The descent}\label{sec:ds}

In this section we define the descent of an element of $\Tset(\alg G)$
and the Whittaker datum of the descent, and we prove that the descent of a \rgl{} element is a
nonzero space of cusp forms whose constituents have the expected weak
transfer. We keep the notation of \zcref{sec:si}: the ambient space
$\Amb$, the embedding $\iota$, the bases of \zcref{sub:si-coordinates},
an element $\tau\in\Tset(\alg G)$ with $r$
summands and central character $\chi$, and the residues $E_{-r}(\cdot,F_\bullet)$ of
\zcref{prop:si-residue}, extended to smooth sections in
\zcref{rem:si-smooth}. The descent flag and its unipotent radical are introduced in
\zcref{sub:ds-flag}, the Heisenberg map in
\zcref{sub:ds-heis}, the embedding of the metaplectic group of $W$ into
that of $\Wsh$ in \zcref{sub:ds-embed}, the descent map in
\zcref{sub:ds-map}, the Whittaker datum of the descent in
\zcref{sub:ds-datum}, and the comparison with \cite{MR2848523} and
cuspidality in \zcref{sub:ds-cusp}. The genericity of the descent for its
Whittaker datum is proved in the next section, by unfolding.

\subsection{The descent flag}\label{sub:ds-flag}

Put $k=\rk$. The \emph{descent flag} is the isotropic flag
$\Xfl\colon 0=X_0\subsetneq X_1\subsetneq\dots\subsetneq X_k=X$ of $\Amb$
fixed in \zcref{sub:si-ambient}, and $\alg N_\Xfl$ is the unipotent radical
of its stabilizer in $\alg G^\sharp$, that is, the group of elements that
preserve $\Xfl$ and act trivially on the $X_i/X_{i-1}$ and on
$X^\perp/X\cong W$. For $u\in\alg N_\Xfl$ put
$u_{i,i+1}=\sfsh{ux_{i+1}}{x_i^\vee}$, a matrix entry in the basis of
\zcref{sub:si-coordinates}; $u\mapsto u_{i,i+1}$ is a homomorphism to
$\Ga$, and the \emph{flag character}
\begin{equation}\label{eq:ds-flag-character}
 \psi_{N_\Xfl}(u)=\psi\Bigl(\sum_{i=1}^{\rk-1}u_{i,i+1}\Bigr)
 \qquad(u\in N_{\Xfl,\A})
\end{equation}
is trivial on $N_\Xfl$. The group $\iota(\alg G)$ normalizes $\alg N_\Xfl$,
preserves $\psi_{N_\Xfl}$, and acts on $X^\perp/X\cong W$ by the standard
action.

\subsection{The Heisenberg map}\label{sub:ds-heis}

The quotient $Q_\Xfl=X_{\rk-1}^\perp/X_{\rk-1}=Fe\oplus W\oplus Ff$, with
$e$ and $f$ the images of $x_\rk$ and $x_\rk^\vee$, is a symplectic space in
which $\sfsh ef=1$ and $W$ is orthogonal to $e$ and $f$, and $\alg N_\Xfl$
acts on it.

\begin{lemma}[The Heisenberg map]\label{lem:ds-heis}
\leavevmode
\begin{enumerate}[label=\textup{(\alph*)},ref=\alph*]
\item\label{item:ds-h-def} For $u\in N_\Xfl$ there are unique $w\in W$
 and $t\in F$ such that, in $Q_\Xfl$,
 \[
  ue=e,\qquad ux=x+\sform wx\,e\quad(x\in W),\qquad uf=f+w+2te .
 \]
\item\label{item:ds-h-hom} The map $j_\Xfl(u)=(w,t)$ is a surjective
 homomorphism of algebraic groups $\alg N_\Xfl\to\Heis(W)$, whose kernel is
 the subgroup of the elements acting trivially on $Q_\Xfl$.
\item\label{item:ds-h-equiv} For $g\in\bSp(W)$,
 $j_\Xfl(\iota(g)u\iota(g)^{-1})=g\cdot j_\Xfl(u)$.
\end{enumerate}
In the basis of \zcref{sub:si-coordinates}, if $j_\Xfl(u)=(w,t)$ then
\[
 w=\sum_{i=1}^\rk\bigl(u_{\rk,3\rk+1-i}\,e_i-u_{\rk,\rk+i}\,e_{-i}\bigr),\qquad
 t=\tfrac12\,u_{\rk,3\rk+1},
\]
the columns $\rk+i$, $3\rk+1-i$ and $3\rk+1$ being those of $e_i$, $e_{-i}$
and $x_\rk^\vee$.
\end{lemma}

\subsection{\texorpdfstring{The metaplectic group of $W$ in that of $\Wsh$}{The metaplectic group of W in that of W-sharp}}\label{sub:ds-embed}

The decomposition $\Wsh=(X\oplus X^\vee)\oplus W$ is orthogonal, and the
polarization $\Wsh=\Ambp\oplus\Ambm$ of \zcref{sub:si-coordinates} is the
sum of $X\oplus X^\vee$ and $W=L_\rk\oplus W^-$. We use the polarization
$W=L_\rk\oplus W^-$, the model $\Sch(W^-)$ and the Rao coordinates with
respect to $L_\rk$ for the metaplectic group of $W$. By
\zcref{prop:mp-block}, applied to $\Wb_1=X\oplus X^\vee$ and $\Wb_2=W$, and
\zcref{def:mp-adelic}:
\begin{enumerate}[label=\textup{(\alph*)},ref=\alph*]
\item\label{item:ds-e-local} $\tilde\iota([g,z])=[\iota(g),z]$ is an
 injective homomorphism $\Mp(W_v)\to\Mp(\Wsh_v)$ over $\iota$;
\item\label{item:ds-e-global} these maps define an injective homomorphism
 $\tilde\iota\colon\Mp(W_\A)\to\Mp(\Wsh_\A)$ over $\iota$, which maps $-1$
 to $-1$, and $\tilde\iota\circ\iota_F=\iota_F\circ\iota$ on $\Sp(W)$.
\end{enumerate}
Since $\Sp(W_\A)$ has no nontrivial continuous homomorphism to $\mu_2$,
$\tilde\iota$ is the only continuous homomorphism over $\iota$ that maps
$-1$ to $-1$, and an element of $\Mp(\Wsh_\A)$ over an element of
$\Sp(\Wsh_\A)$ that commutes with $\iota(\Sp(W_\A))$ commutes with
$\tilde\iota(\Mp(W_\A))$.

\subsection{The descent map}\label{sub:ds-map}

By an \emph{automorphic function} on $\cG_\A$ we mean a smooth genuine
function on $\cG_\A$ that is left invariant under $\Gsh$; the residues
$E_{-r}(\cdot,F_\bullet)$ are automorphic functions. We use the theta
series of \zcref{sub:mp-global} for $W$, the polarization
$W=L_\rk\oplus W^-$ and the character $\psi^{-1}$:
\[
 \Theta^{\psi^{-1}}_\Phi(h,\tilde g)=\sum_{\xi\in W^-}
   \bigl(\sigma_{\psi^{-1}}(h)\,\omega_{\psi^{-1}}(\tilde g)\Phi\bigr)(\xi)
 \qquad(\Phi\in\Sch(W^-_\A),\ h\in\Heis(W_\A),\ \tilde g\in\Mp(W_\A)),
\]
which is the complex conjugate of $\Theta_{\bar\Phi}$
(\zcref{lem:mp-conjugate}).

\begin{definition}[The descent map]\label{def:ds-descent}
For an automorphic function $\varphi$ on $\cG_\A$, $\Phi\in\Sch(W^-_\A)$
and $g\in\adl G$, with $\tilde g\in\Mp(W_\A)$ over $g$, put
\[
 \Dmap(\varphi;\Phi)(g)=\int_{[\alg N_\Xfl]}
   \varphi\bigl(u\,\tilde\iota(\tilde g)\bigr)\,
   \Theta^{\psi^{-1}}_\Phi\bigl(j_\Xfl(u),\tilde g\bigr)\,
   \psi_{N_\Xfl}(u)^{-1}\,du ,
\]
with the probability measure on $[\alg N_\Xfl]$.
\end{definition}

The integrand is a continuous function on the compact space
$[\alg N_\Xfl]$ that does not depend on the choice of $\tilde g$, and:
\begin{enumerate}[label=\textup{(\alph*)},ref=\alph*]
\item\label{item:ds-d-def} $\Dmap(\varphi;\Phi)$ is a smooth function on
 $\adl G$;
\item\label{item:ds-d-inv} it is left invariant under $G$;
\item\label{item:ds-d-equiv} for $\tilde g_0\in\Mp(W_\A)$ over $g_0$,
 $\Dmap(\varphi(\cdot\,\tilde\iota(\tilde g_0));\omega_{\psi^{-1}}(\tilde
 g_0)\Phi)(g)=\Dmap(\varphi;\Phi)(gg_0)$.
\end{enumerate}
These follow from \zcref{sub:ds-flag}, \zcref{lem:ds-heis},
\zcref{sub:ds-embed} and \zcref{prop:mp-theta}.

Let $I^\infty(\tau,s)$ be defined as $I(\tau,s)$ without the condition of
right $\widetilde K^\sharp$-finiteness, and let $\mathcal E^\infty_\tau$ be
the space spanned by the residues $E_{-r}(\cdot,F_\bullet)$ of holomorphic
sections $F_\bullet$ of $I^\infty(\tau,s)$ (\zcref{rem:si-smooth}); it is
invariant under right translation by $\cG_\A$.

\begin{definition}[The descent of an element in $\Tset(\alg G)$]\label{def:ds-descent-space}
The \emph{descent} of $\tau$ is the space $\Dmap_\tau$ spanned by the
functions $\Dmap(f;\Phi)$, $f\in\mathcal E^\infty_\tau$,
$\Phi\in\Sch(W^-_\A)$. It is invariant under right translation by $\adl G$,
by \zcref[noname]{item:ds-d-equiv}.
\end{definition}

\subsection{The Whittaker datum of the descent}\label{sub:ds-datum}

Let $\flag$ be the \full{} isotropic flag of \zcref{sub:nt-whittaker} and
$\alg N$ its unipotent radical, with the \adapted{} basis of $W$ of
\zcref{sub:si-coordinates}.

\begin{definition}[The Whittaker datum of the descent]\label{def:ds-datum}
Let $\ldes=\wl_c$ in the notation of \eqref{eq:nt-ell-sp}, with
\[
 c=(1,\dots,1,-\tfrac12),\qquad\text{that is}\qquad
 \ldes(u)=\sum_{i=1}^{\rk-1}u_{i,i+1}-\tfrac12u_{\rk,\rk+1}.
\]
\end{definition}

\begin{enumerate}[label=\textup{(\alph*)},ref=\alph*]
\item\label{item:ds-dt-nd} $(\alg N,\ldes)$ is a Whittaker datum, since all
 $c_i$ are nonzero.
\item\label{item:ds-dt-weil} For $u=n(b)\in N(L_\rk)_v\subset N_v$ we have
 $u_{\rk,\rk+1}=b_{\rk\rk}$, the coefficient of $e_\rk$ in $be_{-\rk}$, and,
 by \eqref{eq:mp-unip-coord},
 $(\omega_{\psi_v^{-1}}([u,1])\Phi)(e_{-\rk})=\psi_v(-\tfrac12u_{\rk,\rk+1})
 \Phi(e_{-\rk})$.
\end{enumerate}
Thus the coefficients $1$ of $\ldes$ come from the flag character, and the
coefficient $-\frac12$ comes from \zcref[noname]{item:ds-dt-weil}, through
the evaluation at $e_{-\rk}$ in the unfolding of \zcref{sec:uf}.

\subsection{Comparison with \texorpdfstring{\cite{MR2848523}}{GRS} and cuspidality}\label{sub:ds-cusp}

\begin{remark}[The descent of \cite{MR2848523}]\label{rem:ds-grs}
Our descent is that of \cite[\S3.6]{MR2848523}, for $H=\widetilde\Sp_{4\rk}$,
their integer $\lgrs$ equal to $\rk-1$, $w_0=x_\rk$, and the basis
$e^\sharp_{\pm i}$ of \zcref{sub:si-coordinates}, up to two normalizations.
First, our descent is formed with the character $\psi_{1/2}$: this is the
character
for which the residual representation $\mathcal E^\infty_\tau$ is the
representation $\mathcal E_{\bar\tau,\psi_{1/2}}$ of \cite{MR2848523}
(\zcref{lem:si-grs}), and for which the Heisenberg identification
$(x,t)\mapsto(x,t/2)$ used there matches the theta series.
Second, for $t\in\GL(X)$ given by $tx_i=2^{\rk-i}x_i$, regarded as an
element of $\Sp(\Wsh)$, conjugation by $t$ transforms the character
$\psi_{1/2}(\sum_{i<\rk}u_{i,i+1})$ of \cite[(3.5)]{MR2848523} into
$\psi_{N_\Xfl}$. Hence $\Dmap(\varphi;\Phi)$ is the Fourier--Jacobi
coefficient \cite[(3.14)]{MR2848523} of $\varphi(\cdot\,\iota_F(t))$, and
$\Dmap_\tau$ is the descent $\sigma_{\psi_\lgrs,1}(\tau)$ of
\cite[(3.34)]{MR2848523}, formed with $\psi_{1/2}$. In this way the results
of \cite{MR2848523} on the descent apply to $\Dmap_\tau$.
\end{remark}

\begin{proposition}[The descent of a \rgl{} datum]\label{prop:ds-cusp}
Let $\tau\in\Tset^{\regd}(\alg G)$.
\begin{enumerate}[label=\textup{(\alph*)},ref=\alph*]
\item\label{item:ds-c-cusp} $\Dmap_\tau$ is a nonzero space of cusp
 forms on $[\alg G]$.
\item\label{item:ds-c-transfer} Every irreducible constituent $\sigma$ of
 the closure of $\Dmap_\tau$ in $L^2([\alg G])$ has the standard
 transfer $\tau_1\boxplus\dots\boxplus\tau_r\boxplus\chi$ in the weak
 sense: for almost all $v$, the Satake parameter of the local component of
 this isobaric sum is the image of that of $\sigma_v$ under the standard
 representation.
\end{enumerate}
\end{proposition}

\begin{proof}
By \zcref{rem:ds-grs}, $\Dmap_\tau$ is the descent of
$\mathcal E_{\bar\tau,\psi_{1/2}}$ for $H=\widetilde\Sp_{4\rk}$ in
\cite{MR2848523}, with the character $\psi_{1/2}$. The statements of
\cite{MR2848523} used below hold for every nontrivial character of
$F\backslash\A$, and in them the residue and the Fourier--Jacobi
coefficient are formed with the same character, as here. Nonvanishing is
\cite[Theorem~9.7(1)]{MR2848523}: a Whittaker coefficient of the descent
does not vanish identically.

\zcref[noname]{item:ds-c-cusp} If all the $\tau_i$ have degree at least
two, cuspidality follows from \cite[Theorems~7.6 and~7.11]{MR2848523}.
We explain how the Fourier--Jacobi argument extends to summands of degree one. Consider the constant term of a
descent form along the unipotent radical of a maximal parabolic subgroup
of $\alg G$. The tower formula of \cite{MR2848523} expresses this constant term through
Fourier coefficients of constant terms of the residue. The strict
inequalities \cite[(7.39), (7.64)]{MR2848523} kill all terms except the
one denoted $p=1$, $k=0$ in the Fourier--Jacobi formula.
Thus only the constant term along the ambient parabolic subgroup whose
Levi subgroup has first block $\bGL_1$ remains. For that constant term
\cite[(2.24)]{MR2848523} forces the first permuted block to have degree
one; let $\mu$ be its character, one of the $\tau_i$. The surviving Weyl
terms in \cite[Corollary~2.1 and (2.61)--(2.63)]{MR2848523} restrict to
the smaller classical factor as residues with inducing datum
$\tau^{(\mu)}=\boxplus_{\tau_i\ne\mu}\tau_i$, up to right translation and
linear combination.

The remaining coefficient has index $\rk-1$ on the
metaplectic group of rank $2\rk-1$, and
$\omega_{\tau^{(\mu)}}=\omega_\tau\mu^{-1}=\chi\mu^{-1}\ne1$ by
\rglty{}. Choose a \pgood{} odd place at which this quadratic character is
nontrivial; there are infinitely many. At this place the spherical
residual constituent has zero twisted Jacquet module for the coefficient
in question: by \cite[Theorem~6.4(9) and the remark after
Proposition~7.4]{MR2848523} the coefficient vanishes already at index
$\rk-1$. For $\rk=1$ the coefficient is a Whittaker coefficient on the
metaplectic group of rank one, and the even Weil representation attached
to the nonsquare unit has no such coefficient \cite[p.~134 and the proof
of Theorem~6.4(4), p.~137]{MR2848523}.

A nonzero global coefficient would give a nonzero functional on the
local Jacquet module just considered. Hence every term indexed by
$\mu$ vanishes, and the descent forms are cuspidal.

\zcref[noname]{item:ds-c-transfer} The proof of the second part of
\cite[Theorem~9.7]{MR2848523} uses the restriction on the degrees only
to obtain cuspidality. Its spherical Jacquet module calculations
\cite[Theorem~6.4(1), (4)]{MR2848523} then give the Satake parameters of
$\tau_{1,v}\boxplus\dots\boxplus\tau_{r,v}\boxplus\omega_{\tau,v}$,
which is the asserted transfer, since $\chi=\omega_\tau$
(\zcref{def:si-typeII}).
\end{proof}

The genericity of $\Dmap_\tau$ for the datum $\ldes$ of
\zcref{def:ds-datum} is proved in the next section by unfolding the
Whittaker coefficient.

\section{Unfolding the Whittaker coefficient of the descent}\label{sec:uf}

In this section we unfold the Whittaker coefficient of the symplectic
descent and deduce that the descent is generic for the Whittaker datum $\ldes$
of \zcref{def:ds-datum}. Throughout, $\alg G=\bSp(W)$ and $\dim W=2\rk$,
except in \zcref{sub:uf-measures}, where we also
record the measures for even orthogonal groups needed in the theta
correspondence. We keep the notation of \zcref{sec:si,sec:ds}: the
ambient space $\Wsh$ with the basis of \zcref{sub:si-coordinates}, the
descent flag $\Xfl$ with its unipotent radical $\alg N_\Xfl$ and
character $\psi_{N_\Xfl}$, the Heisenberg map $j_\Xfl$, the embeddings
$\iota$ and $\tilde\iota$, and an element
$\tau\in\Tset(\alg G)$ with central character $\chi$.

As explained in \zcref{sec:si}, we use the results of \cite{MR2848523}
and \cite{MR3619910} in our conventions without repeating their proofs;
the dictionary is given by \zcref{lem:si-grs}, \zcref{rem:ds-grs} and
\zcref{rem:uf-wo}.

The local integral is introduced in \zcref{sub:uf-local}, after the
representative of the open orbit in \zcref{sub:uf-orbit}. The unfolding of
the Whittaker coefficient of the descent into this integral, and the
nonvanishing of that coefficient, are proved in
\zcref{sub:uf-global,sub:uf-generic}. After fixing the measures in
\zcref{sub:uf-measures}, we compute the constant term of the residue along
$\alg U$ and factor the inducing Whittaker coefficient of this constant term
in \zcref{sub:uf-constant,sub:uf-descent}. The local Shimura integral and
the Petersson unfolding are treated in
\zcref{sub:uf-shimura,sub:uf-petersson}; they identify the descent and
factor its Petersson norm in \zcref{sub:uf-ident,sub:uf-norm}.

Let $\alg N$ be the unipotent radical of the stabilizer of the
\full{} isotropic flag $\flag$ of \zcref{sub:nt-whittaker} in $\alg G$, and put
\[
 \psi_N=\psi\circ\ldes,\qquad \psi_{N,v}=\psi_v\circ\ldes.
\]
The group $\alg N_M\alg U$ is the unipotent radical $\alg N^\sharp$ of
the stabilizer in $\alg G^\sharp$ of the \full{} isotropic flag
$\Ambp_1\subset\dots\subset\Ambp_\Nd$: this is the group of upper unitriangular elements in the basis of \zcref{sub:si-coordinates}.
We put
\[
 \Lambda=\Ambp\cap(X\oplus X^\vee)^\perp=L_\rk.
\]

\subsection{The open orbit}\label{sub:uf-orbit}

\begin{definition}[The element $\wo$]\label{def:uf-wo}
Let $\wo$ be the linear map $\Wsh\to\Wsh$ given, for $1\le i\le \rk$, by
\[
 \wo e_i=x_i,\qquad \wo e_{-i}=x_i^\vee,\qquad
 \wo x_i=(-1)^{\rk-i}e_{-(\rk+1-i)},\qquad
 \wo x_i^\vee=(-1)^{\rk-i+1}e_{\rk+1-i}.
\]
Put $\alg N_\wo=\alg N_\Xfl\cap\wo^{-1}\alg N^\sharp\wo$.
\end{definition}

\begin{lemma}[The open orbit]\label{lem:uf-orbit}
\leavevmode
\begin{enumerate}[label=\textup{(\alph*)},ref=\alph*]
\item\label{item:uf-o-group} $\wo\in\Gsh$.
\item\label{item:uf-o-stab} $\alg N_\wo$ is the subgroup of the elements
 $u\in\alg N_\Xfl$ such that $u\lambda=\lambda$ for $\lambda\in\Lambda$
 and $u(X^\vee)\subseteq X^\vee\oplus\Lambda$.
\item\label{item:uf-o-char} For $u\in N_{\wo,v}$ we have
 $j_\Xfl(u)=(w,0)$ with $w\in L_\rk$, and
 \[
  \psi_{N_M,v}(\wo u\wo^{-1})
   =\psi_{N_\Xfl,v}(u)\,\psi_v(a)^{-1},
 \]
 where $a$ is the coefficient of $e_\rk$ in $w$, equivalently in
 $ux_\rk^\vee$.
\item\label{item:uf-o-target} The group $\iota(\alg N)$ normalizes
 $\alg N_\Xfl$ and $\alg N_\wo$. For $n'\in N_v$ the element
 $\wo\iota(n')\wo^{-1}$ lies in $N^\sharp_v$, and
 \[
  \psi_{N_M,v}\bigl(\wo\iota(n')\wo^{-1}\bigr)
    =\psi_v\Bigl(\sum_{i=1}^{\rk-1}n'_{i,i+1}\Bigr).
 \]
\end{enumerate}
\end{lemma}

These are direct computations in the basis of \zcref{sub:si-coordinates}.
The map $\wo$ sends the symplectic basis $(e_i,e_{-i})$ of $W$ to
$(x_i,x_i^\vee)$ and $(x_i,x_i^\vee)$ to $((-1)^{\rk-i}e_{-(\rk+1-i)},
(-1)^{\rk-i+1}e_{\rk+1-i})$, which gives \zcref[noname]{item:uf-o-group}.
The group $\wo^{-1}\alg N^\sharp\wo$ consists of the elements that are
upper unitriangular in the basis $(e_1,\dots,e_\rk,x_\rk^\vee,\dots,x_1^\vee,
x_1,\dots,x_\rk,e_{-\rk},\dots,e_{-1})$, which gives
\zcref[noname]{item:uf-o-stab}; then
\zcref[noname]{item:uf-o-char} and \zcref[noname]{item:uf-o-target} follow by
computing the action of $\wo u\wo^{-1}$ and $\wo\iota(n')\wo^{-1}$ on
$\Ambp=X\oplus L_\rk$, using $u_{k,k+1}=-\sfsh{x_{k+1}}{ux_k^\vee}$.

\begin{remark}[On the choice of $\wo$]\label{rem:uf-wo}
The element used for the same purpose in \cite[\S2.1]{MR3619910} is the
product $w_U\,w'^{-1}$ of the long Siegel
Weyl element of the ambient group and of that of the group of
$(X\oplus X^\vee)^\perp$. Such a product does not satisfy
\zcref[noname]{item:uf-o-char} with our conventions, which differ from
those of \cite{MR3619910} in the sign of the flag character and in
the realization of the Weil representation. The element $\wo$ is
$w_U\iota(w'_U)^{-1}$, with $w'_U=\sm0{1_\rk}{-1_\rk}0$ in the basis of $W$,
multiplied on the right by the element of $\GL(X)$ that acts on $x_i$ by
$(-1)^{\rk-i+1}$.
\end{remark}

\subsection{The local descent integral}\label{sub:uf-local}

In this subsection $v$ is a place, $\sigma$ is an irreducible generic
representation of $\GL_{\Nd,v}$ with Whittaker model
$\Wmod\sigma{\psi_{N_M,v}}$, and $I_v(\sigma,s)$ is the space of
\zcref{def:si-local-induced}; the definition makes sense for such
$\sigma$.

\paragraph{Lifts and measures.} Fix elements
$\widetilde\wo_v\in\Mp(\Wsh_v)$ over $\wo$ with
$\widetilde\wo_v=s_{K^\sharp_v}(\wo)$ for almost all $v$, such that the
image of $(\widetilde\wo_v)_v$ in $\Mp(\Wsh_\A)$ is $\iota_F(\wo)$; this is
possible since $\wo$ is a signed permutation matrix. Unipotent elements
are lifted canonically (\zcref{prop:mp-unipotent}); since a unipotent group
has no nontrivial homomorphism to $\mu_2$, this is the only splitting, it
is preserved by conjugation, and $\tilde\iota$ maps the canonical lift of
$u\in N_v$ to that of $\iota(u)$.

We fix $F$-rational invariant top forms $\omega_\Xfl$ on $\alg N_\Xfl$
and $\omega_\wo$ on $\alg N_\wo$, give $N_{\Xfl,v}$ and $N_{\wo,v}$ the
measures $\meas{\omega_\Xfl}_{\psi_v}$ and $\meas{\omega_\wo}_{\psi_v}$
(\zcref{sub:nt-groups}), and $N_{\wo,v}\backslash N_{\Xfl,v}$ the
quotient measure $du$. The specific forms are fixed together with the
other measures of the factorization. For
almost all $v$ both groups of integral points have volume one, and the
products of the local measures are the Tamagawa measures
(\zcref{sub:nt-groups}).

\begin{definition}[The local descent integral]\label{def:uf-local}
Let $W\in I_v(\sigma,s)$, $g\in G_v$ and $\Phi\in\Sch(W^-_v)$.
Choose $\tilde g\in\Mp(W_v)$ over $g$, and put
\[
 \Aint_v(W,\Phi;g)=\int_{N_{\wo,v}\backslash N_{\Xfl,v}}
   W\bigl(\widetilde\wo_v\,u\,\tilde\iota(\tilde g)\bigr)\,
   \bigl(\sigma_{\psi_v^{-1}}(j_\Xfl(u))\,\omega_{\psi_v^{-1}}(\tilde g)\Phi\bigr)(e_{-\rk})\,
   \psi_{N_\Xfl,v}(u)^{-1}\,du .
\]
\end{definition}

\begin{lemma}[The local descent integral]\label{lem:uf-local}
\leavevmode
\begin{enumerate}[label=\textup{(\alph*)},ref=\alph*]
\item\label{item:uf-l-def} The integrand is a function of $u\in
 N_{\wo,v}\backslash N_{\Xfl,v}$ and does not depend on the choice of $\tilde g$ over $g$.
\item\label{item:uf-l-conv} The integral converges absolutely, uniformly
 for $g$ in compact subsets of $G_v$, and for every \stsec{} section
 $W_s$ of $I_v(\sigma,s)$ the integral is uniformly convergent for $s$ in compact
 subsets of $\C$. If $v$ is finite, the integrand is compactly supported
 on $N_{\wo,v}\backslash N_{\Xfl,v}$, uniformly in $s$. Hence
 $s\mapsto\Aint_v(W_s,\Phi;g)$ is entire, and $\Aint_v(W,\Phi;\cdot)$ is a
 smooth function on $G_v$.
\item\label{item:uf-l-whit} $\Aint_v(W,\Phi;n'g)=\psi_{N,v}(n')\,
 \Aint_v(W,\Phi;g)$ for $n'\in N_v$.
\item\label{item:uf-l-equiv} For $g_0\in G_v$ and $\tilde g_0$ over $g_0$,
 \[
  \Aint_v\bigl(W(\cdot\,\tilde\iota(\tilde g_0)),\,
     \omega_{\psi_v^{-1}}(\tilde g_0)\Phi;\,g\bigr)=\Aint_v(W,\Phi;gg_0).
 \]

\item\label{item:uf-l-unr} Let $v$ be finite and \pgood{}, with $\psi_v$
 of \ordw{} zero, let $\sigma$ be unramified, let $W^\circ\in
 I_v(\sigma,s)$ be the $K^\sharp_v$-invariant element with
 $W^\circ(1)=1$. Suppose that
$\widetilde\wo_v=s_{K^\sharp_v}(\wo)$,
 and let $\Phi^\circ=\ind_{L^-_v}$. If
 $\vol(N_{\Xfl,v}\cap K^\sharp_v)=\vol(N_{\wo,v}\cap K^\sharp_v)=1$, then
 $\Aint_v(W^\circ,\Phi^\circ;1)=1$.
\end{enumerate}
\end{lemma}

Part \zcref[noname]{item:uf-l-def} follows from
\zcref[noname]{item:uf-o-char} of \zcref{lem:uf-orbit}. The other parts are
\cite[Lemmas~4.5 and~4.9]{MR3619910} in our conventions (\zcref{rem:uf-wo}),
part \zcref[noname]{item:uf-l-unr} being \cite[Lemma~4.5(4)]{MR3619910};
the arguments, written there for the ambient group $\Sp_{4\rk}$, apply
verbatim to its metaplectic cover, since all unipotent elements are lifted
canonically.

\subsection{The global unfolding}\label{sub:uf-global}

For an automorphic function $\varphi$ on $\cG_\A$ (\zcref{sub:ds-map}) put
\[
 \varphi_U(x)=\int_{[\alg U]}\varphi(ux)\,du,\qquad
 \mathcal W_{N_M}(\varphi_U)(x)=\int_{[\alg N_M]}\varphi_U(nx)\,
   \psi_{N_M}(n)^{-1}\,dn\qquad(x\in\cG_\A),
\]
the unipotent elements being lifted canonically
(\zcref[noname]{item:mp-rat-unip} of \zcref{lem:mp-rational}); for
$\varphi=E(\cdot,F_s)$ with $\operatorname{Re}s$ large this is compatible
with \zcref{def:si-whittaker-coefficient}. For a continuous function $f$
on $[\alg G]$ put
\[
 \wfn{\psi_N}{f}(g)=\int_{[\alg N]}f(ug)\,\psi_N(u)^{-1}\,du\qquad(g\in\adl G).
\]
This is the Whittaker function $\wfn{\psiR}{f}$ for the datum $\ldes$. The
quotient $N_{\wo,\A}\backslash N_{\Xfl,\A}$ carries the quotient of the
Tamagawa measures.

\begin{proposition}[The Whittaker coefficient of the descent]
\label{prop:uf-global}
Let $\varphi\in\mathcal E^\infty_\tau$, $g\in\adl G$ and
$\Phi\in\Sch(W^-_\A)$, and choose $\tilde g\in\Mp(W_\A)$ over $g$. Then
\[
 \wfn{\psi_N}{\Dmap(\varphi;\Phi)}(g)
 =\int_{N_{\wo,\A}\backslash N_{\Xfl,\A}}
   \mathcal W_{N_M}(\varphi_U)\bigl(\iota_F(\wo)\,u\,\tilde\iota(\tilde g)\bigr)
   \bigl(\sigma_{\psi^{-1}}(j_\Xfl(u))\,\omega_{\psi^{-1}}(\tilde g)\Phi\bigr)(e_{-\rk})\,
   \psi_{N_\Xfl}(u)^{-1}\,du ,
\]
and the integral converges absolutely.
\end{proposition}

This is \cite[Theorem~9.7(1)]{MR2848523} in the form of
\cite[Theorem~6.3 and Remark~6.4]{MR3619910}, through \zcref{rem:ds-grs}.
The computation of loc.\ cit., written for the ambient group $\Sp_{4\rk}$,
applies verbatim to $\widetilde\Sp_{4\rk}$, all the elements that occur
being rational, lifted by $\iota_F$, or unipotent, lifted canonically
(\zcref{lem:mp-rational}). The element $\gamma$ of
\cite[\S2.1]{MR3619910} is $w_U\iota(w'_U)^{-1}$, and $\wo=\gamma k$ with
the element $k$ of \zcref{rem:uf-wo}; the change of variables $u\mapsto
k^{-1}uk$ on $\alg N_\Xfl$ accounts for the different signs in the flag
character and in the Weil representation. Absolute convergence follows
from \zcref{lem:uf-local}.

\subsection{Genericity of the descent}\label{sub:uf-generic}

\begin{proposition}[Genericity of the descent]\label{prop:uf-generic}
Let $\tau\in\Tset(\alg G)$. There is
$f\in\Dmap_\tau$ with $\wfn{\psi_N}{f}\ne0$.
\end{proposition}

\begin{proof}
By \zcref{prop:uf-global}, the Whittaker coefficient of
$\Dmap(\varphi;\Phi)$ is the coefficient computed in
\cite[Theorem~9.7(1)]{MR2848523}, which is shown there not to vanish
identically as $\varphi$ ranges over the residual representation and
$\Phi$ over the Schwartz space. In the paragraphs preceding that
theorem, the nonvanishing is deduced from
\cite[Theorem~8.1 and Propositions~9.3 and~9.5]{MR2848523}.
The hypothesis on the degrees of the $\tau_i$ is not used in these
parts of the argument.
\end{proof}

By \zcref{prop:ds-cusp,prop:uf-generic}, for
$\tau\in\Tset^{\regd}(\alg G)$ the descent $\Dmap_\tau$ is a
nonzero space of cusp forms whose Whittaker coefficient for $\ldes$
does not vanish identically. The Petersson unfolding will show that
every irreducible constituent is generic, that there is only one, and that this constituent is strongly generic (\zcref{thm:uf-ident}).

\subsection{Measures}\label{sub:uf-measures}

Only in this subsection, let $\alg G$ be either $\bSp(W)$ with
$\dim W=2\rk$, or the full quasi-split group $\bOr(V)$ with
$\dim V=2\rk$ and $\rk\ge2$. We fix the Haar measures needed both for the
symplectic Petersson unfolding and for the theta correspondence in
\zcref{sec:th}, and compare them with \zcref{sub:nt-groups}.

\paragraph{Compact subgroups and a reflection.}
For $\alg G=\bSp(W)$ and every finite place $v$ put
$K_v=\{g\in G_v:\iota(g)\in K^\sharp_v\}$. For almost all $v$,
$K^\sharp_v$ stabilizes the lattice spanned by the basis of
\zcref{sub:si-coordinates}, and $K_v$ stabilizes the lattice in $W_v$
spanned by the basis of $W$. This lattice is self-dual, and $K_v$ is
hyperspecial.

For $\alg G=\bOr(V)$ choose an $F$-rational reflection $\rs\in G$ and
an $F$-basis of $V$. At each finite place let $M_v$ be the sum of the
lattice spanned by this basis and its image under $\rs$, and set
$K_v=\{g\in G_v:gM_v=M_v\}$. Then $\rs\in K_v$. For almost all $v$,
$M_v$ is self-dual and $K_v\cap G^\circ_v$ is hyperspecial.
For $t=(t_v)_v\in\mu_{2,\A}$ write $\rs_t$ for the element of $\adl G$
whose component is $\rs$ if $t_v=-1$ and $1$ otherwise. This is defined
adelically because $\rs\in K_v$ for almost all $v$, and gives a section of
$\det:\adl G\to\mu_{2,\A}$.

\begin{definition}[Measures on $G$]\label{def:uf-measures}
Fix a nonzero invariant differential form $\omega_G$ of top degree on
$\alg G^\circ$, defined over $F$. For every place $v$ let $dg_v$ be the
Haar measure on $G_v$ given by
\[
 \int_{G_v}\phi(g)\,dg_v=\begin{cases}
 \displaystyle\int_{G_v}\phi(x)\,\meas{\omega_G}_{\psi_v}(x)&\text{in the symplectic case,}\\[8pt]
 \displaystyle\frac12\sum_{e\in\{1,\rs\}}\int_{G^\circ_v}\phi(xe)\,
   \meas{\omega_G}_{\psi_v}(x)&\text{in the orthogonal case,}
 \end{cases}
\]
that is, the product of $\meas{\omega_G}_{\psi_v}$ on $G^\circ_v$ and the
probability measure on $G_v/G^\circ_v$. The formula is independent of
the chosen reflection, since changing the representative of the
nonidentity component is absorbed by translation in $G^\circ_v$.
The group $N_v$ carries the
measure $du_v=\meas{\omega_N}_{\psi_v}$ of \zcref{sub:wc-local}, and
$N_v\backslash G_v$ the quotient measure, which we also denote by $dg_v$.
On $\adl G$ we use the product measure $dg=\prod_vdg_v$
(\zcref{lem:uf-measures}), and on $N_\A\backslash\adl G$ the quotient of
$dg$ by the Tamagawa measure of $N_\A$.
\end{definition}

The measure $dg_v$ depends on $\omega_G$ and $\psi_v$. In the comparison
of \zcref{sec:uf} with the local Whittaker forms only the products over
finite sets of places matter, and these are independent of $\omega_G$ and
$\psi$ by the product formula, as long as the set contains the places at
which the volumes of \zcref[noname]{item:uf-m-unr} of
\zcref{lem:uf-measures} differ from their generic values.

\begin{lemma}[Measures]\label{lem:uf-measures}
\leavevmode
\begin{enumerate}[label=\textup{(\alph*)},ref=\alph*]
\item\label{item:uf-m-unr} For almost all $v$,
 \[
  \vol\bigl(K_v\cap G^\circ_v,\ \meas{\omega_G}_{\psi_v}\bigr)=\Delta_{G,v}(1)^{-1},
 \]
 and $N_v\cap K_v$ has volume one for the measure defined by
 $\omega_N$. In the symplectic setting of this section, the groups
 $U_v\cap K^\sharp_v$, $N_{M,v}\cap K^\sharp_v$,
 $N_{\Xfl,v}\cap K^\sharp_v$ and $N_{\wo,v}\cap K^\sharp_v$ also have
 volume one for the measures defined by $\omega_U$
 (\zcref{sub:si-coordinates}), any $F$-rational invariant form on
 $\alg N_M$, $\omega_\Xfl$ and $\omega_\wo$ (\zcref{sub:uf-local}).
\item\label{item:uf-m-tam} The product of the measures
 $\meas{\omega_G}_{\psi_v}$ converges, in the sense that
 $\prod_{v\notin S}\vol(K_v\cap G^\circ_v)$ converges absolutely for
 every finite set $S$ outside which \zcref{item:uf-m-unr} holds, and this product defines a Haar measure $dg^\circ$ on $\adl{G^\circ}$. This measure is the Tamagawa measure of $\alg G^\circ$. The Tamagawa measure does not depend on $\omega_G$
 and $\psi$, and
 \[
  \vol\bigl(G^\circ\backslash\adl{G^\circ},dg^\circ\bigr)=\begin{cases}
   1&\text{in the symplectic case,}\\ 2&\text{in the orthogonal case.}\end{cases}
 \]
\item\label{item:uf-m-prob} The product measure $dg$ on $\adl G$ is a Haar
 measure, and the quotient of $dg$ by the counting measure on $G$ is the
 probability measure on $[\alg G]$ of \zcref{sub:nt-groups}.
\end{enumerate}
\end{lemma}

Part \zcref[noname]{item:uf-m-unr} is the usual computation of the volume
of the integral points of a smooth group scheme with connected special
fiber \cite[Theorem~2.2.5]{MR670072}, with the orders of $\Sp_{2\rk}(k_v)$
and $\SO(V)(k_v)$ \cite[(3.1)]{MR1474159}. For
\zcref[noname]{item:uf-m-tam}, the product $\prod_v d_{\psi_v}x$ is the
Tamagawa measure of $\A$, so that $\prod_v\meas{\omega_G}_{\psi_v}$ is the
Tamagawa measure, with convergence factors $1$ since the partial products
of $\zeta_F(2)\cdots\zeta_F(2\rk)$, respectively of
$L(\rk,\chi_V)\zeta_F(2)\cdots\zeta_F(2\rk-2)$, converge; and
$\tau(\bSp(W))=1$, $\tau(\bSO(V))=2$ \cite[Theorems~3.5.1 and~4.5.1]{MR670072}.
For \zcref[noname]{item:uf-m-prob} in the orthogonal case, $\det\colon\adl
G\to\mu_{2,\A}$ is surjective with kernel $\adl{G^\circ}$, $t\mapsto\rs_t$
is a section, and the fibers of $(x,t)\mapsto Gx\rs_t$ from
$(G^\circ\backslash\adl{G^\circ})\times\mu_{2,\A}$ onto $[\alg G]$ have two
elements.

\noindent
From now on we return to $\alg G=\bSp(W)$.

\subsection{The constant term and the Whittaker coefficient}
\label{sub:uf-constant}

In this subsection we make the global Weyl representative explicit,
compute the constant term of the residue, and factor the inducing
Whittaker coefficient of the intertwined section for decomposable data.

\begin{lemma}[Rational Weyl elements]\label{lem:uf-weyl-global}
Let $\Wb$ be as in \zcref{sub:mp-global}, with the paired coordinates of
\zcref{sub:mp-coordinates}.
\begin{enumerate}[label=\textup{(\alph*)},ref=\alph*]
\item\label{item:uf-wg-weyl} For $S\subseteq\{1,\dots,\hdim\}$ the family
 $([\wS_S,1])_v$, in Rao coordinates at each place, lies in
 $\prod'_v\Mp(\Wb_v)$, and its image in $\Mp(\Wb_\A)$ is $\iota_F(\wS_S)$.
 For $v\notin S_0$, $[\wS_S,1]=s_v(\wS_S)$.
\item\label{item:uf-wg-bruhat} For $p_1,p_2\in P(\Wbp)$ the image of
 $([p_1,1][\wS_S,1][p_2,1])_v$ is $\iota_F(p_1\wS_Sp_2)$.
\item\label{item:uf-wg-w} Let $\Wb=\Wsh$, so that $\cG=\Mp(\Wsh)$. For every
 $v$, $\widetilde\wS_v=[\wS,\gamma_v]$ in Rao coordinates with respect to
 $\Ambp$, where $\gamma_v=\gamma((-1)^\rk,\psi_{v,1/2})$. For $v\notin S_0$,
 $\gamma_v=1$ and $\widetilde\wS_v=s_{K^\sharp_v}(\wS)$. We have
 $\prod_v\gamma_v=1$, and the image of
 $([1,\gamma_v^{-1}]\,\widetilde\wS_v)_v$ in $\Mp(\Wsh_\A)$ is
 $\iota_F(\wS)$.
\end{enumerate}
\end{lemma}

\begin{proof}
\zcref[noname]{item:uf-wg-weyl} By \zcref{prop:mp-formulas},
$[\wS_S,1]$ acts by $\gamma(\psi_{v,1/2})^{|S|}\mathcal F_S$. For
$v\notin S_0$ this fixes $\ind_{L_v^-}$, so that $[\wS_S,1]=s_v(\wS_S)$.
Globally the family acts by $\mathcal F_S$, since
$\prod_v\gamma(\psi_{v,1/2})=1$ \cite[n\textsuperscript{o}~30,
Proposition~5]{MR0165033}, and $\mathcal F_S$ preserves $\theta$ by
Poisson summation; hence its image is $\iota_F(\wS_S)$ by
\zcref{thm:mp-weil}. Part \zcref[noname]{item:uf-wg-bruhat} follows from
\zcref[noname]{item:uf-wg-weyl} and \zcref{lem:mp-rational}. Part
\zcref[noname]{item:uf-wg-w} is a computation with the Rao cocycle on
$P\times\Sp(\Wsh_v)\times P$, using $w_U=\wS_{\{1,\dots,\Nd\}}m(\antid{\Nd})$,
$\raox(w_U)=(-1)^\rk$ and $s_{\psi_v}(m(T))=[m(T),\gamma_v]$, together
with the same product formula for $\gamma_v$.
\end{proof}

For a genuine function $W_v$ on $\Mp(\Wsh_v)$, extended to
$\Mp(\Wsh_v)^{(8)}$ by $W_v([1,z]x)=zW_v(x)$, we get
$W_v([\wS,1]x)=\gamma_v^{-1}W_v(\widetilde\wS_vx)$. This is how
\zcref[noname]{item:uf-wg-w} is used below.

\paragraph{The global intertwining operator.} For a \stsec{} section $F_s$
of $I(\tau,s)$ and $x\in\cG_\A$ put
\[
 \bigl(\Mint(s)F_s\bigr)(x)=\int_{U_\A}F_s\bigl(\iota_F(\wS)\,u\,x\bigr)\,du ,
\]
where $U_\A$ carries the Tamagawa measure. Let $F_\bullet$ be a
holomorphic section of $I(\tau,s)$. The integral defining
$(\Mint(s)F_s)(x)$ converges absolutely for $\operatorname{Re}s$ large,
locally uniformly in $(s,x)$, and continues meromorphically to $\C$. If
$F_s=E^M(f_{s\mathbf 1})$ (\zcref{sub:si-eisenstein}), then
$(s-\frac12)^r\Mint(s)F_s$ is the restriction to the diagonal of the term
of the constant term along $\alg U$ of $\prod_i(s_i-1)E_{P_Q}(\cdot,f_\lambda)$
that belongs to the Weyl element mapping $\Ambp$ to $\Ambm$; this term is
holomorphic near $\lambda=\frac12\mathbf 1$, and all the other terms vanish
there \cite[(2.21), Corollary~2.1 and (2.63)]{MR2848523} (through
\zcref{lem:si-grs}; see \cite[II.1.6, IV.1.9 and IV.1.10]{MR1361168} for
the analytic properties of the intertwining operators). Consequently
$(s-\frac12)^r\Mint(s)F_s$ is holomorphic at $s=\frac12$, and
\begin{equation}\label{eq:uf-constant}
 E_{-r}(\cdot,F_\bullet)_U(x)=\lim_{s\to1/2}\bigl(s-\tfrac12\bigr)^r
   \bigl(\Mint(s)F_s\bigr)(x)\qquad(x\in\cG_\A).
\end{equation}
Since conjugation by $\iota_F(\wS)$ induces on $N_M$ the automorphism
$n\mapsto n^\natural$, which preserves $\psi_{N_M}$
(\zcref[noname]{item:si-w-char} in \zcref{sub:si-coordinates}), we have
\begin{equation}\label{eq:uf-constant-whit}
 \mathcal W_{N_M}\bigl(\Mint(s)F_s\bigr)(x)
 =\int_{U_\A}\mathcal W_{N_M}(F_s)\bigl(\iota_F(\wS)\,u\,x\bigr)\,du
\end{equation}
for $\operatorname{Re}s$ large, and, by \eqref{eq:uf-constant},
\begin{equation}\label{eq:uf-constant-lim}
 \mathcal W_{N_M}\bigl(E_{-r}(\cdot,F_\bullet)_U\bigr)
 =\lim_{s\to1/2}\bigl(s-\tfrac12\bigr)^r\mathcal W_{N_M}\bigl(\Mint(s)F_s\bigr).
\end{equation}

\paragraph{Places and spherical vectors.} We say that a finite set $S$
of places of $F$ is \emph{large for $\tau$} if $S$ contains the
archimedean places, the places above $2$, the places of the set $S_0$ of
\zcref{sub:mp-global} for $\Wsh$ and for $W$, the places at which some
$\tau_i$ is ramified, and the finite places at which one of
the following fails: $K^\sharp_v$ is the stabilizer of
$\Lambda^\sharp_v$; the assertions of \zcref{lem:uf-measures} hold;
$\widetilde\wo_v=s_{K^\sharp_v}(\wo)$; the coefficients of
$\psi_{N_M}$ and the coefficients of $\ldes$ are units; and
$\tilde\iota\circ s_{K_v}=s_{K^\sharp_v}\circ\iota$ on $K_v$. The last
condition holds for almost all $v$, because both sides are splittings of
$K_v\cong\Sp_{2\rk}(\cO_v)$, which is perfect when the residue field has
more than three elements, so that two splittings agree.

Let $v\notin S$. Then $\tau_v$ is irreducible, generic and unramified,
and a nonzero Whittaker functional of $\tau_v$ does not vanish on the
line of $\GL_\Nd(\cO_v)$-fixed vectors \cite[Theorem~5.4]{MR581582}.
Let $W^\circ_{\tau_v}$ be the $\GL_\Nd(\cO_v)$-invariant element of
$\Wmod{\tau_v}{\psi_{N_M,v}}$ with $W^\circ_{\tau_v}(1)=1$, and let
$W^\circ_{v,s}\in I_v(\tau_v,s)$ be the element that is right invariant
under $K^\sharp_v$ (embedded by $s_{K^\sharp_v}$)
with inducing Whittaker function $W^\circ_{\tau_v}$ at $1$; this element exists since $\kappa_{\psi_v}=1$ on $s_{K^\sharp_v}(K^\sharp_v\cap M_v)$
(\zcref[noname]{item:mp-hs-siegel} of \zcref{prop:mp-hyperspecial}).
Similarly $W^\circ_{v,-s}\in I_v({}^\wS\tau_v,-s)$, with
$W^\circ_{v,-s}(1)=1$. Let $\Phi^\circ_v=\ind_{L^-_v}$.

\begin{lemma}[The unramified intertwining operator]\label{lem:uf-unr}
Let $v\notin S$, with $S$ large for $\tau$. Then
\[
 \Mint_v(s)W^\circ_{v,s}=\frac{L(2s,\tau_v,\Sym^2)}{L(2s+1,\tau_v,\Sym^2)}\,
   W^\circ_{v,-s}
\]
as meromorphic functions of $s$.
\end{lemma}

\begin{proof}
Both sides are spherical, so it suffices to compute the scalar. This is
\cite[Lemma~4.2]{MR3096578} with $k=0$, for the hyperspecial representative
$\widetilde\wS_v=s_{K^\sharp_v}(\wS)$ (\zcref[noname]{item:uf-wg-w} of
\zcref{lem:uf-weyl-global}): by \zcref[noname]{item:mp-kappa-char} of
\zcref{lem:mp-kappa} and \eqref{eq:mp-weil-index}, $I_v(\tau_v,s)$ is the
induced space of loc.\ cit.\ for $\tau_v\otimes\chi_{2,v}$, and
$\Sym^2$ is unchanged by this quadratic twist.
\end{proof}

\begin{lemma}[Decomposable sections]\label{lem:uf-factor}
There are nonzero Whittaker functionals $\Lambda_v$ on $\tau_v$, with
$\Lambda_v(\xi^\circ_v)=1$ for almost all $v$ and a fixed
$\GL_\Nd(\cO_v)$-invariant vector $\xi^\circ_v$, and an isomorphism of
$\bigotimes'_v\tau_v$ (restricted with respect to the $\xi^\circ_v$)
onto $\mathcal A(\tau)$, such that the Whittaker coefficient
$\varphi\mapsto\int_{[\alg N_M]}\varphi(n)\psi_{N_M}(n)^{-1}dn$ of
$\mathcal A(\tau)$ is $\bigotimes_v\xi_v\mapsto\prod_v\Lambda_v(\xi_v)$. With
the Whittaker models defined by these $\Lambda_v$
(\zcref{sub:si-induced}), the following holds. Let $W_v\in I_v(\tau_v,0)$
be right $\widetilde K^\sharp_v$-finite, with $W_v=W^\circ_{v,0}$ for
$v$ outside a finite set $S$ that is large for $\tau$. There is a
unique $F\in I(\tau,0)$ with
\[
 \mathcal W_{N_M}(F)(x)=\prod_vW_v(x_v)\qquad(x\in\cG_\A),
\]
the product being finite for each $x$. If $F_s=F\nu^s$ and
$W_{v,s}=W_v\nu_v^s$, then $\mathcal W_{N_M}(F_s)(x)=\prod_vW_{v,s}(x_v)$.
The sections obtained in this way span the \stsec{} sections.
\end{lemma}

We call such sections \emph{decomposable}, with local components
$W_{v,s}$.

\begin{proof}
By \zcref{sub:si-data}, $\mathcal A(\tau)$ is irreducible and isomorphic
to $\bigotimes'_v\tau_v$; fix an isomorphism. The Whittaker coefficient
$\Lambda$ is a continuous linear form on $\mathcal A(\tau)$ that
transforms under $N_{M,\A}$ by $\psi_{N_M}$. For $v\notin S$ choose
$\Lambda_v$ with $\Lambda_v(\xi^\circ_v)=1$, which is possible by the
preceding paragraph, and for $v\in S$ any nonzero Whittaker functional.
Fixing all but one component, uniqueness of local Whittaker functionals
\cite[Theorem~3.1]{MR0348047} shows that $\Lambda(\bigotimes_v\xi_v)=
c\prod_v\Lambda_v(\xi_v)$ for a constant $c$, independent of the finite
set of places at which $\xi_v\ne\xi^\circ_v$, because
$\Lambda_v(\xi^\circ_v)=1$. Since $\Lambda\ne0$ (\eqref{eq:si-gl-whittaker}) and the pure tensors span $\mathcal A(\tau)$, we have
$c\ne0$, and we replace $\Lambda_{v_0}$ by $c\Lambda_{v_0}$ for one
$v_0\in S$.

Given the $W_v$, let $f_v$ be the element of the induced representation
with $\Lambda_v\circ f_v=W_v$ (\zcref{def:si-local-induced}); for
$v\notin S$, $f_v$ is the $\widetilde K^\sharp_v$-invariant function with
$f_v(1)=\xi^\circ_v$. The function $x\mapsto\bigotimes_vf_v(x_v)$, composed
with the isomorphism onto $\mathcal A(\tau)$, is an element of the
global induced representation, and the corresponding $F\in I(\tau,0)$
satisfies $\mathcal W_{N_M}(F)(x)=\Lambda(\varphi_{F,x})=\prod_vW_v(x_v)$
by \zcref{lem:si-whittaker-coefficient}. Uniqueness holds because
$F\mapsto\mathcal W_{N_M}(F)$ is injective on $I(\tau,0)$, by the
irreducibility of $\mathcal A(\tau)$ and $\Lambda\ne0$. The assertion for
$F_s$ holds because $\nu(x)=\prod_v\nu_v(x_v)$. The functions
$\bigotimes_vf_v$ span the induced representation.
\end{proof}

\begin{lemma}[The intertwined section, factorized]\label{lem:uf-MW}
Let $S$ be large for $\tau$, let $F_\bullet$ be a decomposable \stsec{}
section with local components $W_{v,s}$, $W_{v,s}=W^\circ_{v,s}$ for
$v\notin S$, and let $x\in\cG_\A$ with $x_v\in\widetilde K^\sharp_v$ for
$v\notin S$.
\begin{enumerate}[label=\textup{(\alph*)},ref=\alph*]
\item\label{item:uf-mw-prod} As meromorphic functions of $s$,
 \[
  \mathcal W_{N_M}(\Mint(s)F_s)(x)=\frac{L^S(2s,\tau,\Sym^2)}{L^S(2s+1,\tau,\Sym^2)}
   \prod_{v\in S}\bigl(\Mint_v(s)W_{v,s}\bigr)(x_v).
 \]
\item\label{item:uf-mw-hol} The function $(s-\frac12)^r\mathcal
 W_{N_M}(\Mint(s)F_s)(x)$ is holomorphic at $s=\frac12$.
\end{enumerate}
\end{lemma}

\begin{proof}
\zcref[noname]{item:uf-mw-prod} By \eqref{eq:uf-constant-whit},
\zcref{lem:uf-factor} and
\zcref[noname]{item:uf-wg-w} of \zcref{lem:uf-weyl-global}, for
$\operatorname{Re}s$ large
\begin{align*}
 \mathcal W_{N_M}(\Mint(s)F_s)(x)
 &=\int_{U_\A}\prod_vW_{v,s}(\iota_F(\wS)_vu_vx_v)\,du\\
 &=\prod_v\int_{U_v}W_{v,s}(\widetilde\wS_vu_vx_v)\,du_v
 =\prod_v\bigl(\Mint_v(s)W_{v,s}\bigr)(x_v):
\end{align*}
the components of $\iota_F(\wS)$ are
$[1,\gamma_v^{-1}]\widetilde\wS_v$ and $\prod_v\gamma_v^{-1}=1$. The product of
the local integrals is justified by \zcref{lem:uf-unr}: for $v\notin S$
the local integral is the value of an absolutely convergent Euler product,
and $W^\circ_{v,-s}(x_v)=1$. Both sides are meromorphic in $s$
(\zcref{sub:uf-constant} and \zcref[noname]{item:si-int-cont} in
\zcref{sub:si-intertwining}), so the
identity holds for all $s$.

\zcref[noname]{item:uf-mw-hol} As recalled before \eqref{eq:uf-constant},
$(s-\frac12)^r\Mint(s)F_s$ is the restriction to the diagonal of a term of
the constant term that is holomorphic near $\lambda=\frac12\mathbf 1$, and
the Whittaker coefficient is an integral over the compact space
$[\alg N_M]$.
\end{proof}

\subsection{The local descent map}\label{sub:uf-descent}

In this subsection we show that the raw operator $\Mint_v(s)$ is
holomorphic at $s=\frac12$ on $I_v(\tau_v,s)$, by a global argument based on
\zcref{lem:uf-MW}, define the local descent map, and factor the Whittaker
coefficient of the descent of a residue. We first record two local
properties of $\Mint_v(s)$, for a place $v$ and an irreducible unitary
generic representation $\sigma$ of $\GL_{\Nd,v}$ as in
\zcref{sub:si-intertwining}. For a meromorphic function $f$ near $s_1$ let
$\operatorname{ord}_{s_1}f\in\Z\cup\{\infty\}$ be its order at $s_1$. At an
archimedean place $I_v(\sigma,0)$ carries the topology of the space of
smooth vectors of the induced representation
(\zcref{def:si-local-induced}).

\begin{lemma}[Sections supported in the big cell]\label{lem:uf-cell}
\leavevmode
\begin{enumerate}[label=\textup{(\alph*)},ref=\alph*]
\item\label{item:uf-cell-ex} There is $W_0\in I_v(\sigma,0)$ such that
 $s\mapsto(\Mint_v(s)W_0\nu_v^s)(1)$ is entire and does not vanish at
 $s=\frac12$.
\item\label{item:uf-cell-cont} Let $v$ be archimedean, $s_1\in\C$ and
 $x\in\cG_v$. There are an integer $k$ and continuous linear forms
 $\lambda_j$ $(j\ge-k)$ on $I_v(\sigma,0)$ such that
 $(\Mint_v(s)W_0\nu_v^s)(x)=\sum_{j\ge-k}\lambda_j(W_0)(s-s_1)^j$ near $s_1$
 for every $W_0\in I_v(\sigma,0)$.
\item\label{item:uf-cell-fin} There are a right $\widetilde
 K^\sharp_v$-finite $W_0\in I_v(\sigma,0)$ and $x\in\cG_v$ with
 $\operatorname{ord}_{1/2}(\Mint_v(s)W_0\nu_v^s)(x)\le0$. If
 $(\Mint_v(s)W_0\nu_v^s)(x)$ is holomorphic at $s_1$ for every right
 $\widetilde K^\sharp_v$-finite $W_0$ and every $x$, then $(\Mint_v(s)W_0\nu_v^s)(x)$ is holomorphic at $s_1$ for every $W_0\in I_v(\sigma,0)$ and every $x$.
\end{enumerate}
\end{lemma}

\begin{proof}
\zcref[noname]{item:uf-cell-ex} Take $W_0$ supported in the open cell
$\widetilde P_v\widetilde\wS_vU_v$, with
\[
 W_0(\tilde m\,u'\,\widetilde\wS_v\,u)=\delta_P(m(a))^{1/2}\kappa_{\psi_v}(\tilde
 m)W'(a)\phi(u)
\]
for some $W'\in\Wmod\sigma{\psi_{N_M,v}}$ with $W'(1)\ne0$ and a nonzero
$\phi\ge0$ in $C_c^\infty(U_v)$; then $(\Mint_v(s)W_0\nu_v^s)(1)$ is
$W'(1)\int_{U_v}\phi(u)\nu_v(\widetilde\wS_vu)^s\,du$.
\zcref[noname]{item:uf-cell-cont} follows from the meromorphic continuation
of the intertwining operator by means of a Bernstein--Sato type identity
\cite[Theorem~10.1.5 and Lemmas~10.1.2--10.1.3]{MR1170566}, which shows
that the Laurent coefficients are continuous in $W_0$.
\zcref[noname]{item:uf-cell-fin} For $v$ finite take $W_0$ as in
\zcref[noname]{item:uf-cell-ex}; for $v$ archimedean it follows from
\zcref[noname]{item:uf-cell-ex}, \zcref[noname]{item:uf-cell-cont} and the
density of the $\widetilde K^\sharp_v$-finite vectors.
\end{proof}

\begin{lemma}[The raw operator at $s=\frac12$]\label{lem:uf-raw-holo}
The operator
$\Mint_v(s)$ of \eqref{eq:si-raw} is holomorphic at $s=\frac12$ on
$I_v(\tau_v,s)$: for every \stsec{} section $W_s$ of
$I_v(\tau_v,s)$ and every $x$, the function $s\mapsto(\Mint_v(s)W_s)(x)$ is
holomorphic at $s=\frac12$.
\end{lemma}

\begin{proof}
The argument combines the holomorphy of the global operator, shown in
\cite[proof of Theorem~2.1, p.~38]{MR2848523} and used here in the form of
\zcref{lem:uf-MW}, with the isolation of one place by sections supported
in the big cell (\zcref{lem:uf-cell}). Let $v_0$ be
a place, $W_s=W_0\nu_{v_0}^s$ a \stsec{} section of
$I_{v_0}(\tau_{v_0},s)$, and $x_0\in\cG_{v_0}$. Suppose first that $W_0$ is
right $\widetilde K^\sharp_{v_0}$-finite. Let $S$ be a set of places that
is large for $\tau$ and contains $v_0$. For $v\in
S\smallsetminus\{v_0\}$ choose, by \zcref[noname]{item:uf-cell-fin} of
\zcref{lem:uf-cell} for $\sigma=\tau_v$ (\zcref{sub:si-data}), a right
$\widetilde K^\sharp_v$-finite $W_{v,0}$ and $x_v$ with
$\operatorname{ord}_{1/2}f_v\le0$, where
$f_v(s)=(\Mint_v(s)W_{v,0}\nu_v^s)(x_v)$. Put $W_{v_0,0}=W_0$, $x_{v_0}=x_0$
and $f_{v_0}(s)=(\Mint_{v_0}(s)W_s)(x_0)$, and $W_{v,0}=W^\circ_{v,0}$,
$x_v=1$ for $v\notin S$. Let $F_\bullet$ be the decomposable \stsec{}
section with these local components (\zcref{lem:uf-factor}). By
\zcref{lem:uf-MW}, the function
\[
 \bigl(s-\tfrac12\bigr)^r\,\frac{L^S(2s,\tau,\Sym^2)}{L^S(2s+1,\tau,\Sym^2)}
 \prod_{v\in S}f_v(s)
\]
is holomorphic at $s=\frac12$. By \zcref{lem:si-leading},
$(s-\frac12)^rL^S(2s,\tau,\Sym^2)$ has a finite nonzero limit at
$s=\frac12$, and $L^S(2s+1,\tau,\Sym^2)$ is holomorphic and nonzero near
$s=\frac12$, being given there by an absolutely convergent Euler product.
Hence $\prod_{v\in S}f_v$ is holomorphic at $\frac12$, and
$\operatorname{ord}_{1/2}f_{v_0}\ge-\sum_{v\ne v_0}\operatorname{ord}_{1/2}f_v\ge0$.
This proves the lemma for right $\widetilde K^\sharp_{v_0}$-finite $W_0$, hence
for all $W_0$ if $v_0$ is finite, and for all $W_0$ if $v_0$ is archimedean by
\zcref[noname]{item:uf-cell-fin} of \zcref{lem:uf-cell}.
\end{proof}

\begin{definition}[The local descent map]\label{def:uf-descent}
For $W\in I_v(\tau_v,\frac12)$, written as $W=W_{1/2}$ for a \stsec{}
section $W_s$, and $\Phi\in\Sch(W^-_v)$ put
\[
 \Dmap_v(W,\Phi)=\Aint_v\bigl(\Mint_v(\tfrac12)W,\Phi;\,\cdot\,\bigr),
\]
where $\Mint_v(\frac12)W=\lim_{s\to1/2}\Mint_v(s)W_s\in
I_v({}^\wS\tau_v,-\frac12)$ and $\Aint_v$ is formed for
$\sigma={}^\wS\tau_v$ and $s=-\frac12$.
\end{definition}

By \zcref{lem:uf-raw-holo} and \zcref[noname]{item:si-int-cont} of
\zcref{sub:si-intertwining}, $\Mint_v(\frac12)W$ is well defined and
depends only on $W$, and by \zcref{lem:uf-local} the map $\Dmap_v$ is a
$G_v$-equivariant (for the action
$(W,\Phi)\mapsto(W(\cdot\,\tilde\iota(\tilde g)),\omega_{\psi_v^{-1}}(\tilde
g)\Phi)$) linear map from $I_v(\tau_v,\frac12)\otimes\Sch(W^-_v)$
to the space of smooth functions $f$ on $G_v$ with
$f(n'g)=\psi_{N,v}(n')f(g)$.

\begin{proposition}[The Whittaker coefficient of the descent, factorized]
\label{prop:uf-W}
Let $S$ be large for $\tau$, let $F_\bullet$ be a decomposable
\stsec{} section with local components $W_{v,s}$, $W_{v,s}=W^\circ_{v,s}$
for $v\notin S$, and let $\Phi=\bigotimes_v\Phi_v$
with $\Phi_v=\Phi^\circ_v$ for $v\notin S$. Let
$f=\Dmap(E_{-r}(\cdot,F_\bullet);\Phi)$. Then for $g\in\adl G$,
\[
 \wfn{\psi_N}{f}(g)=2^{-r}\,\frac{R^S(\tau)}{L^S(2,\tau,\Sym^2)}
   \prod_{v\in S}\Dmap_v(W_{v,1/2},\Phi_v)(g_v)
   \prod_{v\notin S}\Aint_v\bigl(W^\circ_{v,-1/2},\Phi^\circ_v;g_v\bigr),
\]
where $R^S(\tau)=\lim_{u\to1}(u-1)^rL^S(u,\tau,\Sym^2)$, which is finite and
nonzero (\zcref{lem:si-leading}). For $v\notin S$ the function
$g_v\mapsto\Aint_v(W^\circ_{v,-1/2},\Phi^\circ_v;g_v)$ is right
$K_v$-invariant and equal to $1$ at $g_v=1$, so that the product is
finite.
\end{proposition}

\begin{proof}
For $v\notin S$ the assertions on $\Aint_v(W^\circ_{v,-1/2},\Phi^\circ_v;\cdot)$
follow from \zcref[noname]{item:uf-l-unr} and
\zcref[noname]{item:uf-l-equiv} of \zcref{lem:uf-local}. Multiply the
identity of \zcref[noname]{item:uf-mw-prod} of \zcref{lem:uf-MW} by
$(s-\frac12)^r$ and let $s\to\frac12$: by \zcref{lem:si-leading} and
\zcref{lem:uf-raw-holo}, and by \eqref{eq:uf-constant-lim}, this gives the factorization of
$\mathcal W_{N_M}(E_{-r}(\cdot,F_\bullet)_U)$. Substituting it into
\zcref{prop:uf-global}, the global integral is the product of the local
integrals, by \zcref{lem:uf-local} and since $\iota_F(\wo)$ is the image of
$(\widetilde\wo_v)_v$.
\end{proof}

\subsection{The local Shimura integral}\label{sub:uf-shimura}

In this subsection $v$ is a place and $\sigma$ is an irreducible unitary
representation of $G_v$ (realized on smooth vectors) that admits a
nonzero continuous linear form $\lambda$ with
$\lambda(\sigma(u)y)=\psi_{N,v}(u)^{-1}\lambda(y)$ for $u\in N_v$. The
functions $t(g)=\lambda(\sigma(g)y)$, $y\in V_\sigma$, are smooth, satisfy
$t(ug)=\psi_{N,v}(u)^{-1}t(g)$, and are said to lie in a
$\psi_{N,v}^{-1}$-Whittaker space of $\sigma$.

\begin{definition}[The local Shimura integral]\label{def:uf-shimura}
Let $t$ lie in a $\psi_{N,v}^{-1}$-Whittaker space of $\sigma$, let
$W_s$ be a holomorphic section of $I_v(\tau_v,s)$, and let
$\Phi\in\Sch(W^-_v)$. With the measures of \zcref{def:uf-measures}, put
\[
 \Zsh(t,W_s,\Phi;s)=\int_{N_v\backslash G_v}\Aint_v(W_s,\Phi;g)\,t(g)\,dg_v ,
\]
\end{definition}

The integrand is a function on $N_v\backslash G_v$ by
\zcref[noname]{item:uf-l-whit} of \zcref{lem:uf-local}.

\begin{lemma}[The local Shimura integral]\label{lem:uf-shimura}
\leavevmode
\begin{enumerate}[label=\textup{(\alph*)},ref=\alph*]
\item\label{item:uf-s-conv} There is $s_0\in\R$, depending on $\sigma$ and
 $\tau_v$, such that the integral converges absolutely for $\operatorname{Re}s>s_0$. The integral continues to a meromorphic function of $s$, which is a rational function of $q_v^{-s}$ if $v$ is finite.
\item\label{item:uf-s-inv} For $g_0\in G_v$ and $\tilde g_0$ over $g_0$,
 \[
  \Zsh\bigl(t(\cdot\,g_0),W_s(\cdot\,\tilde\iota(\tilde g_0)),
   \omega_{\psi_v^{-1}}(\tilde g_0)\Phi;s\bigr)=\Zsh(t,W_s,\Phi;s),
 \]
\item\label{item:uf-s-test} For every $s_1\in\C$ there are data
 $(t,W_s,\Phi)$, finite in number, such that the sum of the corresponding
 integrals is holomorphic and nonzero in a neighborhood of $s_1$. If $v$
 is finite there are data for which the integral is identically $1$.
\item\label{item:uf-s-unr} Let $v$ be finite and outside a set $S$ that is
 large for $\tau$, and suppose that $\sigma$ is unramified, with a
 right $K_v$-invariant $t^\circ$ in its Whittaker space such that
 $t^\circ(1)=1$. Then
 \[
  \Zsh\bigl(t^\circ,W^\circ_{v,s},\Phi^\circ_v;s\bigr)
  =\Delta_{G,v}(1)^{-1}\,\frac{L(s+\frac12,\sigma\times\tau_v)}
       {L(2s+1,\tau_v,\Sym^2)},
 \]
 Here $L(s,\sigma\times\tau_v)$ is the Rankin--Selberg factor of
 the image of the Satake parameter of $\sigma$ under the standard
 representation and of that of $\tau_v$.
\end{enumerate}
\end{lemma}

\begin{proof}
These are the local integrals \cite[(10.57)]{MR2848523} of the
Rankin--Selberg integral \cite[Theorem~10.4]{MR2848523}, in the form
\cite[(4.11)]{MR3619910}, with the roles of the linear and the
metaplectic group exchanged and with the conversions of
\zcref{prop:uf-global} ($\wo$ in place of $\gamma$).

\zcref[noname]{item:uf-s-conv} This is
\cite[Proposition~6.5]{MR1675971}; see also
\cite[\S10.6, p.~308]{MR2848523} and \cite[\S4.4]{MR3619910}.

\zcref[noname]{item:uf-s-inv} This follows from
\zcref[noname]{item:uf-l-equiv} of \zcref{lem:uf-local} and the
invariance of the quotient measure, after the change of variables
$g\mapsto gg_0^{-1}$.

\zcref[noname]{item:uf-s-test} This is
\cite[Propositions~6.6 and~6.7]{MR1675971}, also stated in
\cite[\S10.6, p.~308]{MR2848523}.

\zcref[noname]{item:uf-s-unr} The integral is
$\vol(K_v)\vol(N_v\cap K_v)^{-1}$ times the quotient of $L$-functions
when the measures on $N_{\Xfl,v}$ and $N_{\wo,v}$ give the integral
points volume one. This is the computation
\cite[(10.62)]{MR2848523}, proved in \cite[Theorem~6.3]{MR1675971},
whose parameter is $s(k+1)-k/2$ with $k=2\rk$; the volume factor is
that of \cite[(4.15)]{MR3619910}.
By \zcref[noname]{item:uf-m-unr} of \zcref{lem:uf-measures}, the
volumes are $\Delta_{G,v}(1)^{-1}$ and $1$.
\end{proof}

\subsection{The Petersson unfolding}\label{sub:uf-petersson}

For a \stsec{} section $F_s$ of $I(\tau,s)$, $\Phi\in\Sch(W^-_\A)$ and
$g\in\adl G$ let
\[
 \Aint(F_s,\Phi;g)=\int_{N_{\wo,\A}\backslash N_{\Xfl,\A}}
   \mathcal W_{N_M}(F_s)\bigl(\iota_F(\wo)\,u\,\tilde\iota(\tilde g)\bigr)
   \bigl(\sigma_{\psi^{-1}}(j_\Xfl(u))\,\omega_{\psi^{-1}}(\tilde g)\Phi\bigr)(e_{-\rk})\,
   \psi_{N_\Xfl}(u)^{-1}\,du ,
\]
For decomposable $F_s$ and pure tensors $\Phi$ the integral $\Aint(F_s,\Phi;g)$ is the product of the local integrals $\Aint_v(W_{v,s},\Phi_v;g_v)$, by
the argument at the end of the proof of \zcref{prop:uf-W}. For a cusp
form $\xi$ on $[\alg G]$ put $\wfn{\psi_N^{-1}}{\xi}(g)=\int_{[\alg
N]}\xi(ug)\psi_N(u)\,du$.

\begin{proposition}[The Petersson unfolding]\label{prop:uf-petersson}
There is $s_3\in\R$ with the following property. Let $F_\bullet$ be a
holomorphic section of $I(\tau,s)$, $\Phi\in\Sch(W^-_\A)$, and let $\xi$
be a smooth cusp form on $[\alg G]$ that lies in an irreducible \cusprep{}. Put $f_s=\Dmap(E(\cdot,F_s);\Phi)$. Then for $\operatorname{Re}s>s_3$
\[
 \pet{f_s}{\xi}=\int_{N_\A\backslash\adl G}\Aint(F_s,\Phi;g)\,
   \wfn{\psi_N^{-1}}{\xi}(g)\,dg ,
\]
the integral being absolutely convergent. Both sides are meromorphic
functions of $s$.
\end{proposition}

This is \cite[Theorem~10.4 and (10.6)]{MR2848523}, in the form of
\cite[Theorem~6.5 and Remark~6.6]{MR3619910}, through \zcref{rem:ds-grs}
and with the conversions explained after
\zcref{prop:uf-global}; the proof in \cite[\S10.3]{MR2848523} does not use
the degrees of the $\tau_i$, and the unfolding is formal, so that it holds
for the measures of \zcref{def:uf-measures}. Meromorphy follows from
\cite[IV.1.9]{MR1361168} and \cite[Theorem~2.2]{MR2402686}.

\begin{proposition}[The descent is orthogonal to cusp forms with vanishing Whittaker function]
\label{prop:uf-orth}
Let $\tau\in\Tset^{\regd}(\alg G)$ and let $\xi$ be a smooth
cusp form lying in an irreducible \cusprep{}.
If $\wfn{\psi_N^{-1}}{\xi}=0$, then
$\pet f\xi=0$ for every $f\in\Dmap_\tau$.
\end{proposition}

\begin{proof}
By \zcref{prop:uf-petersson}, $\pet{f_s}\xi$ factors through the Whittaker
function of $\xi$, hence vanishes for $\operatorname{Re}s$ large, and then
for all $s$. Taking the leading coefficient at $s=\frac12$ gives
$\pet f\xi=0$ for $f=\Dmap(E_{-r}(\cdot,F_\bullet);\Phi)$. This is the
argument of \cite[Theorem~10.4]{MR2848523}; compare
\cite[Theorem~6.1(1)]{MR3619910}.
\end{proof}

\subsection{Identification of the descent}\label{sub:uf-ident}

We use the space $\Lcusp([\alg G])_{\psi_N}$ of
\zcref{sub:wc-generic}, the orthogonal complement of the cusp forms
whose $\psi_N$-Whittaker coefficient vanishes after every right
translation.

\begin{theorem}[The descent]\label{thm:uf-ident}
Let $\tau\in\Tset^{\regd}(\alg G)$, with central character $\chi$.
\begin{enumerate}[label=\textup{(\alph*)},ref=\alph*]
\item\label{item:uf-i-irr} The closure of $\Dmap_\tau$ in
 $L^2([\alg G])$ is irreducible. Let $\pi_\tau$ be the \cusprep{} on this closure.
\item\label{item:uf-i-gen} $\pi_\tau\in\Cusp^{\psiR}(\alg G)$, for
 the datum $(\alg N,\ldes)$.
\item\label{item:uf-i-tr} The standard transfer of $\pi_\tau$ is
 $\tau\boxplus\chi$, and $\nsum(\pi_\tau)=r+1$.
\item\label{item:uf-i-uniq} Let $\pi\in\Cusp^{\psiR}(\alg G)$, for the
 datum of \zcref[noname]{item:uf-i-gen}, and suppose that the standard
 transfer of $\pi$
 is $\tau\boxplus\chi$. Then
 $V_\pi=V_{\pi_\tau}$.
\end{enumerate}
\end{theorem}

By \zcref{item:uf-i-gen,item:uf-i-tr,item:uf-i-uniq}, the representation $\pi_\tau$
depends only on $\tau$, and not on the ordering of the summands of $\tau$
that was fixed in \zcref{sub:si-data}.

\begin{proof}
\emph{Step 1: genericity.} By \zcref{prop:ds-cusp}, $\Dmap_\tau$ is
a nonzero space of cusp forms. The closure of $\Acusp(\alg G)_{\psi_N,0}$ in
$\Lcusp([\alg G])$ is a Hilbert sum of irreducible \cuspreps{}, and the
smooth vectors of each of them lie in $\Acusp(\alg G)_{\psi_N,0}$
(\zcref{sub:wc-generic}), so that their complex conjugates satisfy the
hypothesis of \zcref{prop:uf-orth}. Since $(f,\xi')=\pet f{\bar\xi'}$,
that proposition shows that $\Dmap_\tau$ is orthogonal to each of these
summands, so that the closure of $\Dmap_\tau$ is contained in
$\Lcusp([\alg G])_{\psi_N}$.
By \eqref{eq:wc-mult-one}, this closure is a Hilbert direct sum of
pairwise inequivalent irreducible \cuspreps{}, each
strongly generic in the sense of \zcref[noname]{item:uf-i-gen}.

\emph{Step 2: the transfer.} By \zcref[noname]{item:ds-c-transfer} of
\zcref{prop:ds-cusp}, each such $\pi$ has the weak transfer
$\Pi_\tau=\tau_1\boxplus\dots\boxplus\tau_r\boxplus\chi$. By
\zcref{prop:wc-transfer} and the strong multiplicity one theorem for
isobaric representations \cite[Theorem~(4.4)]{MR623137}, this is its
standard transfer; the summands are pairwise inequivalent because
$\tau$ is \rgl, so that $\nsum(\pi)=r+1$. This proves
\zcref[noname]{item:uf-i-tr} once \zcref[noname]{item:uf-i-irr} is known.

\emph{Step 3: local uniqueness.} Let $\pi$ and $\pi'$ be as in Step~1
or as in \zcref[noname]{item:uf-i-uniq}. By Step~2 both have the standard
transfer $\phi=\tau_1\boxplus\dots\boxplus\tau_r\boxplus\chi$, and both are
$\psi_N$-generic. We show that $\pi_v\cong\pi'_v$ for every $v$.

At an archimedean place, $\pi_v$ and $\pi'_v$ lie in the L-packet of
$\phi_v$, by the definition of the functorial lift in \cite[\S1 and
Theorem~1.1]{CPS11}, and this packet contains at most one member that is
generic for $\psi_{N,v}$: at real places by \cite[\S11, p.~394]{ShelstadIII}
for tempered packets, and in general because a generic Langlands quotient
forces the inducing tempered representation of the Levi subgroup to be
generic for the induced datum \cite[Theorem~40]{MR4717316}, to which
Shelstad's uniqueness applies; at complex places by restriction of
scalars.

At the finite places we use the character $\psi_U$ of
\cite[\S3.4]{MR3856818}, formed with respect to a symplectic basis of $W$
over $F$. The full isotropic flags of $W$ are conjugate under $G$, and the
diagonal torus acts on the \nd{} characters of the unipotent radical of the
corresponding Borel subgroup with orbits determined by the coefficient of
the long simple root modulo squares. Hence $\psi_N$ is conjugate under $G$
to the character $\psi^a_U$ formed with $\psi^a=\psi(a\,\cdot)$ in place
of $\psi$, for some $a\in F^\times$. Conjugation by an element of $G$ does
not change $\pi$ and $\pi'$, and we may therefore assume that
$\psi_N=\psi^a_U$. Accordingly, all the local factors below are formed with
$\psi^a_v$ in place of $\psi_v$. At a finite place, $\phi_v$ is a local
functorial lift of both $\pi_v$ and $\pi'_v$ \cite[Definition~7.1, Proposition~7.2 and
Theorem~7.4]{MR2075885}, so that $\pi_v$ and $\pi'_v$ have the same
$L$-, $\varepsilon$- and $\gamma$-factors twisted by supercuspidal
representations of general linear groups. In particular
$\pi_v(-1_W)=\varepsilon(\frac12,\pi_v,\psi^a_v)=\pi'_v(-1_W)$
\cite[Theorem~1]{MR2027189}. By \cite[Theorem~3.5]{MR2865733}, $\pi_v$ and
$\pi'_v$ are subquotients of representations
$\nu^{z_1}\rho_1\times\dots\times\nu^{z_k}\rho_k\rtimes\sigma$ and
$\nu^{z_1}\rho_1\times\dots\times\nu^{z_k}\rho_k\rtimes\sigma'$, with the same
supercuspidal $\rho_i$ and exponents $z_i$, where $\sigma$ and $\sigma'$ are
supercuspidal representations of the same symplectic group with the same
twisted $\gamma$-factors. They are generic for the same character, by the
heredity of Whittaker models \cite[Theorem~2]{MR0354942}, and they have the
same central character, since $\pi_v$ and $\pi'_v$ do and the $\rho_i$
agree. By the local converse
theorem \cite[Theorem~4.8]{MR3856818}, applied with the additive character
$\psi^a_v$, which may be ramified (see the remark at the end of
\cite[\S7]{MR3856818}), and whose $\gamma$-factors agree with
those of Shahidi up to a factor that depends only on the twist and the
central character \cite{MR3267119}, $\sigma\cong\sigma'$. The theorem is
stated for the twists by all irreducible generic representations of the
general linear groups; since these $\gamma$-factors are multiplicative, it
suffices to have the equality for the supercuspidal twists \cite[Remark
after Theorem~3.1]{MR3856818}. Since this induced
representation has at most one $\psi_{N,v}$-generic subquotient
\cite[Theorems~2 and~3]{MR0354942}, $\pi_v\cong\pi'_v$.

\emph{Step 4: conclusion.} By Step~3, any two of the
representations of Step~1 are isomorphic, and since they are pairwise
inequivalent there is only one. This proves \zcref[noname]{item:uf-i-irr}
and \zcref[noname]{item:uf-i-gen}, and \zcref[noname]{item:uf-i-tr}
follows from Step~2. If $\pi$ is as in \zcref[noname]{item:uf-i-uniq},
then $\pi\cong\pi_\tau$ by Step~3, both are contained in
$\Lcusp([\alg G])_{\psi_N}$, and the multiplicity one statement of
Step~1 gives $V_\pi=V_{\pi_\tau}$.
\end{proof}

\subsection{The Petersson norm of the descent}\label{sub:uf-norm}

Let $\tau\in\Tset^{\regd}(\alg G)$ and $\pi=\pi_\tau$. Let $S$
be large for $\tau$ and such that for $v\notin S$ the
representation $\pi_v$ is unramified with respect to $K_v$, and the
Satake parameter of the standard transfer at $v$ is the image of that of
$\pi_v$. Let $f^\vee\in V_{\cc\pi}$ be such that
\[
 \wfn{\psi_N^{-1}}{f^\vee}(g)=\prod_vt_v(g_v)\qquad(g\in\adl G),
\]
where $t_v$ lies in a $\psi_{N,v}^{-1}$-Whittaker space of $\pi_v^\vee$
and, for $v\notin S$, $t_v=t^\circ_v$ is right $K_v$-invariant with
$t^\circ_v(1)=1$. Such vectors span $V_{\cc\pi}$: by uniqueness
of local Whittaker functionals, the global $\psi_N^{-1}$-Whittaker
functional is a product of local $(N_v,\psi_{N,v}^{-1})$-functionals.
These are nonzero on the spherical vectors for almost all $v$.

\begin{proposition}[The Petersson norm, factorized]\label{prop:uf-H}
Let $F_\bullet$ and $\Phi$ be as in \zcref{prop:uf-W}, and $f$ the
corresponding element of $\Dmap_\tau$. For $v\in S$ the function
$s\mapsto\Zsh(t_v,W_{v,s},\Phi_v;s)$ is holomorphic at $s=\frac12$, and
\[
 \pet{f}{f^\vee}=\frac{R^S(\tau)}{L^S(2,\tau,\Sym^2)}\,
   \frac{L^S(1,\pi,\Ad)}{\Delta^S_G(1)}
   \prod_{v\in S}\Zsh\bigl(t_v,W_{v,1/2},\Phi_v;\tfrac12\bigr).
\]
\end{proposition}

\begin{proof}
By \zcref{prop:uf-petersson}, for $\operatorname{Re}s>s_3$ we have
\[
 \pet{f_s}{f^\vee}
 =\int_{N_\A\backslash\adl G}\Aint(F_s,\Phi;g)
    \prod_vt_v(g_v)\,dg.
\]
The integrand is a product
of local integrands, and the measure is the product of the local
quotient measures (\zcref{lem:uf-measures}). For $v\notin S$ the local
integral is given by \zcref[noname]{item:uf-s-unr} of
\zcref{lem:uf-shimura}, with $\sigma=\pi^\vee_v$, whose standard $L$-factor
is that of $\pi_v$. For $\operatorname{Re}s$ large the product of these
factors converges absolutely, and
\[
 \pet{f_s}{f^\vee}=\frac{1}{\Delta^S_G(1)}\,
  \frac{L^S(s+\frac12,\Pi\times\tau)}{L^S(2s+1,\tau,\Sym^2)}
  \prod_{v\in S}\Zsh(t_v,W_{v,s},\Phi_v;s),\qquad
  \Pi=\tau_1\boxplus\dots\boxplus\tau_r\boxplus\chi ,
\]
by \zcref[noname]{item:uf-i-tr} of \zcref{thm:uf-ident}; both sides are
meromorphic, so this holds for all $s$. Now
$L^S(u,\Pi\times\tau)=L^S(u,\tau,\Sym^2)L^S(u,\tau,\wedge^2)L^S(u,\tau\otimes\chi)$,
with $L^S(u,\tau,\wedge^2)=\prod_iL^S(u,\tau_i,\wedge^2)\prod_{i<j}
L^S(u,\tau_i\times\tau_j)$ and \eqref{eq:si-sym2-isobaric}. The last two
factors are holomorphic and nonzero at $u=1$ by
\zcref[noname]{item:wc-L-RS} and \zcref[noname]{item:wc-L-sym}, since the
$\tau_i$ are self-dual and pairwise inequivalent and $\tau_i\not\cong\chi$.
Their product is
$L^S(1,\Pi,\wedge^2)=L^S(1,\pi,\Ad)$ by \eqref{eq:wc-exterior-square}. Hence,
with $u=s+\frac12$,
\[
 \lim_{s\to1/2}\bigl(s-\tfrac12\bigr)^r
   \frac{L^S(s+\frac12,\Pi\times\tau)}{L^S(2s+1,\tau,\Sym^2)}
 =\frac{R^S(\tau)\,L^S(1,\pi,\Ad)}{L^S(2,\tau,\Sym^2)},
\]
which is finite and nonzero, and the leading coefficient of
$\pet{f_s}{f^\vee}$ at $s=\frac12$ is $\pet f{f^\vee}$. Therefore
$\prod_{v\in S}\Zsh(t_v,W_{v,s},\Phi_v;s)$ is holomorphic at $s=\frac12$.
To see that each factor is holomorphic, fix $v\in S$ and choose, by
\zcref[noname]{item:uf-s-test} of \zcref{lem:uf-shimura}, data at the
places $u\in S\smallsetminus\{v\}$ whose integrals have a sum that is
holomorphic and nonzero near $\frac12$; these data occur in the global
setting (the $t_u$ range over the Whittaker space of $\pi^\vee_u$, and the
$W_{u,s}$ and $\Phi_u$ over all local data), and the corresponding global
identities show that $\Zsh(t_v,W_{v,s},\Phi_v;s)$ is holomorphic at
$\frac12$ for all local data. Taking the limit gives the formula.
\end{proof}

\section{The local descent pairing}\label{sec:dp}

Throughout this section $\alg G=\bSp(W)$, with $\dim W=2\rk$.
Fix $\tau\in\Tset^{\regd}(\alg G)$, with central character $\chi$, and its
descent $\pi=\pi_\tau$ (\zcref{thm:uf-ident}). We show that the local
descent maps realize the components of $\pi$ in their Whittaker spaces,
that the local Shimura integral at $s=\frac12$ defines an invariant
pairing, and that the local Whittaker forms computed with this pairing
are scalar multiples $c_v$ of the products of evaluation at the identity.
The main result, \zcref{thm:dp-reduction}, reduces
\zcref{conj:wc-global} for $\pi$ to $\prod_vc_v=1$.
In \zcref{sub:dp-measures} we record the dependence of $c_v$ on the
measures and on the lifts, and we fix the measures on $G_v$ and $U_v$
compatibly. The definition of $c_v$ uses only the representation $\tau_v$
of $\GL_{\Nd,v}$; this is made explicit in \zcref{sub:nt-good}, in the
local setting, and the value of the constant is the subject of
\zcref{thm:dp-local}.

At the archimedean places all spaces of data and vectors below are
spaces of $K$-finite vectors: the sections $W_s$ of $I_v(\tau_v,s)$
are right $\widetilde K^\sharp_v$-finite, and the functions $\Phi$
are $K_v$-finite for the Weil representation.
Write $\mathcal X=(W,\Phi)$ for
$W\in I_v(\tau_v,\frac12)$ and $\Phi\in\Sch(W^-_v)$.
The maps $\Dmap_v(\mathcal X)$ and $\Zsh(t,\mathcal X;\frac12)$ are
defined by \zcref{def:uf-descent,def:uf-shimura}, the latter value being
well defined by \zcref{prop:uf-H} and its proof.
Sums of such data are allowed, and all maps are extended linearly.

\subsection{The local descent model}\label{sub:dp-model}

By the proof of \zcref{thm:uf-ident} and uniqueness of local
Whittaker functionals, the space of continuous linear forms $\lambda$
on $V_{\pi_v}$ satisfying
$\lambda(\pi_v(u)x)=\psi_{N,v}(u)\lambda(x)$ for $u\in N_v$ has
dimension one. Fix a nonzero $\lambda_v$, and let
\[
 \Wmod{\pi_v}{\psi_{N,v}}
   =\bigl\{g\mapsto\lambda_v(\pi_v(g)x):x\in V_{\pi_v}\bigr\}
\]
be the \emph{Whittaker space} of $\pi_v$. The Whittaker space is isomorphic to $\pi_v$, since $\pi_v$ is irreducible. Define
$\Wmod{\pi_v^\vee}{\psi_{N,v}^{-1}}$ using a nonzero functional
$\lambda_v^\vee$ on $V_{\pi_v^\vee}$ that transforms by
$\psi_{N,v}^{-1}$. Evaluation at $1$ on these two spaces transforms
under $N_v$ by $\psi_{N,v}$ and $\psi_{N,v}^{-1}$, respectively.

\begin{proposition}[The local descent model]\label{prop:dp-model}
The map $\mathcal X\mapsto\Dmap_v(\mathcal X)$ is a $G_v$-equivariant
surjection onto $\Wmod{\pi_v}{\psi_{N,v}}$.
\end{proposition}

\begin{proof}
Choose $S$ large for $\tau$ and containing $v$, decomposable data
$F_\bullet$, $\Phi$ as in \zcref{prop:uf-W} with the given component
$\mathcal X$ at $v$, and data at the places $u\in S\smallsetminus\{v\}$ with
$\Dmap_u(\mathcal X_u)(1)\ne0$. Such data exist: by
\zcref{prop:uf-W} and \zcref{prop:uf-generic}, for every $u$ some $\Dmap_u(\mathcal X_u)$ is a nonzero function, and a translate of this function is nonzero at $1$, by
\zcref[noname]{item:uf-l-equiv} of \zcref{lem:uf-local}. Let $f$ be the
corresponding element of $\Dmap_\tau\subset V_\pi$. By
\zcref{prop:uf-W}, for $g_v\in G_v$, regarded as an element of $\adl G$,
\[
 \wfn{\psi_N}{f}(g_v)=C\,\Dmap_v(\mathcal X)(g_v),\qquad C\ne0 .
\]
By uniqueness of local Whittaker functionals, the global functional
$f\mapsto\wfn{\psi_N}{f}(1)$ on $V_\pi\cong\bigotimes'_u\pi_u$
is a product of local functionals, and its
component at $v$ is a multiple of $\lambda_v$. Writing $f$ as a finite sum
of pure tensors shows that $g_v\mapsto\wfn{\psi_N}{f}(g_v)$ lies in
$\Wmod{\pi_v}{\psi_{N,v}}$. Hence the image of $\Dmap_v$ is contained in $\Wmod{\pi_v}{\psi_{N,v}}$. The image is a nonzero invariant subspace, by
\zcref[noname]{item:uf-l-equiv} of \zcref{lem:uf-local}, and
$\Wmod{\pi_v}{\psi_{N,v}}$ is irreducible (as a $(\mathfrak g,K_v)$-module
at the archimedean places).
\end{proof}

\subsection{The descent pairing}\label{sub:dp-pairing}

\begin{proposition}[The descent pairing]\label{prop:dp-pairing}
There is a unique bilinear form $B_v$ on
$\Wmod{\pi_v}{\psi_{N,v}}\times\Wmod{\pi_v^\vee}{\psi_{N,v}^{-1}}$ such that
\[
 B_v\bigl(\Dmap_v(\mathcal X),t\bigr)=\Zsh\bigl(t,\mathcal X;\tfrac12\bigr)
\]
for all data $\mathcal X$ and all $t$. The form $B_v$ is $G_v$-invariant and nonzero.
\end{proposition}

\begin{proof}
By \zcref{prop:uf-H}, $s\mapsto\Zsh(t,\mathcal X;s)$ is holomorphic at
$s=\frac12$ for the representation $\sigma=\pi_v^\vee$, which is the local
component of $\cc\pi$, and every $t$ in its Whittaker space occurs as the
component at $v$ of the Whittaker function of an element of $V_{\cc\pi}$
(the paragraph before \zcref{prop:uf-H}). By \zcref{prop:dp-model} it
suffices to show that $\Dmap_v(\mathcal X)=0$ implies
$\Zsh(t,\mathcal X;\frac12)=0$ for every $t$. Choose $S$, decomposable
global data $F_\bullet$, $\Phi$ with component $\mathcal X$ at $v$, and
$f^\vee\in V_{\cc\pi}$ with components $t_u$, such that $t_v=t$ and
$\prod_{u\in S\smallsetminus\{v\}}\Zsh(t_u,\mathcal X_u;\frac12)\ne0$; this
is possible by \zcref[noname]{item:uf-s-test} of \zcref{lem:uf-shimura},
after replacing data by finite sums. Let $f$ be the descent of the
corresponding residue. If $\Dmap_v(\mathcal X)=0$, then
$\wfn{\psi_N}{f}=0$ by \zcref{prop:uf-W}, hence
$f\in\Acusp(\alg G)_{\psi_N,0}$; since $f\in V_\pi$ and $\pi$ is strongly generic
(\zcref{thm:uf-ident}), $f=0$. By \zcref{prop:uf-H} the product
$\prod_{u\in S}\Zsh(t_u,\mathcal X_u;\frac12)$ vanishes, hence so does the
factor at $v$. Invariance follows from \zcref[noname]{item:uf-s-inv} of
\zcref{lem:uf-shimura} and the equivariance of $\Dmap_v$. The form is
nonzero by \zcref[noname]{item:uf-s-test} of \zcref{lem:uf-shimura} at
$s_1=\frac12$.
\end{proof}

Since $\pi_v$ is irreducible, $B_v$ is a nonzero multiple of any fixed
invariant pairing. In particular $B_v$ extends to the smooth vectors at the archimedean places, and can be used in place of
$\langle\cdot,\cdot\rangle_v$ in \zcref{def:wc-local-form}. We write
$\Iloc^{B_v}$ for the local Whittaker form so obtained.

\subsection{The local constant}\label{sub:dp-constant}

\begin{lemma}[The local constant]\label{lem:dp-constant}
There is a unique $c_v\in\C$ such that
\[
 \Iloc^{B_v}(x,y)=c_v\,x(1)\,y(1)\qquad
 \bigl(x\in\Wmod{\pi_v}{\psi_{N,v}},\ y\in\Wmod{\pi_v^\vee}{\psi_{N,v}^{-1}}\bigr).
\]
In particular, for all data $\mathcal X$ and all $t$,
\[
 \Iloc^{B_v}\bigl(\Dmap_v(\mathcal X),t\bigr)=c_v\,\Dmap_v(\mathcal X)(1)\,t(1).
\]
\end{lemma}

\begin{proof}
By \eqref{eq:wc-local-equiv}, $\Iloc^{B_v}$ lies in the tensor
product of $\Hom_{N_v}(\pi_v,\psi_{N,v})$ and
$\Hom_{N_v}(\pi_v^\vee,\psi_{N,v}^{-1})$. Each of these spaces has dimension at most one
(\zcref{lem:wc-local-unique}), and they contain the nonzero
functionals $x\mapsto x(1)$ and $y\mapsto y(1)$
(\zcref{sub:dp-model}).
\end{proof}

\begin{lemma}[The unramified constant]\label{lem:dp-unr}
Let $S$ be large for $\tau$ and such that for $v\notin S$ the
representation $\pi_v$ is unramified and its Satake parameter is
compatible with the standard transfer. Then $c_v=1$ for $v\notin S$.
\end{lemma}

\begin{proof}
Let $v\notin S$ and $\mathcal X^\circ=(W^\circ_{v,1/2},\Phi^\circ_v)$.
By \zcref{lem:uf-unr} and
\zcref{def:uf-descent},
$\Dmap_v(\mathcal X^\circ)=\frac{L(1,\tau_v,\Sym^2)}{L(2,\tau_v,\Sym^2)}\,
x^\circ$, where $x^\circ=\Aint_v(W^\circ_{v,-1/2},\Phi^\circ_v;\cdot)$ is
right $K_v$-invariant with $x^\circ(1)=1$ (\zcref{prop:uf-W}). Let
$t^\circ$ be the right $K_v$-invariant element of
$\Wmod{\pi_v^\vee}{\psi_{N,v}^{-1}}$ with $t^\circ(1)=1$. By
\zcref[noname]{item:uf-s-unr} of \zcref{lem:uf-shimura} at $s=\frac12$,
\[
 B_v\bigl(\Dmap_v(\mathcal X^\circ),t^\circ\bigr)
 =\Delta_{G,v}(1)^{-1}\frac{L(1,\pi_v\times\tau_v)}{L(2,\tau_v,\Sym^2)},
 \qquad
 L(1,\pi_v\times\tau_v)=L(1,\tau_v,\Sym^2)\,L(1,\pi_v,\Ad),
\]
the second identity because $L(s,\pi_v\times\tau_v)=L(s,\tau_v\times\tau_v)
L(s,\tau_v\otimes\chi_v)$ and $L(s,\pi_v,\Ad)=L(s,\tau_v,\wedge^2)
L(s,\tau_v\otimes\chi_v)$. The unramified formula of
\zcref{lem:wc-unramified} applies. Applying this formula to the pairing $B_v$,
which is $B_v(x^\circ,t^\circ)$ times a pairing that is one on
$(x^\circ,t^\circ)$, gives
\[
 \Iloc^{B_v}(x^\circ,t^\circ)=\frac{\Delta_{G,v}(1)}{L(1,\pi_v,\Ad)}
 B_v(x^\circ,t^\circ)=\frac{L(2,\tau_v,\Sym^2)}{L(1,\tau_v,\Sym^2)}
 \cdot\frac{L(1,\tau_v,\Sym^2)}{L(2,\tau_v,\Sym^2)}=1 .
\]
Since $x^\circ(1)=t^\circ(1)=1$, \zcref{lem:dp-constant} gives $c_v=1$.
\end{proof}

\subsection{The reduction}\label{sub:dp-reduction}

\begin{theorem}[Reduction to the local constants]\label{thm:dp-reduction}
Let $\tau\in\Tset^{\regd}(\alg G)$ and $\pi=\pi_\tau$, and let
$S$ be as in \zcref{lem:dp-unr} and sufficiently large for $\pi$ in the
sense of \zcref{sub:wc-statement}. For all pure tensors $f$, $f^\vee$
as in \zcref{conj:wc-global},
\[
 \Bigl(\prod_{v\in S}c_v\Bigr)\,
 \whit^{\psiR}(f)\,\whit^{\psiR^{-1}}(f^\vee)
 =a_G(\Pi)\,\frac{\Delta_G^S(1)}{L^S(1,\pi,\Ad)}\prod_{v\in S}\Iloc(f_v,f_v^\vee).
\]
In particular \zcref{conj:wc-global}
holds for $\pi$ if and only if $\prod_{v\in S}c_v=1$.
\end{theorem}

\begin{proof}
Both sides are bilinear. By \zcref{rem:wc-S} and \zcref{lem:dp-unr},
enlarging $S$ changes neither the identity nor the product of the
$c_v$, and by \zcref{rem:wc-S} we may choose the factorizations and the
pairings. Put
\[
 C_S=2^{-r}\frac{R^S(\tau)}{L^S(2,\tau,\Sym^2)},\qquad
 H_S=\frac{R^S(\tau)}{L^S(2,\tau,\Sym^2)}
       \frac{L^S(1,\pi,\Ad)}{\Delta_G^S(1)}.
\]
Both scalars are nonzero by \zcref{lem:si-leading} and \eqref{eq:wc-adjoint}.
We use the factorizations
$V_\pi\cong\bigotimes'_v\Wmod{\pi_v}{\psi_{N,v}}$ and
$V_{\cc\pi}\cong\bigotimes'_v\Wmod{\pi_v^\vee}{\psi_{N,v}^{-1}}$ given by
the global Whittaker realization, normalized so that
\[
 \wfn{\psi_N}{f}(g)=\prod_vx_v(g_v),\qquad
 \wfn{\psi_N^{-1}}{f^\vee}(g)=\prod_vt_v(g_v)
\]
when $f$ and $f^\vee$ correspond to $\bigotimes_vx_v$ and
$\bigotimes_vt_v$. The base vectors outside $S$ are the right
$K_v$-invariant elements $x_v^\circ$ and $t_v^\circ$ with value $1$ at
the identity. For the descent vector $f$ in \zcref{prop:uf-W},
its tensor in this realization is
\[
 C_S\,
 \bigotimes_{v\in S}\Dmap_v(\mathcal X_v)
 \otimes\bigotimes_{v\notin S}x_v^\circ.
\]
By \zcref{prop:uf-H}, its pairing with $f^\vee$ is
$H_S\prod_{v\in S}B_v(\Dmap_v(\mathcal X_v),t_v)$.
Consequently the Petersson pairing on the normalized tensor
realizations factors as follows. For $v\in S$ choose
$\langle\cdot,\cdot\rangle_v=\kappa_vB_v$ with
\[
 \prod_{v\in S}\kappa_v=\frac{H_S}{C_S}
    =2^r\frac{L^S(1,\pi,\Ad)}{\Delta_G^S(1)},
\]
and outside $S$ use the invariant pairing which is $1$ on
$(x_v^\circ,t_v^\circ)$. These choices satisfy
\eqref{eq:wc-pet-factor}, first on the descent vectors and then
everywhere by \zcref{prop:dp-model} and the spanning assertion before
\zcref{prop:uf-H}.

The local Whittaker form is linear in the pairing. Thus
\zcref{lem:dp-constant} gives
\[
 \prod_{v\in S}\Iloc(x_v,t_v)
   =\frac{H_S}{C_S}
      \Bigl(\prod_{v\in S}c_v\Bigr)
      \prod_{v\in S}x_v(1)t_v(1).
\]
Here $\whit^{\psiR}(f)=\prod_{v\in S}x_v(1)$ and
$\whit^{\psiR^{-1}}(f^\vee)=\prod_{v\in S}t_v(1)$ by the chosen
Whittaker realization. Finally,
\zcref[noname]{item:uf-i-tr} of \zcref{thm:uf-ident} gives
$\nsum(\pi)=r+1$, so $a_G(\Pi)=2^{1-\nsum(\pi)}=2^{-r}$.
Multiplying the displayed identity by
$a_G(\Pi)\Delta_G^S(1)/L^S(1,\pi,\Ad)$ proves the assertion for these
local pairings, hence for all pairings with product the Petersson
pairing. Since the global Whittaker coefficients are not identically
zero, the last assertion follows.
\end{proof}

\subsection{Dependence on the measures}\label{sub:dp-measures}

The definition of $c_v$ involves the Haar measures on $G_v$, $N_v$, $U_v$,
$N_{\Xfl,v}$ and $N_{\wo,v}$, and the lift
$\widetilde\wS_v$ used in the raw operator $\Mint_v$. We show that $c_v$
depends on the measures only through the ratio of the measures on $G_v$
and $U_v$, and we fix this ratio as in \cite[Remark~5.2]{MR3619910}.
In this subsection we write $c_{\mathcal D,v}$ for the constant
$c_v$ of \zcref{lem:dp-constant}, to distinguish the choices of lift.

\begin{lemma}[Haar factors]\label{lem:dp-haar}
Multiply the measures on $G_v$, $N_v$, $U_v$ and
$N_{\wo,v}\backslash N_{\Xfl,v}$ by positive numbers $g_0$, $r_0$, $u_0$
and $a_0$, give $N_v\backslash G_v$ the quotient measure, and multiply
$\Mint_v$ by a nonzero scalar $z$ in addition. Then $c_{\mathcal D,v}$ is
multiplied by $g_0/(zu_0)$.
\end{lemma}

\begin{proof}
The maps $\Aint_v$, $\Dmap_v$ and $\Zsh$ are replaced by $a_0\Aint_v$,
$zu_0a_0\Dmap_v$ and $(g_0/r_0)a_0\Zsh$. Hence the new pairing $B'_v$
satisfies $B'_v(zu_0a_0\Dmap_v(\mathcal X),t)=(g_0/r_0)a_0\Zsh(t,\mathcal
X;\frac12)$, that is $B'_v=(g_0/(zu_0r_0))B_v$ on the same space. The local Whittaker form is linear in the pairing and in
the measure on $N_v$, so that the local Whittaker form $\Iloc^{B'_v}$ formed with $B'_v$ and
the new measure on $N_v$ is $(g_0/(zu_0))\Iloc^{B_v}$, and
the functionals $x\mapsto x(1)$, $y\mapsto y(1)$ are unchanged.
\end{proof}

Thus $c_{\mathcal D,v}$ does not depend on the measures on $N_v$ and on
$N_{\wo,v}\backslash N_{\Xfl,v}$, and it does not change if the measures
on $G_v$ and $U_v$ are multiplied by the same positive number.

\begin{definition}[Compatible measures]\label{def:dp-forms}
In the \adapted{} basis
$(e_1,\dots,e_\rk,e_{-\rk},\dots,e_{-1})$ the Lie algebra of $\alg G$
consists of the matrices
\[
 X=\sm{A}{B\antid{\rk}}{\antid{\rk}C}{-\antid{\rk}{}^tA\antid{\rk}}\qquad
 (A\in\Mat_\rk,\ B,C\in\SymMat_\rk),
\]
and $X\mapsto\sm{B}{A}{{}^tA}{C}$ is a linear isomorphism of this Lie
algebra onto $\SymMat_\Nd$, the space that parametrizes $\alg U$ by
$u(\cdot)$ (\zcref{sub:si-coordinates}).
Let $\omega_G^{\st}$ be the invariant differential form of top degree on
$\alg G$ whose value at $1$ is the exterior product of the coordinate
forms $dA_{ij}$ ($1\le i,j\le \rk$), $dB_{ij}$ and $dC_{ij}$
($1\le i\le j\le \rk$), in this order. Up to sign, this value corresponds
under the isomorphism to the form $\omega_U$ of \zcref{sub:si-coordinates},
the exterior product of the coordinate forms of $\SymMat_\Nd$ on and above
the diagonal. Haar measures on $G_v$ and $U_v$ are \emph{compatible} if
they are $a\,\meas{\omega_G^{\st}}_{\psi_v}$ and
$a\,\meas{\omega_U}_{\psi_v}$ for the same $a>0$.
\end{definition}

The form $\omega_G^{\st}$ is defined over $F$, since the \adapted{} basis
is. The form $\omega_G^{\st}$ is left and right invariant, because $\alg G$ is connected and equal to its derived group, so that $\det\Ad$ is trivial on $\alg G$.

By \zcref{lem:dp-haar}, the constant $c_{\mathcal D,v}$ is the same for all
compatible measures on $G_v$ and $U_v$, whatever the measures on the other
groups. Compatibility does not depend on the character used to form the
measures. Indeed, a change of the additive character from $\psi_v$ to
$(\psi_v)_a$ with $a\in F_v^\times$ multiplies the measure defined by a
form on a group of dimension $d$ by $\abs{a}_v^{d/2}$
(\eqref{eq:nt-form-scaling}), and $\dim\alg G=\dim\alg U=\rk(2\rk+1)$.

\emph{From now on the measures on $G_v$ and $U_v$ are compatible.} Since
$U_v$ carries the measure $\meas{\omega_U}_{\psi_v}$
(\zcref{sub:si-coordinates}), this means that $\omega_G=\omega_G^{\st}$ in
\zcref{def:uf-measures}. The results of
\zcref{sub:dp-model,sub:dp-pairing,sub:dp-constant,sub:dp-reduction} hold
for every choice of $\omega_G$, and in particular for this one. The
constant $c_v$ then does not depend on any choice of Haar measures.

The constant $c_v$ does not depend on the choice of the lift
$\widetilde\wo_v$ of $\wo$ (\zcref{sub:uf-local}) either. Indeed, replacing
$\widetilde\wo_v$ by $-\widetilde\wo_v$ multiplies $\Aint_v$ by $-1$,
because the elements of $I_v(\sigma,s)$ are genuine. Then $\Dmap_v$ and
$\Zsh$ are both multiplied by $-1$, so that the pairing $B_v$ of
\zcref{prop:dp-pairing} does not change, and neither does $c_v$.

The lift $\widetilde\wS_v$ of \zcref{sub:si-coordinates}
can be compared with the lift on which the Weil representation acts by the
standard Weil operator, without a Weil index.

\begin{lemma}[The Fourier lift]\label{lem:dp-fourier}
Let $\widetilde\wS{}^{\mathcal F}_v=[\wS,1]_{\psi_v}$
in Leray coordinates with respect to $\Ambp$ (\zcref{def:mp-cover}), so that
$\omega_{\psi_v}(\widetilde\wS{}^{\mathcal F}_v)=\Wop(\wS)$ (\zcref{def:mp-weil}).
Then
\[
 \widetilde\wS_v=[1,b_{\rk,v}]\,\widetilde\wS{}^{\mathcal F}_v,\qquad
 b_{\rk,v}=\hilb{-1}{-1}_v^{\lfloor \rk/2\rfloor}.
\]
Consequently, if $c^{\mathcal F}_{\mathcal D,v}$ denotes the constant of
\zcref{lem:dp-constant} formed with $\widetilde\wS{}^{\mathcal F}_v$ in place
of $\widetilde\wS_v$ in \eqref{eq:si-raw}, then
$c_{\mathcal D,v}=b_{\rk,v}\,c^{\mathcal F}_{\mathcal D,v}$.
\end{lemma}

\begin{proof}
By \zcref[noname]{item:uf-wg-w} of \zcref{lem:uf-weyl-global},
$\widetilde\wS_v=[\wS,\gamma_v]$ in Rao coordinates, with
$\gamma_v=\gamma((-1)^\rk,\psi_{v,1/2})$, and by \eqref{eq:mp-rao-leray}
this is $[\wS,\gamma_v\beta_{\psi_v}(\wS)]_{\psi_v}$. In paired coordinates
$\wS=m(T)w_U=m(T)\wS_{\{1,\dots,\Nd\}}m(\antid{\Nd})$ (proof of
\zcref{lem:uf-weyl-global}), so that
$\raox(\wS)=\det T\det \antid{\Nd}=(-1)^\rk(-1)^\rk=1$, and \eqref{eq:mp-beta}, with
$|S|=\Nd$, gives $\beta_{\psi_v}(\wS)=\gamma(\psi_{v,1/2})^{2\rk}$. By
\eqref{eq:mp-weil-index}, $\gamma(\psi_{v,1/2})^{2}=\gamma(-1,\psi_{v,1/2})^{-1}$
and $\gamma(-1,\psi_{v,1/2})^2=\hilb{-1}{-1}_v$. Hence
$\gamma_v\beta_{\psi_v}(\wS)=\gamma((-1)^\rk,\psi_{v,1/2})\,\gamma(-1,\psi_{v,1/2})^{-\rk}$,
which is $\hilb{-1}{-1}_v^{\rk/2}$ for even $\rk$ and
$\gamma(-1,\psi_{v,1/2})^{1-\rk}=\hilb{-1}{-1}_v^{(\rk-1)/2}$ for odd $\rk$. Since the
elements of $I_v(\sigma,s)$ are genuine, $W([1,b]x)=bW(x)$
(\zcref{sub:si-ambient}), so that the operator of \eqref{eq:si-raw} formed
with $\widetilde\wS_v$ is $b_{\rk,v}$ times the one formed with
$\widetilde\wS{}^{\mathcal F}_v$, and \zcref{lem:dp-haar} with $z=b_{\rk,v}$ gives
the last assertion, since $b_{\rk,v}^2=1$.
\end{proof}

\part{Reduction to a local statement}\label{part:reduction}

\section{The local constant and the local identity}\label{sec:rd}

In this part we reduce \zcref{thm:gw-main} to an identity for a local
constant, which is proved in \zcref{part:local}. The constructions of
\zcref{sub:dp-model,sub:dp-pairing,sub:dp-constant} use the global datum
$\tau$ only through three properties of the representation $\tau_v$. In
\zcref{sub:nt-good} we isolate these properties over an arbitrary local
field, and we define the local constant $c(\tau)$ of every representation
$\tau$ that has them. In \zcref{sub:dp-local} we state the local identity,
which gives the value of $c(\tau)$ (\zcref{thm:dp-local}), and we deduce
\zcref{conj:wc-global} for the symplectic descents
(\zcref{cor:rd-descent}). In \zcref{sub:gw-ratio} we introduce the period
ratio, which measures the failure of \zcref{conj:wc-global} for a given
representation (\zcref{def:th-ratio}). The theta correspondence, by which
the period ratio is transferred, is the subject of \zcref{sec:th,sec:tl},
and the proof of \zcref{thm:gw-main} is completed in \zcref{sec:pf}.

\subsection{Good representations and the local constant}\label{sub:nt-good}

This subsection and \zcref{sub:dp-local} are in the local setting
(\zcref{sub:nt-fields}): $\lf$ is a local field of characteristic zero and
$\psi$ is a nontrivial character of $\lf$. The setting and the notation
fixed here are used again throughout \zcref{part:local}.

\paragraph{The field and the character.} We write
$\abs{\cdot}=\abs{\cdot}_\lf$ for the absolute value and
$\hilb{\cdot}{\cdot}_\lf$ for the quadratic Hilbert symbol of $\lf$
(\zcref{sub:nt-fields}). If $\lf$ is nonarchimedean, $\cO$ is its ring of integers,
$\fp$ the maximal ideal of $\cO$, $q$ the cardinality of $\cO/\fp$, and
$v$ the normalized valuation of $\lf$; the order $\ord(\psi)$ is defined in
\zcref{sub:nt-fields}, and $\psi$ has \ordw{} zero if and only if $\psi$ is trivial on $\cO$ and not on $\fp^{-1}$.

\paragraph{The groups.} Let $W$ be a symplectic space of dimension $2\rk$
over $\lf$, with a basis $e_1,\dots,e_\rk,e_{-\rk},\dots,e_{-1}$ that is
\adapted{} to a \full{} isotropic flag (\zcref{sub:nt-coordinates}). We
write $G=\Sp(W)$ and $N$ for the groups of $\lf$-points of $\bSp(W)$ and of
the unipotent radical of the stabilizer of the flag. We put
\begin{equation}\label{eq:ls-psiN}
 \psi_N(u)=\psi\Bigl(\sum_{i=1}^{\rk-1}u_{i,i+1}-\tfrac12u_{\rk,\rk+1}\Bigr),
 \qquad u\in N.
\end{equation}
This is the character of $N$ that is defined by the Whittaker datum of the
descent (\zcref{def:ds-datum}).

In \zcref{part:descent} the local objects were attached to a place $v$ of
the number field $F$. Their definitions involve only the local field
$F_v$, the character $\psi_v$ and the space $W_v$ with its \adapted{}
basis. We use them for $\lf$, $\psi$ and $W$, and we omit the subscript $v$.
Thus we have the ambient space $\Wsh=X\oplus W\oplus X^\vee$ with its
basis, the groups $\Gsh=\Sp(\Wsh)$ and $\cG=\Mp(\Wsh)$, the Siegel
parabolic subgroup $P=MU$ of $\Gsh$, the elements $m(A)$ and $u(B)$, the
Weyl element $\wS$ and its lift $\widetilde\wS$
(\zcref{sub:si-ambient,sub:si-siegel,sub:si-coordinates}); the embedding
$\iota\colon G\to\Gsh$ and its lift $\tilde\iota\colon\Mp(W)\to\cG$
(\zcref{sub:ds-embed}); the groups $N_\Xfl$ and $N_\wo$, the map
$j_\Xfl$, the element $\wo$ and a lift $\widetilde\wo\in\cG$ of $\wo$
(\zcref{lem:ds-heis,def:uf-wo,sub:uf-local}); and, for an irreducible
generic representation $\sigma$ of $\GL_\Nd(\lf)$, the spaces $I(\sigma,s)$,
the raw intertwining operator $\Mint(s)$, the local descent integral
$\Aint$, the local descent map $\Dmap$ and the local Shimura integral
$\ZshL$
(\zcref{def:si-local-induced}, \eqref{eq:si-raw}, \zcref{def:uf-local,def:uf-descent,def:uf-shimura}).
The metaplectic groups and the Weil representations $\omega_\psi$ are
those of \zcref{sec:mp}, whose local subsections are written over a local
field. If $\lf$ is
archimedean, all sections and Schwartz functions are finite under the
maximal compact subgroups, as in \zcref{sec:dp}.

\paragraph{Good representations.} Let $\tau$ be an irreducible generic
representation of $\GL_\Nd(\lf)$ whose central character
$\chi=\omega_\tau$ is quadratic or trivial; thus $\chi^2=1$. We write
$\mathcal X=(W,\Phi)$ for $W\in I(\tau,\frac12)$ and $\Phi\in\Sch(W^-)$.
As in \zcref{sec:dp}, sums of such data are allowed, and all maps are
extended linearly. The map $\Dmap$ is defined as soon as $\Mint(s)$ is
holomorphic at $s=\frac12$ (\zcref{def:uf-descent}).

\begin{definition}[Good representations]\label{def:nt-good}
We say that $\tau$ is \emph{\dgood{}} if the following hold.
\begin{enumerate}[label=\textup{(\alph*)},ref=\alph*]
\item\label{item:nt-g-holo} For every \stsec{} section $W_s$ of
 $I(\tau,s)$, the function $s\mapsto\Mint(s)W_s$ is holomorphic at
 $s=\frac12$.
\item\label{item:nt-g-model} $\Dmap$ maps onto the $\psi_N$-Whittaker
 model $\Wmod{\pi}{\psi_N}$ of an irreducible generic representation
 $\pi$ of $G$.
\item\label{item:nt-g-pair} For every $t\in\Wmod{\pi^\vee}{\psi_N^{-1}}$
 and all data $\mathcal X$ the function $s\mapsto\ZshL(t,\mathcal X;s)$ is
 holomorphic at $s=\frac12$, and there is a nonzero bilinear form $B$ on
 $\Wmod{\pi}{\psi_N}\times\Wmod{\pi^\vee}{\psi_N^{-1}}$ with
 $B(\Dmap(\mathcal X),t)=\ZshL(t,\mathcal X;\frac12)$ for all $\mathcal X$
 and $t$.
\end{enumerate}
\end{definition}

Let $\tau$ be \dgood{}. The representation $\pi$ is determined by
$\tau$ up to isomorphism, since its Whittaker model is the image of
$\Dmap$. We call $\pi$ the \emph{descent} of $\tau$. The form $B$ is unique, because $\Dmap$ is surjective, and $B$ is $G$-invariant, by \zcref[noname]{item:uf-s-inv} of
\zcref{lem:uf-shimura} and the equivariance of $\Dmap$. We call $B$ the \emph{descent pairing} of $\tau$, denoted by $\Bt$. Thus
\[
 \Bt\bigl(\Dmap(W,\Phi),t\bigr)=\ZshL\bigl(t,W,\Phi;\tfrac12\bigr)
 \qquad\bigl(W\in I(\tau,\tfrac12),\ \Phi\in\Sch(W^-),\
   t\in\Wmod{\pi^\vee}{\psi_N^{-1}}\bigr).
\]
Whenever a \dgood{} representation $\tau$ is given, $\chi$ denotes its
central character and $\pi$ its descent, and $\pi$ and $\pi^\vee$ are
realized on their Whittaker spaces $\Wmod{\pi}{\psi_N}$ and
$\Wmod{\pi^\vee}{\psi_N^{-1}}$ (\zcref{sub:dp-model}), on which the
evaluations at $1$ are Whittaker functionals.

\begin{remark}[Holomorphic sections]\label{rem:nt-holo}
Let $\tau$ satisfy \zcref{item:nt-g-holo} of \zcref{def:nt-good}, and
let $W_s$ be a holomorphic section of $I(\tau,s)$, a finite sum
$\sum_jc_j(s)W^{(j)}_s$ of \stsec{} sections with entire coefficients. By
linearity, $\Mint(s)W_s$ is holomorphic at $s=\frac12$, and its value
there is $\Mint(\frac12)W_{1/2}$. If $\tau$ is \dgood{}, then in the
same way $\ZshL(t,W_s,\Phi;s)$ is holomorphic at $s=\frac12$, and
$\ZshL(t,W_s,\Phi;\frac12)=\Bt(\Dmap(W_{1/2},\Phi),t)$ for
$\Phi\in\Sch(W^-)$ and $t\in\Wmod{\pi^\vee}{\psi_N^{-1}}$.
\end{remark}

\paragraph{Measures.} The groups $G$ and $U$ carry compatible measures
(\zcref{def:dp-forms}): $U$ carries the measure of
\zcref{sub:si-coordinates}, and $G$ the measure
$\meas{\omega_G^{\st}}_\psi$. The groups $N$, $N_\Xfl$
and $N_\wo$ carry the measures defined by invariant differential forms of
top degree over $\lf$. By \zcref{lem:dp-haar}, and by
\zcref[noname]{item:od-l-wo} of \zcref{lem:od-lifts}, the constant
$c(\tau)$ below depends neither on these forms nor on the choice of
$\widetilde\wo$ among the two elements of $\cG$ over $\wo$.

\paragraph{The local constant.} Let $\tau$ be \dgood{}, and let
$I_\pi^{\Bt}$ be the local Whittaker form of $\pi$ formed with the
descent pairing $\Bt$ (\zcref{def:wc-local-form}). The proof of
\zcref{lem:dp-constant} gives a constant $c(\tau)$, the \emph{local
constant} of $\tau$, with
\begin{equation}\label{eq:ls-constant}
 I_\pi^{\Bt}(x,y)=c(\tau)\,x(1)\,y(1)\qquad
 \bigl(x\in\Wmod{\pi}{\psi_N},\ y\in\Wmod{\pi^\vee}{\psi_N^{-1}}\bigr).
\end{equation}
\zcref{lem:dp-haar,lem:dp-fourier} hold for $c(\tau)$, with the same
proofs. The objects formed with the Fourier lift
$\widetilde\wS{}^{\mathcal F}=[\wS,1]_\psi$ of \zcref{lem:dp-fourier} in
place of $\widetilde\wS$ are denoted by $\Mint^{\mathcal F}(s)$,
$\Dmap^{\mathcal F}$, $\Bt^{\mathcal F}$ and $c^{\mathcal F}(\tau)$, and
\begin{equation}\label{eq:ls-fourier}
 c(\tau)=b_\rk\,c^{\mathcal F}(\tau),\qquad
 b_\rk=\hilb{-1}{-1}_\lf^{\lfloor \rk/2\rfloor}.
\end{equation}

\begin{remark}[Components of a global datum]\label{rem:nt-global}
In the global setting, let $\tau\in\Tset^{\regd}(\alg G)$ and
$\pi=\pi_\tau$, and let $v$ be a place of $F$. All of the above applies to
$\lf=F_v$, $\psi=\psi_v$ and the space $W_v$.
By \zcref{lem:uf-raw-holo,prop:dp-model,prop:dp-pairing}, the
representation $\tau_v$ is \dgood{}. Its descent is $\pi_v$, its descent
pairing is $B_v$, and $c(\tau_v)=c_v$.
\end{remark}

\subsection{The local identity}\label{sub:dp-local}

We keep the local setting and the notation of \zcref{sub:nt-good}.

\begin{theorem}[The local identity]\label{thm:dp-local}
Let $\tau$ be a \dgood{} representation of $\GL_\Nd(\lf)$, with central
character $\chi$ and descent $\pi$. Suppose that one
of the following conditions holds.
\begin{enumerate}[label=\textup{(\alph*)},ref=\alph*]
\item\label{item:dp-l-fin} The field $\lf$ is nonarchimedean.
\item\label{item:dp-l-arch} The field $\lf$ is archimedean, $\tau$ is
 tempered, and the standard parameter of $\pi$ is
 $\phi_\tau\oplus\chi$, where $\phi_\tau$ is the parameter of $\tau$.
\end{enumerate}
Then
\begin{equation}\label{eq:dp-local}
 c(\tau)=\hilb{-1}{-1}_\lf^{\lfloor \rk/2\rfloor}\,\chi\bigl((-1)^\rk/2\bigr)\,
   \omega_{\pi}(-1_W).
\end{equation}
\end{theorem}

No temperedness is assumed in \zcref[noname]{item:dp-l-fin}. By
\eqref{eq:ls-fourier}, the identity \eqref{eq:dp-local} is equivalent to
$c^{\mathcal F}(\tau)=\chi((-1)^\rk/2)\,\omega_{\pi}(-1_W)$: the
factor $\hilb{-1}{-1}_\lf^{\lfloor \rk/2\rfloor}$ comes only from the normalization
of the lift of the Weyl element.

The proof of the theorem is given in \zcref{part:local}. The archimedean
case \zcref[noname]{item:dp-l-arch} is \zcref{thm:ar-main}. If $\lf$ is
nonarchimedean and $\psi$ has \ordw{} zero, the identity
\eqref{eq:dp-local} is \zcref{thm:od-main} when the residue characteristic
is odd, and \zcref{thm:dy-main} when the residue characteristic is two;
the case of a general character $\psi$ follows by \zcref{cor:ch-order}.

We return to the global setting.

\begin{corollary}[The Whittaker formula for a descent]\label{cor:rd-descent}
Let $\alg G=\bSp(W)$, let $\tau\in\Tset^{\regd}(\alg G)$
and $\pi=\pi_\tau$. Suppose that $\tau_v$ and $\pi_v$ are tempered for
every archimedean place $v$. Then $\prod_{v\in S}c_v=1$ for $S$ as in
\zcref{thm:dp-reduction}, and \zcref{conj:wc-global} holds for $\pi$ and
the datum $(\alg N,\ldes)$.
\end{corollary}

\begin{proof}
Let $\chi$ be the central character of $\tau$. By \zcref{rem:nt-global},
$\tau_v$ is \dgood{} for every $v$, with descent $\pi_v$, central
character $\chi_v$ and local constant $c_v$. If
$v$ is archimedean, $\pi_v$ belongs to the packet of the
parameter $\phi_{\tau_v}\oplus\chi_v$, by \cite[\S1 and
Theorem~1.1]{CPS11} and \zcref[noname]{item:uf-i-tr} of
\zcref{thm:uf-ident}. Hence \zcref{thm:dp-local} gives
$c_v=\hilb{-1}{-1}_v^{\lfloor \rk/2\rfloor}\,\chi_v((-1)^\rk/2)\,
\omega_{\pi_v}(-1_W)$ for every $v$. The product over all $v$ of each of
the three factors is $1$: by Hilbert reciprocity, because $\chi$ is
trivial on $F^\times$, and because the central character of $\pi$ is
trivial on the rational element $-1_W$. Since $c_v=1$ for $v\notin S$
(\zcref{lem:dp-unr}), we get $\prod_{v\in S}c_v=1$, and the last assertion
follows from \zcref{thm:dp-reduction}.
\end{proof}

\subsection{The period ratio}\label{sub:gw-ratio}

We write $G_\rk$ for the symplectic group of rank $\rk$, and $H_{r,d}$ for a
quasi-split even orthogonal group $\bOr(V)$ with $\dim V=2r$ and
$\disc V=d$. Concrete quadratic and symplectic models for these groups
are fixed at the beginning of \zcref{sec:th}. Each of these groups
carries a Whittaker datum (\zcref{sub:nt-whittaker}), and the
corresponding objects of \zcref{sec:global} are decorated by the group
when necessary: $\alg R_Z$, $\psi_{R_Z}$, $\Delta_Z^S(1)$, $I_{Z,v}$ and
$a_Z(\Pi)$ for $\alg Z=G_\rk$ or $H_{r,d}$.

\begin{definition}[The period ratio]\label{def:th-ratio}
Let $\alg Z=G_\rk$ or $H_{r,d}$, let $\pi\in\Cusp^{\psi_{R_Z}}(\alg Z)$, and let
$S$ be sufficiently large for $\pi$ (\zcref{sub:wc-statement}). The
\emph{period ratio} $\varrho(\pi)\in\C$ is the number such that
\[
 \frac{\Delta_Z^S(1)}{L^S(1,\pi,\Ad)}\prod_{v\in S}I_{Z,v}(f_v,f_v^\vee)
 =\varrho(\pi)\,\whit^{\psi_{R_Z}}(f)\,\whit^{\psi_{R_Z}^{-1}}(f^\vee)
\]
for all pure tensors $f$, $f^\vee$ as in \zcref{conj:wc-global}.
\end{definition}

The number $\varrho(\pi)$ exists and is unique: both sides are bilinear
forms on $\bigotimes_{v\in S}V_{\pi_v}\times\bigotimes_{v\in S}V_{\pi_v^\vee}$
(the components outside $S$ being fixed) that transform under
$\prod_{v\in S}R_{Z,v}$ by $\psi_{R_Z}$ and $\psi_{R_Z}^{-1}$; the space
of such forms has dimension at most one (\zcref{lem:wc-local-unique}), and the right-hand side is not identically zero
(\zcref{sub:wc-generic}). By \zcref{rem:wc-S}, $\varrho(\pi)$ does not
depend on $S$, on the pairings $\langle\cdot,\cdot\rangle_v$ or on $\omega_N$; and by \zcref{lem:cov-transport} $\varrho(\pi)$ is invariant under rational transport of
the datum. \zcref{conj:wc-global} for $\pi$ is the identity
$\varrho(\pi)\,a_Z(\Pi)=1$. By \zcref{thm:dp-reduction}, for a regular
symplectic descent $\pi_\tau$ on $\alg Z=G_\rk$,
\begin{equation}\label{eq:th-ratio-descent}
 \varrho(\pi_\tau)\,a_Z(\Pi)=\prod_{v\in S}c_v .
\end{equation}

\section{The theta correspondence}\label{sec:th}

This section supplies the theta-correspondence reduction used in the
proof of \zcref{thm:gw-main}: the orthogonal case, and the symplectic case
whose standard transfer has no character summand, are reduced to the
symplectic descents of \zcref{sec:uf,sec:dp}. The period ratio
used throughout was defined in \zcref{def:th-ratio}. The local input of
this reduction, the comparison of the local Whittaker forms
under the local theta correspondence, is proved in
\zcref{sec:tl}, and the reduction itself is carried out in \zcref{sec:pf}.

We now choose concrete models for the groups denoted $G_\rk$ and $H_{r,d}$
in \zcref{sub:gw-ratio}. For an integer $\rk\ge1$ let $W_\rk$ be a symplectic space
of dimension $2\rk$ over $F$ and $G_\rk=\bSp(W_\rk)$. For $r\ge2$ and
$d\in F^\times$, let $V_{2r,d}$ be
the orthogonal sum of $r-1$ hyperbolic planes and a plane with basis
$e_0,v_0$ whose associated bilinear form has Gram matrix
$\diag(1,-d)$. Thus $V_{2r,d}$ is quasi-split, has dimension $2r$ and
discriminant $d$ in the convention of \zcref{sub:nt-classical}; this is
the quadratic space of type $(d,1)$ used below. Put
$H_{r,d}=\bOr(V_{2r,d})$.

This normalization covers every group in the orthogonal case of the
main theorem. Indeed, multiplying a quadratic form $\qf$ on a space of
dimension $2r$ by $a\in F^\times$ changes neither its isometry group,
its isotropic flags, nor its Whittaker data, and multiplies its
discriminant by the square $a^{2r}$. In a quasi-split Witt decomposition,
choose an anisotropic vector $e_0$ in the remaining plane and replace
$\qf$ by $\qf/(2\qf(e_0))$. Then $\bil{e_0}{e_0}=1$, and an orthogonal
complementary vector $v_0$ gives $\bil{v_0}{v_0}=-d$ for a representative
$d$ of the discriminant. The theta lifts use the quadratic form normalized
in this way; this normalization does not depend on the descent
construction.

As in \zcref{sub:gw-ratio}, each of these groups carries a Whittaker
datum of \zcref{sub:nt-whittaker}, and the
corresponding objects of \zcref{sec:global} are decorated by the group
when necessary. By \zcref{lem:cov-transport}, rational similitudes
transport the datum and the formula, and we shall use this freely.

\subsection{The oscillator representation of a dual pair}
\label{sub:th-oscillator}

In the local setting, let $W$ be a symplectic space and $V$ a quadratic
space of even dimension over $\lf$, with bilinear form $B$. The space $\mathbb
W=W\otimes V$ is symplectic for the tensor product of the two forms. A
polarization $W=W^+\oplus W^-$ gives the polarization $\mathbb W^\pm=
W^\pm\otimes V$, and we identify $\mathbb W^-$ with $\Hom(W^+,V)$ by means of
the pairing between $W^-$ and $W^+$. The groups $\Sp(W)$ and $\Or(V)$ act on
$\mathbb W$ through the first and the second factor, and commute.

We fix a symplectic basis of $W$ that determines the polarization, and
use Rao and Leray coordinates on $\Mp(\mathbb W)^{(8)}$ with respect to the
Lagrangian $\mathbb W^+$ (see \zcref{def:mp-cover}). We identify $\mathbb W^-=W^-\otimes V$ with $\Hom(W^+,V)$ by
$y\otimes v\mapsto(x\mapsto\sform{x}{y}\,v)$, and we write $\xi$ for its
elements; then $\Sch(\mathbb W^-)=\Sch(\Hom(W^+,V))$ carries the
Schr\"odinger model $\omega_\psi$ of \zcref{def:mp-weil} for $\mathbb W$. For
$\xi\in\Hom(W^+,V)$ let $\hat\xi\colon W^+\to(W^+)^\vee$ be the symmetric map
$x\mapsto B(\xi x,\xi\,\cdot)$, the pullback of $B$ by $\xi$.

\begin{definition}[The splittings of the dual pair]\label{def:th-split}
Let $\beta=\beta^V_{\psi,W^+}\colon\Sp(W)\to\mu_8$ be the Leray character of
the standard splitting of $\Sp(W)$ for the dual pair (there is no choice in
the symplectic case). Put
\[
 s_W(g)=[g\otimes1_V,\beta(g)]_\psi\quad(g\in\Sp(W)),\qquad
 s_V(h)=[1_W\otimes h,1]_\psi=s_\psi(1_W\otimes h)\quad(h\in\Or(V)),
\]
in Leray coordinates with respect to $\mathbb W^+$, and
$\omega(g,h)=\omega_\psi\bigl(s_W(g)s_V(h)\bigr)$ on $\Sch(\Hom(W^+,V))$.
\end{definition}

\begin{lemma}[The oscillator representation, after {\cite{MR1286835,GKT26}}]\label{lem:th-split}
\leavevmode
\begin{enumerate}[label=\textup{(\alph*)},ref=\alph*]
\item\label{item:th-s-hom} $s_W$ and $s_V$ are homomorphisms over
 $g\mapsto g\otimes1_V$ and $h\mapsto1_W\otimes h$, and their images
 commute. Hence $\omega$ is a representation of $\Sp(W)\times\Or(V)$.
\item\label{item:th-s-formulas} For $\Phi\in\Sch(\Hom(W^+,V))$,
 $h\in\Or(V)$, $a\in\GL(W^+)$ and a symmetric map $b\colon(W^+)^\vee\to
 W^+$,
 \begin{align*}
  \bigl(\omega(1,h)\Phi\bigr)(\xi)&=\Phi(h^{-1}\xi),\\
  \bigl(\omega(m(a),1)\Phi\bigr)(\xi)&=\chi_V(\det a)\,\abs{\det a}_\lf^{\dim V/2}\,\Phi(\xi a),\\
  \bigl(\omega(n(b),1)\Phi\bigr)(\xi)&=\psi\bigl(\tfrac12\tr(b\circ\hat\xi)\bigr)\,\Phi(\xi),
 \end{align*}
 and $\omega(\wS_{\{1,\dots,\rk\}},1)=\gamma(\psi_{1/2}\circ V)^{\rk}\,\mathcal F_V$,
 where $\dim W=2\rk$, $\gamma(\psi_{1/2}\circ V)$ is the Weil index of the
 quadratic form $x\mapsto\frac12B(x,x)$ with respect to $\psi$, and $\mathcal
 F_V$ is the unitary Fourier transform in $\xi$ with respect to the pairing between $\mathbb W^+$
 and $\mathbb W^-$ defined by the symplectic form of $\mathbb W$, after the
 identification of $\mathbb W^+$ with $\mathbb W^-$ by the basis. Moreover $\omega(-1_W,1)=\chi_V\bigl((-1)^\rk\bigr)\,\omega(1,-1_V)$.
\item\label{item:th-s-unr} Let $\lf$ be nonarchimedean of odd residue
 characteristic, $\psi$ of \ordw{} zero, and suppose that $W$ and $V$
 contain self-dual lattices $L$ (spanned by the symplectic basis) and $M$.
 Then $s_W(g)=s_{K}(g\otimes1_V)$ for $g\in\Sp(L)$ and
 $s_V(h)=s_K(1_W\otimes h)$ for $h\in\Or(M)$, where $K=\Sp(L\otimes M)$ and
 $s_K$ is the splitting of \zcref{prop:mp-hyperspecial}.
\end{enumerate}
\end{lemma}

Up to the change of conventions, \zcref[noname]{item:th-s-hom} and
\zcref[noname]{item:th-s-formulas} are \cite[Theorem~3.1 and
Corollaries~3.2 and~3.3]{MR1286835} and \cite[Theorem~11.6 and
Propositions~12.3 and~12.26--12.29]{GKT26} (over $\C$ the cover splits),
and \zcref[noname]{item:th-s-unr} holds because both splittings fix the
indicator function of the self-dual lattice $\Hom(L^+,M)$.

\paragraph{The global oscillator and the theta series.} Let $W$, $V$, the
basis and the polarization be defined over $F$, and define
$\Mp(\mathbb W_\A)^{(8)}$ as in \zcref{def:mp-adelic}, with $\mu_8$ in
place of $\mu_2$. By \zcref[noname]{item:th-s-unr} of \zcref{lem:th-split}
the local splittings define splittings of $\Sp(W_\A)$ and $\Or(V_\A)$ in
$\Mp(\mathbb W_\A)^{(8)}$, which agree with $\iota_F$ on the rational points
(for $\Or(V)$ by the product formula for the Weil index
\cite[n\textsuperscript{o}~30, Proposition~5]{MR0165033}). Hence the theta
series
\[
 \Theta_\Phi(x,y)=\sum_{\xi\in\Hom_F(W^+,V)}\bigl(\omega(x,y)\Phi\bigr)(\xi)
 \qquad(x\in\Sp(W_\A),\ y\in\Or(V_\A),\ \Phi\in\Sch(\Hom(W^+,V)_\A))
\]
is left invariant under $\Sp(W)\times\Or(V)$ \cite[\S2.11]{MR3279536}.

For the inverse character we use $\omega^\vee$, defined in the same way
with $\psi^{-1}$, on the same space; by \zcref{lem:mp-conjugate} $\omega^\vee$ is the complex conjugate of $\omega$ on real-valued functions. The bilinear pairing
$\langle\Phi,\Phi^\vee\rangle=\int\Phi(\xi)\Phi^\vee(\xi)\,d\xi$, with the
self-dual measure in coordinates, is invariant under
$\omega\times\omega^\vee$, since $\omega$ is unitary. The objects
$\theta^\vee$, $\mathcal M^\vee$ and $F^\vee$ introduced below are likewise
the objects $\theta$, $\mathcal M$ and $F$ formed with $\psi^{-1}$ in place
of $\psi$, so that a statement about $\omega$ that holds for every
character $\psi$ gives the corresponding statement about $\omega^\vee$.

\subsection{Theta lifts}\label{sub:th-lifts}

Let $(\alg X,\alg Y)$ be one of the pairs $(H_{r,d},G_r)$ or
$(G_\rk,H_{\rk+1,d})$. We call the corresponding theta lifts the
\emph{\liftOS{}} and the \emph{\liftSO{}}. In both cases $\alg X$ denotes the
source group and $\alg Y$ the target group, so that $\alg X$ is orthogonal
for the first lift and symplectic for the second. For a cusp form $f$
on $[\alg X]$, $\Phi$ as above and $y\in\adl Y$ put
\[
 \theta(f,\Phi)(y)=\int_{[\alg X]}f(x)\,\Theta_\Phi(x,y)\,dx ,
\]
with the probability measure, and define $\theta^\vee(f^\vee,\Phi^\vee)$
in the same way with $\omega^\vee$. The integral converges absolutely,
since $f$ is rapidly decreasing and the theta series is of moderate
growth, and $\theta(\pi_X(x_0)f,\omega(x_0,1)\Phi)=\theta(f,\Phi)$. For a
\cusprep{} $\pi$ of $\adl X$ we write $\Theta(\pi)$ for the
space spanned by the $\theta(f,\Phi)$, $f\in V_\pi$. At each place the
map $f_v\otimes\Phi_v\mapsto(\text{component of }\theta)$ factors through
the coinvariants $(\omega_v\otimes\pi_v)_{X_v}$, which is the big theta
lift of $\pi_v^\vee$ in the convention $\Theta_\omega(\sigma)=
(\omega\otimes\sigma^\vee)_X$; at the archimedean places one takes Hausdorff
coinvariants of the completed tensor product \cite[(2.1) and
Theorem~2.4]{MR4680352}. By Howe duality \cite{MR3454380,MR4680352}, a
nonzero component of a cuspidal theta lift is the small theta lift at
every place.

\begin{lemma}[Spinor twist]\label{lem:th-twist}
Let $\pi\in\Cusp^{\psi_{R_H}}(H_{r,d})$ with standard transfer
$\Pi=\boxplus_{i=1}^\nsum\Pi_i$, where $\alg R_H$ is the group of the Whittaker
datum. There is an automorphic character $\lambda$ of
$H_{r,d}(\A)$, trivial on $R_H(\A)$, such that the standard transfer of
$\pi^*=\pi\otimes\lambda$ has no trivial summand. For such $\lambda$ we
have $\pi^*\in\Cusp^{\psi_{R_H}}(H_{r,d})$ and
$\varrho(\pi^*)=\varrho(\pi)$. The standard transfer of $\pi^*$ is
$\Pi\otimes\eta$ for a quadratic Hecke character $\eta$, with the same
number $\nsum$ of summands and the same partial adjoint $L$-function as $\Pi$.
\end{lemma}

\begin{proof}
Choose $a\in F^\times$ with odd valuation at a finite place $w$ of odd
residue characteristic at which the character summands of $\Pi$ are
unramified, let $\eta$ be the quadratic character of $F(\sqrt a)/F$, and
put $\lambda=(\eta\circ\sn)\cdot\prod_{v\in T}\det_v$, where $\sn$ is the
spinor norm and $T$ is the finite set, of even cardinality, of the places
$v$ with $\eta_v(\sn(\rs))=-1$. Then $\lambda$ is automorphic and trivial
on $R_H(\A)$, so that the Whittaker coefficients, the period ratio and the
local forms do not change, and $\Pi\otimes\eta$ has no trivial summand
because $\eta_w$ is ramified. The unramified parameters are multiplied by
$\eta_v$, since the spinor norm is the determinant modulo squares on the
Levi subgroups of type $\GL$ \cite[V.2, Lemma~2.2]{KudlaNotes}.
\end{proof}

\begin{proposition}[First occurrences]\label{prop:th-first}
\leavevmode
\begin{enumerate}[label=\textup{(\alph*)},ref=\alph*]
\item\label{item:th-f-fwd} Let $\pi^*$ be as in \zcref{lem:th-twist}. The
 lifts of $\pi^*$ to the groups $G_j$ with $j<r$ vanish, and the lift
 $\Sigma=\Theta(\pi^*)$ to $G_r$ is an irreducible \cusprep{}, whose
 Whittaker coefficient for the datum of \zcref{sub:th-coord} does not
 vanish, with standard transfer $(\Pi^*\otimes\chi_d)\boxplus\chi_d$.
\item\label{item:th-f-rev} Let $\sigma\in\Cusp^{\psi_{R_G}}(G_\rk)$ have
 standard transfer $P$ without character summands. The lifts of $\sigma$
 to the orthogonal groups of the quadratic spaces of dimension at most
 $2\rk$ and discriminant $d$ vanish, and the lift $\Sigma'$ of $\sigma$ to
 $H_{\rk+1,d}$ is an irreducible \cusprep{}, whose Whittaker coefficient
 for the datum of \zcref{sub:th-coord} does not vanish, with standard
 transfer $(P\otimes\chi_d)\boxplus1$.
\end{enumerate}
\end{proposition}

\begin{proof}
Let $(\pi_X,\mathcal Q,\chi)$ be $(\pi^*,\Pi^*,1)$, respectively
$(\sigma,P\otimes\chi_d,\chi_d)$. The doubling $L$-function
 $L(s,\pi_X\times\chi)$ of \cite[\S9]{MR3211043} is holomorphic for
$\operatorname{Re}s\ge1$. Indeed, its partial $L$-function is
$L^S(s,\mathcal Q)$ \cite[\S7]{MR2192828}, which is entire, since
$\mathcal Q$ is an isobaric sum of cuspidal representations none of which
is trivial. At every place $v$ the representation $\pi_{X,v}$ is generic and
unitary, so that the exponents of its Langlands data are less than $1$
\cite[Theorem~1.1]{MR2046512}. When $\alg X=H_{r,d}$ and $V_{2r,d}$ is not split at $v$,
this is applied to the restriction of $\pi_{X,v}$ to the special orthogonal group,
which is treated in loc.\ cit.\ \cite[\S2.1]{MR2046512}; its irreducible
constituents are generic and have the same Langlands exponents. By
multiplicativity \cite[Theorems~7.1 and~7.2]{MR3211043} and the holomorphy
of the factors of tempered representations for $\operatorname{Re}s>0$
\cite[Lemma~7.2]{MR3211043}, the local factor $L(s,\pi_{X,v}\times\chi_v)$ is
therefore holomorphic for $\operatorname{Re}s\ge1$. By the functional equation
\cite[Theorem~9.1]{MR3211043} it is also holomorphic for
$\operatorname{Re}s\le0$. Hence the lifts to the smaller groups vanish by
\cite[Lemma~10.2]{MR3211043}, applied by induction on the dimension (the
relevant points are $j-r+1$ and $j-\rk$, which are $\le0$). In
\zcref[noname]{item:th-f-rev} the split binary quadratic space belongs to
the tower when $d$ is a square. This space is excluded in loc.\ cit.\
\cite[Remark~10.2]{MR3211043}; the lift to its orthogonal group vanishes
by \cite[Corollary~2 to Theorem~I.2.1]{MR743016}. The lift is
therefore cuspidal \cite[Chapter~I, Theorem~I.1.1 and its
corollary]{MR743016}, and it is irreducible by Howe duality
\cite{MR3454380,MR4680352} and the argument of
\cite[Corollary~7.1.3]{MR1289491}. Its Whittaker coefficient does not
vanish by \zcref[noname]{item:th-t-global} of \zcref{lem:th-tests}, which
does not depend on the present proposition (for split $V$, see
\cite[Proposition~3.5 and p.~110]{MR1454260}). The standard transfer follows
from the unramified correspondence \cite[Proposition~7.1.1 and
Corollary~7.1.4]{MR1289491}, due to Rallis \cite{MR658543}, and strong
multiplicity one \cite[Theorem~(4.4)]{MR623137}.
\end{proof}

\subsection{The Rallis inner product formula}\label{sub:th-rallis}

For a place $v$, an invariant pairing $B_{X,v}$ on
$\pi_{X,v}\times\pi_{X,v}^\vee$ and local data put
\begin{equation}\label{eq:th-btheta}
 B_{\theta,v}(f_v\otimes\Phi_v,f_v^\vee\otimes\Phi_v^\vee)
 =\int_{X_v}B_{X,v}(\pi_{X,v}(x)f_v,f_v^\vee)\,
   \langle\omega_v(x,1)\Phi_v,\Phi_v^\vee\rangle\,dx ,
\end{equation}
the doubling integral at the point $s_0=\frac12$ (by continuation where
necessary). The measures on $X_v$ are those of \zcref{def:uf-measures}.

\begin{proposition}[The Rallis inner product formula, {\cite[Proposition~11.2 and Theorem~11.3(ii)]{MR3279536}}]\label{prop:th-rallis}
Let $\pi_X$ be as in \zcref{prop:th-first} ($\pi^*$, respectively
$\sigma$), let $\mathcal Q$ be $\Pi^*$, respectively $P\otimes\chi_d$, and let
$S$ be sufficiently large. Choose pairings $B_{X,v}$ with product the
Petersson pairing, normalized by $B_{X,v}(e_v,e_v^\vee)=1$ outside $S$.
Then for pure tensors $f$, $f^\vee$, $\Phi$, $\Phi^\vee$ that are spherical
outside $S$,
\[
 \pet{\theta(f,\Phi)}{\theta^\vee(f^\vee,\Phi^\vee)}
 =\frac{L^S(1,\mathcal Q)}{\Delta_X^S(1)\,\Delta_Y^S(1)}
  \prod_{v\in S}B_{\theta,v}\bigl(f_v\otimes\Phi_v,f_v^\vee\otimes\Phi_v^\vee\bigr),
\]
the pairing on the left being the probability Petersson pairing on
$[\alg Y]$. For $v\in S$ the doubling integrals are regular at $s_0$.
\end{proposition}

Here $s_0=\frac12$ in both cases, since $N+\epsilon_0<m\le2(N+\epsilon_0)$
in the notation of \cite{MR3279536}, and the lifts are first occurrences
(\zcref{prop:th-first}). The Tamagawa measures used there \cite[\S\S2.5,
11.2]{MR3279536} agree with ours (\zcref{lem:uf-measures}); the local
doubling factors are regular and nonzero at $s=1$, as in the proof of
\zcref{prop:th-first}, and the value of the local doubling integral at
$s_0$ is $B_{\theta,v}$ \cite[\S\S11.3, 11.6]{MR3279536}. The unramified
doubling integral with $\vol(K_X)=1$ is $L_v(s+\frac12,\mathcal
Q_v)/d_{X,v}(s)$ with $d_{X,v}(\frac12)=\Delta_{Y,v}(1)$
\cite[Proposition~3 and Remark~3, p.~334]{MR2192828}, while
$\vol(K_{X,v}\cap X^\circ_v)=\Delta_{X,v}(1)^{-1}$ in our measures
(\zcref{lem:uf-measures}).

\subsection{Coordinates for the two lifts}\label{sub:th-coord}

For each of the two lifts we fix bases, Whittaker data on the source and
the target groups, a frame with its stabilizer $\alg L\subset\alg X$, and
the frame functions $F_\Phi$. They are used for the Whittaker pullbacks
(\zcref{sub:th-pullback}), for the test data (\zcref{sub:th-tests}) and for
the local theta comparison (\zcref{sec:tl}).

\paragraph{The \liftOS{}.} Let $(\alg X,\alg Y)=(H_{r,d},G_r)$, so that
$\dim V=\dim W=2r$. Let $e^W_1,\dots,e^W_r$ be the basis of $W^+$, and
identify $\GL(W^+)$ with $\GL_r$ and the symmetric maps $(W^+)^\vee\to W^+$
with symmetric matrices. Let $\alg N_r$ be the upper unitriangular group, and
on $\alg N_Y=m(\alg N_r)\ltimes N(W^+)$ use the character
\[
 \psi_{N_Y}\bigl(m(u)n(b)\bigr)=\psi\Bigl(\sum_{i<r}u_{i,i+1}-\frac d8\,b_{rr}\Bigr),
\]
which is that of a Whittaker datum of $G_r$. Choose a basis
\[
 e_1,\dots,e_{r-1},\ e_0,\ v_0,\ f_{r-1},\dots,f_1
\]
of $V$ over $F$ with
$\bil{e_i}{f_j}=\delta_{ij}$, $\bil{e_0}{e_0}=1$, $\bil{v_0}{v_0}=-d$, and all
other pairings zero. On $H_{r,d}$ use the datum given by the flag
$\langle e_1\rangle\subset\dots\subset\langle e_1,\dots,e_{r-1}\rangle$,
\[
 \psi_{N_X}(n)=\psi\Bigl(\sum_{i<r-1}[ne_{i+1}]_{e_i}+[n(v_0/2)]_{e_{r-1}}\Bigr),
\]
where $[\cdot]_{e_i}$ is the coefficient of $e_i$, with the reflection $\rs$
in $e_0$; by
\zcref{lem:th-twist} and \zcref{lem:cov-transport} we may assume that
$\pi^*$ is strongly generic for this datum. Let $\xi_0\in\Hom(W^+,V)$ be the frame
$\xi_0(e^W_i)=e_i$ ($i<r$), $\xi_0(e^W_r)=v_0/2$, so that in matrix form
$\hat\xi_0=\diag(0,\dots,0,-d/4)$, and let $\alg L\subset\alg X$ be its
stabilizer. For $\Phi\in\Sch(\Hom(W^+,V))$ put $F_\Phi(x)=
(\omega(1,x)\Phi)(\xi_0)=\Phi(x^{-1}\xi_0)$, and $F^\vee_{\Phi^\vee}$ in the same
way. Then $F_\Phi(lx)=F_\Phi(x)$ for $l\in L_v$.

\begin{lemma}[The frame orbit]\label{lem:th-frame}
\leavevmode
\begin{enumerate}[label=\textup{(\alph*)},ref=\alph*]
\item\label{item:th-fr-orbit} The injective $\xi\in\Hom(W^+,V_v)$ with
 $\hat\xi=\hat\xi_0$ form the orbit $X_v\xi_0\cong L_v\backslash X_v$; this
 orbit is open in the fiber of $\xi\mapsto\frac12\hat\xi$ over
 $\frac12\hat\xi_0$, and the map is submersive on this orbit.
\item\label{item:th-fr-R} $\alg R_X=\alg N_X\rtimes\{1,\rs\}$ is the group of
 $x\in\alg X$ with $x\xi_0=\xi_0u$ for some $u\in\alg N_r$, the map
 $\varpi\colon x\mapsto u$ is a surjective homomorphism $\alg R_X\to\alg N_r$
 with kernel $\alg L$, and $\psi_{R_X}=\psi_{N_r}\circ\varpi$, where
 $\psi_{N_r}(u)=\psi(\sum_{i<r}u_{i,i+1})$; in particular
 $\psi_{R_X}$ is trivial on $\alg L$.
\item\label{item:th-fr-const} Let the vector spaces and groups carry the
 measures of $F$-rational invariant forms, with $\psi_v$. There are
 $\kappa_1,\kappa_2>0$ such that $\mu_{\hat\xi_0/2}=\kappa_1\,d\dot x$ on
 $X_v\xi_0\cong L_v\backslash X_v$ and $dr=\kappa_2\,du\,dl$ on $R_v=
 \varpi^{-1}(N_{r,v})$ (that is, $\int_{R_{X,v}}\phi\,dr=\kappa_2\int_{N_{r,v}}
 \int_{L_v}\phi(r_ul)\,dl\,du$ for any $r_u$ with $\varpi(r_u)=u$). Moreover
 $\kappa_1/\kappa_2=\abs{c}_v$ for an element $c\in\sqF$ that does not
 depend on $v$.
\end{enumerate}
\end{lemma}

\begin{proof}
\zcref[noname]{item:th-fr-orbit} follows from Witt's theorem and the
surjectivity of the differential of $\xi\mapsto\frac12\hat\xi$ at injective
$\xi$. \zcref[noname]{item:th-fr-R} is a direct computation; the last
column of $\varpi(x)$ is realized by the Eichler transformations $z\mapsto
z+\bil zay-\bil zya-\qf(y)\bil zaa$ with $y=\frac2dv_0$ and $a\in\langle
e_1,\dots,e_{r-1}\rangle$. For \zcref[noname]{item:th-fr-const}, the four
measures are the absolute values of invariant algebraic differential forms
defined over $F$, and the square of the ratio of two such forms is a
constant in $F^\times$.
\end{proof}

\paragraph{The mixed model.} In the local setting, let $W$ be a symplectic
space of dimension $2\rk$ over $\lf$ with the polarization $W=W^+\oplus W^-$ of
\zcref{sub:th-oscillator}, and $V$ a quadratic space of even dimension with
a decomposition $V=V^+\oplus V_0\oplus V^-$, where $V^\pm$ are isotropic of
dimension $\rk$, in duality by $\bil\cdot\cdot$, and
$V_0=(V^+\oplus V^-)^\perp$. For $\xi\in\Hom(W^+,V)$ write
$\xi=\xi_++\xi_0+\xi_-$ according to this decomposition. For
$X\in\Hom(V^+,W)$ write $X=X_++X_-$ with $X_\pm\in\Hom(V^+,W^\pm)$, and
define $\xi^X_-\in\Hom(W^+,V^-)$ by $\bil{\xi^X_-(w)}{v}=\sform{w}{X_-(v)}$.
The \emph{mixed space} is $\Hom(V^+,W)\times\Hom(W^+,V_0)$, and for
$\Phi\in\Sch(\Hom(W^+,V))$ we put
\[
 (\mathcal M\Phi)(X,\zeta)=\int_{\Hom(W^+,V^+)}\Phi\bigl(\xi_++\zeta+\xi^X_-\bigr)\,
   \psi\bigl(-\tr(X_+\circ\xi_+)\bigr)\,d\xi_+ ,
\]
the trace being that of an endomorphism of $W^+$; $\mathcal M^\vee$ is
defined in the same way with $\psi^{-1}$. Here $d\xi=d\xi_+\,d\xi_0\,d\xi_-$
is the measure of \zcref{sub:th-oscillator}, $dX_+$ is dual to $d\xi_+$
for the pairing $\psi(\tr(X_+\circ\xi_+))$, and $dX_-$ and $d\zeta$ are the
images of $d\xi_-$ and $d\xi_0$ under $X_-\mapsto\xi^X_-$ and $\zeta=\xi_0$. Let
$\omega_0=\omega_{W,V_0,\psi}$ (\zcref{def:th-split} for $V_0$), on
$\Sch(\Hom(W^+,V_0))$, and $\omega_0^\vee$ the same with $\psi^{-1}$. Let
$Q_V$ be the stabilizer of $V^+$ in $\Or(V)$. For $c\in\Hom(V_0,V^+)$ let
$c^*\in\Hom(V^-,V_0)$ be its adjoint, and let $u(c,D)$ be the element of
the unipotent radical $U_V$ of $Q_V$ that acts by
$\left(\begin{smallmatrix}1&c&D\\&1&-c^*\\&&1\end{smallmatrix}\right)$ in the
blocks $V^+,V_0,V^-$, where $D\in\Hom(V^-,V^+)$ satisfies the isometry
condition; for $c=0$ this condition says that $D$ is alternating. For
$X\in\Hom(V^+,W)$ let $\omega_X$ be the alternating form
$\omega_X(v,v')=\sform{Xv}{Xv'}$ on $V^+$. Fix dual bases $(f_i)$ of $V^+$
and $(f'_i)$ of $V^-$, write $Df'_i=\sum_kD_{ki}f_k$, and put
$\langle D,\omega\rangle=\sum_{k<i}D_{ki}\,\omega(f_k,f_i)$ for $D$ and $\omega$
alternating.

\begin{lemma}[The mixed model, after {\cite[\S12.4.4]{GKT26}}]\label{lem:th-mixed}
\leavevmode
\begin{enumerate}[label=\textup{(\alph*)},ref=\alph*]
\item\label{item:th-m-iso} $\mathcal M$ is an isomorphism onto the Schwartz
 space of the mixed space, and $\iint\mathcal M\Phi\cdot\mathcal M^\vee
 \Phi^\vee\,dX\,d\zeta=\int\Phi\Phi^\vee\,d\xi$.
\item\label{item:th-m-sp} For $g\in\Sp(W)$,
 $\bigl(\mathcal M\omega(g,1)\Phi\bigr)(X,\zeta)=
 \bigl(\omega_0(g)\,(\mathcal M\Phi)(g^{-1}X,\cdot)\bigr)(\zeta)$.
\item\label{item:th-m-levi} For $t\in\GL(V^+)$, acting by the
 contragredient on $V^-$ and trivially on $V_0$, and for $h_0\in\Or(V_0)$,
 \begin{align*}
  \bigl(\mathcal M\omega(1,t)\Phi\bigr)(X,\zeta)&=\abs{\det t}_\lf^\rk\,(\mathcal M\Phi)(X\circ t,\zeta),\\
  \bigl(\mathcal M\omega(1,h_0)\Phi\bigr)(X,\zeta)&=(\mathcal M\Phi)(X,h_0^{-1}\zeta).
 \end{align*}
\item\label{item:th-m-unip} For $u(c,D)\in U_V$ put $D'=-D-cc^*$. Then
 \[
  \bigl(\mathcal M\omega(1,u(c,D))\Phi\bigr)(X,\zeta)=
  \psi\bigl(-\tr\bigl(X_+\circ(c\circ\zeta-D'\circ\xi^X_-)\bigr)\bigr)\,
  (\mathcal M\Phi)\bigl(X,\zeta+c^*\circ\xi^X_-\bigr).
 \]
 In particular, for $D$ alternating,
 $\bigl(\mathcal M\omega(1,u(0,D))\Phi\bigr)(X,\zeta)=\psi\bigl(-\langle D,\omega_X
 \rangle\bigr)(\mathcal M\Phi)(X,\zeta)$, and if $X_-=0$, then
 $\bigl(\mathcal M\omega(1,u(c,D))\Phi\bigr)(X,\zeta)=\psi\bigl(-\tr(X_+\circ c\circ\zeta)\bigr)
 (\mathcal M\Phi)(X,\zeta)$.
\end{enumerate}
The same assertions hold for $\mathcal M^\vee$, $\omega^\vee$ and
$\omega_0^\vee$, with $\psi^{-1}$ in place of $\psi$.
\end{lemma}

Up to the change of conventions, and with the roles of $W$ and $V$
exchanged, \zcref[noname]{item:th-m-sp}--\zcref[noname]{item:th-m-unip} are
the formulas of the mixed model \cite[Theorem~9.15 and Propositions~12.32
and~12.34]{GKT26}, transported by the partial Fourier transform $\mathcal
M$; \zcref[noname]{item:th-m-iso} is the Plancherel formula.

\paragraph{The \liftSO{}.} Let $(\alg X,\alg Y)=(G_\rk,H_{\rk+1,d})$, with
$W=W_\rk$ and $V=V_{2\rk+2,d}$. Choose a basis
\[
 f_1,\dots,f_\rk,\ e_0,\ v_0,\ f'_\rk,\dots,f'_1
\]
of $V$ over $F$ with $\bil{f_i}{f'_j}=\delta_{ij}$, $\bil{e_0}{e_0}=1$,
$\bil{v_0}{v_0}=-d$, and all other pairings zero, and put
$V^+=\langle f_i\rangle$, $V_0=\langle e_0,v_0\rangle$ and
$V^-=\langle f'_i\rangle$. On $H_{\rk+1,d}$ use the datum given by the flag
$\langle f_1\rangle\subset\dots\subset V^+$,
\[
 \psi_{N_Y}(y)=\psi\Bigl(\sum_{i<\rk}[yf_{i+1}]_{f_i}+[y(v_0/2)]_{f_\rk}\Bigr),
\]
with the reflection $\rs$ in $e_0$, as for the \liftOS{}. Then $\alg N_Y=m(\alg N_\rk)\ltimes U_V$, where
$m(u)\in\GL(V^+)$ has the matrix $u$ in the basis $(f_i)$, and
$\psi_{N_Y}(m(u)u(c,D))=\psi_{N_\rk}(u)\,\psi([c(v_0/2)]_{f_\rk})$, where
$\psi_{N_\rk}(u)=\psi(\sum_{i<\rk}u_{i,i+1})$. On $G_\rk$ use
\[
 \psi_{N_X}\bigl(m(u)n(b)\bigr)=\psi\Bigl(\sum_{i<\rk}u_{i,i+1}+\frac d8\,b_{\rk\rk}\Bigr);
\]
by \zcref{lem:cov-transport} we may assume that $\sigma$
(\zcref{prop:th-first}) is generic for this character. Let $X_0\in\Hom(V^+,W)$ be given
by $X_0(f_i)=e^W_i$, let $\zeta_0\in\Hom(W^+,V_0)$ be given by
$\zeta_0(e^W_i)=0$ for $i<\rk$ and $\zeta_0(e^W_\rk)=-v_0/2$, so that
$\hat\zeta_0=\diag(0,\dots,0,-d/4)$, let $\alg L=N(W^+)$, the stabilizer of
$X_0$ in $G_\rk$, and put
\[
 F_\Phi(x)=\bigl(\mathcal M\omega(x,1)\Phi\bigr)(X_0,\zeta_0)\qquad(x\in X_v),
\]
and $F^\vee_{\Phi^\vee}$ in the same way with $\mathcal M^\vee$ and
$\omega^\vee$. Since $n(b)X_0=X_0$,
\zcref[noname]{item:th-m-sp} of \zcref{lem:th-mixed} and
\zcref[noname]{item:th-s-formulas} of \zcref{lem:th-split} for $V_0$ give
$F_\Phi(n(b)x)=\psi(\frac12\tr(b\hat\zeta_0))F_\Phi(x)=
\psi_{N_X}(n(b))^{-1}F_\Phi(x)$.

\subsection{Whittaker pullbacks}\label{sub:th-pullback}

In the coordinates of \zcref{sub:th-coord} there
are a subgroup $\alg L\subset\alg R_X$ (the stabilizer of a frame) and,
for each $\Phi$, a function $F_\Phi$ on $\adl X$ (evaluation at the frame
of $\omega(1,x)\Phi$ for the \liftOS{}, and of $\omega(x,1)\Phi$ for the
\liftSO{}) with
$F_\Phi(lx)=\psi_{R_X}(l)^{-1}F_\Phi(x)$ for $l\in L_\A$; similarly
$F^\vee_{\Phi^\vee}$ for $\omega^\vee$. For the \liftOS{}, $\alg L$ is the
stabilizer of the frame $\xi_0$ in $H_{r,d}$, and for the \liftSO{},
$\alg L$ is the unipotent radical of the Siegel parabolic
subgroup of $G_\rk$ and $F_\Phi$ is the evaluation at the frame
$(X_0,\zeta_0)$ in the mixed model (\zcref{lem:th-mixed}); the global
functions are the products of the local ones.

\begin{proposition}[Whittaker pullbacks]\label{prop:th-pullback}
Put $b_{X,Y}=\frac12$ for the \liftOS{} and $b_{X,Y}=1$ for the
\liftSO{}. Let $f$ be a cusp form on $[\alg X]$ and
$\vartheta=\theta(f,\Phi)$. Then
\[
 \whit^{\psi_{R_Y}}(\vartheta)=b_{X,Y}\int_{L_\A\backslash\adl X}
   F_\Phi(x)\,\wfn{\psi_{R_X}}{f}(x)\,d\dot x .
\]
For $v$ outside a large $S$, the local integral of the spherical data
with $W^\circ(1)=1$ is $\Delta_{X,v}(1)^{-1}$.
\end{proposition}

The proposition holds for every nontrivial character $\psi$ of
$F\backslash\A$. The groups $\alg L$, $\alg R_X$ and $\alg R_Y$, the
frames and the measures of \zcref{sub:th-coord} do not depend on $\psi$,
and replacing $\psi$ by $\psi^{-1}$ replaces $\psi_{R_X}$, $\psi_{R_Y}$,
$\omega$, $\theta$ and $F_\Phi$ by $\psi_{R_X}^{-1}$, $\psi_{R_Y}^{-1}$,
$\omega^\vee$, $\theta^\vee$ and $F^\vee_\Phi$. Hence the proposition,
applied to $\psi^{-1}$, gives for $\vartheta^\vee=\theta^\vee(f^\vee,\Phi^\vee)$
\begin{equation}\label{eq:th-pullback-dual}
 \whit^{\psi_{R_Y}^{-1}}(\vartheta^\vee)=b_{X,Y}\int_{L_\A\backslash\adl X}
   F^\vee_{\Phi^\vee}(y)\,\wfn{\psi_{R_X}^{-1}}{f^\vee}(y)\,d\dot y ,
\end{equation}
with the same local integrals of the spherical data outside $S$.

\begin{proof}
These are the usual unfoldings of the Whittaker coefficient of a theta
lift; for split $V$ see \cite[Proposition~3.5 and p.~110]{MR1454260}. For
the \liftOS{}, the integral over $[N(W^+)]$ retains the frames with
$\hat\xi=\hat\xi_0$, the non-injective ones contribute zero to the
integral over $[m(\alg N_r)]$, and the injective ones form the orbit
$\alg X\xi_0$, with stabilizer $\alg L$; one unfolds by means of $\varpi$
(\zcref{lem:th-frame}). For the \liftSO{} the same argument applies in the
mixed model (\zcref{lem:th-mixed}), with $\omega_X=0$ and $\zeta=\zeta_0$ in
place of $\hat\xi=\hat\xi_0$. The constant $b_{X,Y}$ arises as follows: for the \liftOS{}, $\vol([\alg L])=\frac12$, because
the frame stabilizer is an extension of the frame reflection group by a
unipotent group, and replacing the extended unipotent integral by the
probability coefficient \eqref{eq:wc-o-coeff} gives $\frac12$; for the
\liftSO{}, $\vol([\alg L])=1$ and the target coefficient is invariant
under the frame reflection. For the unramified value, the integrand is supported on the
image of $K_{X,v}$ and equals one there, and
$\vol(K_{X,v})/\vol(K_{X,v}\cap L_v)=\Delta_{X,v}(1)^{-1}$.
\end{proof}

\subsection{Test data}\label{sub:th-tests}

The global theta lifts in the proofs of
\zcref{prop:th-first,prop:th-strong,thm:th-transfer} are formed with Schwartz functions
that satisfy, at finitely many places, the support conditions of
\zcref{prop:th-local-fwd,prop:th-local-rev,prop:th-local-arch}: for the
\liftOS{}, $\Phi_v$ has compact support in the open set of injective
$\xi\in\Hom(W^+,V_v)$; for the \liftSO{}, $\mathcal M\Phi_v$ vanishes
for $X$ outside a compact set of injective $X\in\Hom(V^+,W_v)$; and
similarly for $\Phi_v^\vee$. The following lemma shows that such
functions detect the Whittaker coefficient of the lift.

\begin{lemma}[Test data]\label{lem:th-tests}
Let $(\alg X,\alg Y)$ be the pair of either lift, with the data
$\alg L$, $F_\Phi$ and $F^\vee_{\Phi^\vee}$ of this subsection.
\begin{enumerate}[label=\textup{(\alph*)},ref=\alph*]
\item\label{item:th-t-local} Let $v$ be a place, and let $t$ be a
 continuous function on $X_v$ with $t(lx)=\psi_{R_X}(l)\,t(x)$ for
 $l\in L_v$ and $t(1)\ne0$. There is a Schwartz function $\Phi_v$ that
 satisfies the support condition and for which
 \[
  \int_{L_v\backslash X_v}F_{\Phi_v}(x)\,t(x)\,d\dot x\ne0 .
 \]
 The same holds for $F^\vee_{\Phi_v^\vee}$ and functions $t$ with
 $t(lx)=\psi_{R_X}(l)^{-1}t(x)$.
\item\label{item:th-t-global} Let $\pi_X\in\Cusp^{\psi_{R_X}}(\alg X)$. For
 every sufficiently large finite set $S$ of places there are pure tensors
 $f\in V_{\pi_X}$ and $f^\vee\in V_{\cc{\pi_X}}$ and decomposable Schwartz
 functions $\Phi$ and $\Phi^\vee$, spherical outside $S$ and satisfying the
 support conditions at the places of $S$, such that
 \[
  \whit^{\psi_{R_Y}}\bigl(\theta(f,\Phi)\bigr)\ne0,\qquad
  \whit^{\psi_{R_Y}^{-1}}\bigl(\theta^\vee(f^\vee,\Phi^\vee)\bigr)\ne0 .
 \]
\end{enumerate}
\end{lemma}

\begin{proof}
\zcref[noname]{item:th-t-local} By \zcref[noname]{item:th-fr-orbit} of
\zcref{lem:th-frame}, $x\mapsto x^{-1}\xi_0$ identifies $L_v\backslash X_v$
with a closed subset of the open set of injective frames, and
$F_{\Phi_v}(x)=\Phi_v(x^{-1}\xi_0)$. For the \liftSO{}, likewise with
$x^{-1}X_0$, and with $\mathcal M\Phi_v=\beta\otimes p_0$ we have
$F_{\Phi_v}(x)=\beta(x^{-1}X_0)\,(\omega_0(x)p_0)(\zeta_0)$
(\zcref{lem:th-mixed}), where $p_0(\zeta_0)\ne0$. Taking $\Phi_v$,
respectively $\beta$, nonnegative with small support around $\xi_0$,
respectively $X_0$, makes the real part of the integral divided by $t(1)$
positive.

\zcref[noname]{item:th-t-global} Choose a pure tensor $f$ with
$\whit^{\psi_{R_X}}(f)\ne0$ (\zcref{sub:wc-generic}). By the uniqueness of
local Whittaker functionals (\zcref{lem:wc-local-unique}),
$\wfn{\psi_{R_X}}{f}=\prod_vt_v$ with $t_v$ as in
\zcref[noname]{item:th-t-local}, and $t_v(1)=1$ and $t_v$ spherical for
$v\notin S$. Take $\Phi_v$ from \zcref[noname]{item:th-t-local} for $v\in S$
and spherical otherwise. The integral of \zcref{prop:th-pullback} then
factorizes into the nonzero local integrals at the places of $S$ and the
values $\Delta_{X,v}(1)^{-1}$ outside $S$, whose product converges to
$\Delta_X^S(1)^{-1}\ne0$. The case of $\theta^\vee$ is the same, with
$\cc{\pi_X}\in\Cusp^{\psi_{R_X}^{-1}}(\alg X)$.
\end{proof}

\subsection{Strong genericity of the lifts}\label{sub:th-strong}

\begin{proposition}[Strong genericity of the lifts]\label{prop:th-strong}
Let $\pi_X$ be $\pi^*$, respectively $\sigma$, as in \zcref{prop:th-first},
and assume, as in \zcref{sub:th-coord}, that
$\pi_X\in\Cusp^{\psi_{R_X}}(\alg X)$ for the Whittaker datum of $\alg X$
chosen there. Then $\Theta(\pi_X)\in\Cusp^{\psi_{R_Y}}(\alg Y)$ for the
Whittaker datum of $\alg Y$ chosen there.
\end{proposition}

By \zcref[noname]{item:th-t-global} of \zcref{lem:th-tests}, the Whittaker
coefficient does not vanish identically on $\Theta(\pi_X)$. The
proposition asserts more: $\Theta(\pi_X)$ is orthogonal to every
realization of the same representation in the space
$\Acusp(\alg Y)_{\psi_{R_Y},0}$. We do not assume that this representation
occurs with multiplicity one in the space of cusp forms. The proof
compares all the realizations of $\pi_X$ with all the realizations of
$\Theta(\pi_X)$, and uses the following lemma to pass from $\alg Y$ back to
$\alg X$.

\begin{lemma}[Lifting back]\label{lem:th-back}
Let $\pi_X$ be $\pi^*$, respectively $\sigma$, as in \zcref{prop:th-first},
put $\pi_Y=\Theta(\pi_X)$, and let $\nu\colon V_{\pi_Y}\to\Acusp(\alg Y)$ be
a nonzero $\adl Y$-equivariant linear map. For $h\in\Acusp(\alg Y)$ and a
Schwartz function $\Phi$ put
\[
 \theta'(\bar h,\Phi)(x)=\int_{[\alg Y]}\overline{h(y)}\,\Theta_\Phi(x,y)\,dy
 \qquad(x\in\adl X),
\]
the lift of $\bar h$ to $\alg X$ formed with the same theta kernel. Let
$L$ be the space spanned by the $\theta'(\overline{\nu(b)},\Phi)$,
$b\in V_{\pi_Y}$, that is, the lift to $\alg X$ of the realization
$\overline{\nu(V_{\pi_Y})}$ of $\cc{\pi_Y}$. Then $L$ is a nonzero space of
cusp forms on $[\alg X]$.
\end{lemma}

\begin{proof}
In the
notation of \cite[\S2]{MR3211043}, $\cc{\pi_Y}$ is lifted from a space of
dimension $2r$, respectively $2\rk+2$, for which $\rho=2r+1$, respectively
$\rho=2\rk+1$, to the space of $\alg X$, of dimension $m=\rho-1$, whose
character $\chi_V$ is $\chi=\chi_d$, respectively $\chi=1$. The $L$-function
$L(s,\pi_Y\times\chi)$ of \cite[\S9]{MR3211043} has a pole at $s=1$, coming
from the summand $\chi_d$, respectively $1$, of the standard transfer of
$\pi_Y$ (\zcref{prop:th-first}), since the remaining factor
$L^S(s,\mathcal Q)$, with $\mathcal Q$ as in \zcref{prop:th-rallis}, is
holomorphic and nonzero at $s=1$ by \zcref[noname]{item:wc-L-RS}, and it is holomorphic for $\operatorname{Re}s>1$, as
in the proof of \zcref{prop:th-first}. By the functional equation
\cite[Theorem~9.1]{MR3211043}, which relates $L(s,\pi_Y\times\chi)$ to
$L(1-s,\pi_Y^\vee\times\chi^{-1})$, and since $\pi_Y^\vee\cong\cc{\pi_Y}$
and $\chi^{-1}=\chi$, the $L$-function $L(s,\cc{\pi_Y}\times\chi)$ has a
pole at $s=0$ and is holomorphic for $\operatorname{Re}s<0$. Hence $m$ is the
smallest integer $m'$ such that $L(s,\cc{\pi_Y}\times\chi)$ has a pole at
$s=\frac12(m'-\rho+1)$, which is the hypothesis of
\cite[Theorem~10.1]{MR3211043}. By part~(3) of that theorem (see also
\cite[Lemma~10.2]{MR3211043}), the lifts of $\cc{\pi_Y}$ to the members of
dimension less than $m$ of the Witt tower of the space of $\alg X$ vanish
(for the split binary quadratic space, by \cite[Corollary~2 to
Theorem~I.2.1]{MR743016}, as in the proof of \zcref{prop:th-first}),
so that $L$ consists of cusp forms \cite[Chapter~I, Theorem~I.1.1 and its
corollary]{MR743016}. By part~(1), $L\ne0$, because the local lifts of the
$\cc{\pi_{Y,v}}$ to $X_v$ do not vanish.
\end{proof}

\begin{proof}[Proof of \zcref{prop:th-strong}]
Put $\pi_Y=\Theta(\pi_X)$. For $\alg Z\in\{\alg X,\alg Y\}$ let $M_Z$ be the
space of $\adl Z$-equivariant linear maps $\mu\colon V_{\pi_Z}\to\Acusp(\alg
Z)$. It is finite-dimensional, since the cuspidal spectrum has finite
multiplicities, and carries the inner product with
$(\mu(a),\mu'(b))=\langle\mu,\mu'\rangle\,(a,b)$ for $a,b\in V_{\pi_Z}$, where
$(\cdot,\cdot)$ is the inner product of $L^2$.
By \zcref{sub:wc-generic}, $M_Z$ is the orthogonal sum of the subspace $M_Z^0$
of the maps with image in $\Acusp(\alg Z)_{\psi_{R_Z},0}$ and of the subspace
of the maps with image in $\Lcusp([\alg Z])_{\psi_{R_Z}}$, which has
dimension at most one by \eqref{eq:wc-mult-one}. Since $\pi_X$ is strongly
generic, $M_X^0$ is the orthogonal complement of the inclusion $\iota_0$ of
$V_{\pi_X}$.

For $\mu\in M_X$, the proof of \zcref{prop:th-first} shows that the lift
of the realization $\mu(V_{\pi_X})$ of $\pi_X$ is cuspidal and either zero
or irreducible, and by Howe duality there is a unique $\Theta(\mu)\in M_Y$ with $\theta(\mu(a),\Phi)=
\Theta(\mu)(\theta(a,\Phi))$ for all $a$ and $\Phi$. The linear map $\Theta$
has the following properties.

\emph{$\Theta$ is an isometry.} Since
$\overline{\theta(f,\Phi)}=\theta^\vee(\bar f,\bar\Phi)$ (\zcref{lem:mp-conjugate}),
\zcref{prop:th-rallis}, applied to the realizations $\mu(V_{\pi_X})$, whose
inner product is $\|\mu\|^2$ times that of $V_{\pi_X}$, gives
$\|\Theta(\mu)\|=\|\mu\|$, and the assertion follows by polarization.

\emph{$\Theta$ is surjective.} Let $\nu\in M_Y$ be nonzero. For
$h\in\Acusp(\alg Y)$,
\[
 (\theta(f,\Phi),h)=\int_{[\alg X]}f(x)\,\theta'(\bar h,\Phi)(x)\,dx
\]
in the notation of \zcref{lem:th-back}. Let $L$ be the space of that
lemma, the lift to $\alg X$ of the realization $\overline{\nu(V_{\pi_Y})}$
of $\cc{\pi_Y}$; it is a nonzero space of cusp forms. Its irreducible
constituents are isomorphic to $\cc{\pi_X}$, since their local
components are the small theta lifts of the $\cc{\pi_{Y,v}}$
(\zcref{sub:th-lifts}), and $\pi_{X,v}$ and $\pi_{Y,v}$ correspond under the
local theta correspondence. Thus $\bar L$ is a nonzero subspace of the sum
of the $\mu(V_{\pi_X})$, $\mu\in M_X$, and there is $\mu\in M_X$ such that
$\mu(V_{\pi_X})$ is not orthogonal to $\bar L$, that is,
$(\theta(\mu(a),\Phi),\nu(b))\ne0$ for some $a$, $b$ and $\Phi$. Since
$\theta(\mu(a),\Phi)=\Theta(\mu)(\theta(a,\Phi))$, this gives
$\langle\Theta(\mu),\nu\rangle\ne0$. Hence no nonzero element of $M_Y$ is
orthogonal to the image of $\Theta$.

\emph{$\Theta(M_X^0)\subset M_Y^0$.} This follows from
\zcref{prop:th-pullback}, applied to the translates $\theta(f,\omega(y)\Phi)$
of $\theta(f,\Phi)$.

\emph{Conclusion.} Let $\nu\in M_Y^0$. Since $\Theta$ is surjective and
$M_X=\C\iota_0\oplus M_X^0$, we have $\nu=\Theta(c\,\iota_0+\mu^0)$ with
$c\in\C$ and $\mu^0\in M_X^0$. Since $\Theta(\mu^0)\in M_Y^0$, also
$c\,\Theta(\iota_0)\in M_Y^0$. But $\Theta(\iota_0)$ is the inclusion of
$V_{\pi_Y}$, which does not lie in $M_Y^0$, by
\zcref[noname]{item:th-t-global} of \zcref{lem:th-tests}. Hence $c=0$ and
$\nu=\Theta(\mu^0)$, and since $\Theta$ is an isometry,
$\langle\Theta(\iota_0),\nu\rangle=\langle\iota_0,\mu^0\rangle=0$.
Therefore $\Theta(\iota_0)$ is orthogonal to $M_Y^0$,
that is, $V_{\pi_Y}$ is contained in $\Lcusp([\alg Y])_{\psi_{R_Y}}$.
\end{proof}

\begin{corollary}[The equal-rank lift is a descent]\label{cor:th-descent}
In \zcref[noname]{item:th-f-fwd} of \zcref{prop:th-first} put
$\tau=\Pi^*\otimes\chi_d$. Then $\tau$ is a \rgl{} \ddatum{} for $G_r$
with central character $\chi_d$, and after a rational transport of the
Whittaker datum, $\Theta(\pi^*)=V_{\pi_\tau}$ (\zcref{thm:uf-ident}).
\end{corollary}

\begin{proof}
The central character of $\tau$ is $\chi_d$, since $\Pi^*$ has even
degree and trivial central character up to $\chi_d$, and no summand of
$\tau$ is $\chi_d$, since $\Pi^*$ has no trivial summand. By
\zcref{prop:th-first,prop:th-strong}, $\Theta(\pi^*)$ is strongly generic for
the datum of \zcref{sub:th-coord}, with standard transfer
$\tau\boxplus\chi_d$. After a rational transport of the Whittaker datum,
which changes the terminal coefficient $-d/8$ of that datum to that of
$\ldes$ (\zcref{lem:nt-transitive,lem:cov-transport}), the same holds for
the datum $(\alg N,\ldes)$, and \zcref[noname]{item:uf-i-uniq} of
\zcref{thm:uf-ident} gives $\Theta(\pi^*)=V_{\pi_\tau}$.
\end{proof}

\section{The local theta comparison}\label{sec:tl}

In this section we prove the local identities used in the proof of
\zcref{thm:th-transfer}. They express the local Whittaker form of a theta
lift through the local Whittaker form of the source representation,
integrated against the frame functions $F_\Phi$ and $F^\vee_{\Phi^\vee}$ of
\zcref{sub:th-coord}. \zcref{prop:th-local-fwd}, for the \liftOS{}, and
\zcref{prop:th-local-rev}, for the \liftSO{}, play the same role for the two
lifts at the finite places; \zcref{prop:th-local-arch} treats both lifts at
the archimedean places. We keep the notation of \zcref{sec:th}; in
particular $(\alg X,\alg Y)$ is the pair of the source and the target group
of the lift under consideration.

Fix a place $v$ and put $\lf=F_v$. Let $B_{X,v}$ be an invariant pairing on
$\pi_{X,v}\times\pi_{X,v}^\vee$ and $I_{X,v}$ the local Whittaker form formed with $B_{X,v}$. By \zcref{prop:th-rallis} and Howe duality, $B_{\theta,v}$ descends
to an invariant pairing on the local components of $\Theta(\pi_X)$ and
$\Theta^\vee(\pi_X^\vee)$; let $I_{\theta,v}$ be the local Whittaker form of $\alg Y$ formed with this pairing.

\subsection{Fourier inversion on a fiber}\label{sub:tl-fiber}

Let $\mathcal E$ and $D$ be
finite-dimensional vector spaces over $\lf$, with Haar measures
$d\xi$ and $du$, let $D^\vee$ be the dual space with the dual measure
$d\lambda$ with respect to $\psi$, and let $p\colon\mathcal E\to D^\vee$ be a
polynomial map. Let $\phi\in C_c^\infty(\mathcal E)$ be supported on an open
set on which $dp$ is surjective, and $\lambda_0\in D^\vee$. On the smooth
fiber $p^{-1}(\lambda_0)$ let $\mu_{\lambda_0}$ be the density defined by the
exact sequence
$0\to T_\xi p^{-1}(\lambda_0)\to T_\xi\mathcal E\xrightarrow{dp_\xi}D^\vee\to0$
from $d\xi$ and $d\lambda$.

\begin{lemma}[Fourier inversion on a fiber]\label{lem:th-fibre}
\leavevmode
\begin{enumerate}[label=\textup{(\alph*)},ref=\alph*]
\item\label{item:th-fib-na} If $\lf$ is nonarchimedean, then for every
 sufficiently large compact open subgroup $D_0$ of $D$,
 \[
  \int_{D_0}\int_{\mathcal E}\phi(\xi)\,\psi\bigl(\langle u,p(\xi)-\lambda_0\rangle\bigr)
    \,d\xi\,du=\int_{p^{-1}(\lambda_0)}\phi\,d\mu_{\lambda_0}.
 \]
\item\label{item:th-fib-arch} If $\lf$ is archimedean, then
 $u\mapsto\int_{\mathcal E}\phi(\xi)\psi(\langle u,p(\xi)\rangle)\,d\xi$ is a
 Schwartz function on $D$, whose Schwartz seminorms are bounded by
 $C^\infty$-seminorms of $\phi$ for $\phi$ supported in a fixed compact set,
 and
 \[
  \int_D\Bigl(\int_{\mathcal E}\phi(\xi)\,\psi\bigl(\langle u,p(\xi)-\lambda_0\rangle\bigr)
    \,d\xi\Bigr)du=\int_{p^{-1}(\lambda_0)}\phi\,d\mu_{\lambda_0}.
 \]
 The same holds if $p$ is a linear isomorphism and $\phi$ is a Schwartz
 function on $\mathcal E$.
\end{enumerate}
\end{lemma}

\begin{proof}
By the submersion theorem the pushforward of $\phi\,d\xi$ by $p$ is
$\phi_*(\lambda)\,d\lambda$ with $\phi_*$ smooth (locally constant if $\lf$
is nonarchimedean) and compactly supported, and
$\phi_*(\lambda_0)=\int_{p^{-1}(\lambda_0)}\phi\,d\mu_{\lambda_0}$; both
assertions are the Fourier inversion formula for $\phi_*$, which is a
Schwartz function if $p$ is a linear isomorphism.
\end{proof}

\subsection{\texorpdfstring{The lift from $\Or$ to $\Sp$ at the finite places}{The lift from O to Sp at the finite places}}\label{sub:tl-OSp}

\begin{proposition}[Local theta comparison from $\Or$ to $\Sp$, finite places]
\label{prop:th-local-fwd}
Consider the \liftOS{}, $(\alg X,\alg Y)=(H_{r,d},G_r)$, let $v$ be finite, and let $c$ be as in
\zcref[noname]{item:th-fr-const} of \zcref{lem:th-frame}. For $f_v\in
V_{\pi_{X,v}}$, $f_v^\vee\in V_{\pi_{X,v}^\vee}$ and $\Phi_v,\Phi^\vee_v$
supported in the injective frames,
\[
 I_{\theta,v}\bigl(f_v\otimes\Phi_v,f_v^\vee\otimes\Phi_v^\vee\bigr)
 =\abs{c}_v\iint_{(L_v\backslash X_v)^2}F_{\Phi_v}(x)\,F^\vee_{\Phi_v^\vee}(y)\,
   I_{X,v}\bigl(\pi_{X,v}(x)f_v,\pi_{X,v}^\vee(y)f_v^\vee\bigr)\,d\dot x\,d\dot y .
\]
\end{proposition}

\begin{proof}
\emph{Step 1: compactly supported coefficients.} Let $m\in C_c^\infty(X_v)$
and put $A_m(g)=\int_{X_v}m(h)\langle\omega(g,h)\Phi_v,\Phi^\vee_v\rangle\,dh$
for $g\in Y_v$. We show that the stable integral (\cite[Proposition~2.3]{MR3267120})
\[
 \stint_{N_{Y,v}}A_m(g)\,\psi_{N_Y}(g)^{-1}\,dg
 =\abs{c}_v\iint F_{\Phi_v}(x)F^\vee_{\Phi^\vee_v}(y)\,
   \stint_{R_{X,v}}m(y^{-1}rx)\,\psi_{R_X}(r)^{-1}\,dr\,d\dot x\,d\dot y .
\]
Write $g=m(u)n(b)$. By \zcref[noname]{item:th-s-formulas} of
\zcref{lem:th-split},
$(\omega(m(u)n(b),h)\Phi)(\xi)=\psi(\frac12\tr(b\,\widehat{\xi u}))\Phi(h^{-1}\xi u)$,
and $\widehat{\xi u}={}^tu\hat\xi u$. The integral over $b$ in a large
compact open subgroup of the symmetric matrices, against
$\psi(\frac d8b_{rr})$, is by \zcref{lem:th-fibre} (with
$p(\xi)=\frac12\widehat{\xi u}$, $\lambda_0=\frac12\hat\xi_0$, which uses the
identity $\frac12\tr(b\hat\xi_0)=-\frac d8b_{rr}$) the integral over the fiber
$\widehat{\xi u}=\hat\xi_0$, that is $\hat\xi=\hat\xi_0$, because
${}^tu^{-1}\hat\xi_0u^{-1}=\hat\xi_0$ for $u\in\alg N_r$. On the support of
$\Phi^\vee_v$ this fiber is the orbit of \zcref{lem:th-frame}, and with
$\xi=y^{-1}\xi_0$ and $r_u$ with $r_u\xi_0=\xi_0u$ we get
$\Phi(h^{-1}\xi u)=F_\Phi(r_u^{-1}yh)$. Hence the left-hand side is
\[
 \kappa_1\int_{N_{r,v}}\psi_{N_r}(u)^{-1}\int_{L_v\backslash X_v}F^\vee(y)
  \int_{X_v}m(h)F_\Phi(r_u^{-1}yh)\,dh\,d\dot y\,du .
\]
Substituting $h=y^{-1}r_ux$ and integrating over $L_v\backslash X_v$ and
$L_v$ gives $\int_{X_v}m(h)F_\Phi(r_u^{-1}yh)dh=\int_{L_v\backslash X_v}
F_\Phi(x)\int_{L_v}m(y^{-1}r_ulx)\,dl\,d\dot x$, and \zcref{lem:th-frame}
turns the integrals over $u$ and $l$ into $\kappa_2^{-1}$ times the integral
over $R_{X,v}$ against $\psi_{R_X}^{-1}$. All integrals are over compact sets
or converge absolutely: $m$ and the frame evaluations have compact
support, and the integrals over $\alg N_r$ and over the symmetric matrices
are taken over compact open subgroups, which can be chosen large and
stable under the bounded unipotent parameters. Enlarging them does not change the result, which
gives the stable integrals.

\emph{Step 2: matrix coefficients.} For $h\in X_v$ put
$J(h)=\stint_{N_{Y,v}}\langle\omega(g,h)\Phi_v,\Phi^\vee_v\rangle\psi_{N_Y}(g)^{-1}dg$;
by \cite[Proposition~2.11]{MR3267120} there is one compact open subgroup of
$N_{Y,v}$ that computes the stable integral for all $h\in X_v$, since the
actions of $X_v$ and $Y_v$ commute, so that the functions
$g\mapsto\langle\omega(g,h)\Phi_v,\Phi_v^\vee\rangle$, $h\in X_v$, are all
bi-invariant under a compact open subgroup of $Y_v$ that fixes $\Phi_v$ and
$\Phi^\vee_v$. Let $K$ be a compact
open subgroup of $X_v$ fixing $\Phi_v$, $\Phi^\vee_v$, $f_v$ and $f_v^\vee$,
and $\mathcal C$ a compact set of representatives of the supports of $F_\Phi$
and $F^\vee$ modulo $L_v$. Applying Step~1 to the characteristic function of
a double coset $KhK$ disjoint from $K\mathcal C^{-1}R_0\mathcal CK$, where
$R_0$ is a compact open subgroup of $R_{X,v}$ that computes the stable
integrals on the right, shows that $J$ vanishes there; thus $J$ has
compact support. Now let $m(h)=B_{X,v}(\pi_{X,v}(h)f_v,f_v^\vee)$.
For the flat Siegel--Weil section at $s$ through $\omega(g,\cdot)\Phi_v
\otimes\Phi^\vee_v$, the local doubling integral is
$Z_g(s)=\int_{X_v}m(h)\mathcal H(h)^{s-1/2}\langle\omega(g,h)\Phi_v,
\Phi^\vee_v\rangle\,dh$, with $\mathcal H$ independent of $g$
\cite[\S\S11.3, 11.6]{MR3279536}. For $\operatorname{Re}s$ large,
$\int_{U}Z_g(s)\psi_{N_Y}(g)^{-1}dg=\int_{X_v}m(h)\mathcal H(h)^{s-1/2}J(h)\,dh$
for all large compact open $U$, and the right-hand side is a Laurent
polynomial in $q_v^{-s}$ because $J$ has compact support. The $Z_g(s)$ are
regular at $s=\frac12$ (\zcref{prop:th-rallis}), with value
$B_{\theta,v}(f_v\otimes\omega(g,1)\Phi_v,f^\vee_v\otimes\Phi^\vee_v)$.
Specializing at $s=\frac12$ gives $I_{\theta,v}=\int_{X_v}m(h)J(h)\,dh$, and
applying Step~1 to $m\ind_{K\mathcal DK}$, with $\mathcal D$ the support of
$J$ enlarged as above, gives the assertion, since
$\stint_{R_{X,v}}m(y^{-1}rx)\psi_{R_X}(r)^{-1}dr=
I_{X,v}(\pi_{X,v}(x)f_v,\pi_{X,v}^\vee(y)f_v^\vee)$ by
\zcref{def:wc-local-form}.
\end{proof}

\subsection{\texorpdfstring{The lift from $\Sp$ to $\Or$ at the finite places}{The lift from Sp to O at the finite places}}\label{sub:tl-SpO}

\begin{proposition}[Local theta comparison from $\Sp$ to $\Or$, finite places]
\label{prop:th-local-rev}
Consider the \liftSO{}, $(\alg X,\alg Y)=(G_\rk,H_{\rk+1,d})$, with the
group $\alg L=N(W^+)$, the mixed model $\mathcal M$ and the frame functions
$F_\Phi$ and $F^\vee_{\Phi^\vee}$ of \zcref{sub:th-coord}. There is an
element $c'\in\sqF$, not
depending on the place, with the following property. Let $v$ be a finite
place. Let
$f_v\in V_{\pi_{X,v}}$ and $f_v^\vee\in V_{\pi_{X,v}^\vee}$, and let
$\Phi_v$ and $\Phi^\vee_v$ be Schwartz functions on $\Hom(W^+,V_v)$ that
satisfy the support condition of \zcref{sub:th-tests}: the functions
$\mathcal M\Phi_v$ and $\mathcal M^\vee\Phi^\vee_v$ on the mixed space,
whose elements are the pairs $(X,\zeta)$ with $X\in\Hom(V^+,W_v)$, vanish
for $X$ outside a compact set of injective maps. Then
\[
 I_{\theta,v}\bigl(f_v\otimes\Phi_v,f_v^\vee\otimes\Phi_v^\vee\bigr)
 =\abs{c'}_v\iint_{(L_v\backslash X_v)^2}F_{\Phi_v}(x)\,F^\vee_{\Phi_v^\vee}(z)\,
   I_{X,v}\bigl(\pi_{X,v}(x)f_v,\pi_{X,v}^\vee(z)f_v^\vee\bigr)\,d\dot x\,d\dot z ,
\]
where $I_{\theta,v}$ and $I_{X,v}$ are the local Whittaker forms of $Y_v$
and of $X_v$ fixed at the beginning of this section.
\end{proposition}

\begin{proof}
We drop the index $v$. As in the proof of \zcref{prop:th-local-fwd}, by
its Step~2 it suffices to show, for $m\in C_c^\infty(X_v)$ and
$A_m(y)=\int_{X_v}m(x)\langle\omega(x,y)\Phi,\Phi^\vee\rangle\,dx$ ($y\in Y_v$),
that
\[
 \stint_{N_{Y,v}}A_m(y)\,\psi_{N_Y}(y)^{-1}\,dy
 =\abs{c'}_v\iint F_\Phi(x)F^\vee_{\Phi^\vee}(z)\,
   \stint_{N_{X,v}}m(z^{-1}nx)\,\psi_{N_X}(n)^{-1}\,dn\,d\dot x\,d\dot z ,
\]
together with the same identity for the coset $N_{Y,v}\rs$; here
$\alg R_X=\alg N_X$, and, by \eqref{eq:wc-R-measure}, a stable integral over
$R_{Y,v}$ is half the sum of the stable integrals over $N_{Y,v}$ and over
$N_{Y,v}\rs$. The
identity for $N_{Y,v}\rs$ follows from that for $N_{Y,v}$ applied to
$\omega(1,\rs)\Phi$, because $\rs$ normalizes $\alg N_Y$, fixes $\psi_{N_Y}$ and
$\zeta_0$, and commutes with $\omega(x,1)$, so that $F_{\omega(1,\rs)\Phi}=F_\Phi$
by \zcref[noname]{item:th-m-levi} of \zcref{lem:th-mixed}.

By \zcref[noname]{item:th-m-iso} of \zcref{lem:th-mixed},
$\langle\omega(x,y)\Phi,\Phi^\vee\rangle=\iint(\mathcal M\omega(x,y)\Phi)(X,\zeta)\,
(\mathcal M^\vee\Phi^\vee)(X,\zeta)\,dX\,d\zeta$. Write
$y=u(0,D'')\,m(u)\,u(c,D_c)$, with $D''$ alternating, $u\in N_\rk$,
$c\in\Hom(V_0,V^+)$, and a fixed algebraic section $c\mapsto D_c$; then
$dy=\kappa'\,dD''\,du\,dc$, and $\psi_{N_Y}(y)=\psi_{N_\rk}(u)\psi([c(v_0/2)]_{f_\rk})$.
Put $y'=m(u)u(c,D_c)$.

\emph{The center.} By \zcref[noname]{item:th-m-unip} of \zcref{lem:th-mixed},
\[
 (\mathcal M\omega(x,y)\Phi)(X,\zeta)=\psi(-\langle D'',\omega_X\rangle)
 (\mathcal M\omega(x,y')\Phi)(X,\zeta).
\]
By \zcref{lem:th-fibre}, the integral over
$D''$ in a large compact open subgroup restricts the integral over
$(X,\zeta)$ to the fiber $\omega_X=0$, with its density. On the support of
$\mathcal M^\vee\Phi^\vee$ the $X$ in this fiber are injective with
Lagrangian image, so that by Witt's theorem they form the single orbit
$\{z^{-1}X_0:z\in X_v\}\cong L_v\backslash X_v$; the map $X\mapsto\omega_X$ is
submersive there, because its differential
$\dot X\mapsto\bigl((v,v')\mapsto\sform{\dot Xv}{Xv'}+\sform{Xv}{\dot Xv'}\bigr)$ is
onto the alternating forms when $X$ is injective. As in
\zcref[noname]{item:th-fr-const} of \zcref{lem:th-frame}, the density on the
fiber is $\kappa_1\,d\dot z\,d\zeta$.

\emph{Transport to the base frame.} For every $\Psi$,
\zcref[noname]{item:th-m-sp} of \zcref{lem:th-mixed} gives
$(\mathcal M\Psi)(z^{-1}X_0,\cdot)=\omega_0(z)^{-1}\bigl((\mathcal M\omega(z,1)\Psi)(X_0,\cdot)\bigr)$,
and similarly for $\mathcal M^\vee$, while $\omega_0(z)$ and $\omega_0^\vee(z)$
preserve the pairing $\int F_1F_2\,d\zeta$. Since $\omega(z,1)$ commutes with
$\omega(1,y')$, the integral over $\zeta$ at $X=z^{-1}X_0$ is
$\int(\mathcal M\omega(zx,y')\Phi)(X_0,\zeta)\,
(\mathcal M^\vee\omega^\vee(z,1)\Phi^\vee)(X_0,\zeta)\,d\zeta$.

\emph{The Levi and the middle block.} Let $\Psi=\omega(zx,1)\Phi$. By
\zcref[noname]{item:th-m-levi} of \zcref{lem:th-mixed},
\[
 (\mathcal M\omega(1,y')\Psi)(X_0,\zeta)=(\mathcal M\omega(1,u(c,D_c))\Psi)(X_0\circ u,\zeta),
\]
and $X_0\circ u=m(u)X_0$, where $m(u)\in G_\rk$ acts on $W^+$ with the matrix
$u$ in the basis $(e^W_i)$. Since $(X_0\circ u)_-=0$,
\zcref[noname]{item:th-m-unip} gives the factor
$\psi(-\tr(X_0\circ u\circ c\circ\zeta))$. After the change of variables
$c\mapsto u^{-1}c$, which preserves $dc$ and $[c(v_0/2)]_{f_\rk}$, the integral
over $c$ in a large compact open subgroup against
$\psi([c(v_0/2)]_{f_\rk})^{-1}$ is, by \zcref{lem:th-fibre} for the linear map
$\zeta\mapsto(c\mapsto-\tr(X_0\circ c\circ\zeta))$, a constant $\kappa''$ times
the evaluation at the unique $\zeta$ with $\tr(X_0\circ c\circ\zeta)=
-[c(v_0/2)]_{f_\rk}$ for all $c$. Since $\tr(X_0\circ c\circ\zeta)=
\sum_j[c\zeta(e^W_j)]_{f_j}$, this is $\zeta_0$. Finally,
\zcref[noname]{item:th-m-sp} of \zcref{lem:th-mixed} for $g=m(u)^{-1}$ and
\zcref[noname]{item:th-s-formulas} of \zcref{lem:th-split} for $V_0$ give
$(\mathcal M\Psi)(m(u)X_0,\zeta_0)=(\mathcal M\omega(m(u)^{-1},1)\Psi)(X_0,\zeta_0\circ u)
=F_\Phi(m(u)^{-1}zx)$, since $\zeta_0\circ u=\zeta_0$ for $u$ upper
unitriangular. Altogether the left-hand side is $\kappa'\kappa_1\kappa''$ times
\[
 \int_{N_\rk}\psi_{N_\rk}(u)^{-1}\int_{L_v\backslash X_v}F^\vee_{\Phi^\vee}(z)
   \int_{X_v}m(x)\,F_\Phi(m(u)^{-1}zx)\,dx\,d\dot z\,du .
\]

\emph{The source.} Substituting $x=z^{-1}m(u)x'$ and integrating over
$L_v\backslash X_v$ and $L_v$, with $F_\Phi(lx')=\psi_{N_X}(l)^{-1}F_\Phi(x')$,
gives $\int_{L_v\backslash X_v}F_\Phi(x')\int_{L_v}m(z^{-1}m(u)lx')
\psi_{N_X}(l)^{-1}\,dl\,d\dot x'$, and the integrals over $N_\rk$ and $L_v$
combine into the integral over $N_{X,v}=m(N_\rk)L_v$ against $\psi_{N_X}^{-1}$,
with $dn=\kappa'''\,du\,dl$. Each of the constants is the absolute value at
$v$ of a ratio of $F$-rational invariant differential forms: for
$\kappa_1$ by the argument of \zcref[noname]{item:th-fr-const} of
\zcref{lem:th-frame}, and for the others because they are Jacobians of
$F$-linear maps between the coordinate spaces, or come from the duality
of measures in \zcref[noname]{item:th-m-iso} of \zcref{lem:th-mixed}.
Hence $\kappa'\kappa_1\kappa''/\kappa'''=\abs{c'}_v$ with $c'\in\sqF$. The
justification of the interchanges and of the passage to stable integrals
is as in Step~1 of the proof of \zcref{prop:th-local-fwd}.
\end{proof}

\subsection{The archimedean places}\label{sub:tl-arch}

In this subsection $v$ is
archimedean, $\lf=F_v$, $d_\lf=[\lf:\R]$, and $\abs{\cdot}$ is the ordinary absolute
value on $\lf$, so that $\abs{\cdot}_\lf=\abs{\cdot}^{d_\lf}$. For a connected reductive
group $\alg H$ over $\lf$ we write $H=\alg H(\lf)$ and use the Harish-Chandra
function $\Xi_H$, a log-norm $\sigma_H$, the Harish-Chandra Schwartz space
$\mathcal C(H)$ and the weak Harish-Chandra Schwartz space
$\mathcal C^w(H)=\bigcup_{d>0}\mathcal C^w_d(H)$ of \cite[\S1.5]{MR4146145}:
$\mathcal C^w_d(H)$ is the Fr\'echet space of smooth functions $f$ on $H$
with $\abs{R(u)L(u')f}\ll\Xi_H\sigma_H^d$ for all $u,u'$ in the enveloping
algebra, and $\mathcal C^w(H)$ carries the inductive limit topology. For
$\alg H=\bOr(V)$ we put $H^\circ=\SO(V)$, and a function $f$ on $H$ lies in
$\mathcal C^w(H)$ if $f$ and $R(\rs)f$ restrict to elements of
$\mathcal C^w(H^\circ)$, where $\rs$ is a reflection in the group $R$ of the
Whittaker datum (\zcref{sub:nt-whittaker}). We use the following facts, for $\alg H=\bSp(W)$ or $\bSO(V)$, a
maximal compact subgroup $K_H$, a compatible maximal split torus $A_H$ with
the positive chamber $A_H^+$ defined by the Borel subgroup of the datum, and
the half-sum $\rho_H$ of the positive restricted roots, counted with
multiplicity, so that $H=K_HA_H^+K_H$.
\begin{enumerate}[label=\textup{(H\arabic*)},ref=H\arabic*]
\item\label{item:th-H-xi} $e^{-\rho_H(\log a)}\ll\Xi_H(a)\ll
 e^{-\rho_H(\log a)}(1+\|\log a\|)^{d_0}$ for $a\in A_H^+$ and some $d_0$
 \cite[Proposition~1.5.1(i)]{MR4146145} (applied to $a^{-1}$, since
 $\Xi_H(g^{-1})=\Xi_H(g)$), and $\sigma_H(kak')\asymp1+\|\log a\|$.
\item\label{item:th-H-meas} $\int_Hf(h)\,dh=\int_{K_H}\int_{A_H^+}\int_{K_H}
 f(kak')D_H(a)\,dk\,da\,dk'$ with $0\le D_H(a)\ll e^{2\rho_H(\log a)}$
 \cite[Proposition~5.28 and (7.47)]{MR855239} (applied to the identity
 component; $K_H$ meets every component).
\item\label{item:th-H-cut} There are $h_t\in C_c^\infty(H)$, $t>0$, with
 $0\le h_t\le1$ and a constant $c_0$ such that $h_t=1$ on
 $\{\sigma_H<t-c_0\}$ and every derivative $R(u)L(u')h_t$ is bounded
 independently of $t$ \cite[proof of Proposition~12.16(a), (12.45) and
 (12.46)]{MR855239}.
\end{enumerate}

\begin{lemma}[Regularized Whittaker integrals]\label{lem:th-reg}
Let $\alg H=\bSp(W)$ or $\bSO(V)$ over $\lf$, with the Whittaker datum
$(\alg N,\psi_N)$.
\begin{enumerate}[label=\textup{(\alph*)},ref=\alph*]
\item\label{item:th-reg-ext} For $f\in\mathcal C(H)$ the integral
 $\int_Nf(u)\psi_N(u)^{-1}du$ converges absolutely. The linear form so
 defined extends uniquely to a continuous linear form $\mathcal P_H$ on
 $\mathcal C^w(H)$, and
 $\mathcal P_H\bigl(f(u^{-1}\cdot\,u')\bigr)=\psi_N(u)^{-1}\psi_N(u')\mathcal P_H(f)$
 for $u,u'\in N$.
\item\label{item:th-reg-abs} If $f\in\mathcal C^w(H)$ and the restriction
 of $f$ to $N$ is integrable, then $\mathcal P_H(f)=\int_Nf\psi_N^{-1}$.
\item\label{item:th-reg-coeff} Let $\sigma$ be an irreducible tempered
 representation of $H$, with an invariant pairing $\langle\cdot,\cdot\rangle$
 on $\sigma^\infty\times(\sigma^\vee)^\infty$. For $e\in\sigma^\infty$ and
 $e^\vee\in(\sigma^\vee)^\infty$ the coefficient
 $c_{e,e^\vee}(h)=\langle\sigma(h)e,e^\vee\rangle$ lies in $\mathcal C^w(H)$,
 the map $(e,e^\vee)\mapsto c_{e,e^\vee}$ is continuous, and
 $\mathcal P_H(c_{e,e^\vee})=(e,e^\vee)^{\psi_N}_\sigma$, the form of
 \cite[\S2.5]{MR3267120} formed with $\langle\cdot,\cdot\rangle$, if
 $\sigma$ is $\psi_N$-generic, and $\mathcal P_H(c_{e,e^\vee})=0$
 otherwise.
\end{enumerate}
For $\alg G=\bSp(W)$ we write $\mathcal P_G$ for the form of
\zcref[noname]{item:th-reg-ext}, and for $\alg G=\bOr(V)$, with the reflection $\rs\in R$, put $\mathcal P_G(f)=\frac12\bigl(\mathcal
P_{G^\circ}(\restr{f}{G^\circ})+\mathcal P_{G^\circ}(\restr{(R(\rs)f)}{G^\circ})\bigr)$
for $f\in\mathcal C^w(G)$. Then $\mathcal P_G(f)=\int_Rf\psi_R^{-1}$, with the
probability measure on $R/N$, if $f$ is integrable on $R$, and
$\mathcal P_G(c_{e,e^\vee})=I_\pi(e,e^\vee)$ for every irreducible tempered
representation $\pi$ of $G$, the coefficient and the local Whittaker form
(\zcref{def:wc-local-form}) being formed with the same invariant pairing.
\end{lemma}

\begin{proof}
\zcref[noname]{item:th-reg-ext} The absolute convergence and the
continuity on $\mathcal C(H)$ follow from
\cite[Proposition~1.5.1(iv)]{MR4146145}, and the extension is
\cite[\S2.14]{MR4270666} (by the argument of
\cite[Proposition~7.1.1]{MR4146145}); it is unique because $C_c^\infty(H)$ is
dense in $\mathcal C^w(H)$ \cite[(1.5.1)]{MR4146145}, and the equivariance
extends by continuity.

\zcref[noname]{item:th-reg-abs} With $h_t$ as in \zcref[noname]{item:th-H-cut}, the
Leibniz rule gives $h_tf\to f$ in $\mathcal C^w_{d+1}(H)$ for
$f\in\mathcal C^w_d(H)$, and $\int_Nh_tf\psi_N^{-1}\to\int_Nf\psi_N^{-1}$ by
dominated convergence.

\zcref[noname]{item:th-reg-coeff} The first two assertions follow from the
bound \cite[(2.2.6)]{MR4146145} on the coefficients of tempered
representations. Write $\sigma$ as a direct summand of $I=\Ind_P^H\tau$, with
$\tau$ square integrable modulo the center, as in \cite[\S2.5]{MR3267120}, and
let $J_I$ be the form of \cite[(2.6)]{MR3267120} on $I^\infty\times
(I^\vee)^\infty$, whose restriction to $\sigma\times\sigma^\vee$ is
$(\cdot,\cdot)^{\psi_N}_\sigma$ (extended by zero if $\sigma$ is not
$\psi_N$-generic). The form $B(\phi,\phi^\vee)=\mathcal
P_H(c^I_{\phi,\phi^\vee})$ is continuous and transforms under $N\times N$ by
$\psi_N\otimes\psi_N^{-1}$ (\zcref[noname]{item:th-reg-ext}; cf.\
\cite[\S2.14]{MR4270666}). The continuous $(N,\psi_N)$-equivariant linear
forms on $I^\infty$ form a space of dimension at most one, spanned by the
composition of the Jacquet integral with a Whittaker functional of $\tau$
\cite[Corollary~8.3 and Theorem~9.2]{MR1767896}, \cite[\S2.5]{MR3267120}, and
similarly for $I^\vee$. Hence $B$ and $J_I$ are proportional. If $\tau$ has
no nonzero Whittaker functional, these spaces are zero, and $B=J_I=0$.
Suppose that $\tau$ has one. For sections
supported in the big cell, the computation in the proof of
\cite[Proposition~2.8]{MR3267120} shows that $c^I_{\phi,\phi^\vee}$ is
integrable on $N$, with integral $J_I(\phi,\phi^\vee)$ (the integral over
$N\cap M$ converges absolutely because the $K_M$-finite coefficients of
$\tau$, restricted to the derived group of $M$, lie in the Harish-Chandra
Schwartz space \cite[\S XII.4]{MR855239}), and $J_I(\phi,\phi^\vee)\ne0$ for
suitable such sections. By \zcref[noname]{item:th-reg-abs}, $B=J_I$.

For $\alg G=\bOr(V)$, the formula for integrable $f$ follows from
\zcref[noname]{item:th-reg-abs} applied to $f$ and $R(\rs)f$, and the
identity $\mathcal P_G(c_{e,e^\vee})=I_\pi(e,e^\vee)$ from
\zcref[noname]{item:th-reg-coeff} applied to the summands of the restriction
of $\pi$ to $G^\circ$, by \eqref{eq:wc-local-conn} and \eqref{eq:wc-local-o}.
For $\alg G=\bSp(W)$ the last assertion is \zcref[noname]{item:th-reg-coeff}
together with \zcref[noname]{item:wc-lf-conn} of \zcref{def:wc-local-form}.
\end{proof}

\paragraph{Coefficients of the oscillator.} Let $(\alg X,\alg Y)$ be the pair of
one of the two lifts, with $W$ and $V$ as above, $\dim W=2\rk_W$ and $\dim V=2r_V$. Choose a
symplectic basis $e^W_{\pm i}$ of $W$ and a basis $f_{\pm j}$ ($j\le r'$) of a
maximal split subspace of $V$, with $\bil{f_i}{f_{-j}}=\delta_{ij}$, so that
$V=\bigoplus_{j\le r'}(\lf f_j\oplus \lf f_{-j})\oplus V_{\mathrm{an}}$ with
$V_{\mathrm{an}}$ anisotropic of dimension $0$ or $2$. Let $t_a\in\Sp(W)$ act by
$e^{a_i}$ on $e^W_i$ and $e^{-a_i}$ on $e^W_{-i}$, with
$a_1\ge\dots\ge a_{\rk_W}\ge0$, and let $s_b\in\Or(V)$ act by $e^{b_j}$ on $f_j$,
by $e^{-b_j}$ on $f_{-j}$ and trivially on $V_{\mathrm{an}}$, with
$b_1\ge\dots\ge b_{r'}\ge0$; if $r'=r_V-1$ put $b_{r_V}=0$. These elements
form the chambers $A^+$ of compatible Cartan decompositions of $\Sp(W)$ and
$\Or(V)$, with maximal compact subgroups $K_W$ and $K_V$ (for $\Or(V)$ the
Weyl group of $K_V$ contains all sign changes). Put
\[
 E(a,b)=\sum_{i=1}^{\rk_W}\sum_{j=1}^{r_V}\max(a_i,b_j).
\]
For $\Sp(W)$, $\rho(\log t_a)=d_\lf\sum_i(\rk_W+1-i)a_i$, and for $\Or(V)$,
$\rho(\log s_b)=d_\lf\sum_{j\le r_V}(r_V-j)b_j$ (the restricted root systems are
of type $C_{\rk_W}$, and of type $D_{r_V}$, respectively $B_{r_V-1}$ with
short roots of multiplicity $\dim V_{\mathrm{an}}=2$, all multiplicities being
multiplied by $d_\lf$).

\begin{lemma}[Coefficients of the oscillator]\label{lem:th-osc}
\leavevmode
\begin{enumerate}[label=\textup{(\alph*)},ref=\alph*]
\item\label{item:th-osc-bound} There is a continuous seminorm $\nu$ on
 $\Sch=\Sch(\Hom(W^+,V))$ such that
 \[
  \abs[\big]{\langle\omega(k_1t_ak_2,k'_1s_bk'_2)\Phi,\Phi^\vee\rangle}
  \le\nu(\Phi)\,\nu(\Phi^\vee)\,e^{-d_\lf E(a,b)}
 \]
 for all $k_1,k_2\in K_W$, $k'_1,k'_2\in K_V$, $a$, $b$ as above and
 $\Phi,\Phi^\vee\in\Sch$.
\item\label{item:th-osc-cont} Let $m\in\mathcal C^w(X)$ and
 $\Phi,\Phi^\vee\in\Sch$. The integral
 $A_m(y)=\int_Xm(x)\langle\omega(x,y)\Phi,\Phi^\vee\rangle\,dx$ converges
 absolutely for $y\in Y$, $A_m\in\mathcal C^w(Y)$, and $m\mapsto A_m$ is a
 continuous map $\mathcal C^w(X)\to\mathcal C^w(Y)$.
\end{enumerate}
\end{lemma}

\begin{proof}
\zcref[noname]{item:th-osc-bound} The topology of $\Sch$ is defined by the
seminorms $\Phi\mapsto\|\sigma_\psi(Z)\Phi\|_{L^2}$, $Z$ in the enveloping
algebra of the Lie algebra of $\Heis(\mathbb W)$, since $\Sch$ is the space of
smooth vectors of the Schr\"odinger representation \cite[p.~827]{MR578375}. By
\eqref{eq:mp-heis-weil} and the unitarity of $\omega$,
$\|\sigma_\psi(Z)\omega(g)\Phi\|_{L^2}=\|\sigma_\psi(g^{-1}\cdot Z)\Phi\|_{L^2}$, and
$g^{-1}\cdot Z$ stays in a bounded subset of a finite-dimensional space when
$g$ stays in a compact set. Hence every continuous seminorm of $\Sch$ is
bounded on $\omega(K_W\times K_V)\Phi$ by another continuous seminorm of
$\Phi$, and it suffices to treat $k_1=k_2=k_1'=k_2'=1$. In the coordinates
$\xi_{l,i}$ of $\xi\in\Hom(W^+,V)$ with respect to the bases $(e^W_i)$ and
$(f_{\pm j},\text{a basis of }V_{\mathrm{an}})$, \zcref[noname]{item:th-s-formulas}
of \zcref{lem:th-split} gives
$\abs{(\omega(t_a,s_b)\Phi)(\xi)}=\prod_ie^{d_\lf a_ir_V}\abs{\Phi(\lambda\cdot\xi)}$, where
$(\lambda\cdot\xi)_{l,i}=\lambda_{l,i}\xi_{l,i}$ with $\lambda_{l,i}=e^{a_i\mp b_j}$
for the coordinate of $f_{\pm j}$ and $\lambda_{l,i}=e^{a_i}$ for the
coordinates in $V_{\mathrm{an}}$. Bounding
$\abs{\Phi(\eta)}\le\nu(\Phi)\prod_{l,i}(1+\abs{\eta_{l,i}})^{-M}$ with $M>d_\lf$, and
similarly $\Phi^\vee$, the integral factors, and
$\int_\lf(1+\lambda\abs{x})^{-M}(1+\abs{x})^{-M}dx\ll\min(1,\lambda^{-d_\lf})$. For given $i$
and $j$ the factors of $f_j$ and $f_{-j}$ give
$e^{d_\lf a_i}\min(1,e^{-d_\lf(a_i-b_j)})\min(1,e^{-d_\lf(a_i+b_j)})=e^{-d_\lf\max(a_i,b_j)}$,
and if $V_{\mathrm{an}}\ne0$ its two coordinates give
$e^{d_\lf a_i}\min(1,e^{-d_\lf a_i})^2=e^{-d_\lf a_i}=e^{-d_\lf\max(a_i,b_{r_V})}$.

\zcref[noname]{item:th-osc-cont} Let $m\in\mathcal C^w_d(X)$. We use the
Cartan coordinates $a$ on $X$ and $b$ on $Y$ when $\alg X=\bSp(W)$, and
exchange the roles of the letters $a$ and $b$ in $E(a,b)$ when
$\alg X=\bOr(V)$. Let $\alpha_1\ge\alpha_2\ge\dots\ge0$ be the coordinates of the
source and $\beta_1\ge\dots\ge0$ those of the target (with the appended $0$ in
the nonsplit orthogonal case), and put
$q(t)=\#\{i:\alpha_i>t\}-\#\{j:\beta_j>t\}$. A direct count, writing
$\max(\alpha,\beta)=\int_0^\infty\mathbf 1[\alpha>t\text{ or }\beta>t]\,dt$ and
similarly for the coefficients of $\rho$, gives in both cases
\[
 d_\lf E-\rho_X(\alpha)-\rho_Y(\beta)=d_\lf\int_0^\infty\frac{q(t)(q(t)+1)}2\,dt .
\]
The integrand is nonnegative, and for $t>\beta_1$ the integrand is at least
$\#\{i:\alpha_i>t\}$, so that the right-hand side is at least
$d_\lf\sum_i(\alpha_i-\beta_1)_+$. By \zcref{item:th-H-xi,item:th-H-meas} and
\zcref[noname]{item:th-osc-bound}, for $y$ with Cartan coordinates $\beta$,
\[
 \int_X\abs{m(x)\langle\omega(x,y)\Phi,\Phi^\vee\rangle}\,dx
 \ll p(m)\,\nu(\Phi)\nu(\Phi^\vee)\,e^{-\rho_Y(\beta)}\int_{\alpha\ge0}
   (1+\|\alpha\|)^{d+d_0}e^{-d_\lf\sum_i(\alpha_i-\beta_1)_+}\,d\alpha ,
\]
where $p(m)=\sup\abs{m}\Xi_X^{-1}\sigma_X^{-d}$, and the last integral is
$\ll(1+\beta_1)^{d+d_0+\rk_X}$, $\rk_X$ being the number of source coordinates.
By \zcref{item:th-H-xi} the right-hand side is $\ll p(m)\nu(\Phi)\nu(\Phi^\vee)
\Xi_Y(y)\sigma_Y(y)^{d'}$ with $d'$ depending only on $d$. The derivatives of
$A_m$ are the functions $A_m$ formed with $\omega(Z)\Phi$ and $\omega^\vee(Z')
\Phi^\vee$ for $Z,Z'$ in the enveloping algebra of $\Lie Y$, which act on
$\Sch$ by continuous operators (polynomial differential operators). Hence
$A_m\in\mathcal C^w_{d'}(Y)$, with continuous dependence on $m$.
\end{proof}

\paragraph{Decay on the unipotent radicals.} At the archimedean places we
impose the following support conditions. For the \liftOS{}, $\Phi_v$ and
$\Phi_v^\vee$ have compact support in the open set of injective
$\xi\in\Hom(W^+,V)$. For the \liftSO{}, $\mathcal M\Phi_v$ and
$\mathcal M^\vee\Phi_v^\vee$ vanish for $X$ outside a compact set of injective
$X\in\Hom(V^+,W)$.

\begin{lemma}[Decay for compactly supported coefficients]\label{lem:th-decay}
Let $m\in C_c^\infty(X_v)$, and let $\Phi_v,\Phi^\vee_v$ satisfy the support
conditions. Then $A_m$ is integrable on $R_{Y,v}$. More precisely, there
are a compact set $\Omega\subset N_\rk$, respectively $N_r$, and for every
$M$ a constant $C_M$ such that, for the \liftOS{},
$\abs{A_m(m(u)n(b))}\le C_M\mathbf 1_\Omega(u)(1+\|b\|)^{-M}$, and for the
\liftSO{}, $\abs{A_m(u(0,D'')m(u)u(c,D_c))}\le C_M\mathbf 1_\Omega(u)
(1+\|D''\|)^{-M}(1+\|c\|)^{-M}$, in the coordinates of the proofs of
\zcref{prop:th-local-fwd,prop:th-local-rev}. For the \liftSO{} the same
bound holds for $y\mapsto A_m(y\rs)$, where $\rs$ is a reflection in
$R_{Y,v}$.
\end{lemma}

\begin{proof}
For the \liftOS{}, by \zcref[noname]{item:th-s-formulas} of
\zcref{lem:th-split},
\[
 A_m(m(u)n(b))=\int_{\Hom(W^+,V)}\psi\bigl(\tfrac12\tr(b\,\widehat{\xi u})\bigr)
   \phi_u(\xi)\,d\xi,\qquad
 \phi_u(\xi)=\Phi^\vee(\xi)\int_Xm(h)\,\Phi(h^{-1}\xi u)\,dh .
\]
The function $\phi_u$ is smooth, supported in the compact set
$\operatorname{supp}\Phi^\vee$ of injective frames, and vanishes unless $\xi u$
lies in the compact set $(\operatorname{supp}m)\cdot\operatorname{supp}\Phi$;
since $\xi$ is injective this confines $u$ to a compact set $\Omega$, and the
seminorms of $\phi_u$ are bounded for $u\in\Omega$. The map
$\xi\mapsto\frac12\widehat{\xi u}$ is submersive on injective frames
(\zcref{lem:th-frame}), so \zcref[noname]{item:th-fib-arch} of
\zcref{lem:th-fibre} gives the decay in $b$.

For the \liftSO{}, \zcref[noname]{item:th-m-levi,item:th-m-unip} of
\zcref{lem:th-mixed} give, with $\Psi_x=\omega(x,1)\Phi$, $X'=X\circ u$ and
$D'=-D_c-cc^*$,
\[
 (\mathcal M\omega(x,y)\Phi)(X,\zeta)=\psi\bigl(-\langle D'',\omega_X\rangle
   -\tr\bigl(X'_+\circ(c\circ\zeta-D'\circ\xi^{X'}_-)\bigr)\bigr)\,
   (\mathcal M\Psi_x)\bigl(X',\zeta+c^*\circ\xi^{X'}_-\bigr).
\]
By \zcref[noname]{item:th-m-sp} of \zcref{lem:th-mixed}, for $x$ in the support
of $m$ the functions $\mathcal M\Psi_x$ vanish for $X'$ outside a fixed
compact set of injective maps, with bounded seminorms. Hence $u$ lies in a
compact set $\Omega$. For $X$ in a compact set of injective maps, the integral
over $\zeta$ of the product with $(\mathcal M^\vee\Phi^\vee)(X,\zeta)$ is of the
form $\int p_1(\zeta+s)p_2(\zeta)\psi(\langle\eta,\zeta\rangle)\,d\zeta$, with
Schwartz functions $p_1,p_2$, $s=c^*\circ\xi^{X'}_-$ and $\eta$ given by $X'_+\circ c$; this integral is $\ll(1+\|s\|+\|\eta\|)^{-M}$ for every $M$. The linear map
$c\mapsto(c^*\circ\xi^{X'}_-,X'_+\circ c)$ is injective when $X'$ is injective:
$c^*\circ\xi^{X'}_-=0$ means $X'_-\circ c=0$, since
$\bil{\xi^{X'}_-(w)}{cz}=\sform w{X'_-cz}$, and $X'_+\circ c=X'_-\circ c=0$ means
$X'\circ c=0$, that is $c=0$. By compactness
$\|s\|+\|\eta\|\gg\|c\|$, and the same holds for the derivatives in $X$, which
only introduce polynomial factors in $c$. The integral over $X$ against
$\psi(-\langle D'',\omega_X\rangle)$ is then the Fourier transform of the
pushforward under $X\mapsto\omega_X$, which is submersive on the injective
$X$ (proof of \zcref{prop:th-local-rev}), and \zcref[noname]{item:th-fib-arch}
of \zcref{lem:th-fibre} gives the decay in $D''$, with constants
$\ll(1+\|c\|)^{-M}$. For the coset of $\rs$ replace $\Phi$ by $\omega(1,\rs)\Phi$.
\end{proof}

\begin{proposition}[Local theta comparison, archimedean places]
\label{prop:th-local-arch}
Consider either lift, and let $v$ be archimedean, and suppose that $\pi_{X,v}$ and the local component
$\pi_{Y,v}$ of $\pi_Y$ are tempered. Then the identities of
\zcref{prop:th-local-fwd,prop:th-local-rev} hold at $v$, with the constants
$\abs{c}_v$ and $\abs{c'}_v$, for $\Phi_v$ and $\Phi_v^\vee$ that satisfy the support
conditions.
\end{proposition}

\begin{proof}
For $m\in\mathcal C^w(X_v)$ put $\mathcal L(m)=\mathcal P_Y(A_m)$, which is
continuous in $m$ by \zcref{lem:th-osc,lem:th-reg}, and
\[
 \mathcal R(m)=C_v\iint_{(L_v\backslash X_v)^2}F_\Phi(x)F^\vee_{\Phi^\vee}(z)\,
   \mathcal P_X\bigl(m(z^{-1}\cdot\,x)\bigr)\,d\dot x\,d\dot z ,
\]
with $C_v=\abs{c}_v$, respectively $\abs{c'}_v$; the integrand is invariant under
$L_v\times L_v$ by \zcref[noname]{item:th-reg-ext} of \zcref{lem:th-reg} and the
transformation laws of $F_\Phi$ and $F^\vee_{\Phi^\vee}$, and has compact support.

\emph{Step 1: $m\in C_c^\infty(X_v)$.} By \zcref{lem:th-decay}, $A_m$ is integrable
on $R_{Y,v}$, so that $\mathcal L(m)=\int_{R_{Y,v}}A_m\psi_{R_Y}^{-1}$ by
\zcref{lem:th-reg}. This integral is computed as in Step~1 of the proof of
\zcref{prop:th-local-fwd}, respectively as in the proof of
\zcref{prop:th-local-rev}, with ordinary integrals in place of stable
integrals: by Fubini's theorem this integral is an iterated integral over the
coordinates of $R_{Y,v}$; the Fourier inversions over the symmetric matrices,
respectively over the center of $U_V$ and over $c$, are given by
\zcref[noname]{item:th-fib-arch} of \zcref{lem:th-fibre}, the functions to which that statement is applied being smooth and compactly supported in the injective
frames, respectively Schwartz in $\zeta$; and all other integrals are over
compact sets. The measure constants are those of the finite places, since
they are absolute values of ratios of $F$-rational forms. The result is
$C_v\iint F_\Phi(x)F^\vee_{\Phi^\vee}(z)\int_{R_{X,v}}m(z^{-1}rx)\psi_{R_X}(r)^{-1}dr
\,d\dot x\,d\dot z$, which is $\mathcal R(m)$ by \zcref{lem:th-reg}.

\emph{Step 2: matrix coefficients.} Let $m(x)=B_{X,v}(\pi_{X,v}(x)f_v,f^\vee_v)$,
which lies in $\mathcal C^w(X_v)$ by \zcref[noname]{item:th-reg-coeff} of
\zcref{lem:th-reg}, and let $h_t$ be as in \zcref{item:th-H-cut}. By the proof
of \zcref[noname]{item:th-reg-abs}, $h_tm\to m$ in $\mathcal C^w(X_v)$, so that
$\mathcal L(h_tm)\to\mathcal L(m)$. For $(x,z)$ in a compact set the functions
$m(z^{-1}\cdot\,x)$ are coefficients of vectors in compact subsets of
$\pi_{X,v}^\infty$ and $(\pi^\vee_{X,v})^\infty$, hence form a bounded subset of
$\mathcal C^w_0(X_v)$ by \zcref[noname]{item:th-reg-coeff}; the translates of
$h_t$ have derivatives bounded independently of $t$, $x$ and $z$. Hence the
functions $(h_tm)(z^{-1}\cdot\,x)$ form a bounded subset of
$\mathcal C^w_0(X_v)$, on which $\mathcal P_X$ is bounded, and they converge to
$m(z^{-1}\cdot\,x)$ in $\mathcal C^w_1(X_v)$ by the same argument. By dominated
convergence $\mathcal R(h_tm)\to\mathcal R(m)$, and Step~1 gives
$\mathcal L(m)=\mathcal R(m)$.

By \zcref{lem:th-reg}, $\mathcal P_X(m(z^{-1}\cdot\,x))=I_{X,v}(\pi_{X,v}(x)f_v,
\pi^\vee_{X,v}(z)f^\vee_v)$, so $\mathcal R(m)$ is the right-hand side of the
asserted identity. On the other hand
$A_m(y)=B_{\theta,v}(f_v\otimes\omega(1,y)\Phi_v,f_v^\vee\otimes\Phi_v^\vee)$ is a
coefficient of the irreducible tempered representation $\pi_{Y,v}$ for the
invariant pairing induced by $B_{\theta,v}$ (\zcref{sec:tl}), with
smooth vectors, so that $\mathcal L(m)=I_{\theta,v}(f_v\otimes\Phi_v,
f^\vee_v\otimes\Phi^\vee_v)$ by \zcref{lem:th-reg}.
\end{proof}

\section{Proof of the main theorem}\label{sec:pf}

In this section we complete the proof of \zcref{thm:gw-main}. By means of
the local comparison of \zcref{sec:tl} we first show that the period ratio
of a theta lift of \zcref{prop:th-first} is the period ratio of the source
representation, up to an explicit power of two (\zcref{thm:th-transfer}).
Together with the Whittaker formula for the symplectic descents
(\zcref{cor:rd-descent}), this gives the theorem. The only result that is
used in this section and proved later is the local identity,
\zcref{thm:dp-local}, on which \zcref{cor:rd-descent} depends. Its proof
occupies \zcref{part:local}, which is local and does not use the results
of the present section.

\subsection{Transfer of the period ratio}\label{sub:th-transfer}

We keep the notation of \zcref{sec:th,sec:tl}.

\begin{theorem}[Theta transfer of the period ratio]\label{thm:th-transfer}
Assume that, at the archimedean places $v$, the local components of the
source representation and of its lift are tempered.
\begin{enumerate}[label=\textup{(\alph*)},ref=\alph*]
\item\label{item:th-t-fwd} For $\pi^*$ and $\Sigma=\Theta(\pi^*)$ as in
 \zcref{prop:th-first}, $\varrho(\Sigma)=4\,\varrho(\pi^*)$.
\item\label{item:th-t-rev} For $\sigma$ and $\Sigma'$ as in
 \zcref{prop:th-first}, $\varrho(\Sigma')=\varrho(\sigma)$.
\end{enumerate}
\end{theorem}

\begin{proof}
Let $S$ be large. Put $\vartheta=
\theta(f,\Phi)$, $\vartheta^\vee=\theta^\vee(f^\vee,\Phi^\vee)$, and
\[
 \mathcal I_S=\iint_{(L_S\backslash X_S)^2}F_{\Phi_S}(x)\,F^\vee_{\Phi^\vee_S}(y)\,
   \prod_{v\in S}I_{X,v}\bigl(\pi_{X,v}(x_v)f_v,\pi_{X,v}^\vee(y_v)f_v^\vee\bigr)
   \,d\dot x\,d\dot y .
\]
Multiplying the identity of \zcref{prop:th-pullback} by
\eqref{eq:th-pullback-dual}, inserting
\zcref{def:th-ratio} for the translated source vectors, and using the
unramified values gives
\[
 \varrho(\pi_X)\,\whit^{\psi_{R_Y}}(\vartheta)\whit^{\psi_{R_Y}^{-1}}(\vartheta^\vee)
 =b_{X,Y}^2\,\frac{\Delta_X^S(1)}{L^S(1,\pi_X,\Ad)}\,
   \frac{\mathcal I_S}{\Delta_X^S(1)^2}.
\]
On the other hand \zcref{prop:th-rallis}, with the pairings
$B_{\theta,v}$ for $v\in S$ in \eqref{eq:wc-pet-factor} for $\alg Y$, and
\zcref{prop:th-local-fwd,prop:th-local-rev,prop:th-local-arch}, with
constants $C_v=\abs{c}_v$, respectively $\abs{c'}_v$, give
\[
 \frac{\Delta_Y^S(1)}{L^S(1,\pi_Y,\Ad)}\prod_{v\in S}I_{Y,v}(\vartheta_v,\vartheta_v^\vee)
 =\frac{\Delta_Y^S(1)}{L^S(1,\pi_Y,\Ad)}\cdot
   \frac{L^S(1,\mathcal Q)}{\Delta_X^S(1)\Delta_Y^S(1)}
   \Bigl(\prod_{v\in S}C_v\Bigr)\mathcal I_S .
\]
The exterior squares of the standard transfers in
\zcref{prop:th-first} give $L^S(1,\pi_Y,\Ad)=L^S(1,\pi_X,\Ad)\,
L^S(1,\mathcal Q)$. By \zcref{def:th-ratio} for $\alg Y$ the left-hand
side is $\varrho(\pi_Y)\whit^{\psi_{R_Y}}(\vartheta)
\whit^{\psi_{R_Y}^{-1}}(\vartheta^\vee)$, so that
\[
 b_{X,Y}^2\,\varrho(\pi_Y)\,\whit^{\psi_{R_Y}}(\vartheta)\whit^{\psi_{R_Y}^{-1}}(\vartheta^\vee)
 =\Bigl(\prod_{v\in S}C_v\Bigr)\varrho(\pi_X)\,
  \whit^{\psi_{R_Y}}(\vartheta)\whit^{\psi_{R_Y}^{-1}}(\vartheta^\vee).
\]
By \zcref[noname]{item:th-t-global} of \zcref{lem:th-tests} there are data
that satisfy the support conditions of
\zcref{prop:th-local-fwd,prop:th-local-rev,prop:th-local-arch} at the places
of $S$ and for which the global Whittaker coefficients of $\vartheta$ and
$\vartheta^\vee$ are not zero. Since $C_v=1$ outside $S$ (enlarging $S$) and
$\prod_vC_v=1$ by the product formula, we get $\varrho(\pi_Y)=\varrho(\pi_X)/b_{X,Y}^2$.
With $b_{X,Y}=\frac12$, respectively $1$, this is the assertion.
\end{proof}

\subsection{Proof of the main theorem}\label{sub:gw-proof}

The hypothesis of \zcref{thm:gw-main} at the archimedean places is
inherited by all the representations that occur in the proof.

\begin{lemma}[Temperedness along the reductions]\label{lem:pf-temp}
Let $v$ be an archimedean place of $F$.
\begin{enumerate}[label=\textup{(\alph*)},ref=\alph*]
\item\label{item:pf-t-fwd} Let $\pi\in\Cusp^{\psi_{R_H}}(H_{r,d})$, let
 $\pi^*$ be as in \zcref{lem:th-twist}, and let $\Sigma=\Theta(\pi^*)$ be
 the lift of \zcref[noname]{item:th-f-fwd} of \zcref{prop:th-first}. If
 $\pi_v$ is tempered, then so are $\pi^*_v$ and $\Sigma_v$.
\item\label{item:pf-t-rev} Let $\sigma$ and $\Sigma'$ be as in
 \zcref[noname]{item:th-f-rev} of \zcref{prop:th-first}. If $\sigma_v$ is
 tempered, then so is $\Sigma'_v$.
\item\label{item:pf-t-desc} Let $\tau$ be a \rgl{} \ddatum{} for $G_\rk$,
 with descent $\pi_\tau$. If the component of $\pi_\tau$ at $v$ is
 tempered, then so is $\tau_v$.
\end{enumerate}
These properties are not affected by a rational transport of the Whittaker
data.
\end{lemma}

\begin{proof}
All the representations in question are globally generic. At the
archimedean places the localization of the standard transfer of such a
representation is the standard parameter of its local component, by the
definition of the functorial lift in \cite[\S1 and Theorem~1.1]{CPS11}
(for $\bOr(V)$ through the restriction to $\bSO(V)$, as in
\zcref{prop:wc-transfer}). Under the lifts of \zcref{prop:th-first} the
parameters change by
$\Pi_v^*\mapsto(\Pi_v^*\otimes\chi_{d,v})\oplus\chi_{d,v}$ and
$P_v\mapsto(P_v\otimes\chi_{d,v})\oplus1$, which preserve boundedness; so
do the twists of \zcref{lem:th-twist} and rational transport. For a
symplectic descent the inducing parameter is obtained by deleting the
distinguished character from the parameter of the descent. Hence
temperedness at $v$ is inherited as stated.
\end{proof}

\begin{proof}[Proof of \zcref{thm:gw-main}]
Let $\Pi$ be the standard transfer of $\pi$. By \eqref{eq:wc-adjoint},
$L^S(1,\pi,\Ad)$ is finite and nonzero. By \zcref{lem:cov-transport} we
may transport the Whittaker datum by rational similitudes; over $F$ the
similitude group acts transitively on the Whittaker data of $\alg G$
(\zcref{lem:nt-transitive}). In terms of the period ratio of
\zcref{def:th-ratio}, the assertion is $\varrho(\pi)\,a_G(\Pi)=1$. We
treat three cases in turn: the symplectic case in which a character
occurs among the summands of $\Pi$, the orthogonal case, and the
remaining symplectic case. The second case uses the first, and the third
uses the second.

\emph{Step 1: the symplectic case with a character summand.} Let
$\alg G=G_\rk$ and let $\chi$ be a character summand of $\Pi$; write
$\Pi=\tau\boxplus\chi$, where $\tau$ is the isobaric sum of the other
summands. Since the central
character of $\Pi$ is trivial, $\omega_\tau=\chi$, and
$\tau$ is a \rgl{} \ddatum{}, the summands of
$\Pi$ being pairwise distinct. By \zcref[noname]{item:uf-i-uniq} of
\zcref{thm:uf-ident}, $V_\pi=V_{\pi_\tau}$. For every archimedean place
$v$, the representation $\pi_v$ is tempered by hypothesis, and $\tau_v$ is
tempered by \zcref[noname]{item:pf-t-desc} of \zcref{lem:pf-temp}. Hence
\zcref{cor:rd-descent} gives $\prod_{v\in S}c_v=1$, and by
\eqref{eq:th-ratio-descent},
$\varrho(\pi)a_G(\Pi)=\prod_{v\in S}c_v=1$.

\emph{Step 2: the orthogonal case.} Let $\alg G=H_{\rk,d}$ with $\rk\ge2$,
and let $\nsum$ be
the number of summands of $\Pi$. Let $\pi^*$ be the twist of
\zcref{lem:th-twist} and $\Sigma=\Theta(\pi^*)$ its lift to $G_\rk$. By
\zcref{cor:th-descent}, $\Sigma$ is the descent of the \rgl{} \ddatum{}
$\Pi^*\otimes\chi_d$, and the standard transfer of $\Sigma$ has $\nsum+1$
summands. At the archimedean places the components of $\pi^*$ and of
$\Sigma$ are tempered, by \zcref[noname]{item:pf-t-fwd} of
\zcref{lem:pf-temp}. Hence Step~1 applies to $\Sigma$ and gives
$\varrho(\Sigma)=2^\nsum$, and
\zcref{thm:th-transfer}\zcref[noname]{item:th-t-fwd} gives
$\varrho(\pi)=\varrho(\pi^*)=\frac14\varrho(\Sigma)=2^{\nsum-2}=a_G(\Pi)^{-1}$.

\emph{Step 3: the symplectic case without a character summand.} Let
$\alg G=G_\rk$ and
suppose that $\Pi$ has no character summand, and let $\nsum$ be the number of
summands of $\Pi$. Let $\Sigma'$ be the lift of
\zcref{prop:th-first}\zcref[noname]{item:th-f-rev} to $H_{\rk+1,d}$; its
standard transfer has $\nsum+1$ summands, and $\Sigma'$ is strongly generic
by \zcref{prop:th-strong}. At the archimedean places the components of
$\Sigma'$ are tempered, by \zcref[noname]{item:pf-t-rev} of
\zcref{lem:pf-temp}. Hence Step~2 applies to $\Sigma'$ and gives
$\varrho(\Sigma')=2^{(\nsum+1)-2}$, and
\zcref{thm:th-transfer}\zcref[noname]{item:th-t-rev} gives
$\varrho(\pi)=\varrho(\Sigma')=2^{\nsum-1}=a_G(\Pi)^{-1}$.
This proves the theorem.
\end{proof}

\part{The local identity}\label{part:local}

This part is local. We keep the setting and the notation of
\zcref{sub:nt-good}: $\lf$ is a local field of characteristic zero, $\psi$
is a nontrivial character of $\lf$, and $\tau$ is a \dgood{}
representation of $\GL_\Nd(\lf)$, with central character $\chi$, descent
$\pi$, descent pairing $\Bt$ and local constant $c(\tau)$. We show that
over a nonarchimedean local field the
local constant does not depend on the additive character
(\zcref{thm:ch-transport}), and we prove \zcref{thm:dp-local} for a
nonarchimedean local field and a character of \ordw{} zero
(\zcref{thm:od-main,thm:dy-main}) and for an archimedean local field
(\zcref{thm:ar-main}). Each of \zcref{sec:ch,sec:od,sec:dy,sec:ar} adds
its own assumptions on the field, on the character and on the
representation.

\section{Change of the additive character over a nonarchimedean field}\label{sec:ch}

In this section $\lf$ is nonarchimedean, and we use the notation of
\zcref{sub:nt-good}. We show that the local constant $c(\tau)$ does not depend
on the character $\psi$ (\zcref{thm:ch-transport}). Together with
\zcref{thm:od-main,thm:dy-main}, which treat a character of \ordw{} zero,
this gives \zcref[noname]{item:dp-l-fin} of \zcref{thm:dp-local}
(\zcref{cor:ch-order}).

The data formed with $\psi_\lambda$, $\lambda\in\lf^\times$, are obtained
from those formed with $\psi$ by transport of structure along a similitude
$h_\lambda$ of $\Wsh$ with multiplier $\lambda$. This similitude normalizes
the Siegel parabolic subgroup, and its conjugate
$y_\lambda=\wo^{-1}h_\lambda\wo$ normalizes the descent flag and
$\iota(G)$, on which it acts through a similitude $d_\lambda$ of $W$
(\zcref{lem:ch-elements}). The automorphism of the metaplectic group that
lifts conjugation by a similitude replaces $\psi$ by $\psi_\lambda$ in the
genuine character $\kappa_\psi$ and in the Weil representation
(\zcref{lem:ch-similitude}). If $\lambda$ is not a square, conjugation by
$d_\lambda$ is an outer automorphism of $G$, and the descent formed with
$\psi_\lambda$ is the conjugate under this automorphism of the descent
formed with $\psi$.

Matrices of elements of $\Gsh$ are taken in the ordered basis
\[
 (x_1,\dots,x_\rk,\ e_1,\dots,e_\rk,\ e_{-\rk},\dots,e_{-1},\
  x_\rk^\vee,\dots,x_1^\vee)
 =(e^\sharp_1,\dots,e^\sharp_\Nd,e^\sharp_{-\Nd},\dots,e^\sharp_{-1})
\]
of \zcref{sub:si-coordinates}, and matrices of elements of $G$ in the
basis $(e_1,\dots,e_\rk,e_{-\rk},\dots,e_{-1})$. The local definitions and
results of \zcref{part:descent} hold for every nontrivial character of
$\lf$, and we apply them to the characters $\psi_\lambda$,
$\lambda\in\lf^\times$.

\subsection{Similitudes and the Weil representation}\label{sub:ch-similitude}

In this subsection $\Wb=\Wbp\oplus\Wbm$ is a polarized symplectic space
over $\lf$ with a symplectic basis that determines the polarization, as in
\zcref{sec:mp}. A \emph{similitude} of $\Wb$ with multiplier
$\lambda\in\lf^\times$ is an element $g\in\GL(\Wb)$ such that
$\sfW{gw}{gw'}=\lambda\sfW{w}{w'}$ for $w,w'\in\Wb$; these elements form
the group $\GSp(\Wb)$. For $g\in\GSp(\Wb)$ the automorphism $\Int(g)$ of
$\Sp(\Wb)$ lifts to a unique automorphism $\alpha_g$ of $\Mp(\Wb)^{(8)}$
that is the identity on $\mu_8$ \cite[Proposition~6.16]{GKT26}, and
$g\mapsto\alpha_g$ is a homomorphism \cite[Corollary~6.19]{GKT26}. The
automorphism $\alpha_g$ maps $\Mp(\Wb)$, which is the derived group of
$\Mp(\Wb)^{(8)}$, onto itself. For $g\in\Sp(\Wb)$, $\alpha_g$ is the action
$\tilde x\mapsto{}^g\tilde x$ of \zcref{sub:mp-cover}, by uniqueness. The
map $g\star(w,t)=(gw,\lambda t)$ is an automorphism of $\Heis(\Wb)$, since
$\frac12\sfW{gw}{gw'}=\frac12\lambda\sfW w{w'}$. If $g$ preserves $\Wbm$,
let $\Dil_g$ be the operator $(\Dil_g\varphi)(y)=\varphi(g^{-1}y)$ on
$\Sch(\Wbm)$.

\begin{lemma}[Similitudes]\label{lem:ch-similitude}
Let $g\in\GSp(\Wb)$ have multiplier $\lambda$, and suppose that $g$
preserves $\Wbp$ and $\Wbm$.
\begin{enumerate}[label=\textup{(\alph*)},ref=\alph*]
\item\label{item:ch-s-leray} In Leray coordinates with respect to $\Wbp$,
 $\alpha_g([x,z]_{\psi_\lambda})=[gxg^{-1},z]_\psi$ for $x\in\Sp(\Wb)$
 and $z\in\mu_8$. Consequently
 $\alpha_g\circ s_{\psi_\lambda}=s_\psi\circ\Int(g)$ on $P(\Wbp)$, and
 $\kappa_\psi\circ\alpha_g=\kappa_{\psi_\lambda}$ on
 $\widetilde{P(\Wbp)}^{(8)}$.
\item\label{item:ch-s-weil} For $h\in\Heis(\Wb)$ and
 $\tilde x\in\Mp(\Wb)^{(8)}$,
 \[
  \sigma_\psi(g\star h)\,\Dil_g=\Dil_g\,\sigma_{\psi_\lambda}(h),\qquad
  \omega_\psi\bigl(\alpha_g(\tilde x)\bigr)\,\Dil_g
  =\Dil_g\,\omega_{\psi_\lambda}(\tilde x).
 \]
\end{enumerate}
\end{lemma}

\begin{proof}
\zcref[noname]{item:ch-s-leray} Since $g\Wbp=\Wbp$, the Leray cocycles
satisfy
$c^{\psi_\lambda}_{\Wbp}(x_1,x_2)=c^\psi_{\Wbp}(gx_1g^{-1},gx_2g^{-1})$
\cite[Lemma~6.18]{GKT26}. Hence $[x,z]_{\psi_\lambda}\mapsto
[gxg^{-1},z]_\psi$ is an automorphism of $\Mp(\Wb)^{(8)}$ over $\Int(g)$.
It is the identity on $\mu_8$, because $[1,z]_\psi=[1,z]$ for every $\psi$
by \eqref{eq:mp-rao-leray}, so that it is $\alpha_g$ by uniqueness; this is
the construction in the proof of \cite[Proposition~6.16]{GKT26}. Since
$s_\psi(p)=[p,1]_\psi$ (\zcref[noname]{item:mp-siegel-def} of
\zcref{prop:mp-siegel}) and $g$ normalizes $P(\Wbp)$, we obtain
$\alpha_g(s_{\psi_\lambda}(p))=s_\psi(gpg^{-1})$ for $p\in P(\Wbp)$, and the
assertion on $\kappa$ follows from \zcref{def:mp-kappa}.

\zcref[noname]{item:ch-s-weil} Let $h=(u+y,t)$ with $u\in\Wbp$ and
$y\in\Wbm$, and let $y_0\in\Wbm$. Since $gu\in\Wbp$, $gy\in\Wbm$ and
$\lambda\sfW{g^{-1}y_0}{u}=\sfW{y_0}{gu}$, \eqref{eq:mp-schroedinger}
shows that both sides of the first identity map $\varphi\in\Sch(\Wbm)$ to
the function whose value at $y_0$ is
\[
 \psi\bigl(\sfW{y_0}{gu}+\tfrac12\lambda\sfW yu+\lambda t\bigr)\,
 \varphi(g^{-1}y_0+y).
\]
For $\tilde x\in\Mp(\Wb)^{(8)}$ over $x$ put
$A(\tilde x)=\Dil_g^{-1}\,\omega_\psi(\alpha_g(\tilde x))\,\Dil_g$, a
representation of $\Mp(\Wb)^{(8)}$. Since
$(gxg^{-1})\cdot(g\star h)=g\star(x\cdot h)$, the first identity and
\eqref{eq:mp-heis-weil} give
\[
 A(\tilde x)\,\sigma_{\psi_\lambda}(h)\,A(\tilde x)^{-1}
 =\Dil_g^{-1}\,\sigma_\psi\bigl((gxg^{-1})\cdot(g\star h)\bigr)\,\Dil_g
 =\sigma_{\psi_\lambda}(x\cdot h)\qquad(h\in\Heis(\Wb)),
\]
and $\omega_{\psi_\lambda}(\tilde x)$ satisfies the same identity. Since
$\sigma_{\psi_\lambda}$ is irreducible,
$A(\tilde x)=\chi(\tilde x)\,\omega_{\psi_\lambda}(\tilde x)$ with
$\chi(\tilde x)\in\C^\times$, and $\chi$ is a character of
$\Mp(\Wb)^{(8)}$. It is trivial on $\mu_8$, because $\alpha_g$ is the
identity there and both representations are genuine, and it is trivial on
$\Mp(\Wb)$, which is perfect. Since $\Mp(\Wb)^{(8)}=\mu_8\Mp(\Wb)$, we have
$\chi=1$.
\end{proof}

\subsection{The transporting similitude}\label{sub:ch-elements}

Let $\lambda\in\lf^\times$. Put
\[
 \rho_\lambda=\diag\bigl(\lambda^{\rk},\lambda^{\rk-1},\dots,
 \lambda^{1-\rk}\bigr)\in\GL_\Nd(\lf),
\]
so that the $i$-th diagonal entry of $\rho_\lambda$ is $\lambda^{\rk+1-i}$
and $\det\rho_\lambda=\lambda^\rk$. Let $h_\lambda\in\GSp(\Wsh)$ and
$d_\lambda\in\GSp(W)$ be the diagonal elements given by
\[
 h_\lambda e^\sharp_i=\lambda^{\rk+1-i}e^\sharp_i,\qquad
 h_\lambda e^\sharp_{-i}=\lambda^{i-\rk}e^\sharp_{-i}\qquad
 (1\le i\le\Nd),
\]
\[
 d_\lambda e_i=\lambda^{\rk+1-i}e_i,\qquad
 d_\lambda e_{-i}=\lambda^{i-\rk}e_{-i}\qquad(1\le i\le\rk).
\]
Both have multiplier $\lambda$, and they preserve the polarizations
$\Amb=\Ambp\oplus\Ambm$ and $W=L_\rk\oplus W^-$. Put
$y_\lambda=\wo^{-1}h_\lambda\wo$. Let $\alpha^\sharp_\lambda=\alpha_{h_\lambda}$
and $\alpha_\lambda=\alpha_{d_\lambda}$ be the automorphisms of
$\Mp(\Wsh)^{(8)}$ and $\Mp(W)^{(8)}$ of \zcref{sub:ch-similitude}, and put
$\alpha^\circ_\lambda=\Int(\widetilde\wo)^{-1}\circ\alpha^\sharp_\lambda
\circ\Int(\widetilde\wo)$, an automorphism of $\Mp(\Wsh)^{(8)}$ over
$\Int(y_\lambda)$. We write $\psi_{\lambda,N_M}$, $\psi_{\lambda,N_\Xfl}$
and $\psi_{\lambda,N}=\psi_\lambda\circ\ldes$ for the characters of
\zcref{sub:si-coordinates}, \eqref{eq:ds-flag-character} and
\eqref{eq:ls-psiN} formed with $\psi_\lambda$ in place of $\psi$, and
$\widetilde\wS{}'$ for the lift $\widetilde\wS$ of
\zcref{sub:si-coordinates} formed with $\psi_\lambda$.

\begin{lemma}[The transporting similitude]\label{lem:ch-elements}
\leavevmode
\begin{enumerate}[label=\textup{(\alph*)},ref=\alph*]
\item\label{item:ch-e-levi} $h_\lambda m(A)h_\lambda^{-1}
 =m(\rho_\lambda A\rho_\lambda^{-1})$ for $A\in\GL_\Nd(\lf)$, and
 $\psi_{N_M}(m(\rho_\lambda A\rho_\lambda^{-1}))=\psi_{\lambda,N_M}(m(A))$
 for $m(A)\in N_M$. Conjugation by $h_\lambda$ preserves $U$ and its
 measure $du$.
\item\label{item:ch-e-weyl} $h_\lambda$ commutes with $\wS$, and
 $\alpha^\sharp_\lambda(\widetilde\wS{}')=\widetilde\wS$. Moreover
 $\kappa_{\psi}\circ\alpha^\sharp_\lambda=\kappa_{\psi_\lambda}$ on
 $\widetilde P^{(8)}$, and $\alpha^\sharp_\lambda$ maps the canonical lift
 of $u\in U$ to that of $h_\lambda uh_\lambda^{-1}$.
\item\label{item:ch-e-open} $y_\lambda$ acts on $x_i$ and $e_i$ by
 $\lambda^{\rk+1-i}$, and on $x_i^\vee$ and $e_{-i}$ by $\lambda^{i-\rk}$
 $(1\le i\le\rk)$. In particular $y_\lambda$ preserves $X\oplus X^\vee$ and
 $W$, and $\restr{y_\lambda}{W}=d_\lambda$.
\item\label{item:ch-e-flag} Conjugation by $y_\lambda$ preserves
 $N_\Xfl$ and $N_\wo$, and for $u\in N_\Xfl$
 \[
  \psi_{N_\Xfl}(y_\lambda uy_\lambda^{-1})=\psi_{\lambda,N_\Xfl}(u),\qquad
  j_\Xfl(y_\lambda uy_\lambda^{-1})=d_\lambda\star j_\Xfl(u).
 \]
 The automorphism $\alpha^\circ_\lambda$ maps the canonical lift of $u\in
 N_\Xfl$ to that of $y_\lambda uy_\lambda^{-1}$, and
 $\alpha^\circ_\lambda\circ\tilde\iota=\tilde\iota\circ\alpha_\lambda$ on
 $\Mp(W)$.
\item\label{item:ch-e-target} $\psi_N(d_\lambda ud_\lambda^{-1})
 =\psi_{\lambda,N}(u)$ for $u\in N$, $d_\lambda e_{-\rk}=e_{-\rk}$, and
 conjugation by $d_\lambda$ preserves the Haar measure of $G$.
\end{enumerate}
\end{lemma}

\begin{proof}
\zcref[noname]{item:ch-e-levi} We have $h_\lambda=m(\rho_\lambda)z_\lambda$,
where $z_\lambda$ acts by $1$ on $\Ambp$ and by $\lambda$ on $\Ambm$. Since
$z_\lambda$ commutes with $M$, this gives the first assertion. The entry
$(i,i+1)$ of $\rho_\lambda A\rho_\lambda^{-1}$ is
$\lambda^{\rk+1-i}\lambda^{-(\rk-i)}A_{i,i+1}=\lambda A_{i,i+1}$, and all
simple-root coefficients of $\psi_{N_M}$ are $1$. Conjugation by
$z_\lambda$ maps $u(B)$ to $u(\lambda^{-1}B)$, and conjugation by
$m(\rho_\lambda)$ acts on the coordinates $B$ by a linear map of
determinant $(\det\rho_\lambda)^{\Nd+1}$ (\eqref{eq:si-modulus}). Since
$\det\rho_\lambda=\lambda^\rk$ and $\dim\alg U=\rk(2\rk+1)$, conjugation by
$h_\lambda$ acts on the coordinates $B$ by a linear map of determinant
$\lambda^{\rk(2\rk+1)}\lambda^{-\rk(2\rk+1)}=1$, and it preserves $du$.

\zcref[noname]{item:ch-e-weyl} The matrix $\wS=\sm{0}{T}{T}{0}$ maps
$e^\sharp_i$ to $\pm e^\sharp_{-(\Nd+1-i)}$ and $e^\sharp_{-(\Nd+1-i)}$ to
$\pm e^\sharp_i$ $(1\le i\le\Nd)$, and $h_\lambda$ has the same eigenvalue
$\lambda^{\rk+1-i}$ on these two vectors. Hence $h_\lambda$ commutes with
$\wS$. By \zcref{lem:dp-fourier}, applied to $\psi$ and to $\psi_\lambda$,
we have $\widetilde\wS=[1,b_\rk][\wS,1]_{\psi}$ and
$\widetilde\wS{}'=[1,b_\rk][\wS,1]_{\psi_\lambda}$ in Leray coordinates
with respect to $\Ambp$; the sign $b_\rk$ does not depend on the
character. Since $h_\lambda$ preserves $\Ambp$ and $\Ambm$,
\zcref[noname]{item:ch-s-leray} of \zcref{lem:ch-similitude} gives
$\alpha^\sharp_\lambda(\widetilde\wS{}')
=[1,b_\rk][h_\lambda\wS h_\lambda^{-1},1]_{\psi}=\widetilde\wS$, and the
assertion on $\kappa$. The map $u\mapsto\alpha^\sharp_\lambda(\tilde u)$,
where $\tilde u$ is the canonical lift of $h_\lambda^{-1}uh_\lambda$, is a
homomorphism $U\to\Mp(\Wsh)^{(8)}$ over the inclusion whose image is
normalized by $\alpha^\sharp_\lambda(\widetilde P^{(8)})=\widetilde
P^{(8)}$. By the uniqueness in \zcref{prop:mp-unipotent}, it is the
canonical splitting.

\zcref[noname]{item:ch-e-open} The element $h_\lambda$ acts on $x_i$,
$x_i^\vee$, $e_i$ and $e_{-i}$ by $\lambda^{\rk+1-i}$, $\lambda^{i-\rk}$,
$\lambda^{1-i}$ and $\lambda^{i}$. Since $\wo$ maps each basis vector to
$\pm$ a basis vector, $\wo^{-1}h_\lambda\wo$ acts on a basis vector $f$ by
the eigenvalue of $h_\lambda$ on $\wo f$. By \zcref{def:uf-wo}, $\wo
e_i=x_i$, $\wo e_{-i}=x_i^\vee$, $\wo x_i=\pm e_{-(\rk+1-i)}$ and $\wo
x_i^\vee=\pm e_{\rk+1-i}$. Hence $y_\lambda$ acts on $e_i$ and on $x_i$ by
$\lambda^{\rk+1-i}$, and on $e_{-i}$ and on $x_i^\vee$ by $\lambda^{i-\rk}$.

\zcref[noname]{item:ch-e-flag} The element $y_\lambda$ is diagonal, so it
preserves the flag $X_1\subset\dots\subset X_\rk$ and normalizes $N_\Xfl$.
It normalizes $\wo^{-1}N^\sharp\wo$, because $h_\lambda$ normalizes
$N^\sharp$, and hence $N_\wo$. Conjugation by $y_\lambda$ multiplies the
entry $(i,i+1)$, $i<\rk$, by the quotient
$\lambda^{\rk+1-i}/\lambda^{\rk-i}=\lambda$ of the eigenvalues on $x_i$ and
$x_{i+1}$; this gives the first identity (\eqref{eq:ds-flag-character}). In
$Q_\Xfl$ the element $y_\lambda$ acts on $e$ by $\lambda$, on $f$ by $1$
and on $W$ by $d_\lambda$. If $j_\Xfl(u)=(w,t)$, then by
\zcref[noname]{item:ds-h-def} of \zcref{lem:ds-heis}
\begin{gather*}
 y_\lambda uy_\lambda^{-1}e=e,\qquad
 y_\lambda uy_\lambda^{-1}f=f+d_\lambda w+2\lambda te,\\
 y_\lambda uy_\lambda^{-1}x=x+\lambda\sform{w}{d_\lambda^{-1}x}\,e
 =x+\sform{d_\lambda w}{x}\,e\qquad(x\in W),
\end{gather*}
so that $j_\Xfl(y_\lambda uy_\lambda^{-1})=(d_\lambda w,\lambda t)
=d_\lambda\star j_\Xfl(u)$. The assertion on canonical lifts follows from
\zcref{prop:mp-unipotent} as in \zcref[noname]{item:ch-e-weyl}, since
$y_\lambda$ normalizes the stabilizer of $\Xfl$ in $\Gsh$. Finally,
$\alpha^\circ_\lambda\circ\tilde\iota$ and $\tilde\iota\circ\alpha_\lambda$
are homomorphisms $\Mp(W)\to\cG$ over
$\Int(y_\lambda)\circ\iota=\iota\circ\Int(d_\lambda)$
(\zcref[noname]{item:ch-e-open}). They differ by a homomorphism
$\Mp(W)\to\mu_2$, which is trivial because $\Mp(W)$ is perfect
(\zcref{sub:mp-cover}).

\zcref[noname]{item:ch-e-target} Conjugation by $d_\lambda$ multiplies the
entry $(i,i+1)$ of $u\in N$ by $\lambda$ for $i<\rk$, as above, and the
entry $(\rk,\rk+1)$, whose row and column are those of $e_\rk$ and
$e_{-\rk}$, by $\lambda/1=\lambda$. Hence
$\ldes(d_\lambda ud_\lambda^{-1})=\lambda\ldes(u)$ (\zcref{def:ds-datum}).
The second assertion is the definition of $d_\lambda$. Conjugation by
$d_\lambda$ fixes the diagonal torus of $G$ pointwise and acts on the root
spaces of $\operatorname{Lie}G$ by scalars that are inverse to each other
on the root spaces of opposite roots. It therefore has determinant $1$ on
$\operatorname{Lie}G$ and preserves the Haar measure of $G$.
\end{proof}

\subsection{Transport of the descent pairing}\label{sub:ch-transport}

In this subsection $\lambda\in\lf^\times$, and the notation is that of
\zcref{sub:ch-elements}. We decorate with a prime the objects of
\zcref{sub:nt-good} formed with the character $\psi'=\psi_\lambda$ in place of
$\psi$ and with the same differential forms: the spaces $I'(\sigma,s)$, the
operators $\Mint'(s)$, the local descent integral $\Aint'$, the maps
$\Dmap'$ and the integrals $\ZshL{}'$. We shall see that $\tau$ is \dgood{}
for $\psi'$ as well (\zcref{thm:ch-transport}); its descent, its descent
pairing, the local Whittaker form formed with this pairing and its local
constant for $\psi'$ are then denoted by $\pi'$, $\Bt'$, $I'$ and
$c'(\tau)$. The Whittaker space of $\pi'$ is
$\Wmod{\pi'}{\psi_{\lambda,N}}$.

By \zcref{sub:dp-measures}, $c'(\tau)$ does not change if the lift
$\widetilde\wo{}'$ of \zcref{sub:uf-local} is replaced by
$-\widetilde\wo{}'$; we may and do take $\widetilde\wo{}'=\widetilde\wo$.
Put $\tilde a_\lambda=\widetilde\wo^{-1}\,
\alpha^\sharp_\lambda(\widetilde\wo)\in\cG$. By the definition of
$\alpha^\circ_\lambda$,
\begin{equation}\label{eq:ch-wo}
 \alpha^\sharp_\lambda(\widetilde\wo\,\tilde x)
 =\widetilde\wo\,\alpha^\circ_\lambda(\tilde x)\,\tilde a_\lambda
 \qquad(\tilde x\in\Mp(\Wsh)^{(8)}).
\end{equation}
For a function $W$ on $\cG$ let $\Tsp_\lambda W=W\circ\alpha^\sharp_\lambda$,
and let $R$ denote right translation, so that
$\Tsp_\lambda\circ R(\tilde x)=R\bigl((\alpha^\sharp_\lambda)^{-1}(\tilde
x)\bigr)\circ\Tsp_\lambda$ for $\tilde x\in\cG$.

\begin{proposition}[Transport of the local data]\label{prop:ch-transport}
Let $\sigma$ be an irreducible generic representation of $\GL_\Nd(\lf)$.
\begin{enumerate}[label=\textup{(\alph*)},ref=\alph*]
\item\label{item:ch-t-ind} For $s\in\C$, $\Tsp_\lambda$ is a bijection from
 $I(\sigma,s)$ onto $I'(\sigma,s)$. For $W\in I(\sigma,s)$ and
 $\operatorname{Re}s$ large,
 \[
  \Mint'(s)\Tsp_\lambda W=\abs{\lambda}^{\dim\alg U/2}\,
  \Tsp_\lambda\Mint(s)W ,
 \]
 where on the right $\Tsp_\lambda$ is the map $I({}^\wS\sigma,-s)\to
 I'({}^\wS\sigma,-s)$.
\item\label{item:ch-t-aint} There is a constant $C>0$, depending only on
 $\lambda$ and the measures, such that for every $s\in\C$, $W\in
 I(\sigma,s)$, $\Phi\in\Sch(W^-)$ and $g\in G$
 \[
  \Aint'\bigl(\Tsp_\lambda W,\Dil_{d_\lambda}^{-1}\Phi;g\bigr)
  =C\,\Aint\bigl(R(\tilde a_\lambda)W,\Phi;d_\lambda gd_\lambda^{-1}\bigr).
 \]
\end{enumerate}
\end{proposition}

\begin{proof}
\zcref[noname]{item:ch-t-ind} Let $x\in\cG$ and let $\tilde m\in\widetilde
M$ lie over $m(A)$. By \zcref{item:ch-e-levi,item:ch-e-weyl} of
\zcref{lem:ch-elements}, $\alpha^\sharp_\lambda(\tilde m)$ lies over
$m(\rho_\lambda A\rho_\lambda^{-1})$,
$\kappa_{\psi}(\alpha^\sharp_\lambda(\tilde m))=\kappa_{\psi'}(\tilde m)$,
and $\delta_P$ and $\abs{\det}$ take the same values at $m(A)$ and at
$m(\rho_\lambda A\rho_\lambda^{-1})$. Hence the inducing Whittaker
functions (\zcref{def:si-local-induced}), formed with $\kappa_{\psi'}$ on
the left, satisfy $(\Tsp_\lambda W)^{[x]}(A)
=W^{[\alpha^\sharp_\lambda(x)]}(\rho_\lambda A\rho_\lambda^{-1})$. If
$W^{[\alpha^\sharp_\lambda(x)]}=W_\xi$, then $A\mapsto W_\xi(\rho_\lambda
A\rho_\lambda^{-1})=\Lambda(\sigma(\rho_\lambda)\sigma(A)
\sigma(\rho_\lambda)^{-1}\xi)$ is the Whittaker function of
$\sigma(\rho_\lambda)^{-1}\xi$ for the functional
$\Lambda\circ\sigma(\rho_\lambda)$, which transforms under $N_M$ by
$\psi_{\lambda,N_M}$, again by \zcref[noname]{item:ch-e-levi}. The function
$\Tsp_\lambda W$ is genuine and left invariant under $U$, since
$\alpha^\sharp_\lambda$ is the identity on $\mu_2$ and maps $U$ onto itself
(\zcref[noname]{item:ch-e-weyl}). Hence $\Tsp_\lambda W\in I'(\sigma,s)$.
Since $h_{\lambda^{-1}}=h_\lambda^{-1}$, the inverse map
$W'\mapsto W'\circ(\alpha^\sharp_\lambda)^{-1}$ is the map
$\Tsp_{\lambda^{-1}}$ formed with $\psi'$ in place of $\psi$, and it maps
$I'(\sigma,s)$ into $I(\sigma,s)$.

By \eqref{eq:nt-form-scaling}, $U$ carries in $\Mint'(s)$ the measure
$\meas{\omega_U}_{\psi'}=\abs{\lambda}^{\dim\alg U/2}du$. Extend $W$ and
$\Tsp_\lambda W$ to $\Mp(\Wsh)^{(8)}$ as in \zcref{sub:si-ambient}; then
$\Tsp_\lambda W=W\circ\alpha^\sharp_\lambda$ on $\Mp(\Wsh)^{(8)}$. For
$\operatorname{Re}s$ large, \eqref{eq:si-raw} and
\zcref[noname]{item:ch-e-levi} and \zcref[noname]{item:ch-e-weyl} of
\zcref{lem:ch-elements} give
\[
 \bigl(\Mint'(s)\Tsp_\lambda W\bigr)(x)
 =\abs{\lambda}^{\dim\alg U/2}\!\int_{U}W\bigl(\widetilde\wS\,
   h_\lambda uh_\lambda^{-1}\,\alpha^\sharp_\lambda(x)\bigr)\,du
 =\abs{\lambda}^{\dim\alg U/2}\bigl(\Mint(s)W\bigr)
   \bigl(\alpha^\sharp_\lambda(x)\bigr),
\]
where $u$ and $h_\lambda uh_\lambda^{-1}$ carry their canonical lifts.

\zcref[noname]{item:ch-t-aint} Let $\tilde g\in\Mp(W)$ lie over $g$, let
$u\in N_\Xfl$, and put $u_\lambda=y_\lambda uy_\lambda^{-1}$. By
\eqref{eq:ch-wo} and \zcref[noname]{item:ch-e-flag} of
\zcref{lem:ch-elements},
\[
 (\Tsp_\lambda W)\bigl(\widetilde\wo\,u\,\tilde\iota(\tilde g)\bigr)
 =W\bigl(\widetilde\wo\,u_\lambda\,\tilde\iota(\alpha_\lambda(\tilde g))\,
   \tilde a_\lambda\bigr)
 =\bigl(R(\tilde a_\lambda)W\bigr)\bigl(\widetilde\wo\,u_\lambda\,
   \tilde\iota(\alpha_\lambda(\tilde g))\bigr),
\]
and $\alpha_\lambda(\tilde g)$ lies over $d_\lambda gd_\lambda^{-1}$. Write
$\sigma_-=\sigma_{\psi^{-1}}$ and $\omega_-=\omega_{\psi^{-1}}$, and
$\sigma'_-$, $\omega'_-$ for the same objects formed with
$\psi'^{-1}=(\psi^{-1})_\lambda$. By \zcref[noname]{item:ch-s-weil} of
\zcref{lem:ch-similitude}, applied to the polarization $W=L_\rk\oplus W^-$,
the character $\psi^{-1}$ and $g=d_\lambda$, and by
\zcref[noname]{item:ch-e-flag} of \zcref{lem:ch-elements},
\[
 \sigma'_-\bigl(j_\Xfl(u)\bigr)\,\omega'_-(\tilde g)\,
 \Dil_{d_\lambda}^{-1}\Phi
 =\Dil_{d_\lambda}^{-1}\,\sigma_-\bigl(j_\Xfl(u_\lambda)\bigr)\,
 \omega_-\bigl(\alpha_\lambda(\tilde g)\bigr)\Phi .
\]
Since $(\Dil_{d_\lambda}^{-1}\varphi)(e_{-\rk})=\varphi(d_\lambda e_{-\rk})
=\varphi(e_{-\rk})$ and $\psi_{\lambda,N_\Xfl}(u)=\psi_{N_\Xfl}(u_\lambda)$
(\zcref{item:ch-e-flag,item:ch-e-target} of \zcref{lem:ch-elements}), the
integrand of $\Aint'(\Tsp_\lambda W,\Dil_{d_\lambda}^{-1}\Phi;g)$ at $u$,
formed with $\tilde g$, is the integrand of $\Aint(R(\tilde
a_\lambda)W,\Phi;d_\lambda gd_\lambda^{-1})$ at $u_\lambda$, formed with
$\alpha_\lambda(\tilde g)$. Conjugation by $y_\lambda$ induces a
homeomorphism of $N_\wo\backslash N_\Xfl$
(\zcref[noname]{item:ch-e-flag}), which maps invariant measures to
invariant measures; let $C>0$ be such that the integral of
$F(y_\lambda uy_\lambda^{-1})$ for the quotient measure formed with
$\psi'$ is $C$ times the integral of $F(u)$ for the quotient measure
formed with $\psi$. The assertion follows.
\end{proof}

\begin{lemma}[Holomorphic sections]\label{lem:ch-holo}
Let $\sigma$ be an irreducible generic representation of $\GL_\Nd(\lf)$,
and let $W_s$ be a holomorphic section of $I(\sigma,s)$. For $\tilde
x\in\cG$, $R(\tilde x)W_s$ is a holomorphic section of $I(\sigma,s)$, and
$\Tsp_\lambda W_s$ is a holomorphic section of $I'(\sigma,s)$.
\end{lemma}

\begin{proof}
Since a holomorphic section is a finite sum of \stsec{} sections with
entire coefficients, we may assume that $W_s=W_0\nu^s$ is a \stsec{}
section. Let $\beta$ be either the map $x\mapsto x\tilde x$ or
$\alpha^\sharp_\lambda$, and let $r(x)=\nu(\beta(x))/\nu(x)$. For $\tilde
p$ in the preimage of $P$ we have $\nu(\beta(\tilde px))=\nu(\tilde
p)\,\nu(\beta(x))$, by \zcref[noname]{item:ch-e-levi} of
\zcref{lem:ch-elements} if $\beta=\alpha^\sharp_\lambda$, so that $r$ is
invariant under left multiplication by the preimage of $P$. Since $\nu$ is
right invariant under the preimage of $K^\sharp$, the function $r$ is right
invariant under the preimage of the open subgroup
$K^\sharp\cap\pr(\tilde x)K^\sharp\pr(\tilde x)^{-1}$, respectively
$K^\sharp\cap h_\lambda^{-1}K^\sharp h_\lambda$. Since $P\backslash\Gsh$ is
compact, $r$ takes finitely many values $c_1,\dots,c_k$. The sets
$\Omega_j=\{r=c_j\}$ are open, closed and left invariant under the preimage
of $P$, so that $W^{(j)}_0=\ind_{\Omega_j}\cdot(W_0\circ\beta)$ lies in
$I(\sigma,0)$, respectively in $I'(\sigma,0)$
(\zcref[noname]{item:ch-t-ind} of \zcref{prop:ch-transport}), and
$W_s\circ\beta=\sum_jc_j^s\,W^{(j)}_0\nu^s$.
\end{proof}

\begin{theorem}[Independence of the additive character]\label{thm:ch-transport}
The representation $\tau$ is \dgood{} for the character
$\psi'=\psi_\lambda$. The map $x\mapsto x\circ\Int(d_\lambda)$ is a
bijection from $\Wmod{\pi}{\psi_N}$ onto $\Wmod{\pi'}{\psi_{\lambda,N}}$,
and $\pi'\cong\pi\circ\Int(d_\lambda)$. Moreover $c'(\tau)=c(\tau)$.
\end{theorem}

\begin{proof}
\emph{Step 1: the descent maps.} Let $W\in I(\tau,\frac12)$, let $W_s$ be
the \stsec{} section through $W$, and let $\Phi\in\Sch(W^-)$. By
\zcref{lem:ch-holo}, applied to $\psi'$ and $\lambda^{-1}$, every \stsec{}
section of $I'(\tau,s)$ is of the form $\Tsp_\lambda V_s$ for a holomorphic
section $V_s$ of $I(\tau,s)$. By \zcref[noname]{item:ch-t-ind} of
\zcref{prop:ch-transport} and \zcref[noname]{item:si-int-cont} of
\zcref{sub:si-intertwining},
$\Mint'(s)\Tsp_\lambda V_s=\abs{\lambda}^{\dim\alg
U/2}\Tsp_\lambda\Mint(s)V_s$ as meromorphic functions of $s$, and the right
side is holomorphic at $s=\frac12$ by \zcref{rem:nt-holo}. Thus $\tau$
satisfies \zcref{item:nt-g-holo} of \zcref{def:nt-good} for $\psi'$. Since
$\Tsp_\lambda W_s$ is a holomorphic section through $\Tsp_\lambda W$,
\zcref{rem:nt-holo}, for $\psi'$ and for $\psi$, gives
$\Mint'(\frac12)\Tsp_\lambda W=\abs{\lambda}^{\dim\alg
U/2}\Tsp_\lambda\Mint(\frac12)W$. By \zcref{lem:ch-holo},
\zcref{rem:nt-holo} and the equivariance of $\Mint(s)$
(\zcref{sub:si-intertwining}), $R(\tilde
a_\lambda)\Mint(\frac12)W=\lim_{s\to1/2}\Mint(s)R(\tilde
a_\lambda)W_s=\Mint(\frac12)R(\tilde a_\lambda)W$. Hence
\zcref[noname]{item:ch-t-aint} of \zcref{prop:ch-transport}, with
$\sigma={}^\wS\tau$ and $s=-\frac12$, gives
\begin{equation}\label{eq:ch-D}
 \Dmap'\bigl(\Tsp_\lambda W,\Dil_{d_\lambda}^{-1}\Phi\bigr)(g)
 =C\,\abs{\lambda}^{\dim\alg U/2}\,\Dmap\bigl(R(\tilde a_\lambda)W,\Phi\bigr)
 (d_\lambda gd_\lambda^{-1})
 \qquad(g\in G).
\end{equation}
The maps $(W,\Phi)\mapsto(R(\tilde a_\lambda)W,\Phi)$ and
$(W,\Phi)\mapsto(\Tsp_\lambda W,\Dil_{d_\lambda}^{-1}\Phi)$ are bijections
from $I(\tau,\frac12)\times\Sch(W^-)$ onto $I(\tau,\frac12)\times\Sch(W^-)$
and onto $I'(\tau,\frac12)\times\Sch(W^-)$. Hence, by
\zcref{item:nt-g-model} of \zcref{def:nt-good} for $\psi$, the image of
$\Dmap'$ is the space of the functions $x\circ\Int(d_\lambda)$,
$x\in\Wmod{\pi}{\psi_N}$. The map $x\mapsto x\circ\Int(d_\lambda)$ is
injective, it satisfies $R(g)(x\circ\Int(d_\lambda))=(R(d_\lambda
gd_\lambda^{-1})x)\circ\Int(d_\lambda)$, and its image consists of functions
that transform under $N$ by $\psi_{\lambda,N}$
(\zcref[noname]{item:ch-e-target} of \zcref{lem:ch-elements}). Hence the
image of $\Dmap'$ is the $\psi_{\lambda,N}$-Whittaker model of the
irreducible generic representation $\pi\circ\Int(d_\lambda)$. Thus $\tau$
satisfies \zcref{item:nt-g-model} of \zcref{def:nt-good} for $\psi'$, its
descent $\pi'$ for $\psi'$ is isomorphic to $\pi\circ\Int(d_\lambda)$, and
$x\mapsto x\circ\Int(d_\lambda)$ is a bijection from $\Wmod{\pi}{\psi_N}$
onto $\Wmod{\pi'}{\psi_{\lambda,N}}$. Consequently
$\pi'^\vee\cong\pi^\vee\circ\Int(d_\lambda)$. A linear form on
$V_{\pi^\vee}$ transforms under $N$ by $\psi_{\lambda,N}^{-1}$ for
$\pi^\vee\circ\Int(d_\lambda)$ if and only if it transforms by
$\psi_N^{-1}$ for $\pi^\vee$. Hence $t\mapsto t\circ\Int(d_\lambda)$ is a
bijection from $\Wmod{\pi^\vee}{\psi_N^{-1}}$ onto
$\Wmod{\pi'^\vee}{\psi_{\lambda,N}^{-1}}$.

\emph{Step 2: the pairings.} Let $\delta>0$ be such that
$\int_Nf(d_\lambda ud_\lambda^{-1})\,du=\delta^{-1}\int_Nf(u)\,du$ for
$f\in L^1(N)$. Since conjugation by $d_\lambda$ preserves the Haar measure
of $G$ (\zcref[noname]{item:ch-e-target} of \zcref{lem:ch-elements}),
$\int_{N\backslash G}F(d_\lambda gd_\lambda^{-1})\,dg=\delta\int_{N\backslash
G}F(g)\,dg$ for the quotient measure, as one sees by applying the quotient
formula to $\phi(d_\lambda gd_\lambda^{-1})$. By \eqref{eq:nt-form-scaling},
the measures on $G$ and on $N$ formed with $\psi'$ are
$\abs{\lambda}^{\dim\alg G/2}dg$ and $\abs{\lambda}^{\dim\alg N/2}du$, so
that the quotient measure formed with $\psi'$ is
$\abs{\lambda}^{(\dim\alg G-\dim\alg N)/2}$ times the one formed with
$\psi$. Let $V_s$ be a holomorphic section of $I(\tau,s)$, let
$\Phi\in\Sch(W^-)$, let $t$ lie in $\Wmod{\pi^\vee}{\psi_N^{-1}}$, and put
$t'=t\circ\Int(d_\lambda)$. By \zcref{def:uf-shimura} and
\zcref[noname]{item:ch-t-aint} of \zcref{prop:ch-transport}, with
$\sigma=\tau$, for $\operatorname{Re}s$ large,
\[
 \ZshL{}'\bigl(t',\Tsp_\lambda V_s,\Dil_{d_\lambda}^{-1}\Phi;s\bigr)
 =C\,\abs{\lambda}^{(\dim\alg G-\dim\alg N)/2}\,\delta\,
  \ZshL\bigl(t,R(\tilde a_\lambda)V_s,\Phi;s\bigr).
\]
Both sides are meromorphic in $s$. By \zcref{lem:ch-holo} and
\zcref{rem:nt-holo}, the right side is holomorphic at $s=\frac12$, with
value $C\abs{\lambda}^{(\dim\alg G-\dim\alg N)/2}\delta\,\Bt(\Dmap(R(\tilde
a_\lambda)V_{1/2},\Phi),t)$, since $R(\tilde a_\lambda)V_s$ is a
holomorphic section through $R(\tilde a_\lambda)V_{1/2}$. Hence the left
side is holomorphic at $s=\frac12$. Let $\Bt'$ be the bilinear form on
$\Wmod{\pi'}{\psi_{\lambda,N}}\times
\Wmod{\pi'^\vee}{\psi_{\lambda,N}^{-1}}$ defined by
\begin{equation}\label{eq:ch-B}
 \Bt'\bigl(x\circ\Int(d_\lambda),t\circ\Int(d_\lambda)\bigr)
 =\abs{\lambda}^{-\dim\alg N/2}\,\delta\,\Bt(x,t)
\end{equation}
for $x\in\Wmod{\pi}{\psi_N}$ and $t\in\Wmod{\pi^\vee}{\psi_N^{-1}}$; the
form $\Bt'$ is well defined by Step~1, and is nonzero. By \eqref{eq:ch-D},
and since $\dim\alg G=\dim\alg U$ (\zcref{sub:dp-measures}), the value of
the left side at $s=\frac12$ is
$\Bt'(\Dmap'(\Tsp_\lambda V_{1/2},\Dil_{d_\lambda}^{-1}\Phi),t')$. By
Step~1, every \stsec{} section of $I'(\tau,s)$ is of the form
$\Tsp_\lambda V_s$, every element of $\Sch(W^-)$ is of the form
$\Dil_{d_\lambda}^{-1}\Phi$, and every element of
$\Wmod{\pi'^\vee}{\psi_{\lambda,N}^{-1}}$ is of the form $t'$. Thus $\tau$
satisfies \zcref{item:nt-g-pair} of \zcref{def:nt-good} for $\psi'$. The
representation $\tau$ is therefore \dgood{} for $\psi'$, and $\Bt'$ is its
descent pairing.

\emph{Step 3: the Whittaker forms.} Let $x$ and $t$ be as in
\eqref{eq:ch-B}. For $u\in N$ we have
$R(u)(x\circ\Int(d_\lambda))=(R(d_\lambda ud_\lambda^{-1})x)\circ
\Int(d_\lambda)$, and $N$ carries in $I'$ the measure
$\abs{\lambda}^{\dim\alg N/2}du$. By \eqref{eq:wc-stable}, \eqref{eq:ch-B}
and \zcref[noname]{item:ch-e-target} of \zcref{lem:ch-elements},
\begin{align*}
 I'\bigl(x\circ\Int(d_\lambda),t\circ\Int(d_\lambda)\bigr)
 &=\delta\stint_{N}\Bt\bigl(R(d_\lambda ud_\lambda^{-1})x,t\bigr)\,
   \psi_N(d_\lambda ud_\lambda^{-1})^{-1}\,du\\
 &=\stint_{N}\Bt\bigl(R(u)x,t\bigr)\,\psi_N(u)^{-1}\,du
 =I_\pi^{\Bt}(x,t),
\end{align*}
where the second equality is the change of variables
$u\mapsto d_\lambda^{-1}ud_\lambda$, which permutes the compact open
subgroups of $N$ and preserves the condition of being sufficiently large.
Since $(x\circ\Int(d_\lambda))(1)=x(1)$ and
$(t\circ\Int(d_\lambda))(1)=t(1)$, \eqref{eq:ls-constant} for $\psi'$ and
for $\psi$ gives $c'(\tau)\,x(1)\,t(1)=c(\tau)\,x(1)\,t(1)$. Choosing $x$
and $t$ with $x(1)t(1)\ne0$ gives $c'(\tau)=c(\tau)$.
\end{proof}

\begin{corollary}[Reduction to a character of \ordw{} zero]\label{cor:ch-order}
Suppose that the identity \eqref{eq:dp-local} holds for every character of
$\lf$ of \ordw{} zero and every representation of $\GL_\Nd(\lf)$ that is
\dgood{} for that character. Then \eqref{eq:dp-local} holds for $\psi$ and
$\tau$.
\end{corollary}

\begin{proof}
Let $\lambda\in\lf^\times$ with $v(\lambda)=-\ord(\psi)$. Since
$\psi_\lambda$ is trivial on a fractional ideal $\mathfrak f$ if and only
if $\psi$ is trivial on $\lambda\mathfrak f$, we have
$\ord(\psi_\lambda)=\ord(\psi)+v(\lambda)=0$. By \zcref{thm:ch-transport},
$\tau$ is \dgood{} for $\psi_\lambda$, its local constant for
$\psi_\lambda$ is $c(\tau)$, and its descent for $\psi_\lambda$ is
$\pi\circ\Int(d_\lambda)$, which has the same central character as $\pi$.
Hence the case of \ordw{} zero, applied to $\psi_\lambda$, gives
\eqref{eq:dp-local} for $\psi$.
\end{proof}

\section{The local identity in odd residue characteristic}\label{sec:od}

In this section $\lf$ is nonarchimedean of odd residue characteristic and
$\psi$ has \ordw{} zero. We prove the local identity \eqref{eq:dp-local}
in this case (\zcref{thm:od-main}). The proof is organized around two
explicit test objects: a Howe vector in the Whittaker model of $\tau$, and a
section of $I(\tau,s)$ built from it and supported on a small neighborhood
of the open orbit (\zcref{sub:od-test}). We first compute the Shimura
integral of these data (\zcref{prop:od-shimura}). We then compute the value
at $1$ of their descent (\zcref{prop:od-value}): a sequence of root
exchanges, carried out by Fourier inversion in the coordinates of the
descent integral (\zcref{sub:od-source}), reduces it to an integral over a
lower triangular part of the opposite Siegel radical, which is evaluated
directly (\zcref{sub:od-triangle}). The value
$\chi((-1)^\rk/2)\,\omega_{\pi}(-1_W)$ comes from the identity
$g_0^{-1}\iota(-1_W)g_0=m(c_01_\Nd)\wS$ of \zcref{lem:od-elements}, with
$c_0=(-1)^\rk/2$. The final step
(\zcref{sub:od-projector,sub:od-proof}) relates the computed Shimura
integral to the local Whittaker form, obtained by stable integration of
Shimura integrals with translated dual Whittaker vectors, and thereby
determines the local constant. The one-dimensionality of sufficiently
deep character spaces supplied by \cite{MR913667} identifies the descended
test vector with a character average of a fixed vector and justifies this
comparison (\zcref{prop:od-projector}).

\paragraph{Standing assumptions.} We keep the setting and the notation of
\zcref{sub:nt-good}. Throughout this section the residue characteristic of $\lf$
is odd, and $\psi$ has \ordw{} zero, that is, $\psi$ is trivial on $\cO$ and not on $\fp^{-1}$. We fix a uniformizer $\varpi$. Every additive coordinate on
$\lf$ carries the measure $d_\psi x$, for which $\cO$ has volume one. The space
$\Wsh$ has dimension $4\rk$.

We use the bases of \zcref{sub:si-coordinates}. Matrices of elements of
$\Gsh$ are taken with respect to the ordered basis
\begin{equation}\label{eq:od-basis}
 (x_1,\dots,x_\rk,\ e_1,\dots,e_\rk,\ e_{-\rk},\dots,e_{-1},\
  x_\rk^\vee,\dots,x_1^\vee)
 =(e^\sharp_1,\dots,e^\sharp_\Nd,e^\sharp_{-\Nd},\dots,e^\sharp_{-1}),
\end{equation}
and matrices of elements of $G=\Sp(W)$ with respect to
$(e_1,\dots,e_\rk,e_{-\rk},\dots,e_{-1})$. Besides $m(A)$ and $u(B)$ of
\zcref{sub:si-coordinates} we use, for $C\in\SymMat_\Nd(\lf)$,
\[
 \bar u(C)=\sm{1_\Nd}{0}{\antid{\Nd}C}{1_\Nd}\in\bar U ,
\]
and in $G$ the elements
\[
 m'(a)=\sm{a}{0}{0}{\invt{a}},\qquad
 n'(b)=\sm{1_\rk}{b\antid{\rk}}{0}{1_\rk},\qquad
 \bar n'(c)=\sm{1_\rk}{0}{\antid{\rk}c}{1_\rk}
\]
for $a\in\GL_\rk(\lf)$ and $b,c\in\SymMat_\rk(\lf)$. They generate the Siegel
parabolic subgroup $P_W=M_WU_W$ of $G$ that stabilizes $L_\rk$, and the
opposite unipotent radical $\bar U_W$. The group $N$ is
$m'(N_\rk)U_W$, where $N_\rk$ is the upper unitriangular subgroup of
$\GL_\rk$, and $\bar B_\rk$ denotes the lower triangular subgroup of $\GL_\rk$.

\subsection{The statement and the measures}\label{sub:od-statement}

The constant $c(\tau)$ is formed with the measure $\meas{\omega_G^{\st}}_\psi$ on
$G$ (\zcref{sub:nt-good}). The measure on $N$ does not affect $c(\tau)$ (\zcref{lem:dp-haar}); we fix this measure as follows.

\begin{definition}[The standard form on $N$]\label{def:od-forms}
Let $\omega_N^{\st}$ be the invariant form on $\alg N$ given by
$\bigwedge_{i<j}dz_{ij}\wedge\bigwedge_{i\le j}db_{ij}$ in the coordinates
$n'(b)m'(z)$, $z\in N_\rk$.
\end{definition}

The form $\omega_N^{\st}$ is invariant because
left and right translations act on the coordinates $(b,z)$ by affine maps
of determinant one: $n'(b_0)m'(z_0)\,n'(b)m'(z)=n'(b_0+z_0b\,{}^tz_0)m'(z_0z)$
and $\det z_0=1$.

\begin{definition}[Measures]\label{def:od-measures}
In this section $G$ and $N$ carry the measures $dg=\meas{\omega_G^{\st}}_\psi$
and $du=\meas{\omega_N^{\st}}_\psi$, and $N\backslash G$ the quotient measure.
The group $\GL_\rk(\lf)$ carries the measure $\abs{\det a}^{-\rk}\prod_{i,j}d_\psi
a_{ij}$, the group $N_\rk$ the measure $\prod_{i<j}d_\psi z_{ij}$, and
$N_\rk\backslash\GL_\rk(\lf)$ the quotient measure $d\dot a$. The measure on
$U$ is that of \zcref{sub:si-coordinates}, and the measure on
$N_{\wo}\backslash N_{\Xfl}$ is fixed in \zcref{def:od-cross}.
\end{definition}

\begin{lemma}[The standard measure]\label{lem:od-measure}
\leavevmode
\begin{enumerate}[label=\textup{(\alph*)},ref=\alph*]
\item\label{item:od-m-bruhat} For $\phi\in C_c(N\backslash G)$,
 \[
  \int_{N\backslash G}\phi(g)\,dg
  =\int_{N_\rk\backslash\GL_\rk(\lf)}\int_{\SymMat_\rk(\lf)}
   \phi\bigl(m'(a)\bar n'(c)\bigr)\,\abs{\det a}^{-\rk-1}\,dc\,d\dot a ,
 \]
 where $dc=\prod_{i\le j}d_\psi c_{ij}$.
\item\label{item:od-m-lower} Let $\bar B^1_\rk$ be the group of lower
 triangular matrices with diagonal entries in $\cO^\times$. The map
 $b\mapsto N_\rk b$ is a homeomorphism of $\bar B^1_\rk$ onto an open subset of
 $N_\rk\backslash\GL_\rk(\lf)$, under which $d\dot a$ corresponds to
 $\prod_{i\ge j}d_\psi b_{ij}$.
\end{enumerate}
\end{lemma}

\begin{proof}
\zcref[noname]{item:od-m-bruhat} The product map
$\varphi\colon U_W\times M_W\times\bar U_W\to G$ is an isomorphism onto an
open subvariety whose complement has measure zero. Write
$\varphi^*\omega_G^{\st}=F\,\omega_{U}\wedge\omega_M\wedge\omega_{\bar U}$,
where $\omega_U=\bigwedge db_{ij}$, $\omega_{\bar U}=\bigwedge dc_{ij}$
and $\omega_M=(\det a)^{-\rk}\bigwedge da_{ij}$ are invariant forms on the
three factors. Since $\omega_G^{\st}$ is left and right invariant, $F$ is
invariant under left translation of the first factor and right
translation of the third. Left translation by $m'(a_0)$ corresponds to
$(u,m,\bar u)\mapsto(m'(a_0)um'(a_0)^{-1},m'(a_0)m,\bar u)$, which
multiplies $\omega_U\wedge\omega_M\wedge\omega_{\bar U}$ by
$\det\restr{\Ad(m'(a_0))}{\Lie U_W}=(\det a_0)^{\rk+1}$, the action on $\Lie U_W$
being $b\mapsto a_0b\,{}^ta_0$. Hence
$F(u,m'(a),\bar u)=F(1,1,1)(\det a)^{-\rk-1}$. The differential of
$\varphi$ at $1$ is the sum map
$\Lie U_W\oplus\Lie M_W\oplus\Lie\bar U_W\to\Lie\alg G$, so that
$F(1,1,1)=\pm1$ by \zcref{def:dp-forms}. This gives
$dg=\abs{\det a}^{-\rk-1}\,db\,d_\psi a\,\abs{\det a}^{-\rk}\,dc$ on the image of
$\varphi$, in the coordinates $n'(b)m'(a)\bar n'(c)$. Writing
$a=z a'$ with $z\in N_\rk$ and integrating over $b$ and $z$ against
$du$ gives the assertion.

\zcref[noname]{item:od-m-lower} The product map $N_\rk\times\bar B_\rk\to\GL_\rk$
is an isomorphism onto an open subvariety, and as in
\zcref[noname]{item:od-m-bruhat} the Haar measure of $\GL_\rk(\lf)$ is
$dz\,d_rb$ there, where $d_rb$ is a right Haar measure on $\bar B_\rk(\lf)$.
In the coordinates $b_{ij}$, $i\ge j$, the right Haar measure is
$\prod_i\abs{b_{ii}}^{e_i}\prod_{i\ge j}d_\psi b_{ij}$ for certain integers
$e_i$, and the normalization at $b=1$ is the one of the coordinate
forms. On $\bar B^1_\rk$ the factor $\prod_i\abs{b_{ii}}^{e_i}$ is one.
\end{proof}

\begin{theorem}[The local identity in odd residue characteristic]\label{thm:od-main}
Suppose that the residue characteristic of $\lf$ is odd and that $\psi$ has
\ordw{} zero. Let $\tau$ be a \dgood{} representation of $\GL_\Nd(\lf)$, with
central character $\chi$ and descent $\pi$. Then
\[
 c(\tau)=\chi\bigl((-1)^\rk/2\bigr)\,\omega_{\pi}(-1_W).
\]
\end{theorem}

Since $\hilb{-1}{-1}_\lf=1$, this is the identity \eqref{eq:dp-local}. No
temperedness is needed. By \zcref{lem:dp-haar} the constant $c(\tau)$
does not depend on the measures on $N$ and on
$N_{\wo}\backslash N_{\Xfl}$; if $\omega_G^{\st}$ is replaced by
$a\,\omega_G^{\st}$ with $a\in \lf^\times$, the constant $c(\tau)$ is multiplied by $\abs{a}$.
The proof occupies the rest of this section and is completed in
\zcref{sub:od-proof}.

\subsection{Explicit test data: the Howe vector and the induced section}\label{sub:od-test}

In this subsection we construct the two explicit objects used in the
computation: a Howe vector $W_\lev$ in the Whittaker model of $\tau$
(\zcref{sub:od-howe}), and the test section $W^{\mathrm{test}}_{\lev,s}$ of
$I(\tau,s)$ (\zcref{sub:od-source-section}), which is built from $W_\lev$ by
means of congruence data in $\Gsh$ (\zcref{sub:od-data}).

\subsubsection{The Howe vector}\label{sub:od-howe}

Put $h_i=\Nd+1-2i$ for $1\le i\le \Nd$, so that $h_{\Nd+1-i}=-h_i$, and let
$H=\diag(h_1,\dots,h_\Nd)$. For $\lev\ge1$ put
\[
 K_{M,\lev}=\varpi^{-\lev H}\bigl(1+\fp^\lev\Mat_\Nd(\cO)\bigr)\varpi^{\lev H},
 \qquad
 \eta_\lev(a)=\psi\Bigl(\sum_{i<\Nd}a_{i,i+1}\Bigr)\quad(a\in K_{M,\lev}).
\]

\begin{lemma}[The groups $K_{M,\lev}$]\label{lem:od-km}
Let $\lev\ge1$.
\begin{enumerate}[label=\textup{(\alph*)},ref=\alph*]
\item\label{item:od-km-iw} $K_{M,\lev}$ is a compact open subgroup of
 $\GL_\Nd(\lf)$. For $i\ne j$ and $x\in\lf$, $1+xE_{ij}\in K_{M,\lev}$ if and
 only if $x\in\fp^{(1-h_i+h_j)\lev}$. The group $K_{M,\lev}$ is the product of
 its upper unitriangular part and of its lower triangular part
 $\bar B_{M,\lev}$, whose elements have diagonal entries in $1+\fp^\lev$ and
 entries in $\fp^\lev$ below the diagonal.
\item\label{item:od-km-char} $\eta_\lev$ is a character of $K_{M,\lev}$.
 It is equal to $\psi_{N_M}\circ m$ on the upper unitriangular part of
 $K_{M,\lev}$, and trivial on $\bar B_{M,\lev}$.
\end{enumerate}
\end{lemma}

\begin{proof}
\zcref[noname]{item:od-km-iw} The group $1+\fp^\lev\Mat_\Nd(\cO)$ is compact
and open, and conjugation by $\varpi^{-\lev H}$ multiplies the entry in
position $(i,j)$ by $\varpi^{-\lev(h_i-h_j)}$; this gives the first two
assertions. The group $1+\fp^\lev\Mat_\Nd(\cO)$ is the product of its upper
unitriangular part and of its lower triangular part, by Gauss elimination,
all pivots lying in $1+\fp^\lev$; conjugation by the diagonal matrix
$\varpi^{-\lev H}$ preserves both parts and the diagonal entries. Below the
diagonal, $h_i-h_j=-2(i-j)$, so that the entries of $\bar B_{M,\lev}$ there
lie in $\fp^{(1+2(i-j))\lev}\subseteq\fp^\lev$.

\zcref[noname]{item:od-km-char} Write $a=\varpi^{-\lev H}(1+Y)\varpi^{\lev H}$
and $a'=\varpi^{-\lev H}(1+Y')\varpi^{\lev H}$ with $Y,Y'\in
\fp^\lev\Mat_\Nd(\cO)$. Since $h_i-h_{i+1}=2$, we have
$a_{i,i+1}=\varpi^{-2\lev}Y_{i,i+1}$ and
$(aa')_{i,i+1}=\varpi^{-2\lev}(Y+Y'+YY')_{i,i+1}$. The entries of $YY'$ lie in
$\fp^{2\lev}$, and $\psi$ is trivial on $\cO$; hence
$\eta_\lev(aa')=\eta_\lev(a)\eta_\lev(a')$. The last assertions follow from the
formula for $\psi_{N_M}$ (\zcref{sub:si-coordinates}), and from
$a_{i,i+1}=0$ for lower triangular $a$.
\end{proof}

Recall the Whittaker model
$\Wmod{\tau}{\psi_{N_M}}$ of \zcref{sub:si-induced}. Fix $W_0$ in this model with $W_0(1)=1$, and for $\lev\ge1$ put
\[
 W_\lev(a)=\frac1{\vol(K_{M,\lev})}\int_{K_{M,\lev}}W_0(ab)\,
 \eta_\lev(b)^{-1}\,db\qquad(a\in\GL_\Nd(\lf)).
\]
Then $W_\lev\in\Wmod{\tau}{\psi_{N_M}}$ and $W_\lev(ab)=\eta_\lev(b)W_\lev(a)$
for $b\in K_{M,\lev}$. Let $\bar B_{\rk,\lev}$ be the set of the
$h\in\bar B_\rk$ with $h_{ii}\in1+\fp^\lev$ and $h_{ij}\in\fp^{(1+2i-2j)\lev}$
for $i>j$.

\begin{lemma}[Howe vectors]\label{lem:od-howe}
For all sufficiently large $\lev$, $W_\lev(1)=1$, and for $h\in\GL_\rk(\lf)$
\[
 W_\lev\bigl(\diag(h,1_\rk)\bigr)=\begin{cases}
  \psi\bigl(\sum_{i<\rk}z_{i,i+1}\bigr)&\text{if }h=zb\text{ with }z\in N_\rk,\
     b\in\bar B_{\rk,\lev},\\ 0&\text{if }h\notin N_\rk\bar B_{\rk,\lev},\end{cases}
\]
with $\bar B_{\rk,\lev}$ as above. Moreover
$\vol(\bar B_{\rk,\lev})=q^{-(\rk^2+e_\rk)\lev}$ for the measure
$\prod_{i\ge j}d_\psi b_{ij}$, where $e_\rk=\rk(\rk-1)(2\rk-1)/6$.
\end{lemma}

\begin{proof}
By \zcref{lem:od-km}, $K_{M,\lev}$ is the product of its upper
unitriangular part, on which $\eta_\lev$ is $\psi_{N_M}\circ m$, and of its
lower triangular part $\bar B_{M,\lev}$, on which $\eta_\lev$ is trivial and
whose elements have entries in $1+\fp^\lev$ on the diagonal and in $\fp^\lev$
below the diagonal. For large $\lev$, $W_0$ is right invariant under $\bar B_{M,\lev}$;
then $W_\lev(1)$ is the average over the upper part of
$W_0(u)\psi_{N_M}(u)^{-1}=W_0(1)$.

For the support we show by induction on $j$, $1\le j\le \rk$: if
$h\in\GL_j(\lf)$ and $W_\lev(\diag(h,1_{\Nd-j}))\ne0$, then
$h\in N_j\bar B_{j,\lev}$,
where $\bar B_{j,\lev}$ is defined as $\bar B_{\rk,\lev}$ with $j$ in place
of $\rk$. For $x\in \lf^j$ with $x_i\in\fp^{(1-2(j+1-i))\lev}$ the element
$c(x)=1_\Nd+\sum_{i\le j}x_iE_{i,j+1}$ lies in $K_{M,\lev}$, since
$1-h_i+h_{j+1}=1-2(j+1-i)$ (\zcref[noname]{item:od-km-iw} of
\zcref{lem:od-km}; the elements $1+x_iE_{i,j+1}$ commute), and
$\eta_\lev(c(x))=\psi(x_j)$. On the other hand
$\diag(h,1)c(x)=c(hx)\diag(h,1)$, with $c(hx)\in N_M$ and
$\psi_{N_M}(m(c(hx)))=\psi((hx)_j)$. Hence
$\psi((hx)_j-x_j)W_\lev(\diag(h,1))=W_\lev(\diag(h,1))$ for all such $x$. If
$W_\lev(\diag(h,1))\ne0$, then $\sum_i(h_{ji}-\delta_{ji})x_i\in\cO$ for all
such $x$, that is $h_{ji}-\delta_{ji}\in\fp^{(2(j+1-i)-1)\lev}=
\fp^{(1+2(j-i))\lev}$ for $1\le i\le j$. Write
$h=\sm{h'}{\beta}{\gamma}{h_{jj}}$ with $h'\in\Mat_{j-1}(\lf)$. Then
\[
 h=\sm{1}{\beta h_{jj}^{-1}}{0}{1}\diag\bigl(h'-\beta h_{jj}^{-1}\gamma,
   h_{jj}\bigr)\sm{1}{0}{h_{jj}^{-1}\gamma}{1},
\]
where the last two factors, extended by $1_{\Nd-j}$, lie in $\bar B_{M,\lev}$,
on which $W_\lev$ is right invariant, and the first lies in $N_M$. Hence
$W_\lev(\diag(h'-\beta h_{jj}^{-1}\gamma,1_{\Nd-j+1}))\ne0$, and by induction
$h'-\beta h_{jj}^{-1}\gamma\in N_{j-1}\bar B_{j-1,\lev}$; the displayed
factorization then shows $h\in N_j\bar B_{j,\lev}$. For $j=1$ the same
argument with $c(x)=1+xE_{12}$, $x\in\fp^{-\lev}$, shows $h\in1+\fp^\lev$.
The value for $h=zb$ follows from the left $(N_M,\psi_{N_M})$-equivariance
and from $W_\lev(\diag(b,1))=W_\lev(1)=1$, since $\diag(b,1_\rk)\in\bar
B_{M,\lev}$ for $b\in\bar B_{\rk,\lev}$.

The volume is $q^{-\lev(\rk+\sum_{i>j}(1+2(i-j)))}$, and
$\rk+\sum_{i>j}(1+2(i-j))=\frac{\rk(\rk+1)}2+\frac{\rk(\rk^2-1)}3=
\frac{\rk(\rk+1)(2\rk+1)}6=\rk^2+e_\rk$.
\end{proof}

\subsubsection{Ambient congruence data}\label{sub:od-data}

Let $\Lambda^\sharp$ be the $\cO$-span of the basis \eqref{eq:od-basis},
$K^\sharp_0=\Sp(\Lambda^\sharp)$, and $s_0\colon K^\sharp_0\to\Mp(\Wsh)$
the splitting of \zcref{prop:mp-hyperspecial} for this basis and $\psi$.
Let $\Lambda_W$ be the $\cO$-span of the $e_{\pm i}$, $K_0=\Sp(\Lambda_W)$,
and $s_0^W\colon K_0\to\Mp(W)$ the corresponding splitting. For $\lev\ge1$
let $K^\sharp_0(\lev)$ and $K_0(\lev)$ be the principal congruence
subgroups of level $\lev$, that is, the kernels of reduction modulo
$\fp^\lev$. They are pro-$p$ groups, $p$ being the residue
characteristic.

\begin{lemma}[Lifts]\label{lem:od-lifts}
\leavevmode
\begin{enumerate}[label=\textup{(\alph*)},ref=\alph*]
\item\label{item:od-l-prop} Let $\mathcal K$ be a pro-$p$ subgroup of
 $\Gsh$. There is a unique splitting $\mathcal K\to\Mp(\Wsh)$ over the inclusion. This splitting coincides with the canonical splitting on unipotent subgroups of $\mathcal K$, with $s_\psi$ on $\mathcal K\cap P$ and
 with $s_0$ on $\mathcal K\cap K^\sharp_0$. For $\tilde x\in\Mp(\Wsh)$
 over $x$, conjugation by $\tilde x$ maps the splitting of $\mathcal K$ to the splitting of $x\mathcal Kx^{-1}$. The same holds in $\Mp(W)$.
\item\label{item:od-l-weyl} $\widetilde\wS=s_0(\wS)$.
\item\label{item:od-l-iota} $\tilde\iota\circ s_0^W=s_0\circ\iota$ on $K_0$.
\item\label{item:od-l-wo} The constant $c(\tau)$ does not change if
 $\widetilde\wo$ is replaced by $-\widetilde\wo$. We may and do
 assume that $\widetilde\wo=s_0(\wo)$.
\end{enumerate}
\end{lemma}

\begin{proof}
\zcref[noname]{item:od-l-prop} The group $\mathcal K$ is contained in a
conjugate of $K^\sharp_0$ by an element of $\Gsh$, and $s_0$ transported by
conjugation (by any lift) gives a splitting of that conjugate; restrict this splitting to $\mathcal K$. Two splittings differ by a continuous homomorphism
$\mathcal K\to\mu_2$, which is trivial because $p$ is odd. The canonical
splitting of a unipotent subgroup, $s_\psi$ on $\mathcal K\cap P$ and
$s_0$ on $\mathcal K\cap K^\sharp_0$ are splittings of pro-$p$ groups,
hence restrictions of the unique one. The last assertion follows from
uniqueness.

\zcref[noname]{item:od-l-weyl} By \zcref{prop:mp-hyperspecial},
$s_0=s_\psi$ on $K^\sharp_0\cap P$, so that $s_0(m(T))=s_\psi(m(T))$.
By \zcref{lem:uf-weyl-global} and \eqref{eq:mp-rao-leray},
$\widetilde\wS=[\wS,\gamma((-1)^\rk,\psi_{1/2})]$ in Rao coordinates.
Since $\psi_{1/2}$ and $\psi_{a/2}$, $a\in\cO^\times$, have \ordw{} zero, $\gamma(\psi_{1/2})=1$ and
$\gamma(a,\psi_{1/2})=1$; hence $\beta_\psi(g)=1$ for every $g\in
K^\sharp_0$ with $\raox(g)\in\cO^\times$ (\eqref{eq:mp-beta}), and
$\widetilde\wS=[\wS,1]=[\wS,1]_\psi$. On the other hand
$s_0(\wS)=[\wS,\lambda_\psi(\wS)^{-1}]_\psi$, where
$\Wop(\wS)\ind_{L^-}=\lambda_\psi(\wS)\ind_{L^-}$, by
\zcref[noname]{item:mp-hs-exist} of \zcref{prop:mp-hyperspecial} and
\zcref{def:mp-weil}. In paired coordinates
$\wS=m(T)\wS_{\{1,\dots,\Nd\}}m(\antid{\Nd})$ (proof of \zcref{lem:dp-fourier}), and
$\Wop(\wS)=\Wop(m(T))\,\mathcal F\,\Wop(m(\antid{\Nd}))$
(\zcref{sub:mp-cover}). The three operators fix the indicator function of
$\cO^\Nd$: the outer two are substitutions by matrices in $\GL_\Nd(\cO)$,
and the Fourier transform of $\ind_{\cO^\Nd}$ is $\ind_{\cO^\Nd}$ for the
self-dual measure of a character of \ordw{} zero. Hence
$\lambda_\psi(\wS)=1$.

\zcref[noname]{item:od-l-iota} Both maps are splittings of $\iota(K_0)$.
By \zcref{prop:mp-block} and \zcref{sub:ds-embed}, $\tilde\iota\circ
s_0^W$ fixes $\ind_{\Lambda^\sharp\cap\Ambm}$, which is the tensor product
of the indicator functions of the lattices of $X^\vee$ and of $W^-$; so
does $s_0\circ\iota$. Two lifts of the same element that both fix a
nonzero vector coincide, since they differ by a sign and the
representation is genuine.

\zcref[noname]{item:od-l-wo} Replacing $\widetilde\wo$ by
$-\widetilde\wo$ multiplies $\Aint$ by $-1$, because the elements of
$I(\sigma,s)$ are genuine. Then $\Dmap$ and $\ZshL$ are both
multiplied by $-1$, the pairing $\Bt$ does not
change, and neither does $c(\tau)$, which is defined by $\Bt$ and the
evaluations at $1$ on the Whittaker spaces (\eqref{eq:ls-constant}).
Since $\wo\in K^\sharp_0$ (its matrix is a signed permutation matrix),
$s_0(\wo)$ is one of the two lifts.
\end{proof}

Recall the integers $h_i$ and the matrix $H$ of \zcref{sub:od-howe}. For
$t\in \lf^\times$ let
\[
 t^{\gS}=m\bigl(\diag(t^{h_1},\dots,t^{h_\Nd})\bigr)\in\Gsh .
\]
The element $t^{\gS}$ acts on $e^\sharp_{\pm i}$ by $t^{\pm h_i}$. Let
$\gS=\diag(h_1,\dots,h_\Nd,h_1,\dots,h_\Nd)$ be the corresponding element of
the Lie algebra, in the basis \eqref{eq:od-basis}. Let $\fnil$ be the
element of $\Lie\alg G^\sharp$ given by
\[
 \fnil e^\sharp_i=e^\sharp_{i+1},\quad \fnil e^\sharp_\Nd=0,\quad
 \fnil e^\sharp_{-i}=-e^\sharp_{-(i-1)},\quad \fnil e^\sharp_{-1}=0,
\]
for $1\le i<\Nd$, respectively $1<i\le \Nd$; that is, $\fnil=\diag(L_\Nd,-L_\Nd)$ with $L_\Nd=\sum_{i<\Nd}E_{i+1,i}$; this is the differential of $m$ at $L_\Nd$. Then $[\gS,\fnil]=-2\fnil$, so that
$\Ad(t^{\gS})\fnil=t^{-2}\fnil$.

For $\lev\ge1$ put
\[
 \Kc_\lev=\varpi^{-\lev\gS}K^\sharp_0(\lev)\,\varpi^{\lev\gS},\qquad
 \Kch_\lev(h)=\psi\bigl(\tfrac12\tr\bigl(\fnil(h-1)\bigr)\bigr)\quad(h\in\Kc_\lev),
\]
the trace being that of endomorphisms of $\Wsh$.

\begin{lemma}[The groups $\Kc_\lev$]\label{lem:od-kc}
Let $\lev\ge1$.
\begin{enumerate}[label=\textup{(\alph*)},ref=\alph*]
\item\label{item:od-k-box} $\Kc_\lev$ is a pro-$p$ open compact subgroup
 of $\Gsh$. We have $u(B)\in\Kc_\lev$ if and only if
 $B_{ij}\in\fp^{(2i+2j-4\rk-1)\lev}$, and $\bar u(C)\in\Kc_\lev$ if and only
 if $C_{ij}\in\fp^{(1+h_i+h_j)\lev}=\fp^{(4\rk+3-2i-2j)\lev}$, for all
 $i\le j$. Moreover $m(a)\in\Kc_\lev$ if and only if $a\in K_{M,\lev}$.
\item\label{item:od-k-iw} The product map
 $(\Kc_\lev\cap\bar U)\times(\Kc_\lev\cap M)\times(\Kc_\lev\cap U)
 \to\Kc_\lev$ is a bijection, and so is the product map in any other
 order of the three factors.
\item\label{item:od-k-char} $\Kch_\lev$ is a character of $\Kc_\lev$. This character is trivial on $\Kc_\lev\cap U$ and on $\Kc_\lev\cap\bar U$, and
 $\Kch_\lev(m(a))=\eta_\lev(a)$ for $a\in K_{M,\lev}$.
\item\label{item:od-k-w} $\wS$ normalizes $\Kc_\lev$, and
 $\Kch_\lev(\wS h\wS^{-1})=\Kch_\lev(h)$.
\end{enumerate}
\end{lemma}

\begin{proof}
\zcref[noname]{item:od-k-box} $K^\sharp_0(\lev)$ is pro-$p$ and open, and
conjugation by $\varpi^{-\lev\gS}$ multiplies the matrix entry in position
$(\alpha,\beta)$ by $\varpi^{-\lev(\gS_\alpha-\gS_\beta)}$. The entry of
$u(B)$ that carries $B_{ij}$ is in position $(i,4\rk+1-j)$, where
$\gS_\alpha-\gS_\beta=h_i-h_{\Nd+1-j}=h_i+h_j=4\rk+2-2i-2j$; the entry of
$\bar u(C)$ that carries $C_{ij}$ has $\gS_\alpha-\gS_\beta=-(h_i+h_j)$.
An element of $\Kc_\lev$ has entries in $\fp^{\lev(1-\gS_\alpha+\gS_\beta)}$
off the diagonal, which gives the boxes. The last assertion
holds because $\varpi^{\lev\gS}=m(\varpi^{\lev H})$, and $m(a)\in
K^\sharp_0(\lev)$ if and only if $a\in1+\fp^\lev\Mat_\Nd(\cO)$.

\zcref[noname]{item:od-k-iw} $K^\sharp_0(\lev)$ has these Iwahori
factorizations with respect to $P$ and the opposite parabolic subgroup,
and $\varpi^{\lev\gS}\in M$ normalizes $U$, $M$ and $\bar U$.

\zcref[noname]{item:od-k-char} Let $h=\varpi^{-\lev\gS}(1+X)\varpi^{\lev\gS}$
and $h'=\varpi^{-\lev\gS}(1+X')\varpi^{\lev\gS}$ with $1+X,1+X'\in
K^\sharp_0(\lev)$. Since $\Ad(\varpi^{\lev\gS})\fnil=\varpi^{-2\lev}\fnil$,
$\tr(\fnil(h-1))=\varpi^{-2\lev}\tr(\fnil X)$, and
$\tr(\fnil(hh'-1))=\varpi^{-2\lev}\tr(\fnil(X+X'+XX'))$. The entries of
$XX'$ lie in $\fp^{2\lev}$, and $\fnil$ has integral entries; since $2$ is
a unit and $\psi$ is trivial on $\cO$, $\Kch_\lev(hh')=\Kch_\lev(h)
\Kch_\lev(h')$. The matrix $\fnil$ is block diagonal for the decomposition
$\Wsh=\Ambp\oplus\Ambm$, while $u(B)-1$ and $\bar u(C)-1$ are off
diagonal; hence the traces vanish. For $a\in K_{M,\lev}$,
$\tr(\fnil(m(a)-1))=\tr(L_\Nd(a-1))-\tr(L_\Nd(\invt{a}-1))
=\sum_i(a_{i,i+1}-(a^{-1})_{i,i+1})$. Write $a=\varpi^{-\lev H}(1+Y)
\varpi^{\lev H}$ with $Y\in\fp^\lev\Mat_\Nd(\cO)$. Then $a^{-1}=2-a+(a-1)^2a^{-1}$
and the entry $(i,i+1)$ of $(a-1)^2a^{-1}=\varpi^{-\lev H}Y^2(1+Y)^{-1}
\varpi^{\lev H}$ is $\varpi^{-2\lev}$ times an element of $\fp^{2\lev}$.
Hence $\frac12\tr(\fnil(m(a)-1))\in\sum_ia_{i,i+1}+\cO$.

\zcref[noname]{item:od-k-w} The matrix of $\wS$ is $\sm0TT0$ with $T$
diagonal; hence $\wS$ commutes with $\gS=\diag(H,H)$, and
$\wS\fnil\wS^{-1}=\diag(-TL_\Nd T,TL_\Nd T)=\fnil$ since $TL_\Nd T=-L_\Nd$. Moreover
$\wS\in K^\sharp_0$ normalizes $K^\sharp_0(\lev)$.
\end{proof}

By \zcref[noname]{item:od-l-prop} of \zcref{lem:od-lifts}, $\Kc_\lev$ and
its conjugates have unique splittings into the metaplectic group. We
regard them as subgroups of $\Mp(\Wsh)$ in this way, and use the same
convention for the pro-$p$ subgroups of $G$ below.

\paragraph{The coordinate subgroup.} For $\beta\in\Mat_\rk(\lf)$ and
$\delta\in\SymMat_\rk(\lf)$ put
\[
 a(\beta,\delta)=m\Bigl(\sm{1_\rk}{\beta}{0}{1_\rk}\Bigr)\,
 u\Bigl(\sm{\delta}{0}{0}{0}\Bigr)\in\Gsh .
\]
The element $a(\beta,\delta)$ fixes $X$ and $W^-$, and
\begin{equation}\label{eq:od-cross-action}
 a(\beta,\delta)e_j=e_j+\sum_i\beta_{ij}x_i,\qquad
 a(\beta,\delta)x_j^\vee=x_j^\vee+\sum_i\delta_{ij}x_i-\sum_i\beta_{ji}e_{-i}
 \qquad(1\le j\le \rk).
\end{equation}
The last term is forced by $\sfsh{a e_i}{a x_j^\vee}=0$. The map $a$ is a
homomorphism of algebraic groups from the vector group
$\Mat_\rk\times\SymMat_\rk$ to the symplectic group of $\Wsh$, that is,
\begin{equation}\label{eq:od-cross-hom}
 a(\beta,\delta)\,a(\beta',\delta')=a(\beta+\beta',\delta+\delta'):
\end{equation}
by \eqref{eq:od-cross-action}, both sides act in the same way on the basis,
since $\beta$ maps $L_\rk$ into $X$, which both factors fix.

\paragraph{The elements $g_*$ and $g_0$.} Put
\[
 \epsilon=a(1_\rk,0)=m\Bigl(\sm{1_\rk}{1_\rk}{0}{1_\rk}\Bigr),\qquad g_*=\wo\,\epsilon .
\]
Let $Z_0\in\SymMat_\Nd(\lf)$ be the matrix with $(Z_0)_{i,\Nd+1-i}=
(Z_0)_{\Nd+1-i,i}=(-1)^{\rk-i}/2$ for $1\le i\le \rk$ and all other entries zero,
and put $g_0=g_*^{-1}u(Z_0)$. Let $E=\diag((-1)^{\rk-1},(-1)^{\rk-2},\dots,-1,1)$
and $\check E=\antid{\rk}E\antid{\rk}$. In blocks of size $\rk$ for the basis
\eqref{eq:od-basis},
\begin{equation}\label{eq:od-g0}
 g_0=\begin{pmatrix}-1_\rk&0&\frac12E&0\\ 1_\rk&0&\frac12E&0\\
  0&-\check E&0&\frac12 1_\rk\\ 0&-\check E&0&-\frac121_\rk\end{pmatrix},
\end{equation}
as one checks from \zcref{def:uf-wo}. Put
$c_0=(-1)^\rk/2$, and let $\gS_D$ be the diagonal element of the Lie algebra
that acts on $x_i$ and $e_i$ by $h_i$ and on $e_{-i}$ and $x_i^\vee$ by
$-h_i$ ($1\le i\le \rk$). Let $\ynil\in\Lie\alg G$ be given by
\[
 \ynil e_i=e_{i+1}\ (i<\rk),\quad \ynil e_\rk=-e_{-\rk},\quad
 \ynil e_{-i}=-e_{-(i-1)}\ (i>1),\quad \ynil e_{-1}=0,
\]
and $\fnil_X\in\Lie\alg G^\sharp$ by $\fnil_Xx_i=x_{i+1}$ ($i<\rk$),
$\fnil_Xx_\rk=x_\rk^\vee$, $\fnil_Xx_i^\vee=-x_{i-1}^\vee$ ($i>1$),
$\fnil_Xx_1^\vee=0$, and $\fnil_X=0$ on $W$.

\begin{lemma}[The elements $g_*$ and $g_0$]\label{lem:od-elements}
\leavevmode
\begin{enumerate}[label=\textup{(\alph*)},ref=\alph*]
\item\label{item:od-e-int} $g_*$, $g_0$, $u(Z_0)$ and $m(c_01_\Nd)$ lie in
 $K^\sharp_0$, and $u(Z_0)$ commutes with $\gS$.
\item\label{item:od-e-S} $g_0\gS g_0^{-1}=\gS_D$ and
 $g_0\fnil g_0^{-1}=\iota(\ynil)+\fnil_X$.
\item\label{item:od-e-central} $g_0^{-1}\iota(-1_W)\,g_0=m(c_01_\Nd)\,\wS$,
 and $\wS^2=1$.
\item\label{item:od-e-pa} For $h\in\GL_\rk(\lf)$,
 $\wo\,\iota(m'(h))\,\wo^{-1}=m(\diag(h,1_\rk))$.
\item\label{item:od-e-z} For $C=\sm{A}{B}{{}^tB}{D}\in\SymMat_\Nd(\lf)$ with
 $A,D\in\SymMat_\rk(\lf)$,
 \[
  g_*^{-1}\bar u(C)g_*=a\bigl(\beta(C),\delta(C)\bigr)\,\iota\bigl(\bar n'(A)\bigr),
 \]
 where
 \[
  \beta(C)_{ij}=(-1)^{\rk-i}B_{j,\rk+1-i},\qquad
  \delta(C)_{ij}=-(-1)^{i+j}D_{\rk+1-i,\rk+1-j}.
 \]
 In particular $\beta(C)_{\rk j}=C_{j,\rk+1}$ and $\delta(C)_{\rk\rk}=-C_{\rk+1,\rk+1}$,
 and $C\mapsto(A,\beta(C),\delta(C))$ is a linear bijection
 $\SymMat_\Nd(\lf)\to\SymMat_\rk(\lf)\times\Mat_\rk(\lf)\times\SymMat_\rk(\lf)$ that maps
 coordinates to coordinates up to sign.
\end{enumerate}
\end{lemma}

\begin{proof}
All assertions are identities between explicit matrices. The matrix of
$\wo$ is a signed permutation matrix (\zcref{def:uf-wo}), $\epsilon$ and
$u(Z_0)$ are unipotent with entries in $\{0,1,\pm\frac12\}$, and $2$ is a
unit; this gives \zcref[noname]{item:od-e-int}, the commutation following
from the fact that $u(Z_0)-1$ has nonzero entries only in the positions
$(i,\Nd+i)$, where $\gS_\alpha=\gS_\beta=h_i$. The remaining identities
follow by block multiplication from \eqref{eq:od-g0},
\zcref{def:uf-wo}, \eqref{eq:od-cross-action} and the matrices of
$\iota(-1_W)=\diag(1_\rk,-1_\rk,-1_\rk,1_\rk)$ and $\wS=\sm0TT0$. For
\zcref[noname]{item:od-e-pa}: $\wo\iota(m'(h))\wo^{-1}$ maps
$x_i=\wo e_i$ to $\wo he_i=\sum_jh_{ji}x_j$ and fixes $W=\wo(X\oplus
X^\vee)$. For \zcref[noname]{item:od-e-S} we note that $\iota(\ynil)+\fnil_X$
is the matrix
\[
 \begin{pmatrix}L_\rk&0&0&0\\0&L_\rk&0&0\\0&-E_{1\rk}&-L_\rk&0\\E_{1\rk}&0&0&-L_\rk
 \end{pmatrix}
\]
in blocks of size $\rk$, and the identity to be checked is
$(\iota(\ynil)+\fnil_X)g_0=g_0\fnil$. (These identities were also checked
by computer algebra for $\rk\le4$.)
\end{proof}

\begin{remark}\label{rem:od-elements}
By
\zcref[noname]{item:od-e-S} of \zcref{lem:od-elements}, $g_0$ conjugates
the grading $\gS$, for which $\fnil$ has weight $-2$, to the grading
$\gS_D$, and the nilpotent element $\fnil$ to a nilpotent element whose
component on $W$ is the element $\ynil$ that defines the character
$\psi_N$ (\zcref{lem:od-target} below).
\end{remark}

\subsubsection{The test section}\label{sub:od-source-section}

\paragraph{The section $W^\triangle_\lev$.} Put $\alpha_\lev=q^{\rk(2\rk+1)\lev}$.
For $s\in\C$ let $W^\triangle_{\lev,s}$ be the function on $\Mp(\Wsh)$
that vanishes outside $\widetilde P\widetilde\wS\Kc_\lev$ and satisfies
\[
 W^\triangle_{\lev,s}(u\,\tilde m\,\widetilde\wS\,h)=\delta_P(m(a))^{1/2}
 \abs{\det a}^s\,\kappa_\psi(\tilde m)\,\alpha_\lev\,\Kch_\lev(h)\,W_\lev(a)
\]
for $u\in U$, $\tilde m$ over $m(a)$ and $h\in\Kc_\lev$.

\begin{lemma}[The section $W^\triangle_\lev$]\label{lem:od-wt}
For large $\lev$, $W^\triangle_{\lev,s}$ is well defined, is a holomorphic section of $I(\tau,s)$ and satisfies
$W^\triangle_{\lev,s}(xh)=\Kch_\lev(h)W^\triangle_{\lev,s}(x)$ for
$h\in\Kc_\lev$, and $j_\lev^\triangle:=\Mint(\frac12)W^\triangle_{\lev,1/2}$
satisfies $j^\triangle_\lev(xh)=\Kch_\lev(h)j^\triangle_\lev(x)$ and
$j_\lev^\triangle(1)=1$.
\end{lemma}

\begin{proof}
If $u\tilde m\widetilde\wS h=u'\tilde m'\widetilde\wS h'$, then
$p=(u'\tilde m')^{-1}u\tilde m=\widetilde\wS h'h^{-1}\widetilde\wS^{-1}$
lies over an element of $P\cap\wS\Kc_\lev\wS^{-1}=P\cap\Kc_\lev$
(\zcref{lem:od-kc}), and $p$ is the lift of that element given by the
splitting of $\Kc_\lev$, by \zcref[noname]{item:od-l-prop} of
\zcref{lem:od-lifts}. Write its projection as $m(b)u_1$; then
$b\in K_{M,\lev}$, $\delta_P(m(b))=\abs{\det b}=1$, $\kappa_\psi(p)=1$ (since
$p=s_\psi(m(b)u_1)$), $W_\lev(ab)=\eta_\lev(b)W_\lev(a)=\Kch_\lev(m(b))W_\lev(a)$, and
$\Kch_\lev(h')=\Kch_\lev(\wS^{-1}p\wS)\Kch_\lev(h)=\Kch_\lev(m(b))\Kch_\lev(h)$
by \zcref{lem:od-kc}. Hence the two expressions agree. The set
$P\wS\Kc_\lev$ is open, and closed since its image in $P\backslash\Gsh$
is compact; the function is smooth, genuine and left $U$-invariant, and
its inducing Whittaker functions are multiples of $W_\lev$, so that the function lies in $I(\tau,s)$. Every element of the support can be written uniquely as
$x=u\tilde m\widetilde\wS h$ with $h\in\Kc_\lev\cap U$, by the Iwahori
factorization of $\Kc_\lev$, and then $\nu(x)=\abs{\det a}\,\nu(\wS h)$. The
function $h\mapsto\nu(\wS h)$ is locally constant on the compact group
$\Kc_\lev\cap U$ and takes finitely many values $c_1,\dots,c_r$. Hence
$W^\triangle_{\lev,s}=\sum_jc_j^{-s}\,(W^\triangle_{\lev,0}\ind_{\Omega_j})\,
\nu^s$, where $\Omega_j$ is the open and closed set of the
$u\tilde m\widetilde\wS h$ with $\nu(\wS h)=c_j$; that is, $W^\triangle_{\lev,s}$ is a holomorphic section (\zcref{sub:si-induced}). This section is not a standard section in general.
The right equivariance holds by construction, and passes to $j^\triangle_\lev$ by the equivariance of $\Mint$
(\zcref{sub:si-intertwining}).

By \eqref{eq:si-raw}, $(\Mint(s)W^\triangle_{\lev,s})(1)=\int_{U}
W^\triangle_{\lev,s}(\widetilde\wS u)\,du$. If $\wS u\in P\wS\Kc_\lev$, then
$u\in\wS^{-1}P\wS\Kc_\lev=\bar P\Kc_\lev$, where $\bar P$ is the
opposite parabolic subgroup; by the Iwahori factorization of $\Kc_\lev$ and
the uniqueness of the decomposition in $\bar PU$, this means $u\in
U\cap\Kc_\lev$. There the integrand is $\alpha_\lev$. By
\zcref[noname]{item:od-k-box} of \zcref{lem:od-kc}, the volume of
$U\cap\Kc_\lev$ is $q^{-\lev\sum_{i\le j}(2i+2j-4\rk-1)}$, and
$\sum_{i\le j}(2i+2j-4\rk-1)=\Nd(\Nd+1)^2-\frac{(4\rk+1)\Nd(\Nd+1)}2=\frac{\Nd(\Nd+1)}2
=\rk(2\rk+1)$. Hence the integral is $1$ for every $s$, and so is its value at
$s=\frac12$ (\zcref{item:nt-g-holo} of \zcref{def:nt-good}).
\end{proof}

\paragraph{The translated test sections.} Put
\[
 W^{\mathrm{test}}_{\lev,s}=R\bigl(s_0(g_0\wS)\bigr)W^\triangle_{\lev,s},
 \qquad j^{\mathrm{test}}_\lev=R\bigl(s_0(g_0\wS)\bigr)j^\triangle_\lev
 =\Mint(\tfrac12)W^{\mathrm{test}}_{\lev,1/2},
\]
where $R$ denotes right translation. The section
$W^{\mathrm{test}}_{\lev,s}$ is the test section used throughout the
computation; its transformation law and its values are given in
\zcref{lem:od-src} below.

\subsection{Descent coordinates and the Shimura integral}\label{sub:od-shimura}

We now introduce the coordinates of the descent integral and the congruence
data in $G$ that are needed to evaluate the Shimura integral of the test
section (\zcref{prop:od-shimura}).

\subsubsection{\texorpdfstring{Coordinates on $N_{\wo}\backslash N_{\Xfl}$}{Coordinates on the descent quotient}}\label{sub:od-cross}

\begin{definition}[The cross group]\label{def:od-cross}
The \emph{cross group} $A_\Xfl=\{a(\beta,\delta)\}$ is the image on
$\lf$-points of the homomorphism $a$ of \zcref{sub:od-data}; by
\eqref{eq:od-cross-hom} it is an abelian unipotent subgroup of $\Gsh$. The
group $N_{\wo}\backslash N_{\Xfl}$ is given the measure that corresponds to
$d\beta\,d\delta=\prod_{i,j}d_\psi\beta_{ij}\prod_{i\le j}d_\psi
\delta_{ij}$ under the bijection of
\zcref[noname]{item:od-c-dec} of \zcref{lem:od-cross}.
\end{definition}

\begin{lemma}[The cross group]\label{lem:od-cross}
\leavevmode
\begin{enumerate}[label=\textup{(\alph*)},ref=\alph*]
\item\label{item:od-c-hom} The cross group $A_\Xfl$ is contained in
 $N_\Xfl$.
\item\label{item:od-c-dec} The product map $N_{\wo}\times A_{\Xfl}\to
 N_{\Xfl}$ is a homeomorphism. Hence $a\mapsto N_{\wo}a$ is a
 homeomorphism $A_{\Xfl}\to N_{\wo}\backslash N_{\Xfl}$, and the
 measure of \zcref{def:od-cross} is a right $N_{\Xfl}$-invariant
 measure.
\item\label{item:od-c-heis} $j_\Xfl(a(\beta,\delta))=\bigl(-\sum_j\beta_{\rk j}
 e_{-j},\ \tfrac12\delta_{\rk\rk}\bigr)$ and $\psi_{N_\Xfl}(a(\beta,\delta))=1$.
\item\label{item:od-c-eps} For $h\in\GL_\rk(\lf)$,
 $\iota(m'(h))\,a(\beta,\delta)\,\iota(m'(h))^{-1}=a(\beta h^{-1},\delta)$;
 conjugation by $\iota(m'(h))$ preserves $N_{\wo}$, and multiplies the measure of \zcref{def:od-cross} by $\abs{\det h}^{-\rk}$.
\end{enumerate}
\end{lemma}

\begin{proof}
\zcref[noname]{item:od-c-hom} Every $a(\beta,\delta)$ fixes $X$ and acts
trivially on $X^\perp/X$, hence lies in $N_\Xfl$.

\zcref[noname]{item:od-c-dec} Let $u\in N_{\Xfl}$, and let $u_X$ be its
restriction to $X$. For $w\in W$ we have $uw\in w+X$; write
$ue_j=e_j+\gamma e_j$ with $\gamma\in\Hom(L_\rk,X)$, and let $\beta$ be the
matrix of $u_X^{-1}\gamma$. Then $u'=u\,a(\beta,0)^{-1}$ fixes $L_\rk$:
$u'e_j=u(e_j-\beta e_j)=e_j+\gamma e_j-u_X\beta e_j=e_j$. Write
$u'x_j^\vee=\xi_j+\eta_j+x'_j$ with $\xi_j\in X$, $\eta_j\in W$, $x'_j\in
X^\vee$. Since $u'$ fixes $L_\rk$, $\sfsh{u'x_j^\vee}{e_i}=\sfsh{x_j^\vee}{e_i}=0$,
so that $\eta_j\in L_\rk^\perp\cap W=L_\rk$. Since $u'$ preserves $X$ and
$X^\perp$, we have $x'_j={}^tu_X^{-1}x_j^\vee$ in the dual basis. Let
$\delta$ be the matrix of the map $x_j^\vee\mapsto u_X^{-1}\xi_j$ from
$X^\vee$ to $X$. From $\sfsh{u'x_i^\vee}{u'x_j^\vee}=0$ and
$\sfsh{\eta_i}{\eta_j}=0$ we get $\sfsh{\xi_i}{x'_j}=\sfsh{\xi_j}{x'_i}$, that is
$\delta_{ji}=\delta_{ij}$. Then $u''=u'a(0,\delta)^{-1}$ fixes $L_\rk$ and
maps $x_j^\vee$ to $\eta_j+x'_j\in L_\rk\oplus X^\vee$; by
\zcref[noname]{item:uf-o-stab} of \zcref{lem:uf-orbit}, $u''\in N_{\wo}$.
Thus $u=u''a(\beta,\delta)$. Conversely, if $a(\beta,\delta)\in N_{\wo}$, then $a(\beta,\delta)$ fixes $L_\rk$, so that $\beta=0$, and maps $X^\vee$ into
$X^\vee\oplus L_\rk$, so that $\delta=0$. The maps $u\mapsto\beta,\delta$
are polynomial. The quotient measure of a right invariant measure on
$N_{\wo}\backslash N_{\Xfl}$ transported to $A_{\Xfl}$ is right
invariant under $A_{\Xfl}$, hence a Haar measure, and conversely.

\zcref[noname]{item:od-c-heis} By \eqref{eq:od-cross-action}, in the
quotient $Q_\Xfl$ of \zcref{sub:ds-heis}, with $e$ and $f$ the images of
$x_\rk$ and $x_\rk^\vee$, we have $a(\beta,\delta)f=f-\sum_j\beta_{\rk j}e_{-j}
+\delta_{\rk\rk}e$. This gives $j_\Xfl$ by \zcref{lem:ds-heis}. Since
$a(\beta,\delta)$ fixes $X$, all $u_{i,i+1}$ vanish.

\zcref[noname]{item:od-c-eps} The element $\iota(m'(h))$ fixes $X\oplus
X^\vee$ and acts on $L_\rk$ by $h$, which gives the formula by \eqref{eq:od-cross-action}. The element $\iota(m'(h))$ preserves $\Lambda=L_\rk$ and $X^\vee\oplus L_\rk$, hence normalizes $\alg N_\wo$
(\zcref[noname]{item:uf-o-stab} of \zcref{lem:uf-orbit}). The map
$\beta\mapsto\beta h^{-1}$ of $\Mat_\rk(\lf)$ has determinant $(\det h)^{-\rk}$.
\end{proof}

\begin{lemma}[The descent integral in cross coordinates]\label{lem:od-cross-int}
Let $\sigma$ be an irreducible generic representation of $\GL_\Nd(\lf)$,
$W\in I(\sigma,s)$ and $\Phi\in\Sch(W^-)$. Then
\[
 \Aint(W,\Phi;1)=\int_{\Mat_\rk(\lf)\times\SymMat_\rk(\lf)}
  W\bigl(\widetilde\wo\,a(\beta,\delta)\bigr)\,\psi\bigl(-\tfrac12\delta_{\rk\rk}\bigr)\,
  \Phi\Bigl(e_{-\rk}-\sum_j\beta_{\rk j}e_{-j}\Bigr)\,d\beta\,d\delta ,
\]
the integrand being a compactly supported locally constant function.
\end{lemma}

\begin{proof}
This is \zcref{def:uf-local} at $g=1$, written with the representatives
$a(\beta,\delta)$ of \zcref[noname]{item:od-c-dec} of \zcref{lem:od-cross}.
By \zcref[noname]{item:od-c-heis} of the same lemma and
\eqref{eq:mp-schroedinger} for $\psi^{-1}$, the element
$j_\Xfl(a(\beta,\delta))=(y,t)$ with $y\in W^-$ acts in
$\sigma_{\psi^{-1}}$ by $\varphi\mapsto\psi(-t)\varphi(\cdot+y)$, and the
flag character is trivial on $A_\Xfl$. Compact support is
\zcref[noname]{item:uf-l-conv} of \zcref{lem:uf-local}.
\end{proof}

\subsubsection{Congruence data for the descent}\label{sub:od-target}

We construct compatible congruence subgroups and characters on the
ambient group and on $G=\Sp(W)$, together with a Schwartz function fixed
by the chosen lifts of the subgroup of $G$. These data ensure that the
descended test vector transforms under $\Kc'_\lev$ by $\Kch'_\lev$
(\zcref{prop:od-value}).

For $\lev\ge1$ put
\[
 \Kc^D_\lev=g_0\Kc_\lev g_0^{-1},\qquad
 \Kch^D_\lev(h)=\Kch_\lev(g_0^{-1}hg_0)\quad(h\in\Kc^D_\lev),
\]
\[
 \Kc'_\lev=\{g\in G:\iota(g)\in\Kc^D_\lev\},\qquad
 \Kch'_\lev(g)=\Kch^D_\lev(\iota(g)),
\]
and let
\[
 L_\lev=\bigoplus_{i=1}^\rk\fp^{h_i\lev}e_{-i}\subset W^-,\qquad
 \Phi_\lev=q^{\rk^2\lev/2}\,\ind_{L_\lev}\in\Sch(W^-).
\]
Note that $\sum_{i=1}^\rk h_i=\rk^2$, so that $\vol(L_\lev)=q^{-\rk^2\lev}$. For
$c\in \lf^\rk$ put $c^+=a\bigl(\sum_jc_jE_{\rk j},0\bigr)=m\bigl(1_\Nd+\sum_jc_j
E_{\rk,\rk+j}\bigr)$. For $1\le d<\rk$ and $y\in \lf^{\rk-d}$ let $Y_d(y)\in\Mat_\rk(\lf)$
have the entries $Y_d(y)_{j,j+d}=y_j$ ($1\le j\le \rk-d$) and zeros
elsewhere, and put $y_d(y)=m\bigl(\sm{1_\rk}{0}{Y_d(y)}{1_\rk}\bigr)$.

\begin{lemma}[The groups $\Kc^D_\lev$]\label{lem:od-kd}
Let $\lev\ge1$.
\begin{enumerate}[label=\textup{(\alph*)},ref=\alph*]
\item\label{item:od-d-conj} $\Kc^D_\lev=\varpi^{-\lev\gS_D}K^\sharp_0(\lev)
 \varpi^{\lev\gS_D}$, and $\Kch^D_\lev(h)=\psi(\frac12\tr((\iota(\ynil)+
 \fnil_X)(h-1)))$. Moreover $g_*\Kc^D_\lev g_*^{-1}=\Kc_\lev$.
\item\label{item:od-d-z} For $C\in\SymMat_\Nd(\lf)$, the element
 $g_*^{-1}\bar u(C)g_*$ lies in $\Kc^D_\lev$ if and only if $\bar u(C)\in
 \Kc_\lev$, and then $\Kch^D_\lev(g_*^{-1}\bar u(C)g_*)=\psi(-\frac12
 C_{\rk+1,\rk+1})$. More generally
 $\Kch_\lev(u(Z_0)^{-1}\bar u(C)u(Z_0))=\psi(-\frac12C_{\rk+1,\rk+1})$ for
 $\bar u(C)\in\Kc_\lev$.
\item\label{item:od-d-c} For $c\in \lf^\rk$, $c^+\in\Kc^D_\lev$ if and only if
 $\sum_jc_je_{-j}\in L_\lev$, and then $\Kch^D_\lev(c^+)=1$.
\item\label{item:od-d-y} For $1\le d<\rk$, $y_d(y)\in\Kc^D_\lev$ if and only
 if $y_j\in\fp^{(1-2d)\lev}$ for all $j$, and then $\Kch^D_\lev(y_d(y))=1$.
\item\label{item:od-d-centre} $z=\iota(-1_W)$ normalizes $\Kc^D_\lev$ and
 $\Kch^D_\lev(zhz^{-1})=\Kch^D_\lev(h)$.
\end{enumerate}
\end{lemma}

\begin{proof}
\zcref[noname]{item:od-d-conj} Since $g_0\in K^\sharp_0$ normalizes
$K^\sharp_0(\lev)$ and $g_0\varpi^{\lev\gS}g_0^{-1}=\varpi^{\lev\gS_D}$
(\zcref{lem:od-elements}), the first identity holds; the second is
\zcref[noname]{item:od-e-S} of \zcref{lem:od-elements}. Finally
$g_*g_0=u(Z_0)$ normalizes $\Kc_\lev$, because $u(Z_0)$ lies in $K^\sharp_0$
and commutes with $\gS$.

\zcref[noname]{item:od-d-z} The first assertion follows from
\zcref[noname]{item:od-d-conj}. For the second, we have
$g_0^{-1}g_*^{-1}\bar u(C)g_*g_0=u(Z_0)^{-1}\bar u(C)u(Z_0)$, so that both
assertions concern $\psi(\frac12\tr(\fnil^Z(\bar u(C)-1)))$ with
$\fnil^Z=u(Z_0)\fnil u(Z_0)^{-1}$. In blocks of size $\Nd$,
\[
 \fnil^Z=\begin{pmatrix}L_\Nd&-(L_\Nd\Delta+\Delta L_\Nd)\\0&-L_\Nd\end{pmatrix},
 \qquad \Delta=Z_0\antid{\Nd}=\diag(\zeta_1,\dots,\zeta_\Nd),
\]
where $\zeta_i=\zeta_{\Nd+1-i}=(-1)^{\rk-i}/2$ for $i\le \rk$. Now
$L_\Nd\Delta+\Delta L_\Nd=\sum_{i<\Nd}(\zeta_i+\zeta_{i+1})E_{i+1,i}=E_{\rk+1,\rk}$,
because consecutive $\zeta_i$ have opposite signs except
$\zeta_\rk=\zeta_{\rk+1}=\frac12$. Since $\bar u(C)-1=\sm00{\antid{\Nd}C}0$,
\[
 \tr\bigl(\fnil^Z(\bar u(C)-1)\bigr)=-\tr(E_{\rk+1,\rk}\antid{\Nd}C)=-(\antid{\Nd}C)_{\rk,\rk+1}
 =-C_{\rk+1,\rk+1}.
\]

\zcref[noname]{item:od-d-c} The entry of $c^+$ that carries $c_j$ is in
position $(\rk,\rk+j)$ of \eqref{eq:od-basis}, that is, the corresponding matrix unit maps $e_j$ to $x_\rk$; for $\gS_D$ the weight is $h_\rk-h_j=1-h_j$, so that the condition is
$c_j\in\fp^{h_j\lev}$, by \zcref[noname]{item:od-d-conj}. The matrix
$\iota(\ynil)+\fnil_X$ maps $X$ into $X\oplus X^\vee$ and $L_\rk$ into
$W$, while $c^+-1$ maps $L_\rk$ into $X$ and $X^\vee$ into $W^-$; hence the
trace of the product is zero.

\zcref[noname]{item:od-d-y} The entry carrying $y_j$ maps $x_{j+d}$ to
$e_j$, with $\gS_D$-weight $h_j-h_{j+d}=2d$; the dual entry maps $e_{-j}$
to $x_{j+d}^\vee$ with the same weight. The trace vanishes as in
\zcref[noname]{item:od-d-c}, since $y_d(y)-1$ maps $X$ into $L_\rk$ and
$W^-$ into $X^\vee$.

\zcref[noname]{item:od-d-centre} $z$ commutes with $\gS_D$, lies in
$K^\sharp_0$, and commutes with $\iota(\ynil)$ and with $\fnil_X$.
\end{proof}

\begin{lemma}[Congruence data on $G$]\label{lem:od-target}
Let $\lev\ge1$, and let $\gS'=\diag(h_1,\dots,h_\rk,-h_\rk,\dots,-h_1)$, so
that $\varpi^{\lev\gS'}=m'(\diag(\varpi^{h_1\lev},\dots,\varpi^{h_\rk\lev}))$.
\begin{enumerate}[label=\textup{(\alph*)},ref=\alph*]
\item\label{item:od-t-conj} $\Kc'_\lev=\varpi^{-\lev\gS'}K_0(\lev)
 \varpi^{\lev\gS'}$, and $\Kch'_\lev(g)=\psi(\frac12\tr(\ynil(g-1)))$.
\item\label{item:od-t-iw} Let $U_\lev=N\cap\Kc'_\lev$ and $\bar B'_\lev=
 \bar B\cap\Kc'_\lev$, where $\bar B$ is the lower triangular Borel
 subgroup of $G$. The product map $U_\lev\times\bar B'_\lev\to\Kc'_\lev$ is a
 bijection. The character $\Kch'_\lev$ equals $\psi_N$ on
 $U_\lev$ and is trivial on $\bar B'_\lev$, and
 $\vol(U_\lev,du)=q^{d_\rk\lev}$ with $d_\rk=\rk(4\rk^2-1)/3$.
\item\label{item:od-t-shrink} $\bar B'_\lev\subseteq K_0(\lev)$, and
 $U_\lev\subseteq U_{\lev+1}$ with $\bigcup_\lev U_\lev=N$.
\item\label{item:od-t-phi} $\Phi_\lev$ is even, and
 $\omega_{\psi^{-1}}(k)\Phi_\lev=\Phi_\lev$ for $k\in\Kc'_\lev$.
 Moreover $m'(h)\in\Kc'_\lev$ and $\bar n'(c)\in\Kc'_\lev$ for $h\in\bar
 B_{\rk,\lev}$ (\zcref{sub:od-howe}) and $c_{ij}\in\fp^{(1+h_i+h_j)\lev}$.
\end{enumerate}
\end{lemma}

\begin{proof}
\zcref[noname]{item:od-t-conj} The element $\varpi^{\lev\gS_D}$ acts on
$W$ by $\varpi^{\lev\gS'}$ and on $X\oplus X^\vee$ by scalars on the basis
vectors; hence $\varpi^{-\lev\gS_D}\iota(g)\varpi^{\lev\gS_D}=
\iota(\varpi^{-\lev\gS'}g\varpi^{\lev\gS'})$, and $\iota(g)\in
K^\sharp_0(\lev)$ if and only if $g\in K_0(\lev)$. The trace formula
follows from \zcref[noname]{item:od-d-conj} of \zcref{lem:od-kd}, since
$\fnil_X$ vanishes on $W$ and $\iota(g)-1$ vanishes on $X\oplus X^\vee$.

\zcref[noname]{item:od-t-iw} The Iwahori factorization of $K_0(\lev)$ with
respect to $N$ and $\bar B$ is transported by $\varpi^{-\lev\gS'}$, which
normalizes $N$ and $\bar B$. For $g\in\bar B$, $\ynil(g-1)$ is strictly
lower triangular, so the trace vanishes. For $u\in N$ the trace of
$\ynil(u-1)$ is computed on the basis: $(u-1)e_{i+1}$ has
$e_i$-coefficient $u_{i,i+1}$ and $\ynil e_i=e_{i+1}$ for $i<\rk$;
$(u-1)e_{-\rk}$ has $e_\rk$-coefficient $u_{\rk,\rk+1}$ and $\ynil e_\rk=-e_{-\rk}$;
and the $e_{-i}$-coefficient of $(u-1)e_{-(i-1)}$ is
$-\sform{ue_{-(i-1)}}{e_i}=-\sform{e_{-(i-1)}}{u^{-1}e_i}=-u_{i-1,i}$, while
$\ynil e_{-i}=-e_{-(i-1)}$. Hence $\frac12\tr(\ynil(u-1))=\sum_{i<\rk}u_{i,i+1}
-\frac12u_{\rk,\rk+1}$, so that $\psi(\frac12\tr(\ynil(u-1)))=\psi_N(u)$ by
\eqref{eq:ls-psiN}. The coordinates of
$u\in N$ are the entries $u_{ij}$ with $i<j$ and $i+j\le2\rk+1$, and
$\gS'_i-\gS'_j=2(j-i)$; hence $u_{ij}$ ranges over
$\fp^{(1-2(j-i))\lev}$, and $\vol(U_\lev)=q^{\lev\sum(2(j-i)-1)}$, the sum
over these pairs. For $1\le t\le2\rk-1$ there are $\rk-\lfloor t/2\rfloor$
pairs with $j-i=t$, and
\[
 \sum_{t=1}^{2\rk}(2t-1)\bigl(\rk-\lfloor t/2\rfloor\bigr)
 =4\rk^3-\Bigl(\tfrac43\rk(\rk-1)(2\rk-1)+4\rk^2-\rk\Bigr)=\frac{\rk(4\rk^2-1)}3 ,
\]
since $\sum_t(2t-1)=4\rk^2$ and $\sum_{t=1}^{2\rk}(2t-1)\lfloor t/2\rfloor
=\sum_{s=1}^{\rk}s(4s-1)+\sum_{s=1}^{\rk-1}s(4s+1)$. The measure is
$du=\prod d_\psi u_{ij}$ in these coordinates, by \zcref{def:od-forms}.

\zcref[noname]{item:od-t-shrink} The entries of an element of $\bar B'_\lev$
below the diagonal lie in $\fp^{(1+2(i-j))\lev}\subseteq\fp^\lev$, and its
diagonal entries in $1+\fp^\lev$. The second assertion follows from the
boxes in \zcref[noname]{item:od-t-iw}.

\zcref[noname]{item:od-t-phi} The function $\ind_{\cO^\rk}$ of
$\Lambda_W\cap W^-$ is fixed by $s_0^W(K_0)$ in $\omega_{\psi^{-1}}$, by
\zcref{prop:mp-hyperspecial} for $\psi^{-1}$ (whose hyperspecial splitting
is $s_0^W$, by uniqueness, since $\omega_{\psi^{-1}}$ is the complex
conjugate of $\omega_\psi$ on $\Mp(W)$, \zcref{lem:mp-conjugate}). Let
$x=s_{\psi^{-1}}(\varpi^{\lev\gS'})$. By \eqref{eq:mp-siegel-coord},
$\omega_{\psi^{-1}}(x)^{-1}\ind_{\cO^\rk}=\abs{\det\varpi^{\lev H'}}^{-1/2}
\ind_{L_\lev}=\Phi_\lev$, with $H'=\diag(h_1,\dots,h_\rk)$. Since
$x^{-1}s_0^W(K_0(\lev))x$ is the splitting of $\Kc'_\lev$
(\zcref{lem:od-lifts}), $\Phi_\lev$ is fixed by $\Kc'_\lev$. The function $\Phi_\lev$ is even since $L_\lev=-L_\lev$. The last assertions follow from
\zcref[noname]{item:od-t-conj}: the entry $(i,j)$, $i>j$, of $m'(h)$ has
$\gS'$-weight $h_i-h_j=-2(i-j)$, and the entry of $\bar n'(c)$ carrying
$c_{ij}$ has weight $-(h_i+h_j)$.
\end{proof}

\begin{lemma}[The test sections]\label{lem:od-src}
\leavevmode
\begin{enumerate}[label=\textup{(\alph*)},ref=\alph*]
\item\label{item:od-s-type} $W^{\mathrm{test}}_{\lev,s}(xh)=\Kch^D_\lev(h)
 W^{\mathrm{test}}_{\lev,s}(x)$ and $j^{\mathrm{test}}_\lev(xh)=\Kch^D_\lev(h)
 j^{\mathrm{test}}_\lev(x)$ for $h\in\Kc^D_\lev$.
\item\label{item:od-s-supp} $W^{\mathrm{test}}_{\lev,s}$ vanishes outside
 $\widetilde P\Kc_\lev s_0(g_*)$. For $\tilde m$ over $m(a)$ and $\bar
 u(C)\in\Kc_\lev$,
 \[
  W^{\mathrm{test}}_{\lev,s}\bigl(\tilde m\,\bar u(C)\,s_0(g_*)\bigr)
  =\delta_P(m(a))^{1/2}\abs{\det a}^s\kappa_\psi(\tilde m)\,\alpha_\lev\,
  \psi\bigl(-\tfrac12C_{\rk+1,\rk+1}\bigr)\,W_\lev(a).
 \]
\end{enumerate}
\end{lemma}

\begin{proof}
\zcref[noname]{item:od-s-type} For $h\in\Kc^D_\lev$ the element
$h'=(g_0\wS)^{-1}h(g_0\wS)$ lies in $\wS^{-1}\Kc_\lev\wS=\Kc_\lev$, its lift
is the one given by the splitting (\zcref{lem:od-lifts}), and
$\Kch_\lev(h')=\Kch_\lev(g_0^{-1}hg_0)=\Kch^D_\lev(h)$ by
\zcref{lem:od-kc}. Apply \zcref{lem:od-wt}.

\zcref[noname]{item:od-s-supp} We have $s_0(g_*)s_0(g_0)=s_0(u(Z_0))$, the
canonical lift of $u(Z_0)$, and $\Kc_\lev g_*g_0\wS=\Kc_\lev u(Z_0)\wS=
u(Z_0)\wS\Kc_\lev$, since $u(Z_0)$ and $\wS$ normalize $\Kc_\lev$. Hence
$W^{\mathrm{test}}_{\lev,s}(x)=W^\triangle_{\lev,s}(xs_0(g_0\wS))$ vanishes
unless $x\in\widetilde P\Kc_\lev s_0(g_*)$. For $x=\tilde m\bar u(C)s_0(g_*)$,
\[
 x\,s_0(g_0\wS)=\tilde m\,u(Z_0)\,\widetilde\wS\,\bigl(\wS^{-1}h_C\wS\bigr),
 \qquad h_C=u(Z_0)^{-1}\bar u(C)u(Z_0)\in\Kc_\lev ,
\]
with the lifts of \zcref{lem:od-lifts} (\zcref[noname]{item:od-l-weyl}
gives $s_0(\wS)=\widetilde\wS$). Since $\tilde mu(Z_0)\tilde m^{-1}\in U$,
the definition of $W^\triangle_{\lev,s}$ and \zcref{lem:od-kc} give the
value $\delta_P(m(a))^{1/2}\abs{\det a}^s\kappa_\psi(\tilde m)\alpha_\lev
\Kch_\lev(h_C)W_\lev(a)$, and $\Kch_\lev(h_C)=\psi(-\frac12C_{\rk+1,\rk+1})$ by
\zcref[noname]{item:od-d-z} of \zcref{lem:od-kd}.
\end{proof}

\subsubsection{A normalized dual vector and the Shimura integral}\label{sub:od-dual}

Recall from \zcref{sub:nt-good} that $\pi$ is realized on its Whittaker space
$\Wmod{\pi}{\psi_N}$, and $\pi^\vee$ on $\Wmod{\pi^\vee}{\psi_N^{-1}}$; the
evaluations at $1$ are the Whittaker functionals. For the Shimura integral
we need a vector of $\Wmod{\pi^\vee}{\psi_N^{-1}}$ with value $1$ at $1$
that transforms under $\Kc'_\lev$ by $(\Kch'_\lev)^{-1}$, but not the
one-dimensionality of the space of such vectors (\zcref{sub:od-projector}).
Fix $y_*\in\Wmod{\pi^\vee}{\psi_N^{-1}}$ with $y_*(1)=1$. For $\lev\ge1$ let
$P^\vee_\lev$ be the endomorphism
\[
 P^\vee_\lev y=\frac1{\vol(\Kc'_\lev)}\int_{\Kc'_\lev}\Kch'_\lev(k)\,
   \pi^\vee(k)y\,dk
\]
of $\Wmod{\pi^\vee}{\psi_N^{-1}}$. It is the projection onto the subspace
$\Wmod{\pi^\vee}{\psi_N^{-1}}^{(\Kc'_\lev,(\Kch'_\lev)^{-1})}$ of the vectors
$y$ with $\pi^\vee(k)y=\Kch'_\lev(k)^{-1}y$ for $k\in\Kc'_\lev$.

\begin{lemma}[A normalized dual vector]\label{lem:od-yl}
Let $\lev$ be so large that $y_*$ is fixed by $K_0(\lev)$, and put
$y_\lev=P^\vee_\lev y_*$. Then
\begin{equation}\label{eq:od-yl}
 y_\lev(gk)=\Kch'_\lev(k)^{-1}\,y_\lev(g)\qquad(g\in G,\ k\in\Kc'_\lev),
\end{equation}
and $y_\lev(1)=1$.
\end{lemma}

\begin{proof}
The identity \eqref{eq:od-yl} holds because $P^\vee_\lev$ is the projection
onto the space above and $\pi^\vee$ acts by right translation. By the
factorization $\Kc'_\lev=U_\lev\bar B'_\lev$ of
\zcref[noname]{item:od-t-iw} of \zcref{lem:od-target}, and since $\bar
B'_\lev\subseteq K_0(\lev)$ fixes $y_*$ (\zcref[noname]{item:od-t-shrink} of
that lemma) and $\Kch'_\lev$ is trivial on $\bar B'_\lev$,
\[
 y_\lev=\frac1{\vol(U_\lev)}\int_{U_\lev}\psi_N(u)\,\pi^\vee(u)y_*\,du .
\]
Evaluating at $1$ gives $y_\lev(1)=1$, because $y_*(u)=\psi_N(u)^{-1}y_*(1)$.
\end{proof}

\begin{proposition}[The Shimura integral]\label{prop:od-shimura}
Let $\lev$ be large, and let $y_\lev$ be as in
\zcref{lem:od-yl}. Then for every $s$ the integral defining
$\ZshL(y_\lev,W^{\mathrm{test}}_{\lev,s},\Phi_\lev;s)$ is absolutely convergent,
its integrand being compactly supported, and
\[
 \ZshL\bigl(y_\lev,W^{\mathrm{test}}_{\lev,s},\Phi_\lev;s\bigr)=q^{-\delta_\rk\lev/2},
 \qquad\delta_\rk=\rk^2+2e_\rk .
\]
\end{proposition}

\begin{proof}
By \zcref{def:uf-shimura} and \zcref[noname]{item:od-m-bruhat} of
\zcref{lem:od-measure}, and by \zcref{def:uf-local} written out at the
point $g=m'(h)\bar n'(A)$ with the measure of \zcref{def:od-cross} on
$N_{\wo}\backslash N_{\Xfl}$, the integral is
\[
 \int_{N_\rk\backslash\GL_\rk(\lf)}\int_{\SymMat_\rk(\lf)}\int_{N_{\wo}\backslash
 N_{\Xfl}}F\bigl(u\,\iota(m'(h)\bar n'(A))\bigr)\,y_\lev\bigl(m'(h)\bar
 n'(A)\bigr)\,\abs{\det h}^{-\rk-1}\,du\,dA\,d\dot h ,
\]
where, for $u\in N_{\Xfl}$ and $g\in G$ with a lift $\tilde g$,
\[
 F(u\iota(g))=W^{\mathrm{test}}_{\lev,s}\bigl(\widetilde\wo\,u\,\tilde\iota(\tilde g)
 \bigr)\,\bigl(\sigma_{\psi^{-1}}(j_\Xfl(u))\,\omega_{\psi^{-1}}(\tilde g)
 \Phi_\lev\bigr)(e_{-\rk})\,\psi_{N_\Xfl}(u)^{-1}.
\]
Fix $h$ and $A$, and change variables
$u=\iota(m'(h))\,\epsilon\,a(\beta,\delta)\,\iota(m'(h))^{-1}$, with
$(\beta,\delta)\in\Mat_\rk(\lf)\times\SymMat_\rk(\lf)$. By
\eqref{eq:od-cross-hom} and \zcref[noname]{item:od-c-eps} of
\zcref{lem:od-cross}, this is the composition of a translation in
$A_{\Xfl}$ and of conjugation by $\iota(m'(h))$, and
$du=\abs{\det h}^{-\rk}d\beta\,d\delta$. Then
$u\iota(m'(h)\bar n'(A))=\iota(m'(h))\,\epsilon\,a(\beta,\delta)\,
\iota(\bar n'(A))$. Let $C\in\SymMat_\Nd(\lf)$ be the matrix with
$g_*^{-1}\bar u(C)g_*=a(\beta,\delta)\iota(\bar n'(A))$
(\zcref[noname]{item:od-e-z} of \zcref{lem:od-elements}). By
\zcref[noname]{item:od-e-pa} of the same lemma,
\begin{equation}\label{eq:od-point}
 \wo\,\iota(m'(h))\,\epsilon\,a(\beta,\delta)\,\iota(\bar n'(A))
 =m(\diag(h,1_\rk))\,\bar u(C)\,g_* .
\end{equation}
The map $(A,\beta,\delta)\mapsto C$ is a bijection that preserves the
measures, since this map permutes the coordinates up to sign.

\emph{Support.} By \zcref[noname]{item:od-s-supp} of \zcref{lem:od-src},
the first factor of $F$ vanishes unless
$m(\diag(h,1_\rk))\bar u(C)\in P\Kc_\lev$, that is, unless $\bar
u(C)\in\Kc_\lev$, by the Iwahori factorization of $\Kc_\lev$ and the
uniqueness of the decomposition in $P\bar U$; and then this factor is a multiple of $W_\lev(\diag(h,1_\rk))$, which vanishes unless $h\in
N_\rk\bar B_{\rk,\lev}$ (\zcref{lem:od-howe}). Since the integrand depends only
on $N_\rk h$, we may take $h\in\bar B_{\rk,\lev}$. Thus the integrand is
supported on the compact set $\bar B_{\rk,\lev}\times\mathcal Q_\lev$, where
$\mathcal Q_\lev=\{C:\bar u(C)\in\Kc_\lev\}$, in the coordinates $(h,C)$.

\emph{Values.} Let $h\in\bar B_{\rk,\lev}$ and $C\in\mathcal Q_\lev$. Then
$\abs{\det h}=1$, and the coordinates $A$, $\beta$, $\delta$ satisfy the
congruences of \zcref[noname]{item:od-k-box} of \zcref{lem:od-kc} through
\zcref[noname]{item:od-e-z} of \zcref{lem:od-elements}; in particular
$\bar n'(A)\in\Kc'_\lev$ and $m'(h)\in\Kc'_\lev$ (\zcref{lem:od-target}),
and $\beta_{\rk j}=C_{j,\rk+1}\in\fp^{h_j\lev}$, since $1+h_j+h_{\rk+1}=h_j$. We
compute the three factors with the lifts $s_0^W(m'(h))$ and the canonical
lift of $\bar n'(A)$. By \zcref{lem:od-lifts}, \eqref{eq:od-point} holds
with the lifts $s_0(\wo)$, $s_0(\iota(m'(h)))=\tilde\iota(s_0^W(m'(h)))$,
$s_0(\epsilon)$ and the canonical lift of $a(\beta,\delta)\iota(\bar n'(A))$
on the left, and $s_\psi(m(\diag(h,1_\rk)))$, the canonical lift of $\bar
u(C)$ and $s_0(g_*)$ on the right: indeed $s_0(\wo)s_0(\iota(m'(h)))=
s_\psi(m(\diag(h,1_\rk)))s_0(\wo)$ in $K^\sharp_0$, and conjugation by
$s_0(g_*)$ maps the canonical splitting of the unipotent group
$g_*^{-1}\bar Ug_*$ to that of $\bar U$. Hence, by
\zcref{lem:od-src} and \zcref{lem:od-howe}, the first factor is
$\alpha_\lev\,\psi(-\frac12C_{\rk+1,\rk+1})$. For the second factor, by
\zcref[noname]{item:ds-h-equiv} of \zcref{lem:ds-heis} and
\eqref{eq:mp-heis-weil} for $\psi^{-1}$,
\[
 \sigma_{\psi^{-1}}(j_\Xfl(u))\,\omega_{\psi^{-1}}(\tilde g)
 =\omega_{\psi^{-1}}(s_0^W(m'(h)))\,\sigma_{\psi^{-1}}\bigl(j_\Xfl(\epsilon
 a(\beta,\delta))\bigr)\,\omega_{\psi^{-1}}(\bar n'(A)) .
\]
The last operator fixes $\Phi_\lev$ (\zcref[noname]{item:od-t-phi} of
\zcref{lem:od-target}); by \zcref[noname]{item:od-c-heis} of
\zcref{lem:od-cross}, $j_\Xfl(\epsilon a(\beta,\delta))=j_\Xfl(a(1_\rk+\beta,
\delta))=(-e_{-\rk}-\sum_j\beta_{\rk j}e_{-j},\frac12\delta_{\rk\rk})$; and
$\omega_{\psi^{-1}}(s_0^W(m'(h)))$ is the substitution $\varphi\mapsto
\varphi(h^*\cdot)$, with $h^*e_{-\rk}=\sum_jh_{\rk j}e_{-j}$
(\eqref{eq:mp-siegel-coord}). Hence the second factor is
\[
 \psi\bigl(-\tfrac12\delta_{\rk\rk}\bigr)\,\Phi_\lev\Bigl(\sum_j(h_{\rk j}-
 \delta_{\rk j}-\beta_{\rk j})e_{-j}\Bigr)=\psi\bigl(\tfrac12C_{\rk+1,\rk+1}\bigr)\,
 q^{\rk^2\lev/2},
\]
because $\delta_{\rk\rk}=-C_{\rk+1,\rk+1}$ (\zcref{lem:od-elements}), and the
argument lies in $L_\lev$: $h_{\rk j}\in\fp^{(1+2(\rk-j))\lev}=\fp^{h_j\lev}$
for $j<\rk$ and $h_{\rk\rk}-1\in\fp^\lev$. The third factor of $F$ is
$\psi_{N_\Xfl}(\epsilon a(\beta,\delta))^{-1}=1$, and
$y_\lev(m'(h)\bar n'(A))=\Kch'_\lev(m'(h)\bar n'(A))^{-1}y_\lev(1)=1$, by \zcref{lem:od-yl}, since
$\Kch'_\lev$ is trivial on lower triangular elements of $\Kc'_\lev$.

\emph{Conclusion.} The integrand is $\alpha_\lev q^{\rk^2\lev/2}$ on its
support. By \zcref[noname]{item:od-m-lower} of \zcref{lem:od-measure},
\zcref{lem:od-howe} and the volume
$\vol(\mathcal Q_\lev)=q^{-\lev\sum_{i\le j}(1+h_i+h_j)}=q^{-\rk(2\rk+1)\lev}=
\alpha_\lev^{-1}$ (note $\sum_ih_i=0$), the integral is
$q^{\rk^2\lev/2}\vol(\bar B_{\rk,\lev})=q^{\rk^2\lev/2-(\rk^2+e_\rk)\lev}=
q^{-\delta_\rk\lev/2}$.
\end{proof}

\subsection{The descent Whittaker value}\label{sub:od-value}

Let $\lev$ be so large that \zcref{lem:od-howe,lem:od-wt} apply, and put
\[
 x_\lev=\Dmap\bigl(W^{\mathrm{test}}_{\lev,1/2},\Phi_\lev\bigr)
 =\Aint\bigl(j^{\mathrm{test}}_\lev,\Phi_\lev;\,\cdot\,\bigr).
\]
We compute $x_\lev(1)$ in two steps. First, a sequence of root exchanges
reduces the descent integral of a section that transforms under
$\Kc^D_\lev$ by $\Kch^D_\lev$ to an integral over a lower triangular part
$\bar U^\triangle$ of the opposite Siegel radical (\zcref{sub:od-source}).
Then this integral is evaluated directly (\zcref{sub:od-triangle}).

\subsubsection{Matrix coordinates and root exchange}\label{sub:od-source}

In this subsection and the next, $\Aint$ is formed with $\sigma={}^\wS\tau$ and $s=-\frac12$
(\zcref{def:uf-local}), and $j$ denotes an element of
$I({}^\wS\tau,-\frac12)$. For such $j$ put
\[
 j^\flat=R\bigl(s_0(g_0)^{-1}\bigr)j,\qquad\text{that is}\qquad
 j^\flat(x)=j\bigl(x\,s_0(g_0)^{-1}\bigr).
\]
For $c\in \lf^\rk$ we identify $c$ with the vector $\sum_jc_je_{-j}$ of
$W^-$, and we use the elements $c^+$ of \zcref{sub:od-target}.

\begin{definition}[Matrix coordinates for root exchange]\label{def:od-source}
For $1\le r\le \rk$ let $\mathcal C_r$ be the space of the matrices
\[
 C=\begin{pmatrix}0&X\\{}^tX&Z\end{pmatrix}\in\SymMat_\Nd(\lf)\qquad
 (X\in\Mat_\rk(\lf),\ Z\in\SymMat_\rk(\lf))
\]
such that $X_{i1}=0$ for all $i$ and $X_{ij}=0$ for $i+j<r+2$. The space $\mathcal C_r$ carries the measure $dC=\prod d_\psi X_{ij}\prod_{i\le j}d_\psi Z_{ij}$, the first
product over the entries of $X$ that are not required to vanish. For
$1\le r<\rk$ the \emph{boundary coordinates} of $C\in\mathcal C_r$ are
$x_j(C)=X_{j,r+2-j}$ for $1\le j\le r$; we write
$x(C)=(x_1(C),\dots,x_r(C))\in \lf^r$, $\mathcal C_r(x)$ for the set of
$C\in\mathcal C_r$ with $x(C)=x$, and $dC=dx\,dC_x$, where $dC_x$ is the
product measure over the remaining coordinates. For $x,y\in \lf^r$ put
\[
 \langle x,y\rangle_r=\sum_{j=1}^r(-1)^{r+1-j}\,y_j\,(x_j+x_{j+1}),
 \qquad x_{r+1}=0 .
\]
For a function $Q$ on $\Mp(\Wsh)$ put
\[
 \mathsf A_r(Q)=\int_{\mathcal C_r}Q\bigl(\bar u(C)\,u(Z_0)\bigr)\,
 \psi\bigl(\tfrac12C_{\rk+1,\rk+1}\bigr)\,dC ,
\]
whenever the integral converges absolutely, $\bar u(C)$ and $u(Z_0)$
being lifted by the canonical splittings.
\end{definition}

Thus $\mathcal C_r(0)=\mathcal C_{r+1}$, with the same measure. Since $x_j(C)$ lies in a row
of index at most $r<\rk+1$, the coordinate $C_{\rk+1,\rk+1}=Z_{11}$ is not a
boundary coordinate. The matrix of the pairing $\langle\cdot,\cdot\rangle_r$ is
bidiagonal with entries $\pm1$ and diagonal entries $\pm1$, so that this matrix lies in $\GL_r(\Z)$.

\begin{lemma}[The descent integral in matrix coordinates]
\label{lem:od-source-start}
Let $j\in I({}^\wS\tau,-\frac12)$ and $\Phi\in\Sch(W^-)$. Then
\[
 \Aint(j,\Phi;1)=\int_{\mathcal C_1}\int_{\lf^\rk}
 j\bigl(\bar u(C)\,s_0(g_*)\,(-c)^+\bigr)\,\Phi(c)\,
 \psi\bigl(\tfrac12C_{\rk+1,\rk+1}\bigr)\,dc\,dC ,
\]
with $dc=\prod_jd_\psi c_j$, the integrand being a compactly supported
locally constant function of $(C,c)$. If moreover $j(xh)=\Kch^D_\lev(h)j(x)$
for $h\in\Kc^D_\lev$, then $C\mapsto j^\flat(\bar u(C)u(Z_0))$ is compactly
supported on $\mathcal C_1$, and
\[
 \Aint(j,\Phi_\lev;1)=q^{-\rk^2\lev/2}\,\mathsf A_1(j^\flat).
\]
\end{lemma}

\begin{proof}
We start from \zcref{lem:od-cross-int}. Write $\beta=\beta^\circ+\sum_j
b_jE_{\rk j}$, where $\beta^\circ$ has last row zero, and put
$c_j=\delta_{\rk j}-b_j$ (Kronecker's $\delta$) and
$\beta''=\beta^\circ-\sum_{i<\rk}E_{ii}$. Then
$\beta=\beta''+1_\rk-\sum_jc_jE_{\rk j}$, so that, by
\eqref{eq:od-cross-hom},
\[
 a(\beta,\delta)=a(\beta'',\delta)\,\epsilon\,(-c)^+,
\]
and $e_{-\rk}-\sum_j\beta_{\rk j}e_{-j}=\sum_jc_je_{-j}$. The map
$(\beta,\delta)\mapsto(\beta'',\delta,c)$ is an affine bijection of
$\Mat_\rk(\lf)\times\SymMat_\rk(\lf)$ onto the product of the space of the
$(\beta'',\delta)$ with $\beta''$ of last row zero and of $\lf^\rk$, and this bijection preserves the measures. By \zcref[noname]{item:od-e-z} of
\zcref{lem:od-elements} with $A=0$, the map $C\mapsto(\beta(C),\delta(C))$
is a bijection of the space of the $C\in\SymMat_\Nd(\lf)$ with vanishing upper
left block onto $\Mat_\rk(\lf)\times\SymMat_\rk(\lf)$ that maps coordinates to
coordinates up to sign, and $\beta(C)_{\rk j}=C_{j,\rk+1}$; hence this map restricts to a measure preserving bijection of $\mathcal C_1$ onto the space of the
$(\beta'',\delta)$ with $\beta''$ of last row zero. For $C\in\mathcal C_1$
with $(\beta(C),\delta(C))=(\beta'',\delta)$ we have
$g_*^{-1}\bar u(C)g_*=a(\beta'',\delta)$, that is
$\wo\,a(\beta'',\delta)\,\epsilon=\bar u(C)\,g_*$, since $g_*=\wo\epsilon$
and $A_\Xfl$ is abelian; and $\delta_{\rk\rk}=\delta(C)_{\rk\rk}=-C_{\rk+1,\rk+1}$.

For the lifts: $\widetilde\wo=s_0(\wo)$ (\zcref[noname]{item:od-l-wo} of
\zcref{lem:od-lifts}), $u=a(\beta,\delta)$ carries its canonical lift,
which is the product of the canonical lifts of $a(\beta'',\delta)$,
$\epsilon$ and $(-c)^+$ because $A_\Xfl$ is a unipotent group, and the
canonical lift of $\epsilon\in K^\sharp_0$ is $s_0(\epsilon)$
(\zcref[noname]{item:mp-hs-unip} of \zcref{prop:mp-hyperspecial}). Since
$\wo a(\beta'',\delta)\wo^{-1}=\bar u(C)$, and conjugation maps canonical
lifts to canonical lifts,
$s_0(\wo)\,a(\beta'',\delta)\,s_0(\epsilon)=\bar u(C)\,s_0(\wo)s_0(\epsilon)
=\bar u(C)\,s_0(g_*)$. Substituting in \zcref{lem:od-cross-int} gives the
formula. The integrand of \zcref{lem:od-cross-int} is a compactly
supported locally constant function of $(\beta,\delta)$, by
\zcref[noname]{item:uf-l-conv} of \zcref{lem:uf-local} and
\zcref[noname]{item:od-c-dec} of \zcref{lem:od-cross}; the bijections above
are homeomorphisms, which gives the assertion on the integrand.

Suppose now that $j$ transforms under $\Kc^D_\lev$ by $\Kch^D_\lev$. By
\zcref[noname]{item:od-d-c} of \zcref{lem:od-kd} and $L_\lev=-L_\lev$, the
element $(-c)^+$ lies in $\Kc^D_\lev$ if and only if $c\in L_\lev$, and then
$\Kch^D_\lev((-c)^+)=1$; its canonical lift is the lift given by the
splitting of $\Kc^D_\lev$ (\zcref[noname]{item:od-l-prop} of
\zcref{lem:od-lifts}). Hence for $\Phi=\Phi_\lev=q^{\rk^2\lev/2}\ind_{L_\lev}$
the integrand is $q^{\rk^2\lev/2}\ind_{L_\lev}(c)\,j(\bar u(C)s_0(g_*))\,
\psi(\frac12C_{\rk+1,\rk+1})$. Its compact support in $(C,c)$ implies that
$C\mapsto j(\bar u(C)s_0(g_*))$ is compactly supported, and the integral
over $c$ is $q^{\rk^2\lev/2}\vol(L_\lev)=q^{-\rk^2\lev/2}$ times
$j(\bar u(C)s_0(g_*))$. Finally $s_0(g_*)=s_0(u(Z_0))s_0(g_0)^{-1}$, and
$s_0(u(Z_0))$ is the canonical lift of $u(Z_0)\in K^\sharp_0$
(\zcref{prop:mp-hyperspecial}), so that
$j(\bar u(C)s_0(g_*))=j^\flat(\bar u(C)u(Z_0))$.
\end{proof}

For $1\le r<\rk$, $d=\rk-r$ and $y\in \lf^r$ let $Y=Y_d(y)$ and $y_d(y)$ be as
in \zcref{sub:od-target}, and put
\[
 G_y=g_*\,y_d(y)\,g_*^{-1},\qquad Y^\dagger=\antid{\rk}{}^tY\antid{\rk},
\]
\[
 D=-E=\diag\bigl((-1)^{\rk+1-i}\bigr)_{1\le i\le \rk},\qquad
 \check D=\antid{\rk}D\antid{\rk}=(-1)^{\rk+1}D .
\]
Thus $Y$ has the entries $Y_{j,j+d}=y_j$, $Y^\dagger$ has the entries
$Y^\dagger_{i,i+d}=y_{r+1-i}$, and both lie on the $d$-th superdiagonal.

\begin{lemma}[Gauss elimination]\label{lem:od-gauss}
Let $1\le r<\rk$, $d=\rk-r$ and $y\in \lf^r$.
\begin{enumerate}[label=\textup{(\alph*)},ref=\alph*]
\item\label{item:od-g-G} In blocks of size $\rk$ for the basis
 \eqref{eq:od-basis},
 \[
  G_y=\begin{pmatrix}1-Y&0&-YD&0\\0&1-\check DY^\dagger\check D&0&-\check DY^\dagger\\
   DY&0&1+DYD&0\\0&Y^\dagger\check D&0&1+Y^\dagger\end{pmatrix}.
 \]
\item\label{item:od-g-fact} For every $C\in\mathcal C_r$ there are unique
 $p\in N_{M}U$ and $C'\in\mathcal C_r$ with
 $\bar u(C)\,G_y=p\,\bar u(C')$, and this identity holds for the canonical
 lifts of the four elements.
\item\label{item:od-g-bij} The map $C\mapsto C'$ is a bijection of
 $\mathcal C_r$ onto itself that preserves $dC$, the boundary coordinates
 $x(C)$ and the coordinate $C_{\rk+1,\rk+1}$.
\item\label{item:od-g-phase} $\psi_{N_M}(p)=\psi\bigl(\langle x(C),y\rangle_r
 \bigr)$.
\end{enumerate}
\end{lemma}

\begin{proof}
\zcref[noname]{item:od-g-G} By \zcref{def:uf-wo} and the definition of
$\epsilon$, in blocks of size $\rk$,
\[
 g_*=\begin{pmatrix}0&1&0&0\\0&0&0&-\check E\\E&E&0&0\\0&0&1&-1\end{pmatrix},
 \qquad
 g_*^{-1}=\begin{pmatrix}-1&0&E&0\\1&0&0&0\\0&-\check E&0&1\\0&-\check E&0&0
 \end{pmatrix},
\]
and $y_d(y)=m\bigl(\sm{1}{0}{Y}{1}\bigr)$ has the diagonal blocks
$\sm1 0Y1$ and $\sm10{-Y^\dagger}1$ of size $\Nd$. The formula follows by
block multiplication, using $D=-E$ and $\check D=-\check E$.

\zcref[noname]{item:od-g-fact} Write $G_y=\sm{a_y}{b_y}{c_y}{d_y}$ in
blocks of size $\Nd$. An element $\sm\alpha\beta\gamma\delta$ of $\Gsh$
with $\delta$ invertible is the product $m(a)u(B)\bar u(C')$ with
$a=\invt{\delta}$, $C'=\antid{\Nd}\delta^{-1}\gamma$ and
$B=a^{-1}\beta \antid{\Nd}$, as one sees by multiplying out $m(a)u(B)\bar u(C')$;
since $P\cap\bar U=1$, such a decomposition is unique. For
$g=\bar u(C)G_y$ we have $\delta=Q_C:=\antid{\Nd}Cb_y+d_y$ and
$\gamma=\antid{\Nd}Ca_y+c_y$. In blocks of size $\rk$, $\antid{\Nd}C=\sm{\antid{\rk}{}^tX}{\antid{\rk}Z}{0}{\antid{\rk}X}$,
and \zcref[noname]{item:od-g-G} gives
\[
 Q_C=\begin{pmatrix}P_C&-\antid{\rk}Z\check DY^\dagger\\0&Q'_C\end{pmatrix},\qquad
 P_C=1+(D-\antid{\rk}{}^tX)\,YD,\qquad Q'_C=1-KY',
\]
where $K=\antid{\rk}X-\check D$ and $Y'=\check DY^\dagger$. We show that $P_C$
and $Q'_C$ are upper unitriangular; then so is $Q_C$, and $a$ is upper
unitriangular, so that $p=m(a)u(B)\in N_{M}U$. The entry $(\antid{\rk}X)_{ij}
=X_{\rk+1-i,j}$ vanishes unless $\rk+1-i+j\ge r+2$, that is unless
$j-i\ge1-d$; the same holds for the diagonal matrix $\check D$, hence for
$K$. Since $Y'$ lies on the $d$-th superdiagonal, $KY'$ is strictly upper
triangular. Likewise $(\antid{\rk}{}^tX)_{ij}=X_{j,\rk+1-i}$ vanishes unless
$j-i\ge1-d$, so that $(D-\antid{\rk}{}^tX)Y$, and hence $(D-\antid{\rk}{}^tX)YD$, is
strictly upper triangular.

Multiplying out $C'=\antid{\Nd}Q_C^{-1}(\antid{\Nd}Ca_y+c_y)$ in blocks of size $\rk$ gives
\[
 C'=\begin{pmatrix}0&X'\\{}^tX'&Z'\end{pmatrix},\qquad
 \antid{\rk}X'-\check D=(1-KY')^{-1}K,\qquad Z'=LZ\,{}^tL,\quad L=\antid{\rk}P_C^{-1}\antid{\rk} ,
\]
where for $Z'$ one uses $1+Y'(1-KY')^{-1}K=(1-Y'K)^{-1}$ and
$1-Y'K=\antid{\rk}{}^tP_C\antid{\rk}$. (These block identities were also checked by
computer algebra for $\rk\le4$.) We show
$C'\in\mathcal C_r$. The difference $(1-KY')^{-1}K-K=\sum_{i\ge1}(KY')^iK$
has nonzero entries only in positions $(a,b)$ with $b-a\ge2-d$, since
$KY'$ raises the difference of the indices by at least $1$ and $K$ lowers this difference by at most $d-1$. In terms of $X$, the position $(a,b)$ of
$\antid{\rk}X$ carries $X_{\rk+1-a,b}$, and $b-a=(\rk+1-a)+b-(\rk+1)$; so the entries
$X_{ij}$ with $i+j<r+2$ and the boundary entries, which have $i+j=r+2$,
correspond to $b-a<1-d$ and $b-a=1-d$, and are the same in $X'$ and $X$.
The first column of $X'$ vanishes: $Ke_1=-\check D_{11}e_1$ because
$Xe_1=0$, and $Y'e_1=0$, so that $(1-KY')^{-1}Ke_1=-\check D_{11}e_1$ and
$\antid{\rk}X'e_1=0$. Finally $L$ is lower unitriangular, so that $Z'$ is
symmetric with $Z'_{11}=Z_{11}$.

For the lifts, let $\lambda$ be the cocharacter $t\mapsto
m(\diag(t^{\mu_1},\dots,t^{\mu_\Nd}))$ with $\mu_i=4\rk+3-2d-4i$. Under
$\Ad\lambda(t)$ the coordinates $A_{ij}$ of $N_M$, $B_{ij}$ of $U$ and
$C_{ij}$ of $\bar U$ have the weights $4(j-i)$, $\mu_i+\mu_j$ and
$-(\mu_i+\mu_j)$, so that $B_{ij}$ has positive weight if and only if
$i+j\le \Nd+1-d$, and $C_{ij}$ if and only if $i+j\ge \Nd+2-d$. Let
$V_\lambda$ be the unipotent radical of the parabolic subgroup attached
to $\lambda$, that is, the group of elements $g$ of $\Gsh$ such that
$g-1$ has nonzero entries only in positions of positive weight. The
coordinates of $\mathcal C_r$ are entries $C_{ab}$ with $a+b\ge
\rk+r+2=\Nd+2-d$; by \zcref[noname]{item:od-g-G}, the nonzero entries of
$G_y-1$ are entries of the upper triangular Levi blocks $Y$ and
$\check DY^\dagger\check D$, entries $B_{ab}$ with $a+b=\Nd+1-d$ (from $YD$
and $\check DY^\dagger$) and entries $C_{ab}$ with $a+b=\Nd+1+d$ (from $DY$
and $Y^\dagger\check D$), and their Levi part on $\Ambm$ is again upper
triangular. Hence $\bar u(C)$ and $G_y$ lie in $V_\lambda$, and so do
$\bar u(C')$ and $p=\bar u(C)G_y\bar u(C')^{-1}$. The canonical splitting
of $V_\lambda$ is a homomorphism that restricts to the canonical
splittings of its unipotent subgroups; and $s_0(g_*)$ conjugates the
canonical lift of $y_d(y)$ to the canonical lift of $G_y$.

\zcref[noname]{item:od-g-bij} Since $y_d(-y)=y_d(y)^{-1}$, we have
$G_{-y}=G_y^{-1}$, and $\bar u(C')G_{-y}=p^{-1}\bar u(C)$; by uniqueness,
the map for $-y$ is inverse to the map for $y$. The boundary coordinates
and $Z_{11}=C_{\rk+1,\rk+1}$ are preserved by \zcref[noname]{item:od-g-fact}.
For the measure, $X'$ depends only on $X$, and $Z'=LZ\,{}^tL$ with $L$
depending only on $X$. Order the free entries of $X$ by the difference of
the indices of the corresponding entries of $\antid{\rk}X$. By the proof of
\zcref[noname]{item:od-g-fact}, the entry of $X'$ in a given position is
the corresponding entry of $X$ plus a polynomial in the entries of $X$ of
strictly smaller order: the entries of $\sum_{i\ge1}(KY')^iK$ in a
position of difference $e$ involve entries of $K$ of difference at most
$e-1$. Hence the Jacobian matrix is block unitriangular with respect to
this order, followed by the coordinates of $Z$, and its determinant is the
determinant of $Z\mapsto LZ\,{}^tL$ on $\SymMat_\rk$, which is $(\det
L)^{\rk+1}=1$.

\zcref[noname]{item:od-g-phase} We have $\psi_{N_M}(p)=\psi(\sum_{i<\Nd}
a_{i,i+1})$, and $(\antid{\Nd}{}^tM\antid{\Nd})_{i,i+1}=M_{\Nd-i,\Nd+1-i}$ for any matrix $M$;
hence $\sum_ia_{i,i+1}$ is the sum of the first superdiagonal of
$Q_C^{-1}$, which is minus the sum $\Sigma$ of the first superdiagonal of
$Q_C$, because $Q_C-1$ is strictly upper triangular. The first
superdiagonal of $Q_C$ consists of those of $P_C$ and of $Q'_C$ and of the
entry $(\rk,1)$ of $-\antid{\rk}Z\check DY^\dagger$, which vanishes because the
first column of $Y^\dagger$ is zero. Write $P_C=1+DYD-\antid{\rk}{}^tXYD$ and
$Q'_C=1+Y^\dagger-\antid{\rk}X\check DY^\dagger$ (using $\check D^2=1$). The
matrices $DYD$ and $Y^\dagger$ contribute only if $d=1$, and then
$\sum_iD_iD_{i+1}y_i+\sum_iy_{\rk-i}=-\sum_iy_i+\sum_iy_i=0$. For the other
terms, $(\antid{\rk}{}^tXYD)_{i,i+1}=X_{j,\rk+1-i}\,y_jD_{i+1}$ with $j=i+1-d$, and
$\rk+1-i=r+2-j$, $D_{i+1}=D_{j+d}=(-1)^{r+1-j}$; so their sum is
$\sum_{j=1}^r(-1)^{r+1-j}y_jx_j$. Similarly
$(\antid{\rk}X\check DY^\dagger)_{i,i+1}=X_{\rk+1-i,k}\check D_kY^\dagger_{k,i+1}$ with
$k=i+1-d$; putting $j=\rk-i$, this is $x_{j+1}\,(-1)^{r+1-j}\,y_j$, since
$X_{\rk+1-i,k}=X_{j+1,r+1-j}$, $\check D_k=(-1)^k=(-1)^{r+1-j}$ and
$Y^\dagger_{k,k+d}=y_{r+1-k}=y_j$, and $x_{r+1}=X_{r+1,1}=0$. Hence
$-\Sigma=\langle x(C),y\rangle_r$.
\end{proof}

\begin{proposition}[Root exchange]\label{prop:od-root}
Let $\lev\ge1$ and let $j\in I({}^\wS\tau,-\frac12)$ satisfy
$j(xh)=\Kch^D_\lev(h)j(x)$ for $h\in\Kc^D_\lev$. Then the integrals
$\mathsf A_r(j^\flat)$, $1\le r\le\rk$, converge absolutely,
\[
 \mathsf A_{r+1}(j^\flat)=q^{r(2(\rk-r)-1)\lev}\,\mathsf A_r(j^\flat)
 \quad(1\le r<\rk),\qquad\text{and}\qquad
 \mathsf A_\rk(j^\flat)=q^{e_\rk\lev}\,\mathsf A_1(j^\flat).
\]
\end{proposition}

\begin{proof}
By \zcref{lem:od-source-start}, the function $C\mapsto
j^\flat(\bar u(C)u(Z_0))$ on $\mathcal C_1$ is compactly supported; so is its
restriction to the closed subspaces $\mathcal C_r$, which gives the absolute
convergence. The function $j^\flat$ satisfies
$j^\flat(xh)=\Kch_\lev(h)j^\flat(x)$ for $h\in\Kc_\lev$, since
$\Kch^D_\lev(g_0hg_0^{-1})=\Kch_\lev(h)$ and the lifts are those of
\zcref[noname]{item:od-l-prop} of \zcref{lem:od-lifts}.

Fix $1\le r<\rk$, put $d=\rk-r$, and for $x\in \lf^r$ put
\[
 \mathsf B_r(x)=\int_{\mathcal C_r(x)}j^\flat\bigl(\bar u(C)u(Z_0)\bigr)\,
 \psi\bigl(\tfrac12C_{\rk+1,\rk+1}\bigr)\,dC_x .
\]
This is a compactly supported function on $\lf^r$, and
$\mathsf B_r(0)=\mathsf A_{r+1}(j^\flat)$. Let $x^0\in(\fp^{(2d-1)\lev})^r$,
and let $C_0\in\mathcal C_r$ have the boundary coordinates $x^0$ and all
other coordinates zero. Its nonzero entries $C_{ab}$ have $a+b=\rk+r+2$, so
that $\bar u(C_0)\in\Kc_\lev$ by \zcref[noname]{item:od-k-box} of
\zcref{lem:od-kc}, and $\Kch_\lev(u(Z_0)^{-1}\bar u(C_0)u(Z_0))=1$ by
\zcref[noname]{item:od-d-z} of \zcref{lem:od-kd}, since
$(C_0)_{\rk+1,\rk+1}=0$. Since
$\bar u(C+C_0)u(Z_0)=\bar u(C)u(Z_0)\cdot u(Z_0)^{-1}\bar u(C_0)u(Z_0)$, we get
$j^\flat(\bar u(C+C_0)u(Z_0))=j^\flat(\bar u(C)u(Z_0))$, and the
translation $C\mapsto C+C_0$ maps $\mathcal C_r(x)$ onto
$\mathcal C_r(x+x^0)$, preserving $dC_x$ and $C_{\rk+1,\rk+1}$. Hence
$\mathsf B_r(x+x^0)=\mathsf B_r(x)$; in particular $\mathsf B_r$ is locally
constant.

For $y\in \lf^r$ let $\tilde y$ be the canonical lift of $y_d(y)$ and put
$\mathsf F_r(y)=\mathsf A_r\bigl(R(s_0(g_0)^{-1}\tilde y\,s_0(g_0))j^\flat\bigr)$.
Since $s_0(u(Z_0))s_0(g_0)^{-1}=s_0(g_*)$ and $s_0(g_*)\tilde y\,s_0(g_*)^{-1}$
is the canonical lift of $G_y$, the integrand of $\mathsf F_r(y)$ at $C$ is
$j^\flat(\bar u(C)G_yu(Z_0))\psi(\frac12C_{\rk+1,\rk+1})$. By \zcref{lem:od-gauss} the integrand equals $\psi(\langle x(C),y\rangle_r)\,j^\flat(\bar u(C')u(Z_0))\,
\psi(\frac12C'_{\rk+1,\rk+1})$, because $j^\flat$ is left
$(N_{M}U,\psi_{N_M})$-equivariant for canonical lifts
(\zcref{def:si-local-induced}). The change of variables $C'\mapsto C$ of
\zcref[noname]{item:od-g-bij} of that lemma shows that the integral
converges absolutely and
\[
 \mathsf F_r(y)=\int_{\lf^r}\mathsf B_r(x)\,\psi\bigl(\langle x,y\rangle_r\bigr)\,dx .
\]
Since the matrix of $\langle\cdot,\cdot\rangle_r$ lies in $\GL_r(\Z)$ and the
measures are self-dual, Fourier inversion gives
$\int_{\lf^r}\mathsf F_r(y)\,dy=\mathsf B_r(0)=\mathsf A_{r+1}(j^\flat)$. The
invariance of $\mathsf B_r$ under $(\fp^{(2d-1)\lev})^r$ gives
$\mathsf F_r(y)=\psi(-\langle x^0,y\rangle_r)\mathsf F_r(y)$ for all such
$x^0$; since $\psi$ has \ordw{} zero and the matrix of the pairing lies
in $\GL_r(\Z)$, $\mathsf F_r$ vanishes outside $\mathfrak a^r$,
$\mathfrak a=\fp^{(1-2d)\lev}$. For $y\in\mathfrak a^r$ the element
$y_d(y)$ lies in $\Kc^D_\lev$ and $\Kch^D_\lev(y_d(y))=1$
(\zcref[noname]{item:od-d-y} of \zcref{lem:od-kd}); hence
$R(s_0(g_0)^{-1}\tilde y\,s_0(g_0))j^\flat=j^\flat$, by the transformation law
of $j$, and $\mathsf F_r(y)=\mathsf A_r(j^\flat)$. Therefore
\[
 \mathsf A_{r+1}(j^\flat)=\vol(\mathfrak a^r)\,\mathsf A_r(j^\flat)
 =q^{r(2(\rk-r)-1)\lev}\,\mathsf A_r(j^\flat).
\]
Since $\sum_{r=1}^{\rk-1}r(2(\rk-r)-1)=(2\rk-1)\frac{\rk(\rk-1)}2-\frac{(\rk-1)\rk(2\rk-1)}3
=e_\rk$, we obtain $\mathsf A_\rk(j^\flat)=q^{e_\rk\lev}\mathsf A_1(j^\flat)$.
\end{proof}

\subsubsection{The lower-triangle integral}\label{sub:od-triangle}

For $2\le r\le4\rk$ let $U_{[r]}$ be the group of the $u(B)$ with $B_{ij}=0$
unless $i+j=r$, and $\bar U_{[r]}$ the group of the $\bar u(C)$ with
$C_{ij}=0$ unless $i+j=r$; they carry the measures $\prod d_\psi B_{ij}$,
respectively $\prod d_\psi C_{ij}$, over the independent entries
$i\le j$, $i+j=r$. Let $\bar U^\triangle=\prod_{r\ge \Nd+2}\bar U_{[r]}$ be the
group of the $\bar u(C)$ with $C_{ij}=0$ for $i+j<\Nd+2$, with the product
measure $dC$. By \zcref{def:od-source}, $\mathcal C_\rk$ is the space of the
$C$ with $\bar u(C)\in\bar U^\triangle$, with the same measure: for
$C\in\mathcal C_\rk$ the entry $C_{ab}$ vanishes unless $a+b\ge \Nd+2$, since
$X_{ij}=C_{i,\rk+j}$ and $Z_{ij}=C_{\rk+i,\rk+j}$. For $\Nd\le r\le4\rk$ let
\[
 D_r=N_{M}\cdot\prod_{r'\le r}U_{[r']}\cdot\prod_{r'\ge r+2}\bar U_{[r']} .
\]

\begin{lemma}[The groups $D_r$]\label{lem:od-dr}
Let $\Nd\le r\le4\rk$, and let $\lambda_r$ be the cocharacter
$t\mapsto m(\diag(t^{\mu_1},\dots,t^{\mu_\Nd}))$ with $\mu_i=r+1-2i$.
\begin{enumerate}[label=\textup{(\alph*)},ref=\alph*]
\item\label{item:od-dr-group} $D_r$ is the group of $\lf$-points of the
 unipotent radical of the parabolic subgroup of $\alg G^\sharp$ attached to
 $\lambda_r$. The map $\theta_r(n\,u\,\bar u)=\psi_{N_M}(n)$, for $n\in
 N_{M}$, $u\in\prod_{r'\le r}U_{[r']}$ and $\bar u\in\prod_{r'\ge
 r+2}\bar U_{[r']}$, is a character of $D_r$.
\item\label{item:od-dr-comm} Let $\Nd<s\le4\rk$, $K_s=D_s\cap D_{s-1}$,
 $X_s=\bar U_{[s+1]}$ and $Y_s=U_{[s]}$. Then $D_s=K_sY_s$ and
 $D_{s-1}=K_sX_s$; $\theta_s=\theta_{s-1}$ on $K_s$; for $x\in X_s$ and
 $k\in K_s$, $xkx^{-1}\in K_s$ and $\theta_s(xkx^{-1})=\theta_s(k)$; and for
 $x=\bar u(C)\in X_s$ and $y=u(B)\in Y_s$,
 \[
  xy=y\,x\,c,\qquad c\in K_s,\qquad
  \theta_s(xcx^{-1})=\theta_s(c)=\psi\bigl(-\beta_s(B,C)\bigr),
 \]
 where $\beta_s(B,C)=\sum_{i<\Nd}(BC)_{i,i+1}$.
\item\label{item:od-dr-pair} In the notation of
 \zcref[noname]{item:od-dr-comm}, put $b_i=B_{i,s-i}$ and $c_j=C_{j,s+1-j}$.
 Then $\beta_s(B,C)=\sum_{s-\Nd\le i<s/2}b_i(c_i+c_{i+1})+[s\text{ even}]\,
 b_{s/2}c_{s/2}$, where $c_{s-\Nd}=0$. The coordinates $c_j$ of $X_s$ are
 indexed by $s+1-\Nd\le j\le(s+1)/2$, the coordinates $b_i$ with $i<s/2$
 by $s-\Nd\le i<s/2$, and the linear map $(c_j)\mapsto(c_i+c_{i+1})_{i}$
 between these two sets of coordinates is unitriangular.
\end{enumerate}
\end{lemma}

\begin{proof}
\zcref[noname]{item:od-dr-group} Under $\Ad\lambda_r(t)$ the coordinate
$A_{ij}$ of $N_M$ has weight $\mu_i-\mu_j=2(j-i)$, the coordinate
$B_{ij}$ of $U$ has weight $\mu_i+\mu_j=2(r+1-i-j)$, and the coordinate
$C_{ij}$ of $\bar U$ has weight $2(i+j-r-1)$. Hence the root subgroups
of positive weight are those of $N_M$, of $U_{[r']}$ with $r'\le r$ and of
$\bar U_{[r']}$ with $r'\ge r+2$; their product, in any order, is the
unipotent radical of the parabolic subgroup attached to $\lambda_r$. All
weights are even and positive, so that the commutator subgroup of $D_r$
has weights at least $4$, while the coordinates $A_{i,i+1}$ have weight
$2$. Hence the map that sends an element to its coordinates $A_{i,i+1}$
is a homomorphism of $D_r$ to $\lf^{\Nd-1}$, trivial on $U$ and $\bar U$, and
$\theta_r$ is $\psi$ of the sum of these coordinates.

\zcref[noname]{item:od-dr-comm} Use the cocharacter
$t\mapsto m(\diag(t^{\nu_1},\dots,t^{\nu_\Nd}))$ with $\nu_i=2s+1-4i$. The
coordinates $A_{ij}$, $B_{ij}$, $C_{ij}$ have weights $4(j-i)$,
$2(2s+1-2i-2j)$ and $2(2i+2j-2s-1)$. Thus $X_s$ and $Y_s$ have weight $2$,
the coordinates $A_{i,i+1}$ weight $4$, and all other coordinates of
$D_s$ and $D_{s-1}$ weight at least $6$; let $V_{\ge w}$ be the unipotent
group of the coordinates of weight at least $w$. Then $K_s=V_{\ge4}$,
$D_s=K_sY_s$, $D_{s-1}=K_sX_s$, and $\theta_s$, $\theta_{s-1}$ are both
$\psi$ of the sum of the coordinates $A_{i,i+1}$ on $K_s$ and trivial on
$V_{\ge6}$. For $x\in X_s$, $k\in K_s$ we have $xkx^{-1}k^{-1}\in V_{\ge6}$.
For $x=\exp X$ and $y=\exp Y$ with $X=\sm00{\antid{\Nd}C}0$ and $Y=\sm0{B\antid{\Nd}}00$,
the element $c=x^{-1}y^{-1}xy$ satisfies $xy=yxc$, and by the
Campbell--Hausdorff formula $c\in\exp([X,Y])V_{\ge6}$. Now
$[X,Y]=\diag(-BC,\antid{\Nd}CB\antid{\Nd})$ is the differential of $m$ at $-BC$, whose
coordinates $A_{i,i+1}$ are $-(BC)_{i,i+1}$. Finally $xcx^{-1}\in
cV_{\ge6}$.

\zcref[noname]{item:od-dr-pair} We have $\beta_s(B,C)=\sum_iB_{i,s-i}
C_{s-i,i+1}$, the sum over the $i$ with $1\le i<\Nd$ and $1\le s-i\le \Nd$.
For $i<s/2$ the term is $b_ic_{i+1}$; for $i>s/2$ the term is $b_{s-i}c_{s-i}$; for $i=s/2$ the term is $b_{s/2}c_{s/2}$. The index ranges follow from
$1\le i,j\le \Nd$, and $s\ge \Nd+1$.
\end{proof}

For a smooth function $j$ on $\Mp(\Wsh)$ that is left
$(D_s,\theta_s)$-equivariant, that is $j(dx)=\theta_s(d)j(x)$ for $d\in D_s$
with its canonical lift, put
\[
 (E_sj)(x)=\int_{X_s}j(\bar u\,x)\,d\bar u\qquad(\Nd<s\le4\rk).
\]

\begin{lemma}[The slice integrals]\label{lem:od-slice}
Let $\Nd<s\le4\rk$, and let $j$ be smooth and left
$(D_s,\theta_s)$-equivariant.
\begin{enumerate}[label=\textup{(\alph*)},ref=\alph*]
\item\label{item:od-sl-supp} For every $x$, the function $\bar u\mapsto
 j(\bar ux)$ on $X_s$ is locally constant and compactly supported.
\item\label{item:od-sl-eq} $E_sj$ is smooth, left
 $(D_{s-1},\theta_{s-1})$-equivariant, and $E_s$ commutes with right
 translations.
\end{enumerate}
\end{lemma}

\begin{proof}
\zcref[noname]{item:od-sl-supp} The function $j$ is right invariant under a
compact open subgroup $\mathcal K$; then $Y^0=Y_s\cap x\mathcal Kx^{-1}$ is a
compact open subgroup of $Y_s$. For $\bar u=\bar u(C)\in X_s$ and $y=u(B)\in
Y^0$, \zcref[noname]{item:od-dr-comm} of \zcref{lem:od-dr} gives
$j(\bar ux)=j(\bar uyx)=\theta_s(y)j(\bar ucx)=\psi(-\beta_s(B,C))
j(\bar ux)$, the identities holding for the canonical lifts, since all
elements involved lie in the group $V_{>0}$ of the proof of that lemma. If
$j(\bar ux)\ne0$, then $\beta_s(B,C)\in\cO$ for $B$ in a lattice of $Y_s$,
and by \zcref[noname]{item:od-dr-pair} of \zcref{lem:od-dr} this confines
$C$ to a compact set.

\zcref[noname]{item:od-sl-eq} Right translations commute with left ones.
For $\bar u'\in X_s$, $(E_sj)(\bar u'x)=(E_sj)(x)$ by the invariance of the
measure, and $\theta_{s-1}$ is trivial on $X_s$. For $k\in K_s$,
$j(\bar ukx)=\theta_s(\bar uk\bar u^{-1})j(\bar ux)=\theta_{s-1}(k)j(\bar ux)$
by \zcref[noname]{item:od-dr-comm} of \zcref{lem:od-dr}. Since
$D_{s-1}=K_sX_s$, the equivariance follows.
\end{proof}

An element $j$ of $I({}^\wS\tau,-\frac12)$ is left
$(D_{4\rk},\theta_{4\rk})$-equivariant, since $D_{4\rk}=N_{M}U$ and
$\theta_{4\rk}=\psi_{N_M}$ (\zcref{def:si-local-induced}). Put
\[
 Tj=E_{\Nd+1}\bigl(E_{\Nd+2}(\cdots E_{4\rk}(j)\cdots)\bigr).
\]
By \zcref{lem:od-slice} this is a well defined function on $\Mp(\Wsh)$, and
$T$ commutes with right translations. If $C\mapsto j(\bar u(C)x)$ is
integrable on $\bar U^\triangle$, then
$(Tj)(x)=\int_{\bar U^\triangle}j(\bar u(C)x)\,dC$, by Fubini's theorem,
because $\bar U^\triangle$ is abelian and its measure is the product of the
measures of the $X_s=\bar U_{[s+1]}$, $\Nd<s\le4\rk$.

\begin{proposition}[The value of $T$]\label{prop:od-T}
\leavevmode
\begin{enumerate}[label=\textup{(\alph*)},ref=\alph*]
\item\label{item:od-T-value} Let $j\in I({}^\wS\tau,-\frac12)$ satisfy
 $j(xh)=\Kch_\lev(h)j(x)$ for $h\in\Kc_\lev$. Then
 $(Tj)(1)=q^{d_\rk\lev}j(1)$.
\item\label{item:od-T-hom} For $j\in I({}^\wS\tau,-\frac12)$ and $c\in
 \cO^\times$, $(Tj)(s_\psi(m(c1_\Nd))x)=\chi(c)(Tj)(x)$.
\end{enumerate}
\end{proposition}

\begin{proof}
\zcref[noname]{item:od-T-value} Put $j_{4\rk}=j$ and $j_{s-1}=E_sj_s$. Each
$j_s$ has the same right equivariance as $j$. Let $\Nd<s\le4\rk$ and write
$s=\Nd+t$ with $1\le t\le \Nd$. By \zcref[noname]{item:od-k-box} of
\zcref{lem:od-kc}, the coordinates of $Y_s\cap\Kc_\lev$ range over
$\fp^{(2t-1)\lev}$, and those of $X_s\cap\Kc_\lev$ over $\fp^{(1-2t)\lev}$; by
\zcref[noname]{item:od-dr-pair} of \zcref{lem:od-dr} and since $\psi$ has \ordw{} zero, the set of $C$ with $\beta_s(B,C)\in\cO$ for all $B$ in the
first lattice is the second lattice. As $\Kch_\lev$ is trivial on $Y_s\cap
\Kc_\lev$, the argument of \zcref[noname]{item:od-sl-supp} of
\zcref{lem:od-slice} with $x=1$ shows that $\bar u\mapsto j_s(\bar u)$ is
supported in $X_s\cap\Kc_\lev$, where $j_s(\bar u)$ equals $\Kch_\lev(\bar u)j_s(1)= j_s(1)$. Hence $j_{s-1}(1)=\vol(X_s\cap\Kc_\lev)j_s(1)=q^{(2t-1)\lev
N_t}j_s(1)$, where $N_t$ is the number of coordinates of $X_s$, that is the
number of $j$ with $\Nd+t+1-\Nd\le j\le(\Nd+t+1)/2$, which is $\rk-\lfloor t/2
\rfloor$. Hence $(Tj)(1)=q^{\lev\sum_{t=1}^{2\rk}(2t-1)(\rk-\lfloor t/2\rfloor)}
j(1)=q^{d_\rk\lev}j(1)$, by the summation in the proof of
\zcref[noname]{item:od-t-iw} of \zcref{lem:od-target}.

\zcref[noname]{item:od-T-hom} For $c\in\cO^\times$,
$j(s_\psi(m(c1_\Nd))x)=\delta_P(m(c1_\Nd))^{1/2}\abs{c}^{-\Nd/2}\kappa_\psi(s_\psi(m(c1_\Nd)))
\,\omega_{{}^\wS\tau}(c)\,j(x)=\chi(c)j(x)$, because $\abs{c}=1$,
$\kappa_\psi$ is trivial on the image of $s_\psi$, and the central character
of ${}^\wS\tau$ is $c\mapsto\omega_{\tau}(c^{-1})=\chi(c)$
(\zcref{sub:si-intertwining}; $\chi^2=1$). Moreover
$m(c1_\Nd)^{-1}\bar u(C)m(c1_\Nd)=\bar u(c^2C)$, and the substitution $C\mapsto
c^2C$ on $X_s$ preserves the measure. By induction on the stages, each
$j_s$ satisfies $j_s(s_\psi(m(c1_\Nd))x)=\chi(c)j_s(x)$; the lifts are
compatible since conjugation preserves the canonical splitting of $\bar U$.
\end{proof}

\begin{proposition}[Comparison with the triangle integral]\label{prop:od-source}
Let $\lev\ge1$ and let $j\in I({}^\wS\tau,-\frac12)$ satisfy
$j(xh)=\Kch^D_\lev(h)j(x)$ for $h\in\Kc^D_\lev$. Then
$\mathsf A_\rk(j^\flat)=(Tj)(s_0(g_0)^{-1})$, and
\[
 \Aint(j,\Phi_\lev;1)=q^{-\delta_\rk\lev/2}\,(Tj)\bigl(s_0(g_0)^{-1}\bigr),
 \qquad\delta_\rk=\rk^2+2e_\rk .
\]
\end{proposition}

\begin{proof}
Let $C\in\mathcal C_\rk$. We have
$(Z_0C)_{ab}=(Z_0)_{a,\Nd+1-a}C_{\Nd+1-a,b}$, and $C_{\Nd+1-a,b}\ne0$ implies
$b\ge a+1$; hence $Z_0C$ is strictly upper triangular. Multiplying out, one checks that
\[
 \bar u(C)\,u(Z_0)=m(a)\,u(Z_0+Z_0CZ_0)\,\bar u(C'),
\]
where $a=(1+Z_0C)^{-1}$ and $C'=C(1+Z_0C)^{-1}=(1+CZ_0)^{-1}C$.
Here $a$ is upper unitriangular, and $C'\in\mathcal C_\rk$: $(1+CZ_0)^{-1}$ is
lower unitriangular, since $CZ_0$ is strictly lower triangular, so that
$C'_{ab}$ is a combination of the $C_{kb}$ with $k\le a$. The inverse map is
$C=(1-C'Z_0)^{-1}C'$, and since $C'=C-CZ_0C+CZ_0CZ_0C-\cdots$, where the
entry $(a,b)$ of each correction involves only entries $C_{ik}$ with
$i+k<a+b$, the map preserves $dC$. The first superdiagonal of $a$ is that
of $-Z_0C$, so that
$\sum_{i<\Nd}a_{i,i+1}=-\sum_{i<\Nd}\zeta_iC_{\Nd+1-i,i+1}$, with
$\zeta_i=(Z_0)_{i,\Nd+1-i}$. The terms for $i$ and $\Nd-i$ involve the same
entry of $C$, with the coefficient $-(\zeta_i+\zeta_{i+1})$, which vanishes
for $i<\rk$, consecutive $\zeta_i$ having opposite signs for $i<\rk$; the term
$i=\rk$ is $-\zeta_\rk C_{\rk+1,\rk+1}=-\frac12C_{\rk+1,\rk+1}$. Hence
$\psi_{N_M}(m(a))\psi(\frac12C_{\rk+1,\rk+1})=1$. The four elements lie in the
group $V_\lambda$ of the proof of \zcref{lem:od-gauss} for $d=0$, so that the
identity holds for the canonical lifts. Therefore
\[
 \mathsf A_\rk(j^\flat)=\int_{\mathcal C_\rk}j^\flat(\bar u(C'))\,dC
 =\int_{\bar U^\triangle}j^\flat(\bar u(C))\,dC=(Tj^\flat)(1)
 =(Tj)\bigl(s_0(g_0)^{-1}\bigr),
\]
the integral being absolutely convergent by \zcref{prop:od-root}; the third equality is the remark after
\zcref{lem:od-slice}, and the last holds because $T$ commutes with right
translations.

By \zcref{lem:od-source-start} and \zcref{prop:od-root},
$\Aint(j,\Phi_\lev;1)=q^{-\rk^2\lev/2}\mathsf A_1(j^\flat)
=q^{-\rk^2\lev/2}q^{-e_\rk\lev}\mathsf A_\rk(j^\flat)$, which gives the
second assertion.
\end{proof}

\subsubsection{The Whittaker value}\label{sub:od-whittaker}

Put $z=\iota(-1_W)$, and let $\tilde z_W=s_0^W(-1_W)$, so that
$\tilde\iota(\tilde z_W)=s_0(z)$ (\zcref[noname]{item:od-l-iota} of
\zcref{lem:od-lifts}).

\begin{proposition}[The Whittaker value]\label{prop:od-value}
The function $x_\lev$ lies in $\Wmod{\pi}{\psi_N}$, satisfies $x_\lev(gk)=\Kch'_\lev(k)x_\lev(g)$ for $k\in\Kc'_\lev$, and
\[
 x_\lev(1)=\chi\bigl((-1)^\rk/2\bigr)\,\omega_{\pi}(-1_W)\,
 q^{(d_\rk-\delta_\rk/2)\lev}.
\]
\end{proposition}

\begin{proof}
By \zcref{item:nt-g-model} of \zcref{def:nt-good}, $x_\lev\in\Wmod{\pi}{\psi_N}$. Let
$k\in\Kc'_\lev$, with the lift $\tilde k$ given by the splitting of
$\Kc'_\lev$; then $\tilde\iota(\tilde k)$ is the lift of $\iota(k)\in
\Kc^D_\lev$ given by the splitting (\zcref{lem:od-lifts}), so that
$W^{\mathrm{test}}_{\lev,1/2}(x\tilde\iota(\tilde k))=\Kch^D_\lev(\iota(k))
W^{\mathrm{test}}_{\lev,1/2}(x)=\Kch'_\lev(k)W^{\mathrm{test}}_{\lev,1/2}(x)$
(\zcref[noname]{item:od-s-type} of \zcref{lem:od-src}), and
$\omega_{\psi^{-1}}(\tilde k)\Phi_\lev=\Phi_\lev$
(\zcref[noname]{item:od-t-phi} of \zcref{lem:od-target}). The equivariance
of $\Dmap$ (\zcref{sub:uf-descent}) gives $x_\lev(gk)=\Kch'_\lev(k)x_\lev(g)$.

Since $x_\lev$ lies in the Whittaker space of $\pi$, on which right
translation by the central element $-1_W$ acts by $\omega_{\pi}(-1_W)$,
we have $x_\lev(-1_W)=\omega_{\pi}(-1_W)\,x_\lev(1)$. On the other hand,
by \zcref[noname]{item:uf-l-equiv} of \zcref{lem:uf-local},
\[
 x_\lev(-1_W)=\Aint\bigl(R(s_0(z))j^{\mathrm{test}}_\lev,\,
 \omega_{\psi^{-1}}(\tilde z_W)\Phi_\lev;\,1\bigr).
\]
The element $-1_W=m'(-1_\rk)$ lies in $K_0\cap P_W$, where $s_0^W$ is the
$\psi^{-1}$-splitting (\zcref{prop:mp-hyperspecial} for $\psi^{-1}$, as in
the proof of \zcref[noname]{item:od-t-phi} of \zcref{lem:od-target});
hence $\omega_{\psi^{-1}}(\tilde z_W)\Phi_\lev(y)=\Phi_\lev(-y)=\Phi_\lev(y)$
by \eqref{eq:mp-siegel-coord}. The function $j_z=R(s_0(z))j^{\mathrm{test}}_\lev$
lies in $I({}^\wS\tau,-\frac12)$ and transforms under $\Kc^D_\lev$ by
$\Kch^D_\lev$: for $h\in\Kc^D_\lev$,
$j_z(xh)=j^{\mathrm{test}}_\lev(xs_0(z)\,s_0(z)^{-1}hs_0(z))=\Kch^D_\lev(z^{-1}hz)
j_z(x)=\Kch^D_\lev(h)j_z(x)$, by \zcref[noname]{item:od-s-type} of
\zcref{lem:od-src} and \zcref[noname]{item:od-d-centre} of
\zcref{lem:od-kd}. By \zcref{prop:od-source},
\[
 x_\lev(-1_W)=q^{-\delta_\rk\lev/2}\,(Tj_z)\bigl(s_0(g_0)^{-1}\bigr).
\]
Since $j^{\mathrm{test}}_\lev=R(s_0(g_0)s_0(\wS))j^\triangle_\lev$ and $T$
commutes with right translations,
\begin{align*}
 (Tj_z)\bigl(s_0(g_0)^{-1}\bigr)&=(Tj^\triangle_\lev)\bigl(s_0(g_0)^{-1}s_0(z)
 s_0(g_0)s_0(\wS)\bigr)\\
 &=(Tj^\triangle_\lev)\bigl(s_0(m(c_01_\Nd)\wS^2)\bigr)
 =(Tj^\triangle_\lev)\bigl(s_\psi(m(c_01_\Nd))\bigr),
\end{align*}
by \zcref[noname]{item:od-e-central} of \zcref{lem:od-elements}, the fact
that $s_0$ is a homomorphism on $K^\sharp_0$, which contains all these
elements (\zcref[noname]{item:od-e-int} of \zcref{lem:od-elements}), and
\zcref[noname]{item:mp-hs-siegel} of \zcref{prop:mp-hyperspecial}. As
$c_0=(-1)^\rk/2\in\cO^\times$, \zcref{prop:od-T} and \zcref{lem:od-wt} give
\[
 (Tj^\triangle_\lev)\bigl(s_\psi(m(c_01_\Nd))\bigr)=\chi(c_0)\,
 (Tj^\triangle_\lev)(1)=\chi(c_0)\,q^{d_\rk\lev}\,j^\triangle_\lev(1)
 =\chi(c_0)\,q^{d_\rk\lev}.
\]
Combining, $\omega_{\pi}(-1_W)x_\lev(1)=\chi(c_0)q^{(d_\rk-\delta_\rk/2)\lev}$,
and the assertion follows since $\omega_{\pi}(-1_W)^2=1$.
\end{proof}

\subsection{From the Shimura integral to the local Whittaker form}\label{sub:od-projector}

The preceding calculations determine the descent pairing
$\Bt(x_\lev,y_\lev)$ through the Shimura integral
(\zcref{prop:od-shimura}), and the Whittaker values $x_\lev(1)$ and
$y_\lev(1)$ (\zcref{prop:od-value,lem:od-yl}). To determine $c(\tau)$, we
must connect this pairing with the local Whittaker form
$I_\pi^{\Bt}$ of \eqref{eq:ls-constant}. For
$x=\Dmap(W,\Phi)$, with $W\in I(\tau,\frac12)$, the invariance of
$\Bt$ and \zcref{item:nt-g-pair} of \zcref{def:nt-good} give
\begin{align*}
 I_\pi^{\Bt}(x,y)
 &=\stint_N\Bt(\pi(u)x,y)\,\psi_N(u)^{-1}\,du\\
 &=\stint_N\ZshL\bigl(\pi^\vee(u^{-1})y,W,\Phi;\tfrac12\bigr)
       \,\psi_N(u)^{-1}\,du.
\end{align*}
Thus the local Whittaker form is a stable integral of Shimura integrals
with translated dual Whittaker vectors.

The congruence character of $x_\lev$ already gives
\[
 \int_{U_\lev}\Bt(\pi(u)x_\lev,y_\lev)\,\psi_N(u)^{-1}\,du
 =\vol(U_\lev)\,\Bt(x_\lev,y_\lev).
\]
The remaining step is to identify this integral over $U_\lev$ with the
stable integral over $N$. Since the test vectors vary with $\lev$,
stabilization for each fixed pair does not by itself supply this
identification. We first apply stabilization to a fixed normalized pair
and then use the one-dimensionality of the deep character spaces to
identify its character averages with the test vectors. This gives the
comparison in \zcref{prop:od-projector}.

We use the results of Moeglin and Waldspurger on degenerate Whittaker
models \cite[Chapitre~I]{MR913667}, which hold for reductive groups over
$p$-adic fields of residue characteristic different from $2$. We recall
the part that we need, for the group $G=\Sp(W)$, its Lie algebra
$\mathfrak g$, and the nondegenerate invariant symmetric bilinear form
$\langle X,X'\rangle=\frac12\tr(XX')$ on $\mathfrak g$, which plays the
role of the form $\tr$ of \cite{MR913667}. Let $\sigma$ be an
irreducible smooth representation of $G$ on a space $V$. For a nilpotent
orbit $\mathcal O\subset\mathfrak g$ let $c_{\mathcal O}$ be the
coefficient of the Fourier transform of the invariant measure on
$\mathcal O$ in the local character expansion of $\sigma$ at the identity
\cite[Introduction and I.8]{MR913667}, and let $\mathcal N_{\mathrm{tr}}
(\sigma)$ be the set of $\mathcal O$ with $c_{\mathcal O}\ne0$. For
$Y\in\mathcal O$ and a one-parameter subgroup $\varphi$ with
$\Ad(\varphi(s))Y=s^{-2}Y$, \cite[p.~428]{MR913667} defines the space
$W_{\varphi,Y}$ of degenerate Whittaker forms, and $\mathcal N_{\mathrm{Wh}}
(\sigma)$ is the set of orbits containing a $Y$ for which some such
$W_{\varphi,Y}$ is nonzero.

Fix in addition an $\cO$-lattice $\mathfrak L\subset\mathfrak g$ with
$[\mathfrak L,\mathfrak L]\subseteq\mathfrak L$ and an element
$Y\in\mathfrak L$ of $\mathcal O$, and choose a $\varphi(\lf^\times)$-stable
complement $\mathfrak m$ of the centralizer $Y^\#$ of $Y$ in $\mathfrak g$,
together with bases of $\mathfrak m$ as in \cite[I.2]{MR913667}; they
define a lattice $\mathfrak L'$ \cite[I.2]{MR913667}. Put $t=\varphi(\varpi)$
and, for large $\lev$,
\[
 G_\lev=\exp(\varpi^\lev\mathfrak L'),\qquad
 \chi_\lev(\gamma)=\psi\bigl(\langle\varpi^{-2\lev}Y,\log\gamma\rangle\bigr)
 \quad(\gamma\in G_\lev),
\]
\[
 W_\lev=\{x\in V:\sigma(\gamma)x=\chi_\lev(\gamma)x\ (\gamma\in G_\lev)\}
\]
\cite[I.4, I.6, I.9]{MR913667}. Then \cite[Lemme~I.12]{MR913667}: if
$\mathcal O$ is a maximal element of $\mathcal N_{\mathrm{tr}}(\sigma)$, then
$\dim W_\lev=c_{\mathcal O}$ for all large $\lev$. Moreover
\cite[Th\'eor\`eme~I.16]{MR913667}: the maximal elements of $\mathcal
N_{\mathrm{tr}}(\sigma)$ and of $\mathcal N_{\mathrm{Wh}}(\sigma)$ coincide;
and \cite[Corollaire~I.17]{MR913667}: if $\mathcal O$ is maximal in
$\mathcal N_{\mathrm{tr}}(\sigma)$, then $c_{\mathcal O}=\dim W_{\varphi,Y}$
for every $Y\in\mathcal O$ and every $\varphi$ as above.

\begin{lemma}[Deep character spaces]\label{lem:od-mw}
Let $\sigma$ be an irreducible smooth representation of $G$ that admits a
nonzero linear form $\lambda$ with $\lambda(\sigma(u)x)=\psi_N(u)\lambda(x)$
for $u\in N$. Then for all sufficiently large $\lev$ the space
$V^{(\Kc'_\lev,\Kch'_\lev)}$ of vectors $x$ with
$\sigma(k)x=\Kch'_\lev(k)x$ for $k\in\Kc'_\lev$ has dimension one. The same
holds with $\psi$ replaced by $\psi^{-1}$, that is, with $\psi_N^{-1}$ and
$(\Kch'_\lev)^{-1}$ in place of $\psi_N$ and $\Kch'_\lev$.
\end{lemma}

\begin{proof}
We apply the results recalled above with $\mathfrak L=\Lie\alg G(\cO)$, the
matrices of \zcref{def:dp-forms} with entries in $\cO$, with $Y=\ynil$
and $\varphi(s)=s^{\gS'}$. Since $\ynil$ maps $e_i$ to a multiple of the
next basis vector in the order $e_1,\dots,e_\rk,e_{-\rk},\dots,e_{-1}$, and the
weights of $\gS'$ on these vectors decrease by $2$ from each to the next,
$\Ad(\varphi(s))\ynil=s^{-2}\ynil$. The element $\ynil$ is a regular
nilpotent element of $\mathfrak g$, since $\ynil$ has a single Jordan block on $W$; its orbit $\mathcal O$ has the largest dimension among nilpotent orbits, so that $\mathcal O$ is a maximal element of the set of all nilpotent
orbits for the closure order.

\emph{The Whittaker space.} The unipotent subgroup $U_\varphi$ of \cite[p.~428]{MR913667}
attached to $\varphi$ has Lie algebra the sum of the eigenspaces of
$\Ad\varphi$ with positive weights; these weights are $2(j-i)$ for the
entries $(i,j)$ with $i<j$, so that $U_\varphi=N$. All of them are at least $2$,
so that the groups $U'_\varphi$ and $U''_\varphi$ of loc.~cit.\ (denoted there by $U'$ and $U''$) are also equal to $N$, and
$W_{\varphi,\ynil}$ is the quotient of $V$ by the span of the vectors
$\sigma(u)x-\psi_\ynil(u)x$, with $\psi_\ynil(u)=\psi(\langle\ynil,\log u
\rangle)$. For $u\in N$, $\log u-(u-1)$ has zero entries on the first
superdiagonal, so that $\langle\ynil,\log u\rangle=\frac12\tr(\ynil(u-1))$
and $\psi_\ynil(u)=\psi_N(u)$ by the computation in the proof of
\zcref[noname]{item:od-t-iw} of \zcref{lem:od-target}. Thus
$W_{\varphi,\ynil}$ is the space of $\psi_N$-coinvariants, whose dual is the
space of $(N,\psi_N)$-equivariant linear forms on $V$. This dual has
dimension one, by hypothesis and by the uniqueness of Whittaker
functionals (\zcref{lem:wc-local-unique}); hence $\dim
W_{\varphi,\ynil}=1$.

\emph{The coefficient.} Since $W_{\varphi,\ynil}\ne0$, $\mathcal O\in
\mathcal N_{\mathrm{Wh}}(\sigma)$, and $\mathcal O$ is maximal there. By
\cite[Th\'eor\`eme~I.16]{MR913667}, $\mathcal O$ is maximal in $\mathcal
N_{\mathrm{tr}}(\sigma)$, and by \cite[Corollaire~I.17]{MR913667},
$c_{\mathcal O}=1$. By \cite[Lemme~I.12]{MR913667}, $\dim W_\lev=1$ for all
large $\lev$.

\emph{The lattice.} We show that the choices of \cite[I.2]{MR913667} can
be made so that $\mathfrak L'=\mathfrak L$. The lattice $\mathfrak L$ is
self-dual for $\langle\cdot,\cdot\rangle$, since $2$ is a unit. The
alternating form $B_\ynil(Z,X)=\langle\ynil,[Z,X]\rangle=\langle[\ynil,Z],X
\rangle$ on $\mathfrak L$ has radical $\mathfrak L\cap Y^\#$, and $B_\ynil$ induces a perfect pairing on $\mathfrak L/(\mathfrak L\cap Y^\#)$ if and
only if $\ad(\ynil)\mathfrak L=\{X\in\mathfrak L:\langle X,\mathfrak L\cap
Y^\#\rangle=0\}$. Both sides are saturated sublattices of the same rank
when the reduction of $\ad(\ynil)$ modulo $\fp$ has the same rank as
$\ad(\ynil)$, that is, when the reduction $\bar\ynil\in\mathfrak{sp}_{2\rk}
(\cO/\fp)$ has a centralizer of dimension $\rk$. This holds because
$\bar\ynil$ is a regular nilpotent element and the residue characteristic
is odd, hence good for $\Sp_{2\rk}$: its centralizer is spanned by the odd
powers $\bar\ynil,\bar\ynil^3,\dots,\bar\ynil^{2\rk-1}$, which lie in
$\mathfrak{sp}_{2\rk}$ and are linearly independent. The lattice $\mathfrak
L$ is the direct sum of its intersections $\mathfrak L_i$ with the weight
spaces $\mathfrak g_i$ of $\Ad\varphi$, all weights being even, and
$B_\ynil$ pairs $\mathfrak L_i$ with $\mathfrak L_{2-i}$ only. Choose bases
of the images of $\mathfrak L_i$, $i\le0$, in $\mathfrak L/(\mathfrak L\cap
Y^\#)$, the dual bases of the images of $\mathfrak L_{2-i}$, and lifts of
all these vectors to the $\mathfrak L_i$. They span a $\varphi$-stable
complement $\mathfrak m$ of $Y^\#$ with $\mathfrak m_1=0$, together with
bases as in \cite[I.2]{MR913667}, and $\mathfrak L'=\mathfrak
m\cap\mathfrak L+(\mathfrak L\cap Y^\#)=\mathfrak L$.

\emph{The groups.} For large $\lev$ the exponential map is a bijection of
$\varpi^\lev\Mat_{2\rk}(\cO)$ onto $1+\varpi^\lev\Mat_{2\rk}(\cO)$ with inverse $\log$, and $\exp$ maps $\varpi^\lev\mathfrak L$ onto $K_0(\lev)$, since $\exp X$
is symplectic if and only if $X\in\mathfrak g$. Hence $G_\lev=K_0(\lev)$,
and $t^{-\lev}G_\lev t^\lev=\Kc'_\lev$ by \zcref{lem:od-target}. For
$\gamma\in\Kc'_\lev$ we have
$\chi_\lev(t^\lev\gamma t^{-\lev})=\psi(\langle\Ad(t^{-\lev})(\varpi^{-2\lev}
\ynil),\log\gamma\rangle)=\psi(\langle\ynil,\log\gamma\rangle)$. Write
$\gamma=t^{-\lev}(1+X)t^\lev$ with $X\in\varpi^\lev\Mat_{2\rk}(\cO)$. Then
$\langle\ynil,\log\gamma-(\gamma-1)\rangle=\sum_{j\ge2}\frac{(-1)^{j+1}}j
\varpi^{-2\lev}\frac12\tr(\ynil X^j)$, and the $j$-th term lies in
$\fp^{(j-2)\lev-v(j)}$, where $v(j)$ is the valuation of $j$; this is
contained in $\cO$ for all $j\ge2$ once $\lev$ is large, the term $j=2$
being integral because $2$ is a unit. Hence
$\chi_\lev(t^\lev\gamma t^{-\lev})=\Kch'_\lev(\gamma)$ for large $\lev$,
by \zcref[noname]{item:od-t-conj} of \zcref{lem:od-target}, and
$V^{(\Kc'_\lev,\Kch'_\lev)}=\sigma(t^{-\lev})W_\lev$ has dimension one.

For $\psi^{-1}$ the same argument applies to the character $\psi^{-1}$,
which also has \ordw{} zero; the characters $\psi_N$, $\chi_\lev$ and
$\Kch'_\lev$ are replaced by their inverses.
\end{proof}

We apply this to $\pi$ and to $\pi^\vee$. For $\lev\ge1$ let $P_\lev$ be
the endomorphism
\[
 P_\lev x=\frac1{\vol(\Kc'_\lev)}\int_{\Kc'_\lev}\Kch'_\lev(k)^{-1}\,
   \pi(k)x\,dk
\]
of $\Wmod{\pi}{\psi_N}$. It is the projection onto the subspace
$\Wmod{\pi}{\psi_N}^{(\Kc'_\lev,\Kch'_\lev)}$, and, with $P^\vee_\lev$ as in
\zcref{sub:od-dual}, $\Bt(P_\lev x,y)=\Bt(x,P^\vee_\lev y)$ by the invariance
of $\Bt$ (\zcref{sub:nt-good}) and the change of variables
$k\mapsto k^{-1}$.

\begin{proposition}[The projector identity]\label{prop:od-projector}
For all sufficiently large $\lev$, and all $x\in
\Wmod{\pi}{\psi_N}^{(\Kc'_\lev,\Kch'_\lev)}$ and $y\in
\Wmod{\pi^\vee}{\psi_N^{-1}}^{(\Kc'_\lev,(\Kch'_\lev)^{-1})}$,
\[
 I_\pi^{\Bt}(x,y)=q^{d_\rk\lev}\,\Bt(x,y)=c(\tau)\,x(1)\,y(1).
\]
Moreover, the contragredient character space in the statement is spanned
by the vector $y_\lev$ of
\zcref{lem:od-yl}.
\end{proposition}

\begin{proof}
Fix $x_*\in\Wmod{\pi}{\psi_N}$ with $x_*(1)=1$, and let $y_*$ be as in
\zcref{sub:od-dual}, so that $y_*(1)=1$. These vectors are fixed
independently of $\lev$. We may therefore take $\lev$ so large that
$x_*$ and $y_*$ are fixed by $K_0(\lev)$, that \zcref{lem:od-mw}
applies to $\pi$ and to $\pi^\vee$, and that $U_\lev$ contains a compact
open subgroup of $N$ at which the stable integral
$I_\pi^{\Bt}(x_*,y_*)$ stabilizes
(\eqref{eq:wc-stable}; \zcref{lem:od-target}).

By the factorization
$\Kc'_\lev=U_\lev\bar B'_\lev$ of \zcref[noname]{item:od-t-iw} of
\zcref{lem:od-target}, and since $\bar B'_\lev\subseteq K_0(\lev)$ fixes
$x_*$ and $\Kch'_\lev$ is trivial on $\bar B'_\lev$,
\[
 P_\lev x_*=\frac1{\vol(U_\lev)}\int_{U_\lev}\psi_N(u)^{-1}\pi(u)x_*\,du .
\]
Evaluating at $1$ gives $(P_\lev x_*)(1)=1$, because $x_*(u)=\psi_N(u)
x_*(1)$. Likewise $y_\lev=P^\vee_\lev y_*$ satisfies $y_\lev(1)=1$
(\zcref{lem:od-yl}). The adjointness of the projectors and
$P_\lev^2=P_\lev$ give
\begin{align*}
 \Bt(P_\lev x_*,P^\vee_\lev y_*)&=\Bt(P_\lev^2x_*,y_*)=\Bt(P_\lev x_*,y_*)\\
 &=\frac1{\vol(U_\lev)}\int_{U_\lev}\Bt(\pi(u)x_*,y_*)\,\psi_N(u)^{-1}\,du
 =\frac{I_\pi^{\Bt}(x_*,y_*)}{\vol(U_\lev)} .
\end{align*}
The last equality uses stabilization for the fixed pair $(x_*,y_*)$;
in \eqref{eq:wc-stable} we have $R=N$ because $G$ is symplectic.
By \eqref{eq:ls-constant}, the numerator is $c(\tau)$.

We now use \zcref{lem:od-mw}. The two character spaces are spanned by
$P_\lev x_*$ and by $P^\vee_\lev y_*=y_\lev$, respectively. Since both
spanning vectors have value $1$ at the identity, every pair in the
statement satisfies
\[
 x=x(1)P_\lev x_*,\qquad y=y(1)P^\vee_\lev y_*.
\]
Bilinearity, \eqref{eq:ls-constant}, and
$\vol(U_\lev)=q^{d_\rk\lev}$
(\zcref[noname]{item:od-t-iw} of \zcref{lem:od-target}) now give
\[
 I_\pi^{\Bt}(x,y)=c(\tau)x(1)y(1)
 =\vol(U_\lev)\,\Bt(x,y),
\]
as required. In particular, the explicitly descended vector satisfies
$x_\lev=x_\lev(1)P_\lev x_*$, while
$y_\lev=P^\vee_\lev y_*$ by its construction. This identifies the
computed pairing with the stable Whittaker form without assuming a
stabilization threshold for the varying test vectors.
\end{proof}

\subsection{Completion of the proof}\label{sub:od-proof}

\begin{proof}[Proof of \zcref{thm:od-main}]
Let $\lev$ be so large that \zcref{lem:od-howe,lem:od-wt,lem:od-yl,lem:od-mw}
and \zcref{prop:od-projector,prop:od-shimura} apply, and let $y_\lev$ be as
in \zcref{lem:od-yl}. The section $W^{\mathrm{test}}_{\lev,s}$ is a
holomorphic section of $I(\tau,s)$, being the right translate by an
element over $K^\sharp_0$ of the holomorphic section $W^\triangle_{\lev,s}$
(\zcref{lem:od-wt}), and $\Mint(\frac12)W^{\mathrm{test}}_{\lev,1/2}=
j^{\mathrm{test}}_\lev$ (\zcref{sub:od-source-section}). By
\zcref{item:nt-g-pair} of \zcref{def:nt-good}, which extends to holomorphic
sections by linearity (\zcref{rem:nt-holo}),
\[
 \Bt(x_\lev,y_\lev)=\ZshL\bigl(y_\lev,W^{\mathrm{test}}_{\lev,s},\Phi_\lev;
 s\bigr)\big|_{s=1/2}=q^{-\delta_\rk\lev/2},
\]
by \zcref{prop:od-shimura}: the integral converges absolutely for every
$s$ and is constant, so that its meromorphic continuation
(\zcref[noname]{item:uf-s-conv} of \zcref{lem:uf-shimura}) is this
constant.

By \zcref{prop:od-value}, $x_\lev$ has the congruence character required
in \zcref{prop:od-projector}; the corresponding assertion for $y_\lev$
and the normalization $y_\lev(1)=1$ are given by \zcref{lem:od-yl}.
The projector identity therefore connects the computed Shimura integral
with the local Whittaker form:
\[
 I_\pi^{\Bt}(x_\lev,y_\lev)
 =q^{d_\rk\lev}\Bt(x_\lev,y_\lev)
 =q^{(d_\rk-\delta_\rk/2)\lev}.
\]
On the other hand, \eqref{eq:ls-constant} and the Whittaker value in
\zcref{prop:od-value} give
\[
 I_\pi^{\Bt}(x_\lev,y_\lev)
 =c(\tau)x_\lev(1)y_\lev(1)
 =c(\tau)\,\chi(c_0)\,\omega_{\pi}(-1_W)\,
 q^{(d_\rk-\delta_\rk/2)\lev}.
\]
Comparing these two evaluations of the local Whittaker form, and using
$\chi(c_0)^2=\chi(c_0^2)=1$ and $\omega_{\pi}(-1_W)^2=1$, we obtain
$c(\tau)=\chi(c_0)\,\omega_{\pi}(-1_W)$.
\end{proof}

\section{The local identity in residue characteristic two}\label{sec:dy}

In this section $\lf$ is nonarchimedean of residue characteristic $2$ and
$\psi$ has \ordw{} zero. We prove the local identity \eqref{eq:dp-local}
in this case (\zcref{thm:dy-main}). The proof has the structure of
\zcref{sec:od}: explicit data whose
Shimura integral and Whittaker value can be computed, and the
one-dimensionality of deep character spaces. The results of
\zcref{sec:od} that do not use the parity of the residue characteristic
are used without change; they are listed in \zcref{sub:dy-statement}.
Three points are different.
\begin{enumerate}[label=\textup{(\arabic*)},ref=\arabic*]
\item\label{item:dy-i-lifts} There is no hyperspecial splitting. We use
 instead the lifts that fix the indicator function of a lattice in the
 Schr\"odinger model (\zcref{lem:dy-lifts}). They exist on the
 congruence subgroups of level at least $e=v(2)$.
\item\label{item:dy-i-char} The element $u(Z_0)$ is not integral, so
 that the character $\Kch_\lev$ of \zcref{sec:od} cannot be transported
 by $g_0$. We use on the same groups $\Kc_\lev$ a character $\Xch_\lev$
 defined in Iwahori coordinates, whose differential is $\frac12\tr(\fnil^Z
 \,\cdot\,)$ with $\fnil^Z=u(Z_0)\fnil u(Z_0)^{-1}$ (\zcref{lem:dy-char}),
 and a homogeneity argument replaces the trace computations of
 \zcref{sec:od} (\zcref{lem:dy-homog}). The test section is supported on
 the identity cell.
\item\label{item:dy-i-central} The central translate is evaluated by an
 identity in the Weil representation (\zcref{lem:dy-kernel}) and a Gauss
 sum (\zcref{lem:dy-count}).
\end{enumerate}
As in \zcref{sec:od}, the one-dimensionality of the deep character spaces
is used only at the end (\zcref{sub:dy-projector}); it is provided by
Varma's extension of the results of Moeglin and Waldspurger to residue
characteristic~$2$ \cite{MR3229979}.

\paragraph{Standing assumptions.} We keep the setting and the notation of
\zcref{sub:nt-good}. Throughout this section the residue characteristic of $\lf$
is $2$, and $\psi$ has \ordw{} zero, that is, $\psi$ is trivial on $\cO$ and not on $\fp^{-1}$. We fix a uniformizer $\varpi$, and put $e=v(2)$. Every
additive coordinate on $\lf$ carries the measure $d_\psi x$, for which $\cO$
has volume one. We use
the bases, coordinates and elements of \zcref{sec:od}: the basis
\eqref{eq:od-basis}, the elements $m(A)$, $u(B)$, $\bar u(C)$ of $\Gsh$
and $m'(a)$, $n'(b)$, $\bar n'(c)$ of $G$, the groups $N$, $N_\rk$ and
$\bar B_\rk$, the cross group $A_\Xfl$ (\zcref{def:od-cross}), the integers
$h_i$, the gradings $\gS$, $\gS_D$, $\gS'$, the nilpotent elements
$\fnil$, $\ynil$, $\fnil_X$, the lattices $\Lambda^\sharp$, $\Lambda_W$ and
the groups $K^\sharp_0=\Sp(\Lambda^\sharp)$, $K_0=\Sp(\Lambda_W)$ with
their principal congruence subgroups $K^\sharp_0(\lev)$, $K_0(\lev)$
(\zcref{sub:od-data}), the groups $\Kc_\lev=\varpi^{-\lev\gS}
K^\sharp_0(\lev)\varpi^{\lev\gS}$ and $K_{M,\lev}$, the elements
$\epsilon$, $g_*$, $g_0$, $Z_0$, $c_0=(-1)^\rk/2$, $E$, $\check E$, $c^+$,
$y_d(y)$, the lattices $L_\lev$, the functions $\Phi_\lev$, the groups
$U_\lev$, $\bar B'_\lev$, $\bar B_{\rk,\lev}$ and the exponents $d_\rk$, $e_\rk$,
$\delta_\rk$ (\zcref{sub:od-test,sub:od-target,sub:od-dual}). Matrices
are taken in the basis \eqref{eq:od-basis}, or in paired coordinates
(\zcref{sub:mp-coordinates}) when the Weil representation is computed.
In paired coordinates $m(A)$, $u(B)$ and $\bar u(C)$ are the matrices
$\diag(A,{}^tA^{-1})$, $\sm{1}{B}{0}{1}$ and $\sm{1}{0}{C}{1}$, with the
same $A$, $B$ and $C$.

\subsection{The statement}\label{sub:dy-statement}

The measures are those of \zcref{def:od-measures}; in particular $G$
carries $\meas{\omega_G^{\st}}_\psi$. Let $\widetilde\wS{}^{\mathcal F}=
[\wS,1]_\psi$ be the Fourier lift of \zcref{lem:dp-fourier}, so that
$\omega_\psi(\widetilde\wS{}^{\mathcal F})=\Wop(\wS)$. In this section
$\Mint^{\mathcal F}(s)$ denotes the operator of \eqref{eq:si-raw}
formed with $\widetilde\wS{}^{\mathcal F}$ in place of
$\widetilde\wS$, and $\Dmap^{\mathcal F}$, $\Bt^{\mathcal F}$ and
$c^{\mathcal F}(\tau)$ denote the descent map, the descent
pairing and the local constant formed with $\widetilde\wS{}^{\mathcal F}$ (\zcref{sub:nt-good}).
The results of \zcref{sec:si,sec:uf,sec:dp} used below hold for
$\Mint^{\mathcal F}$ with the same proofs, since
$\Mint^{\mathcal F}=b_{\rk}\Mint$.

\begin{theorem}[The local identity in residue characteristic two]\label{thm:dy-main}
Suppose that the residue characteristic of $\lf$ is $2$ and that $\psi$ has
\ordw{} zero. Let $\tau$ be a \dgood{} representation of $\GL_\Nd(\lf)$, with
central character $\chi$ and descent $\pi$. Then
\[
 c^{\mathcal F}(\tau)=\chi\bigl((-1)^\rk/2\bigr)\,\omega_{\pi}(-1_W),
 \qquad
 c(\tau)=\hilb{-1}{-1}_\lf^{\lfloor \rk/2\rfloor}\,\chi\bigl((-1)^\rk/2\bigr)\,
 \omega_{\pi}(-1_W).
\]
\end{theorem}

The second identity follows from the first by \eqref{eq:ls-fourier}, and is the identity \eqref{eq:dp-local}. No temperedness is
needed. The proof of the first identity occupies the rest of this
section and is completed in \zcref{sub:dy-proof}.

\paragraph{Results of \zcref{sec:od} used here.} The following
statements of \zcref{sec:od} do not depend on the parity of the residue
characteristic, and their proofs apply without change:
\zcref{def:od-forms,def:od-measures,lem:od-measure};
\zcref{lem:od-km,lem:od-howe}, for the Howe vectors of \zcref{sub:od-howe};
\zcref{def:od-cross,lem:od-cross}; \zcref{lem:od-cross-int}, for any lift
$\widetilde\wo$ (\zcref{lem:dy-cover} below); the definitions of
\zcref{sub:od-howe,sub:od-data,sub:od-target}; \zcref[noname]{item:od-k-box} and
\zcref[noname]{item:od-k-iw} of \zcref{lem:od-kc};
\zcref[noname]{item:od-e-S}--\zcref[noname]{item:od-e-z} of
\zcref{lem:od-elements}, which are identities between matrices with
entries in $\Z[\frac12]$, and the assertions of
\zcref[noname]{item:od-e-int} that $g_*\in K^\sharp_0$ and that $u(Z_0)$
commutes with $\gS$; \zcref{lem:od-dr,lem:od-slice} and the operator $T$
of \zcref{sub:od-triangle}; \zcref{def:od-source} and
\zcref{lem:od-gauss}. In \zcref{lem:od-gauss} the identities for the lifts
are proved with canonical lifts of unipotent elements only. The other
assertions of \zcref[noname]{item:od-e-int} fail in residue characteristic $2$: the entries
$\pm\frac12$ of $Z_0$ and the scalar $c_0$ are not integral.

\subsection{Explicit test data: the Howe vector and the induced section}\label{sub:dy-test}

As in \zcref{sub:od-test}, we construct a Howe vector (\zcref{sub:dy-howe})
and a test section (\zcref{sub:dy-source-section}). The congruence data in
$\Gsh$ differ from those of \zcref{sub:od-data}: there is no hyperspecial
splitting (\zcref{sub:dy-lifts}), and the character $\Kch_\lev$ is replaced
by a character $\Xch_\lev$ (\zcref{sub:dy-groups}).

\subsubsection{The Howe vector}\label{sub:dy-howe}

Fix $W_0\in\Wmod{\tau}{\psi_{N_M}}$ with $W_0(1)=1$, and let $W_\lev$ be the
Howe vector of \zcref{sub:od-howe}, formed with $W_0$ and the character
$\eta_\lev(b)=\psi\bigl(\sum_{i<\Nd}b_{i,i+1}\bigr)$ of $K_{M,\lev}$.
\zcref{lem:od-km,lem:od-howe} hold, with the same proofs, which do not use the
parity of the residue characteristic (\zcref{sub:dy-statement}). Thus
$W_\lev(ab)=\eta_\lev(b)W_\lev(a)$ for $b\in K_{M,\lev}$, and for all
sufficiently large $\lev$ we have $W_\lev(1)=1$, the values
$W_\lev(\diag(h,1_\rk))$, $h\in\GL_\rk(\lf)$, are those of
\zcref{lem:od-howe}, and $\vol(\bar B_{\rk,\lev})=q^{-(\rk^2+e_\rk)\lev}$.

\subsubsection{Covers and lifts}\label{sub:dy-lifts}

\paragraph{The $\C^1$-covers.} Let $\Mp(\Wsh)^{\C^1}$ and
$\Mp(W)^{\C^1}$ be the metaplectic covers of \zcref{def:mp-cover} with
$Z=\C^1$. They contain the double and the eightfold covers. As in \zcref{sub:si-ambient}, a genuine function
$f$ on $\Mp(\Wsh)$ extends uniquely to a genuine function on
$\Mp(\Wsh)^{\C^1}$, by $f([1,z]\tilde g)=zf(\tilde g)$; we regard the
elements of $I(\sigma,s)$ as functions on $\Mp(\Wsh)^{\C^1}$ in this
way. The formula $\tilde\iota([g,z])=[\iota(g),z]$ of
\zcref{sub:ds-embed} defines a homomorphism $\Mp(W)^{\C^1}\to
\Mp(\Wsh)^{\C^1}$ over $\iota$, by \zcref{prop:mp-block} with $Z=\C^1$.
The representation $\bar\omega_\psi$ of $\Mp(W)^{\C^1}$ on
$\Sch(W^-)$ (\zcref{def:mp-conjugate}) is anti-genuine, and $\bar\omega_\psi$ equals $\omega_{\psi^{-1}}$ on $\Mp(W)$ (\zcref{lem:mp-conjugate}).

\begin{lemma}[The descent integral on the $\C^1$-cover]\label{lem:dy-cover}
\leavevmode
\begin{enumerate}[label=\textup{(\alph*)},ref=\alph*]
\item\label{item:dy-cv-int} Let $\sigma$ be an irreducible generic
 representation of $\GL_\Nd(\lf)$, $W\in I(\sigma,s)$, $\Phi\in\Sch(W^-)$
 and $g\in G$. For every $\tilde g\in\Mp(W)^{\C^1}$ over $g$,
 \[
  \Aint(W,\Phi;g)=\int_{N_{\wo}\backslash N_{\Xfl}}
   W\bigl(\widetilde\wo\,u\,\tilde\iota(\tilde g)\bigr)\,
   \bigl(\sigma_{\psi^{-1}}(j_\Xfl(u))\,\bar\omega_\psi(\tilde g)\Phi\bigr)(e_{-\rk})\,
   \psi_{N_\Xfl}(u)^{-1}\,du .
 \]
\item\label{item:dy-cv-equiv} For $g,k\in G$ and $\tilde k\in
 \Mp(W)^{\C^1}$ over $\lf$,
 $\Aint(W,\Phi;gk)=\Aint\bigl(R(\tilde\iota(\tilde k))W,\,
 \bar\omega_\psi(\tilde k)\Phi;\,g\bigr)$.
\item\label{item:dy-cv-wo} Let $\zeta\in\C^1$. If $\widetilde\wo$ is
 replaced by $[1,\zeta]\widetilde\wo$ in \zcref{def:uf-local}, the
 constant $c^{\mathcal F}(\tau)$ does not change. We may and do
 take for $\widetilde\wo$ any element of $\Mp(\Wsh)^{\C^1}$ over
 $\wo$.
\end{enumerate}
\end{lemma}

\begin{proof}
\zcref[noname]{item:dy-cv-int} Replacing $\tilde g$ by $[1,z]\tilde g$
multiplies the first factor of the integrand by $z$, since $W$ is genuine
and $\tilde\iota([1,z])=[1,z]$, and the second by $z^{-1}$, since
$\bar\omega_\psi$ is anti-genuine. Hence the integrand does not depend on
the choice of $\tilde g$. For $\tilde g\in\Mp(W)$ the integrand is that of \zcref{def:uf-local}, because $\bar\omega_\psi=\omega_{\psi^{-1}}$ on
$\Mp(W)$.

\zcref[noname]{item:dy-cv-equiv} Take $\tilde g\tilde k$ over $gk$ in
\zcref[noname]{item:dy-cv-int}; then
$W(\widetilde\wo u\tilde\iota(\tilde g\tilde k))=(R(\tilde\iota(\tilde
k))W)(\widetilde\wo u\tilde\iota(\tilde g))$ and
$\bar\omega_\psi(\tilde g\tilde k)\Phi=\bar\omega_\psi(\tilde g)
(\bar\omega_\psi(\tilde k)\Phi)$.

\zcref[noname]{item:dy-cv-wo} As in the proof of
\zcref[noname]{item:od-l-wo} of \zcref{lem:od-lifts}: the maps $\Aint$,
$\Dmap^{\mathcal F}$ and $\ZshL$ are multiplied by $\zeta$, the pairing
$\Bt^{\mathcal F}$ does not change, and neither does
$c^{\mathcal F}(\tau)$.
\end{proof}

\paragraph{Lifts that fix a vector.} Let $\Wb$ be $\Wsh$ or $W$, with
the polarization and the symplectic basis used above, and let
$0\ne\varphi\in\Sch(\Wbm)$. Let $\mathcal S(\varphi)$ be the set of
$x\in\Sp(\Wb)$ such that $\Wop(x)\varphi\in\C\varphi$. Since $\Wop$ is a
projective representation with unitary values (\zcref{sub:mp-cover}),
$\mathcal S(\varphi)$ is a subgroup of $\Sp(\Wb)$, and for $x\in\mathcal
S(\varphi)$ there is a unique element $s_\varphi(x)$ of
$\Mp(\Wb)^{\C^1}$ over $x$ with
\[
 \omega_\psi\bigl(s_\varphi(x)\bigr)\varphi=\varphi ,
\]
namely $s_\varphi(x)=[x,\lambda^{-1}]_\psi$ if $\Wop(x)\varphi=\lambda
\varphi$ (\zcref{def:mp-weil}). Two lifts of $x$ that both fix $\varphi$
coincide, because they differ by a central element $[1,z]$ that acts by
$z$. Hence $s_\varphi\colon\mathcal S(\varphi)\to\Mp(\Wb)^{\C^1}$ is a
homomorphism over the inclusion: $s_\varphi(x)s_\varphi(y)$ lies over
$xy$ and fixes $\varphi$. Moreover, for $\tilde y\in\Mp(\Wb)^{\C^1}$ over
$y$,
\begin{equation}\label{eq:dy-fix-conj}
 \mathcal S\bigl(\omega_\psi(\tilde y)\varphi\bigr)=y\,\mathcal S(\varphi)\,y^{-1},
 \qquad
 s_{\omega_\psi(\tilde y)\varphi}(yxy^{-1})=\tilde y\,s_\varphi(x)\,\tilde y^{-1},
\end{equation}
and $\mathcal S(c\varphi)=\mathcal S(\varphi)$, $s_{c\varphi}=s_\varphi$
for $c\in\C^\times$.

Let $\varphi_0=\ind_{\cO^\Nd}$ be the indicator function of the lattice
$\Lambda^\sharp\cap\Ambm$ in paired coordinates, and for $\lev\ge1$ put
\[
 t_\lev=\varpi^{\lev\gS}=m\bigl(\varpi^{\lev H}\bigr),\qquad
 H=\diag(h_1,\dots,h_\Nd),\qquad
 \varphi_\lev=\ind_{\Lambda^-_\lev},\qquad
 \Lambda^-_\lev=\bigoplus_{i=1}^\Nd\fp^{h_i\lev}e^\sharp_{-i}.
\]

\begin{lemma}[Lifts]\label{lem:dy-lifts}
\leavevmode
\begin{enumerate}[label=\textup{(\alph*)},ref=\alph*]
\item\label{item:dy-l-gkt} For $\lev\ge e$ the group $K^\sharp_0(\lev)$ is
 contained in $\mathcal S(\varphi_0)$. On $K^\sharp_0(\lev)\cap P$ the
 homomorphism $s_{\varphi_0}$ coincides with $s_\psi$, and on
 $K^\sharp_0(\lev)\cap U$ and $K^\sharp_0(\lev)\cap\bar U$ with the
 canonical splittings. The same holds for $K_0(\lev)$ and the indicator
 function of $\cO^\rk$ in $\Sch(W^-)$.
\item\label{item:dy-l-elements} The group $\mathcal S(\varphi_0)$ contains
 $M\cap K^\sharp_0$, the elements $\wS$, $\wo$, $\epsilon$, $g_*$,
 $z=\iota(-1_W)$ and $k_z=g_*zg_*^{-1}$, and $s_{\varphi_0}=s_\psi$ on
 $M\cap K^\sharp_0$.
\item\label{item:dy-l-graded} $\mathcal S(\varphi_\lev)=t_\lev^{-1}
 \mathcal S(\varphi_0)t_\lev$ contains $\Kc_\lev$ for $\lev\ge e$, and
 $s_{\varphi_\lev}(h)=s_\psi(t_\lev)^{-1}s_{\varphi_0}(t_\lev h t_\lev^{-1})
 s_\psi(t_\lev)$ for $h\in\mathcal S(\varphi_\lev)$. On $\Kc_\lev\cap P$
 the homomorphism $s_{\varphi_\lev}$ coincides with $s_\psi$, and on
 $\Kc_\lev\cap U$ and $\Kc_\lev\cap\bar U$ with the canonical
 splittings.
\end{enumerate}
\end{lemma}

\begin{proof}
\zcref[noname]{item:dy-l-gkt} The lattice $\Lambda^\sharp$ is self-dual
with respect to $\psi$, with conductor exponent $r=0$, and the basis
$e^\sharp_{\pm i}$ is a standard basis of $\Lambda^\sharp$. In paired
coordinates the group $\Sp(L)_2$ consists of the matrices
$\sm{a}{b}{c}{d}\in\Sp_{4\rk}(\cO)$ with $b,c\in2\Mat_\Nd(\cO)$; this group
contains $K^\sharp_0(\lev)$ for $\lev\ge e$, and
$\Wop(x)\varphi_0\in\C\varphi_0$ for $x\in\Sp(L)_2$. For
$x=m(A)u(B)\in K^\sharp_0(\lev)\cap P$ we have $A\in\GL_\Nd(\cO)$ and
$B\in2\SymMat_\Nd(\cO)$, so that ${}^ty\,AB\,{}^tA\,y\in2\cO$ for
$y\in\cO^\Nd$; by \eqref{eq:mp-siegel-coord}, $s_\psi(x)$ fixes $\varphi_0$,
hence equals $s_{\varphi_0}(x)$. On $U$ the canonical splitting is
$s_\psi$ (\zcref{prop:mp-unipotent}). For $\bar u(C)\in
K^\sharp_0(\lev)$, the matrix $C$ lies in $2\SymMat_\Nd(\cO)$, and
$\bar u(C)=w^{-1}u(-C)w$ with $w=\sm{0}{1}{-1}{0}$ in paired coordinates.
Conjugation by a lift of $w$ maps the canonical splitting of $U$ to that
of $\bar U$ (\zcref{prop:mp-unipotent}). The operator $\Wop(w)$ is the
Fourier transform $\mathcal F_{\{1,\dots,\Nd\}}$, which fixes $\varphi_0$,
because the measure is self-dual and $\psi$ has \ordw{} zero
(\eqref{eq:mp-fourier-coord}). Hence the canonical lift of $\bar u(C)$
fixes $\varphi_0$, and equals $s_{\varphi_0}(\bar u(C))$. The same
arguments apply to $W$.

\zcref[noname]{item:dy-l-elements} For $A\in\GL_\Nd(\cO)$, $s_\psi(m(A))$
acts by $\varphi\mapsto\abs{\det A}^{1/2}\varphi({}^tA\,\cdot\,)$
(\eqref{eq:mp-siegel-coord}) and fixes $\varphi_0$. In paired coordinates
$\wS=m(T)\wS_{\{1,\dots,\Nd\}}m(\antid{\Nd})$ (proof of \zcref{lem:dp-fourier}), so
that $\Wop(\wS)=\Wop(m(T))\,\mathcal F_{\{1,\dots,\Nd\}}\,\Wop(m(\antid{\Nd}))$
(\zcref{sub:mp-cover}), which preserves $\C\varphi_0$. By \zcref{def:uf-wo},
$\wo$ maps $e_i$ to $x_i$, $e_{-i}$ to $x_i^\vee$, $x_i$ to
$(-1)^{\rk-i}e_{-(\rk+1-i)}$ and $x_i^\vee$ to $(-1)^{\rk-i+1}e_{\rk+1-i}$; hence
$\wo=m(A_\circ)\wS_{S_X}$, where $S_X=\{1,\dots,\rk\}$ indexes the vectors
$x_i$ in the basis $e^\sharp_i$ and $A_\circ\in\GL_\Nd(\Z)$ is the signed
permutation matrix that maps $e_i$ to $x_i$ and $x_i$ to
$(-1)^{\rk-i+1}e_{\rk+1-i}$. Thus $\Wop(\wo)$ is a multiple of
$\Wop(m(A_\circ))\mathcal F_{S_X}$, which preserves $\C\varphi_0$ by
\eqref{eq:mp-fourier-coord}. The elements $\epsilon$ and
$z=m(\diag(1_\rk,-1_\rk))$ lie in $M\cap K^\sharp_0$; since
$\mathcal S(\varphi_0)$ is a group, it contains $g_*=\wo\epsilon$ and
$k_z$.

\zcref[noname]{item:dy-l-graded} By \eqref{eq:mp-siegel-coord},
$\omega_\psi(s_\psi(t_\lev))^{-1}\varphi_0=\abs{\det\varpi^{\lev H}}^{-1/2}
\varphi_\lev=\varphi_\lev$, since $\sum_ih_i=0$. Apply
\eqref{eq:dy-fix-conj} with $\tilde y=s_\psi(t_\lev)^{-1}$, and
\zcref[noname]{item:dy-l-gkt}: conjugation by $s_\psi(t_\lev)$ preserves
$s_\psi$ on $P$ and the canonical splittings of $U$ and $\bar U$.
\end{proof}

By \zcref[noname]{item:dy-l-graded} of \zcref{lem:dy-lifts}, for
$\lev\ge e$ we regard $\Kc_\lev$ as a subgroup of
$\Mp(\Wsh)^{\C^1}$ through $s_{\varphi_\lev}$. We fix lifts
\[
 \widetilde\wo=s_{\varphi_0}(\wo),\qquad
 \tilde g_*=s_{\varphi_0}(g_*)=\widetilde\wo\,s_\psi(\epsilon),\qquad
 \tilde z=s_\psi(z),\qquad
 \hat k_z=\tilde g_*\,\tilde z\,\tilde g_*^{-1}=s_{\varphi_0}(k_z),
\]
which is allowed by \zcref[noname]{item:dy-cv-wo} of \zcref{lem:dy-cover}.
The element $s_\psi(\epsilon)$ is the canonical lift of the unipotent
element $\epsilon$, and $\tilde z=s_{\varphi_0}(z)$ acts in
$\omega_\psi$ by $\varphi\mapsto\varphi(\diag(1_\rk,-1_\rk)\,\cdot\,)$, that
is, by the parity in the coordinates of $W^-$. Moreover $\tilde
z=\tilde\iota(\tilde z_W)$ with $\tilde z_W=s_\psi(m'(-1_\rk))$, by
\zcref{prop:mp-block} and \zcref[noname]{item:mp-siegel-def} of
\zcref{prop:mp-siegel}: in Rao coordinates both are
$[z,\gamma((-1)^\rk,\psi_{1/2})]$.

\subsubsection{\texorpdfstring{The character $\Xch_\lev$}{The character Xi}}\label{sub:dy-groups}

Let $\fnil^Z=u(Z_0)\fnil u(Z_0)^{-1}$. In blocks of size $\Nd$ for the basis
\eqref{eq:od-basis},
\[
 \fnil^Z=\begin{pmatrix}L_\Nd&-E_{\rk+1,\rk}\\0&-L_\Nd\end{pmatrix},\qquad
 L_\Nd=\sum_{i<\Nd}E_{i+1,i},
\]
by the proof of \zcref[noname]{item:od-d-z} of \zcref{lem:od-kd}, which
is a computation with matrices and does not use the parity of the residue
characteristic. For $Y\in\Mat_\Nd(\lf)$ put $\sd(Y)=\sum_{i<\Nd}Y_{i,i+1}=
\tr(L_\Nd Y)$. Let $\mathcal C=UM\bar U$ be the big cell; the big cell is open in $\Gsh$, and every $x\in\mathcal C$ can be written uniquely as
$x=u(B)m(a)\bar u(C)$. Put
\[
 \lambda^Z\bigl(u(B)\,m(a)\,\bar u(C)\bigr)=\sd(a)-\tfrac12C_{\rk+1,\rk+1}.
\]
By \zcref[noname]{item:od-k-iw} of \zcref{lem:od-kc}, $\Kc_\lev\subset
\mathcal C$, and we put
\[
 \Xch_\lev(h)=\psi\bigl(\lambda^Z(h)\bigr)\qquad(h\in\Kc_\lev).
\]

\begin{lemma}[The character $\Xch_\lev$]\label{lem:dy-char}
\leavevmode
\begin{enumerate}[label=\textup{(\alph*)},ref=\alph*]
\item\label{item:dy-x-char} For $\lev\ge e$, $\Xch_\lev$ is a character of
 $\Kc_\lev$.
\item\label{item:dy-x-values} $\Xch_\lev$ is trivial on $\Kc_\lev\cap U$,
 $\Xch_\lev(m(a))=\psi(\sd(a))$ for $a\in K_{M,\lev}$, and
 $\Xch_\lev(\bar u(C))=\psi(-\frac12C_{\rk+1,\rk+1})$ for $\bar u(C)\in\Kc_\lev$.
\item\label{item:dy-x-homog} For $s\in \lf^\times$ and $x\in\mathcal C$,
 $\lambda^Z(s^{\gS}xs^{-\gS})=s^2\lambda^Z(x)$, where $s^\gS=m(\diag(s^{h_1},
 \dots,s^{h_\Nd}))$. For $X\in\Lie\alg G^\sharp(\lf)$,
 \[
  \frac{d}{dt}\lambda^Z\bigl(\exp(tX)\bigr)\Big|_{t=0}=\tfrac12\tr(\fnil^ZX).
 \]
\end{enumerate}
\end{lemma}

\begin{proof}
\zcref[noname]{item:dy-x-char} Put $t_\lev=\varpi^{\lev\gS}$. Every $h\in\Kc_\lev$
is $t_\lev^{-1}gt_\lev$ with $g\in K^\sharp_0(\lev)$, and if
$g=u(B)m(a)\bar u(C)$, then $h=u(B_h)m(a_h)\bar u(C_h)$ with
$a_h=\varpi^{-\lev H}a\varpi^{\lev H}$ and $C_h=\varpi^{\lev H}C\varpi^{\lev
H}$, in paired coordinates. Since $h_i-h_{i+1}=2$ and $2h_{\rk+1}=-2$, we get
$\lambda^Z(h)=\varpi^{-2\lev}\lambda^Z(g)$. It therefore suffices to show
that
\[
 \lambda^Z(gg')\equiv\lambda^Z(g)+\lambda^Z(g')\pmod{\varpi^{2\lev}\cO}
 \qquad(g,g'\in K^\sharp_0(\lev)).
\]
Let $g=u(B)m(a)\bar u(C)$ and $g'=u(B')m(a')\bar u(C')$, so that
$B,B',C,C'\in\varpi^\lev\SymMat_\Nd(\cO)$ and $a-1,a'-1\in\varpi^\lev
\Mat_\Nd(\cO)$, by the Iwahori factorization of $K^\sharp_0(\lev)$. In paired coordinates one checks by multiplying out that
$\bar u(C)u(B')=u(B'')m(a'')\bar u(C'')$ with
\[
 a''=(1+B'C)^{-1},\qquad C''=(1+CB')^{-1}C,
\]
and that $m(a)^{-1}\bar u(Y)m(a)=\bar u({}^taYa)$. Hence
$gg'=u(B_1)\,m(aa''a')\,\bar u({}^ta'C''a'+C')$ for some $B_1$. Now
$a''-1\in\varpi^{2\lev}\Mat_\Nd(\cO)$, so that
$\sd(aa''a'-1)\equiv\sd(a-1)+\sd(a'-1)$ modulo $\varpi^{2\lev}\cO$, and
$\sd(a)=\sd(a-1)$. Moreover $C''-C\in\varpi^{3\lev}\SymMat_\Nd(\cO)$; writing
$a'=1+Y$, the matrix ${}^ta'C''a'-C''$ is the sum of ${}^tYC''+C''Y$, whose
entry $(\rk+1,\rk+1)$ is $2(C''Y)_{\rk+1,\rk+1}\in2\varpi^{2\lev}\cO$, and of
${}^tYC''Y$, whose entries lie in $\varpi^{3\lev}\cO$. Hence
\[
 \tfrac12\bigl({}^ta'C''a'+C'\bigr)_{\rk+1,\rk+1}
 \equiv\tfrac12C_{\rk+1,\rk+1}+\tfrac12C'_{\rk+1,\rk+1}
 \pmod{\varpi^{2\lev}\cO+\tfrac12\varpi^{3\lev}\cO},
\]
and $\frac12\varpi^{3\lev}\cO\subseteq\varpi^{2\lev}\cO$ because $\lev\ge e$.

\zcref[noname]{item:dy-x-values} This is the definition of $\lambda^Z$.

\zcref[noname]{item:dy-x-homog} Conjugation by $s^\gS$ maps $u(B)$,
$m(a)$, $\bar u(C)$ to $u(s^HBs^H)$, $m(s^Has^{-H})$, $\bar u(s^{-H}Cs^{-H})$
with $s^H=\diag(s^{h_i})$; this conjugation multiplies $a_{i,i+1}$ by
$s^{h_i-h_{i+1}}=s^2$ and $C_{\rk+1,\rk+1}$ by $s^{-2h_{\rk+1}}=s^2$. For the
differential, write $X=\sm{A}{B\antid{\Nd}}{\antid{\Nd}C}{-\antid{\Nd}{}^tA\antid{\Nd}}$ in blocks of size
$\Nd$; for small $t$ the factors of $\exp(tX)$ in $\mathcal C$ are
$u(tB+O(t^2))$, $m(1+tA+O(t^2))$ and $\bar u(tC+O(t^2))$, so that the
derivative is $\sd(A)-\frac12C_{\rk+1,\rk+1}$. On the other hand
$\tr(\fnil^ZX)=\tr(L_\Nd A)-\tr(E_{\rk+1,\rk}\antid{\Nd}C)+\tr(L_\Nd \antid{\Nd}{}^tA\antid{\Nd})$. Here
$\antid{\Nd}L_\Nd \antid{\Nd}={}^tL_\Nd$, so that the last term is $\tr({}^tL_\Nd{}^tA)=\sd(A)$, and
$\tr(E_{\rk+1,\rk}\antid{\Nd}C)=(\antid{\Nd}C)_{\rk,\rk+1}=C_{\rk+1,\rk+1}$. Hence
$\frac12\tr(\fnil^ZX)=\sd(A)-\frac12C_{\rk+1,\rk+1}$.
\end{proof}

For $\lev\ge e$ we regard $\Kc_\lev$ as a subgroup of $\Mp(\Wsh)^{\C^1}$
through $s_{\varphi_\lev}$ (\zcref{lem:dy-lifts}), and the right
equivariance of functions on $\Mp(\Wsh)^{\C^1}$ under $(\Kc_\lev,
\Xch_\lev)$ is meant with these lifts. By
\zcref[noname]{item:dy-l-graded} of \zcref{lem:dy-lifts}, the lifts of
elements of $\Kc_\lev\cap P$ are given by $s_\psi$ and those of
elements of $\Kc_\lev\cap U$ and $\Kc_\lev\cap\bar U$ are the canonical
ones.

\begin{lemma}[Homogeneity]\label{lem:dy-homog}
Let $\lev\ge e$.
\begin{enumerate}[label=\textup{(\alph*)},ref=\alph*]
\item\label{item:dy-h-torus} If $h\in\Kc_\lev$ commutes with $s^\gS$ for
 all $s\in \lf^\times$, then $\Xch_\lev(h)=1$.
\item\label{item:dy-h-root} Let $X\in\Lie\alg G^\sharp(\lf)$ be nilpotent
 with $\Ad(s^\gS)X=s^wX$ for all $s\in \lf^\times$, for an integer $w$,
 and let $\mathfrak a\subseteq \lf$ be a subgroup with $\exp(tX)\in\Kc_\lev$
 for $t\in\mathfrak a$. Then for $t\in\mathfrak a$
 \[
  \Xch_\lev\bigl(\exp(tX)\bigr)=\begin{cases}
   \psi\bigl(\tfrac12\tr(\fnil^ZX)\,t\bigr)&\text{if }w=2,\\
   1&\text{if }w\ne2.\end{cases}
 \]
\item\label{item:dy-h-gen} $\Kc_\lev$ is generated by its intersections with
 the diagonal torus of $\Gsh$ and with the root subgroups of $\Gsh$
 for this torus. In particular two characters of $\Kc_\lev$ coincide if
 they coincide on the elements of the form \zcref[noname]{item:dy-h-torus}
 and \zcref[noname]{item:dy-h-root}.
\end{enumerate}
\end{lemma}

\begin{proof}
\zcref[noname]{item:dy-h-torus} By \zcref[noname]{item:dy-x-homog} of
\zcref{lem:dy-char}, $\lambda^Z(h)=s^2\lambda^Z(h)$ for all $s$, so that
$\lambda^Z(h)=0$.

\zcref[noname]{item:dy-h-root} The set of $t\in \lf$ with $\exp(tX)\in
\mathcal C$ is the complement of the zeros of a polynomial that does not vanish at $0$, and on this set $f(t)=\lambda^Z(\exp(tX))$ is a rational function
of $t$, regular at $0$, with $f(0)=0$. Since
$s^\gS\exp(tX)s^{-\gS}=\exp(s^wtX)$, \zcref[noname]{item:dy-x-homog} of
\zcref{lem:dy-char} gives $f(s^wt)=s^2f(t)$ for every $s\in \lf^\times$, as
rational functions of $t$. Comparing the Taylor coefficients $c_j$ at
$t=0$ gives $c_js^{wj}=s^2c_j$ for all $s\in \lf^\times$, so that $c_j=0$
unless $wj=2$. Hence $f(t)=c_1t$ if $w=2$, with
$c_1=\frac12\tr(\fnil^ZX)$ by \zcref[noname]{item:dy-x-homog} of
\zcref{lem:dy-char}, and $f=0$ otherwise. For $t\in\mathfrak a$ the element
$\exp(tX)$ lies in $\Kc_\lev\subset\mathcal C$, and
$\Xch_\lev(\exp(tX))=\psi(f(t))$.

\zcref[noname]{item:dy-h-gen} By \zcref[noname]{item:od-k-iw} and
\zcref[noname]{item:od-k-box} of \zcref{lem:od-kc}, $\Kc_\lev$ is the
product of $\Kc_\lev\cap U$, $\Kc_\lev\cap M$ and $\Kc_\lev\cap\bar
U$. The first and the last are vector groups, products of the root
subgroups $u(t(E_{ij}+E_{ji}))$, $u(tE_{ii})$, respectively $\bar
u(t(E_{ij}+E_{ji}))$, $\bar u(tE_{ii})$, with $t$ in the boxes of
\zcref[noname]{item:od-k-box}. The group $\Kc_\lev\cap M$ is
$m(\varpi^{-\lev H}(1+\varpi^\lev\Mat_\Nd(\cO))\varpi^{\lev H})$, and
$1+\varpi^\lev\Mat_\Nd(\cO)$ is the product of its upper unitriangular,
diagonal and lower unitriangular parts; the unitriangular parts are
generated by the elementary matrices $1+tE_{ij}$, $t\in\varpi^\lev\cO$.
Every element of a root subgroup is $\exp(tX)$ with $X$ a root vector, and
$\Ad(s^\gS)X=s^wX$ with $w$ the value of the root on $\gS$; the elements
of the diagonal torus commute with $s^\gS$.
\end{proof}

\subsubsection{The test section}\label{sub:dy-source-section}

\paragraph{The section $W^\circ_\lev$.} Put $\alpha_\lev=q^{\rk(2\rk+1)\lev}$.
For $s\in\C$ let $W^\circ_{\lev,s}$ be the genuine function on
$\Mp(\Wsh)^{\C^1}$ that vanishes outside $[1,\C^1]\,U\,
\widetilde M^{(8)}\,\Kc_\lev$ and satisfies
\[
 W^\circ_{\lev,s}(u\,\tilde m\,h)=\delta_P(m(a))^{1/2}\abs{\det a}^s\,
 \kappa_\psi(\tilde m)\,\alpha_\lev\,\Xch_\lev(h)\,W_\lev(a)
\]
for $u\in U$, $\tilde m\in\widetilde M^{(8)}$ over $m(a)$ and $h\in
\Kc_\lev$, the group $\Kc_\lev$ being lifted by $s_{\varphi_\lev}$. Let
$\mathcal Q_\lev=\{C\in\SymMat_\Nd(\lf):\bar u(C)\in\Kc_\lev\}$; by
\zcref[noname]{item:od-k-box} of \zcref{lem:od-kc} the set $\mathcal Q_\lev$ consists of the $C$ with $C_{ij}\in\fp^{(1+h_i+h_j)\lev}$, and its volume is
$q^{-\rk(2\rk+1)\lev}=\alpha_\lev^{-1}$ (proof of \zcref{prop:od-shimura}).

\begin{lemma}[The section $W^\circ_\lev$]\label{lem:dy-wc}
Let $\lev$ be large.
\begin{enumerate}[label=\textup{(\alph*)},ref=\alph*]
\item\label{item:dy-w-def} $W^\circ_{\lev,s}$ is well defined, its
 restriction to $\Mp(\Wsh)$ lies in $I(\tau,s)$, and
 $(W^\circ_{\lev,s})_s$ is a holomorphic section.
\item\label{item:dy-w-type} $W^\circ_{\lev,s}(xh)=\Xch_\lev(h)
 W^\circ_{\lev,s}(x)$ for $h\in\Kc_\lev$.
\item\label{item:dy-w-supp} $W^\circ_{\lev,s}$ vanishes outside
 $\widetilde P\bar u(\mathcal Q_\lev)$, and for $\tilde m$ over $m(a)$
 and $C\in\mathcal Q_\lev$, with the canonical lift of $\bar u(C)$,
 \[
  W^\circ_{\lev,s}\bigl(\tilde m\,\bar u(C)\bigr)=\delta_P(m(a))^{1/2}
  \abs{\det a}^s\kappa_\psi(\tilde m)\,\alpha_\lev\,\psi\bigl(-\tfrac12
  C_{\rk+1,\rk+1}\bigr)\,W_\lev(a).
 \]
\end{enumerate}
\end{lemma}

\begin{proof}
\zcref[noname]{item:dy-w-def} Suppose that $[1,z]u\tilde mh=[1,z']u'\tilde
m'h'$. Then $p=([1,z']u'\tilde m')^{-1}[1,z]u\tilde m=h'h^{-1}$ lies over
an element of $P\cap\Kc_\lev$, and the lift of that element given by
$s_{\varphi_\lev}$ is its image under $s_\psi$
(\zcref[noname]{item:dy-l-graded} of \zcref{lem:dy-lifts}). Write that element as $m(b)u_1$; then $b\in K_{M,\lev}$, $\delta_P(m(b))=\abs{\det b}=1$,
$\kappa_\psi(s_\psi(m(b)u_1))=1$, $W_\lev(ab)=\eta_\lev(b)W_\lev(a)=\Xch_\lev(m(b))W_\lev(a)$ and
$\Xch_\lev(h')=\Xch_\lev(m(b))\Xch_\lev(h)$, by \zcref{lem:dy-char}. Hence the
two expressions agree. By the Iwahori factorization of $\Kc_\lev$ and the
uniqueness of the decomposition in $P\bar U$, the support
$P\Kc_\lev=P\bar u(\mathcal Q_\lev)$ is open, and is closed since its image in $P\backslash\Gsh$ is compact. The restriction to
$\Mp(\Wsh)$ is smooth, genuine and left $U$-invariant, and its inducing
Whittaker functions are multiples of right translates of $W_\lev$, so that this restriction lies in $I(\tau,s)$. For $x=p\,\bar u(C)$ with $C\in\mathcal Q_\lev$
we have $\nu(x)=\abs{\det a(p)}\,\nu(\bar u(C))$, where $\nu$ is the
function of \zcref{sub:si-coordinates}. The function $C\mapsto
\nu(\bar u(C))$ is locally constant on the compact set $\mathcal Q_\lev$
and takes finitely many values $c_1,\dots,c_r$. Let $\Omega_j$ be the set
of the $x=p\,\bar u(C)$ with $\nu(\bar u(C))=c_j$; this set is open and closed
and left $\widetilde P$-invariant. Then
$W^\circ_{\lev,s}=\sum_jc_j^{-s}\,(W^\circ_{\lev,0}\ind_{\Omega_j})\,\nu^s$
is a finite sum of standard sections with entire coefficients.

\zcref[noname]{item:dy-w-type} This holds by construction, since
$s_{\varphi_\lev}$ is a homomorphism and $\Xch_\lev$ a character.

\zcref[noname]{item:dy-w-supp} The first assertion was shown in the proof of
\zcref[noname]{item:dy-w-def}. For $C\in\mathcal Q_\lev$ the canonical lift
of $\bar u(C)$ is $s_{\varphi_\lev}(\bar u(C))$, and $\Xch_\lev(\bar u(C))=
\psi(-\frac12C_{\rk+1,\rk+1})$ by \zcref{lem:dy-char}.
\end{proof}

\paragraph{The translated test sections.} Put
\[
 W^{\mathrm{test}}_{\lev,s}=R(\tilde g_*^{-1})W^\circ_{\lev,s},\qquad
 j^\circ_\lev=\Mint^{\mathcal F}(\tfrac12)W^\circ_{\lev,1/2},\qquad
 j^{\mathrm{test}}_\lev=R(\tilde g_*^{-1})j^\circ_\lev=
 \Mint^{\mathcal F}(\tfrac12)W^{\mathrm{test}}_{\lev,1/2},
\]
where $R$ denotes right translation and $\Mint^{\mathcal F}(\frac12)$ is
applied to holomorphic sections as in \zcref{def:uf-descent}.

\subsection{Descent coordinates and the Shimura integral}\label{sub:dy-shimura}

The coordinates on $N_{\wo}\backslash N_{\Xfl}$ are those of
\zcref{sub:od-cross}, and \zcref{lem:od-cross-int} holds for every lift
$\widetilde\wo$ (\zcref{lem:dy-cover}). We now introduce the congruence
data for the descent and compute the Shimura integral of the test section
(\zcref{prop:dy-shimura}).

\subsubsection{Congruence data for the descent}\label{sub:dy-target}

We construct the congruence data for the descent as in the preceding
section, using the lattice splittings appropriate to residue
characteristic two. The chosen lifts of $\Kc'_\lev$ fix $\Phi_\lev$ in the
conjugate Weil representation, so that the transformation law of the
test section descends to the character $\Xch'_\lev$ on $\Kc'_\lev$
(\zcref{prop:dy-value}).

In this section we put, for $\lev\ge e$,
\[
 \Kc^D_\lev=g_*^{-1}\Kc_\lev g_*,\qquad
 \Xch^D_\lev(h)=\Xch_\lev(g_*hg_*^{-1})\quad(h\in\Kc^D_\lev),
\]
\[
 \Kc'_\lev=\{g\in G:\iota(g)\in\Kc^D_\lev\},\qquad
 \Xch'_\lev(g)=\Xch^D_\lev(\iota(g))\quad(g\in\Kc'_\lev).
\]
In odd residue characteristic these groups are those of \zcref{sec:od}, by
\zcref[noname]{item:od-d-conj} of \zcref{lem:od-kd}; here the group
$g_0\Kc_\lev g_0^{-1}$ is in general different, since $u(Z_0)$ does not
normalize $\Kc_\lev$. Let $t^D_\lev=\varpi^{\lev\gS_D}=g_*^{-1}t_\lev g_*$,
and let
\[
 \varphi^D_\lev=\ind_{\Lambda^{D,-}_\lev},\qquad
 \Lambda^{D,-}_\lev=\bigoplus_{i=1}^\rk\bigl(\fp^{h_i\lev}x_i^\vee\oplus
 \fp^{h_i\lev}e_{-i}\bigr)\subset\Ambm .
\]
Thus $\varphi^D_\lev=\ind_{\Lambda_{X,\lev}}\otimes\ind_{L_\lev}$ under
$\Sch(\Ambm)=\Sch(X^\vee)\otimes\Sch(W^-)$, where $\Lambda_{X,\lev}=
\bigoplus_i\fp^{h_i\lev}x_i^\vee$.

\begin{lemma}[The groups $\Kc^D_\lev$]\label{lem:dy-kd}
Let $\lev\ge e$.
\begin{enumerate}[label=\textup{(\alph*)},ref=\alph*]
\item\label{item:dy-d-conj} $\Kc^D_\lev=\varpi^{-\lev\gS_D}K^\sharp_0(\lev)
 \varpi^{\lev\gS_D}$. The group $\mathcal S(\varphi^D_\lev)$ contains
 $\Kc^D_\lev$, and $s_{\varphi^D_\lev}(h)=\tilde g_*^{-1}
 s_{\varphi_\lev}(g_*hg_*^{-1})\tilde g_*$ for $h\in\Kc^D_\lev$. On
 $\Kc^D_\lev\cap P$ the homomorphism $s_{\varphi^D_\lev}$ coincides with
 $s_\psi$, and on unipotent subgroups of $\Kc^D_\lev\cap P$ with the
 canonical splitting.
\item\label{item:dy-d-z} For $C\in\SymMat_\Nd(\lf)$, $g_*^{-1}\bar u(C)g_*\in
 \Kc^D_\lev$ if and only if $\bar u(C)\in\Kc_\lev$, and then
 $\Xch^D_\lev(g_*^{-1}\bar u(C)g_*)=\psi(-\frac12C_{\rk+1,\rk+1})$.
\item\label{item:dy-d-c} For $c\in \lf^\rk$, $c^+\in\Kc^D_\lev$ if and only if
 $\sum_jc_je_{-j}\in L_\lev$, and then $\Xch^D_\lev(c^+)=1$ and
 $s_{\varphi^D_\lev}(c^+)$ is the canonical lift of $c^+$.
\item\label{item:dy-d-y} For $1\le d<\rk$ and $y\in \lf^{\rk-d}$, $y_d(y)\in
 \Kc^D_\lev$ if and only if $y_j\in\fp^{(1-2d)\lev}$ for all $j$, and then
 $\Xch^D_\lev(y_d(y))=1$ and $s_{\varphi^D_\lev}(y_d(y))$ is the canonical
 lift of $y_d(y)$.
\item\label{item:dy-d-centre} $\Ad(k_z)\fnil^Z=\fnil^Z$. The element $k_z$
 lies in $\mathcal S(\varphi_\lev)$, normalizes $\Kc_\lev$, and
 $\Xch_\lev(k_zhk_z^{-1})=\Xch_\lev(h)$ for $h\in\Kc_\lev$. The element
 $z=\iota(-1_W)$ lies in $\mathcal S(\varphi^D_\lev)$, normalizes
 $\Kc^D_\lev$, and $\Xch^D_\lev(zhz^{-1})=\Xch^D_\lev(h)$ for
 $h\in\Kc^D_\lev$. For every lift $\tilde x$ of $x\in\{k_z,z\}$ and $h$ in
 $\Kc_\lev$, respectively $\Kc^D_\lev$, conjugation by $\tilde x$ maps the
 lift of $h$ to the lift of $xhx^{-1}$.
\end{enumerate}
\end{lemma}

\begin{proof}
\zcref[noname]{item:dy-d-conj} By \zcref[noname]{item:od-e-S} of
\zcref{lem:od-elements} and since $u(Z_0)$ commutes with $\gS$,
\[
 g_*^{-1}\gS g_*=g_0u(Z_0)^{-1}\gS u(Z_0)g_0^{-1}=\gS_D ,
\]
so that $g_*^{-1}t_\lev g_*=t^D_\lev$; since $g_*\in K^\sharp_0$ normalizes
$K^\sharp_0(\lev)$, the first assertion follows. By \eqref{eq:dy-fix-conj},
$\mathcal S(\omega_\psi(\tilde g_*)^{-1}\varphi_\lev)=g_*^{-1}
\mathcal S(\varphi_\lev)g_*\supseteq\Kc^D_\lev$, with the stated formula for
the lifts. Now $\omega_\psi(\tilde g_*)^{-1}\varphi_\lev=\omega_\psi(
s_\psi(t_\lev)\tilde g_*)^{-1}\varphi_0$, and $s_\psi(t_\lev)\tilde g_*=
\tilde g_*\,[1,\zeta]\,s_\psi(t^D_\lev)$ for some $\zeta\in\C^1$, because
both sides lie over $g_*t^D_\lev$. Since $\tilde g_*$ fixes $\varphi_0$
(\zcref{lem:dy-lifts}), $\omega_\psi(\tilde g_*)^{-1}\varphi_\lev$ is a
multiple of $\omega_\psi(s_\psi(t^D_\lev))^{-1}\varphi_0$, which is a
multiple of $\varphi^D_\lev$ by \eqref{eq:mp-siegel-coord}, since
$t^D_\lev=m(A_D)$ with $A_D$ diagonal, acting by $\varpi^{h_i\lev}$ on
$x_i$ and on $e_i$. The last assertion follows as in
\zcref[noname]{item:dy-l-graded} of \zcref{lem:dy-lifts}, with $t^D_\lev$ in
place of $t_\lev$.

\zcref[noname]{item:dy-d-z} The first assertion is the definition, and
the second is \zcref[noname]{item:dy-x-values} of \zcref{lem:dy-char}.

\zcref[noname]{item:dy-d-c} The membership is proved as in
\zcref[noname]{item:od-d-c} of \zcref{lem:od-kd}, using
\zcref[noname]{item:dy-d-conj}. The element $c^+$ is the product of the
commuting elements $\exp(c_jX_j)$, $X_j=E_{\rk,\rk+j}$ in the Levi block, each
of which lies in $\Kc^D_\lev$. The root vector $X_j$ has $\gS_D$-weight
$h_\rk-h_j=2(j-\rk)\le0$, so that $\Ad(g_*)X_j$ has $\gS$-weight $2(j-\rk)\ne2$;
by \zcref[noname]{item:dy-h-root} of \zcref{lem:dy-homog},
$\Xch^D_\lev(\exp(c_jX_j))=\Xch_\lev(\exp(c_j\Ad(g_*)X_j))=1$. The element
$c^+$ lies in $\Kc^D_\lev\cap N_{M}$, where $s_{\varphi^D_\lev}=s_\psi$
is the canonical splitting.

\zcref[noname]{item:dy-d-y} The membership is proved as in
\zcref[noname]{item:od-d-y} of \zcref{lem:od-kd}. The element $y_d(y)$ is
the product of the commuting elements $\exp(y_jX_j)$, where $X_j$ is the
root vector of the Levi block that maps $x_{j+d}$ to $e_j$ (and
$e_{-j}$ to $-x_{j+d}^\vee$); its $\gS_D$-weight is $h_j-h_{j+d}=2d$. If
$d\ge2$, \zcref[noname]{item:dy-h-root} of \zcref{lem:dy-homog} gives
$\Xch^D_\lev(\exp(y_jX_j))=1$. If $d=1$, the same statement gives the value
$\psi(\frac12\tr(\fnil^Z\Ad(g_*)X_j)y_j)$, and
\[
 \tr\bigl(\fnil^Z\Ad(g_*)X_j\bigr)=\tr\bigl(\Ad(g_*^{-1})\fnil^Z\,X_j\bigr)
 =\tr\bigl((\iota(\ynil)+\fnil_X)X_j\bigr)=0 ,
\]
because $\Ad(g_*^{-1})\fnil^Z=\Ad(g_0)\fnil=\iota(\ynil)+\fnil_X$
(\zcref[noname]{item:od-e-S} of \zcref{lem:od-elements}) and the trace
vanishes by the argument in the proof of \zcref[noname]{item:od-d-y} of
\zcref{lem:od-kd}. As in \zcref[noname]{item:dy-d-c}, the lift is
$s_\psi(y_d(y))$, the canonical lift.

\zcref[noname]{item:dy-d-centre} We have $\Ad(g_*^{-1})\fnil^Z=\iota(\ynil)+
\fnil_X$, and $z$ commutes with $\iota(\ynil)$ and with $\fnil_X$ (proof of
\zcref[noname]{item:od-d-centre} of \zcref{lem:od-kd}); hence $k_z=g_*zg_*^{-1}$
commutes with $\fnil^Z$. The element $z$ commutes with $\gS_D$, so that $k_z$
commutes with $\gS$, in particular with $t_\lev$. Since $k_z\in
K^\sharp_0\cap\mathcal S(\varphi_0)$ (\zcref{lem:dy-lifts}), the element $k_z$ normalizes $\Kc_\lev=t_\lev^{-1}K^\sharp_0(\lev)t_\lev$ and lies in
$t_\lev^{-1}\mathcal S(\varphi_0)t_\lev=\mathcal S(\varphi_\lev)$. The two
characters $h\mapsto\Xch_\lev(k_zhk_z^{-1})$ and $\Xch_\lev$ of $\Kc_\lev$
coincide on the elements of \zcref[noname]{item:dy-h-torus} and
\zcref[noname]{item:dy-h-root} of \zcref{lem:dy-homog}: conjugation by $k_z$
preserves the set of elements commuting with all $s^\gS$, and maps
$\exp(tX)$ to $\exp(t\Ad(k_z)X)$, where $\Ad(k_z)X$ has the same weight as
$X$ and $\tr(\fnil^Z\Ad(k_z)X)=\tr(\Ad(k_z^{-1})\fnil^ZX)=\tr(\fnil^ZX)$.
By \zcref[noname]{item:dy-h-gen} of \zcref{lem:dy-homog} they coincide. The
assertions on $z$ follow by conjugation with $g_*$: $z=g_*^{-1}k_zg_*$,
and $z\in\mathcal S(\varphi^D_\lev)$ because $z\in\mathcal S(\varphi_0)$
commutes with $t^D_\lev$. Finally, if $x\in\mathcal S(\varphi)$ and
$\tilde x$ is any lift of $x$, then $\tilde x\,s_\varphi(h)\tilde x^{-1}=
s_\varphi(x)s_\varphi(h)s_\varphi(x)^{-1}=s_\varphi(xhx^{-1})$, since
$\tilde x$ and $s_\varphi(x)$ differ by a central element.
\end{proof}

\begin{lemma}[Congruence data on $G$]\label{lem:dy-target}
Let $\lev\ge e$.
\begin{enumerate}[label=\textup{(\alph*)},ref=\alph*]
\item\label{item:dy-t-conj} $\Kc'_\lev=\varpi^{-\lev\gS'}K_0(\lev)
 \varpi^{\lev\gS'}$.
\item\label{item:dy-t-iw} The product map $U_\lev\times\bar B'_\lev\to
 \Kc'_\lev$ is a bijection, where $U_\lev=N\cap\Kc'_\lev$ and
 $\bar B'_\lev=\bar B\cap\Kc'_\lev$. The character $\Xch'_\lev$ equals
 $\psi_N$ on $U_\lev$ and is trivial on $\bar B'_\lev$, and
 $\vol(U_\lev,du)=q^{d_\rk\lev}$.
\item\label{item:dy-t-shrink} $\bar B'_\lev\subseteq K_0(\lev)$, and
 $U_\lev\subseteq U_{\lev+1}$ with $\bigcup_\lev U_\lev=N$.
\item\label{item:dy-t-phi} Let $\varsigma'_\lev=s_{\ind_{L_\lev}}$, formed in
 $\Mp(W)^{\C^1}$. Then $\Kc'_\lev\subseteq\mathcal S(\ind_{L_\lev})$,
 $\tilde\iota\circ\varsigma'_\lev=s_{\varphi^D_\lev}\circ\iota$ on
 $\Kc'_\lev$, and $\bar\omega_\psi(\varsigma'_\lev(k))\Phi_\lev=\Phi_\lev$
 for $k\in\Kc'_\lev$. The function $\Phi_\lev$ is even. For $h\in\bar
 B_{\rk,\lev}$ and $c\in\SymMat_\rk(\lf)$ with $c_{ij}\in\fp^{(1+h_i+h_j)\lev}$,
 the elements $m'(h)$ and $\bar n'(c)$ lie in $\Kc'_\lev$,
 $\varsigma'_\lev(m'(h))=s_\psi(m'(h))$, and $\varsigma'_\lev(\bar n'(c))$
 is the canonical lift of $\bar n'(c)$.
\end{enumerate}
\end{lemma}

\begin{proof}
\zcref[noname]{item:dy-t-conj} As in the proof of
\zcref[noname]{item:od-t-conj} of \zcref{lem:od-target}, using
\zcref[noname]{item:dy-d-conj} of \zcref{lem:dy-kd}.

\zcref[noname]{item:dy-t-iw} The factorization and the volume are proved
as in \zcref[noname]{item:od-t-iw} of \zcref{lem:od-target}. The group
$N\cap K_0(\lev)$ consists of the elements $m'(z)n'(b)$ with $z\in N_\rk$,
$z-1\in\varpi^\lev\Mat_\rk(\cO)$ and $b\in\varpi^\lev\SymMat_\rk(\cO)$; such
$m'(z)$ is a product of elements $m'(1+tE_{ij})$, $i<j$, $t\in\varpi^\lev
\cO$, and such $n'(b)$ is a product of elements $n'(t(E_{ij}+E_{ji}))$ and
$n'(tE_{ii})$ with $t\in\varpi^\lev\cO$. Hence $U_\lev$ is generated by its
intersections with the root subgroups of $N$; likewise $\bar B'_\lev$ is
generated by its intersections with the diagonal torus and the negative
root subgroups. Let $X_\alpha\in\Lie\alg G(\lf)$ be a root vector for a root
$\alpha$ of the diagonal torus, and let $w_\alpha$ be its $\gS'$-weight,
which is $2\hgt(\alpha)$. Since $s^{\gS_D}\iota(g)s^{-\gS_D}=\iota(s^{\gS'}
gs^{-\gS'})$ and $g_*s^{\gS_D}g_*^{-1}=s^\gS$, the vector
$\Ad(g_*)\iota(X_\alpha)$ has $\gS$-weight $w_\alpha$. By
\zcref[noname]{item:dy-h-root} of \zcref{lem:dy-homog},
$\Xch'_\lev(\exp(tX_\alpha))=1$ unless $\alpha$ is simple, and for simple $\alpha$ the value is $\psi(\frac12\tr(\fnil^Z\Ad(g_*)\iota(X_\alpha))t)$. As in
the proof of \zcref[noname]{item:dy-d-y} of \zcref{lem:dy-kd},
\[
 \tr\bigl(\fnil^Z\Ad(g_*)\iota(X_\alpha)\bigr)
 =\tr\bigl((\iota(\ynil)+\fnil_X)\iota(X_\alpha)\bigr)=\tr_W(\ynil X_\alpha),
\]
since $\fnil_X$ vanishes on $W$ and $\iota(X_\alpha)$ vanishes on $X\oplus
X^\vee$. Since $X_\alpha^2=0$, $\exp(tX_\alpha)=1+tX_\alpha$, and
$\psi(\frac12\tr_W(\ynil(u-1)))=\psi_N(u)$ for $u\in N$ (proof of
\zcref[noname]{item:od-t-iw} of \zcref{lem:od-target}). Hence $\Xch'_\lev$
and $\psi_N$ agree on the root elements of $U_\lev$, on which $\psi_N$ is
trivial for non-simple roots; both are characters, so they agree on
$U_\lev$. On $\bar B'_\lev$ the roots are negative, and the diagonal
elements $d$ satisfy $\Xch'_\lev(d)=1$ by \zcref[noname]{item:dy-h-torus}
of \zcref{lem:dy-homog}, since $g_*\iota(d)g_*^{-1}$ commutes with all
$s^\gS$.

\zcref[noname]{item:dy-t-shrink} As in \zcref[noname]{item:od-t-shrink} of
\zcref{lem:od-target}.

\zcref[noname]{item:dy-t-phi} By \zcref[noname]{item:dy-l-gkt} of
\zcref{lem:dy-lifts} for $W$, $K_0(\lev)\subseteq\mathcal S(\ind_{\cO^\rk})$,
and $\omega_\psi(s_\psi(\varpi^{\lev\gS'}))^{-1}\ind_{\cO^\rk}$ is a multiple
of $\ind_{L_\lev}$ by \eqref{eq:mp-siegel-coord}; by
\eqref{eq:dy-fix-conj} and \zcref[noname]{item:dy-t-conj},
$\Kc'_\lev\subseteq\mathcal S(\ind_{L_\lev})$. By \zcref{prop:mp-block}
with $Z=\C^1$, $\omega_\psi(\tilde\iota(\tilde k))$ acts on
$\Sch(X^\vee)\otimes\Sch(W^-)$ as $1\otimes\omega_\psi(\tilde k)$; hence
$\tilde\iota(\varsigma'_\lev(k))$ fixes $\varphi^D_\lev=\ind_{\Lambda_{X,\lev}}
\otimes\ind_{L_\lev}$, and equals $s_{\varphi^D_\lev}(\iota(k))$. Since
$\Phi_\lev$ is real valued, $\bar\omega_\psi(\varsigma'_\lev(k))\Phi_\lev=
\overline{\omega_\psi(\varsigma'_\lev(k))\Phi_\lev}=\Phi_\lev$. The function
$\Phi_\lev$ is even since $L_\lev=-L_\lev$. The memberships are proved as in
\zcref[noname]{item:od-t-phi} of \zcref{lem:od-target}; the lifts are
identified as in \zcref[noname]{item:dy-l-graded} of \zcref{lem:dy-lifts},
for $W$ and $\varpi^{\lev\gS'}$.
\end{proof}

\begin{lemma}[The test sections]\label{lem:dy-src}
\leavevmode
\begin{enumerate}[label=\textup{(\alph*)},ref=\alph*]
\item\label{item:dy-s-type} $W^{\mathrm{test}}_{\lev,s}(xh)=\Xch^D_\lev(h)
 W^{\mathrm{test}}_{\lev,s}(x)$ and $j^{\mathrm{test}}_\lev(xh)=\Xch^D_\lev(h)
 j^{\mathrm{test}}_\lev(x)$ for $h\in\Kc^D_\lev$, lifted by
 $s_{\varphi^D_\lev}$.
\item\label{item:dy-s-supp} $W^{\mathrm{test}}_{\lev,s}$ vanishes outside
 $\widetilde P\bar u(\mathcal Q_\lev)\tilde g_*$. For $\tilde m$ over
 $m(a)$ and $C\in\mathcal Q_\lev$,
 \[
  W^{\mathrm{test}}_{\lev,s}\bigl(\tilde m\,\bar u(C)\,\tilde g_*\bigr)
  =\delta_P(m(a))^{1/2}\abs{\det a}^s\kappa_\psi(\tilde m)\,\alpha_\lev\,
  \psi\bigl(-\tfrac12C_{\rk+1,\rk+1}\bigr)\,W_\lev(a).
 \]
\end{enumerate}
\end{lemma}

\begin{proof}
\zcref[noname]{item:dy-s-type} By \zcref[noname]{item:dy-d-conj} of
\zcref{lem:dy-kd}, $s_{\varphi^D_\lev}(h)\,\tilde g_*^{-1}=\tilde g_*^{-1}\,
s_{\varphi_\lev}(g_*hg_*^{-1})$ for $h\in\Kc^D_\lev$. Hence
$W^{\mathrm{test}}_{\lev,s}(x\,s_{\varphi^D_\lev}(h))=W^\circ_{\lev,s}(x
\tilde g_*^{-1}s_{\varphi_\lev}(g_*hg_*^{-1}))=\Xch_\lev(g_*hg_*^{-1})
W^{\mathrm{test}}_{\lev,s}(x)$, by \zcref[noname]{item:dy-w-type} of
\zcref{lem:dy-wc}. The assertion for $j^{\mathrm{test}}_\lev$ follows, since
$\Mint^{\mathcal F}(s)$ commutes with right translations
(\zcref{sub:si-intertwining}).

\zcref[noname]{item:dy-s-supp} This is \zcref[noname]{item:dy-w-supp} of
\zcref{lem:dy-wc}.
\end{proof}

\subsubsection{A normalized dual vector and the Shimura integral}\label{sub:dy-dual}

Fix $y_*\in\Wmod{\pi^\vee}{\psi_N^{-1}}$ with $y_*(1)=1$, and for $\lev\ge e$
let $P^\vee_\lev$ be the endomorphism
\[
 P^\vee_\lev y=\frac1{\vol(\Kc'_\lev)}\int_{\Kc'_\lev}\Xch'_\lev(k)\,
   \pi^\vee(k)y\,dk
\]
of $\Wmod{\pi^\vee}{\psi_N^{-1}}$, the projection onto the subspace
$\Wmod{\pi^\vee}{\psi_N^{-1}}^{(\Kc'_\lev,(\Xch'_\lev)^{-1})}$.

\begin{lemma}[A normalized dual vector]\label{lem:dy-yl}
Let $\lev\ge e$ be so large that $y_*$ is fixed by $K_0(\lev)$, and put
$y_\lev=P^\vee_\lev y_*$. Then $y_\lev(gk)=\Xch'_\lev(k)^{-1}y_\lev(g)$ for
$g\in G$ and $k\in\Kc'_\lev$, and $y_\lev(1)=1$.
\end{lemma}

\begin{proof}
The proof of \zcref{lem:od-yl} applies, with \zcref{lem:dy-target} in place
of \zcref{lem:od-target}: it uses only the factorization
$\Kc'_\lev=U_\lev\bar B'_\lev$, the inclusion $\bar B'_\lev\subseteq
K_0(\lev)$, the triviality of the character on $\bar B'_\lev$, and its
restriction $\psi_N$ to $U_\lev$.
\end{proof}

\begin{proposition}[The Shimura integral]\label{prop:dy-shimura}
Let $\lev$ be large, and let $y_\lev$ be as in \zcref{lem:dy-yl}.
Then for every $s$ the integral defining
$\ZshL(y_\lev,W^{\mathrm{test}}_{\lev,s},\Phi_\lev;s)$ is absolutely
convergent, its integrand being compactly supported, and
\[
 \ZshL\bigl(y_\lev,W^{\mathrm{test}}_{\lev,s},\Phi_\lev;s\bigr)=q^{-\delta_\rk\lev/2}.
\]
\end{proposition}

\begin{proof}
We follow the proof of \zcref{prop:od-shimura}, with the descent integral
written on the $\C^1$-cover (\zcref{lem:dy-cover}). At the point
$g=m'(h)\bar n'(A)$ we use the lift $\tilde g=s_\psi(m'(h))\,\bar n'(A)$,
with the canonical lift of $\bar n'(A)$. The change of variables, the
element $C$ with $g_*^{-1}\bar u(C)g_*=a(\beta,\delta)\iota(\bar n'(A))$, the
identity \eqref{eq:od-point} in $\Gsh$, and the support argument are as
there, with \zcref[noname]{item:dy-s-supp} of \zcref{lem:dy-src} and
\zcref{lem:od-howe} (\zcref{sub:dy-howe}). It remains to identify the lifts and the values of the
three factors of the integrand for $h\in\bar B_{\rk,\lev}$ and
$C\in\mathcal Q_\lev$.

\emph{Lifts.} Let $u=\iota(m'(h))\,\epsilon\,a(\beta,\delta)\,
\iota(m'(h))^{-1}$, with its canonical lift. We claim that
\begin{equation}\label{eq:dy-point}
 \widetilde\wo\,u\,\tilde\iota(\tilde g)
 =s_\psi\bigl(m(\diag(h,1_\rk))\bigr)\,\bar u(C)\,\tilde g_* ,
\end{equation}
with the canonical lift of $\bar u(C)$. First, $\tilde\iota(s_\psi(m'(h)))=
s_\psi(m(\diag(1_\rk,h)))$: in Rao coordinates both are
$[\iota(m'(h)),\gamma(\det h,\psi_{1/2})]$, by \zcref{sub:ds-embed},
\zcref{prop:mp-block} and \zcref[noname]{item:mp-siegel-def} of
\zcref{prop:mp-siegel}. Conjugation by $\tilde\iota(s_\psi(m'(h)))^{-1}$ maps
the canonical lift of $u$ to that of $\epsilon\,a(\beta,\delta)$, which is
$s_\psi(\epsilon)$ times the canonical lift of $a(\beta,\delta)$, because
$A_\Xfl$ is an abelian unipotent group containing $\epsilon=a(1_\rk,0)$; and
$\tilde\iota$ maps the canonical lift of $\bar n'(A)$ to that of
$\iota(\bar n'(A))$. Hence the left side of \eqref{eq:dy-point} is
\[
 \widetilde\wo\,s_\psi\bigl(m(\diag(1_\rk,h))\bigr)\,s_\psi(\epsilon)\,
 a(\beta,\delta)\,\iota(\bar n'(A)),
\]
with canonical lifts of the last two factors. Next,
\[
 \widetilde\wo\,s_\psi\bigl(m(\diag(1_\rk,h))\bigr)\,\widetilde\wo^{-1}=
 s_\psi\bigl(m(\diag(h,1_\rk))\bigr):
\]
both lie over $m(\diag(h,1_\rk))$
(\zcref[noname]{item:od-e-pa} of \zcref{lem:od-elements}), and their Weil
operators agree. Indeed, by the proof of
\zcref[noname]{item:dy-l-elements} of \zcref{lem:dy-lifts},
$\omega_\psi(\widetilde\wo)$ is a multiple of $D_{A_\circ}\mathcal F_{S_X}$,
where $D_B\varphi=\abs{\det B}^{1/2}\varphi({}^tB\,\cdot\,)$ is the operator of
$s_\psi(m(B))$ (\eqref{eq:mp-siegel-coord}); the partial Fourier transform
$\mathcal F_{S_X}$ in the coordinates of $X^\vee$ commutes with
$D_{\diag(1_\rk,h)}$, which acts on the coordinates of $W^-$ only; and
$D_{A_\circ}D_{\diag(1_\rk,h)}D_{A_\circ}^{-1}=D_{A_\circ\diag(1_\rk,h)A_\circ^{-1}}=
D_{\diag(h,1_\rk)}$, since $A_\circ$ maps $e_i$ to $x_i$ and $x_i$ to
$\pm e_{\rk+1-i}$. Finally $\widetilde\wo\,s_\psi(\epsilon)=\tilde g_*$, and
conjugation by $\tilde g_*$ maps the canonical lift of
$g_*^{-1}\bar u(C)g_*=a(\beta,\delta)\iota(\bar n'(A))$ to that of
$\bar u(C)$. This proves \eqref{eq:dy-point}.

\emph{Values.} By \eqref{eq:dy-point} and \zcref[noname]{item:dy-s-supp}
of \zcref{lem:dy-src}, the first factor of the integrand is
$\alpha_\lev\psi(-\frac12C_{\rk+1,\rk+1})$, since $\abs{\det h}=1$,
$\kappa_\psi(s_\psi(\cdot))=1$ and $W_\lev(\diag(h,1_\rk))=1$. For the
second factor, $\bar\omega_\psi(\bar n'(A))\Phi_\lev=\Phi_\lev$ by
\zcref[noname]{item:dy-t-phi} of \zcref{lem:dy-target}, the operator
$\bar\omega_\psi(s_\psi(m'(h)))$ is the substitution $\varphi\mapsto
\abs{\det h}^{1/2}\varphi(h^*\,\cdot\,)$, since $\omega_\psi(s_\psi(m'(h)))$ is a
real operator (\eqref{eq:mp-siegel-coord}), and the Heisenberg factor is
moved as in the proof of \zcref{prop:od-shimura}, using the last identity
of \zcref{lem:mp-conjugate}. Hence the second factor is
$\psi(\frac12C_{\rk+1,\rk+1})q^{\rk^2\lev/2}$, as there. The third factor is
$\psi_{N_\Xfl}(\epsilon a(\beta,\delta))^{-1}=1$, and
$y_\lev(m'(h)\bar n'(A))=\Xch'_\lev(m'(h)\bar n'(A))^{-1}y_\lev(1)=1$, by
\zcref{lem:dy-yl}, since
$m'(h)\bar n'(A)\in\bar B'_\lev$ (\zcref{lem:dy-target}).

\emph{Conclusion.} The integrand is $\alpha_\lev q^{\rk^2\lev/2}$ on its
support $\bar B_{\rk,\lev}\times\mathcal Q_\lev$, and the integral is
$q^{\rk^2\lev/2}\vol(\bar B_{\rk,\lev})=q^{-\delta_\rk\lev/2}$, as in the proof of
\zcref{prop:od-shimura}.
\end{proof}

\subsection{The descent Whittaker value}\label{sub:dy-value}

Let $\lev\ge e$ be so large that \zcref{lem:od-howe,lem:dy-wc} apply, and put
\[
 x_\lev=\Dmap^{\mathcal F}\bigl(W^{\mathrm{test}}_{\lev,1/2},\Phi_\lev\bigr)
 =\Aint\bigl(j^{\mathrm{test}}_\lev,\Phi_\lev;\,\cdot\,\bigr).
\]
As in \zcref{sub:od-value}, root exchange (\zcref{sub:dy-source}) and the
triangle integral (\zcref{sub:dy-triangle}) reduce $x_\lev(-1_W)$ to a value
of $j^\circ_\lev$, which is computed in \zcref{sub:dy-central}.

\subsubsection{Matrix coordinates and root exchange}\label{sub:dy-source}

\begin{lemma}[The descent integral in matrix coordinates]\label{lem:dy-source-start}
Let $j\in I({}^\wS\tau,-\frac12)$ and $\Phi\in\Sch(W^-)$. Then
\[
 \Aint(j,\Phi;1)=\int_{\mathcal C_1}\int_{\lf^\rk}
 j\bigl(\bar u(C)\,\tilde g_*\,(-c)^+\bigr)\,\Phi(c)\,
 \psi\bigl(\tfrac12C_{\rk+1,\rk+1}\bigr)\,dc\,dC ,
\]
with the canonical lifts of $\bar u(C)$ and $(-c)^+$, the integrand being a
compactly supported locally constant function of $(C,c)$. If moreover
$j(xh)=\Xch^D_\lev(h)j(x)$ for $h\in\Kc^D_\lev$, and $F(x)=j(x\tilde g_*)$,
then $C\mapsto F(\bar u(C))$ is compactly supported on $\mathcal C_1$, and
\[
 \Aint(j,\Phi_\lev;1)=q^{-\rk^2\lev/2}\int_{\mathcal C_1}F\bigl(\bar u(C)\bigr)
 \,\psi\bigl(\tfrac12C_{\rk+1,\rk+1}\bigr)\,dC .
\]
\end{lemma}

\begin{proof}
The proof of the first formula in \zcref{lem:od-source-start} applies, with
$\widetilde\wo=s_{\varphi_0}(\wo)$ and the canonical lift $s_\psi(\epsilon)$ of
$\epsilon$, so that $s_0(g_*)$ is replaced by $\tilde g_*=\widetilde\wo
s_\psi(\epsilon)$: that proof uses only canonical lifts of unipotent elements
and the fact that conjugation by $\widetilde\wo$ maps them to canonical
lifts. For the second formula, $(-c)^+\in\Kc^D_\lev$ if and only if $c\in
L_\lev$, and then $\Xch^D_\lev((-c)^+)=1$ and its canonical lift is
$s_{\varphi^D_\lev}((-c)^+)$ (\zcref[noname]{item:dy-d-c} of \zcref{lem:dy-kd}).
Hence the integrand is $q^{\rk^2\lev/2}\ind_{L_\lev}(c)\,j(\bar u(C)\tilde g_*)
\psi(\frac12C_{\rk+1,\rk+1})$, and integration over $c$ gives the factor
$q^{\rk^2\lev/2}\vol(L_\lev)=q^{-\rk^2\lev/2}$.
\end{proof}

Let $\lev\ge e$, let $j\in I({}^\wS\tau,-\frac12)$ satisfy
$j(xh)=\Xch^D_\lev(h)j(x)$ for $h\in\Kc^D_\lev$, and let $F(x)=j(x\tilde g_*)$,
as in \zcref{lem:dy-source-start}. For $1\le r\le \rk$ put
\[
 \mathsf A_r=\int_{\mathcal C_r}F\bigl(\bar u(C)\bigr)\,
 \psi\bigl(\tfrac12C_{\rk+1,\rk+1}\bigr)\,dC .
\]
These integrals converge absolutely by \zcref{lem:dy-source-start}, since
$\mathcal C_r\subseteq\mathcal C_1$ is closed, and by that lemma
$\Aint(j,\Phi_\lev;1)=q^{-\rk^2\lev/2}\mathsf A_1$.

\begin{proposition}[Root exchange]\label{prop:dy-root}
In this situation $F(xh)=\Xch_\lev(h)F(x)$ for $h\in\Kc_\lev$,
\[
 \mathsf A_{r+1}=q^{r(2(\rk-r)-1)\lev}\,\mathsf A_r\quad(1\le r<\rk),
 \qquad\text{and}\qquad
 \mathsf A_\rk=q^{e_\rk\lev}\,\mathsf A_1 .
\]
\end{proposition}

\begin{proof}
For $h\in\Kc_\lev$, \zcref[noname]{item:dy-d-conj}
of \zcref{lem:dy-kd} gives $s_{\varphi_\lev}(h)\tilde g_*=\tilde g_*\,
s_{\varphi^D_\lev}(g_*^{-1}hg_*)$, so that $F(xh)=\Xch^D_\lev(g_*^{-1}hg_*)F(x)=
\Xch_\lev(h)F(x)$.

We follow the proof of \zcref{prop:od-root},
with $F(\bar u(C))$ in place of $j^\flat(\bar u(C)u(Z_0))$. Fix $r$, put
$d=\rk-r$, and for $x\in \lf^r$ let $\mathsf B_r(x)=\int_{\mathcal C_r(x)}F(\bar
u(C))\psi(\frac12C_{\rk+1,\rk+1})\,dC_x$, so that $\mathsf B_r(0)=\mathsf A_{r+1}$.
For $x^0\in(\fp^{(2d-1)\lev})^r$ and $C_0$ as there, $\bar u(C_0)\in\Kc_\lev$
and $\Xch_\lev(\bar u(C_0))=\psi(-\frac12(C_0)_{\rk+1,\rk+1})=1$, and its lift is
the canonical one; hence $F(\bar u(C+C_0))=F(\bar u(C))$ and $\mathsf
B_r(x+x^0)=\mathsf B_r(x)$. For $y\in \lf^r$ let $\mathsf F_r(y)$ be the integral
$\mathsf A_r$ formed with $R(G_y)F$ in place of $F$, where $G_y=g_*y_d(y)
g_*^{-1}$ carries the canonical lift. By \zcref{lem:od-gauss} and the left
$(N_{M}U,\psi_{N_M})$-equivariance of $F$ for canonical lifts,
$\mathsf F_r(y)=\int_{\lf^r}\mathsf B_r(x)\psi(\langle x,y\rangle_r)\,dx$, and
Fourier inversion gives $\int_{\lf^r}\mathsf F_r(y)\,dy=\mathsf A_{r+1}$. The
invariance of $\mathsf B_r$ shows that $\mathsf F_r$ vanishes outside
$\mathfrak a^r$, $\mathfrak a=\fp^{(1-2d)\lev}$. For $y\in\mathfrak a^r$ the
element $y_d(y)$ lies in $\Kc^D_\lev$, with $\Xch^D_\lev(y_d(y))=1$ and with
canonical lift $s_{\varphi^D_\lev}(y_d(y))$ (\zcref[noname]{item:dy-d-y} of
\zcref{lem:dy-kd}); hence $G_y\in\Kc_\lev$, its canonical lift
$\tilde g_*s_{\varphi^D_\lev}(y_d(y))\tilde g_*^{-1}$ is $s_{\varphi_\lev}(G_y)$,
and $\Xch_\lev(G_y)=1$. Thus $R(G_y)F=F$ and $\mathsf F_r(y)=\mathsf A_r$, so
that $\mathsf A_{r+1}=q^{r(2d-1)\lev}\mathsf A_r$, and as in the proof of
\zcref{prop:od-root}, $\mathsf A_\rk=q^{e_\rk\lev}\mathsf A_1$.
\end{proof}

\subsubsection{The triangle integral}\label{sub:dy-triangle}

We use the groups $U_{[r]}$, $\bar U_{[r]}$, $\bar U^\triangle$, $D_r$, the
characters $\theta_r$, the slices $X_s=\bar U_{[s+1]}$ and $Y_s=U_{[s]}$, and
the slice integrals $E_s$ of \zcref{sub:od-triangle}
(\zcref{lem:od-dr,lem:od-slice}). The coordinate $C_{\rk+1,\rk+1}$ belongs to the
slice $X_{\Nd+1}=\bar U_{[\Nd+2]}$. For a function $j$ on $\Mp(\Wsh)^{\C^1}$
that is smooth and left $(D_{\Nd+1},\theta_{\Nd+1})$-equivariant put
\[
 (E^\vartheta_{\Nd+1}j)(x)=\int_{X_{\Nd+1}}j\bigl(\bar u(C)\,x\bigr)\,
 \psi\bigl(\tfrac12C_{\rk+1,\rk+1}\bigr)\,dC ,
\]
which is defined by \zcref[noname]{item:od-sl-supp} of \zcref{lem:od-slice}.
For $j\in I({}^\wS\tau,-\frac12)$ put
\[
 T^\vartheta j=E^\vartheta_{\Nd+1}\bigl(E_{\Nd+2}(\cdots E_{4\rk}(j)\cdots)\bigr).
\]
If
$C\mapsto j(\bar u(C))$ is integrable on $\bar U^\triangle$, then, as after
\zcref{lem:od-slice},
\[
 (T^\vartheta j)(1)=\int_{\bar U^\triangle}j\bigl(\bar u(C)\bigr)\,
 \psi\bigl(\tfrac12C_{\rk+1,\rk+1}\bigr)\,dC .
\]

\begin{proposition}[The value of $T^\vartheta$]\label{prop:dy-T}
Let $\lev\ge e$, and let $j\in I({}^\wS\tau,-\frac12)$ satisfy
$j(xh)=\Xch_\lev(h)j(x)$ for $h\in\Kc_\lev$. Then
$(T^\vartheta j)(1)=q^{d_\rk\lev}j(1)$.
\end{proposition}

\begin{proof}
Put $j_{4\rk}=j$ and $j_{s-1}=E_sj_s$ for $\Nd+1<s\le4\rk$; each $j_s$ has the same
right equivariance as $j$ (\zcref[noname]{item:od-sl-eq} of
\zcref{lem:od-slice}). Let $\Nd<s\le4\rk$ and $s=\Nd+t$. The character
$\Xch_\lev$ is trivial on $Y_s\cap\Kc_\lev\subseteq U$
(\zcref{lem:dy-char}), and the lifts of the elements of $Y_s\cap\Kc_\lev$ and
$X_s\cap\Kc_\lev$ are the canonical ones (\zcref{lem:dy-lifts}). As in the
proof of \zcref[noname]{item:od-T-value} of \zcref{prop:od-T}, the function
$\bar u\mapsto j_s(\bar u)$ on $X_s$ is therefore supported in
$X_s\cap\Kc_\lev$, where $j_s(\bar u)$ equals $\Xch_\lev(\bar u)j_s(1)$, and
$\vol(X_s\cap\Kc_\lev)=q^{(2t-1)\lev N_t}$ with $N_t=\rk-\lfloor t/2\rfloor$. For
$s\ge \Nd+2$ the slice $X_s$ does not contain the coordinate $C_{\rk+1,\rk+1}$,
so that $\Xch_\lev$ is trivial on $X_s\cap\Kc_\lev$ and $j_{s-1}(1)=
q^{(2t-1)\lev N_t}j_s(1)$. For $s=\Nd+1$ we have $\Xch_\lev(\bar u(C))=
\psi(-\frac12C_{\rk+1,\rk+1})$ on $X_{\Nd+1}\cap\Kc_\lev$, which cancels the factor
$\psi(\frac12C_{\rk+1,\rk+1})$ in $E^\vartheta_{\Nd+1}$; hence
$(T^\vartheta j)(1)=q^{\lev N_1}j_{\Nd+1}(1)$. The product of the volumes is
$q^{d_\rk\lev}$, by the summation in the proof of
\zcref[noname]{item:od-t-iw} of \zcref{lem:od-target}.
\end{proof}

\begin{proposition}[Comparison with the triangle integral]\label{prop:dy-source}
Let $\lev\ge e$ and let $j\in I({}^\wS\tau,-\frac12)$ satisfy
$j(xh)=\Xch^D_\lev(h)j(x)$ for $h\in\Kc^D_\lev$. Then, with $F$ and
$\mathsf A_\rk$ as in \zcref{sub:dy-source}, $\mathsf A_\rk=q^{d_\rk\lev}F(1)$, and
\[
 \Aint(j,\Phi_\lev;1)=q^{(d_\rk-\delta_\rk/2)\lev}\,j(\tilde g_*).
\]
\end{proposition}

\begin{proof}
The space $\mathcal C_\rk$ is the space of the $C$
with $\bar u(C)\in\bar U^\triangle$, with the measure of
\zcref{sub:od-triangle}. Since $C\mapsto F(\bar u(C))$ is integrable on $\mathcal C_\rk$, $\mathsf A_\rk=(T^\vartheta F)(1)=q^{d_\rk\lev}F(1)$, by \zcref{prop:dy-T}; note
that $F\in I({}^\wS\tau,-\frac12)$ and that $F$
transforms under $\Kc_\lev$ by $\Xch_\lev$ (\zcref{prop:dy-root}).
By \zcref{lem:dy-source-start} and \zcref{prop:dy-root},
$\Aint(j,\Phi_\lev;1)=q^{-\rk^2\lev/2}\mathsf A_1
=q^{-\rk^2\lev/2}q^{-e_\rk\lev}q^{d_\rk\lev}F(1)
=q^{(d_\rk-\delta_\rk/2)\lev}\,j(\tilde g_*)$.
\end{proof}

\subsubsection{The central translate}\label{sub:dy-central}

In this subsection we compute $j^\circ_\lev(\hat k_z)$, where $\hat k_z=
\tilde g_*\tilde z\tilde g_*^{-1}$ (\zcref{sub:dy-lifts}). By
\zcref[noname]{item:od-e-central} of \zcref{lem:od-elements} and
$g_*=u(Z_0)g_0^{-1}$,
\begin{equation}\label{eq:dy-kz}
 k_z=g_*zg_*^{-1}=u(Z_0)\,m(c_01_\Nd)\,\wS\,u(-Z_0)
\end{equation}
in $\Gsh$. We write $\tilde u(\pm Z_0)=s_\psi(u(\pm Z_0))$ for the canonical
lifts of $u(\pm Z_0)$.

\begin{lemma}[The central element in the Weil representation]\label{lem:dy-kernel}
In $\Mp(\Wsh)^{\C^1}$,
\[
 \hat k_z=\tilde u(Z_0)\,s_\psi\bigl(m(c_01_\Nd)\bigr)\,
 \widetilde\wS{}^{\mathcal F}\,\tilde u(-Z_0).
\]
\end{lemma}

\begin{proof}
By \eqref{eq:dy-kz} both sides lie over $k_z$, so that they differ by a
central element $[1,\zeta]$, which acts in $\omega_\psi$ by $\zeta$. We
compare their actions on $\varphi_0=\ind_{\cO^\Nd}$ at $y=0$, in paired
coordinates. Since $\hat k_z=s_{\varphi_0}(k_z)$ (\zcref{sub:dy-lifts}),
$\omega_\psi(\hat k_z)\varphi_0=\varphi_0$, whose value at $0$ is $1$. On the
other side, $\omega_\psi(\tilde u(-Z_0))\varphi_0(y)=\psi(-\frac12\,
{}^tyZ_0y)\varphi_0(y)$ by \eqref{eq:mp-unip-coord}. In paired coordinates
$\wS=m(T)\wS_{\{1,\dots,\Nd\}}m(\antid{\Nd})$ (proof of \zcref{lem:dp-fourier}), so
that $\omega_\psi(\widetilde\wS{}^{\mathcal F})=\Wop(\wS)=D_T\,\mathcal F\,
D_{\antid{\Nd}}$ (\zcref{sub:mp-cover}), where $\mathcal F=
\mathcal F_{\{1,\dots,\Nd\}}$ and $D_B\varphi=\abs{\det B}^{1/2}\varphi({}^tB\,\cdot\,)$.
Hence, for a Schwartz function $f$, $(\omega_\psi(\widetilde\wS{}^{\mathcal
F})f)(0)=\int_{\lf^\Nd}f(z)\,dz$. The operator of $s_\psi(m(c_01_\Nd))$ is
$D_{c_01_\Nd}$, which multiplies the value at $0$ by $\abs{c_0}^{\Nd/2}=\abs{2}^{-\rk}$,
and the operator of $\tilde u(Z_0)$ does not change the value at $0$.
Therefore the value at $0$ of the image of $\varphi_0$ under the right side
is
\begin{align*}
 \abs{2}^{-\rk}\int_{\cO^\Nd}\psi\bigl(-\tfrac12\,{}^tzZ_0z\bigr)\,dz
 &=\abs{2}^{-\rk}\prod_{i=1}^\rk\int_{\cO\times\cO}
   \psi\bigl(-(-1)^{\rk-i}\tfrac12\,z_iz_{\Nd+1-i}\bigr)\,dz_i\,dz_{\Nd+1-i}\\
 &=\abs{2}^{-\rk}\abs{2}^\rk=1 ,
\end{align*}
since $\frac12\,{}^tzZ_0z=\sum_{i\le \rk}(Z_0)_{i,\Nd+1-i}z_iz_{\Nd+1-i}$ and
$\int_\cO\psi(bz)\,dz=\ind_\cO(b)$. Hence $\zeta=1$.
\end{proof}

\begin{lemma}[A Gauss decomposition]\label{lem:dy-gauss-dec}
Let $C'\in\SymMat_\Nd(\lf)$ with $\det(1+Z_0C')\ne0$, and put
\[
 a=1+Z_0C',\qquad C=C'a^{-1},\qquad X=-Z_0-Z_0C'Z_0 .
\]
\begin{enumerate}[label=\textup{(\alph*)},ref=\alph*]
\item\label{item:dy-g-id} $C$ and $X$ are symmetric, $\det(1-CZ_0)\ne0$,
 and in $\Gsh$
 \[
  \bar u(C)\,u(-Z_0)=u(X)\,m(a)\,\bar u(C') .
 \]
 The map $C'\mapsto C$ is a bijection of the set of the $C'$ with
 $\det(1+Z_0C')\ne0$ onto the set of the $C$ with $\det(1-CZ_0)\ne0$, with
 inverse $C\mapsto(1-CZ_0)^{-1}C$, and $dC=\abs{\det a}^{-(\Nd+1)}dC'$.
\item\label{item:dy-g-lift} For all sufficiently large $\lev$ and all
 $C'\in\mathcal Q_\lev$, $\det a\in1+\fp$, and the identity of
 \zcref[noname]{item:dy-g-id} holds in $\Mp(\Wsh)^{(8)}$ for the lifts
 \[
  \bar u(C)\,\tilde u(-Z_0)=s_\psi\bigl(u(X)\,m(a)\bigr)\,\bar u(C'),
 \]
 the elements of $\bar U$ carrying their canonical lifts.
\end{enumerate}
\end{lemma}

\begin{proof}
\zcref[noname]{item:dy-g-id} The identity $(1+C'Z_0)C'=C'(1+Z_0C')$ gives
$C=C'(1+Z_0C')^{-1}=(1+C'Z_0)^{-1}C'={}^tC$, and ${}^tX=X$ is clear. In
paired coordinates $u(X)m(a)\bar u(C')=\sm{a+X{}^ta^{-1}C'}{X{}^ta^{-1}}
{{}^ta^{-1}C'}{{}^ta^{-1}}$ and $\bar u(C)u(-Z_0)=\sm{1}{-Z_0}{C}{1-CZ_0}$.
Now ${}^ta=1+C'Z_0$, and $(1+C'Z_0)(1-C'(1+Z_0C')^{-1}Z_0)=1+C'Z_0-C'Z_0=1$,
so that ${}^ta^{-1}=1-CZ_0$; further ${}^ta^{-1}C'=C$, $X{}^ta^{-1}=-Z_0$
since $X=-Z_0\,{}^ta$, and $a+X{}^ta^{-1}C'=a-Z_0C'=1$. The inverse map is
read off from $C'={}^taC=(1-CZ_0)^{-1}C$. Differentiating $C=C'a^{-1}$
gives $dC={}^ta^{-1}\,dC'\,a^{-1}$, and the linear map $Y\mapsto{}^ta^{-1}Y
a^{-1}$ of $\SymMat_\Nd(\lf)$ has determinant $(\det a)^{-(\Nd+1)}$.

\zcref[noname]{item:dy-g-lift} Let $t_\lev=m(\varpi^{\lev H})$. For
$C'\in\mathcal Q_\lev$ write $C'=\varpi^\lev\varpi^{\lev H}\hat C\varpi^{\lev H}$
with $\hat C\in\SymMat_\Nd(\cO)$. Since $(Z_0)_{ij}\ne0$ only for
$i+j=\Nd+1$, where $h_i+h_j=0$, we have $\varpi^{\lev H}Z_0\varpi^{\lev H}=Z_0$,
and
\begin{equation}\label{eq:dy-a-graded}
 a=\varpi^{-\lev H}\bigl(1+\varpi^\lev Z_0\hat C\bigr)\varpi^{\lev H},
\end{equation}
so that $\det a\in1+\fp^{\lev-e}$, which lies in $1+\fp$ for $\lev>e$.
Conjugating the identity of \zcref[noname]{item:dy-g-id} by $t_\lev$, which
commutes with $u(\pm Z_0)$ and maps $C'$ to $\varpi^\lev\hat C$, we obtain
the same identity for $D=\varpi^\lev\hat C$ in place of $C'$. Conjugation by
$s_\psi(t_\lev)$ preserves $s_\psi$ on $P$ and the canonical splitting of
$\bar U$, so that it suffices to prove the identity of lifts for
$D=\varpi^\lev\hat C$. On the neighborhood $\mathcal V$ of $0$ in
$\SymMat_\Nd(\lf)$ where $\det(1+Z_0D)\ne0$, define $\varepsilon(D)\in\mu_8$ by
\[
 \bar u(C(D))\,\tilde u(-Z_0)=[1,\varepsilon(D)]\,s_\psi\bigl(u(X(D))\,
 m(a(D))\bigr)\,\bar u(D),
\]
where $C(D)$, $X(D)$ and $a(D)$ are given by \zcref[noname]{item:dy-g-id};
both sides lie in $\Mp(\Wsh)^{(8)}$ over the same element. The maps
$D\mapsto C(D),X(D),a(D)$ are continuous on $\mathcal V$, the splitting
$s_\psi$ of $P$ is continuous, and the canonical
splitting of $\bar U$ is continuous, being the conjugate of the restriction
of $s_\psi$ to $U$ by a lift of $\wS$. Hence $\varepsilon$ is continuous,
and therefore locally constant since $\mu_8$ is discrete. As
$\varepsilon(0)=1$, there is $\lev_0$ with $\varepsilon=1$ on
$\varpi^{\lev_0}\SymMat_\Nd(\cO)$; for $\lev\ge\lev_0$ the assertion follows.
\end{proof}

\begin{lemma}[The Howe vector near the identity]\label{lem:dy-howe-gauss}
For all sufficiently large $\lev$, in particular $\lev\ge3e$, the following
holds. Let $A\in\Mat_\Nd(\cO)$, let $A_+$ be its strictly upper triangular
part and $A_-=A-A_+$, and put $P=\frac{\varpi^\lev}2A$ and
$a=\varpi^{-\lev H}(1+P)\varpi^{\lev H}$. Then
\[
 W_\lev(a)=\psi\Bigl(\varpi^{-2\lev}\sd(P)-\tfrac14\sd(A_+A_-)\Bigr)\cdot
 \ind\bigl([L_\Nd,A_-]_{ij}\in2\cO\text{ for all }i>j\bigr).
\]
\end{lemma}

\begin{proof}
\emph{A Gauss decomposition.} Let $c\ge1$ and $Y\in\varpi^c\Mat_\Nd(\cO)$, with
strictly upper triangular part $Y_+$ and $Y_-=Y-Y_+$. The map
$(V,D)\mapsto((Y-VD)_+,(Y-VD)_-)$ is a contraction of
$(\varpi^c\Mat_\Nd(\cO))^2$, so that this map has a unique fixed point $(V,D)$; then
$1+Y=(1+V)(1+D)$ with $1+V$ upper unitriangular and $1+D$ lower triangular,
and this is the unique such decomposition. Since $V-Y_+$ and $D-Y_-$ lie in
$\varpi^{2c}\Mat_\Nd(\cO)$, we have $VD\equiv Y_+Y_-$ and hence
$V\equiv Y_+-(Y_+Y_-)_+$ modulo $\varpi^{3c}\Mat_\Nd(\cO)$.

\emph{The average.} By \zcref[noname]{item:od-k-box} of \zcref{lem:od-kc},
$K_{M,\lev}$ is the product of $N_{M,\lev}=\varpi^{-\lev H}(1+\varpi^\lev
\Mat^+_\Nd(\cO))\varpi^{\lev H}$, where $\Mat^+_\Nd$ denotes the strictly upper
triangular matrices, and of a group $\bar B_{M,\lev}$ of lower triangular
matrices on which $\psi\circ\sd$ is trivial. For large $\lev$ the vector
$W_0$ is right invariant under $1+\varpi^{\lev-e}\Mat_\Nd(\cO)$, which
contains $\bar B_{M,\lev}$. Hence
\[
 W_\lev(a)=\int_{\Mat^+_\Nd(\cO)}W_0\bigl(\varpi^{-\lev H}(1+P)(1+U)\varpi^{\lev H}\bigr)
 \,\psi\bigl(\varpi^{-2\lev}\sd(U)\bigr)^{-1}\,dU_0,\qquad U=\varpi^\lev U_0,
\]
with the probability measure $dU_0$. Apply the Gauss decomposition with
$c=\lev-e$ to $Y=P+U+PU$: $(1+P)(1+U)=(1+V)(1+D)$. The element
$\varpi^{-\lev H}(1+D)\varpi^{\lev H}$ is lower triangular, and its entry
$(i,j)$, $i\ge j$, is $\varpi^{2\lev(i-j)}$ times that of $1+D$; this element lies in $1+\varpi^{\lev-e}\Mat_\Nd(\cO)$ and leaves $W_0$ invariant. Therefore
$W_0(\varpi^{-\lev H}(1+P)(1+U)\varpi^{\lev H})=\psi(\varpi^{-2\lev}\sd(V))$.
Now $Y_+=P_++U+(PU)_+$ and $Y_-=P_-+(PU)_-$, so that, modulo
$\varpi^{3(\lev-e)}\Mat_\Nd(\cO)$,
\[
 V\equiv P_++U+(PU)_+-\bigl((P_++U)P_-\bigr)_+ .
\]
The first superdiagonal of a product of two strictly upper triangular
matrices vanishes, and $\sd(Y_+)=\sd(Y)$; hence
\[
 \sd(V)-\sd(U)\equiv\sd(P)-\sd(P_+P_-)+\sd(P_-U-UP_-)
 \pmod{\varpi^{3(\lev-e)}\cO}.
\]
Since $\lev\ge3e$, $\psi(\varpi^{-2\lev}\varpi^{3(\lev-e)}\cO)=1$. Further
$\varpi^{-2\lev}\sd(P_+P_-)=\frac14\sd(A_+A_-)$ and
$\varpi^{-2\lev}\sd([P_-,U])=\frac12\tr(L_\Nd[A_-,U_0])=\frac12\tr([L_\Nd,A_-]U_0)
=\frac12\sum_{i<j}[L_\Nd,A_-]_{ji}(U_0)_{ij}$. Integrating over the entries of
$U_0$ gives the indicator function in the statement.
\end{proof}

Let $S_0=2Z_0$; its nonzero entries are $(S_0)_{i,\Nd+1-i}=s_i$ with
$s_i=s_{\Nd+1-i}=(-1)^{\rk-i}$ for $i\le \rk$. Consecutive $s_i$ have opposite
signs, except $s_\rk=s_{\rk+1}=1$.

\begin{lemma}[A Gauss sum]\label{lem:dy-count}
For $C\in\SymMat_\Nd(\cO)$ put $A=S_0C$. Then
\[
 \int_{\SymMat_\Nd(\cO)}\ind\bigl([L_\Nd,A_-]_{ij}\in2\cO\text{ for all }i>j\bigr)\,
 \psi\bigl(-\tfrac14\sd(A_+A_-)\bigr)\,dC=\abs{4}^{\rk^2},
\]
where $dC=\prod_{i\le j}d_\psi C_{ij}$.
\end{lemma}

\begin{proof}
\emph{Coordinates.} We have $A_{ij}=s_iC_{\Nd+1-i,j}$. Put $\bar i=\Nd+1-i$.
Then $A_{\bar j\bar i}=s_{\bar j}C_{j,\bar i}=(s_j/s_i)A_{ij}$. The
reflection $(i,j)\mapsto(\bar j,\bar i)$ maps the strictly upper triangular
positions to themselves, and the weakly lower triangular positions to
themselves; its orbits correspond bijectively to the unordered pairs
$\{\bar i,j\}$ of indices of entries of $C$. Hence a choice of one position
in each orbit gives coordinates of $A$ that are, up to sign, the
coordinates $C_{ij}$ ($i\le j$); the entries of $A_+$ and of $B=A_-$ in
these positions are independent, and each is uniformly distributed in
$\cO$.

\emph{Integration over $A_+$.} We have $\sd(A_+B)=\sum_{i<k}A_{ik}B_{k,i+1}$.
Let $i<j$ with $i+j<\Nd+1$. The entry $A_{ij}$ occurs in this sum with the
coefficient $B_{j,i+1}$, and its reflection $A_{\bar j\bar i}=(s_j/s_i)
A_{ij}$ occurs with the coefficient $B_{\bar i,\bar j+1}$; since $B$ has the
same symmetry, $B_{\bar i,\bar j+1}=B_{\overline{i},\overline{j-1}}=
(s_i/s_{j-1})B_{j-1,i}$. So the total coefficient of $A_{ij}$ is
$B_{j,i+1}+(s_j/s_{j-1})B_{j-1,i}$. If $i<j$ and $i+j=\Nd+1$, the entry
$A_{ij}$ is its own reflection and has the coefficient $B_{j,i+1}$.
Integrating $\psi(-\frac14\,\cdot\,)$ over the independent upper coordinates
replaces the integrand by the indicator function of the congruences
\begin{equation}\label{eq:dy-congr}
 B_{j,i+1}+\tfrac{s_j}{s_{j-1}}B_{j-1,i}\equiv0\ (i+j<\Nd+1),\qquad
 B_{j,i+1}\equiv0\ (i+j=\Nd+1)\qquad\pmod{4\cO},
\end{equation}
for $i<j$, times the indicator function of the condition on $[L_\Nd,B]$.

\emph{The congruences.} Fix $h_0\ge0$, put $r_0=\Nd-h_0$ and $d_k=B_{k+h_0,k}$
for $1\le k\le r_0$; these are the entries of the $h_0$-th subdiagonal of $B$.
By the symmetry, $d_{r_0+1-k}=\pm d_k$, and $d_1,\dots,d_{\lceil r_0/2\rceil}$
are independent coordinates. The congruences \eqref{eq:dy-congr} with
$j-i-1=h_0$ involve only this subdiagonal: for $1\le i<r_0/2$ they read
$d_{i+1}\equiv\pm d_i$, and if $r_0$ is even there is one more, for
$i=r_0/2$, which reads $d_{r_0/2+1}\equiv0$, that is $d_{r_0/2}\equiv0$. These are
$\lfloor r_0/2\rfloor$ congruences modulo $4\cO$ with unit pivots on distinct
coordinates, so that they define a set of measure $\abs{4}^{\lfloor r_0/2\rfloor}$
in the coordinates of this subdiagonal. They imply that all $d_k$ are
congruent modulo $2\cO$, also across the middle of the subdiagonal by the
symmetry. Since $[L_\Nd,B]_{ij}=B_{i-1,j}-B_{i,j+1}$ for $i>j$, with
$B_{i-1,j}=0$ if $i-1<j$, the condition on $[L_\Nd,B]$ says exactly that the
entries on each subdiagonal are congruent modulo $2\cO$; this condition is therefore implied by \eqref{eq:dy-congr}. Multiplying over $h_0=0,\dots,\Nd-1$, that is
$r_0=1,\dots,2\rk$, the integral is $\abs{4}^{\sum_{r_0=1}^{2\rk}\lfloor r_0/2\rfloor}=
\abs{4}^{\rk^2}$.
\end{proof}

\begin{proposition}[The central value]\label{prop:dy-central}
For all sufficiently large $\lev$, $j^\circ_\lev(\hat k_z)=\chi(c_0)$.
\end{proposition}

\begin{proof}
Let $\operatorname{Re}s$ be large. By \zcref{lem:dy-kernel}, by the left
invariance of $\Mint^{\mathcal F}(s)W^\circ_{\lev,s}\in I({}^\wS\tau,-s)$
under $U$, and by its left equivariance under $s_\psi(m(c_01_\Nd))$, which
gives the factor $\delta_P(m(c_01_\Nd))^{1/2}\abs{c_0}^{-\Nd s}\omega_{{}^\wS\tau}
(c_0)$, where the central character of ${}^\wS\tau$ is
$c\mapsto\omega_{\tau}(c^{-1})=\chi(c)$ (\zcref{sub:si-intertwining};
$\chi^2=1$),
\[
 \bigl(\Mint^{\mathcal F}(s)W^\circ_{\lev,s}\bigr)(\hat k_z)
 =\abs{c_0}^{\Nd(\Nd+1)/2-\Nd s}\chi(c_0)\int_{U}W^\circ_{\lev,s}\bigl(
 \widetilde\wS{}^{\mathcal F}\,u\,\widetilde\wS{}^{\mathcal F}\,
 \tilde u(-Z_0)\bigr)\,du .
\]
The square of $\widetilde\wS{}^{\mathcal F}$ is $1$: the square lies over $\wS^2=1$, and its operator $(D_T\mathcal FD_{\antid{\Nd}})^2=D_{T\,{}^t(\antid{\Nd}T)^{-1}}
\mathcal F^2D_{\antid{\Nd}}=D_{-\antid{\Nd}}D_{-1_\Nd}D_{\antid{\Nd}}$ is the identity, since
$T\antid{\Nd} T=-\antid{\Nd}$ and $\mathcal F^2=D_{-1_\Nd}$. Conjugation by
$\widetilde\wS{}^{\mathcal F}$ maps the canonical lift of $u(B)$ to that of
$\bar u(C)$, where $C$ is obtained from $B$ by a signed permutation of the
coordinates (\zcref{sub:si-intertwining}); hence the integral is
$\int_{\SymMat_\Nd(\lf)}W^\circ_{\lev,s}(\bar u(C)\tilde u(-Z_0))\,dC$.

By \zcref[noname]{item:dy-w-supp} of \zcref{lem:dy-wc} and
\zcref{lem:dy-gauss-dec}, the integrand vanishes unless
$\det(1-CZ_0)\ne0$ and the corresponding $C'$ lies in $\mathcal Q_\lev$, and
then, for large $\lev$,
\[
 W^\circ_{\lev,s}\bigl(\bar u(C)\tilde u(-Z_0)\bigr)=
 W^\circ_{\lev,s}\bigl(s_\psi(u(X)m(a))\,\bar u(C')\bigr)=\alpha_\lev\,
 \psi\bigl(-\tfrac12C'_{\rk+1,\rk+1}\bigr)\,W_\lev(a),
\]
because $\abs{\det a}=1$ and $\kappa_\psi(s_\psi(m(a)))=1$. Changing variables
by \zcref{lem:dy-gauss-dec}, with $\abs{\det a}=1$, the integral is
\[
 I_\lev=\int_{\mathcal Q_\lev}\alpha_\lev\,\psi\bigl(-\tfrac12C'_{\rk+1,\rk+1}\bigr)\,
 W_\lev\bigl(1+Z_0C'\bigr)\,dC' ,
\]
which does not depend on $s$ and converges absolutely. Hence
$s\mapsto(\Mint^{\mathcal F}(s)W^\circ_{\lev,s})(\hat k_z)$ is the entire
function $\abs{c_0}^{\Nd(\Nd+1)/2-\Nd s}\chi(c_0)I_\lev$, and since
$W^\circ_{\lev,s}$ is a holomorphic section (\zcref{lem:dy-wc}),
$j^\circ_\lev(\hat k_z)=\abs{c_0}^{(2\rk)^2/2}\chi(c_0)I_\lev$.

To compute $I_\lev$, write $C'=\varpi^\lev\varpi^{\lev H}\hat C\varpi^{\lev H}$
as in the proof of \zcref{lem:dy-gauss-dec}; then $dC'=\vol(\mathcal Q_\lev)
\,d\hat C=\alpha_\lev^{-1}d\hat C$, with the probability measure on
$\SymMat_\Nd(\cO)$. By \eqref{eq:dy-a-graded}, $1+Z_0C'=\varpi^{-\lev H}(1+P)
\varpi^{\lev H}$ with $P=\varpi^\lev Z_0\hat C=\frac{\varpi^\lev}2A$,
$A=S_0\hat C$. By \zcref{lem:dy-howe-gauss}, $W_\lev(1+Z_0C')$ is the
product of $\psi(\varpi^{-2\lev}\sd(P))$, $\psi(-\frac14\sd(A_+A_-))$ and the
indicator function of \zcref{lem:dy-count}. Now $\sd(A)=\sum_{i<\Nd}s_i
\hat C_{\Nd+1-i,i+1}$; the terms for $i$ and $\Nd-i$ involve the same entry of
$\hat C$ with the coefficients $s_i$ and $s_{i+1}$, which cancel for $i\ne \rk$,
and the term $i=\rk$ is $\hat C_{\rk+1,\rk+1}$. Hence $\varpi^{-2\lev}\sd(P)=
\frac12\varpi^{-\lev}\hat C_{\rk+1,\rk+1}$. On the other hand
$C'_{\rk+1,\rk+1}=\varpi^{(1+2h_{\rk+1})\lev}\hat C_{\rk+1,\rk+1}=\varpi^{-\lev}\hat
C_{\rk+1,\rk+1}$, so that the two linear phases cancel, and
$I_\lev=\abs{4}^{\rk^2}$ by \zcref{lem:dy-count}. Finally
$\abs{c_0}^{(2\rk)^2/2}\abs{4}^{\rk^2}=\abs{2}^{-2\rk^2}\abs{2}^{2\rk^2}=1$.
\end{proof}

\subsubsection{The Whittaker value}\label{sub:dy-whittaker}

\begin{proposition}[The Whittaker value]\label{prop:dy-value}
For all sufficiently large $\lev$, the function $x_\lev$ lies in $\Wmod{\pi}{\psi_N}$, satisfies $x_\lev(gk)=\Xch'_\lev(k)x_\lev(g)$ for $k\in\Kc'_\lev$, and
\[
 x_\lev(1)=\chi\bigl((-1)^\rk/2\bigr)\,\omega_{\pi}(-1_W)\,
 q^{(d_\rk-\delta_\rk/2)\lev}.
\]
\end{proposition}

\begin{proof}
By \zcref{item:nt-g-model} of \zcref{def:nt-good}, formed with $\Mint^{\mathcal F}$, $x_\lev\in
\Wmod{\pi}{\psi_N}$. Let $k\in\Kc'_\lev$. By
\zcref[noname]{item:dy-cv-equiv} of \zcref{lem:dy-cover} with $\tilde
k=\varsigma'_\lev(k)$, by \zcref[noname]{item:dy-t-phi} of
\zcref{lem:dy-target}, which gives $\tilde\iota(\tilde k)=
s_{\varphi^D_\lev}(\iota(k))$ and $\bar\omega_\psi(\tilde k)\Phi_\lev=\Phi_\lev$,
and by \zcref[noname]{item:dy-s-type} of \zcref{lem:dy-src},
$x_\lev(gk)=\Xch^D_\lev(\iota(k))x_\lev(g)=\Xch'_\lev(k)x_\lev(g)$.

Since $-1_W$ is central, $x_\lev(-1_W)=\omega_{\pi}(-1_W)x_\lev(1)$. On the
other hand, by \zcref[noname]{item:dy-cv-equiv} of \zcref{lem:dy-cover}
with $\tilde z_W=s_\psi(m'(-1_\rk))$, for which $\tilde\iota(\tilde z_W)=\tilde z$
(\zcref{sub:dy-lifts}) and $\bar\omega_\psi(\tilde z_W)\Phi_\lev=\Phi_\lev(-\,
\cdot\,)=\Phi_\lev$ (\eqref{eq:mp-siegel-coord}),
\[
 x_\lev(-1_W)=\Aint\bigl(j_z,\Phi_\lev;1\bigr),\qquad
 j_z=R(\tilde z)\,j^{\mathrm{test}}_\lev .
\]
The function $j_z$ lies in $I({}^\wS\tau,-\frac12)$, and for
$h\in\Kc^D_\lev$ we have $j_z(xh)=j^{\mathrm{test}}_\lev(x\,h\,\tilde z)=
j^{\mathrm{test}}_\lev(x\tilde z\,\tilde z^{-1}h\tilde z)=\Xch^D_\lev(z^{-1}hz)
j_z(x)=\Xch^D_\lev(h)j_z(x)$, by \zcref[noname]{item:dy-d-centre} of
\zcref{lem:dy-kd} and \zcref[noname]{item:dy-s-type} of \zcref{lem:dy-src}.
By \zcref{prop:dy-source},
\[
 x_\lev(-1_W)=q^{(d_\rk-\delta_\rk/2)\lev}\,j_z(\tilde g_*)
 =q^{(d_\rk-\delta_\rk/2)\lev}\,j^\circ_\lev(\tilde g_*\tilde z\tilde g_*^{-1})
 =q^{(d_\rk-\delta_\rk/2)\lev}\,j^\circ_\lev(\hat k_z),
\]
since $j^{\mathrm{test}}_\lev=R(\tilde g_*^{-1})j^\circ_\lev$. By
\zcref{prop:dy-central}, $j^\circ_\lev(\hat k_z)=\chi(c_0)$. Hence
$\omega_{\pi}(-1_W)x_\lev(1)=\chi(c_0)q^{(d_\rk-\delta_\rk/2)\lev}$, and the
assertion follows since $\omega_{\pi}(-1_W)^2=1$.
\end{proof}

\subsection{The deep character spaces and the projector identity}\label{sub:dy-projector}

The explicit calculations are now complete. As in \zcref{sub:od-projector},
the one-dimensionality of the deep character spaces is used only to turn
these calculations into a formula for $c^{\mathcal F}(\tau)$ (\zcref{prop:dy-projector}).

At residue characteristic $2$ we use the results of Varma
\cite{MR3229979}, which extend those of Moeglin and Waldspurger recalled
in \zcref{sub:od-projector} to all residue characteristics. Let
$\mathfrak g=\Lie\alg G(\lf)$, with the nondegenerate invariant symmetric
bilinear form $\langle X,X'\rangle=\frac12\tr(XX')$, which plays the role
of the form $\tr$ of \cite{MR3229979}, and let
\[
 \mathfrak L=\Bigl\{\sm{A}{B\antid{\rk}}{\antid{\rk}C}{-\antid{\rk}{}^tA\antid{\rk}}:\ A\in\Mat_\rk(\cO),\
 B,C\in\SymMat_\rk(\cO)\Bigr\}
\]
be the lattice of the elements of $\mathfrak g$ with entries in $\cO$, in
the notation of \zcref{def:dp-forms}. Let $\ynil^\#$ be the centralizer
of $\ynil$ in $\mathfrak g$, $\mathfrak L_\ynil=\mathfrak L\cap\ynil^\#$,
and $B_\ynil(X,X')=\langle\ynil,[X,X']\rangle$. For $a\in\Z$ let
$\mathfrak g_{2a}$ be the subspace of $\mathfrak g$ on which
$\Ad(s^{\gS'})$ acts by $s^{2a}$; this subspace is spanned by the root vectors of the roots of height $a$ for $a\ne0$, and is the diagonal subalgebra for
$a=0$. The weights of $\Ad(s^{\gS'})$ on $\mathfrak g$ are even, and
$\mathfrak L=\bigoplus_a\mathfrak L_{2a}$ with $\mathfrak L_{2a}=
\mathfrak L\cap\mathfrak g_{2a}$.

\begin{lemma}[The lattice]\label{lem:dy-lattice}
The form $B_\ynil$ takes values in $\cO$ on $\mathfrak L\times\mathfrak L$, and induces a perfect pairing on $\mathfrak L/\mathfrak L_\ynil$; that
is, $\mathfrak L/\mathfrak L_\ynil$ is self-dual with respect to
$\psi\circ B_\ynil$ in the sense of \cite[\S3, condition~(ii)]{MR3229979}.
\end{lemma}

\begin{proof}
Number the basis $(e_1,\dots,e_\rk,e_{-\rk},\dots,e_{-1})$ of $W$ as
$b_1,\dots,b_{2\rk}$, put $\bar p=2\rk+1-p$, and let $\epsilon_p=1$ for $p\le
\rk$ and $\epsilon_p=-1$ for $p>\rk$. From the block form in
\zcref{def:dp-forms}, an element $X$ of $\mathfrak g$ satisfies
$X_{\bar q,\bar p}=-\epsilon_p\epsilon_qX_{p,q}$. By the definition of
$\ynil$ in \zcref{sub:od-data}, $\ynil=\sum_{p<2\rk}c_pE_{p+1,p}$ with
$c_p=1$ for $p<\rk$ and $c_p=-1$ for $p\ge \rk$. For $Y\in\mathfrak g$ and
$p<\rk$ the entries $Y_{p,p+1}$ and $Y_{2\rk-p,2\rk+1-p}=-Y_{p,p+1}$ contribute
$2Y_{p,p+1}$ to $\tr(\ynil Y)=\sum_pc_pY_{p,p+1}$, so that
\[
 \langle\ynil,Y\rangle=\sum_{p<\rk}Y_{p,p+1}-\tfrac12Y_{\rk,\rk+1}.
\]

\emph{Integrality.} Let $J$ be the Gram matrix of $\sform\cdot\cdot$ in
this basis; then $X\in\mathfrak g$ if and only if $JX$ is symmetric, and
$J^{-1}=-J$ has entries in $\{0,\pm1\}$. For $X,X'\in\mathfrak L$ put
$S=JX$, $S'=JX'$ and $M=SJ^{-1}S'$. Then
$J[X,X']=SJ^{-1}S'-S'J^{-1}S=M+{}^tM$, whose diagonal entries lie in
$2\cO$. The entry $(\rk+1,\rk+1)$ of $JY$ is $-Y_{\rk,\rk+1}$, since the only
nonzero entry of the row $\rk+1$ of $J$ is $J_{\rk+1,\rk}=-1$. Hence
$[X,X']_{\rk,\rk+1}\in2\cO$ and $B_\ynil(X,X')\in\cO$.

\emph{Reduction to graded pieces.} The vector $\ynil$ has weight $-2$, so
that $B_\ynil$ pairs $\mathfrak g_{2a}$ with $\mathfrak g_{2b}$ only if
$a+b=1$. Its radical is $\ynil^\#$. Since $\ynil$ has a single Jordan
block on $W$, its centralizer in $\End(W)$ consists of the polynomials
in $\ynil$, and such a polynomial lies in $\mathfrak g$ if and only if the polynomial is odd, because $J\ynil^j$ is symmetric for odd $j$ and alternating for
even $j$. Hence $\ynil^\#$ is spanned by $\ynil,\ynil^3,\dots,\ynil^{2\rk-1}$,
of weights $-2,-6,\dots$, and $\ynil^\#\cap\mathfrak g_{2a}=0$ for $a\ge0$.
The lattices $\mathfrak L_{2a}$ and $\mathfrak L_{2a}\cap\ynil^\#$ are
saturated. It therefore suffices to show that for every $a\ge1$ the map
\[
 \mathfrak L_{2-2a}\to\Hom_\cO(\mathfrak L_{2a},\cO),\qquad
 X'\mapsto B_\ynil(\,\cdot\,,X'),
\]
is surjective. Indeed, its kernel is then $\mathfrak L_{2-2a}\cap\ynil^\#$,
so that $B_\ynil$ induces a perfect pairing between $\mathfrak L_{2a}$ and
$\mathfrak L_{2-2a}/(\mathfrak L_{2-2a}\cap\ynil^\#)$, and summing over
$a\ge1$ and using the antisymmetry of $B_\ynil$ gives the assertion.

\emph{The case $a=1$.} The positive roots of height $1$ are the simple
roots, with root vectors $X_i=E_{i,i+1}-E_{2\rk-i,2\rk+1-i}$ for $i<\rk$ and
$X_\rk=E_{\rk,\rk+1}$ in $\mathfrak L_2$; the diagonal matrices
$H_j=E_{jj}-E_{\bar j\bar j}$, $j\le \rk$, form a basis of $\mathfrak L_0$.
Then $B_\ynil(X_i,H_j)=\langle\ynil,[X_i,H_j]\rangle=
-\alpha_i(H_j)\langle\ynil,X_i\rangle$, where $\alpha_i(H_j)=\delta_{ij}-
\delta_{i+1,j}$ for $i<\rk$ and $\alpha_\rk(H_j)=2\delta_{\rk j}$, and
$\langle\ynil,X_i\rangle$ is $1$ for $i<\rk$ and $-\frac12$ for $i=\rk$. The
matrix $(B_\ynil(X_i,H_j))_{i,j}$ is therefore upper triangular with
diagonal entries $-1$ ($i<\rk$) and $1$ ($i=\rk$).

\emph{The case $a\ge2$.} The positive roots of height $a$ correspond to
the positions $(i,i+a)$ with $1\le i\le r_a=\lfloor(2\rk+1-a)/2\rfloor$; let
$X_{a,i}\in\mathfrak L_{2a}$ be the root vector with the entry $1$ in
position $(i,i+a)$, its other nonzero entry, if any, being in position
$(2\rk+1-i-a,2\rk+1-i)$. Likewise let $X^-_{a-1,j}\in\mathfrak L_{2-2a}$, $1\le
j\le r_{a-1}$, be the root vector with the entry $1$ in position
$(j+a-1,j)$ and possibly another in position $(2\rk+1-j,2\rk+2-j-a)$. Note that
$r_a\le r_{a-1}$. We show that the matrix
$(B_\ynil(X_{a,i},X^-_{a-1,j}))_{1\le i,j\le r_a}$ is upper triangular with
diagonal entries $\pm1$; then the images of $X^-_{a-1,1},\dots,X^-_{a-1,r_a}$
form a basis of $\Hom_\cO(\mathfrak L_{2a},\cO)$.

A product of matrix units $E_{pq}E_{rs}$ is nonzero only if $q=r$. Since
$\langle\ynil,Y\rangle$ only involves the entries $Y_{p,p+1}$, one checks
from the positions listed above that $\langle\ynil,[X_{a,i},
X^-_{a-1,j}]\rangle\ne0$ is possible only if $j$ is one of $i$, $i+1$,
$2\rk+1-a-i$, $2\rk+2-a-i$. Each of these is at least $i$, because $2i\le
2\rk+1-a$. For $j=i$ there are two cases. If $2i+a<2\rk+1$, the commutator
$[X_{a,i},X^-_{a-1,i}]$ has the nonzero entries $-1$ in position
$(i+a-1,i+a)$ and $\pm1$ in position $(2\rk+1-i-a,2\rk+2-i-a)$, and no other
entries on the first superdiagonal. If $i+a-1\ne \rk$, these are the two
entries of $\mp X_{i+a-1}$ or of $\mp X_{2\rk+1-i-a}$, and
$\langle\ynil,\cdot\rangle$ takes the value $\pm1$. If $i+a-1=\rk$, the two
positions coincide; then $X_{a,i}=E_{i,\rk+1}+E_{\rk,\bar i}$ and
$X^-_{a-1,i}=E_{\rk,i}-E_{\bar i,\rk+1}$, so that $[X_{a,i},X^-_{a-1,i}]=
-2E_{\rk,\rk+1}$ and $\langle\ynil,\cdot\rangle$ takes the value $1$. If
$2i+a=2\rk+1$, then $X_{a,i}=E_{i,i+a}$, and the commutator has nonzero
entries $\pm1$ in the positions $(i,i+1)$ and $(2\rk-i,2\rk+1-i)$, which are
the two entries of $\pm X_i$ with $i<\rk$; again $\langle\ynil,\cdot\rangle$
takes the value $\pm1$.
\end{proof}

\begin{lemma}[Deep character spaces]\label{lem:dy-mw}
Let $\sigma$ be an irreducible smooth representation of $G$ that admits
a nonzero linear form $\lambda$ with $\lambda(\sigma(u)x)=\psi_N(u)
\lambda(x)$ for $u\in N$. Then for all sufficiently large $\lev$ the space
$V^{(\Kc'_\lev,\Xch'_\lev)}$ of vectors $x$ with $\sigma(k)x=\Xch'_\lev(k)x$
for $k\in\Kc'_\lev$ has dimension one. The same holds with $\psi$ replaced
by $\psi^{-1}$, that is, with $\psi_N^{-1}$ and $(\Xch'_\lev)^{-1}$ in place
of $\psi_N$ and $\Xch'_\lev$.
\end{lemma}

\begin{proof}
We apply \cite{MR3229979} with the form $\langle\cdot,\cdot\rangle$, the
nilpotent element $Y=\ynil$, the one-parameter subgroup $\varphi(s)=
s^{\gS'}$, for which $\Ad(\varphi(s))\ynil=s^{-2}\ynil$ (proof of
\zcref{lem:od-mw}), and the lattice $\mathfrak L$. The conditions (i) and
(ii) of \cite[\S3]{MR3229979} on $\mathfrak L$ hold: $\mathfrak L$ is the
sum of its intersections with the weight spaces, and (ii) is
\zcref{lem:dy-lattice}. The condition of \cite[Remark~1]{MR3229979} holds
for every integer at least $e$ in place of the integer called $e$ there, since
$\langle\ynil,\mathfrak L\rangle\subseteq\frac12\cO$.

For $\lev>e$ the exponential series converges on $\varpi^\lev
\Mat_{2\rk}(\cO)$ and is a bijection onto $1+\varpi^\lev\Mat_{2\rk}(\cO)$ with
inverse the logarithm, since $v(t^j/j!)\ge j\lev-e(j-1)$ and
$v(t^j/j)\ge j\lev-e(j-1)$ for $v(t)\ge\lev$. Moreover $\exp X$ is
symplectic if and only if $X\in\mathfrak g$, by the injectivity of $\exp$.
Hence the group $G_\lev=\exp(\varpi^\lev\mathfrak L)$ of
\cite[\S3]{MR3229979} is $K_0(\lev)$, and the groups $P^-_\lev=\exp(
\varpi^\lev\mathfrak L\cap\mathfrak p^-)$ and $N_\lev=\exp(\varpi^\lev
\mathfrak L\cap\mathfrak n)$ of loc.~cit.\ are $\bar B\cap K_0(\lev)$ and
$N\cap K_0(\lev)$, where $\mathfrak p^-$ and $\mathfrak n$ are the sums of
the weight spaces of nonpositive, respectively positive, weights.

All weights of $\Ad\varphi$ on $\mathfrak g$ are even, so that the weight
space $\mathfrak g_1$ of loc.~cit.\ is zero. Then the groups $N'$ and $N^2$
of \cite[\S5]{MR3229979} are equal to the unipotent radical with Lie algebra
$\mathfrak n$, which is $N$; the Heisenberg group of loc.~cit.\ reduces to
its center; the character $\tilde\chi$ is the character $\chi(u)=
\psi(\langle\ynil,\log u\rangle)$ of $N$; and the space of degenerate
Whittaker forms of \cite[Definition~1]{MR3229979} is the space of
$(N,\chi)$-coinvariants of $\sigma$. As in the proof of \zcref{lem:od-mw},
$\psi(\langle\ynil,\log u\rangle)=\psi_N(u)$ for $u\in N$, since $\log u-(u-1)$
has zero entries on the first superdiagonal; hence $\chi=\psi_N$, and the
space of degenerate Whittaker forms has dimension one, by hypothesis and
by the uniqueness of Whittaker functionals.

Let $t=\varphi(\varpi)$. The character $\chi_\lev$ of $G_\lev$ of
\cite[\S5]{MR3229979} is $\chi_\lev(pv)=\chi(t^{-\lev}vt^\lev)$ for $p\in
P^-_\lev$ and $v\in N_\lev$, and $\chi'_\lev=\chi_\lev\circ\Int(t^\lev)$ is a
character of $t^{-\lev}G_\lev t^\lev=\Kc'_\lev$ (\zcref[noname]{item:dy-t-conj}
of \zcref{lem:dy-target}) which is trivial on $t^{-\lev}P^-_\lev t^\lev=\bar
B'_\lev$ and equal to $\psi_N$ on $t^{-\lev}N_\lev t^\lev=U_\lev$. By
\zcref[noname]{item:dy-t-iw} of \zcref{lem:dy-target}, $\chi'_\lev=
\Xch'_\lev$. The space $V^{(\Kc'_\lev,\Xch'_\lev)}$ is therefore the space
$W'_\lev=\sigma(t^{-\lev})W_\lev$ of loc.~cit., where $W_\lev$ is the
$(G_\lev,\chi_\lev)$-isotypic subspace.

The orbit $\mathcal O$ of $\ynil$ is regular, hence maximal among all
nilpotent orbits. Since the space of degenerate Whittaker forms is
nonzero, $\mathcal O$ is a maximal element of $\mathcal N_{\mathrm{Wh}}
(\sigma)$, hence of $\mathcal N_{\mathrm{tr}}(\sigma)$, and
$c_{\mathcal O}=1$, by \cite[Theorem~1]{MR3229979}. By
\cite[Lemma~7]{MR3229979}, $\dim W_\lev=c_{\mathcal O}=1$ for all large
$\lev$.

For $\psi^{-1}$, which also has \ordw{} zero, the same argument applies,
the characters $\psi_N$, $\chi_\lev$ and $\Xch'_\lev$ being replaced by their
inverses.
\end{proof}

We apply this to $\pi$ and to $\pi^\vee$, realized on
$\Wmod{\pi}{\psi_N}$ and $\Wmod{\pi^\vee}{\psi_N^{-1}}$
(\zcref{sub:nt-good}).

\begin{proposition}[The projector identity]\label{prop:dy-projector}
For all sufficiently large $\lev$, and all $x\in
\Wmod{\pi}{\psi_N}^{(\Kc'_\lev,\Xch'_\lev)}$ and $y\in
\Wmod{\pi^\vee}{\psi_N^{-1}}^{(\Kc'_\lev,(\Xch'_\lev)^{-1})}$,
\[
 q^{d_\rk\lev}\,\Bt^{\mathcal F}(x,y)=c^{\mathcal F}(\tau)\,x(1)\,y(1).
\]
Moreover, the second space is spanned by the vector $y_\lev$ of
\zcref{lem:dy-yl}.
\end{proposition}

\begin{proof}
The proof of \zcref{prop:od-projector} applies, with
\zcref{lem:dy-mw,lem:dy-target,lem:dy-yl} in place of
\zcref{lem:od-mw,lem:od-target,lem:od-yl},
and with $\Bt^{\mathcal F}$, $c^{\mathcal F}(\tau)$ in place of $\Bt$, $c(\tau)$. That proof uses only the factorization $\Kc'_\lev=U_\lev\bar B'_\lev$,
the triviality of $\Xch'_\lev$ on $\bar B'_\lev\subseteq K_0(\lev)$, its
restriction $\psi_N$ to $U_\lev$, the exhaustion of $N$ by the $U_\lev$,
the volume $q^{d_\rk\lev}$ of $U_\lev$, and \eqref{eq:ls-constant} for the
pairing $\Bt^{\mathcal F}$.
\end{proof}

\subsection{Completion of the proof}\label{sub:dy-proof}

\begin{proof}[Proof of \zcref{thm:dy-main}]
Let $\lev$ be so large that \zcref{lem:dy-yl,lem:dy-mw} and
\zcref{prop:dy-projector,prop:dy-shimura,prop:dy-value} apply, and let
$y_\lev$ be as in \zcref{lem:dy-yl}.
The section $W^{\mathrm{test}}_{\lev,s}$ is a holomorphic section of
$I(\tau,s)$, being a right translate of $W^\circ_{\lev,s}$
(\zcref{lem:dy-wc}), and $\Mint^{\mathcal F}(\frac12)
W^{\mathrm{test}}_{\lev,1/2}=j^{\mathrm{test}}_\lev$. By
\zcref{item:nt-g-pair} of \zcref{def:nt-good}, formed with
$\Mint^{\mathcal F}$ and extended to holomorphic sections by linearity
(\zcref{rem:nt-holo}),
\[
 \Bt^{\mathcal F}(x_\lev,y_\lev)=\ZshL\bigl(y_\lev,W^{\mathrm{test}}_{\lev,s},
 \Phi_\lev;s\bigr)\big|_{s=1/2}=q^{-\delta_\rk\lev/2},
\]
by \zcref{prop:dy-shimura}: the integral converges absolutely for every $s$
and is constant, so that its meromorphic continuation
(\zcref[noname]{item:uf-s-conv} of \zcref{lem:uf-shimura}) is this constant.
By \zcref{prop:dy-value}, $x_\lev$ lies in the space of
\zcref{prop:dy-projector}, and $y_\lev(1)=1$. Hence
\[
 q^{(d_\rk-\delta_\rk/2)\lev}=q^{d_\rk\lev}\Bt^{\mathcal F}(x_\lev,y_\lev)
 =c^{\mathcal F}(\tau)\,x_\lev(1)
 =c^{\mathcal F}(\tau)\,\chi(c_0)\,\omega_{\pi}(-1_W)\,
 q^{(d_\rk-\delta_\rk/2)\lev}.
\]
Since $\chi(c_0)^2=1$ and $\omega_{\pi}(-1_W)^2=1$, we get
$c^{\mathcal F}(\tau)=\chi(c_0)\omega_{\pi}(-1_W)$. The value of
$c(\tau)$ follows by \eqref{eq:ls-fourier}.
\end{proof}

\section{The local identity for archimedean fields}\label{sec:ar}

In this section $\lf$ is $\R$ or $\C$, and $\psi$ is an arbitrary nontrivial
character of $\lf$. We keep the setting and the notation of \zcref{sub:nt-good},
in particular the operators $\Mint(s)$ and $\Aint$, the local Shimura
integral $\ZshL$ and the Fourier lift $\widetilde\wS{}^{\mathcal F}$. We
prove the local identity \eqref{eq:dp-local} for tempered
representations (\zcref{thm:ar-main}). More
precisely, we prove the functional equation of $\ZshL$ under the raw
intertwining operator (\zcref{prop:ar-raw}), compute the residue of the
Plancherel measure at the descent parameter (\zcref{prop:ar-mass}), and
prove a uniform estimate for the local descent integral
(\zcref{lem:ar-bound}). The functional equation is then integrated
against a Whittaker wave packet of $G$ (\zcref{lem:ar-packet}), and the
residue of the Plancherel measure at the descent parameter gives $c(\tau)$
(\zcref{prop:ar-packet}). In
\zcref{sub:ar-gamma,sub:ar-raw,sub:ar-estimate} the representations of
$\GL_\Nd(\lf)$ and of $G$ are arbitrary irreducible generic tempered
representations; the fact that $\tau$ is \dgood{} is used only in
\zcref{sub:ar-packet}.

\subsection{Gamma factors}\label{sub:ar-gamma}

Let $W_\lf$ be the Weil group of $\lf$. For a finite-dimensional
semisimple representation $\rho$ of $W_\lf$ we write
$\gamma(s,\rho,\psi)$ for its gamma factor
$\varepsilon(s,\rho,\psi)L(1-s,\rho^\vee)/L(s,\rho)$; for a character of $\lf^\times$ this is the factor of Tate's local functional equation, with the
self-dual measures. For an irreducible generic representation $\sigma$ of
$\GL_\Nd(\lf)$ let $\phi_\sigma$ be its Langlands parameter, and for an
irreducible generic tempered representation $\pi'$ of $G$ let
$\phi_{\pi'}$ be its standard parameter, a representation of $W_\lf$ of
dimension $2\rk+1$ with values in $\SO_{2\rk+1}(\C)$. We put
\[
 \gamma(s,\pi'\times\sigma,\psi)=\gamma(s,\phi_{\pi'}\otimes\phi_\sigma,\psi),\qquad
 \gamma(s,\sigma,\Sym^2,\psi)=\gamma(s,\Sym^2\phi_\sigma,\psi),
\]
and recall that the central character of $\sigma$ is
$\omega_\sigma=\det\phi_\sigma$.

\subsection{The raw functional equation}\label{sub:ar-raw}

Let $\sigma$ be an irreducible generic tempered representation of
$\GL_\Nd(\lf)$. By \zcref{lem:dp-fourier},
$\widetilde\wS=[1,b_{\rk}]\widetilde\wS{}^{\mathcal F}$, and the elements of
$I(\sigma,s)$ are genuine; hence $\Mint(s)=b_{\rk}\Mint^{\mathcal F}(s)$,
where
\[
 \bigl(\Mint^{\mathcal F}(s)W\bigr)(x)=\int_{U}
   W\bigl(\widetilde\wS{}^{\mathcal F}\,u\,x\bigr)\,du
\]
is the operator of \eqref{eq:si-raw} formed with the Fourier lift. In the Weil representation
$\omega_{\psi}$ the element $\widetilde\wS{}^{\mathcal F}$ acts by
$\Wop(\wS)=\Wop(m(S))\,\mathcal F_{\{1,\dots,\Nd\}}$, where $S=T\antid{\Nd}$
(\zcref{def:mp-weil}); indeed $\wS=m(T)w_U=m(T\antid{\Nd})\wS_{\{1,\dots,\Nd\}}$ in
paired coordinates.

\begin{definition}[The Jacquet functional]\label{def:ar-jacquet}
Fix an element $x_0\in\cG$ over $m(-1_\Nd)\wS$. For a \stsec{} section
$W_s$ of $I(\sigma,s)$ put
\[
 \lambda_s(W_s)=\int_{U}W_s(x_0\,u(B))\,\psi\bigl(-\tfrac12B_{\Nd,\Nd}\bigr)\,
   du ,
\]
defined by meromorphic continuation from the half-plane of absolute
convergence; the same definition applies to $I({}^\wS\sigma,s)$.
\end{definition}

For $\operatorname{Re}s$ large the integral converges absolutely, by the
argument of \zcref[noname]{item:si-int-conv} in \zcref{sub:si-intertwining};
by induction in stages the integral is a Jacquet integral of a section of a principal series of $\cG$ (proof of \zcref{lem:ar-coeff}), and continues meromorphically \cite[\S\S15.4--15.6]{MR1170566}.

\begin{lemma}[The local coefficient]\label{lem:ar-coeff}
There is a meromorphic function $C^{\mathcal F}(s)=C^{\mathcal F}(s,\sigma,\psi)$
such that
\begin{equation}\label{eq:ar-local-coeff}
 \lambda_s(W_s)=C^{\mathcal F}(s)\,\lambda_{-s}\bigl(\Mint^{\mathcal F}(s)W_s\bigr)
\end{equation}
for every \stsec{} section $W_s$ of $I(\sigma,s)$, where $\lambda_{-s}$ is
formed on $I({}^\wS\sigma,-s)$ with the same $x_0$; and
\[
 C^{\mathcal F}(s)^{-1}=\abs{2}^{\Nd(1/2-s)}\,\omega_\sigma(2)^{-1}\,
   \frac{\gamma(s+\frac12,\phi_\sigma,\psi)}{\gamma(2s,\sigma,\Sym^2,\psi)} .
\]
\end{lemma}

\begin{proof}
Suppose first that $\sigma$ is a quotient of the
principal series induced from characters $\alpha_1,\dots,\alpha_\Nd$ of
$\lf^\times$, and let $f$ be a section of the scalar principal series of
$\cG$ induced from the characters $\alpha_j\abs{\cdot}^s_\lf$ of the diagonal
torus (genuine, with the character $\kappa_{\psi}$ on the preimage of
$M$). Its Whittaker section $W_f(x)=\int_{N_{M}}f(m(S)z\,x)
\psi_{N_M}(z)^{-1}dz$, by induction in stages, lies in $I(\sigma',s)$
for the principal series $\sigma'$, and $\lambda_s(W_f)$ is, up to a
constant independent of $s$, the full Jacquet integral of $f$ for a \nd{}
character of $N^\sharp$; applying $\Mint^{\mathcal F}(s)$ to $W_f$ is
the same as applying the scalar intertwining operator for
$\wS{}$ and then forming the Whittaker section. Hence $C^{\mathcal
F}(s)^{-1}$ is the multiplier of the full Jacquet integral under the
scalar intertwining operator for the Fourier lift.

Factor $\Wop(\wS_{\{1,\dots,\Nd\}})$ into the Fourier transforms in the
last coordinate and the operators of the adjacent transpositions in the
Levi subgroup: flip the last character, move it to the left across the
earlier characters, and repeat. Every coordinate undergoes one Fourier
transform, and the transformed root coordinates are the entries $B_{ii}$
and $B_{ij}=B_{ji}$ $(i<j)$ of the Siegel radical, with the measure $du$.
At a crossing of $\alpha_i\abs{\cdot}^s_\lf$ with $\alpha_j^{-1}\abs{\cdot}^{-s}_\lf$,
$i<j$, the identity
$\sm0110\sm1y01=\sm{-1/y}{1}{0}{y}\sm10{1/y}1$ and the change of variable
$t=-1/y$ give the multiplier
\[
 \alpha_j(-1)\int_{\lf^\times}(\alpha_i\alpha_j)(t)\abs{t}_\lf^{2s}\psi(t)\,d^\times t
 =\frac{\alpha_i(-1)}{\gamma(2s,\alpha_i\alpha_j,\psi)},
\]
by Tate's local functional equation in the form
$\int_{\lf^\times}\mu(t)\abs{t}^u_\lf\psi(t)\,d^\times t=\mu(-1)\gamma(u,\mu,\psi)^{-1}$,
understood as the Fourier transform of a locally integrable function,
evaluated at $1$. For the long root, with
$\mathcal U(y)h(X)=\psi(\frac12yX^2)h(X)$ (the action of $n(y)$ in
rank one, \zcref{prop:mp-formulas}) and $\mathcal F$ the Fourier transform
\eqref{eq:mp-fourier-coord} in rank one, completing the square gives
$\mathcal F\mathcal U(y)\mathcal F=e_\psi(y)\,\mathcal U(-1/y)\mathcal
D(-1/y)\mathcal F\mathcal U(-1/y)$, where $\mathcal D(a)h(X)=\abs{a}_\lf^{1/2}h(aX)$
and $e_\psi(y)$ is the Weil index of the character $x\mapsto\psi(\frac12yx^2)$
relative to the self-dual measure (\zcref{sub:mp-spaces}); the
multiplier is
\begin{equation}\label{eq:ar-long}
 k_\alpha(s)=\int_{\lf^\times}e_\psi(-1/t)\,\alpha(t)\abs{t}_\lf^s\,\psi(t/2)\,d^\times t
 =\alpha(-1)\,\alpha(2)^{-1}\abs{2}_\lf^{1/2-s}\,
  \frac{\gamma(s+\frac12,\alpha,\psi)}{\gamma(2s,\alpha^2,\psi)} .
\end{equation}
For $\psi(x)=e^{2\pi ix}$ over $\R$ one has $e_\psi(y)=e^{\pi i\,\mathrm{sgn}(y)/4}$, and
\eqref{eq:ar-long} follows from the integrals
$\int_0^\infty t^{z-1}e^{\pm\pi it}dt=\Gamma(z)\pi^{-z}e^{\pm\pi iz/2}$ and the
duplication and reflection formulas; for $\psi(z)=e^{2\pi i\Tr_{\C/\R}z}$
over $\C$ one has $e_\psi=1$, the left side of \eqref{eq:ar-long} is
$\alpha(-1)\alpha(2)\abs{2}^s_\lf\gamma(s,\alpha,\psi)^{-1}$, and
\eqref{eq:ar-long} follows from the duplication formula. Replacing $\psi$
by $\psi_{a}$ multiplies both sides by $\alpha(a)^{-1}\abs{a}_\lf^{1/2-s}$, so
that \eqref{eq:ar-long} holds for every $\psi$.

There are $\Nd-i$ short crossings with numerator $\alpha_i(-1)$ and one long
crossing for each $\alpha_i$; the product of their signs is
$\prod_i\alpha_i(-1)^{\Nd-i+1}=\prod_{i\text{ even}}\alpha_i(-1)$. The reduced
expression gives $\Wop(m(\antid{\Nd}))\mathcal F_{\{1,\dots,\Nd\}}$, and the
multiplication on the left by $\Wop(m(T))$ that gives $\Wop(\wS)$
contributes the same sign, so that the signs cancel. Since
$\prod_i\alpha_i=\omega_\sigma$ and
\begin{gather*}
 \prod_i\gamma(s+\tfrac12,\alpha_i,\psi)=\gamma(s+\tfrac12,\phi_\sigma,\psi),\\
 \prod_i\gamma(2s,\alpha_i^2,\psi)\prod_{i<j}\gamma(2s,\alpha_i\alpha_j,\psi)
 =\gamma(2s,\sigma,\Sym^2,\psi),
\end{gather*}
this gives the lemma for the principal series. For the passage from the
open Bruhat cell to the whole principal series we use that no distribution supported on a boundary cell
transforms by the \nd{} character \cite[\S\S6--7]{MR1767896}.

Over $\C$ every irreducible tempered representation of $\GL_\Nd(\C)$ is a
unitary principal series. Over $\R$ every irreducible tempered representation of $\GL_\Nd(\R)$ is induced from unitary characters
and from twists of the discrete series of $\GL_2(\R)$; the discrete series
with parameter $\Ind_{W_\C}^{W_\R}((z/\abs{z})^l)$ is the generic quotient of
a principal series, the Jacquet integrals of which are nonzero on the
corresponding Whittaker line \cite[Theorems~7.1 and~7.2]{MR1767896}, and
the gamma factors of the characters of this principal series multiply to
those of the parameter (by the duplication and reflection formulas). By
induction in stages, $\sigma$ is a quotient of the induced principal series,
and the identity descends to $\sigma$.
\end{proof}

\begin{proposition}[The raw functional equation]\label{prop:ar-raw}
Suppose that $\tau$ is tempered, let $\pi'$ be an
irreducible generic tempered representation of $G$, let $t$ lie in a
$\psi_{N}^{-1}$-Whittaker space of $\pi'$ (\zcref{sub:uf-shimura}), let
$W_s$ be a holomorphic section of $I(\tau,s)$ and
$\Phi\in\Sch(W^-)$. Then, as meromorphic functions of $s$,
\[
 \ZshL\bigl(t,\Mint^{\mathcal F}(s)W_s,\Phi;-s\bigr)
 =\kappa^{\mathcal F}(s)\,
  \frac{\gamma(s+\frac12,\pi'\times\tau,\psi)}{\gamma(2s,\tau,\Sym^2,\psi)}\,
  \ZshL(t,W_s,\Phi;s),
\]
where $\kappa^{\mathcal F}(s)=\omega_{\tau}(-1)^\rk\,\omega_{\tau}(2)^{-1}\,
\abs{2}^{\Nd(1/2-s)}$. In particular
$\kappa^{\mathcal F}(\frac12)=\omega_{\tau}\bigl((-1)^\rk/2\bigr)$, and
$\Mint(s)=b_{\rk}\Mint^{\mathcal F}(s)$.
\end{proposition}

\begin{proof}
We compare $\ZshL$ with the Shimura type integrals of
\cite[\S3.3.2]{MR3267119} for $\Sp_{2\rk}\times\GL_\Nd$, in the case $l=\rk<\Nd$
of loc.\ cit., in which a representation of the linear group $\Sp_{2\rk}$ is
paired with sections on the double cover of $\Sp_{4\rk}$, and we read
loc.\ cit.\ with the corrections of \cite[\S2]{MR4031300}. Step~1 compares
the Weil representations and fixes the genuine inducing character, Step~2
the induced representations, Step~3 the integrals, Step~4 the intertwining
operators, and Step~5 gives the functional equation of loc.\ cit.\ and its
archimedean normalization.

\emph{Conventions of \cite{MR3267119}.} The matrix
$B_{2r}=\sm{0}{\antid{r}}{-\antid{r}}{0}$ of \cite[\S3.3.1]{MR3267119} is the Gram
matrix of $\sfsh\cdot\cdot$ in the basis of \zcref{sub:si-coordinates} for
$r=\Nd$, and that of $\sform\cdot\cdot$ in the basis
$e_1,\dots,e_\rk,e_{-\rk},\dots,e_{-1}$ for $r=\rk$. Thus the groups $\Sp_\Nd$
and $\Sp_\rk$ of loc.\ cit.\ are $\Sp(\Wsh)$ and $G$, acting on
coordinate columns, and the embedding $g\mapsto\diag(1_{\Nd-\rk},g,1_{\Nd-\rk})$
of loc.\ cit.\ is $\iota$. The character of $N$ in loc.\ cit.\ is
$\psi(\sum_{i<\rk}u_{i,i+1}-\frac12u_{\rk,\rk+1})$, which is $\psi_{N}$
(\zcref{def:ds-datum}), and the character of the upper unitriangular
subgroup of $\GL_\Nd$ that defines the Whittaker models of loc.\ cit.\ is
$\psi_{N_M}$. The double covers of loc.\ cit.\ are realized by the
normalized Rao cocycle, an element $g$ of the linear group being identified
with $(g,1)$. We identify them with $\Mp(\Wsh)$ and $\Mp(W)$ through Rao
coordinates with respect to $\Ambp$ and $L_\rk$, so that $(g,\epsilon)$ is
$[g,\epsilon]$ and the embedding of the covers is $\tilde\iota$
(\zcref{sub:ds-embed}). This identification enters only through the signs
$\zeta,\zeta_1,\zeta_2$ below, which cancel; the genuine characters are
compared through the Weil representation, which does not depend on this identification.

\emph{Step~1: the Weil representation.} For $r\in\{\rk,\Nd\}$ let
$\mathcal H_r$ be the Heisenberg group of \cite[\S3.3.1]{MR3267119}: the
pairs $(a,z)$ of a row $a=(x,y)\in \lf^{2r}$ and $z\in \lf$, with the product
$(a,z)(a',z')=(a+a',z+z'+\frac12aB_{2r}{}^ta')$. Let $\mathsf V_r$ be $W$ for
$r=\rk$ and $\Wsh$ for $r=\Nd$, with the bases above, and let
$\beta_r(a,z)=(w_a,z)$, where $w_a\in\mathsf V_r$ is the vector with
coordinate column ${}^t(aB_{2r})$. The pairing of $w_a$ and $w_{a'}$ is
$aB_{2r}{}^ta'$, since ${}^tB_{2r}=-B_{2r}$ and $B_{2r}^2=-1$; hence $\beta_r$
is an isomorphism of $\mathcal H_r$ onto $\Heis(\mathsf V_r)$. The group
$\Sp_r$ acts on $\mathcal H_r$ through its embedding in $\Sp_{r+1}$ of
loc.\ cit., by $(a,z)\mapsto(ag^{-1},z)$, and $\beta_r(ag^{-1},z)=g\cdot\beta_r(a,z)$
because $gB_{2r}{}^tg=B_{2r}$. In coordinates, $w_a$ has the coefficient
$-y_{r+1-i}$ at $e_i$ and the coefficient $x_i$ at $e_{-i}$. Identify the
space $\Sch(\lf^r)$ of loc.\ cit.\ with $\Sch(\Ambm)$, respectively
$\Sch(W^-)$, by $\varphi\mapsto\Phi$ with $\Phi(\sum_i\xi_ie_{-i})=\varphi(\xi)$,
that is, $\xi$ is the transposed paired coordinate column
(\zcref{sub:mp-coordinates}). By \eqref{eq:mp-schroedinger-coord},
$\sigma_{\psi}(\beta_r(x,0,z))$ is $\varphi\mapsto\psi(z)\varphi(\xi+x)$ and
$\sigma_{\psi}(\beta_r(0,y,0))$ is $\varphi\mapsto\psi(\xi \antid{r}{}^ty)\varphi(\xi)$,
which are the formulas of \cite[\S3.3.1]{MR3267119}. Hence the Weil
representation $\omega^{\mathrm K}_{\psi}$ of loc.\ cit., transported by
$\beta_r$, is a genuine representation of $\Mp(\mathsf V_r)$ that satisfies
\eqref{eq:mp-heis-weil}. As for \zcref{lem:si-grs}, two such
representations differ by a character of $\Mp(\mathsf V_r)$, since
$\sigma_{\psi}$ is irreducible. This character is trivial on $\mu_2$, since
both representations are genuine, and therefore factors through the perfect
group $\Sp(\mathsf V_r)$ (over $\C$ the cover splits, and $\Mp(\mathsf V_r)$
itself is not perfect); hence $\omega^{\mathrm K}_{\psi}=\omega_{\psi}$, and the same
holds for $\psi^{-1}$. In particular, by
\zcref[noname]{item:mp-kappa-action} of \zcref{lem:mp-kappa}, an element
$\tilde m$ over $m(a)$ acts in $\omega^{\mathrm K}_{\psi}$ by
$\kappa_{\psi}(\tilde m)$ times $\varphi\mapsto\abs{\det a}^{1/2}\varphi(\xi a)$.
Since $2$ is a square in $\lf$, \eqref{eq:mp-weil-index} gives
$\kappa_{\psi}([m(a),\epsilon])=\epsilon\,\gamma(\det a,\psi)^{-1}$, the inverse
of the Weil factor $\gamma_{\psi}(\det a)$ of loc.\ cit. This is the
correction of \cite[(2.2) and footnote~1]{MR4031300}: the factor
$\gamma_{\psi}(\det a)$ printed in \cite[\S3.3.1]{MR3267119} must be
$\gamma_{\psi}(\det a)^{-1}$.

\emph{Step~2: the genuine inducing character.} By
\cite[after (2.4)]{MR4031300}, the formulas of \cite{MR3267119} remain valid
as stated if $\gamma_\psi$ is read there as the inverse of the Weil factor.
With this reading, the genuine representation $\sigma\otimes\gamma_{\psi}$
of loc.\ cit.\ is $[m(a),\epsilon]\mapsto\epsilon\,\gamma(\det
a,\psi)^{-1}\sigma(a)=\kappa_{\psi}([m(a),\epsilon])\,\sigma(a)$, by
Step~1 for $r=\Nd$. Thus, for an irreducible generic representation
$\sigma$ of $\GL_{\Nd}(\lf)$, the space $V^{\mathrm K}(\sigma,s')$ of
loc.\ cit.\ induced from $\sigma\otimes\gamma_{\psi}$ consists of the smooth
genuine functions $f$ on $\cG\times\GL_\Nd(\lf)$ with
$f(u\tilde mx,a)=\delta_P(m(b))^{1/2}\abs{\det b}^{s'-1/2}\kappa_{\psi}(\tilde m)f(x,ab)$
for $u\in U$ and $\tilde m$ over $m(b)$, and with $a\mapsto f(x,a)$ in
$\Wmod{\sigma}{\psi_{N_M}}$. By \zcref{def:si-local-induced}, the map
$\mathsf D$ given by $(\mathsf DW)(x,a)=W^{[x]}(a)$ is a bijection of
$I(\sigma,s)$ onto $V^{\mathrm K}(\sigma,s+\frac12)$; the map $\mathsf D$ commutes with right translations, and $W(x)=(\mathsf DW)(x,1)$. The representation
${}^\wS\sigma$ is $a\mapsto\sigma(T\invt{a}T^{-1})$, with $\invt{a}$ as in
\eqref{eq:nt-invt}, so ${}^\wS\sigma$ is isomorphic to the representation $\sigma^*\colon a\mapsto\sigma(\invt{a})$ of
loc.\ cit.\ and has the same Whittaker model; hence $\mathsf D$ is also a
bijection of $I({}^\wS\sigma,-s)$ onto $V^{\mathrm K}(\sigma^*,\frac12-s)$,
the target of the operator $M^{\mathrm K}(\sigma\otimes\gamma_{\psi},s+\frac12)$ of
\cite[\S3.3.2]{MR3267119}. The genuine character is $\kappa_{\psi}$ on both
sides, so that the representations that enter the gamma factors are
$\sigma$ and its contragredient. Had $\gamma_{\psi}$ been read as the Weil
factor, the genuine character would be $\kappa_{\psi}^{-1}$, which is
$\kappa_{\psi}$ times $\hilb{\det a}{-1}_\lf$ on $\Mp(\Wsh)$ by
\eqref{eq:mp-weil-index}; this would replace $\sigma$ by
$\sigma\otimes(\hilb{\cdot}{-1}_\lf\circ\det)$, which differs from $\sigma$ over
$\R$ in general.

\emph{Step~3: the integrals.} Let $D_\circ=\diag(\epsilon_1,\dots,\epsilon_\rk,1_\rk)$
with $\epsilon_i=(-1)^{\rk-i+1}$, and $m_\circ=m(D_\circ)$; the element $m_\circ$ acts on $x_i$ and $x_i^\vee$ by $\epsilon_i$ and trivially on $W$. Comparing
\zcref{def:uf-wo} with the matrix $\gamma_{\rk,\Nd}$ of
\cite[\S3.3.2]{MR3267119}, which maps $e_i\mapsto x_i$, $e_{-i}\mapsto
x_i^\vee$, $x_i\mapsto-e_{-(\rk+1-i)}$ and $x_i^\vee\mapsto e_{\rk+1-i}$, we
get $\wo=\gamma_{\rk,\Nd}\,m_\circ$. The element $m_\circ$ is diagonal, commutes
with $\iota(G)$, satisfies $m_\circ^2=1$, and normalizes every root subgroup; $m_\circ$ acts on $Q_\Xfl$ by $-1$ on $e$ and $f$ and trivially on $W$, so that
$j_\Xfl(m_\circ um_\circ)=(-w,t)$ if $j_\Xfl(u)=(w,t)$
(\zcref{lem:ds-heis}), and conjugation by $m_\circ$ multiplies $u_{i,i+1}$ by
$\epsilon_i\epsilon_{i+1}=-1$. Let $\tilde m_\circ$ be the image of
$([\restr{m_\circ}{X\oplus X^\vee},1],[1,1])$ under the block map of
\zcref{prop:mp-block} for $\Wsh=(X\oplus X^\vee)\oplus W$; the element $\tilde m_\circ$ commutes with $\tilde\iota(\Mp(W))$, the image of $([1,1],\cdot)$
(\zcref{sub:ds-embed}). Then $\widetilde\wo=\zeta\,[\gamma_{\rk,\Nd},1]\,\tilde
m_\circ$ with $\zeta\in\mu_2$, and $\tilde m_\circ u\tilde m_\circ^{-1}=m_\circ
um_\circ$ for $u\in N_{\Xfl}$, both lifted canonically.

The group $\mathcal H_\rk$ is embedded in $N_{\Xfl}$ by \cite[\S3.3.1]{MR3267119},
in the row of $x_\rk$: $(x,y,z)$ has the entries $x_i$, $y_j$ and $2z$ in the
columns of $e_i$, $e_{-(\rk+1-j)}$ and $x_\rk^\vee$. By the formulas of
\zcref{lem:ds-heis} and the last paragraph, $j_\Xfl(m_\circ hm_\circ)=\beta_\rk(h)$
for $h\in\mathcal H_\rk$. Let $\mathcal R_{\rk,\Nd}$ be the group $R_{l,n}$ of
\cite[\S3.3.2]{MR3267119} for $l=\rk$ and $\Nd$ in place of $n$. Its elements
lie in $N_{\Xfl}$; off the diagonal, their rows of $x_1,\dots,x_{\rk-1}$ have
entries only in the columns of the $e_k$, of $x_\rk^\vee$ and of the $x_j^\vee$
with $j<\rk$, and their other rows have entries only in the columns of the
$x_j^\vee$ with $j<\rk$, as forced by the symplectic condition. Such an element
fixes $x_\rk$, $e_{\pm k}$ and $x_\rk^\vee$ modulo $X_{\rk-1}$, hence acts trivially
on $Q_\Xfl$, so that $j_\Xfl(r)=0$; and
$\psi_{N_\Xfl}(rh)=1$ for $r\in\mathcal R_{\rk,\Nd}$ and $h\in\mathcal H_\rk$.
Let $\alg Y=\alg N_\Xfl\cap\wo^{-1}\bar{\alg U}\wo$. By
\zcref{def:uf-wo}, the root subgroups of $\alg N_\Xfl$ that $\wo$ maps into
$\bar{\alg U}$ are those in the columns of the $e_k$ and of the $x_j^\vee$;
these are the root subgroups of $\mathcal R_{\rk,\Nd}$ and of the subgroup
$\mathcal H^\flat_\rk=\{(x,0,z)\}$ of $\mathcal H_\rk$, and the remaining ones,
among them those of the subgroup $\mathcal Y_\rk=\{(0,y,0)\}$, lie in
$\alg N_\wo$. By \cite[Proposition~14.4(2)(a)]{MR1102012}
the product map $\mathcal R_{\rk,\Nd}\times\mathcal H^\flat_\rk\to Y$ is an
isomorphism, and $\mathcal H^\flat_\rk$ is a set of representatives of
$\mathcal Y_\rk\backslash\mathcal H_\rk$. Conjugation by $m_\circ$ preserves
$N_{\wo}$, $Y$ and the Haar measures, since this conjugation multiplies every root coordinate by $\pm1$.

Let $\sigma$ be irreducible and generic, $W\in I(\sigma,s)$, and
$\tilde g\in\Mp(W)$ over $g$. Substituting $m_\circ um_\circ$ for $u$ in
\zcref{def:uf-local} and writing $u=rh$ with $r\in\mathcal R_{\rk,\Nd}$ and
$h\in\mathcal H^\flat_\rk$, we obtain from the last two paragraphs
\[
 \Aint(W,\Phi;g)=\zeta\int_{\mathcal R_{\rk,\Nd}}\int_{\mathcal H^\flat_\rk}
  \bigl(R(\tilde m_\circ)W\bigr)\bigl([\gamma_{\rk,\Nd},1]\,r\,h\,\tilde\iota(\tilde g)\bigr)\,
  \bigl(\omega^{\mathrm K}_{\psi^{-1}}(h\tilde g)\varphi_\Phi\bigr)(\xi_\rk)\,dh\,dr ,
\]
where $R$ is right translation, $\varphi_\Phi(\xi)=\Phi(\sum_i\xi_ie_{-i})$,
$\xi_\rk=(0,\dots,0,1)$ corresponds to $e_{-\rk}$, and $dr\,dh$ corresponds to the
quotient measure $du$; here we used
$\sigma_{\psi^{-1}}(\beta_\rk(h))\,\omega_{\psi^{-1}}(\tilde g)=\omega^{\mathrm
K}_{\psi^{-1}}(h\tilde g)$ (Step~1). We give $\mathcal R_{\rk,\Nd}$,
$\mathcal Y_\rk\backslash\mathcal H_\rk$ and $N\backslash G$ the measures
$dr$, $dh$ and $dg$ in the integral $\Psi^{\mathrm K}$ of
\cite[\S3.3.2]{MR3267119}; its gamma factor does not depend on these
choices, being the ratio of two values of the same trilinear form.
Integrating against $t$, and using $W(x)=(\mathsf DW)(x,1)$, we obtain
\begin{equation}\label{eq:ar-dictionary}
 \ZshL(t,W,\Phi;s)=\zeta\,\Psi^{\mathrm K}\bigl(t,\varphi_\Phi,\mathsf D(R(\tilde m_\circ)W)\bigr)
\end{equation}
for $\operatorname{Re}s$ large, and then as meromorphic functions. This
identity holds for every irreducible generic $\sigma$, every $W\in
I(\sigma,s)$ and every $s$, with the same sign $\zeta$: its proof involves
only $\widetilde\wo$, $\gamma_{\rk,\Nd}$, $\tilde m_\circ$ and Haar measures, and
no element of $\widetilde M$ over $m(a)$ with $\abs{\det a}\ne1$.

\emph{Step~4: the intertwining operators.} Let $\dlm$ and $\wlm$ be the diagonal
matrix and the Weyl element of \cite[\S3.3.2]{MR3267119} for the general
linear group of rank $\Nd$. Then $\wlm =w_U$ and $\dlm =-T$, so that
$m(\dlm )\wlm ^{-1}=m(T)w_U=\wS$ and $\dlm  \wlm =m(-1_\Nd)\wS$. The
operator of loc.\ cit.\ is
$(M^{\mathrm K}f)(x,a)=\int_{U}f(\wlm ^{-1}ux,\dlm  a^*)\,du$, where we take
$du=du$. For $f=\mathsf DW$, the transformation law of Step~2 at
$m(\dlm )$, where $\abs{\det \dlm }=1$, gives
\[
 (M^{\mathrm K}\mathsf DW)(x,1)=\kappa_{\psi}(\tilde d)^{-1}\int_{U}
 W\bigl(\tilde d\,[\wlm ^{-1},1]\,u\,x\bigr)\,du
 =\zeta_1\,\bigl(\Mint^{\mathcal F}(s)W\bigr)(x)
\]
for a fixed $\tilde d$ over $m(\dlm )$ and a constant $\zeta_1\in\mu_8$
independent of $s$, $\sigma$ and $W$, because $\tilde d\,[\wlm ^{-1},1]$ and
$\widetilde\wS{}^{\mathcal F}$ lie over $\wS$ and $W$ is genuine on
$\Mp(\Wsh)^{(8)}$. Since an element $f'$ of $V^{\mathrm K}(\sigma^*,\frac12-s)$
is determined by $x\mapsto f'(x,1)$, we get $M^{\mathrm K}\circ\mathsf
D=\zeta_1\,\mathsf D\circ\Mint^{\mathcal F}(s)$. The functional on both sides
of \cite[(3.7)]{MR3267119} is $f\mapsto\int_{U}f([\dlm  \wlm ,1]u,1)\,
\psi(-\frac12B_{\Nd,\Nd})\,du$, since $u_{\Nd,\Nd+1}=B_{\Nd,\Nd}$ for $u=u(B)$; on
$\mathsf D(I(\sigma,s))$ and on $\mathsf D(I({}^\wS\sigma,-s))$ this functional is $\zeta_2\lambda_s\circ\mathsf D^{-1}$ and $\zeta_2\lambda_{-s}\circ\mathsf D^{-1}$,
with the same $\zeta_2\in\mu_2$ given by $[\dlm  \wlm ,1]=\zeta_2x_0$
(\zcref{def:ar-jacquet}). Let $M^*=C^{\mathrm K}(s)M^{\mathrm K}$ be the
normalized operator of \cite[(3.7)]{MR3267119}. Then (3.7) of loc.\ cit.\
reads $\lambda_s(W)=C^{\mathrm K}(s)\,\zeta_1\,\lambda_{-s}(\Mint^{\mathcal F}(s)W)$
for all $W$. Since $\lambda_s$ is not identically zero, comparison with
\eqref{eq:ar-local-coeff} gives $C^{\mathrm K}(s)\zeta_1=C^{\mathcal F}(s)$, that
is,
\begin{equation}\label{eq:ar-Mstar}
 M^*(\sigma\otimes\gamma_{\psi},s+\tfrac12)\circ\mathsf D
 =C^{\mathcal F}(s)\,\mathsf D\circ\Mint^{\mathcal F}(s).
\end{equation}

\emph{Step~5: the functional equation of \cite{MR3267119}.} Let
$\pi$ be an irreducible generic tempered representation of $G$, with
standard parameter $\phi_\pi$ (\zcref{sub:ar-gamma}), and let
$\gamma^{\mathrm K}(s',\pi\times\sigma,\psi)$ be the proportionality factor of
\cite[\S4]{MR3267119}:
$\Psi^{\mathrm K}(t,\varphi,M^*f)=\gamma^{\mathrm K}(s')\,\Psi^{\mathrm K}(t,\varphi,f)$
for $t$ in the $\psi_{N}^{-1}$-Whittaker model of $\pi$ and all
$\varphi$ and $f\in V^{\mathrm K}(\sigma,s')$. The normalized factor of
loc.\ cit.\ (p.~408; its $n$ and $l$ are our $\Nd$ and $\rk$) is
$\Gamma=\omega_\pi(-1_W)^\Nd\omega_\sigma(-1)^\rk\gamma^{\mathrm K}$. By
\cite[(2.7) and Remark~2.1]{MR4031300}, the corrected factor
$\Gamma^{\mathrm c}=\Gamma\cdot\gamma(s',\sigma,\psi)$, where
$\gamma(s',\sigma,\psi)$ is the standard gamma factor of $\sigma$, satisfies the
multiplicativity \cite[Theorem~1(2)]{MR3267119} with the factor
$\Gamma^{\mathrm c}=\gamma(s',\sigma,\psi)$ for the trivial group $\Sp_0$; the
correction concerns the linear group only.

We claim that
$\Gamma^{\mathrm c}(s',\pi\times\sigma,\psi)=\gamma(s',\phi_\pi\otimes\phi_\sigma,\psi)$.
The archimedean property \cite[Theorem~1(8)]{MR3267119} is printed for $\Gamma$,
and its proof (\S7 of loc.\ cit., by the argument of \S5) uses only the
multiplicativity and the minimal case. We repeat this proof for $\Gamma^{\mathrm c}$.
The representation $\pi$ is the generic quotient of a principal series of
$G$ induced from characters $\chi_1,\dots,\chi_\rk$ of $\lf^\times$, as in
\cite[\S5]{MR3267119}, where this is used for $\SO_{2l+1}$. By the
multiplicativity,
\[
 \Gamma^{\mathrm c}(s',\pi\times\sigma,\psi)=\gamma(s',\sigma,\psi)
 \prod_{i=1}^\rk\gamma(s',\chi_i\times\sigma,\psi)\,\gamma(s',\chi_i^{-1}\times\sigma,\psi),
\]
with the $\GL_1\times\GL_\Nd$ factors of Jacquet, Piatetski-Shapiro and
Shalika. Over an archimedean field these are the Artin factors
$\gamma(s',\chi_i^{\pm1}\otimes\phi_\sigma,\psi)$, up to signs
$\omega(-1)$ that cancel in each pair \cite[Theorem~2.1(iii)]{MR2533003},
\cite[p.~410]{MR3267119}, and
$\gamma(s',\sigma,\psi)=\gamma(s',\phi_\sigma,\psi)$
\cite[Theorem~5.1]{MR546609}. Hence
$\Gamma^{\mathrm c}=\gamma(s',\phi_0\otimes\phi_\sigma,\psi)$ with
$\phi_0=1\oplus\bigoplus_i(\chi_i\oplus\chi_i^{-1})$. The gamma factors of
$\phi_0\otimes\phi_\sigma$ and of $\phi_\pi\otimes\phi_\sigma$ coincide, by
\cite[Theorem~3.1]{MR816396} for the Levi subgroups $\GL_1\times G$ of
$\Sp_{2\rk+2}$ and the multiplicativity of local coefficients; this is the
input of the proof of \cite[Theorem~1(8)]{MR3267119}. This proves the
claim. (With the original normalization the same argument gives
$\Gamma=\gamma(s',\phi_\pi\otimes\phi_\sigma,\psi)/\gamma(s',\phi_\sigma,\psi)$;
the factor $\gamma(s',\sigma,\psi)$ of the minimal case is the factor
of the trivial summand of the standard parameter.) Consequently,
since $\Nd$ is even,
\begin{equation}\label{eq:ar-kaplan}
 \Psi^{\mathrm K}\bigl(t,\varphi,M^*(\sigma\otimes\gamma_{\psi},s')f\bigr)
 =\omega_\sigma(-1)^\rk\,
  \frac{\gamma(s',\pi\times\sigma,\psi)}{\gamma(s',\phi_\sigma,\psi)}\,
  \Psi^{\mathrm K}(t,\varphi,f).
\end{equation}

\emph{Conclusion.} Apply \eqref{eq:ar-dictionary} to $(\tau,s,W_s)$ and to
$({}^\wS\tau,-s,\Mint^{\mathcal F}(s)W_s)$. Since $\Mint^{\mathcal F}(s)$
commutes with right translations (\zcref{sub:si-intertwining}), by
\eqref{eq:ar-Mstar} and \eqref{eq:ar-kaplan} with $\sigma=\tau$ and
$s'=s+\frac12$,
\begin{align*}
 \ZshL\bigl(t,\Mint^{\mathcal F}(s)W_s,\Phi;-s\bigr)
 &=\zeta\,\Psi^{\mathrm K}\bigl(t,\varphi_\Phi,
   \mathsf D(\Mint^{\mathcal F}(s)R(\tilde m_\circ)W_s)\bigr)\\
 &=\zeta\,C^{\mathcal F}(s)^{-1}\,\Psi^{\mathrm K}\bigl(t,\varphi_\Phi,
   M^*(\tau\otimes\gamma_{\psi},s+\tfrac12)\,\mathsf D(R(\tilde m_\circ)W_s)\bigr)\\
 &=C^{\mathcal F}(s)^{-1}\,\omega_{\tau}(-1)^\rk\,
   \frac{\gamma(s+\frac12,\pi'\times\tau,\psi)}{\gamma(s+\frac12,\phi_{\tau},\psi)}\,
   \ZshL(t,W_s,\Phi;s).
\end{align*}
The constant $\zeta$ and the measures are the same on the two sides because
\eqref{eq:ar-dictionary} is a single identity, valid for every inducing
representation and every value of the parameter, and the intertwined datum
is formed from the same translate $R(\tilde m_\circ)W_s$ as the source. Now
\zcref{lem:ar-coeff} gives the assertion. Finally
$\omega_{\tau}(-1)^\rk\omega_{\tau}(2)^{-1}=\omega_{\tau}((-1)^\rk/2)$
because $\omega_{\tau}^2=1$ (\zcref{sub:nt-good}), and
$\Mint(s)=b_{\rk}\Mint^{\mathcal F}(s)$ was shown above.
\end{proof}

\subsection{The residue of the Plancherel measure}\label{sub:ar-mass}

In this subsection $\tau$ is tempered, and we suppose that the standard
parameter of its descent $\pi$ is $\phi=\phi_{\tau}\oplus\chi$. The
group $G$ carries the
measure $\meas{\omega^{\st}_G}_{\psi}$ of \zcref{def:dp-forms}, which is the
split Chevalley measure with the self-dual coordinate measures
\cite[\S1]{MR3649356}. We consider the irreducible tempered representations
near $\pi$ in the following sense. Let $I_0$ be the representation of
$G$ unitarily induced from the finest discrete datum whose standard parameter is $\phi$; the representation $I_0$ contains $\pi$ as its constituent that is generic
for $\psi_{N}$. For $x$ in a neighborhood of $0$ in the real vector space
of unitary unramified twists of this datum let $I_x$ be the induced
representation and $\phi_x$ its standard parameter, and put
\begin{equation}\label{eq:ar-Q}
 Q_u(x)=\frac{\gamma(1-u,\phi_x\otimes\phi_{\tau},\psi)}
             {\gamma(1-2u,\Sym^2\phi_{\tau},\psi)}\qquad(u>0).
\end{equation}
Let $\mu_G$ be the Plancherel measure of $G$, restricted to the
association class of $I_0$ and written on a covering chart $\mathcal U$ of
$0$ in this space of twists, with the convention on stabilizers of
\eqref{eq:ar-chart}.

\begin{proposition}[The local Plancherel residue]\label{prop:ar-mass}
Let $\mathcal U$ be a sufficiently small covering chart about $x=0$. Let
$H_u$ be continuous functions on $\mathcal U$ with support in a fixed
compact subset of $\mathcal U$ that converge uniformly to $H_0$ as
$u\downarrow0$. Then
\[
 \lim_{u\downarrow0}\int_{\mathcal U}Q_u(x)\,H_u(x)\,d\mu_G(x)
 =\omega_{\pi}(-1_W)\,H_0(0).
\]
The proposition holds also when $\phi$ has repeated summands and when
$I_0$ is reducible.
\end{proposition}

\begin{proof}
Write $\mathbf 1$
for the trivial character of $W_\lf$ and put
$r=\lim_{u\to0}u\,\gamma(1-u,\mathbf 1,\psi)$. For
$\psi(t)=e^{2\pi it}$ over $\R$ and $\psi(z)=e^{2\pi i\Tr_{\C/\R}z}$ over
$\C$ one has $r=2$ and $r=2\pi$, by $\Gamma_\R(s)=\pi^{-s/2}\Gamma(s/2)$ and
$\Gamma_\C(s)=2(2\pi)^{-s}\Gamma(s)$; replacing $\psi$ by $\psi_{a}$
multiplies $r$ by $\abs{a}_\lf^{1/2}$. In the character coordinate
$\abs{\cdot}_\lf^{ix}$ the dual of $d^\times t=d_{\psi}t/\abs{t}_\lf$ has density
$dx/(2\pi r)$ on each component.

Take the finest discrete inducing datum for $I_0$. In each isotypic
component split off as many dual pairs as possible; each pair contributes a
real coordinate $x_j$, multiplying its two members by $\abs{\cdot}_\lf^{ix_j}$ and
$\abs{\cdot}_\lf^{-ix_j}$. Let $p$ be the number of these coordinates. There
remains one copy of each orthogonal irreducible constituent of odd
multiplicity in $\phi$; let $b$ be their number. Their sum is a discrete
orthogonal parameter of odd dimension and determinant one, so its
centralizer in $\SO_{2\rk+1}(\C)$ has order $2^{b-1}$. On this chart
Harish-Chandra's Plancherel formula gives, at regular $x$,
\begin{equation}\label{eq:ar-chart}
 d\mu_G=\frac{2^{1-b}}{|W_0|}\,
  \abs[\big]{\gamma(0,\wedge^2\phi_x-p\,\mathbf 1,\psi)}\,
  \prod_{j=1}^p\frac{dx_j}{2\pi r},
\end{equation}
where $W_0$ is the stabilizer of the base inducing datum and the integral
is over the full covering chart \cite{MR0439994},
\cite[\S3, Proposition~3.1]{MR999488}, \cite[\S\S2.7, 2.13]{MR4270666}: the
density is the formal degree of the inducing discrete series
\cite[Proposition~2.1]{MR2350057} times the reciprocal of the product of the
two opposite standard intertwining operators, which on the unitary axis is
the absolute value of the gamma factor of the adjoint action on the quotient
of the dual Lie algebras; the measures are those of the Chevalley
differential.

The factors singular at $(u,x)=(0,0)$ are the following. For every
occurrence of the trivial character,
$\gamma(1-z,\mathbf 1,\psi)=\frac rz(1+O(z))$ and
$\abs{\gamma(0,\abs{\cdot}_\lf^{iy},\psi)}=\frac{\abs{y}}r(1+O(\abs{y}))$; a constituent
$\rho\otimes\rho^\vee$ contains exactly one trivial character, and the
other gamma factors are smooth and nonzero on a small chart. Put $x=uy$ and
$\Delta(y)=\prod_{i<j}(y_i-y_j)$.

If $\rho\ne\rho^\vee$, with multiplicity $m$ on each member of its duality
orbit, the numerator of \eqref{eq:ar-Q} contributes
$\prod_i(r^2/(u^2+x_i^2))^m$, the inverse of the denominator contributes
$(2u/r)^{m^2}$, and the roots $x_i-x_j$ of the centralizer $\GL_m$ give the
squared Vandermonde. Including the $m!$ in $W_0$, the density is
$\frac{2^{m^2}}{(2\pi)^mm!}\,\Delta(y)^2\prod_i(1+y_i^2)^{-m}\,dy$. With $y_i=\tan(\theta_i/2)$ the density becomes $\prod_{i<j}\abs{e^{i\theta_i}-e^{i\theta_j}}^2
\prod_id\theta_i/((2\pi)^mm!)$, which has mass one by the Weyl integration
formula on $\mathrm U(m)$.

If $\rho$ is orthogonal, write its multiplicity in $\phi$ as $a=2m+e$ with
$e\in\{0,1\}$, let $d=1$ if $\rho=\chi$ and $d=0$ otherwise, and put
$h=a-d$, the multiplicity in $\phi_{\tau}$. The density is
\begin{equation}\label{eq:ar-orth-cluster}
 \frac{2^{h(h+1)/2}}{(2\pi)^m2^mm!}\,
 \frac{\prod_iy_i^{2e}\,\Delta(y^2)^2}{\prod_i(1+y_i^2)^h}\,dy ,
\end{equation}
the powers of $u$ and of $r$ canceling. With the same substitution and
the compact Weyl integration formula its mass is $1$, $2$, $1$, $\frac12$
for $(e,d)=(0,0),(1,0),(1,1),(0,1)$ (compact root systems $B_m$, $C_m$,
$B_m$, $D_m$). If $\rho$ is symplectic, its multiplicity is $2m$, and the
density is \eqref{eq:ar-orth-cluster} with $e=d=1$ and $h=2m$; its mass is
one. The constituent $\chi$ occurs in $\phi$; the product of the masses
is $2^{b-1}$ if its multiplicity is odd and $2^b/2$ if the multiplicity is even, and in both cases the product cancels the factor $2^{1-b}$ of \eqref{eq:ar-chart}. The
densities are nonnegative and integrable, and on a small chart the
quotients by the displayed singular factors are bounded and continuous;
dominated convergence evaluates them and $H_u$ at the base point.

It remains to compute the nonsingular scalar. For a representation $V$ of
$W_\lf$ let $V^\circ$ be the complement of its trivial isotypic component.
Since $\phi\otimes\phi_{\tau}-\Sym^2\phi_{\tau}=\wedge^2\phi$, the
remaining value is
\[
 \gamma\bigl(1,(\wedge^2\phi)^\circ,\psi\bigr)\,
 \abs[\big]{\gamma\bigl(0,(\wedge^2\phi)^\circ,\psi\bigr)}
 =\varepsilon(\tfrac12,\Ad\phi,\psi),
\]
the archimedean $L$-quotient being positive for a self-dual tempered
parameter once the trivial factors are removed. By
\cite[Theorem~A]{MR4612418}, $\varepsilon(\frac12,\Ad\phi,\psi)$ is the
root number of the composition of $\Ad$ with the principal parameter, which
is $1$ because that parameter is trivial over an archimedean field (loc.\
cit., \S1), times the value at $(2\rho^\vee)(-1)=-1_W$ of the character of
the center attached to $\phi$ by Langlands, and the latter is the central
character of the members of the L-packet \cite[Lemma~6.17]{MR3506381};
hence this value is $\omega_{\pi}(-1_W)$.
\end{proof}

\subsection{A uniform estimate}\label{sub:ar-estimate}

Let $K_G$ be the maximal compact subgroup of $G$ consisting of the
elements that are unitary for the hermitian form on $W$ for which the
basis $(e_1,\dots,e_\rk,e_{-\rk},\dots,e_{-1})$ is orthonormal;
$K_G$-finiteness in \zcref{sec:dp,sub:nt-good} refers to this group.
Let $B_G=T_GN$ be the Borel subgroup of $G$, with $T_G$ the diagonal
torus, let $\delta_B$ be its modulus, and let $A_G$ be the group of
elements $m'(a)=\sm{a}{0}{0}{\invt{a}}$ of the Siegel Levi subgroup
(as in \zcref{sec:od}) with $a=\diag(a_1,\dots,a_\rk)$ and $a_i\in\R_{>0}$. Then $G=NA_GK_G$, and the quotient measure on
$N\backslash G$ is a constant multiple of
$\delta_B(m'(a))^{-1}\,da\,dk$ in these coordinates, with Haar measures $da$
and $dk$. For $m'(a)\in A_G$ put $a_{\rk+1}=1$ and
\[
 \xi_i(a)=\log\abs{a_i/a_{i+1}}\quad(1\le i\le \rk),\qquad
 \xi(a)=(\xi_1(a),\dots,\xi_\rk(a))\in\R^\rk .
\]
The map $m'(a)\mapsto\xi(a)$ is an isomorphism of $A_G$ onto $\R^\rk$, which
carries $da$ to a multiple of Lebesgue measure, and
$\abs{\det a}=\prod_i\abs{a_i/a_{i+1}}^i=\exp\bigl(\sum_ii\,\xi_i(a)\bigr)$. We
write $\|\cdot\|$ for the euclidean norm on $\R^\rk$.

\begin{lemma}[A uniform estimate]\label{lem:ar-bound}
Let $\sigma$ be an irreducible generic tempered representation of
$\GL_\Nd(\lf)$, let $D\subset\C$ be compact, let $\Phi\in\Sch(W^-)$ be
$K_G$-finite, and let $m\ge0$.
\begin{enumerate}[label=\textup{(\alph*)},ref=\alph*]
\item\label{item:ar-b-std} For every right $\widetilde K^\sharp$-finite
 \stsec{} section $W_s$ of $I(\sigma,s)$ there are $C$ and $d$ such that
 \begin{equation}\label{eq:ar-bound}
  \abs[\big]{\Aint(W_s,\Phi;m'(a)k)}\le C\,\delta_B(m'(a))^{1/2}
  \bigl(1+\|\xi(a)\|\bigr)^d\,\abs{\det a}^{\operatorname{Re}s+1/2}
  \prod_{i=1}^\rk\bigl(1+\abs{a_i/a_{i+1}}\bigr)^{-m}
 \end{equation}
 for all $m'(a)\in A_G$, $k\in K_G$ and $s\in D$.
\item\label{item:ar-b-hol} The same holds for every family $s\mapsto W_s$,
 defined on a neighborhood of $D$, of right $\widetilde K^\sharp$-finite
 elements $W_s\in I(\sigma,s)$ with $\widetilde K^\sharp$-types in a fixed
 finite set, such that $s\mapsto W_s(x)$ is holomorphic for every $x$.
\end{enumerate}
\end{lemma}

\begin{proof}
\zcref[noname]{item:ar-b-std} This is \cite[Lemma~4.11]{MR3619910}, in which
the factor $\abs{\det t}^{-\alpha}$, $\alpha>0$, is replaced by
$(1+\|\xi(a)\|)^d$, transposed to the present setting. As in
\zcref{lem:uf-local}, the integral
$\Aint(W_s,\Phi;g)$ is the integral \cite[(4.3)]{MR3619910} with the
roles of the linear and the metaplectic group exchanged; the genuine
factors, and the factors by which elements of the Levi subgroups act in
the Weil representation, have absolute value one or are the same powers
of $\abs{\det}$ in both settings, so that the estimates of
\cite{MR3619910}, which concern absolute values, apply. We indicate the
two points at which the argument changes.

First, the Whittaker estimate. In the proof of \cite[Lemma~4.11]{MR3619910}
the estimate \cite[(4.10)]{MR3619910} of \cite[Lemma~4.8]{MR3619910} is
used only as in the proof of \cite[Lemma~4.6]{MR3619910}: after $W$ is
replaced by a section that vanishes with all derivatives off the open
cell, and after the change of variables by $m'(a)$, the integral is
$\abs{\det a}^{1/2-\rk}$ times an integral over the open cell, with rapidly
decreasing dependence on the open-cell coordinates, of Whittaker functions
of $\sigma$ at $\diag(a,1_\rk)$ times values of $\Phi$; the factor
$\delta_P^{1/2}\abs{\det}^s$ of the induced representation and the
half-modulus of the Whittaker function then give
$\delta_B(m'(a))^{1/2}\abs{\det a}^{\operatorname{Re}s+1/2}$. For tempered
$\sigma$, \cite[(4.10)]{MR3619910} holds with $\abs{\det t}^{-\alpha}$ replaced by
a power of $1+\|\log\abs{t}\|$. Indeed, by \cite[Lemma~2.8.1]{MR4270666} the map
from $\sigma$ to its Whittaker model is continuous into the space
$\mathcal C^w(N_M\backslash\GL_\Nd(\lf),\psi_{N_M})$ of \cite[\S2.4]{MR4270666},
the inductive limit of the Fr\'echet spaces of smooth functions with
$\abs{R(X)W(tk)}\ll\delta_{B_M}(t)^{1/2}\sigma(t)^d$ for all $X$ in the
enveloping algebra; hence the Whittaker functions of a compact set of
vectors satisfy such a bound with a common $d$, and the argument of the
proof of \cite[Lemma~4.8]{MR3619910} adds the factors
$(1+\abs{t_i/t_{i+1}})^{-m}$. With this bound the proof of
\cite[Lemma~4.6]{MR3619910} gives \eqref{eq:ar-bound}.

Second, the covering. The proof of \cite[Lemma~4.11]{MR3619910} uses the
surjectivity of \cite[Lemma~4.10]{MR3619910}, onto the twisted Jacquet module
for the character $\psi_{V_1}$ of the inverse image $V_1$ of the center of
the Heisenberg quotient, of the sections that vanish with all derivatives
off the open orbit, and the Mellin transform along the positive scalars of
the Levi subgroup. Here the sections are genuine functions on $\cG$. If
$\lf=\C$ the cover splits. If $\lf=\R$, apply the argument of
\cite[Lemma~4.10]{MR3619910} to the Schwartz space of the double cover of
the quotient of $\cG$ by the canonical lift of $U$, a finite cover of
the quotient of the linear group and hence a Nash manifold, the metaplectic
group being a Nash group \cite[Propositions~2.4 and~3.3]{MR3341164}, and
take the genuine part. The condition used
there, that $\psi_{V_1}$ is nontrivial on the stabilizer $V_1\cap x^{-1}Ux$
of each point outside the open orbit, is unchanged: a unipotent group has
no nontrivial homomorphism to $\mu_2$ (\zcref{sub:uf-local}), so that
conjugation by an element of $\cG$ maps canonical lifts of unipotent
elements to canonical lifts, and the stabilizers in $V_1$ of the points
of the cover are those of the points below them. The preimage of the
group of positive scalars of the Levi subgroup contains a canonical copy of
this group, namely the identity component of the preimage, so that the Mellin transform of loc.\ cit.\ applies
without change.

\zcref[noname]{item:ar-b-hol} The right $\widetilde K^\sharp$-finite
elements of $I(\sigma,s)$ with types in the given finite set form a
finite-dimensional space, and restriction to $\widetilde K^\sharp$
identifies this space with a space $E$ independent of $s$. Let
$W^{(1)}_s,\dots,W^{(r)}_s$ be the \stsec{} sections whose restrictions form
a basis of $E$, and choose $k_1,\dots,k_r\in\widetilde K^\sharp$ with
$\det(W^{(i)}(k_j))\ne0$. Then $W_s=\sum_ic_i(s)W^{(i)}_s$, where the
$c_i(s)$ are obtained from the values $W_s(k_j)$ by a fixed matrix, hence
are holomorphic, and bounded on $D$. Since $\Aint$ is linear in $W$,
\zcref{item:ar-b-std} applied to the $W^{(i)}_s$ gives the assertion.
\end{proof}

\subsection{The wave packet}\label{sub:ar-packet}

In the rest of this section $\tau$ is tempered and the standard
parameter of its descent $\pi$ is $\phi=\phi_{\tau}\oplus\chi$, as in
\zcref{sub:ar-mass}; in particular $\pi$ is tempered. The pairing $\Bt$
and the constant $c(\tau)$ are those of \zcref{sub:nt-good}. We use the notation of
\zcref{sub:ar-mass}:
the induced representation $I_0$, which contains $\pi$ as its
$\psi_{N}$-generic constituent, the chart $\mathcal U$, the representations
$I_x$ and their standard parameters $\phi_x$, and $Q_u(x)$. We also use the
spaces $\mathcal C(G)$, $\mathcal C^w(G)$ and the regularized integral
$\mathcal P_G$ of \zcref{lem:th-reg} (formed with $\psi_{N}$).

Let $\Tempind(G)$ be the set of isomorphism classes of representations
of $G$ unitarily induced from irreducible square-integrable
representations of Levi subgroups, with the topology and the notion of
smooth function of \cite[\S2.6]{MR4270666}, and let $\mu_G$ be the Plancherel measure on $\Tempind(G)$ \cite[(2.13.1)]{MR4270666}, formed with
$\meas{\omega_G^{\st}}_{\psi}$. Every element of $\Tempind(G)$ is a finite
direct sum of irreducible tempered representations, and has at most one $\psi_{N}$-generic constituent \cite[\S\S2.6, 2.8]{MR4270666}. By
Harish-Chandra's Plancherel formula, which holds for the elements of
$\mathcal C(G)$ \cite[Theorem~30]{MR4717316},
\begin{equation}\label{eq:ar-inversion}
 f(g)=\int_{\Tempind(G)}\tr\bigl(\pi'(g^{-1})\pi'(f)\bigr)\,d\mu_G(\pi')
 \qquad\bigl(f\in\mathcal C(G),\ g\in G\bigr),
\end{equation}
as one sees by applying the formula at $1$ to $y\mapsto f(gy)$; the
measure of \cite{MR4717316} is $\mu_G$, by the uniqueness of the
Plancherel measure \cite[\S2.13]{MR4270666}. On the image of $\mathcal U$
in $\Tempind(G)$ the measure $\mu_G$ is the measure of
\zcref{prop:ar-mass}: by \cite[(2.7.3)]{MR4270666}, the integral of a
function supported in this image is the integral over $\mathcal U$ with the
factor $|W_0|^{-1}$ of \eqref{eq:ar-chart}.

\begin{lemma}[The wave packet]\label{lem:ar-packet}
Let $h\in C_c^\infty(G)$ be bi-$K_G$-finite, and let $\beta$ be a smooth
function on $\Tempind(G)$ with compact support in the image of
$\mathcal U$ and $\beta(I_0)=1$.
\begin{enumerate}[label=\textup{(\alph*)},ref=\alph*]
\item\label{item:ar-p-f} There is a unique $f\in\mathcal C(G)$ with
 $\pi'(f)=\beta(\pi')\pi'(h)$ for every $\pi'\in\Tempind(G)$. The function $f$ is bi-$K_G$-finite, and
 $f(g)=\int\beta(\pi')\tr(\pi'(g^{-1})\pi'(h))\,d\mu_G(\pi')$.
\item\label{item:ar-p-t} For $\pi'\in\Tempind(G)$ and $g\in G$ put
 \[
  t_{\pi'}(g)=\mathcal P_G\bigl(z\mapsto\tr(\pi'(g^{-1}z)\pi'(h))\bigr).
 \]
 Let $\rho$ be the $\psi_{N}$-generic constituent of $\pi'$. Write
 $\rho(h)e=\sum_j\langle e,e_j^\vee\rangle e_j$, a finite sum with
 $K_G$-finite $e_j\in\rho$ and $e_j^\vee\in\rho^\vee$, for an invariant
 pairing $\langle\cdot,\cdot\rangle$. Then
 \[
  t_{\pi'}(g)=\sum_jI_\rho\bigl(e_j,\rho^\vee(g)e_j^\vee\bigr),
 \]
 where $I_\rho$ is the local Whittaker form formed with
 $\langle\cdot,\cdot\rangle$ (\zcref{def:wc-local-form}); in particular $t_{\pi'}$ lies in a
 $\psi_{N}^{-1}$-Whittaker space of $\rho^\vee$. If $\pi'$ has no
 $\psi_{N}$-generic constituent, then $t_{\pi'}=0$.
\item\label{item:ar-p-cont} For every $g$ the function $\pi'\mapsto
 t_{\pi'}(g)$ is continuous, and there are $C$ and $e$ such that
 $\abs{t_{\pi'}(m'(a)k)}\le C\,\delta_B(m'(a))^{1/2}(1+\|\xi(a)\|)^e$ for
 $\pi'$ in the support of $\beta$, $m'(a)\in A_G$ and $k\in K_G$.
\item\label{item:ar-p-P} For every $g$ the integral
 $P(g)=\int_{N}f(zg)\psi_{N}(z)\,dz$ converges absolutely, and
 $P(g)=\int\beta(\pi')t_{\pi'}(g)\,d\mu_G(\pi')$. For every $D\ge0$ there is
 $C_D$ such that
 $\int_{N}\abs{f(z\,m'(a)k)}\,dz\le C_D\,\delta_B(m'(a))^{1/2}(1+\|\xi(a)\|)^{-D}$.
\end{enumerate}
\end{lemma}

\begin{proof}
\zcref[noname]{item:ar-p-f} By Harish-Chandra's theorem on the Schwartz
space, in the form \cite[Theorem]{MR0460539}, the Fourier transform is a
topological isomorphism of $\mathcal C(G)$ onto the space of families of
operators on the induced representations, in the compact picture, that
are equivariant under the normalized intertwining operators and have
finite Schwartz seminorms. The family $\pi'\mapsto\beta(\pi')\pi'(h)$ is such a family: this family is equivariant because $\beta$ depends only on the isomorphism class, is smooth with compact support because $\beta$ is, and involves finitely many $K_G$-types. Let $f$ be its preimage. If
$e_F$ is the idempotent of a finite set $F$ of $K_G$-types containing those
of $h$, then $e_F*f*e_F$ has the same transform as $f$, hence equals $f$.
The formula for $f$ is \eqref{eq:ar-inversion}.

\zcref[noname]{item:ar-p-t} The representation $\pi'$ is the orthogonal sum
of its irreducible constituents $\rho'$, and
$\tr(\pi'(g^{-1}z)\pi'(h))=\sum_{\rho'}\tr(\rho'(g^{-1}z)\rho'(h))$. Writing
$\rho'(h)$ as above, $\tr(\rho'(g^{-1}z)\rho'(h))=\sum_j\langle\rho'(z)e_j,
\rho'^\vee(g)e_j^\vee\rangle$ is a finite sum of coefficients of $\rho'$, and
\zcref{lem:th-reg} gives $\mathcal P_G$ of this sum as $\sum_jI_{\rho'}(e_j,\rho'^\vee(g)e_j^\vee)$. The form
$I_{\rho'}$ vanishes unless $\rho'$ is $\psi_{N}$-generic,
by \eqref{eq:wc-local-equiv}, which proves the formula. By
\eqref{eq:wc-local-equiv} and the uniqueness of Whittaker functionals,
$I_\rho(e,e')=\lambda(e)\lambda'(e')$ with a $\psi_{N}$-Whittaker
functional $\lambda$ on $\rho$ and a $\psi_{N}^{-1}$-Whittaker functional
$\lambda'$ on $\rho^\vee$, so that $t_{\pi'}(g)=\sum_j\lambda(e_j)\,
\lambda'(\rho^\vee(g)e_j^\vee)$.

\zcref[noname]{item:ar-p-cont} In the notation of \cite[\S\S2.13,
2.14]{MR4270666}, with the character $\xi=\psi_{N}$ there, we have
$t_{\pi'}(g)=W_{h^\vee,\pi'}(g,1)$, where $h^\vee(y)=h(y^{-1})$: indeed
$(h^\vee)_{\pi'}(z)=\tr(\pi'(z)\pi'(h))$, and the regularized integral of
loc.\ cit.\ is $\mathcal P_G$ (\zcref[noname]{item:th-reg-ext} of
\zcref{lem:th-reg}). By \cite[Proposition~2.14.2]{MR4270666} the map
$\pi'\mapsto W_{h^\vee,\pi'}$ is continuous into the space
$\mathcal C^w(N\times N\backslash G\times G,\xi^{-1}\boxtimes\xi)$ of
\cite[\S2.4]{MR4270666}. This gives the continuity, and, the support of
$\beta$ being compact, a bound $\abs{W_{h^\vee,\pi'}(g_1,g_2)}\ll
\Xi^{N\backslash G}(g_1)\Xi^{N\backslash G}(g_2)\sigma(g_1)^e\sigma(g_2)^e$
uniform for $\pi'$ in the support of $\beta$, where
$\Xi^{N\backslash G}(m'(a)k)=\delta_B(m'(a))^{1/2}$ \cite[\S2.4]{MR4270666}
and $\sigma(m'(a)k)\ll1+\|\xi(a)\|$. Taking $g_2=1$ gives the bound.

\zcref[noname]{item:ar-p-P} By the proof of \cite[Lemma~32]{MR4717316}, which
uses that of \cite[Proposition~14]{MR4717316}, for $f\in\mathcal C(G)$ and
every $D$ one has $\int_{N}\abs{f(z\,ak)}\,dz\ll_D a^{\rho}(1+\|\log a\|)^{-D}$ for
$a$ in the positive split torus, which is $A_G$; here $a^\rho=\delta_B(a)^{1/2}$
and $1+\|\log a\|\asymp1+\|\xi(a)\|$.
This gives the convergence and the bound. Next,
$P(g)=\int_{N}f(z^{-1}g)\psi_{N}(z)^{-1}dz=\mathcal P_G(F_g)$ with
$F_g(z)=f(z^{-1}g)$, which lies in $\mathcal C(G)$, by
\zcref[noname]{item:th-reg-ext} of \zcref{lem:th-reg}. By
\zcref{item:ar-p-f}, $F_g=\int\beta(\pi')F_{\pi',g}\,d\mu_G(\pi')$ with
$F_{\pi',g}(z)=\tr(\pi'(g^{-1}z)\pi'(h))$. Here $F_{\pi',g}=(h_g^\vee)_{\pi'}$ in
the notation of \cite[\S2.13]{MR4270666}, with $h_g(y)=h(yg)$, so that
$\pi'\mapsto F_{\pi',g}$ is continuous into $\mathcal C^w(G)$
\cite[Proposition~2.13.1]{MR4270666}; hence the identity holds as an integral
of a continuous compactly supported function with values in
$\mathcal C^w(G)$, the evaluations being continuous. Applying the
continuous linear form $\mathcal P_G$ gives
$P(g)=\int\beta(\pi')\mathcal P_G(F_{\pi',g})\,d\mu_G(\pi')$, which is the
assertion.
\end{proof}

\begin{proposition}[The spectral mass and the descent pairing]\label{prop:ar-packet}
Put $\kappa(s)=b_{\rk}\,\kappa^{\mathcal F}(s)$, with $\kappa^{\mathcal
F}$ as in \zcref{prop:ar-raw}. Then
\[
 c(\tau)\,\kappa(\tfrac12)\,\omega_{\pi}(-1_W)=1 .
\]
\end{proposition}

\begin{proof}
Fix data $\mathcal X=(W,\Phi)$, with $W=W_{1/2}$ for a right
$\widetilde K^\sharp$-finite \stsec{} section $W_s$ of $I(\tau,s)$ and
$K_G$-finite $\Phi$, and put $q=\Dmap(\mathcal X)\in\Wmod{\pi}{\psi_{N}}$
(\zcref{sub:nt-good}). Fix $h$, $\beta$, $f$ and $P$ as in
\zcref{lem:ar-packet}, with $\mathcal U$ so small that
\zcref{prop:ar-mass} applies. By \zcref{item:nt-g-holo} of
\zcref{def:nt-good}, and since $s\mapsto\Mint(s)W_s$ is meromorphic
(\zcref{sub:si-intertwining}), there is
$u_0\in(0,\frac12)$ such that $s\mapsto\Mint(s)W_s$ is holomorphic on a
neighborhood of $[\frac12-u_0,\frac12]$, and we take $u_0$ so small that
$Q_u(x)$ is finite for $0<u<u_0$ and $x\in\mathcal U$. Throughout,
$s=\frac12-u$ with $0\le u<u_0$, and $m=\rk+1$ in \eqref{eq:ar-bound}.

\emph{Step 1: the integrated functional equation.} We show that for
$0<u<u_0$
\begin{equation}\label{eq:ar-packet-fe}
 \int_{N\backslash G}\Aint\bigl(\Mint(s)W_s,\Phi;g\bigr)\,P(g)\,dg
 =\kappa(s)\int Q_u\,H_u\,d\mu_G,
\end{equation}
where $H_u(\pi')=\beta(\pi')\,\ZshL(t_{\pi'},W_s,\Phi;s)$, and $Q_u(\pi')=Q_u(x)$
for $\pi'=I_x$. Let $\pi'=I_x$ be in the support of
$\beta$, and let $\rho$ be its $\psi_{N}$-generic constituent. Then
$\rho$ has standard parameter $\phi_x$, and so has $\rho^\vee$: the
L-packets of $G$ are stable under passage to the contragredient, because
the Chevalley involution of the dual group (of $\SO_{2\rk+1}(\C)$, respectively
of its square if $\lf=\C$) is inner \cite[Theorem~1.3 and
Remark~2.5(4)]{MR3506381}. Thus $\rho^\vee$ is an irreducible generic
tempered representation with standard parameter $\phi_x$, and $t_{\pi'}$ lies in a $\psi_{N}^{-1}$-Whittaker space of
$\rho^\vee$ (\zcref[noname]{item:ar-p-t} of \zcref{lem:ar-packet}). Since
$\Mint(s)=b_{\rk}\Mint^{\mathcal F}(s)$, \zcref{prop:ar-raw} gives
\[
 \ZshL\bigl(t_{\pi'},\Mint(s)W_s,\Phi;-s\bigr)
 =\kappa(s)\,Q_u(x)\,\ZshL\bigl(t_{\pi'},W_s,\Phi;s\bigr).
\]
Both sides are absolutely convergent integrals. Indeed, by
\zcref{lem:ar-bound}, applied to $\sigma={}^\wS\tau$ and the family
$s'\mapsto\Mint(-s')W_{-s'}$ on a neighborhood of
$[-\frac12,-\frac12+u_0]$ on the left and to $\sigma=\tau$ on the right,
and by \zcref[noname]{item:ar-p-cont} of \zcref{lem:ar-packet}, the
integrands are bounded at $m'(a)k$, after multiplication by
$\delta_B(m'(a))^{-1}$, by a multiple of
\[
 \bigl(1+\|\xi(a)\|\bigr)^{d+e}\prod_{i=1}^\rk
 e^{\theta i\xi_i(a)}\bigl(1+e^{\xi_i(a)}\bigr)^{-\rk-1},
\]
with $\theta=u$ on the left and $\theta=1-u$ on the right, uniformly for
$\pi'$ in the support of $\beta$. This is integrable over $\R^\rk$ for
$0<\theta\le1$. More generally, by \zcref[noname]{item:ar-b-std} of
\zcref{lem:ar-bound} and \zcref[noname]{item:ar-p-cont} of
\zcref{lem:ar-packet}, for a \stsec{} section $W'_{s'}$ of $I(\tau,s')$
or $I({}^\wS\tau,s')$ the integral defining
$\ZshL(t_{\pi'},W'_{s'},\Phi;s')$ converges absolutely, locally uniformly, for
$\operatorname{Re}s'>-\frac12$ (take $m$ large in \eqref{eq:ar-bound}); hence in \zcref[noname]{item:uf-s-conv} of
\zcref{lem:uf-shimura} one may take $s_0=-\frac12$, and, by the
decomposition in the proof of \zcref[noname]{item:ar-b-hol} of
\zcref{lem:ar-bound}, the two integrals above are the values of the
meromorphic functions of \zcref{prop:ar-raw}. Integrating against $\beta\,d\mu_G$,
interchanging the integrals by the same bound, and using
\zcref[noname]{item:ar-p-P} of \zcref{lem:ar-packet} gives
\eqref{eq:ar-packet-fe}.

\emph{Step 2: the left-hand side at $u=0$.} For every $g$, as $u\downarrow0$
the value $\Aint(\Mint(s)W_s,\Phi;g)$ tends to
$\Aint(\Mint(\frac12)W,\Phi;g)$, which is $q(g)$, by the decomposition in the proof of
\zcref[noname]{item:ar-b-hol} of \zcref{lem:ar-bound} and
\zcref{def:uf-descent}. By \zcref{lem:ar-bound} and
\zcref[noname]{item:ar-p-P} of \zcref{lem:ar-packet}, the integrand on the
left of \eqref{eq:ar-packet-fe}, multiplied by $\delta_B(m'(a))^{-1}$, is
bounded by a multiple of
\[
 \bigl(1+\|\xi(a)\|\bigr)^{d-D}\prod_{i=1}^\rk e^{ui\xi_i(a)}
 \bigl(1+e^{\xi_i(a)}\bigr)^{-\rk-1}
 \le\bigl(1+\|\xi(a)\|\bigr)^{d-D},
\]
since $e^{ui\xi_i}\le(1+e^{\xi_i})^{\rk}$ for $0\le u\le1$; this is integrable
for $D>d+\rk$. By dominated convergence the left-hand side tends to
\[
 \int_{N\backslash G}q(g)P(g)\,dg
 =\int_{N\backslash G}\int_{N}q(zg)f(zg)\,dz\,dg=\int_{G}f(g)q(g)\,dg ,
\]
because $q(zg)=\psi_{N}(z)q(g)$; the integrals converge absolutely by
\zcref[noname]{item:ar-p-P} of \zcref{lem:ar-packet} and the bound
$\abs{q(m'(a)k)}\ll\delta_B(m'(a))^{1/2}(1+\|\xi(a)\|)^{d'}$, which holds because
$q$ is a Whittaker function of the constituent $\pi$ of $I_0$
\cite[Lemma~2.8.1]{MR4270666}. Write $q(g)=\lambda_\pi(\pi(g)e)$
(\zcref{sub:dp-model}). Let $F$ be a finite set of $K_G$-types containing
those of $f$ and of $h$ on both sides, let $V_F$ be the corresponding
finite-dimensional subspace of $\pi$ and $p_F$ the orthogonal projection onto $V_F$. Since $f=e_F*f*e_F$, the last integral is $\int f(g)\lambda_\pi(p_F
\pi(g)p_Fe)\,dg$, and $\lambda_\pi\circ p_F$ is continuous on the Hilbert space of $\pi$. Hence the integral equals $\lambda_\pi(p_F\pi(f)p_Fe)$. Since $\pi$
is a constituent of $I_0$ and $\beta(I_0)=1$, $\pi(f)=\pi(h)$, and the limit
of the left-hand side is $\lambda_\pi(\pi(h)e)=(\pi(h)q)(1)$, where
$\pi(h)$ acts on $\Wmod{\pi}{\psi_{N}}$ by right convolution.

\emph{Step 3: the right-hand side at $u=0$.} The function
$(\pi',u)\mapsto\ZshL(t_{\pi'},W_{1/2-u},\Phi;\frac12-u)$ is continuous on the
product of the support of $\beta$ and $[0,u_0)$: the integrand is
continuous in $(\pi',u)$ for fixed $g$ (\zcref[noname]{item:ar-p-cont} of
\zcref{lem:ar-packet} and \zcref[noname]{item:uf-l-conv} of
\zcref{lem:uf-local}), and the integrand is dominated, after multiplication by
$\delta_B(m'(a))^{-1}$, by a multiple of $(1+\|\xi(a)\|)^{d+e}\prod_i
\varepsilon(\xi_i(a))$, where $\varepsilon(\xi)=e^{(1-u_0)\xi}$ for $\xi\le0$
and $\varepsilon(\xi)=e^{-\xi}$ for $\xi>0$, which is integrable. Hence $H_u$ converges to $H_0$ uniformly as $u\downarrow0$; the
functions $H_u$ are continuous with support in the support of $\beta$.
By \zcref{prop:ar-mass} and the continuity of $\kappa$ at $\frac12$, the
right-hand side of \eqref{eq:ar-packet-fe} tends to
\[
 \kappa(\tfrac12)\,\omega_{\pi}(-1_W)\,H_0(I_0)
 =\kappa(\tfrac12)\,\omega_{\pi}(-1_W)\,\ZshL\bigl(t_{I_0},\mathcal X;\tfrac12\bigr).
\]

\emph{Step 4: the test at the descent parameter.} Realize $\pi$ on
$\Wmod{\pi}{\psi_{N}}$ and $\pi^\vee$ on
$\Wmod{\pi^\vee}{\psi_{N}^{-1}}$, with the pairing $\Bt$, and write
$\pi(h)q'=\sum_j\Bt(q',y_j)q_j$, a finite sum with
$q_j\in\Wmod{\pi}{\psi_{N}}$ and $y_j\in\Wmod{\pi^\vee}{\psi_{N}^{-1}}$.
Since $\pi$ is the $\psi_{N}$-generic constituent of $I_0$,
\zcref[noname]{item:ar-p-t} of \zcref{lem:ar-packet} and
\zcref{lem:dp-constant} give
\[
 t_{I_0}(g)=\sum_jI_\pi^{\Bt}\bigl(q_j,\pi^\vee(g)y_j\bigr)
 =c(\tau)\sum_jq_j(1)\,y_j(g).
\]
In particular $t_{I_0}\in\Wmod{\pi^\vee}{\psi_{N}^{-1}}$, and by
\zcref{item:nt-g-pair} of \zcref{def:nt-good}
\[
 \ZshL\bigl(t_{I_0},\mathcal X;\tfrac12\bigr)=\Bt(q,t_{I_0})
 =c(\tau)\sum_jq_j(1)\,\Bt(q,y_j)=c(\tau)\,(\pi(h)q)(1).
\]

\emph{Step 5: conclusion.} By Steps~1--4,
$(\pi(h)q)(1)=c(\tau)\kappa(\frac12)\omega_{\pi}(-1_W)\,(\pi(h)q)(1)$. By
\zcref{item:nt-g-model} of \zcref{def:nt-good} we may choose $\mathcal X$
with $q\ne0$, and then $h_0\in C_c^\infty(G)$ with
$(\pi(h_0)q)(1)=\int h_0(g)q(g)\,dg\ne0$. For a finite set $F$ of
$K_G$-types containing those of $q$, $\pi(e_F*h_0*e_F)q$ is the projection of
$\pi(h_0)q$ onto its $F$-isotypic part. As $F$ grows these projections
converge to $\pi(h_0)q$ in the smooth topology, and $\lambda_\pi$ is
continuous. Hence $h=e_F*h_0*e_F$, which is bi-$K_G$-finite, satisfies
$(\pi(h)q)(1)\ne0$ for $F$ large enough, and the assertion follows.
\end{proof}

\begin{theorem}[The local identity for archimedean fields]\label{thm:ar-main}
Suppose that $\lf$ is $\R$ or $\C$. Let $\tau$ be a \dgood{} representation of $\GL_\Nd(\lf)$, with central
character $\chi$ and descent $\pi$. Suppose that $\tau$ is tempered and
that the standard parameter of $\pi$ is $\phi_\tau\oplus\chi$. Then
\[
 c(\tau)=\hilb{-1}{-1}_\lf^{\lfloor \rk/2\rfloor}\,\chi\bigl((-1)^\rk/2\bigr)\,
   \omega_{\pi}(-1_W).
\]
This is \zcref[noname]{item:dp-l-arch} of \zcref{thm:dp-local}.
\end{theorem}

\begin{proof}
By \zcref{prop:ar-raw}, $\kappa^{\mathcal F}(\frac12)=\chi((-1)^\rk/2)$, since
$\chi=\omega_{\tau}$; hence $\kappa(\frac12)=b_{\rk}\chi((-1)^\rk/2)$ with
$b_{\rk}=\hilb{-1}{-1}_\lf^{\lfloor \rk/2\rfloor}$ (\zcref{lem:dp-fourier}). This is a
sign, because $\chi$ is quadratic, and so is $\omega_{\pi}(-1_W)$. Hence
\zcref{prop:ar-packet} gives $c(\tau)=\kappa(\frac12)\,\omega_{\pi}(-1_W)$. No
assumption on $\psi$ was made in this section.
\end{proof}

\begin{remark}\label{rem:ar-values}
If $\lf=\R$, then $\hilb{-1}{-1}_\R=-1$ and $\chi(2)=1$, so that
\[
 c(\tau)=(-1)^{\lfloor \rk/2\rfloor}\,\chi(-1)^\rk\,\omega_{\pi}(-1_W).
\]
If $\lf=\C$,
then $\hilb{-1}{-1}_\C=1$ and $\chi$ is trivial, every element of $\C^\times$
being a square, so that $c(\tau)=\omega_{\pi}(-1_W)$.
\end{remark}

\end{document}